\documentclass[11pt]{article}
\usepackage[T1]{fontenc}
\usepackage{lmodern}
\usepackage[margin=1in]{geometry}
\usepackage{amsmath,amssymb,amsthm,mathtools}
\usepackage{booktabs,array}
\usepackage{enumitem}
\usepackage{microtype}
\usepackage{xcolor}
\usepackage{xurl}
\usepackage[colorlinks=true,linkcolor=blue!55!black,citecolor=blue!55!black,urlcolor=blue!55!black]{hyperref}
\newcommand{\papertitle}{A Covering Conjecture for the First Lee--Yang Zero of the Ferromagnetic Ising Model}
\hypersetup{pdftitle={\papertitle},pdfauthor={Yusuke Watanabe}}

\newtheorem{mainconjecture}{Conjecture}
\newtheorem{maintheorem}{Theorem}

\newtheorem{theorem}{Theorem}[section]
\newtheorem{lemma}[theorem]{Lemma}
\newtheorem{proposition}[theorem]{Proposition}
\newtheorem{corollary}[theorem]{Corollary}
\newtheorem{conjecture}[theorem]{Conjecture}
\theoremstyle{definition}
\newtheorem{definition}[theorem]{Definition}
\newtheorem{example}[theorem]{Example}
\newtheorem{problem}[theorem]{Problem}
\theoremstyle{remark}
\newtheorem{remark}[theorem]{Remark}
\numberwithin{equation}{section}

\DeclareMathOperator{\artanh}{artanh}
\DeclareMathOperator{\arcoth}{arcoth}
\DeclareMathOperator{\im}{Im}
\DeclareMathOperator{\re}{Re}
\DeclareMathOperator{\sgn}{sgn}
\DeclareMathOperator{\Mon}{Mon}
\newcommand{\R}{{\mathbb R}}
\newcommand{\C}{{\mathbb C}}
\newcommand{\Z}{{\mathbb Z}}
\newcommand{\N}{{\mathbb N}}
\newcommand{\ones}{{\mathbf 1}}%
\newcommand{\bJ}{{\mathbf J}}%
\newcommand{\bh}{{\mathbf h}}%
\newcommand{\by}{{\mathbf y}}%
\newcommand{\lam}{{\boldsymbol\lambda}}%
\newcommand{\ZZ}{Z}%
\newcommand{\tz}{t}%
\newcommand{\Kreg}{K}%
\newcommand{\cov}{\pi}%
\newcommand{\abs}[1]{\lvert#1\rvert}
\newcommand{\avg}[1]{\langle#1\rangle}
\newcommand{\bsrK}{{\mathbf K}}%
\newcommand{\bsreta}{{\boldsymbol\eta}}%
\newcommand{\lhpK}{{\mathcal K}}%
\newcommand{\lhpL}{{\mathcal L}}%
\newcommand{\lhpY}{{\mathcal Y}}%
\newcommand{\lhpeta}{{\boldsymbol\eta}}%
\newcommand{\lhpKK}{{\mathbf K}}%
\newcommand{\crlZ}{{\mathcal Z}}
\newcommand{\crlB}{{\mathfrak B}}
\newcommand{\crlr}{{\mathfrak r}}
\newcommand{\smle}{{\mathbf e}}%
\newcommand{\smlby}{{\mathbf w}}%
\newcommand{\stgI}{{\mathcal I}}%
\newcommand{\stgB}{{\mathfrak B}}%
\newcommand{\stgP}{{\mathcal P}}%
\newcommand{\stgbeta}{{\boldsymbol\beta}}%
\newcommand{\lmtI}{{\mathcal I}}%
\newcommand{\lmtR}{{\mathcal R}}%
\newcommand{\lmtw}{{\mathbf w}}%
\newcommand{\eqvz}{{\mathbf z}}
\newcommand{\mage}{{\mathbf e}}%
\newcommand{\magb}{{\mathbf b}}
\newcommand{\mageta}{{\boldsymbol\eta}}
\newcommand{\stcP}{{\mathcal P}}
\newcommand{\fldQ}{{\mathcal Q}}
\newcommand{\fldP}{{\mathcal P}}
\newcommand{\cubxP}{{\mathbb P}}
\newcommand{\cubxE}{{\mathbb E}}
\newcommand{\expxY}{{\mathcal Y}}
\newcommand{\expxE}{{\mathbb E}}
\newcommand{\asyP}{{\mathbb P}}
\newcommand{\asyE}{{\mathbb E}}
\newcommand{\asyH}{{\mathcal H}}
\title{\papertitle}
\author{Yusuke Watanabe\thanks{\href{mailto:ywatanabex@gmail.com}{\texttt{ywatanabex@gmail.com}}}}
\date{}

\begin{document}
\maketitle
\begin{abstract}
For a finite connected graph with ferromagnetic couplings, the Lee--Yang
theorem places
the zeros of the Ising partition function in a uniform imaginary field $it$
on the real $t$-axis; let $t_G>0$ be the first one.  We conjecture that
passing to a finite cover never delays the first zero: if $H\to G$ is a finite
covering and the couplings are pulled back, then $t_H\le t_G$, with equality
only when $H$ is a disjoint union of copies of $G$.  Equivalently, among all
$m$-sheeted covers of $G$ the trivial one has the widest zero-free arc around
the positive real axis in the activity plane.  This is a counterpart, for the
location of the first zero, of Ruozzi's inequality $Z_H\le Z_G^m$ in real
fields.

We prove the conjecture for all two-sheeted covers and their towers, and for
all finite covers when the zeros of $G$ lie in the closed left half-plane
($t_G\ge\pi/4$); in both cases the gap $t_G-t_H$ of the nontrivial covers is
bounded below uniformly in the number of sheets.  We also prove it for all
covers in explicit weak and strong coupling ranges.  In every nonzero
nonnegative field direction we prove the strict inequality for nontrivial
covers of graphs of cycle rank at most six, of graphs on at most six
vertices and of the complete bipartite graphs $K_{3,n}$.  On arbitrary
graphs we prove it for directions supported on at most three vertices.  The analogous statements for the
hard-core model on simple graphs and for the matching polynomial, which arise
as limits, are theorems.  We show that the conjecture is equivalent to
several restricted or apparently stronger statements, among them its
restriction to simple bipartite cubic graphs with one fixed coupling.  We also
formulate three stronger conjectures and report computer searches, exact in
part, that found no counterexample.
\end{abstract}

\setcounter{tocdepth}{1}
\tableofcontents

\section{Introduction}\label{sec:intro}

\subsection{The conjecture}

Throughout, a \emph{graph} $G=(V,E)$ is finite and may have multiple edges
but no loops.  Each edge $e$ carries a ferromagnetic coupling
$J_e\in(0,\infty)$; we write $\bJ=(J_e)_{e\in E}$.  For complex fields
$\bh=(h_v)_{v\in V}$ the Ising partition function is
\begin{equation}\label{eq:Z}
  \ZZ_G(\bh)=\sum_{\sigma\in\{\pm1\}^V}
  \exp\Bigl(\sum_{e=uv\in E}J_e\sigma_u\sigma_v+\sum_{v\in V}h_v\sigma_v\Bigr).
\end{equation}
By the Lee--Yang theorem \cite{LeeYang52,BorceaBranden09} the zeros of
$h\mapsto \ZZ_G(h\ones)$ are purely imaginary.  The function
$t\mapsto \ZZ_G(it\ones)$ is real and even, positive at $t=0$, and we let
\[
  \tz_G=\tz_G(\bJ)=\min\{t>0:\ \ZZ_G(it\ones)=0\}
\]
be its first zero.  In the activity variable $z=e^{2h}$ the zeros lie on the
unit circle and $\{z:\abs z=1,\ \abs{\arg z}<2\tz_G\}$ is the largest zero-free arc around
$z=1$; thus $2\tz_G$ is the \emph{Lee--Yang gap} of the finite system.  One has
$0<\tz_G\le\pi/2$, with $\tz_G=\pi/2$ only for a graph without edges.

A \emph{covering} $\cov\colon H\to G$ is a surjective graph map that restricts to a
bijection between the edges at $x$ and the edges at $\cov(x)$ for every vertex
$x$ of $H$.  All covers are finite.  When $G$ is connected the fibres have a
common size $m$, the number of \emph{sheets}.  We always give $H$ the
pulled-back couplings $J_{\tilde e}=J_{\cov(\tilde e)}$.  A cover of a
connected graph is \emph{trivial} if every connected component of $H$ is
mapped isomorphically onto $G$, and \emph{nontrivial} otherwise, that is, if
some component has at least two sheets.  For the trivial $m$-sheeted cover
$\ZZ_H=\ZZ_G^m$, hence $\tz_H=\tz_G$.

\begin{mainconjecture}[Covering conjecture]\label{conj:main}
Let $G$ be a connected graph with couplings $\bJ\in(0,\infty)^E$ and let
$H\to G$ be a finite cover with the pulled-back couplings.  Then
\[
  \tz_H\le \tz_G ,
\]
and equality holds only if the cover is trivial.
\end{mainconjecture}

In words: among all $m$-sheeted covers of $G$, the disjoint union of $m$ copies
of $G$ has the widest Lee--Yang gap, and it is the only one with that gap.
Covering does not move the couplings; it only rewires the edges between the
sheets.  The conjecture says that every such rewiring brings a zero closer to
the positive real axis.

\subsection{Background}

\paragraph{Real fields.}
For real fields the partition function itself is maximized by the trivial
cover: Ruozzi \cite{Ruozzi12} proved $\ZZ_H(\cov^*\bh)\le \ZZ_G(\bh)^m$ for every
$m$-sheeted cover and every $\bh\in\R^V$, which, combined with Vontobel's
characterization of the Bethe partition function as a limit of averages over
covers \cite{Vontobel13}, shows that the Bethe approximation is a lower bound
for ferromagnetic models.  Conjecture~\ref{conj:main} is the counterpart of
Ruozzi's inequality for the location of the first zero.  It does not follow
from that inequality alone: an inequality between positive numbers on the
real axis does not control zeros on the imaginary axis.

\paragraph{Monotonicity of the first zero.}
Nishimori and Griffiths \cite{NishimoriGriffiths83} conjectured that the first
Lee--Yang zero moves toward the origin when a coupling is increased.  This was
proved by Camia, Jiang and Newman \cite{CJN23,CJN26}: for a fixed graph and
nonnegative couplings, $\tz_G$ is nonincreasing in each $J_e$.  We use this
theorem throughout.  It does not apply to covers directly, because a
nontrivial cover is not obtained from the trivial one by increasing couplings:
some edges between sheets have to be removed and others added.

\paragraph{Two limits in which the statement is a theorem.}
In the limit of weak couplings the first zero is governed by the largest root
of the matching polynomial, and in a limit of strong antiferromagnetic
couplings the Ising model degenerates to the hard-core model.  In both limits
the analogue of Conjecture~\ref{conj:main} holds, with a proof by comparison
of trees: the path tree for matchings, and the pruned self-avoiding walk tree
of Scott and Sokal \cite{ScottSokal05} for independent sets
(Section~\ref{sec:limits}; for the hard-core model the base graph is simple).
For the ferromagnetic Ising model the
corresponding tree representation \cite{PetersRegts20} has boundary conditions
that change under covering, and this argument does not go through.  A
coefficientwise comparison for independent sets in covers of bipartite
graphs, under structural assumptions on the base graph, was obtained in
\cite{Watanabe26}.

\subsection{Results}

The first three theorems prove Conjecture~\ref{conj:main} in three
complementary regimes: for the smallest covers, at high temperature, and for
graphs with few cycles.

\begin{maintheorem}[Two-sheeted covers]\label{thm:A}
Let $G$ be a connected graph and $H\to G$ a connected two-sheeted cover.
Then $\tz_H<\tz_G$ for all $\bJ\in(0,\infty)^E$.  Consequently
$\tz_H<\tz_G$ for every connected cover with at least two sheets that is a
composition of two-sheeted covers, in particular for every connected cover
with at least two sheets whose monodromy group is a $2$-group.  Moreover,
there is $\delta>0$, depending only on $G$ and $\bJ$, such that
$\tz_H\le\tz_G-\delta$ for all these covers, whatever their number of sheets.
\end{maintheorem}

The proof is an identity that expands $\ZZ_G(\bh)^2-\ZZ_H(\cov^*\bh)$, for
arbitrary complex fields $\bh\in\C^V$, as a sum with nonnegative coefficients of
partition functions of induced subcovers (Section~\ref{sec:double}).  If $G$
is not a tree, the gap $\delta$ is the smallest of the gaps of the finitely
many connected two-sheeted covers of $G$ (Corollary~\ref{cor:double-gap}); a
tree has no nontrivial covers.

\begin{maintheorem}[Zeros in the left half-plane]\label{thm:B}
Let $G$ be a connected graph with couplings $\bJ$ such that $\tz_G\ge\pi/4$,
that is, all Lee--Yang zeros of $G$ satisfy $\re z\le0$.  Then
$\tz_H<\tz_G$ for every nontrivial finite cover $H\to G$.  Moreover, there are
an open neighbourhood $U$ of $\bJ$ in $(0,\infty)^E$ and $\delta>0$ such that
\[
  \tz_H(\bJ')\le \tz_G(\bJ')-\delta
\]
for all $\bJ'\in U$ and all nontrivial finite covers $H\to G$.
\end{maintheorem}

The constant $\delta$ does not depend on the number of sheets or on the
wiring.  Since $U$ is open, when $\tz_G(\bJ)=\pi/4$ the second statement
also reaches nearby couplings with $\tz_G<\pi/4$.  The hypothesis is not perturbative: it is a condition on the
first zero of $G$ itself, not on the size of the couplings
(Section~\ref{sec:left}).

\begin{maintheorem}[Small cycle rank]\label{thm:C}
Let $G$ be a connected graph with cycle rank $\abs E-\abs V+1\le4$.  Then
$\tz_H\le\tz_G$ for every finite cover $H\to G$ and all
$\bJ\in(0,\infty)^E$, with equality only for trivial covers.  The same holds
for every connected graph with at most five vertices, every connected simple
graph with six vertices, and every connected triangle-free simple graph with
seven vertices other than $K_{3,4}$.
\end{maintheorem}

There is no restriction on the number of vertices of $G$ in the first
statement, nor on the number of sheets or the wiring.  For a nonuniform
direction $\lam\in[0,\infty)^V\setminus\{0\}$, the first zero of
$t\mapsto \ZZ_H(it\,\cov^*\lam)$ is at most that of $t\mapsto \ZZ_G(it\lam)$
in all cases of Theorem~\ref{thm:C}; for the graphs of the second statement
the inequality is strict for nontrivial covers, and for cycle rank at most
four the proof in Section~\ref{sec:small} gives strictness in the uniform
direction.  For these cycle ranks Theorem~\ref{thm:F} below gives
strictness in every direction.  The second statement extends to all graphs
obtained from the graphs listed there by subdividing edges and attaching
trees (Corollary~\ref{cor:small-substitution}).  For the graphs of the second
statement themselves the comparison holds pointwise before the first zero of
the cover: if $\by\in[0,\infty)^V$ and $\ZZ_H(is\cov^*\by)>0$ for
$0\le s\le1$, then
$\ZZ_H(i\cov^*\by)\le\ZZ_G(i\by)^m$ for an $m$-sheeted cover, and the
imaginary magnetization at every vertex of $H$ where the field vanishes is at
least that at its image (Theorem~\ref{thm:mag-small}).

\begin{maintheorem}[Correlations and fields on few vertices]\label{thm:D}
Let $H\to G$ be a finite cover of a connected graph, $x$ a vertex of $H$ over
$a\in V$, and $b\in V$.
\begin{enumerate}[label=\textup{(\roman*)}]
\item At zero field,
$\sum_{y\in\cov^{-1}(b)}\avg{\sigma_x\sigma_y}_H\ \ge\ \avg{\sigma_a\sigma_b}_G$.
\item For real fields $\bh\ge0$,
$\avg{\sigma_x}_{H,\cov^*\bh}\ge\avg{\sigma_a}_{G,\bh}$.
\item If $\lam\in[0,\infty)^V$ is nonzero and supported on at most three
vertices, then the first zero of $t\mapsto \ZZ_H(it\,\cov^*\lam)$ is at most
that of $t\mapsto \ZZ_G(it\lam)$, with equality only for trivial covers.
\end{enumerate}
\end{maintheorem}

Theorem~\ref{thm:E} gives two explicit ranges of couplings, one at each end of
the temperature scale.  Neither is contained in the hypothesis
$\tz_G\ge\pi/4$ of Theorem~\ref{thm:B}: the strong-coupling range forces
$\tz_G<\pi/4$ when $G$ has at least three vertices and is not a tree, and the
weak-coupling range includes graphs with $\tz_G<\pi/4$.

\begin{maintheorem}[Explicit ranges of couplings]\label{thm:E}
Let $G$ be a connected graph with $n\ge2$ vertices.
\begin{enumerate}[label=\textup{(\roman*)}]
\item \emph{Strong couplings.}  Suppose that for some spanning tree
$\mathcal T$ of $G$ and every edge $e\notin\mathcal T$,
\[
  (1+e^{-2J_e})\prod_{f\in\mathcal T}(1+e^{-2J_f})^2\le2 ;
\]
this holds in particular if $e^{2J_e}\ge(2^{1/(2n-1)}-1)^{-1}$ for all edges.
Then $\tz_H<\pi/(2n)<\tz_G$ for every nontrivial finite cover $H\to G$.
\item \emph{Weak couplings.}  Suppose that $G$ is not a tree, let $\Delta$ be
its maximum degree, counting parallel edges, and suppose that
$\tanh J_e\le\tan^2\bigl(\pi/(2(2\Delta-1))\bigr)$ for all edges.  Then there
is $q<1$, depending only on $G$ and $\bJ$, such that $\tz_H\le q\,\tz_G$ for
every nontrivial finite cover $H\to G$.
\end{enumerate}
\end{maintheorem}

The threshold in~(i) grows with the number of vertices; the one in~(ii)
depends only on the maximum degree (Section~\ref{sec:strong}).

The following extension of Theorem~\ref{thm:C} and its proof in
Appendix~\ref{app:extensions} are new in the second version.  We retain
the numbering of the statements and equations in the first version.

\begin{maintheorem}[Further classes of bases]\label{thm:F}
Let $G$ be connected, $\bJ\in(0,\infty)^E$ and
$\lam\in[0,\infty)^V\setminus\{0\}$.  Suppose that at least one of the
following holds.
\begin{enumerate}[label=\textup{(\roman*)}]
\item The cycle rank $\abs E-\abs V+1$ is at most six.
\item The graph has at most six vertices, with parallel edges allowed.
\item $G=K_{3,n}$ for some $n\ge1$.
\end{enumerate}
Then every nontrivial finite cover $\cov\colon H\to G$ satisfies
\[
                  \tz_H(\cov^*\lam)<\tz_G(\lam).
\]
\end{maintheorem}

In particular, $K_{3,4}$ satisfies both (i) and (iii).  The two proofs
use different properties of the base.  In (i) we compare the effects
of deleting an edge and deleting its lifts one at a time at first
boundary points.  In (iii) we fix two spins on the side of size three
and compare phases as the field at the third spin varies.  The cycle
rank $2n-2$ in (iii) is unbounded.

\paragraph{Related work since the first version.}
Building on Section~\ref{sec:small} of the first version,
Hwang~\cite[Theorem~1]{Hwang26} independently obtained the conclusion
of Theorem~\ref{thm:F}\,(i) for cycle rank at most five, settling the
case raised in Remark~\ref{rem:small-rank-five}.
Zhang and Cui~\cite[Theorem~1]{ZhangCui26} proved the strict comparison
in every nonzero nonnegative direction for bases of cycle rank at most
four and for simple triangle-free graphs of maximum degree at most three
on at most eight vertices, including the cube and the Wagner graph.
They also proved Conjecture~\ref{conj:main} for graphs obtained by
attaching any number of inversion-free graphs
(Section~\ref{sec:small-inversions}) to a tree, each at a single
vertex~\cite[Theorem~2]{ZhangCui26}.

\paragraph{Equivalent forms.}
Conjecture~\ref{conj:main} is a statement about all graphs at once, and in this
form it is equivalent to several statements that look weaker or stronger
(Sections~\ref{sec:equiv} and~\ref{sec:equiv-mag} and the appendices).  The weak inequality
$\tz_H\le\tz_G$ for all covers of all graphs already implies the equality
case, and it implies the same inequality for every nonnegative field
direction.  It suffices to prove it for simple bipartite graphs of maximum
degree three, and even for simple bipartite cubic graphs of arbitrarily large
girth in which every edge carries the same coupling $J=\log 2$.  A
counterexample with the smallest number of sheets would be a connected cover
with at least three sheets and primitive monodromy group.  Finally, the
conjecture is equivalent to an explicit bound $\tz_H\le s<\tz_G$ for the
connected covers with at least two sheets of graphs that are not trees, in
which $s$ is computed from $G$ and its couplings alone, and a violation
$\tz_H>\tz_G$ by such a cover would be visible in the zero-field cumulants of
an order bounded in terms of the number of vertices of $G$ and the smallest
value of $\tanh J_e$.

\paragraph{Stronger conjectures and evidence.}
In Section~\ref{sec:stronger} we state three strengthenings of
Conjecture~\ref{conj:main}, each of which would imply it, and report computer
searches, exact in part and otherwise in floating point, that found no
counterexample to any of them.  We regard
these as more tentative than Conjecture~\ref{conj:main}.
Section~\ref{sec:failed} lists natural strengthenings that are false.

\subsection{What remains open}

By Theorems~\ref{thm:A}--\ref{thm:C}, \ref{thm:E} and~\ref{thm:F}, a counterexample to
Conjecture~\ref{conj:main} with the smallest number of sheets would be a
connected cover with at least three sheets of a graph of cycle rank at least
seven on at least seven vertices, with $\tz_G<\pi/4$ and couplings outside
the two ranges of Theorem~\ref{thm:E}.  The results here cover all connected
triangle-free simple graphs on seven vertices.  They leave open, in
particular, the general case of cyclic three-sheeted covers at intermediate
couplings.

\subsection{Organization}

Section~\ref{sec:setup} collects the tools used throughout: the Lee--Yang
theorem and its boundary form, the monotonicity theorem of Camia, Jiang and
Newman, the first region, and the dependence of the first zero on the field
direction and on the couplings.  Section~\ref{sec:base} contains two
reductions of the base graph, for pendant branches and for two-terminal
parts.  Theorems~\ref{thm:A}--\ref{thm:E} are proved in
Sections~\ref{sec:double} (two-sheeted covers), \ref{sec:left} (zeros in the
left half-plane), \ref{sec:corr} (correlations and fields on few vertices),
\ref{sec:small} (small cycle rank) and \ref{sec:strong} (explicit ranges of
couplings).  Section~\ref{sec:limits} treats the hard-core model and the
matching polynomial.  Sections~\ref{sec:equiv} and~\ref{sec:equiv-mag} give
the equivalent forms of the conjecture, Section~\ref{sec:stronger} the
stronger conjectures and the numerical evidence, and
Section~\ref{sec:failed} the strengthenings that fail.
Appendices~\ref{app:cubic}--\ref{app:asymptotic} contain three further
reductions, to cubic bipartite graphs with a fixed coupling, to covers with
full symmetric monodromy and expansion, and to two asymptotic statements;
Appendix~\ref{app:searches} documents the computer searches.
Appendix~\ref{app:extensions} proves Theorem~\ref{thm:F}.

\section{Setup and basic tools}\label{sec:setup}

\subsection{Conventions}\label{sec:setup-conventions}

Graphs are finite, without loops, and may have multiple edges.  In this
section a graph need not be connected, and couplings are allowed to vanish,
$J_e\in[0,\infty)$, unless positivity is stated.  Replacing a family of
parallel edges by a single edge carrying the sum of their couplings does not
change $\ZZ_G$, and for a disjoint union $\ZZ_{G_1\sqcup G_2}=\ZZ_{G_1}\ZZ_{G_2}$.
An edge with $J_e=0$ can be deleted without changing $\ZZ_G$.  We say that $G$
is \emph{connected by positive edges} if the graph formed by the edges with
$J_e>0$ is connected.

A \emph{field direction} is a nonzero vector $\lam\in[0,\infty)^V$.  For real
$\by\in\R^V$ we write $F_G(\by)=\ZZ_G(i\by)$; this is a real-analytic function of
$\by$, real valued because $\ZZ_G(\overline{\bh})=\overline{\ZZ_G(\bh)}$ and
$\ZZ_G(-\bh)=\ZZ_G(\bh)$, and $F_G(0)>0$.

\paragraph{Notation.}
For $\sigma\in\{\pm1\}^V$ and $\by\in\R^V$ we write
$w_G(\sigma)=\exp\bigl(\sum_{e=uv\in E}J_e\sigma_u\sigma_v\bigr)$ and
$\langle\by,\sigma\rangle=\sum_{v}y_v\sigma_v$, so that
$F_G(\by)=\sum_\sigma w_G(\sigma)e^{i\langle\by,\sigma\rangle}$.  For
$U\subseteq V$, $G-U$ denotes the subgraph induced on $V\setminus U$ (the
vertices of $U$ and all edges meeting $U$ are removed), and $G-x=G-\{x\}$.
Couplings, fields, directions and points $\by$ are restricted to $V\setminus U$
without change of notation; the empty graph has $\ZZ_\varnothing=1$.  For
$u\ne v$ let $E(u,v)$ be the set of edges joining $u$ and $v$.  Where
$\ZZ_G(\bh)\ne0$ we write
$\avg{\sigma_v}_{G,\bh}=\partial_{h_v}\log\ZZ_G(\bh)
=\ZZ_G(\bh)^{-1}\sum_\sigma\sigma_v w_G(\sigma)e^{\sum_u h_u\sigma_u}$.
Since $\partial_{y_v}F_G(\by)=i(\partial_{h_v}\ZZ_G)(i\by)$, the imaginary
magnetization of Lemma~\ref{lem:nonneg-expansion} satisfies
\begin{equation}\label{eq:setup-imag-mag}
  \avg{\sigma_v}_{G,i\by}=i\,M_{G,v}(\by)\qquad\text{whenever }F_G(\by)\ne0 .
\end{equation}
For vertices $j_1,\dots,j_n$ (repetitions allowed) the zero-field Ursell
function is the joint cumulant
$u_n(\sigma_{j_1},\dots,\sigma_{j_n})
=\partial_{h_{j_1}}\cdots\partial_{h_{j_n}}\log\ZZ_G(\bh)\big|_{\bh=0}$;
it is symmetric in its arguments, and it vanishes for odd $n$ because
$\ZZ_G(-\bh)=\ZZ_G(\bh)$.

\paragraph{Activity variables.}
For $S\subseteq V$ let $\sigma^S$ be the configuration equal to $+1$ on $S$
and to $-1$ on $V\setminus S$, and put
\[
  \Xi_G(\mathbf z)=\sum_{S\subseteq V} w_G(\sigma^S)\prod_{v\in S}z_v,
  \qquad \mathbf z\in\C^V .
\]
This is a multiaffine polynomial with positive coefficients, and
\begin{equation}\label{eq:setup-activity}
  \ZZ_G(\bh)=e^{-\sum_v h_v}\,\Xi_G\bigl((e^{2h_v})_{v\in V}\bigr).
\end{equation}
Since $w_G(\sigma^S)=w_G(\sigma^{V\setminus S})$,
\begin{equation}\label{eq:setup-flip}
  \Xi_G(\mathbf z)=\Bigl(\prod_v z_v\Bigr)\,\Xi_G\bigl((1/z_v)_{v\in V}\bigr)
  \qquad\text{if all } z_v\ne0 ,
\end{equation}
and $\overline{\Xi_G(\mathbf z)}=\Xi_G(\overline{\mathbf z})$.  Moreover
$\Xi_{G_1\sqcup G_2}=\Xi_{G_1}\Xi_{G_2}$, and deleting an edge with $J_e=0$
does not change $\Xi_G$.  We write $\mathbb D=\{\zeta\in\C:\abs\zeta<1\}$ and
$\overline{\mathbb D}$ for its closure.

\subsection{The Lee--Yang theorem}

\begin{theorem}[Lee--Yang \cite{LeeYang52}; see {\cite[Theorem~8.1]{BorceaBranden09}}]
\label{thm:lee-yang}
Let $J_e\ge0$ for all $e$.  If $\re h_v>0$ for every $v\in V$, then
$\ZZ_G(\bh)\ne0$.
\end{theorem}

\begin{lemma}[Boundary form]\label{lem:boundary-ly}
Let $G$ be connected by positive edges.  If $\re h_v\ge0$ for every $v$ and
$\re h_w>0$ for at least one $w$, then $\ZZ_G(\bh)\ne0$.
\end{lemma}

By \eqref{eq:setup-activity}, Theorem~\ref{thm:lee-yang} says that
$\Xi_G(\mathbf z)\ne0$ whenever $\abs{z_v}>1$ for all $v$: every such
$\mathbf z$ is of the form $(e^{2h_v})_v$ with $\re h_v>0$.  We prove
Lemma~\ref{lem:boundary-ly} in the activity variables, using only this
consequence of Theorem~\ref{thm:lee-yang}.

\begin{lemma}[Pinning by a zero activity]\label{lem:setup-pin-zero}
For every graph, all couplings $J_e\ge0$ and every $p\in V$,
\[
  \Xi_G(\mathbf z)\big|_{z_p=0}
  =\Bigl(\prod_{e\ni p}e^{J_e}\Bigr)\,\Xi_{G-p}\bigl(\mathbf z^{(p)}\bigr),
  \qquad
  z^{(p)}_u=z_u\prod_{e\in E(p,u)}e^{-2J_e}\quad(u\ne p).
\]
\end{lemma}

\begin{proof}
Setting $z_p=0$ keeps the sets $S\subseteq V\setminus\{p\}$.  For such $S$ the
spin at $p$ is $-1$, so an edge $e\in E(p,u)$ contributes $e^{-J_e\sigma^S_u}$,
which is $e^{J_e}$ if $u\notin S$ and $e^{J_e}e^{-2J_e}$ if $u\in S$.  Hence
$w_G(\sigma^S)=w_{G-p}(\sigma^S|_{V\setminus\{p\}})
\prod_{e\ni p}e^{J_e}\prod_{u\in S}\prod_{e\in E(p,u)}e^{-2J_e}$, and summing
over $S$ gives the claim.
\end{proof}

\begin{lemma}[Open polydisc]\label{lem:setup-open-polydisk}
For every graph and all couplings $J_e\ge0$, $\Xi_G(\mathbf z)\ne0$ for
$\mathbf z\in\mathbb D^V$.
\end{lemma}

\begin{proof}
Induction on $\abs V$; for $V=\varnothing$, $\Xi_G=1$.  If all $z_v\ne0$, then
$1/z_v$ has modulus larger than $1$ for every $v$, and
$\Xi_G(\mathbf z)\ne0$ by \eqref{eq:setup-flip} and
Theorem~\ref{thm:lee-yang}.  If $z_p=0$ for some $p$, then
Lemma~\ref{lem:setup-pin-zero} gives
$\Xi_G(\mathbf z)=c\,\Xi_{G-p}(\mathbf z^{(p)})$ with $c>0$ and
$\abs{z^{(p)}_u}\le\abs{z_u}<1$, and the induction hypothesis applies.
\end{proof}

\begin{lemma}[Boundary form, activity version]\label{lem:setup-boundary-activity}
Let $G$ be connected by positive edges.  If $\mathbf z\in\overline{\mathbb D}^V$
and $\abs{z_p}<1$ for at least one $p\in V$, then $\Xi_G(\mathbf z)\ne0$.
\end{lemma}

\begin{proof}
Deleting the edges with $J_e=0$ changes neither $\Xi_G$ nor the hypothesis, so
we may assume that $G$ is connected and $J_e>0$ for all $e$.  We use induction
on $\abs V$.  If $V=\{p\}$, then $\Xi_G(\mathbf z)=1+z_p\ne0$.  Let
$\abs V\ge2$ and write $\Xi_G(\mathbf z)=A+Bz_p$, where $A$ and $B$ do not
depend on $z_p$.

First, $A\ne0$.  By Lemma~\ref{lem:setup-pin-zero},
$A=c\,\Xi_{G-p}(\mathbf z^{(p)})$ with $c>0$, and
$\Xi_{G-p}=\prod_C\Xi_C$ over the connected components $C$ of $G-p$.  Each
$C$ is connected with positive couplings, and since $G$ is connected, $C$
contains a neighbour $u$ of $p$; for it,
$\abs{z^{(p)}_u}\le e^{-2J_e}\abs{z_u}<1$ for any $e\in E(p,u)$, because
$J_e>0$.  All other coordinates of $\mathbf z^{(p)}$ lie in
$\overline{\mathbb D}$.  By the induction hypothesis each $\Xi_C\ne0$, so
$A\ne0$.

Next, $\abs B\le\abs A$.  For $0<r<1$ let $A_r,B_r$ be the values of $A,B$ at
the point $(rz_v)_{v\ne p}\in\mathbb D^{V\setminus\{p\}}$.  By
Lemma~\ref{lem:setup-open-polydisk}, $A_r+B_r\zeta\ne0$ for every
$\zeta\in\mathbb D$; if $\abs{B_r}>\abs{A_r}$, then $\zeta=-A_r/B_r\in\mathbb D$
would be a zero.  Hence $\abs{B_r}\le\abs{A_r}$, and letting $r\to1$ (both are
polynomials in $r$) gives $\abs B\le\abs A$.

Finally $\abs{\Xi_G(\mathbf z)}\ge\abs A-\abs B\abs{z_p}
\ge\abs A(1-\abs{z_p})>0$.
\end{proof}

\begin{proof}[Proof of Lemma~\ref{lem:boundary-ly}]
Put $z_v=e^{2h_v}$.  Then $\abs{z_v}\ge1$ for all $v$, $\abs{z_w}>1$, and all
$z_v\ne0$.  By \eqref{eq:setup-flip},
$\Xi_G(\mathbf z)=\bigl(\prod_vz_v\bigr)\Xi_G((1/z_v)_v)$, where
$(1/z_v)_v\in\overline{\mathbb D}^V$ and $\abs{1/z_w}<1$.  This is nonzero by
Lemma~\ref{lem:setup-boundary-activity}, and so is $\ZZ_G(\bh)$ by
\eqref{eq:setup-activity}.
\end{proof}

\begin{remark}\label{rem:setup-boundary-connected}
Connectivity by positive edges cannot be dropped.  If $G$ consists of two
vertices joined by no edge, or by an edge with $J_e=0$, then
$\ZZ_G(\bh)=4\cosh h_1\cosh h_2$, which vanishes at $h_1=1$, $h_2=i\pi/2$
although $\re h_1>0$ and $\re h_2=0$.  The proof uses connectivity exactly
once, to find in every component of $G-p$ a vertex whose activity is
strictly decreased by Lemma~\ref{lem:setup-pin-zero}; this needs $J_e>0$.
\end{remark}

\begin{corollary}[Zeros in $t$ are real]\label{cor:real-zeros}
For every graph, all couplings $J_e\ge0$ and every direction $\lam$, the zeros
of the entire function $s\mapsto \ZZ_G(s\lam)$ lie on the imaginary axis.
\end{corollary}

\begin{proof}
Let $g(s)=\ZZ_G(s\lam)$ and, for $\varepsilon>0$,
$g_\varepsilon(s)=\ZZ_G(s(\lam+\varepsilon\ones))$.  These are entire
functions, and $g_\varepsilon\to g$ uniformly on compact subsets of $\C$ as
$\varepsilon\to0$, since $\ZZ_G$ is a finite sum of exponentials of linear
forms.  If $\re s>0$, then $\re(s(\lambda_v+\varepsilon))>0$ for every $v$,
so $g_\varepsilon$ has no zero in the half-plane $\{\re s>0\}$ by
Theorem~\ref{thm:lee-yang}.  The limit $g$ is not identically zero there,
since $g(s)>0$ for real $s>0$ (all terms of $\ZZ_G(s\lam)$ are then
positive).  By Hurwitz's theorem, $g$ has no zero with $\re s>0$.  Since
$g(-s)=g(s)$, it has none with $\re s<0$ either.
\end{proof}

Since $g(0)=\ZZ_G(0)>0$ and $g$ is even, the zeros of $g$ are the points
$\pm it$ with $t>0$ and $F_G(t\lam)=0$; in particular the zero of
$s\mapsto\ZZ_G(s\lam)$ closest to the origin has modulus $\tz_G(\lam)$
(Definition~\ref{def:first-zero}).

\begin{definition}[First zero and first region]\label{def:first-zero}
For a direction $\lam$,
\[
  \tz_G(\lam)=\tz_G(\bJ,\lam)=\min\{t>0:\ F_G(t\lam)=0\},
\]
and $\tz_G=\tz_G(\ones)$.  The \emph{first region} is
\[
  \Kreg_G=\{\by\in[0,\infty)^V:\ F_G(s\by)>0\ \text{for all }0\le s\le1\}.
\]
\end{definition}

Thus $t\lam\in\Kreg_G$ exactly when $0\le t<\tz_G(\lam)$.  The minimum exists:
by Theorem~\ref{thm:cjn} below and $F_G(t\lam)=\prod_v 2\cos(t\lambda_v)$ for
vanishing couplings, $\tz_G(\lam)\le\pi/(2\max_v\lambda_v)$.

\begin{lemma}[Components]\label{lem:components}
If $G=G_1\sqcup\dots\sqcup G_r$, then $\tz_G(\lam)$ is the minimum of the
$\tz_{G_i}(\lam|_{G_i})$ over the components on which $\lam$ does not vanish,
and $\by\in\Kreg_G$ if and only if $\by|_{G_i}\in\Kreg_{G_i}$ for every $i$.
If $\cov\colon H\to G$ is a cover of a connected graph, every connected
component of $H$ is a cover of $G$, and $\cov^*\lam$ is nonzero on each
component.
\end{lemma}

\begin{proof}
We have $F_G(\by)=\prod_iF_{G_i}(\by|_{G_i})$.  A factor with
$\lam|_{G_i}=0$ is the positive constant $\ZZ_{G_i}(0)$ along $t\lam$, so the
positive zeros of $t\mapsto F_G(t\lam)$ are those of the factors with
$\lam|_{G_i}\ne0$, which gives the first claim.  Each factor
$s\mapsto F_{G_i}(s\by|_{G_i})$ is continuous and positive at $s=0$, so the
product is positive on $[0,1]$ if and only if no factor vanishes on $[0,1]$,
that is, if and only if every factor is positive on $[0,1]$.

Let $H'$ be a component of $H$.  The restriction of $\cov$ to $H'$ still maps
the edges at each vertex $x$ of $H'$ bijectively onto the edges at $\cov(x)$.
If $a\in\cov(V(H'))$ and $b$ is adjacent to $a$, an edge joining $a$ and $b$
lifts to an edge of $H'$ at a vertex over $a$, so $b\in\cov(V(H'))$; as $G$
is connected, $\cov(V(H'))=V(G)$.  For an edge $e$ joining $a$ and $b$, the
lifts of $e$ in $H'$ define a bijection between the fibres of $H'$ over $a$
and over $b$, so these fibres have a common size.  Thus $H'\to G$ is a cover,
and $\cov^*\lam$ is nonzero on $H'$ because $H'$ meets every fibre.
\end{proof}

\subsection{Monotonicity in the couplings}

\begin{theorem}[Camia--Jiang--Newman \cite{CJN23,CJN26}]\label{thm:cjn}
Let $\bJ,\bJ'$ be couplings on the same graph with $0\le J_e\le J'_e$ for all
$e$, and let $\lam$ be a direction.  Then
$\tz_G(\bJ',\lam)\le \tz_G(\bJ,\lam)$.
Moreover, for the zero-field Ursell functions $u_{2k}$ of the spins
$\sigma_{v_1},\dots,\sigma_{v_{2k}}$ (repetitions allowed),
$(-1)^{k-1}u_{2k}\ge0$ and $(-1)^{k-1}u_{2k}$ is nondecreasing in each $J_e$.
\end{theorem}

\begin{remark}[On the form in which Theorem~\ref{thm:cjn} is used]
\label{rem:setup-cjn}
\begin{enumerate}[label=\textup{(\roman*)}]
\item The first statement is \cite[Theorem~2]{CJN23}.  Its hypotheses are a
finite graph, couplings with $0\le J_e\le J'_e$ for every edge, and real
weights $\lambda_v\ge0$; no connectivity is assumed, and zero couplings and
zero weights are allowed.  The second statement is \cite[Theorem~1]{CJN23}
(for couplings in $[0,\infty)$ and with repeated indices allowed), together
with the sign $(-1)^{k-1}u_{2k}\ge0$ at vanishing couplings
\cite[Remark~1]{CJN26}; monotonicity then gives the sign for all couplings.
\item In \cite{CJN23} the conclusion concerns the modulus $\alpha_1\in(0,\infty]$
of the zero closest to the origin of
$s\mapsto\avg{\exp(s\sum_v\lambda_v\sigma_v)}_{G,\bJ}
=\ZZ_G(s\lam)/\ZZ_G(0)$, which has the same zeros as $s\mapsto\ZZ_G(s\lam)$.
By Corollary~\ref{cor:real-zeros} and the remark following it, $\alpha_1$ is
the first positive zero of $t\mapsto F_G(t\lam)$, and applying the theorem
to the couplings $0\le\bJ$ shows $\alpha_1\le\pi/(2\max_v\lambda_v)<\infty$.
Thus the theorem is the inequality stated above.  (In \cite{CJN23} the fact
that these zeros are purely imaginary is quoted from the literature;
Corollary~\ref{cor:real-zeros} gives a self-contained derivation.)
\item In \cite{CJN23} each pair of vertices carries one coupling.  For a
multigraph, $\ZZ_G$ and the Gibbs measure depend on the couplings of the
edges in $E(u,v)$ only through $\sum_{e\in E(u,v)}J_e$.  Merging parallel
edges therefore reduces both statements to the simple graph with these sums;
edgewise inequalities $J_e\le J'_e$ are preserved under summation, and
$\partial/\partial J_e$ equals the derivative with respect to the merged
coupling for every $e\in E(u,v)$.
\item An inequality used in the original proof of \cite[Theorem~1]{CJN23}
(inequality~(43) in Proposition~2 there) does not hold in general.  The
erratum \cite{CJN26} gives a new proof of \cite[Theorem~1]{CJN23} in its
original form, which does not use Section~3 of \cite{CJN23}, and states that
the derivation of \cite[Theorem~2]{CJN23} from Theorem~1 is correct.  No
additional hypotheses are introduced.
\end{enumerate}
\end{remark}

In particular, deleting edges, which is the same as setting their couplings
to zero, does not decrease $\tz_G(\lam)$.

\begin{lemma}[Nonnegative expansions]\label{lem:nonneg-expansion}
Let $G$ be connected by positive edges, $\lam$ a direction and $v\in V$.  The
imaginary magnetization
\[
  M_{G,v}(\by)=-\partial_{y_v}\log F_G(\by),\qquad \by\in \Kreg_G,
\]
satisfies $M_{G,v}(\by)\ge0$.  The Taylor series of $u\mapsto M_{G,v}(u\lam)$
at $u=0$ has nonnegative coefficients, contains only odd powers, and converges
for $\abs u<\tz_G(\lam)$.
\end{lemma}

\begin{proof}
\emph{Coefficients.}  Since $\ZZ_G(0)>0$, $\log\ZZ_G$ is holomorphic near
$\bh=0$, with Taylor coefficients given by the Ursell functions.  For real
$\by$ near $0$ we have $\log F_G(\by)=\log\ZZ_G(i\by)$, hence
\[
  M_{G,v}(\by)=-i\,(\partial_{h_v}\log\ZZ_G)(i\by)
  =-i\sum_{n\ge0}\frac{i^n}{n!}\sum_{j_1,\dots,j_n\in V}
     u_{n+1}(\sigma_v,\sigma_{j_1},\dots,\sigma_{j_n})\,y_{j_1}\cdots y_{j_n}.
\]
Only $n=2k-1$ with $k\ge1$ contributes, and $-i\cdot i^{2k-1}=(-1)^{k-1}$.
Putting $\by=u\lam$,
\begin{equation}\label{eq:setup-mag-series}
  M_{G,v}(u\lam)=\sum_{k\ge1}a_k u^{2k-1},\qquad
  a_k=\frac1{(2k-1)!}\sum_{j_1,\dots,j_{2k-1}}
   (-1)^{k-1}u_{2k}(\sigma_v,\sigma_{j_1},\dots,\sigma_{j_{2k-1}})
   \lambda_{j_1}\cdots\lambda_{j_{2k-1}},
\end{equation}
near $u=0$.  By Theorem~\ref{thm:cjn} every summand of $a_k$ is
nonnegative, so $a_k\ge0$.  For later use we note
$a_1=\sum_j\avg{\sigma_v\sigma_j}_{G,0}\lambda_j\ge\lambda_v$, since
$u_2(\sigma_v,\sigma_j)=\avg{\sigma_v\sigma_j}_{G,0}\ge0$ and
$u_2(\sigma_v,\sigma_v)=1$.

\emph{Radius of convergence.}  Let $R\in(0,\infty]$ be the radius of
convergence of \eqref{eq:setup-mag-series} and $\phi$ its sum on
$\{\abs u<R\}$.  The function $\Phi(u)=-(\partial_{y_v}F_G)(u\lam)/F_G(u\lam)$,
where $F_G$ and $\partial_{y_v}F_G$ are extended to entire functions on
$\C^V$, is meromorphic on $\C$ (the denominator is not identically zero) and
holomorphic wherever $F_G(u\lam)\ne0$, in particular on a neighbourhood of
the real interval $[0,\tz_G(\lam))$.  It coincides with $\phi$ near $0$, hence
on $\{\abs u<R\}$ minus the poles of $\Phi$, and since $\phi$ is holomorphic,
$\Phi$ has no poles in $\{\abs u<R\}$.  Suppose $R<\tz_G(\lam)$.  Then $\Phi$
is holomorphic on a neighbourhood of $u=R$ and continues $\phi$ analytically
across $u=R$.  But a power series with nonnegative coefficients and finite
radius $R$ has a singularity at $u=R$ (Pringsheim's theorem).  Hence
$R\ge\tz_G(\lam)$, and the series converges to $M_{G,v}(u\lam)$ for real
$\abs u<\tz_G(\lam)$.

\emph{Sign.}  Let $\by\in\Kreg_G$.  If $\by=0$, then $M_{G,v}(0)=0$ by
\eqref{eq:setup-mag-series}.  Otherwise $\by$ is a direction with
$\tz_G(\by)>1$, and applying the above with $\lam=\by$ and $u=1$ gives
$M_{G,v}(\by)=\sum_ka_k\ge0$.
\end{proof}

The proof does not use connectivity: the conclusions hold for every graph
with couplings $J_e\ge0$.

\subsection{The first zero as a function of the field direction}

\begin{lemma}[Derivatives at the first zero]\label{lem:simple-zero}
Let $G$ be connected with $J_e>0$ for all $e$, let $\lam$ be a direction and
$T=\tz_G(\lam)$.  Then $\partial_{y_v}F_G(T\lam)<0$ for every $v\in V$,
including the vertices with $\lambda_v=0$.  In particular $T$ is a simple zero
of $t\mapsto F_G(t\lam)$.
\end{lemma}

We first show that at any real zero all angular derivatives point the same
way.

\begin{lemma}[Derivatives at a zero on the torus]\label{lem:setup-torus}
Let $G$ be connected with $J_e>0$ for all $e$, and let $\by\in\R^V$ satisfy
$F_G(\by)=0$.  Then the real numbers $\partial_{y_v}F_G(\by)$, $v\in V$, are
all nonzero and have the same sign.  Equivalently, with $\zeta_v=e^{2iy_v}$,
the numbers $\zeta_v\partial_{z_v}\Xi_G(\boldsymbol\zeta)$ are nonzero and
positive real multiples of one another.
\end{lemma}

\begin{proof}
By \eqref{eq:setup-activity}, $F_G(\by)=e^{-i\sum_uy_u}\Xi_G(\boldsymbol\zeta)$,
so $\Xi_G(\boldsymbol\zeta)=0$ and
\begin{equation}\label{eq:setup-angle-derivative}
  \partial_{y_v}F_G(\by)
  =e^{-i\sum_uy_u}\bigl(2i\zeta_v\partial_{z_v}\Xi_G(\boldsymbol\zeta)
     -i\,\Xi_G(\boldsymbol\zeta)\bigr)
  =2i\,e^{-i\sum_uy_u}\,\zeta_v\partial_{z_v}\Xi_G(\boldsymbol\zeta).
\end{equation}
This proves the equivalence of the two formulations; note that
$\partial_{y_v}F_G(\by)$ is real since $F_G$ is real valued.

\emph{Nonvanishing.}  Write $\Xi_G=A_v+B_vz_v$ with $A_v,B_v$ independent of
$z_v$, so $\partial_{z_v}\Xi_G=B_v$.  The value of $A_v$ at
$\boldsymbol\zeta$ is $\Xi_G$ at the point obtained by replacing $\zeta_v$
by $0$, which is nonzero by Lemma~\ref{lem:setup-boundary-activity}.  Since
$A_v+B_v\zeta_v=0$, we get $B_v\ne0$.

\emph{Same sign.}  Let $u\ne v$ and $c=\partial_{y_u}F_G(\by)/\partial_{y_v}F_G(\by)$,
a nonzero real number; by \eqref{eq:setup-angle-derivative},
$\zeta_u\partial_{z_u}\Xi_G(\boldsymbol\zeta)=c\,\zeta_v\partial_{z_v}\Xi_G(\boldsymbol\zeta)$.
Suppose $c<0$.  Let $\Phi(\varepsilon,\omega)$ be $\Xi_G$ evaluated at the
point obtained from $\boldsymbol\zeta$ by replacing $\zeta_u$ by
$(1-\varepsilon)\zeta_u$ and $\zeta_v$ by $\omega$.  Then $\Phi(0,\zeta_v)=0$
and $\partial_\omega\Phi(0,\zeta_v)=\partial_{z_v}\Xi_G(\boldsymbol\zeta)\ne0$, so
by the holomorphic implicit function theorem there is a holomorphic
$\omega(\varepsilon)$ near $\varepsilon=0$ with $\omega(0)=\zeta_v$ and
$\Phi(\varepsilon,\omega(\varepsilon))=0$, and
\[
  \omega'(0)=-\frac{\partial_\varepsilon\Phi(0,\zeta_v)}{\partial_\omega\Phi(0,\zeta_v)}
  =\frac{\zeta_u\partial_{z_u}\Xi_G(\boldsymbol\zeta)}{\partial_{z_v}\Xi_G(\boldsymbol\zeta)}
  =c\,\zeta_v .
\]
Hence $\abs{\omega(\varepsilon)}=\abs{1+c\varepsilon+O(\varepsilon^2)}
=1+c\varepsilon+O(\varepsilon^2)<1$ for small real $\varepsilon>0$, because $c$
is real and negative.  At the corresponding point all coordinates lie in
$\overline{\mathbb D}$ and those at $u$ and $v$ lie in $\mathbb D$, yet
$\Xi_G$ vanishes there, contradicting
Lemma~\ref{lem:setup-boundary-activity}.  So $c>0$.
\end{proof}

\begin{proof}[Proof of Lemma~\ref{lem:simple-zero}]
Let $f(t)=F_G(t\lam)$.  Then $f>0$ on $[0,T)$ and $f(T)=0$, so
$f'(T)=\lim_{t\uparrow T}(-f(t))/(T-t)\le0$.  On the other hand
$f'(T)=\sum_v\lambda_v\partial_{y_v}F_G(T\lam)$.  By
Lemma~\ref{lem:setup-torus} the numbers $\partial_{y_v}F_G(T\lam)$ are
nonzero and of one sign; since $\lambda_v\ge0$ and $\lam\ne0$, $f'(T)$ is
nonzero and has that sign.  Hence $f'(T)<0$, and the common sign is negative
for every $v$, whether or not $\lambda_v=0$.
\end{proof}

\begin{lemma}[The first zero as an implicit function]\label{lem:setup-implicit}
Let $G$ be connected, $\bJ\in(0,\infty)^E$, $\lam$ a direction and
$T=\tz_G(\bJ,\lam)$.  Write $F_G(\bJ';\by)$ for $F_G(\by)$ computed with
couplings $\bJ'$.  There are a neighbourhood $N$ of $(\bJ,\lam)$ in
$\R^E\times\R^V$ and a real-analytic function $\tau$ on $N$ with
$\tau(\bJ,\lam)=T$ such that $\tz_G(\bJ',\lam')=\tau(\bJ',\lam')$ for every
$(\bJ',\lam')\in N$ with $\bJ'\in(0,\infty)^E$ and $\lam'$ a direction.  At
such a point, with $T'=\tau(\bJ',\lam')$ and
$D'=\sum_k\lambda'_k\,\partial_{y_k}F_G(\bJ';T'\lam')<0$,
\begin{equation}\label{eq:setup-implicit}
  \frac{\partial\tau}{\partial\lambda_j}
   =-\frac{T'\,\partial_{y_j}F_G(\bJ';T'\lam')}{D'}<0,
  \qquad
  \frac{\partial\tau}{\partial J_f}
   =-\frac{(\partial_{J_f}F_G)(\bJ';T'\lam')}{D'} .
\end{equation}
\end{lemma}

\begin{proof}
The function $\Phi(t,\bJ',\lam')=F_G(\bJ';t\lam')$ is real-analytic on
$\R\times\R^E\times\R^V$, and
$\partial_t\Phi(T,\bJ,\lam)=\sum_k\lambda_k\partial_{y_k}F_G(\bJ;T\lam)<0$ by
Lemma~\ref{lem:simple-zero}.  By the real-analytic implicit function theorem
there are $\delta>0$, a neighbourhood $N$ of $(\bJ,\lam)$ and a real-analytic
$\tau$ on $N$ such that, for $(\bJ',\lam')\in N$ and $\abs{t-T}<\delta$,
$\Phi(t,\bJ',\lam')=0$ holds exactly when $t=\tau(\bJ',\lam')$.  By
Lemma~\ref{lem:continuity} (whose proof below is independent of the present
lemma) we may shrink $N$ so that $\abs{\tz_G(\bJ',\lam')-T}<\delta$ for every
admissible $(\bJ',\lam')\in N$; since $\Phi(\tz_G(\bJ',\lam'),\bJ',\lam')=0$,
we get $\tz_G=\tau$ there.  Differentiating $\Phi(\tau,\bJ',\lam')=0$ gives
\eqref{eq:setup-implicit}.  At an admissible point
Lemma~\ref{lem:simple-zero} applies to $(\bJ',\lam')$, so $D'<0$ and
$\partial_{y_j}F_G(\bJ';T'\lam')<0$, whence the sign of $\partial\tau/\partial\lambda_j$.
\end{proof}

\begin{lemma}[Monotonicity in the direction]\label{lem:direction}
\begin{enumerate}[label=\textup{(\roman*)}]
\item For every graph and all couplings $J_e\ge0$, the first region is closed
under decreasing coordinates: if $\by\in\Kreg_G$ and $0\le\by'\le\by$
coordinatewise, then $\by'\in\Kreg_G$.  Consequently
$\tz_G(\lam')\le\tz_G(\lam)$ whenever $\lam\le\lam'$.
\item If $G$ is connected with all $J_e>0$ and $\lam\le\lam'$, $\lam\ne\lam'$,
then $\tz_G(\lam')<\tz_G(\lam)$.
\end{enumerate}
\end{lemma}

\begin{proof}
We first treat a connected graph $G$ with all $J_e>0$, in four steps.

(a) At every direction $\boldsymbol\mu$, all
$\partial_{y_j}F_G(\tz_G(\boldsymbol\mu)\boldsymbol\mu)$ are negative
(Lemma~\ref{lem:simple-zero}).

(b) Hence, by Lemma~\ref{lem:setup-implicit} with fixed couplings, near every
direction $\boldsymbol\mu$ the function $\tz_G$ is the restriction of a
real-analytic function $\tau$ defined on an open subset of $\R^V$, and
$\partial\tau/\partial\lambda_j<0$ at $\boldsymbol\mu$ for every $j$,
including the $j$ with $\mu_j=0$.

(c) The identification of the implicit root $\tau$ with the first zero
$\tz_G$ in (b) is where the continuity of $\tz_G$
(Lemma~\ref{lem:continuity}) enters.

(d) Let $\lam\le\lam'$ and $\lam(s)=\lam+s(\lam'-\lam)$ for $s\in[0,1]$.
Then $\lam(s)\ge\lam$, so every $\lam(s)$ is a direction.  By (b) the
function $s\mapsto\tz_G(\lam(s))$ is differentiable on $[0,1]$ (one-sidedly
at the end points) with derivative
$\sum_j(\lambda'_j-\lambda_j)\,\partial\tau/\partial\lambda_j$, which is
$\le0$, and $<0$ if $\lam'\ne\lam$.  Integrating gives
$\tz_G(\lam')\le\tz_G(\lam)$, with strict inequality if $\lam'\ne\lam$.  This
is (ii), and the monotonicity part of (i) for such $G$.

Now let $G$ be arbitrary with $J_e\ge0$.  Delete the edges with $J_e=0$, and
let $G_1,\dots,G_r$ be the components of the resulting graph; each is
connected with positive couplings (a single vertex is allowed).  If
$\lam\le\lam'$, every component on which $\lam$ is nonzero also carries a
nonzero part of $\lam'$, and for it
$\tz_{G_i}(\lam'|_{G_i})\le\tz_{G_i}(\lam|_{G_i})$ by (d).  By
Lemma~\ref{lem:components}, $\tz_G(\lam')$ is a minimum over a larger set of
smaller numbers than $\tz_G(\lam)$, so $\tz_G(\lam')\le\tz_G(\lam)$.

Finally let $\by\in\Kreg_G$ and $0\le\by'\le\by$.  If $\by'=0$ then
$\by'\in\Kreg_G$ since $F_G(0)>0$.  Otherwise $\by$ and $\by'$ are
directions, $\by\in\Kreg_G$ means $\tz_G(\by)>1$, and by monotonicity
$\tz_G(\by')\ge\tz_G(\by)>1$, that is, $\by'\in\Kreg_G$.
\end{proof}

Strict monotonicity fails for disconnected graphs: a small increase of $\lam$
on a component whose first zero is not the smallest one does not change
$\tz_G(\lam)$.

\begin{lemma}[Continuity]\label{lem:continuity}
The map $(\bJ,\lam)\mapsto \tz_G(\bJ,\lam)$ is continuous on
$[0,\infty)^E\times\bigl([0,\infty)^V\setminus\{0\}\bigr)$.
\end{lemma}

\begin{proof}
Let $(\bJ^n,\lam^n)\to(\bJ,\lam)$ in the domain, and put
$g_n(s)=\ZZ_G^{\bJ^n}(s\lam^n)$, $g(s)=\ZZ_G^{\bJ}(s\lam)$, where the
superscript indicates the couplings.  Since $\ZZ_G$ is a finite sum of
exponentials of $\sum_eJ_e\sigma_u\sigma_v+s\sum_v\lambda_v\sigma_v$, we have
$g_n\to g$ uniformly on compact subsets of $\C$.  Let $T=\tz_G(\bJ,\lam)$ and
$T_n=\tz_G(\bJ^n,\lam^n)$.

\emph{Lower bound.}  Let $0<\delta<T$.  The continuous function
$t\mapsto g(it)=F_G(t\lam)$ is positive on $[0,T-\delta]$, hence bounded
below there by some $\eta>0$, and $g_n(it)\to g(it)$ uniformly on this
interval.  So $g_n(it)>0$ on $[0,T-\delta]$ for large $n$, that is,
$T_n>T-\delta$.

\emph{Upper bound.}  The zeros of $g\not\equiv0$ are isolated, so we may
choose $\delta\in(0,T)$ such that $g$ has no zero on the circle
$\abs{s-iT}=\delta$.  Since $g(iT)=0$, Hurwitz's theorem gives, for large
$n$, a zero $s_n$ of $g_n$ with $\abs{s_n-iT}<\delta$.  By
Corollary~\ref{cor:real-zeros}, applied to $(\bJ^n,\lam^n)$, $s_n=it_n$ with
$t_n$ real; then $\abs{t_n-T}<\delta<T$, so $t_n>0$ and
$F_G^{\bJ^n}(t_n\lam^n)=0$.  Hence $T_n\le t_n<T+\delta$.

As $\delta$ is arbitrary, $T_n\to T$.  Neither step uses the simplicity of
the zero at $T$.
\end{proof}

\begin{remark}\label{rem:setup-continuity-rate}
Lemma~\ref{lem:continuity} gives no modulus of continuity, and near a
vanishing coupling the dependence is not Lipschitz in $J_e$.  For a single
edge $e$ joining two vertices and $\lam=\ones$,
$F_G(t\ones)=2e^{J_e}\cos2t+2e^{-J_e}$, so
$\tz_G=\tfrac12(\pi-\alpha_e)$ with $\alpha_e=\arccos(e^{-2J_e})$, and
$\alpha_e\sim2\sqrt{J_e}$ as $J_e\to0$; thus $\tz_G$ is affine in the angle
$\alpha_e$ but not Lipschitz in $J_e$.  A Lipschitz bound in a variable such
as $\log\tanh J_e$, which tends to $-\infty$ as $J_e\to0$, says nothing about
continuity at $J_e=0$; a bound that is uniform up to vanishing couplings has
to be stated in a variable such as $\alpha_e$.  In this section only the
qualitative statement is used.
\end{remark}

We also need the multivariate form of Lemma~\ref{lem:nonneg-expansion}.  For a
graph $X$ with couplings $J_e\ge0$ we write
\[
  C_{X;u,v}(\by)=-\partial_{y_u}\partial_{y_v}\log F_X(\by)\quad(\by\in\Kreg_X),
  \qquad g_X(u,v)=\avg{\sigma_u\sigma_v}_{X,0}
\]
for the covariance of the imaginary magnetizations and for the zero-field
two-point function, so that $C_{X;u,v}=\partial_{y_u}M_{X,v}$.

\begin{lemma}[Signs and monotonicity]\label{lem:mag-signs}
Let $X$ be a graph with couplings $J_e\ge0$.
\begin{enumerate}[label=\textup{(\roman*)}]
\item $\Kreg_X$ is relatively open in $[0,\infty)^V$.  The Taylor series
$\sum_\alpha c_\alpha\by^\alpha$ of $-\log F_X$ at $0$ has $c_\alpha\ge0$ for
$\alpha\ne0$.  For each $\by\in\Kreg_X$ it converges absolutely on a complex
polydisc $\{\mathbf w:\abs{w_v}<y_v+\epsilon\ \forall v\}$ with $\epsilon>0$,
and its sum is $-\log F_X$ there; in particular $F_X$ has no zeros on that
polydisc.
\item Every partial derivative $\partial^\beta(-\log F_X)$ with $\beta\ne0$ is
nonnegative on $\Kreg_X$, and nondecreasing on $\Kreg_X$: if
$\by\le\by'$ are both in $\Kreg_X$, its value at $\by$ is at most its value at
$\by'$.  In particular $M_{X,v}\ge0$ and $C_{X;u,v}\ge0$ on $\Kreg_X$.
\item $g_X(u,v)$ is nondecreasing in each $J_e$, and
$g_X(u,v)\ge\prod_{e\in P}\tanh J_e$ for every path $P$ in $X$ from $u$ to $v$.
For $\by\in\Kreg_X$ one has $C_{X;u,v}(\by)\ge g_X(u,v)$.
\end{enumerate}
\end{lemma}

\begin{proof}
(i) If $\by\in\Kreg_X$, then $F_X>0$ on the compact segment
$\{s\by:0\le s\le1\}$, hence on a neighbourhood of it, and every $\by'$ close
to $\by$ has its segment in that neighbourhood.  This is relative openness.

The function $\log F_X(\by)=\log\ZZ_X(i\by)$ is analytic near $0$, and its
Taylor expansion is the cumulant expansion
$\log\ZZ_X(0)+\sum_{n\ge1}\frac{i^n}{n!}\kappa_n(\by\cdot\sigma,\dots,\by\cdot\sigma)$
at zero field.  Odd cumulants vanish by spin-flip symmetry.  Writing $u_{2k}$
for the Ursell functions,
\[
 -\log F_X(\by)=-\log\ZZ_X(0)+\sum_{k\ge1}\frac{1}{(2k)!}
   \sum_{v_1,\dots,v_{2k}}y_{v_1}\cdots y_{v_{2k}}\,
   (-1)^{k-1}u_{2k}(\sigma_{v_1},\dots,\sigma_{v_{2k}}),
\]
and $(-1)^{k-1}u_{2k}\ge0$ by Theorem~\ref{thm:cjn}.  Hence $c_\alpha\ge0$ for
$\alpha\ne0$.

Let $\by\in\Kreg_X$.  By relative openness there is $\epsilon>0$ with
$\by''=\by+\epsilon\ones\in\Kreg_X$; the direction $\by''$ is nonzero and
$\tz_X(\by'')>1$.  By Corollary~\ref{cor:real-zeros} the zeros of the entire
function $s\mapsto F_X(s\by'')=\ZZ_X(is\by'')$ are real, so those nearest to
$0$ are $\pm\tz_X(\by'')$, and $\log F_X(s\by'')$ is analytic on
$\abs s<\tz_X(\by'')$.  Its Taylor series in $s$ converges at $s=1$.  Its
coefficient of $s^n$ is $-\sum_{\abs\alpha=n}c_\alpha(\by'')^\alpha$ for
$n\ge1$, and all these terms have the same sign, so
$\sum_{\alpha\ne0}c_\alpha(\by'')^\alpha<\infty$.  Therefore
$S(\mathbf w)=\sum_{\alpha\ne0}c_\alpha\mathbf w^\alpha$ converges absolutely
on the closed polydisc $\abs{w_v}\le y''_v$ and is analytic on its interior
$P$.  The functions $\ZZ_X(0)e^{-S(\mathbf w)}$ and $F_X(\mathbf w)$ are
analytic on the connected set $P$ and agree near $0$, so they agree on $P$.
This proves (i), with $P$ containing $\by$.

(ii) On $P$, every partial derivative of $-\log F_X$ of positive order is a
power series with nonnegative coefficients, so it is nonnegative at real
points of $P\cap[0,\infty)^V$.  If $\by\le\by'$ are in $\Kreg_X$, apply (i) to
$\by'$; the resulting polydisc contains both points, and a power series with
nonnegative coefficients is nondecreasing on $[0,\infty)^V$.

(iii) At zero field $u_2(\sigma_u,\sigma_v)=g_X(u,v)$, so the first assertion
is the case $k=1$ of Theorem~\ref{thm:cjn}.  Lowering every coupling outside
$P$ to $0$ leaves a path together with isolated vertices, and summing the
spins of a path one by one with $e^{J\sigma\sigma'}=\cosh J(1+\sigma\sigma'\tanh J)$
gives the two-point function $\prod_{e\in P}\tanh J_e$.  Finally
$C_{X;u,v}(0)=g_X(u,v)$, and $C_{X;u,v}$ is nondecreasing by (ii).
\end{proof}

\subsection{Strict monotonicity in one coupling}

\begin{lemma}[Edge sensitivity]\label{lem:edge-sensitivity}
Let $G$ be connected with $J_e>0$ for all $e$, and let $\lam$ have all
coordinates positive.  Then $\tz_G(\bJ,\lam)$ is real-analytic in $\bJ$ near
the given couplings and
\[
  \frac{\partial}{\partial J_f}\,\tz_G(\bJ,\lam)<0\qquad\text{for every edge } f.
\]
Consequently, if $G-f$ denotes the graph with the edge $f$ deleted, then
$\tz_{G-f}(\lam)>\tz_G(\lam)$; here $G-f$ may be disconnected.
\end{lemma}

The proof occupies the rest of this subsection.  By
Lemma~\ref{lem:setup-implicit}, the sign of $\partial_{J_f}\tz_G$ is that of
$(\partial_{J_f}F_G)(\tz_G\lam)$, which we compute from sums with pinned
spins.  For $\by\in\R^V$ and nonempty $S\subseteq V$ put
\[
  A_{G,S}(\by)=\sum_{\sigma:\ \sigma_x=+1\ (x\in S)}w_G(\sigma)e^{i\langle\by,\sigma\rangle},
  \qquad A_{G,x}=A_{G,\{x\}} .
\]

\begin{lemma}[Two-terminal identities]\label{lem:setup-two-terminal}
Let $G$ be a graph with couplings $J_e\ge0$, $\by\in\R^V$, and $x\ne w$
vertices.
\begin{enumerate}[label=\textup{(\roman*)}]
\item The sum over the configurations with $\sigma_x=-1$ equals
$\overline{A_{G,x}(\by)}$.  Consequently $F_G(\by)=2\re A_{G,x}(\by)$ and
$\partial_{y_x}F_G(\by)=-2\im A_{G,x}(\by)$.
\item For every edge $f\in E(x,w)$,
$(\partial_{J_f}F_G)(\by)=4\re A_{G,\{x,w\}}(\by)-F_G(\by)$.
\item Let $r^{(x)}_u=\sum_{e\in E(x,u)}J_e$ for $u\ne x$.  Then
$A_{G,x}(\by)=e^{iy_x}\ZZ_{G-x}(\mathbf r^{(x)}+i\by)$, and if
$A_{G,x}(\by)\ne0$,
\[
  A_{G,\{x,w\}}(\by)=\tfrac12A_{G,x}(\by)\bigl(1+\avg{\sigma_w}_{G-x,\mathbf r^{(x)}+i\by}\bigr).
\]
\end{enumerate}
\end{lemma}

\begin{proof}
(i) The global flip $\sigma\mapsto-\sigma$ preserves $w_G$ and conjugates
$e^{i\langle\by,\sigma\rangle}$.  Then $F_G=A_{G,x}+\overline{A_{G,x}}$ and
$\partial_{y_x}F_G=\sum_\sigma i\sigma_xw_G(\sigma)e^{i\langle\by,\sigma\rangle}
=i(A_{G,x}-\overline{A_{G,x}})$.
(ii) $(\partial_{J_f}F_G)(\by)=\sum_\sigma\sigma_x\sigma_ww_G(\sigma)
e^{i\langle\by,\sigma\rangle}$.  Writing $A=A_{G,x}(\by)$ and
$A_2=A_{G,\{x,w\}}(\by)$, the configurations with
$(\sigma_x,\sigma_w)=(+,+),(+,-),(-,-),(-,+)$ contribute $A_2$, $A-A_2$,
$\overline{A_2}$ and $\overline{A-A_2}$ by (i), so the sum is
$2\re(2A_2-A)=4\re A_2-F_G(\by)$.
(iii) If $\sigma_x=+1$, each edge $e\in E(x,u)$ contributes
$e^{J_e\sigma_u}$, so
$w_G(\sigma)e^{i\langle\by,\sigma\rangle}=e^{iy_x}w_{G-x}(\sigma')
\exp\bigl(\sum_{u\ne x}(r^{(x)}_u+iy_u)\sigma_u\bigr)$ with
$\sigma'=\sigma|_{V\setminus\{x\}}$.  Summing over $\sigma'$ gives the first
formula; summing only over $\sigma'_w=+1$ inserts the factor
$(1+\sigma_w)/2$, which gives the second.
\end{proof}

\begin{lemma}[Induced subgraphs]\label{lem:setup-induced}
Let $G$ be a graph with couplings $J_e\ge0$, $\by\in\Kreg_G$ and
$U\subseteq V$.  Then $\by|_{V\setminus U}\in\Kreg_{G-U}$.
\end{lemma}

\begin{proof}
Let $\by'$ agree with $\by$ off $U$ and vanish on $U$; then
$\by'\in\Kreg_G$ by Lemma~\ref{lem:direction}(i).  We may assume $\by'\ne0$.
Setting the couplings of all edges meeting $U$ to zero turns $G$ into
$(G-U)\sqcup\{\text{isolated vertices of }U\}$, and by Theorem~\ref{thm:cjn}
the first zero along $\by'$ does not decrease.  By
Lemma~\ref{lem:components}, and since $\by'$ vanishes on the isolated
vertices, this first zero is $\tz_{G-U}(\by|_{V\setminus U})$.  Hence
$\tz_{G-U}(\by|_{V\setminus U})\ge\tz_G(\by')>1$.
\end{proof}

\begin{lemma}[Strict vertex deletion]\label{lem:setup-vertex-deletion}
Let $G$ be connected with all $J_e>0$, let $\lam$ be a direction and $x\in V$
with $\lambda_x>0$ and $\lam|_{V\setminus\{x\}}\ne0$.  Then
$\tz_{G-x}(\lam)>\tz_G(\lam)$.
\end{lemma}

\begin{proof}
Let $\lam^0$ agree with $\lam$ except that $\lambda^0_x=0$.  It is a
direction, $\lam^0\le\lam$ and $\lam^0\ne\lam$, so
$\tz_G(\lam^0)>\tz_G(\lam)$ by Lemma~\ref{lem:direction}(ii).  Setting the
couplings of the edges at $x$ to zero does not decrease the first zero
(Theorem~\ref{thm:cjn}), and the resulting graph is $(G-x)\sqcup\{x\}$ with
no weight at $x$; by Lemma~\ref{lem:components} its first zero along
$\lam^0$ is $\tz_{G-x}(\lam)$.  Hence
$\tz_{G-x}(\lam)\ge\tz_G(\lam^0)>\tz_G(\lam)$.
\end{proof}

The next identity concerns a product of two partition functions with real
fields of opposite signs.

\begin{lemma}[Opposite real fields]\label{lem:setup-reverse-fields}
Let $X$ be a graph with couplings $J_e\ge0$ and let $\mathbf r\in[0,\infty)^{V(X)}$.
There are numbers $c_{\mathbf r}(U)\ge0$, $U\subseteq V(X)$, with
$c_{\mathbf r}(\varnothing)=1$, such that for all $\mathbf z\in\C^{V(X)}$
\begin{equation}\label{eq:setup-reverse-fields}
  \ZZ_X(\mathbf z+\mathbf r)\,\ZZ_X(\mathbf z-\mathbf r)
  =\sum_{U\subseteq V(X)}c_{\mathbf r}(U)\,\ZZ_{X-U}(\mathbf z)^2 .
\end{equation}
\end{lemma}

\begin{proof}
Write the left side as a sum over pairs $(\sigma,\tau)$ of configurations and
put $p=(\sigma+\tau)/2$, $q=(\sigma-\tau)/2$.  This is a bijection onto the
pairs $(p,q)\in\{-1,0,1\}^V\times\{-1,0,1\}^V$ with $\abs{p_v}+\abs{q_v}=1$
for every $v$, and
$\sigma_u\sigma_v+\tau_u\tau_v=2(p_up_v+q_uq_v)$,
$\sigma_v+\tau_v=2p_v$, $\sigma_v-\tau_v=2q_v$.  So the left side is
\[
  \sum_{(p,q)}\ \prod_{e=uv}e^{2J_ep_up_v}e^{2J_eq_uq_v}\
  \prod_ve^{2z_vp_v}e^{2r_vq_v}.
\]
Expand $e^{2J_eq_uq_v}=\sum_{n_e\ge0}(2J_e)^{n_e}(q_uq_v)^{n_e}/n_e!$ and
$e^{2r_vq_v}=\sum_{k_v\ge0}(2r_v)^{k_v}q_v^{k_v}/k_v!$ (with $0^0=1$); all
sums are finite sums of absolutely convergent series and may be rearranged.
The term indexed by $(p,q,\mathbf n,\mathbf k)$ contains the factor
$\prod_vq_v^{d_v}$ with $d_v=k_v+\sum_{e\ni v}n_e$, so it vanishes unless
$q_v=\pm1$, hence $p_v=0$, at every $v$ with $d_v>0$.

For $(\mathbf n,\mathbf k)$ let $\Gamma$ be the graph on $V$ with the edges
$e$ such that $n_e>0$, and let $U=U(\mathbf n,\mathbf k)$ be the union of the
vertex sets of those components of $\Gamma$ that contain a vertex $v$ with
$k_v>0$.  Every $v\in U$ has $d_v>0$, every edge with $n_e>0$ meeting $U$ lies
inside $U$, and $k_v=0$ off $U$.  Conversely, a pair $(\mathbf n,\mathbf k)$
has $U(\mathbf n,\mathbf k)=U$ exactly when: $\mathbf k$ vanishes off $U$;
$n_e=0$ for the edges between $U$ and $W=V\setminus U$; the restriction of
$(\mathbf n,\mathbf k)$ to $U$ has the property that every component of its
graph $\Gamma[U]$ contains a vertex with $k_v>0$ (call this property
$(\ast)$); and $\mathbf n$ is arbitrary on the edges inside $W$.

Fix $U$.  On $U$ we have $p=0$, so the factors $e^{2J_ep_up_v}$ and
$e^{2z_vp_v}$ equal $1$ there, and so do all factors of the edges between $U$
and $W$.  The sum over $q|_U\in\{\pm1\}^U$ of $\prod_{v\in U}q_v^{d_v}$ is
$2^{\abs U}$ if all $d_v$ ($v\in U$) are even and $0$ otherwise.  The
remaining sum over $(p,q)$ on $W$ and over $\mathbf n$ on the edges inside $W$
resums to
$\sum_{(p,q)\text{ on }W}\prod_{e\subseteq W}e^{2J_e(p_up_v+q_uq_v)}
\prod_{v\in W}e^{2z_vp_v}$, which by the same bijection with
$\mathbf r=0$ equals $\ZZ_{X-U}(\mathbf z)^2$.  Hence
\eqref{eq:setup-reverse-fields} holds with
\[
  c_{\mathbf r}(U)=2^{\abs U}\sum\ \prod_{e\subseteq U}\frac{(2J_e)^{n_e}}{n_e!}
  \prod_{v\in U}\frac{(2r_v)^{k_v}}{k_v!},
\]
the sum running over the $(\mathbf n,\mathbf k)$ on $U$ with property
$(\ast)$ and all $d_v$ even.  Clearly $c_{\mathbf r}(U)\ge0$, and
$c_{\mathbf r}(\varnothing)=1$.
\end{proof}

\begin{lemma}[Imaginary part of the magnetization with real fields]
\label{lem:setup-imag-part}
Let $X$ be a graph with couplings $J_e\ge0$, $\mathbf r\in[0,\infty)^{V(X)}$,
$\by\in\Kreg_X$ and $v\in V(X)$.  Then $\ZZ_X(\mathbf r+i\by)\ne0$ and
\[
  \im\avg{\sigma_v}_{X,\mathbf r+i\by}
  =\sum_{U\subseteq V(X)\setminus\{v\}}\mu(U)\,M_{X-U,v}(\by),\qquad
  \mu(U)=\frac{c_{\mathbf r}(U)\,F_{X-U}(\by)^2}{\abs{\ZZ_X(\mathbf r+i\by)}^2},
\]
where all $\mu(U)\ge0$, $\mu(\varnothing)>0$, and all $M_{X-U,v}(\by)\ge0$.
In particular
$\im\avg{\sigma_v}_{X,\mathbf r+i\by}\ge\mu(\varnothing)M_{X,v}(\by)\ge0$.
\end{lemma}

\begin{proof}
By Lemma~\ref{lem:setup-induced}, $\by|_{V(X)\setminus U}\in\Kreg_{X-U}$, so
$F_{X-U}(\by)>0$ for every $U$.  Since
$\ZZ_X(i\by-\mathbf r)=\ZZ_X(\mathbf r-i\by)=\overline{\ZZ_X(\mathbf r+i\by)}$,
\eqref{eq:setup-reverse-fields} at $\mathbf z=i\by$ reads
$\abs{\ZZ_X(\mathbf r+i\by)}^2=\sum_Uc_{\mathbf r}(U)F_{X-U}(\by)^2
\ge F_X(\by)^2>0$.  Next differentiate \eqref{eq:setup-reverse-fields} in
$z_v$ and put $\mathbf z=i\by$.  On the left, using
$(\partial_{h_v}\ZZ_X)(-\bh)=-(\partial_{h_v}\ZZ_X)(\bh)$ and real
coefficients, $(\partial_{h_v}\ZZ_X)(i\by-\mathbf r)
=-\overline{(\partial_{h_v}\ZZ_X)(\mathbf r+i\by)}$, so the derivative is
$\abs{\ZZ_X(\mathbf r+i\by)}^2\bigl(m-\overline m\bigr)
=2i\abs{\ZZ_X(\mathbf r+i\by)}^2\im m$ with
$m=\avg{\sigma_v}_{X,\mathbf r+i\by}$.  On the right, the terms with $v\in U$
do not depend on $z_v$, and for $v\notin U$,
$2\ZZ_{X-U}(i\by)(\partial_{h_v}\ZZ_{X-U})(i\by)=2iF_{X-U}(\by)^2M_{X-U,v}(\by)$
by \eqref{eq:setup-imag-mag}.  Dividing by
$2i\abs{\ZZ_X(\mathbf r+i\by)}^2$ gives the formula.

The weights are nonnegative by Lemma~\ref{lem:setup-reverse-fields}, and
$\mu(\varnothing)=F_X(\by)^2/\abs{\ZZ_X(\mathbf r+i\by)}^2>0$.  For the sign of
$M_{X-U,v}(\by)$ delete the edges of $X-U$ with zero coupling and let $C$ be
the component of the resulting graph that contains $v$; then
$M_{X-U,v}=M_{C,v}$, $\by|_C\in\Kreg_C$ by Lemma~\ref{lem:components}, and
$M_{C,v}(\by)\ge0$ by Lemma~\ref{lem:nonneg-expansion}.
\end{proof}

\begin{proof}[Proof of Lemma~\ref{lem:edge-sensitivity}]
Let $T=\tz_G(\bJ,\lam)$.  Real-analyticity in $\bJ$ is
Lemma~\ref{lem:setup-implicit} with $\lam$ fixed, which also gives
\[
  \frac{\partial\tz_G}{\partial J_f}
  =-\frac{(\partial_{J_f}F_G)(T\lam)}{D},\qquad
  D=\sum_k\lambda_k\,\partial_{y_k}F_G(T\lam)<0 .
\]
Write $A_k=A_{G,k}(T\lam)$.  By Lemma~\ref{lem:setup-two-terminal}(i),
$\re A_k=F_G(T\lam)/2=0$ and $\im A_k=-\partial_{y_k}F_G(T\lam)/2>0$
(Lemma~\ref{lem:simple-zero}), so
\begin{equation}\label{eq:setup-pinned-at-zero}
  A_k=i\abs{A_k}\ne0\quad(k\in V),\qquad D=-2\sum_k\lambda_k\abs{A_k}.
\end{equation}
Let $f\in E(x,w)$, $x\ne w$, and $m_w=\avg{\sigma_w}_{G-x,\mathbf r^{(x)}+iT\lam}$.
By Lemma~\ref{lem:setup-two-terminal}(ii)--(iii),
$(\partial_{J_f}F_G)(T\lam)=4\re\bigl(\tfrac12 i\abs{A_x}(1+m_w)\bigr)
=-2\abs{A_x}\im m_w$, and therefore
\begin{equation}\label{eq:setup-edge-derivative}
  -\frac{\partial\tz_G}{\partial J_f}
  =\frac{\abs{A_x}}{\sum_k\lambda_k\abs{A_k}}\;\im m_w .
\end{equation}
It remains to show $\im m_w>0$.  Put $X=G-x$.  Since $\lambda_x>0$ and
$\lambda_w>0$ (so that $\lam|_{V\setminus\{x\}}\ne0$),
Lemma~\ref{lem:setup-vertex-deletion} gives
$\tz_X(\lam)>T$, so $T\lam|_X\in\Kreg_X$.  Lemma~\ref{lem:setup-imag-part}
with $\mathbf r=\mathbf r^{(x)}$ gives $\im m_w\ge\mu(\varnothing)M_{X,w}(T\lam)$
with $\mu(\varnothing)>0$.  Let $C$ be the component of $X$ containing $w$;
then $M_{X,w}=M_{C,w}$ and $\tz_C(\lam|_C)\ge\tz_X(\lam)>T$
(Lemma~\ref{lem:components}).  By Lemma~\ref{lem:nonneg-expansion} and
\eqref{eq:setup-mag-series}, $M_{C,w}(T\lam)=\sum_ka_kT^{2k-1}\ge a_1T\ge
\lambda_wT>0$.  Hence $\partial\tz_G/\partial J_f<0$.

For the last statement let $\bJ^s$ agree with $\bJ$ except that $J^s_f=s$,
and $g(s)=\tz_G(\bJ^s,\lam)$ for $s\in[0,J_f]$.  For $s>0$ the graph is
connected with positive couplings, so $g$ is differentiable on $(0,J_f]$ with
$g'<0$.  Choose $s_0\in(0,J_f)$.  Theorem~\ref{thm:cjn} gives
$g(0)\ge g(s_0)$, and $g(s_0)>g(J_f)$.  Since a zero coupling is the same as
a deleted edge, $g(0)=\tz_{G-f}(\lam)$, and so
$\tz_{G-f}(\lam)>\tz_G(\lam)$.
\end{proof}

\begin{remark}[Where positivity of the direction is used]
\label{rem:setup-positivity}
For a given edge $f\in E(x,w)$ the proof uses only $\lambda_x>0$ and
$\lambda_w>0$: the first in Lemma~\ref{lem:setup-vertex-deletion}, which
places $T\lam$ strictly inside the first region of $G-x$, and the second in
the first-order term $a_1\ge\lambda_w$ that makes $M_{G-x,w}(T\lam)$ strictly
positive.  The derivative formula \eqref{eq:setup-edge-derivative} holds for
every direction, since its derivation uses only
Lemmas~\ref{lem:setup-implicit}, \ref{lem:simple-zero}
and~\ref{lem:setup-two-terminal}; and the weak inequality
$\partial\tz_G/\partial J_f\le0$ holds for every direction by
Theorem~\ref{thm:cjn}.
\end{remark}

\subsection{Covers}\label{sec:setup-covers}

Let $\cov\colon H\to G$ be an $m$-sheeted cover of a connected graph.  Fix a
spanning tree $\mathcal T$ of $G$.  The preimage of $\mathcal T$ is a disjoint
union of $m$ copies of $\mathcal T$, which we use to label the fibre over each
vertex by $\{1,\dots,m\}$.  (Fix a vertex $a$.  Since the edges at a vertex of
$H$ correspond bijectively to those at its image, the path in $\mathcal T$ from
$a$ to any vertex $b$ lifts uniquely to a path starting at a given vertex $x$
over $a$; let $x_b$ be its end.  The vertices $x_b$, $b\in V$, and the lifts of
the edges of $\mathcal T$ joining them form a copy of $\mathcal T$.  Lifting the
path backwards from a vertex over $b$ shows that every vertex over $b$ is $x_b$
for exactly one $x$, and the lift of an edge $bc$ of $\mathcal T$ at $x_b$ ends
at $x_c$; so these $m$ copies are disjoint and contain the whole preimage.)  Each edge $e\notin\mathcal T$, with a chosen
orientation, then determines a permutation $\tau_e\in S_m$: the lift of $e$
starting in sheet $j$ ends in sheet $\tau_e(j)$.  Conversely every family
$(\tau_e)_{e\notin\mathcal T}$ defines an $m$-sheeted cover.  The cover is
connected if and only if the group generated by the $\tau_e$, the
\emph{monodromy group}, is transitive, and it is trivial if and only if all
$\tau_e$ are the identity.  In particular a tree has only trivial covers.

\subsection{Pinned sums and phases}\label{sec:setup-pinned}

Let $G$ be a graph, $\lam$ a direction and $S\subseteq V$ nonempty.  The sum
with the spins of $S$ pinned to $+1$ is
\[
  P_{G,S}(t)=P_{G,S}(t;\lam)=A_{G,S}(t\lam)
  =\sum_{\sigma:\ \sigma_x=+1\ (x\in S)}w_G(\sigma)\,e^{it\langle\lam,\sigma\rangle},
  \qquad t\in\R,
\]
and $P_{G,v}=P_{G,\{v\}}$.  By Lemma~\ref{lem:setup-two-terminal}(i) and the
global flip, the sum with the spins of $S$ pinned to $-1$ is
$\overline{P_{G,S}(t)}$, $P_{G,S}(-t)=\overline{P_{G,S}(t)}$, and
$P_{G,S}(0)>0$.  Whenever $P_{G,S}$ has no zero on $\R$, we write
$\Psi_{G,S}$ for its continuous argument with $\Psi_{G,S}(0)=0$.

\begin{lemma}[Pinned phase]\label{lem:setup-pinned-phase}
Let $G$ be connected by positive edges, $\lam$ a direction and
$\varnothing\ne S\subseteq V$.
\begin{enumerate}[label=\textup{(\roman*)}]
\item $P_{G,S}(t)\ne0$ for all real $t$.  Its continuous argument
$\Psi_{G,S}$ with $\Psi_{G,S}(0)=0$ is real-analytic and odd, and
\[
  \Psi_{G,S}'(t)\ \ge\ \sum_{x\in S}\lambda_x,\qquad \Psi_{G,S}'(t)>0
  \qquad(t\in\R).
\]
We write $\psi_{G,v}=\Psi_{G,\{v\}}$ (or $\psi_{G,v}(t;\lam)$).
\item For $v\in V$, $F_G(t\lam)=2\abs{P_{G,v}(t)}\cos\psi_{G,v}(t)$.  The
positive zeros of $t\mapsto F_G(t\lam)$ are simple and are exactly the points
$t_1<t_2<\cdots$ with $\psi_{G,v}(t_k)=(k-\frac12)\pi$.  In particular
$\psi_{G,v}(\tz_G(\lam))=\pi/2$, $0\le\psi_{G,v}<\pi/2$ on $[0,\tz_G(\lam))$,
and $P_{G,v}(\tz_G(\lam))=i\abs{P_{G,v}(\tz_G(\lam))}$.
\item Whenever $F_G(t\lam)\ne0$,
$\avg{\sigma_v}_{G,it\lam}=i\tan\psi_{G,v}(t)$.  In particular
$M_{G,v}(t\lam)=\tan\psi_{G,v}(t)$ for $0\le t<\tz_G(\lam)$.
\item $P_{G,v}(t)=e^{it\lambda_v}\ZZ_{G-v}(\mathbf r^{(v)}+it\lam)$ with
$r^{(v)}_u=\sum_{e\in E(u,v)}J_e$.
\end{enumerate}
\end{lemma}

\begin{proof}
We may delete the edges with zero coupling.  Put $z_u(t)=e^{2it\lambda_u}$
and let $Q_S$ be the polynomial in $(z_u)_{u\notin S}$ obtained from
$\Xi_G$ by setting $z_x=0$ for $x\in S$.  By \eqref{eq:setup-activity}, the
sum with $S$ pinned to $-1$ is
$\overline{P_{G,S}(t)}=e^{-it\sum_u\lambda_u}Q_S(\mathbf z(t))$.

(i) By Lemma~\ref{lem:setup-boundary-activity}, $Q_S$ does not vanish when
all $z_u$ ($u\notin S$) lie in $\overline{\mathbb D}$; hence
$P_{G,S}(t)\ne0$, and $\Psi_{G,S}(t)=t\sum_u\lambda_u-\arg Q_S(\mathbf z(t))$
with the branch of the argument that vanishes at $t=0$.  It is
real-analytic, and odd because $P_{G,S}(-t)=\overline{P_{G,S}(t)}$.  For
$u\notin S$ write $Q_S=a_u+b_uz_u$ with $a_u,b_u$ independent of $z_u$.  When
the other variables lie on the unit circle, $a_u+b_u\omega\ne0$ for all
$\omega\in\overline{\mathbb D}$, so $\abs{b_u}<\abs{a_u}$, and for
$\abs{z_u}=1$ the number $\rho=b_uz_u/a_u$ satisfies $\abs\rho<1$, hence
$\re\bigl(b_uz_u/(a_u+b_uz_u)\bigr)=1-\re\bigl(1/(1+\rho)\bigr)<\tfrac12$.
Since
$\frac{d}{dt}\arg Q_S(\mathbf z(t))
=\im\sum_{u\notin S}2i\lambda_uz_u\partial_{z_u}Q_S/Q_S
=\sum_{u\notin S}2\lambda_u\re\bigl(b_uz_u/(a_u+b_uz_u)\bigr)$,
\[
  \Psi_{G,S}'(t)=\sum_{x\in S}\lambda_x
  +\sum_{u\notin S}\lambda_u\Bigl(1-2\re\frac{b_uz_u}{a_u+b_uz_u}\Bigr),
\]
where every bracket is positive.  This gives the lower bound, and
$\Psi_{G,S}'>0$ because some $\lambda_u>0$.

(ii) By Lemma~\ref{lem:setup-two-terminal}(i),
$F_G(t\lam)=2\re P_{G,v}(t)=2\abs{P_{G,v}(t)}\cos\psi_{G,v}(t)$.  Since
$\abs{P_{G,v}}>0$, the zeros for $t>0$ are the points where
$\psi_{G,v}(t)\in\frac\pi2+\pi\Z$; as $\psi_{G,v}$ is continuous, strictly
increasing and $\psi_{G,v}(0)=0$, the $k$-th of them is where
$\psi_{G,v}=(k-\frac12)\pi$.  At such a point the derivative of $F_G(t\lam)$
is $-2\abs{P_{G,v}}\psi_{G,v}'\sin\psi_{G,v}=\pm2\abs{P_{G,v}}\psi'_{G,v}\ne0$.
The remaining assertions are the case $k=1$.

(iii) By (i) of Lemma~\ref{lem:setup-two-terminal},
$\avg{\sigma_v}_{G,it\lam}=(P_{G,v}-\overline{P_{G,v}})/(P_{G,v}+\overline{P_{G,v}})
=i\tan\psi_{G,v}(t)$, and the second statement follows from
\eqref{eq:setup-imag-mag}.

(iv) This is Lemma~\ref{lem:setup-two-terminal}(iii).
\end{proof}

Part (ii) gives a second proof that the first zero of a graph connected by
positive edges is simple, and $\partial_{y_v}F_G(\tz_G(\lam)\lam)=
-2\abs{P_{G,v}(\tz_G(\lam))}<0$ recovers Lemma~\ref{lem:simple-zero}.  By (iii),
the phase $\psi_{G,v}=\arctan M_{G,v}(t\lam)$ is the angular form of the
imaginary magnetization before the first zero, and
Lemma~\ref{lem:nonneg-expansion} shows that $M_{G,v}(t\lam)=\tan\psi_{G,v}(t)$
has a power series in $t$ with nonnegative odd coefficients there.  The phase
itself need not: for a single edge $e$ and $\lam=\ones$,
$\psi_{G,v}(t)=t+\arctan(\tanh J_e\tan t)$, whose coefficient of $t^5$ is
$a(1-a^2)(2-3a^2)/15$ with $a=\tanh J_e$, negative for $a^2>2/3$.

\begin{lemma}[Phases of a pinned set]\label{lem:setup-fibre-phase}
Let $X$ be connected with all $J_e>0$, $\lam$ a direction on $X$, and
$S\subseteq V(X)$ with $s=\abs S\ge1$.  Then $\Psi_{X,S}(t)<s\pi/2$ for
$0\le t<\tz_X(\lam)$.  If $s\ge2$, then also
$\Psi_{X,S}(\tz_X(\lam))<s\pi/2$.
\end{lemma}

\begin{proof}
For real $t$ and $u\in\C$ let
\[
  Q_t(u)=\sum_\sigma w_X(\sigma)e^{it\langle\lam,\sigma\rangle}u^{n_S(\sigma)},
  \qquad n_S(\sigma)=\#\{x\in S:\sigma_x=+1\}.
\]
By \eqref{eq:setup-activity}, $Q_t(u)=e^{-it\sum_y\lambda_y}\Xi_X(\mathbf z)$
with $z_y=e^{2it\lambda_y}$ for $y\notin S$ and $z_x=ue^{2it\lambda_x}$ for
$x\in S$.  It is a polynomial of degree $s$ in $u$ with leading coefficient
$P_{X,S}(t)\ne0$, constant coefficient $\overline{P_{X,S}(t)}$, and
$Q_t(1)=F_X(t\lam)$.  All its roots lie on the unit circle: for
$\abs u<1$ this is Lemma~\ref{lem:setup-boundary-activity}, and for
$\abs u>1$ the same lemma applies to the right side of \eqref{eq:setup-flip}.
Let $u_1,\dots,u_s$ be the roots.  By Vieta's formula,
\[
  \prod_ju_j=(-1)^s\,\overline{P_{X,S}(t)}/P_{X,S}(t)=e^{i(s\pi-2\Psi_{X,S}(t))}.
\]
For $0\le t<\tz_X(\lam)$ no root equals $1$; let $\alpha_j(t)\in(0,2\pi)$ be
the argument of $u_j$.  Since the roots depend continuously on $t$ as a
multiset, $\alpha(t)=\sum_j\alpha_j(t)$ is continuous on $[0,\tz_X(\lam))$.
At $t=0$ the coefficients are real, so the nonreal roots come in conjugate
pairs with arguments adding up to $2\pi$, and the real roots equal $-1$;
hence $\alpha(0)=s\pi$.  As $\alpha(t)-s\pi+2\Psi_{X,S}(t)\in2\pi\Z$ is
continuous and vanishes at $t=0$,
\[
  \sum_{j=1}^s\alpha_j(t)=s\pi-2\Psi_{X,S}(t)\qquad(0\le t<\tz_X(\lam)),
\]
and the left side is positive.  This proves the first claim, and by
continuity $\Psi_{X,S}(\tz_X(\lam))\le s\pi/2$.

Suppose $s\ge2$ and $\Psi_{X,S}(T)=s\pi/2$ with $T=\tz_X(\lam)$.  Then
$\sum_j\alpha_j(t)\to0$ as $t\uparrow T$, so every $\alpha_j(t)\to0$, and by
continuity of the roots $u=1$ is a root of $Q_T$ of multiplicity $s\ge2$.
But, with $\boldsymbol\zeta=(e^{2iT\lambda_y})_y$,
$Q_T'(1)=e^{-iT\sum_y\lambda_y}\sum_{x\in S}\zeta_x\partial_{z_x}\Xi_X(\boldsymbol\zeta)$,
and since $\Xi_X(\boldsymbol\zeta)=0$ the summands are nonzero positive
multiples of one another by Lemma~\ref{lem:setup-torus}; so $Q_T'(1)\ne0$,
a contradiction.
\end{proof}

For $s=1$ the bound at $\tz_X(\lam)$ is an equality by
Lemma~\ref{lem:setup-pinned-phase}(ii).

We now pin a whole fibre of a cover.  Let $\cov\colon H\to G$ be a cover of a
connected graph and $G'\subseteq G$ an induced subgraph.  We say that the
cover is \emph{trivial over $G'$} if for every connected component $C$ of
$G'$ the preimage $\cov^{-1}(C)$ (the subgraph of $H$ induced on the lifts of
the vertices of $C$) is a disjoint union of subgraphs each of which $\cov$
maps isomorphically onto $C$.  For an $m$-sheeted cover this is the same as
saying that $\cov^{-1}(G')$ is a disjoint union of $m$ subgraphs each mapped
isomorphically onto $G'$.  Since a cover of a tree is trivial
(Section~\ref{sec:setup-covers}), every cover is trivial over every induced
forest.

\begin{lemma}[Pinning a fibre]\label{lem:setup-pinned-cover}
Let $\cov\colon H\to G$ be an $m$-sheeted cover of a connected graph, with
pulled-back couplings and direction $\cov^*\lam$, let $v\in V(G)$ and
$S=\cov^{-1}(v)$, and suppose the cover is trivial over $G-v$.  Then
\[
  P_{H,S}(t;\cov^*\lam)=P_{G,v}(t;\lam)^m\qquad(t\in\R).
\]
If $G$ is connected by positive edges, then $P_{H,S}$ has no zero on $\R$
and $\Psi_{H,S}=m\,\psi_{G,v}$.
\end{lemma}

\begin{proof}
No edge of $H$ joins two vertices of $S$, since it would map to a loop.  Let
$x\in V(H)\setminus S$ lie over $u$.  The edges at $x$ correspond bijectively
to the edges at $u$, and an edge at $x$ ends in $S$ exactly when its image
ends at $v$; so pinning $S$ to $+1$ puts the real field
$r^{(v)}_u=\sum_{e\in E(u,v)}J_e$ at $x$, as in
Lemma~\ref{lem:setup-two-terminal}(iii).  The other edges at $x$ belong to
$H-S=\cov^{-1}(G-v)$, which is a disjoint union of $m$ copies of $G-v$
carrying the same couplings, fields and directions.  Hence
\[
  P_{H,S}(t)=\prod_{x\in S}e^{it\lambda_v}\cdot
  \ZZ_{G-v}(\mathbf r^{(v)}+it\lam)^m=P_{G,v}(t)^m
\]
by Lemma~\ref{lem:setup-pinned-phase}(iv) (which, as an identity, holds for
every graph).  If $G$ is connected by positive edges, $P_{G,v}$ does not
vanish, and the continuous arguments of both sides vanishing at $0$ agree.
\end{proof}

\begin{proposition}[Covers that are trivial off one vertex]
\label{prop:setup-off-vertex}
Let $G$ be connected with $\bJ\in(0,\infty)^E$, $\lam$ a direction,
$\cov\colon H\to G$ a finite cover and $v\in V(G)$ such that the cover is
trivial over $G-v$.  Then $\tz_H(\cov^*\lam)\le\tz_G(\lam)$, with equality
only if the cover is trivial.  In particular this holds for every cover of a
graph $G$ such that $G-v$ is a forest for some $v$.
\end{proposition}

\begin{proof}
If $V(G)=\{v\}$ the graph has no edges and every cover is trivial; so let
$\abs{V(G)}\ge2$, and put $S=\cov^{-1}(v)$.  Let $H'$ be a component of $H$; it is an $m'$-sheeted cover
of $G$ (Lemma~\ref{lem:components}).  It is trivial over $G-v$: for a
component $C$ of $G-v$, $\cov^{-1}(C)\cap H'$ is a union of some of the
copies of $C$ in $\cov^{-1}(C)$, because each copy is connected.  Let
$S'=S\cap V(H')$, so $\abs{S'}=m'$.  By Lemma~\ref{lem:setup-pinned-cover} and
Lemma~\ref{lem:setup-pinned-phase}(ii),
$\Psi_{H',S'}(\tz_G(\lam))=m'\psi_{G,v}(\tz_G(\lam))=m'\pi/2$.  By
Lemma~\ref{lem:setup-fibre-phase}, applied to the connected graph $X=H'$ with
$s=m'$, this is impossible if $\tz_G(\lam)<\tz_{H'}(\cov^*\lam)$, and, when
$m'\ge2$, also if $\tz_G(\lam)=\tz_{H'}(\cov^*\lam)$.  Hence
$\tz_{H'}\le\tz_G$, strictly when $m'\ge2$; when $m'=1$, $\cov$ maps $H'$
isomorphically onto $G$ and $\tz_{H'}=\tz_G$.  By Lemma~\ref{lem:components},
$\tz_H(\cov^*\lam)$ is the minimum of $\tz_{H'}(\cov^*\lam)$ over the
components, so $\tz_H\le\tz_G$, with equality only if every component has one
sheet, that is, if the cover is trivial.  The last sentence follows from the
remark preceding Lemma~\ref{lem:setup-pinned-cover}.
\end{proof}

\providecommand{\bsrK}{\mathbf K}%
\providecommand{\bsreta}{\boldsymbol\eta}%

\section{Pendant branches and two-terminal substitution}\label{sec:base}

This section provides two tools that replace a base graph by a smaller
\emph{core} without losing the comparison of first zeros.  The first
(Section~\ref{sec:base-pendant}) removes the twisting of a cover along a
branch that is attached to the rest of the graph at a single vertex: such a
twist can be traded for additional ferromagnetic edges, which only move the
first zero toward the origin.  The second (Section~\ref{sec:base-substitution})
sums out the internal spins of paths, trees and other parts attached at one or
two vertices, and records their effect as an effective coupling and two
nonnegative effective angles.

Throughout, graphs are as in Section~\ref{sec:setup-conventions}: finite,
without loops, possibly with multiple edges.  For a subgraph $S$ of $G$ and a
cover $\cov\colon H\to G$ we write $\cov^{-1}(S)$ for the subgraph of $H$
formed by the vertices over $V(S)$ and the edges over $E(S)$.

\begin{lemma}[Restriction to subgraphs]\label{lem:base-restriction}
Let $\cov\colon H\to G$ be a finite cover and $S$ a subgraph of $G$.  Then
$\cov$ restricts to a cover $\cov^{-1}(S)\to S$.  If $S$ is connected and
$\cov^{-1}(S)\to S$ is trivial, then $\cov^{-1}(S)$ is the disjoint union of
subgraphs, the \emph{copies of $S$}, each mapped isomorphically onto $S$, and
every vertex over $V(S)$ lies in exactly one copy.  If $H\to G$ is trivial and
$S$ is connected, then $\cov^{-1}(S)\to S$ is trivial.  Every cover of a tree
is trivial.
\end{lemma}

\begin{proof}
For a vertex $x$ of $H$ over $w\in V(S)$, the edges of $\cov^{-1}(S)$ at $x$
are the lifts at $x$ of the edges of $S$ at $w$, and $\cov$ maps them
bijectively onto the edges of $S$ at $w$.  This is the first claim.  If the
restricted cover is trivial, its components are the copies, and they partition
the vertex set of $\cov^{-1}(S)$.  If $H$ is a disjoint union of copies of $G$,
each copy of $G$ contains a copy of $S$, and these copies are the components of
$\cov^{-1}(S)$.  The last statement is in Section~\ref{sec:setup-covers}.
\end{proof}

\subsection{Pendant branches}\label{sec:base-pendant}

\subsubsection{Split presentations}

Let $G$ be a connected graph and $\cov\colon H\to G$ an $M$-sheeted cover.
Let $B$ be a connected subgraph of $G$ and $x\in V(B)$.  Let $E_R$ be a set of
edges of $B$ at $x$ and $E_L$ the set of the other edges of $B$ at $x$.  The
\emph{split graph} $D=D(B,x,E_R)$ is obtained from $B$ by replacing $x$ by two
new vertices $x_L$ and $x_R$, the edges of $E_L$ being attached to $x_L$ and
those of $E_R$ to $x_R$; all other incidences are kept.  Identifying $x_L$ with
$x_R$ gives back $B$.  The vertices of $D$ other than $x_L,x_R$ are called
\emph{inner}; they are the vertices of $B$ other than $x$.

\begin{definition}[Split presentation]\label{def:base-split}
We say that the restriction of $\cov$ to $B$ is \emph{split at $x$} if there
are a set $E_R$ as above, a permutation $\tau$ of $\{1,\dots,M\}$, and a
labelling $\ell\colon\cov^{-1}(V(B))\to\{1,\dots,M\}$ that is bijective on
every fibre, such that
\begin{enumerate}[label=\textup{(\roman*)}]
\item every lift of an edge of $B$ not in $E_R$ joins two vertices with the
same label, and
\item for every $e\in E_R$, with other endpoint $y\ne x$, and every $i$, the
lift of $e$ at the vertex over $y$ with label $i$ ends at the vertex over $x$
with label $\tau(i)$.
\end{enumerate}
\end{definition}

For $w\in V(B)$ and $i\in\{1,\dots,M\}$ let $w^{(i)}$ be the vertex over $w$
with label $i$.  Let $D^{(i)}$ be the subgraph of $\cov^{-1}(B)$ formed by the
vertices $w^{(i)}$ ($w$ inner), the vertices $x^{(i)}$ and $x^{(\tau(i))}$, and
the lifts of the edges of $B$ that start at the vertices $w^{(i)}$, $w$ inner,
together with the lifts of the edges of $E_L$ at $x^{(i)}$.  By (i) and (ii),
$D^{(i)}$ is a copy of $D$, in which $x^{(i)}$ plays the role of $x_L$ and
$x^{(\tau(i))}$ that of $x_R$ (if $\tau(i)=i$ the two terminals are identified
and $D^{(i)}$ is a copy of $B$).  Every edge of $\cov^{-1}(B)$ lies in exactly
one $D^{(i)}$.  Thus $\cov^{-1}(B)$ is obtained from $M$ copies of $D$ by
identifying the terminal $x_R$ of the $i$-th copy with the terminal $x_L$ of
the $\tau(i)$-th copy.  This is the form of the covers studied in
Proposition~\ref{prop:base-trace} below.

\begin{lemma}[A single twisted edge]\label{lem:base-split-edge}
Let $B$ be a connected subgraph of $G$, $x\in V(B)$, and $f$ an edge of $B$ at
$x$ such that $B-f$ (the edge $f$ deleted, all vertices kept) is connected.  If
the restriction of $\cov$ to $B-f$ is trivial, then the restriction of $\cov$ to
$B$ is split at $x$ with $E_R=\{f\}$, and the split graph $D(B,x,\{f\})$ is
connected.  This applies in particular if $B-f$ is a tree.
\end{lemma}

\begin{proof}
By Lemma~\ref{lem:base-restriction}, $\cov^{-1}(B-f)$ is a disjoint union of
$M$ copies of $B-f$, and every vertex over $V(B)=V(B-f)$ lies in exactly one
of them.  Numbering the copies gives a labelling satisfying (i).  Let $y$ be
the other endpoint of $f$.  The lifts of $f$ join the fibre over $y$
bijectively to the fibre over $x$; define $\tau(i)$ as the label of the end over
$x$ of the lift starting at $y^{(i)}$.  This is (ii).  The split graph is
$B-f$ with a new vertex $x_R$ joined to $y$ by $f$; it is connected because
$B-f$ is.  The last sentence follows from Lemma~\ref{lem:base-restriction}.
\end{proof}

\subsubsection{The transfer matrix of a split vertex}

\begin{lemma}[Transfer matrix]\label{lem:base-transfer}
Let $D$ be a connected graph with couplings $J_e\in(0,\infty)$, let $u\ne v$ be
two vertices and $I=V(D)\setminus\{u,v\}$.  For $\by\in\R^I$ and
$s,r\in\{\pm1\}$ put
\[
  T_{sr}(\by)=\sum_{\sigma:\ \sigma_u=s,\ \sigma_v=r}
  w_D(\sigma)\,e^{i\sum_{w\in I}y_w\sigma_w}.
\]
Then $T_{-s,-r}(\by)=\overline{T_{s,r}(\by)}$ and
$\abs{T_{+-}(\by)}<\abs{T_{++}(\by)}$.  In particular $T_{++}(\by)\ne0$, and
the matrix $(T_{sr})$ has determinant $\abs{T_{++}}^2-\abs{T_{+-}}^2>0$.
\end{lemma}

\begin{proof}
Since $w_D(-\sigma)=w_D(\sigma)$, replacing $\sigma$ by $-\sigma$ in the sum
defining $T_{-s,-r}$ gives the complex conjugate of the sum defining $T_{s,r}$.

For the inequality we use the activity polynomial $\Xi_D$ of
Section~\ref{sec:setup-conventions}.  Put $\zeta_w=e^{2iy_w}$ for $w\in I$, and
evaluate $\Xi_D$ at $z_u=0$, $z_v=\omega$ and $z_w=\zeta_w$ ($w\in I$).  Only
sets $S$ with $u\notin S$ contribute, and the result is $a+b\omega$ with
\[
  a=\sum_{S\subseteq I}w_D(\sigma^S)\prod_{w\in S}\zeta_w,\qquad
  b=\sum_{S\subseteq I}w_D(\sigma^{S\cup\{v\}})\prod_{w\in S}\zeta_w .
\]
For $w\in I$ we have $e^{iy_w\sigma_w}=e^{-iy_w}\zeta_w$ if $\sigma_w=+1$ and
$e^{-iy_w}$ if $\sigma_w=-1$.  Hence
$T_{--}(\by)=e^{-i\sum_{w\in I}y_w}a$ and $T_{-+}(\by)=e^{-i\sum_{w\in I}y_w}b$.
For $\abs\omega\le1$ the point of evaluation lies in
$\overline{\mathbb D}^{V(D)}$ and its $u$-coordinate lies in $\mathbb D$; since
$D$ is connected with positive couplings, Lemma~\ref{lem:setup-boundary-activity}
gives $a+b\omega\ne0$.  If $b=0$ this says $a\ne0$, so $\abs b<\abs a$; if
$b\ne0$ and $\abs b\ge\abs a$, then $\omega=-a/b$ would be a zero with
$\abs\omega\le1$.  Thus $\abs{T_{-+}}<\abs{T_{--}}$, and taking complex
conjugates, $\abs{T_{+-}}<\abs{T_{++}}$.  The determinant is
$T_{++}T_{--}-T_{+-}T_{-+}=\abs{T_{++}}^2-\abs{T_{+-}}^2$.
\end{proof}

If $D$ is not connected the inequality can fail, but then the transfer matrix
factorizes.  If $B$ is connected and $D=D(B,x,E_R)$ is not connected, every
vertex of $D$ is joined to $x_L$ or to $x_R$ (follow a path in $B$ to $x$ and
look at its last edge), so $D$ has exactly two components $D_L\ni x_L$ and
$D_R\ni x_R$, and the analogous sums satisfy
\begin{equation}\label{eq:base-factor}
  T_{sr}=a_s\,b_r ,
\end{equation}
where $a_s$ is the sum over the configurations of $D_L$ with $\sigma_{x_L}=s$
and $b_r$ that over $D_R$ with $\sigma_{x_R}=r$.

\subsubsection{Covers split at one vertex: the trace comparison}

Before the general comparison we treat the case in which the whole graph is a
single branch.  Let $G$ be connected with couplings in $(0,\infty)$, let
$x\in V(G)$, let $E_R$ be a set of edges at $x$, and suppose that
$D=D(G,x,E_R)$ is connected.  For $m\ge1$ let $G_m$ be the graph obtained from
copies $D^{(1)},\dots,D^{(m)}$ of $D$ by identifying the terminal $x_R$ of
$D^{(i)}$ with the terminal $x_L$ of $D^{(i+1)}$, indices modulo $m$.  The
natural map $G_m\to G$ is a connected $m$-sheeted cover, and $G_1=G$.  By the
discussion after Definition~\ref{def:base-split}, a cover whose restriction to
$G$ (that is, $B=G$) is split at $x$ with permutation $\tau$ is the disjoint
union of the graphs $G_m$, one for each cycle of $\tau$ of length $m$.

\begin{proposition}[Trace comparison]\label{prop:base-trace}
In this situation let $T_{sr}(t)$ be the sums of Lemma~\ref{lem:base-transfer}
for $D$, $u=x_L$, $v=x_R$ and $y_w=t$ for all inner $w$, and put
\[
  \Delta(t)=\abs{T_{++}(t)}^2-\abs{T_{+-}(t)}^2>0,\qquad
  c(t)=\frac{\ZZ_G(it\ones)}{2\sqrt{\Delta(t)}}\qquad(t\in\R).
\]
Then $\ZZ_{G_m}(it\ones)=2\Delta(t)^{m/2}\,\mathrm T_m(c(t))$, where
$\mathrm T_m$ is the Chebyshev polynomial of the first kind, $c$ is continuous
with $c(0)>1$ and $c(\tz_G)=0$, and
\[
  \tz_{G_m}=\min\Bigl\{t\in[0,\tz_G]:\ c(t)=\cos\frac{\pi}{2m}\Bigr\}.
\]
The sequence $(\tz_{G_m})_{m\ge1}$ is strictly decreasing.  Consequently, if
$H\to G$ is a cover whose restriction to $G$ is split at $x$ with permutation
$\tau$ and the split graph is connected, then $\tz_H=\tz_{G_\ell}$, where
$\ell$ is the largest length of a cycle of $\tau$; in particular
$\tz_H<\tz_G$ unless $\tau$ is the identity.
\end{proposition}

\begin{proof}
Let $\tilde T_{sr}(t)=e^{its/2}T_{sr}(t)e^{itr/2}$; this puts half of the field
of $x$ on each terminal.  In $G_m$ the vertex $x_R^{(i)}=x_L^{(i+1)}$ receives
one half from $D^{(i)}$ and one half from $D^{(i+1)}$, so summing first over
the inner spins and then over the spins $s_1,\dots,s_m$ of the identified
vertices,
\[
  \ZZ_{G_m}(it\ones)=\sum_{s_1,\dots,s_m}\prod_{i=1}^m\tilde T_{s_is_{i+1}}(t)
  =\operatorname{tr}\bigl(\tilde T(t)^m\bigr).
\]
For real $t$, Lemma~\ref{lem:base-transfer} gives
$\tilde T_{--}=\overline{\tilde T_{++}}$ and $\tilde T_{-+}=\overline{\tilde T_{+-}}$,
so $\det\tilde T=\abs{T_{++}}^2-\abs{T_{+-}}^2=\Delta>0$ and
$\operatorname{tr}\tilde T=2\re\tilde T_{++}=\ZZ_G(it\ones)$ is real.  Let
$\mu_\pm$ be the eigenvalues of $\tilde T$, counted with multiplicity, and
$\nu_\pm=\mu_\pm/\sqrt\Delta$.  Then $\nu_+\nu_-=1$ and
$\nu_++\nu_-=2c$.  Writing $\nu_+=e^{i\theta}$ with $\theta\in\C$, we have
$\nu_-=e^{-i\theta}$, $c=\cos\theta$ and
$\operatorname{tr}(\tilde T^m)=\mu_+^m+\mu_-^m=\Delta^{m/2}\cdot2\cos(m\theta)
=2\Delta^{m/2}\mathrm T_m(c)$.

The function $c$ is real and continuous since $\Delta>0$ is continuous.  At
$t=0$ the numbers $A=T_{++}(0)$ and $B=T_{+-}(0)$ are positive and $A>B$, so
$c(0)=A/\sqrt{A^2-B^2}>1$.  Moreover $c(t)$ has the sign of $\ZZ_G(it\ones)$,
so $c>0$ on $[0,\tz_G)$ and $c(\tz_G)=0$.  The zeros of $\mathrm T_m$ are
$\cos((2k-1)\pi/(2m))$, $k=1,\dots,m$; they lie in $(-1,1)$ and the largest is
$\ell_m=\cos(\pi/(2m))$.  Since $\Delta>0$, $\ZZ_{G_m}(it\ones)=0$ exactly
when $c(t)$ is one of these zeros.  As $c$ starts above $1$ and is continuous,
it cannot reach a smaller zero before reaching $\ell_m$, and it reaches $\ell_m$
in $(0,\tz_G]$ because $c(\tz_G)=0\le\ell_m$.  This gives the formula for
$\tz_{G_m}$.  For $m\ge1$ we have $\ell_{m+1}>\ell_m$, $c(0)>\ell_{m+1}$ and
$c(\tz_{G_m})=\ell_m<\ell_{m+1}$; by the intermediate value theorem $c$ takes
the value $\ell_{m+1}$ in $(0,\tz_{G_m})$, so $\tz_{G_{m+1}}<\tz_{G_m}$.

For the last statement, the components of $H$ are the graphs $G_m$ for the
cycles of $\tau$, and Lemma~\ref{lem:components} gives $\tz_H=\min_m\tz_{G_m}$
over the occurring lengths, which is $\tz_{G_\ell}$.
\end{proof}

\subsubsection{The comparison for one branch}

\begin{lemma}[One pendant branch]\label{lem:base-one-branch}
Let $G$ be a connected graph with couplings $\bJ\in(0,\infty)^E$, written as
the union of two connected subgraphs $G_0$ and $B$ that share exactly one
vertex $x$, every edge of $G$ belonging to exactly one of them.  Let
$\cov\colon H\to G$ be a finite cover whose restriction to $B$ is split at $x$.
Let $\bar H\to G$ be the cover obtained from $\cov^{-1}(G_0)$ by attaching a
copy of $B$, by its vertex $x$, at every vertex of $H$ over $x$.  Then, in the
common field,
\[
  \tz_H\le\tz_{\bar H}.
\]
If moreover the restriction $\cov^{-1}(G_0)\to G_0$ is trivial and $H\to G$ is
nontrivial, then $\tz_H<\tz_G$.
\end{lemma}

The cover $\bar H$ depends only on $\cov^{-1}(G_0)$; when
$\cov^{-1}(G_0)\to G_0$ is trivial, $\bar H$ is a disjoint union of copies of
$G$ and $\tz_{\bar H}=\tz_G$.  No relation between $\tz_{\bar H}$ and $\tz_G$ is
asserted in general.

\begin{proof}
Let $M$ be the number of sheets and fix the data $E_R,\tau,\ell$ of
Definition~\ref{def:base-split}, with split graph $D=D(B,x,E_R)$; we use the
notation $x^{(i)}$, $D^{(i)}$ introduced after that definition.  The vertices
$x^{(i)}$ are vertices of $\cov^{-1}(G_0)$, and in $\bar H$ we attach the copy
of $B$ at $x^{(i)}$ as the $i$-th copy.  For $s,r\in\{\pm1\}$ and real $t$ let
$T_{sr}(t)$ be the sum of Lemma~\ref{lem:base-transfer} for $D$, $u=x_L$,
$v=x_R$ and $y_w=t$ at all inner vertices; the terminals carry no field.

\emph{Step 1: the twist as a factor.}  The vertex set of $H$ is the disjoint
union of the vertices of $\cov^{-1}(G_0)$ and the inner vertices of the
$D^{(i)}$, and its edge set is the disjoint union of the edges of
$\cov^{-1}(G_0)$ and of the $D^{(i)}$.  Let $\Sigma_0$ be the set of spin
configurations on $\cov^{-1}(G_0)$, and for $\sigma\in\Sigma_0$ let
$W_0(\sigma)=w_{\cov^{-1}(G_0)}(\sigma)\,e^{it\sum\sigma}$, the sum running over
all vertices of $\cov^{-1}(G_0)$, including the $x^{(i)}$.  Write
$s_i=\sigma_{x^{(i)}}$.  Summing over the inner spins of each $D^{(i)}$,
\[
  \ZZ_H(it\ones)=\sum_{\sigma\in\Sigma_0}W_0(\sigma)\prod_{i=1}^M
  T_{s_i\,s_{\tau(i)}}(t),\qquad
  \ZZ_{\bar H}(it\ones)=\sum_{\sigma\in\Sigma_0}W_0(\sigma)\prod_{i=1}^M
  T_{s_i\,s_i}(t).
\]
Suppose first that $D$ is connected, and let
$r(t)=\abs{T_{+-}(t)}/\abs{T_{++}(t)}$, which is continuous on $\R$ with
values in $[0,1)$ by Lemma~\ref{lem:base-transfer}.  For a vector
$\mathbf s\in\{\pm1\}^M$ let $n_{sr}$ be the number of $i$ with $s_i=s$ and
$s_{\tau(i)}=r$, and $N(\mathbf s)=n_{+-}+n_{-+}$, the number of $i$ with
$s_i\ne s_{\tau(i)}$.  Since $\tau$ is a bijection,
$n_{++}+n_{+-}=\#\{i:s_i=+\}=\#\{i:s_{\tau(i)}=+\}=n_{++}+n_{-+}$, so
$n_{+-}=n_{-+}=N(\mathbf s)/2$.  Using $T_{-+}=\overline{T_{+-}}$ and
$T_{--}=\overline{T_{++}}$,
\[
  \prod_iT_{s_is_{\tau(i)}}=T_{++}^{n_{++}}T_{--}^{n_{--}}\abs{T_{+-}}^{N(\mathbf s)},
  \qquad
  \prod_iT_{s_is_i}=T_{++}^{n_{++}}T_{--}^{n_{--}}\abs{T_{++}}^{N(\mathbf s)},
\]
and therefore, with the convention $0^0=1$,
\begin{equation}\label{eq:base-twist}
  \prod_{i=1}^MT_{s_is_{\tau(i)}}(t)=r(t)^{N(\mathbf s)}\prod_{i=1}^MT_{s_is_i}(t).
\end{equation}
Let $\mathcal A$ be a set of new edges, one edge $a_i$ joining $x^{(i)}$ and
$x^{(\tau(i))}$ for every $i$ with $\tau(i)\ne i$ (a cycle of length two gives
two parallel edges).  For a configuration $\sigma$ on $\bar H$ let
$N_{\mathcal A}(\sigma)$ be the number of edges of $\mathcal A$ whose endpoints
have different spins; then $N_{\mathcal A}(\sigma)=N(\mathbf s)$.  For
$\rho\in[0,1]$ and $y\in\C$ define
\[
  \Phi_\rho(y)=\sum_{\sigma}w_{\bar H}(\sigma)\,\rho^{N_{\mathcal A}(\sigma)}\,
  e^{iy\sum_v\sigma_v},
\]
the sum running over all configurations of $\bar H$.  Expanding the product
$\prod_iT_{s_is_i}$ back into a sum over the inner spins of the copies of $B$,
\eqref{eq:base-twist} gives
\begin{equation}\label{eq:base-frozen}
  \ZZ_H(it\ones)=\Phi_{r(t)}(t)\qquad(t\in\R).
\end{equation}

\emph{Step 2: the frozen first zero.}  For real $y$, $\Phi_\rho(y)$ is real
(replace $\sigma$ by $-\sigma$), and $\Phi_\rho(0)>0$.  For $\rho\in(0,1]$ let
$K=-\frac12\log\rho\in[0,\infty)$; since $\rho^{[\sigma_a\ne\sigma_b]}
=e^{-K}e^{K\sigma_a\sigma_b}$,
\begin{equation}\label{eq:base-added-edges}
  \Phi_\rho(y)=e^{-\abs{\mathcal A}K}\,\ZZ_{\bar H\cup\mathcal A}(iy\ones),
\end{equation}
where $\bar H\cup\mathcal A$ carries the couplings $\bJ$ (pulled back) on the
edges of $\bar H$ and $K$ on the edges of $\mathcal A$.

(a) \emph{All zeros of $\Phi_\rho$ are real.}  For $\rho>0$ this is
Corollary~\ref{cor:real-zeros} applied to $\bar H\cup\mathcal A$ and
$\lam=\ones$: if $\Phi_\rho(y)=0$ then $s=iy$ is a zero of
$s\mapsto\ZZ_{\bar H\cup\mathcal A}(s\ones)$, so $iy$ is imaginary and $y$ is
real.  As $\rho\downarrow0$, $\Phi_\rho\to\Phi_0$ uniformly on compact subsets
of $\C$ (a finite sum with coefficients continuous in $\rho$), and
$\Phi_0\not\equiv0$ since $\Phi_0(0)>0$.  If $\Phi_0(y_0)=0$ with
$\im y_0\ne0$, Hurwitz's theorem, applied on a small disc around $y_0$ disjoint
from $\R$, would give nonreal zeros of $\Phi_\rho$ for small $\rho>0$.

(b) \emph{The first zero.}  For $\rho\in(0,1]$ let $g(\rho)$ be the first
positive zero of $\Phi_\rho$, which by \eqref{eq:base-added-edges} is
$\tz_{\bar H\cup\mathcal A}$ with the couplings above.  By
Theorem~\ref{thm:cjn}, comparing the couplings $K$ on $\mathcal A$ with $0$
(which gives $\bar H$, the zero-coupling edges being deleted),
\begin{equation}\label{eq:base-g-bound}
  g(\rho)\le\tz_{\bar H}\qquad(0<\rho\le1),
\end{equation}
and $g$ is nondecreasing on $(0,1]$ because $K$ decreases as $\rho$ increases.
Since $\Phi_0(0)>0$, there is $\varepsilon>0$ with $\Phi_0>0$ on $[0,2\varepsilon]$,
and by uniform convergence $\Phi_\rho>0$ on $[0,\varepsilon]$ for small
$\rho>0$, so $g(\rho)\ge\varepsilon$.  Hence $y^*=\lim_{\rho\downarrow0}g(\rho)$
exists, lies in $[\varepsilon,\tz_{\bar H}]$, and $\Phi_0(y^*)=\lim\Phi_\rho(g(\rho))=0$.
So $\Phi_0$ has a positive zero; let $g(0)$ be the smallest one.

(c) \emph{Continuity of $g$ on $[0,1]$.}  Let $\rho_n\to\rho_0$ in $[0,1]$.
For $0<\delta<g(\rho_0)$, $\Phi_{\rho_0}$ is positive on $[0,g(\rho_0)-\delta]$
(it is real, positive at $0$, and has no zero there), hence bounded below by a
positive constant, and by uniform convergence $\Phi_{\rho_n}>0$ there for large
$n$; so $g(\rho_n)>g(\rho_0)-\delta$.  Choose $\delta$ so that $\Phi_{\rho_0}$
has no zero on the circle $\abs{y-g(\rho_0)}=\delta$.  By Hurwitz's theorem
$\Phi_{\rho_n}$ has a zero $y_n$ with $\abs{y_n-g(\rho_0)}<\delta$ for large $n$;
by (a) it is real, hence positive, and $g(\rho_n)\le y_n<g(\rho_0)+\delta$.
Thus $g$ is continuous on $[0,1]$, and \eqref{eq:base-g-bound} extends to
$\rho=0$.  Also $g(1)=\tz_{\bar H}$, since $\Phi_1=\ZZ_{\bar H}(iy\ones)$.

\emph{Step 3: the fixed point.}  Let $f(t)=g(r(t))$ for $t\ge0$; it is continuous
and positive.  Put $t_0=\tz_{\bar H}$.  The function $f(t)-t$ is positive at
$t=0$ and, by \eqref{eq:base-g-bound}, nonpositive at $t=t_0$.  Hence there is
$t_*\in(0,t_0]$ with $f(t_*)=t_*$, that is $\Phi_{r(t_*)}(t_*)=0$, and by
\eqref{eq:base-frozen} $\ZZ_H(it_*\ones)=0$.  Thus $\tz_H\le t_*\le\tz_{\bar H}$.

If $D$ is not connected, \eqref{eq:base-factor} gives
$\prod_iT_{s_is_{\tau(i)}}=\prod_ia_{s_i}\prod_ib_{s_{\tau(i)}}
=\prod_ia_{s_i}b_{s_i}=\prod_iT_{s_is_i}$, so $\ZZ_H(it\ones)=\ZZ_{\bar H}(it\ones)$
for all real $t$ and $\tz_H=\tz_{\bar H}$.  This proves the first statement.

\emph{Step 4: strictness.}  Suppose that $\cov^{-1}(G_0)\to G_0$ is trivial and
$H$ is nontrivial.  Then $\bar H$ is a disjoint union of $M$ copies of $G$, the
$i$-th of which contains $x^{(i)}$, and $t_0=\tz_G$.  If $D$ were disconnected,
or if $\tau$ were the identity, $H$ would be isomorphic to $\bar H$ over $G$:
in the first case the copy of $D_R$ in $D^{(i)}$ and the copy of $D_L$ in
$D^{(\tau(i))}$ both hang at $x^{(\tau(i))}$ and together form a copy of $B$
there, and in the second case $D^{(i)}$ is already the copy of $B$ at
$x^{(i)}$; in both cases $H$ would be trivial.  Hence $D$ is connected and there is $i$ with $\tau(i)\ne i$, so
$\mathcal A$ contains an edge $a$ joining the copies of $G$ through $x^{(i)}$
and $x^{(\tau(i))}$, which are different copies.

Let $K_1>0$ and let $G'$ be the graph formed by two copies $G^{(1)},G^{(2)}$ of
$G$ and one edge of coupling $K_1$ joining the two copies of $x$.  With
$F(y)=F_G(y\ones)$ and $U(y)=\sum_\sigma\sigma_xw_G(\sigma)e^{iy\sum_v\sigma_v}$,
the identity $e^{K_1ab}=\cosh K_1+ab\sinh K_1$ for $a,b\in\{\pm1\}$ gives
\[
  \ZZ_{G'}(iy\ones)=\cosh K_1\,F(y)^2+\sinh K_1\,U(y)^2 .
\]
Since $U(y)=-i\,\partial_{y_x}F_G(y\ones)$ and, by Lemma~\ref{lem:simple-zero},
$\partial_{y_x}F_G(\tz_G\ones)<0$, the number $U(\tz_G)$ is nonzero and purely
imaginary, so $\ZZ_{G'}(i\tz_G\ones)=\sinh K_1\,U(\tz_G)^2<0$.  As
$y\mapsto\ZZ_{G'}(iy\ones)$ is real, continuous and positive at $0$,
$\tz_{G'}<\tz_G$.

Now let $\rho_1=r(\tz_G)\in[0,1)$ and choose $\rho\in(0,1)$ with
$\rho\ge\rho_1$, and $K_1=-\frac12\log\rho>0$.  Lowering the couplings of the
edges of $\mathcal A\setminus\{a\}$ from $K_1$ to $0$ does not decrease the
first zero (Theorem~\ref{thm:cjn}), and the resulting graph, after deleting the
zero-coupling edges, is $G'$ together with $M-2$ further copies of $G$.  By
Lemma~\ref{lem:components}, $g(\rho)\le\min(\tz_{G'},\tz_G)=\tz_{G'}<\tz_G$.
Since $g$ is nondecreasing on $(0,1]$ and continuous at $0$,
$f(\tz_G)=g(\rho_1)\le g(\rho)<\tz_G$.  Hence $f(t)-t$ is negative at
$t=\tz_G$, the point $t_*$ of Step~3 can be taken in $(0,\tz_G)$, and
$\tz_H\le t_*<\tz_G$.
\end{proof}

\begin{remark}\label{rem:base-polygon}
In the language of Step~1, a cycle of length $k\ge2$ of $\tau$ is replaced by a
$k$-gon of ferromagnetic edges through the vertices $x^{(i)}$ (two parallel
edges if $k=2$), each with the coupling $K(t)=-\frac12\log r(t)$, which depends
on $t$; this is why the comparison passes through the fixed point of
Step~3 rather than through Theorem~\ref{thm:cjn} alone.
\end{remark}

\subsubsection{Several branches}

\begin{lemma}[Pendant branches]\label{lem:small-pendant}
Let $G$ be a connected graph with couplings $\bJ\in(0,\infty)^E$.  Suppose that
$G$ is the union of connected subgraphs $G_0,B_1,\dots,B_k$ such that every edge
belongs to exactly one of them, each $B_j$ shares exactly one vertex $x_j$ with
$G_0$, and $V(B_j)\cap V(B_l)\subseteq V(G_0)$ for $j\ne l$; the roots $x_j$
need not be distinct.  Let $\cov\colon H\to G$ be a finite cover with any number
of sheets such that, for every $j$, the restriction of $\cov$ to $B_j$ is split
at $x_j$ (Definition~\ref{def:base-split}; by Lemma~\ref{lem:base-split-edge}
this holds, for instance, if $B_j$ has an edge $f_j$ at $x_j$ such that
$B_j-f_j$ is connected and the restriction of $\cov$ to $B_j-f_j$ is trivial).
Let $\bar H\to G$ be the cover obtained from $\cov^{-1}(G_0)$ by attaching, for
every $j$, a copy of $B_j$ at every vertex of $H$ over $x_j$.  Then, in the
common field,
\[
  \tz_H\le\tz_{\bar H}.
\]
If $\cov^{-1}(G_0)\to G_0$ is trivial and $H\to G$ is nontrivial, then
$\tz_H<\tz_G$.
\end{lemma}

\begin{proof}
For $0\le j\le k$ let $H_j\to G$ be the cover obtained from $H$ by replacing
$\cov^{-1}(B_l)$, for every $l\le j$, by copies of $B_l$ attached at the
vertices over $x_l$; thus $H_0=H$ and $H_k=\bar H$.  For $1\le j\le k$ let
$G_0^{(j)}$ be the union of $G_0$ and the $B_l$ with $l\ne j$.  It is connected
and shares with $B_j$ exactly the vertex $x_j$, because the $B_l$ meet $B_j$
only inside $G_0$, and $V(B_j)\cap V(G_0)=\{x_j\}$.  The covers $H_{j-1}$ and
$H$ agree over $B_j$, so the restriction of $H_{j-1}$ to $B_j$ is split at
$x_j$, and $H_j$ is obtained from $H_{j-1}$ exactly as $\bar H$ is obtained in
Lemma~\ref{lem:base-one-branch} with the decomposition $G=G_0^{(j)}\cup B_j$.
That lemma gives $\tz_{H_{j-1}}\le\tz_{H_j}$, and the first claim follows.

Suppose that $\cov^{-1}(G_0)\to G_0$ is trivial and $H$ is nontrivial.  Then
$\bar H=H_k$ is a disjoint union of copies of $G$, hence trivial, while
$H_0=H$ is not.  Let $j$ be the smallest index such that $H_j$ is trivial;
then $j\ge1$ and $H_{j-1}$ is nontrivial.  The restriction of $H_{j-1}$ to
$G_0^{(j)}$ coincides with that of $H_j$, which is trivial by
Lemma~\ref{lem:base-restriction}.  The strict part of
Lemma~\ref{lem:base-one-branch} gives $\tz_{H_{j-1}}<\tz_G$, and the first part
gives $\tz_H\le\tz_{H_{j-1}}$.
\end{proof}

\subsubsection{Cacti}

A \emph{cactus} is a connected graph in which every block is a bridge or a
cycle; a pair of parallel edges counts as a cycle of length two.  Equivalently,
any two distinct cycles share at most one vertex.  (Two cycles sharing two
vertices lie in a common block, which then contains two distinct cycles and is
not a cycle; conversely, a $2$-connected block that is neither an edge nor a
cycle contains a cycle together with a path between two of its vertices that
is otherwise disjoint from it, and hence two cycles sharing at least two
vertices.)

\begin{corollary}[Covers of cacti]\label{cor:small-cactus}
Let $G$ be a cactus with couplings $\bJ\in(0,\infty)^E$ and $H\to G$ a finite
cover with any number of sheets.  Then $\tz_H\le\tz_G$, with equality if and
only if the cover is trivial.
\end{corollary}

\begin{proof}
Root the block--cut-vertex tree of $G$ at a block $\beta_0$.  For a block
$\beta\ne\beta_0$ let $r_\beta$ be its parent, a cut vertex lying in $\beta$; let
$r_{\beta_0}$ be any vertex of $\beta_0$.  Let $B_\beta$ be the union of $\beta$
and of all blocks below $\beta$, and $G_\beta$ the union of the remaining blocks,
or the single vertex $r_\beta$ if there are none.  Both are connected, every
edge lies in exactly one of them, and they share exactly the vertex $r_\beta$.

For each cycle block $C$ choose an edge $f_C$ of $C$ at $r_C$.  Deleting all
the $f_C$ leaves a spanning tree $\mathcal T$ of $G$; as in
Section~\ref{sec:setup-covers} it labels the fibres and gives permutations
$\tau_C$ for the edges $f_C$, and the cover is trivial if and only if all
$\tau_C$ are the identity.  Call $C$ \emph{twisted} if $\tau_C\ne\mathrm{id}$.
We prove by induction on the number $n$ of twisted cycles that $\tz_H\le\tz_G$,
with strict inequality if $n\ge1$.  If $n=0$, $H$ is a disjoint union of copies
of $G$ and $\tz_H=\tz_G$.

Let $n\ge1$ and let $C$ be a twisted cycle such that no cycle block below $C$
is twisted.  Apply Lemma~\ref{lem:small-pendant} with $k=1$, $G_0=G_C$,
$B_1=B_C$, $x_1=r_C$ and $f_1=f_C$.  The graph $B_C-f_C$ is connected, since
$C-f_C$ is a path and the blocks below $C$ hang on it.  Every edge of
$B_C-f_C$ is an edge of $\mathcal T$ or an edge $f_{C'}$ of a cycle $C'$ below
$C$, and all these lift to edges joining equal labels; hence
$\cov^{-1}(B_C-f_C)$ is $M$ disjoint copies of $B_C-f_C$, and the restriction
is trivial.  The cover $\bar H$ of the lemma is the cover with the same
permutations as $H$ except that $\tau_C$ is replaced by the identity, so it
has $n-1$ twisted cycles.  If $n\ge2$, the lemma and the induction hypothesis
give $\tz_H\le\tz_{\bar H}<\tz_G$.  If $n=1$, all cycles of $G_C$ are untwisted,
so all edges of $G_C$ lift to edges joining equal labels and
$\cov^{-1}(G_C)\to G_C$ is trivial, while $H$ is nontrivial; the strict part of
the lemma gives $\tz_H<\tz_G$.
\end{proof}

\subsection{Two-terminal substitution}\label{sec:base-substitution}

\subsubsection{Parts and their effective parameters}

A \emph{two-terminal part} is a connected graph $D$ with couplings in
$(0,\infty)$ and two distinct marked vertices $u,v$, the \emph{terminals}; a
\emph{one-terminal part} has one marked vertex $u$.  The other vertices are
\emph{internal}; let $I$ be their set, which may be empty, and let
$\lam\in[0,\infty)^I$ be an \emph{internal direction}, possibly zero.  Let
$\lam^0\in[0,\infty)^{V(D)}$ be $\lam$ extended by $0$ at the terminals, and let
$\tz_D=\tz_D(\bJ,\lam)$ be the first zero $\tz_D(\lam^0)$ of
Definition~\ref{def:first-zero} if $\lam\ne0$, and $\tz_D=+\infty$ if $\lam=0$.
For real $t$ and $s,r\in\{\pm1\}$ put
\[
  T_{sr}(t)=\sum_{\sigma:\ \sigma_u=s,\ \sigma_v=r}w_D(\sigma)\,
  e^{it\sum_{w\in I}\lambda_w\sigma_w},\qquad
  T_s(t)=\sum_{\sigma:\ \sigma_u=s}w_D(\sigma)\,e^{it\sum_{w\in I}\lambda_w\sigma_w}
\]
for two-terminal and one-terminal parts, respectively.  The terminals carry no
field.

\begin{lemma}[Effective coupling and angles of a part]\label{lem:base-part}
Let $D$ be a two-terminal part with internal direction $\lam$.  For
$0\le t<\tz_D$ there are real numbers $L>0$, $K\in(0,\infty)$ and
$p,q\in[0,\pi/2]$ such that
\begin{equation}\label{eq:base-part}
  T_{sr}(t)=L\exp\bigl(Ksr+ips+iqr\bigr)\qquad(s,r\in\{\pm1\}),
\end{equation}
and $p=q=0$ at $t=0$.  For a one-terminal part, $T_s(t)=Le^{ips}$ with $L>0$ and
$p\in[0,\pi/2)$, and $p=0$ at $t=0$.  We call $K$ the \emph{effective coupling}
and $p,q$ the \emph{terminal phases} at $u$ and $v$.  Moreover, the set
\[
  \Omega_D=\bigl\{(\bJ,\lam,t)\in(0,\infty)^{E(D)}\times[0,\infty)^I\times[0,\infty):
  \ t<\tz_D(\bJ,\lam)\bigr\}
\]
is relatively open in $(0,\infty)^{E(D)}\times[0,\infty)^I\times[0,\infty)$, and
$L,K,p,q$, defined by the formulas in the proof, are continuous functions of
$(\bJ,\lam,t)$ on $\Omega_D$.
\end{lemma}

\begin{proof}
Fix $(\bJ,\lam)$ and $0\le t<\tz_D$, and write $Z=F_D(t\lam^0)=\sum_{s,r}T_{sr}(t)$.
Then $t\lam^0\in\Kreg_D$, so $Z>0$.

\emph{Magnetizations.}  For $j\in V(D)$ let $M_j=M_{D,j}(t\lam^0)\ge0$ be the
imaginary magnetization of Lemma~\ref{lem:nonneg-expansion}, so that
$\avg{\sigma_j}_{D,it\lam^0}=iM_j$ by \eqref{eq:setup-imag-mag}.

\emph{Edge correlation.}  Let $C(t)=\avg{\sigma_u\sigma_v}_{D,it\lam^0}
=Z^{-1}\sum_\sigma\sigma_u\sigma_vw_D(\sigma)e^{it\sum_w\lambda^0_w\sigma_w}$,
which is real by the spin flip.  We claim
\begin{equation}\label{eq:base-signs}
  C(t)\le C(0)<1,\qquad M_v-C(t)M_u\ge0,\qquad M_u-C(t)M_v\ge0 .
\end{equation}
First, $1-C(0)$ is $2/\ZZ_D(0)$ times the sum of the positive weights
$w_D(\sigma)$ over the configurations with $\sigma_u\ne\sigma_v$, so $C(0)<1$.
For the other inequalities let $D'$ be $D$ with an additional edge $e'$ between
$u$ and $v$, of coupling $J'$, and let
$\mathcal Z(\tau,J')=\ZZ_{D'}(i\tau\lam^0)$ for complex $\tau$ and $J'$; this is an
entire function of $(\tau,J')$, and $\mathcal Z(\tau,0)=\ZZ_D(i\tau\lam^0)$.  If
$\lam=0$ the claims below are trivial ($\mathcal Z(\tau,J')$ does not depend on
$\tau$, $M_u=M_v=0$, $C(t)=C(0)$), so assume $\lam\ne0$, and fix $\rho$ with
$t<\rho<\tz_D$.  Then $\mathcal Z(\tau,0)\ne0$ for $\abs\tau\le\rho$: for real
$\tau$ by evenness and the definition of $\tz_D$; for $\im\tau<0$ because then
the fields $i\tau\lambda^0_w$ have real parts $\abs{\im\tau}\lambda^0_w\ge0$,
positive at some vertex, and $D$ is connected (Lemma~\ref{lem:boundary-ly});
for $\im\tau>0$ by $\ZZ_D(-\bh)=\ZZ_D(\bh)$.  By compactness there is
$\varepsilon>0$ such that $\mathcal Z\ne0$ on the closed polydisc
$P=\{\abs\tau\le\rho,\ \abs{J'}\le\varepsilon\}$.  Hence
\[
  \Lambda(\tau,J')=\log\frac{\mathcal Z(\tau,J')}{\mathcal Z(0,J')},\qquad
  \mathcal M_u(\tau,J')=\frac{-i\sum_\sigma\sigma_uw_{D'}(\sigma)
     e^{i\tau\sum_w\lambda^0_w\sigma_w}}{\mathcal Z(\tau,J')}
\]
(with the branch of the logarithm vanishing at $\tau=0$) are holomorphic on the
interior of $P$.  For a function $\Psi$ holomorphic on a polydisc
$\{\abs\tau<\rho,\ \abs{J'}<\varepsilon\}$, the Taylor coefficients
$c_n(J')=\frac1{2\pi i}\oint_{\abs\tau=\rho'}\Psi(\tau,J')\tau^{-n-1}\,d\tau$
($\rho'<\rho$) are holomorphic in $J'$, and differentiating under the integral
shows that $\partial_{J'}\Psi(\tau,J')=\sum_nc_n'(J')\tau^n$ for
$\abs\tau<\rho$.

For real $J'\in[0,\varepsilon)$ and $\tau$ near $0$, $-\Lambda(\tau,J')$ is the
cumulant expansion of $-\log(\ZZ_{D'}(i\tau\lam^0)/\ZZ_{D'}(0))$; as in the
proof of Lemma~\ref{lem:nonneg-expansion}, its coefficient of $\tau^{2k}$ is
\[
  b_k(J')=\frac1{(2k)!}\sum_{j_1,\dots,j_{2k}}(-1)^{k-1}
  u_{2k}(\sigma_{j_1},\dots,\sigma_{j_{2k}})\,\lambda^0_{j_1}\cdots\lambda^0_{j_{2k}},
\]
computed in $D'$, and the odd coefficients vanish.  Likewise, by
\eqref{eq:setup-mag-series}, the coefficient of $\tau^{2k-1}$ in
$\mathcal M_u(\tau,J')$ is the nonnegative combination $a_k(J')$ of the signed
Ursell functions $(-1)^{k-1}u_{2k}(\sigma_u,\dots)$ of $D'$.  By
Theorem~\ref{thm:cjn} these coefficients are nondecreasing in $J'\ge0$, and they
are differentiable at $J'=0$; hence $b_k'(0)\ge0$ and $a_k'(0)\ge0$.  On the
other hand, $\partial_{J'}\log\mathcal Z(\tau,J')|_{J'=0}=C(\tau)$, so
$-\partial_{J'}\Lambda(t,0)=C(0)-C(t)$, and since $\sigma_u^2=\sigma_v^2=1$,
\[
  \partial_{J'}\mathcal M_u(t,0)
  =-i\bigl(\avg{\sigma_v}-\avg{\sigma_u}\avg{\sigma_u\sigma_v}\bigr)_{D,it\lam^0}
  =M_v-C(t)M_u .
\]
By the previous paragraph, $C(0)-C(t)=\sum_kb_k'(0)t^{2k}\ge0$ and
$M_v-C(t)M_u=\sum_ka_k'(0)t^{2k-1}\ge0$ for $0\le t<\rho$.  Exchanging $u$ and
$v$ gives the last inequality of \eqref{eq:base-signs}.

\emph{The four entries.}  Put $A=T_{++}(t)$ and $B=T_{+-}(t)$; by
Lemma~\ref{lem:base-transfer}, $T_{--}=\overline A$ and $T_{-+}=\overline B$.
Since $4T_{++}=\sum_\sigma(1+\sigma_u)(1+\sigma_v)w_D(\sigma)e^{\cdots}$ and
similarly for $T_{+-}$,
\[
  A=\frac Z4\bigl(1+C+i(M_u+M_v)\bigr),\qquad
  B=\frac Z4\bigl(1-C+i(M_u-M_v)\bigr).
\]
Thus $\re B>0$ by \eqref{eq:base-signs}, $\im A\ge0$, and
$\abs A>\abs B>0$ by Lemma~\ref{lem:base-transfer}.  A direct expansion gives
\[
  \im(A\overline B)=\frac{Z^2}8\bigl(M_v-CM_u\bigr)\ge0,\qquad
  \im(AB)=\frac{Z^2}8\bigl(M_u-CM_v\bigr)\ge0 .
\]
Let $\alpha=\arg A\in[0,\pi]$ and $\beta=\arg B\in(-\pi/2,\pi/2)$, that is
\begin{equation}\label{eq:base-angles}
  \alpha=\arccos\frac{\re A}{\abs A},\qquad \beta=\arctan\frac{\im B}{\re B}.
\end{equation}
Then $\abs A\abs B\sin(\alpha-\beta)=\im(A\overline B)\ge0$ and
$\abs A\abs B\sin(\alpha+\beta)=\im(AB)\ge0$.  Since
$\alpha\pm\beta\in(-\pi/2,3\pi/2)$, and the sine is nonnegative on this
interval exactly on $[0,\pi]$, we get $0\le\alpha\pm\beta\le\pi$.  Put
\[
  p=\frac{\alpha+\beta}2,\quad q=\frac{\alpha-\beta}2\in[0,\tfrac\pi2],\qquad
  K=\frac12\log\frac{\abs A}{\abs B}\in(0,\infty),\qquad
  L=\sqrt{\abs A\abs B}>0 .
\]
Then $Le^{K+i(p+q)}=\abs Ae^{i\alpha}=A$ and $Le^{-K+i(p-q)}=\abs Be^{i\beta}=B$,
and the entries with $s=-1$ are the conjugates; this is \eqref{eq:base-part}.
At $t=0$, $A$ and $B$ are positive, so $\alpha=\beta=0$ and $p=q=0$.

For a one-terminal part, $T_+=\frac Z2(1+iM_u)$ and $T_-=\overline{T_+}$, so
$L=\abs{T_+}$ and $p=\arctan M_u\in[0,\pi/2)$ work, with $p=0$ at $t=0$.

\emph{Continuity.}  Let $(\bJ,\lam,t)\in\Omega_D$.  The function
$(\bJ',\lam',s)\mapsto F_D^{\bJ'}(s\lam'^0)$ (the superscript indicating the
couplings) is continuous and positive on the compact set
$\{(\bJ,\lam)\}\times[0,t]$, hence positive on a neighbourhood
$N\times[0,t+\delta]$ of it.  For $(\bJ',\lam')\in N$ this means
$\tz_D(\bJ',\lam')>t+\delta$, so $\Omega_D$ contains a neighbourhood of
$(\bJ,\lam,t)$.  On $\Omega_D$, $A$ and $B$ are continuous (finite sums), and at
every point $A$ lies in the closed upper half-plane minus $0$, $\re B>0$ and
$\abs A>\abs B>0$.  Hence $K$, $L$ and the angles \eqref{eq:base-angles} are
continuous, and so are $p$ and $q$.  For one-terminal parts, $L=\abs{T_+}$ and
$p=\arctan(\im T_+/\re T_+)$ with $\re T_+=Z/2>0$.
\end{proof}

\subsubsection{Substitution into a core}

Let $X$ be a connected graph, the \emph{core}.  Let $G$ be obtained from $X$ by
replacing every edge $e$ of $X$, with endpoints $u$ and $v$, by a two-terminal
part $D_e$ with terminals $u,v$, and by attaching at every vertex $j$ of $X$
finitely many one-terminal parts with terminal $j$.  The internal vertex sets
of the parts are pairwise disjoint and disjoint from $V(X)$; thus
$V(G)=V(X)\cup\bigcup_DI_D$ and $E(G)=\bigsqcup_DE(D)$, and each part meets the
rest of $G$ only in its terminals.  A part may consist of the single edge $e$,
and parts may contain cycles.  For a two-terminal part $D=D_e$ and a terminal
$j$ of $D$ we write $p_{D,j}$ for the terminal phase of $D$ at $j$ (that is, $p$
if $j=u$ and $q$ if $j=v$ in Lemma~\ref{lem:base-part}); for a one-terminal part
$D$ at $j$, $p_{D,j}=p$.  Couplings and directions on $G$ induce couplings and
internal directions on the parts by restriction.

For a finite cover $\varpi\colon Y\to X$ let $H_Y$ be the graph obtained from
$Y$ by replacing every edge $\tilde e$ of $Y$ over $e$, with endpoints
$\tilde u,\tilde v$ over $u,v$, by a copy of $D_e$ whose terminals $u,v$ are
identified with $\tilde u,\tilde v$, and by attaching at every vertex $\tilde j$
over $j$ a copy of each one-terminal part at $j$.  Mapping every copy to its
original defines $H_Y\to G$; it is a cover, because the edges of $H_Y$ at
$\tilde j$ are the copies of the edges at $j$ of the parts $D_e$, one for each
edge $e$ of $X$ at $j$ (through the unique lift of $e$ at $\tilde j$), and of the
one-terminal parts at $j$.  We give $H_Y$ the pulled-back couplings and
direction.  For $Y=X$ we get $H_X=G$.

\begin{lemma}[The first zero of a part comes later]\label{lem:base-part-slower}
Let $\bJ\in(0,\infty)^{E(G)}$ and $\lam\in(0,\infty)^{V(G)}$.  Then for every
part $D$, $\tz_D(\bJ|_D,\lam|_{I_D})>\tz_G(\bJ,\lam)$.
\end{lemma}

\begin{proof}
If $I_D=\varnothing$ then $\tz_D=+\infty$.  Otherwise, for $c\in[0,1]$ let
$\lam^{(c)}\in[0,\infty)^{V(D)}$ equal $c\lambda_j$ at the terminals $j$ and
$\lambda_w$ at the internal vertices $w$; this is a direction since $I_D\ne\varnothing$
and $\lam>0$.  Setting the couplings of all edges of $G$ outside $D$ to zero
does not decrease the first zero (Theorem~\ref{thm:cjn}), and the resulting
graph has the component $D$ among its components by positive edges, so by
Lemma~\ref{lem:components} $\tz_G(\bJ,\lam)\le\tz_D(\lam^{(1)})$.  Since $D$ is
connected with positive couplings and $\lam^{(0)}\le\lam^{(1)}$,
$\lam^{(0)}\ne\lam^{(1)}$ (the terminal directions are positive),
Lemma~\ref{lem:direction}~(ii) gives
$\tz_D(\lam^{(1)})<\tz_D(\lam^{(0)})=\tz_D(\bJ|_D,\lam|_{I_D})$.
\end{proof}

\begin{lemma}[Two-terminal substitution]\label{lem:small-two-terminal}
Let $X$, $G$ and the parts be as above, and let
\[
  \Omega=\bigl\{(\bJ,\lam,t)\in(0,\infty)^{E(G)}\times(0,\infty)^{V(G)}\times[0,\infty):
  \ t\le\tz_G(\bJ,\lam)\bigr\}.
\]
\begin{enumerate}[label=\textup{(\alph*)}]
\item \emph{Effective parameters.}  For $(\bJ,\lam,t)\in\Omega$ every part
satisfies $t<\tz_D$, so Lemma~\ref{lem:base-part} applies.  Let $K_e$ be the
effective coupling of $D_e$ and
\[
  \eta_j=t\lambda_j+\sum_{D\ni j}p_{D,j}\qquad(j\in V(X)),
\]
the sum running over the parts having $j$ as a terminal.  The maps
$\bsrK=(K_e)\colon\Omega\to(0,\infty)^{E(X)}$ and
$\bsreta=(\eta_j)\colon\Omega\to[0,\infty)^{V(X)}$ are continuous on $\Omega$
as functions of $(\bJ,\lam,t)$, $\eta_j\ge t\lambda_j$, and
$\bsreta(\bJ,\lam,0)=0$.  There are positive continuous functions $L_G$ on
$\Omega$, and $L_Y$ on $\Omega$ for each finite cover $Y\to X$, such that for
all $(\bJ,\lam,t)\in\Omega$ and every finite cover $\varpi\colon Y\to X$
\begin{equation}\label{eq:base-substitution}
  \ZZ_G(\bJ;\,it\lam)=L_G\,\ZZ_X(\bsrK;\,i\bsreta),\qquad
  \ZZ_{H_Y}(\varpi^*\bJ;\,it\varpi^*\lam)=L_Y\,\ZZ_Y(\varpi^*\bsrK;\,i\varpi^*\bsreta),
\end{equation}
where $\bsrK,\bsreta$ are evaluated at $(\bJ,\lam,t)$, $\ZZ_G(\bJ;\cdot)$ denotes
the partition function with couplings $\bJ$, and $\varpi^*\bJ,\varpi^*\lam$ are
pulled back along $H_Y\to G$.
\item \emph{Covers.}  Let $\cov\colon H\to G$ be a finite cover whose
restriction to every part $D$ is trivial (Lemma~\ref{lem:base-restriction});
this holds automatically for parts that are trees.  Then there is a finite
cover $Y\to X$ such that $H\to G$ is isomorphic to $H_Y\to G$.  For every
finite cover $Y\to X$, $H_Y\to G$ is trivial if and only if $Y\to X$ is trivial.
\item \emph{Frozen first zeros.}  Fix $\bJ,\lam$, write $\bsrK(t),\bsreta(t)$
for the values at $(\bJ,\lam,t)$, and for $0<t\le\tz_G(\bJ,\lam)$ and a finite
cover $\varpi\colon Y\to X$ (including $Y=X$) let
\[
  f_Y(t)=\tz_Y\bigl(\varpi^*\bsrK(t),\,\varpi^*\bsreta(t)\bigr),
\]
the first zero of $s\mapsto\ZZ_Y(\varpi^*\bsrK(t);\,is\varpi^*\bsreta(t))$; the
direction is positive since $\eta_j(t)\ge t\lambda_j>0$.  Then $f_Y$ is
continuous on $(0,\tz_G]$, $f_Y(t)>1$ for all sufficiently small $t>0$, and
\[
  f_X(t)>1\quad(0<t<\tz_G),\qquad f_X(\tz_G)=1 .
\]
\item \emph{Comparison.}  Let $\varpi\colon Y\to X$ be a finite cover, and put
$\bsrK^*=\bsrK(\tz_G)\in(0,\infty)^{E(X)}$ and
$\bsreta^*=\bsreta(\tz_G)\in(0,\infty)^{V(X)}$.  If
$\tz_Y(\varpi^*\bsrK^*,\varpi^*\bsreta^*)\le\tz_X(\bsrK^*,\bsreta^*)$, then
$\tz_{H_Y}(\varpi^*\lam)\le\tz_G(\lam)$; if the first inequality is strict, so
is the second.  In particular, if for the given cover $Y\to X$ one has
$\tz_Y(\varpi^*\bsrK',\varpi^*\bsreta')\le\tz_X(\bsrK',\bsreta')$ for all
$\bsrK'\in(0,\infty)^{E(X)}$ and $\bsreta'\in(0,\infty)^{V(X)}$ (strictly), then
$\tz_{H_Y}(\varpi^*\bJ,\varpi^*\lam)\le\tz_G(\bJ,\lam)$ (strictly) for all
$\bJ\in(0,\infty)^{E(G)}$ and $\lam\in(0,\infty)^{V(G)}$.
\end{enumerate}
\end{lemma}

The value $t=\tz_G$ is included in $\Omega$: by
Lemma~\ref{lem:base-part-slower} every part still satisfies $t<\tz_D$ there, so
the effective parameters are defined, continuous and given by
Lemma~\ref{lem:base-part} up to and including $t=\tz_G$.  At that point
$\ZZ_G(it\lam)=0$, so the first identity in \eqref{eq:base-substitution} says
that $\ZZ_X(\bsrK;i\bsreta)=0$; nonvanishing of $\ZZ_G$ is not claimed on
$\Omega$.

\begin{proof}
(a) For $(\bJ,\lam,t)\in\Omega$ and a part $D$, Lemma~\ref{lem:base-part-slower}
gives $t\le\tz_G<\tz_D$, so $(\bJ|_D,\lam|_{I_D},t)\in\Omega_D$; the restriction
map is continuous, so $K_e$ and the $p_{D,j}$ are continuous on $\Omega$ by
Lemma~\ref{lem:base-part}.  Since the phases are nonnegative and vanish at
$t=0$, $\eta_j\ge t\lambda_j$ and $\bsreta(\bJ,\lam,0)=0$.

Orient every edge $e$ of $X$ from $u$ to $v$, matching the order of the
terminals of $D_e$.  Summing first over the internal spins of all parts, and
using that the internal vertex sets and the edge sets of the parts partition
$V(G)\setminus V(X)$ and $E(G)$,
\[
  \ZZ_G(\bJ;it\lam)=\sum_{\sigma\in\{\pm1\}^{V(X)}}
  \prod_{e}T^{(e)}_{\sigma_u\sigma_v}(t)\ \prod_{j}\Bigl(e^{it\lambda_j\sigma_j}
  \prod_{D\text{ at }j}T^{(D)}_{\sigma_j}(t)\Bigr),
\]
where $T^{(e)}$ is the matrix of $D_e$ and the inner product is over the
one-terminal parts at $j$.  Inserting \eqref{eq:base-part},
the product equals
$L_G\exp\bigl(\sum_eK_e\sigma_u\sigma_v+i\sum_j\eta_j\sigma_j\bigr)$ with
$L_G=\prod_DL_D$, the product over all parts; this is the first identity.  For
$H_Y$ the same computation applies: the parts of $H_Y$ are copies of the parts
of $G$ with the same couplings and internal directions, so they have the same
$L$, $K$, $p$, $q$; the copy of $D_e$ at $\tilde e$ contributes $K_e$ to
$\tilde e$ and its terminal phases to $\tilde u,\tilde v$, and the vertex
$\tilde j$ over $j$ receives $t\lambda_j$ and one copy of each phase
$p_{D,j}$.  Hence the effective parameters of $H_Y$ are $\varpi^*\bsrK$ and
$\varpi^*\bsreta$, and the second identity holds with $L_Y=\prod_{\tilde D}L_{\tilde D}$,
the product over all parts of $H_Y$.  Both $L_G$ and $L_Y$ are positive and
continuous on $\Omega$.

(b) Let $\cov\colon H\to G$ be as stated.  By Lemma~\ref{lem:base-restriction},
for each part $D$ the subgraph $\cov^{-1}(D)$ is a disjoint union of copies of
$D$, and every vertex over $V(D)$ lies in exactly one copy.  Let $Y$ have
vertex set $\cov^{-1}(V(X))$ and one edge for every copy of a two-terminal part
$D_e$, joining the two vertices of the copy over $u$ and $v$; they are
distinct, so $Y$ has no loops.  Map $Y$ to $X$ by $\cov$ on vertices and by
sending the edge of a copy of $D_e$ to $e$.  At a vertex $\tilde j$ over $j$
there is exactly one copy of $D_e$ through $\tilde j$ for each edge $e$ of $X$
at $j$, so $Y\to X$ is a cover.  The vertices and edges of $H$ are those over
$V(X)$ together with the internal vertices and the edges of the copies of the
parts, and the copies of the one-terminal parts at $j$ are attached one at each
vertex over $j$.  Hence $H$ is, over $G$, the graph $H_Y$.

For the second statement, let $Y'$ be a component of $Y$.  The graph $H_{Y'}$
is connected, because the parts are connected, and $H_Y$ is the disjoint union
of the $H_{Y'}$.  The fibre of $H_{Y'}$ over $j\in V(X)$ is the fibre of $Y'$
over $j$, so $H_{Y'}\to G$ and $Y'\to X$ have the same number of sheets.  Since
$G$ and $X$ are connected, a connected cover is trivial exactly when it has one
sheet, and the claim follows.

(c) By (a), $t\mapsto(\varpi^*\bsrK(t),\varpi^*\bsreta(t))$ is continuous on
$(0,\tz_G]$ with values in $(0,\infty)^{E(Y)}\times(0,\infty)^{V(Y)}$, so $f_Y$ is
continuous by Lemma~\ref{lem:continuity}.  Let $m$ be the number of sheets of
$Y$.  If $m\sum_j\eta_j(t)<\pi/2$, then for $s\in[0,1]$ and every configuration
$\sigma$ of $Y$ the phase $s\sum_{\tilde j}\eta_{\varpi(\tilde j)}\sigma_{\tilde j}$
has modulus less than $\pi/2$, so every term of
$\ZZ_Y(\varpi^*\bsrK;is\varpi^*\bsreta)$ has positive real part, the sum does not
vanish for $s\in[0,1]$, and $f_Y(t)>1$.  Since $\bsreta(t)\to0$ as $t\to0$,
this holds for all small $t>0$.

By \eqref{eq:base-substitution}, $\ZZ_X(\bsrK(t);i\bsreta(t))$ has the sign of
$\ZZ_G(it\lam)$, which is positive for $0\le t<\tz_G$ and zero at $t=\tz_G$.
Suppose $f_X(t_1)\le1$ for some $t_1\in(0,\tz_G)$.  Since $f_X>1$ near $0$ and
$f_X$ is continuous, $f_X(t_2)=1$ for some $t_2\in(0,t_1]$; then
$\ZZ_X(\bsrK(t_2);i\bsreta(t_2))=0$ and $\ZZ_G(it_2\lam)=0$, which is impossible.
So $f_X>1$ on $(0,\tz_G)$.  At $t=\tz_G$ the value $s=1$ is a zero, so
$f_X(\tz_G)\le1$, and $f_X(\tz_G)=\lim_{t\uparrow\tz_G}f_X(t)\ge1$.

(d) We have $\tz_X(\bsrK^*,\bsreta^*)=f_X(\tz_G)=1$ by (c), so the hypothesis says
$f_Y(\tz_G)\le1$.  As $f_Y>1$ near $0$ and $f_Y$ is continuous on $(0,\tz_G]$,
there is $t'\in(0,\tz_G]$ with $f_Y(t')=1$, and $t'<\tz_G$ if
$f_Y(\tz_G)<1$.  Then $\ZZ_Y(\varpi^*\bsrK(t');i\varpi^*\bsreta(t'))=0$, so
$\ZZ_{H_Y}(it'\varpi^*\lam)=0$ by \eqref{eq:base-substitution}, and
$\tz_{H_Y}(\varpi^*\lam)\le t'$.  The last statement follows by applying this
to each $(\bJ,\lam)$ with $(\bsrK',\bsreta')=(\bsrK^*,\bsreta^*)$.
\end{proof}

\begin{remark}\label{rem:base-paths}
The typical use is the following.  Let $G$ be obtained from a connected graph
$X$ by subdividing every edge into a path and attaching finite trees, each
sharing one vertex with the subdivided graph.  Take as $D_e$ the path replacing
$e$ together with the trees attached at its internal vertices, and as
one-terminal parts the trees attached at vertices of $X$.  All parts are trees,
so by Lemma~\ref{lem:small-two-terminal}~(b) every finite cover of $G$ is of the
form $H_Y$, and it is nontrivial exactly when $Y\to X$ is.  One-terminal parts
containing cycles arise when pendant branches have first been replaced by
copies as in Lemma~\ref{lem:small-pendant}; the restriction of $\bar H$ to such
a branch is trivial by construction.
\end{remark}

\section{Two-sheeted covers}\label{sec:double}

In this section we prove Theorem~\ref{thm:A}.  The main tool is an identity,
valid for arbitrary complex fields, which writes $\ZZ_G(\bh)^2-\ZZ_H(\cov^*\bh)$
for a two-sheeted cover $H\to G$ as a combination, with coefficients that are
nonnegative and independent of the fields, of the partition functions of
induced subcovers of $H$ (Theorem~\ref{thm:double-identity}).  On the
imaginary axis, up to the first zero of $H$, all these partition functions are
nonnegative, and the term coming from the whole vertex set is strictly
positive when $H$ is connected.  This forces $\ZZ_G$ to stay away from zero
beyond the first zero of $H$.

Throughout this section $G=(V,E)$ is a graph in the sense of
Section~\ref{sec:setup-conventions}; it need not be connected unless this is
stated.  For $W\subseteq V$ we write $G[W]$ for the induced subgraph, and for a
set $F$ of edges we write $V(F)$ for the set of endpoints of edges in $F$.
The graph with no vertices has partition function $1$.

\subsection{Signs of a two-sheeted cover}\label{sec:double-signs}

A cover $\cov\colon H\to G$ is \emph{two-sheeted} if every fibre
$\cov^{-1}(v)$ has exactly two elements; when $G$ is connected this agrees with
the notion of the introduction.  Fix such a cover and label each fibre as
$\cov^{-1}(v)=\{v^1,v^2\}$.  Let $e$ be an edge of $G$ with endpoints
$u\ne v$.  Since $\cov$ is a bijection between the edges at $v^j$ and the
edges at $v$, each of $u^1,u^2$ is an endpoint of exactly one lift of $e$, and
so is each of $v^1,v^2$.  Hence the two lifts of $e$ either join $u^1v^1$ and
$u^2v^2$, and we put $\epsilon_e=+1$, or they join $u^1v^2$ and $u^2v^1$, and
we put $\epsilon_e=-1$.  Conversely, every vector
$\epsilon\in\{\pm1\}^E$ defines in this way a two-sheeted cover
$H_\epsilon\to G$, and every two-sheeted cover is isomorphic over $G$ to some
$H_\epsilon$.  The vector $\epsilon\equiv+1$ gives the trivial cover
$G\sqcup G$.  A cover of a graph without loops has no loops, so $H_\epsilon$ is
again a graph in our sense.

Changing the labels in the fibre over one vertex $v$ multiplies $\epsilon_e$ by
$-1$ for every edge $e$ at $v$ and leaves the other signs unchanged.  We call
this a \emph{relabelling at $v$}.  A \emph{cycle} in $G$ is a sequence of
distinct vertices $v_0,\dots,v_{k-1}$, $k\ge2$, together with distinct edges
$e_1,\dots,e_k$ such that $e_i$ joins $v_{i-1}$ and $v_i$ (indices mod $k$);
for $k=2$ this is a pair of parallel edges.  Every vertex of a cycle is an
endpoint of exactly two of its edges, so the \emph{sign}
$\prod_{i=1}^k\epsilon_{e_i}$ of a cycle is unchanged by relabelling.

For $W\subseteq V$ let $H_W$ be the subgraph of $H$ induced on
$\cov^{-1}(W)$.  The edges of $H_W$ are exactly the lifts of the edges of
$G[W]$, so $\cov$ restricts to a two-sheeted cover $H_W\to G[W]$, with sign
vector $\epsilon|_{E(G[W])}$.  We call $H_W$ the \emph{induced subcover} over
$W$.  For fields $\bh$ on $V$ we write $\ZZ_{H_W}(\cov^*\bh)$ for the partition
function of $H_W$ at the restriction of $\cov^*\bh$ to $\cov^{-1}(W)$, and we
give $H_W$ the pulled-back couplings.

\begin{lemma}[Connectivity and signs]\label{lem:double-connected}
Let $G$ be connected and let $H_\epsilon\to G$ be a two-sheeted cover.  Then
$H_\epsilon$ is connected if and only if $G$ contains a cycle of sign $-1$.
If $H_\epsilon$ is disconnected, then after relabelling at suitable vertices
$\epsilon_e=+1$ for all $e\in E$, and $H_\epsilon\cong G\sqcup G$ over $G$.
\end{lemma}

\begin{proof}
Suppose that a cycle $v_0,\dots,v_{k-1}$ with edges $e_1,\dots,e_k$ has sign
$-1$.  Lift the closed walk $v_0,v_1,\dots,v_{k-1},v_0$ to $H_\epsilon$
starting at $v_0^1$: the lift of $e_i$ starting at $v_{i-1}^j$ ends at
$v_i^{j}$ if $\epsilon_{e_i}=+1$ and at $v_i^{3-j}$ if $\epsilon_{e_i}=-1$.
Since the number of edges of sign $-1$ on the cycle is odd, the lift ends at
$v_0^2$.  So $v_0^1$ and $v_0^2$ lie in one component of $H_\epsilon$.  Every
vertex $x^j$ of $H_\epsilon$ is joined to $\cov^{-1}(v_0)$ by a lift of a path
from $x$ to $v_0$ in $G$; hence $H_\epsilon$ is connected.

Conversely, suppose that every cycle has sign $+1$.  Fix a spanning tree
$\mathcal T$ of $G$ and a root $r$, and process the vertices $v\ne r$ in
order of increasing distance from $r$ in $\mathcal T$: if the edge of
$\mathcal T$ joining $v$ to its parent has sign $-1$, relabel at $v$.  A
relabelling at $v$ changes the signs only of the edges at $v$; among the tree
edges these are the edge to the parent, which becomes $+1$, and the edges to
the children of $v$, which are processed later.  At the end $\epsilon_e=+1$
for all $e\in\mathcal T$.  An edge $e\notin\mathcal T$ with endpoints $u\ne v$
closes, with the path from $u$ to $v$ in $\mathcal T$, a cycle (of length $2$
if $e$ is parallel to a tree edge) whose sign is $\epsilon_e$, because all its
other edges are tree edges.  Signs of cycles are invariant under relabelling,
so $\epsilon_e=+1$.  Now all signs are $+1$, the lifts of all edges join
$u^1v^1$ and $u^2v^2$, and $H_\epsilon$ is the disjoint union of the two copies
$\{v^1\}$ and $\{v^2\}$ of $G$.
\end{proof}

In terms of Section~\ref{sec:setup-covers}: with the labelling given by a
spanning tree, $\epsilon_e=-1$ exactly when $\tau_e$ is the transposition, and
the lemma is the statement that the monodromy group is transitive if and only
if some $\tau_e$ is nontrivial.

\subsection{The identity}\label{sec:double-identity}

\paragraph{Even currents.}
For $Q\subseteq V$, a \emph{current} on $G[Q]$ is a vector
$n=(n_e)\in\Z_{\ge0}^{E(G[Q])}$.  Its \emph{support} is
$\operatorname{supp}n=\{e:n_e>0\}$, its degree at $v\in Q$ is
$d_n(v)=\sum_{e\ni v}n_e$, and it is \emph{even} if $d_n(v)$ is even for every
$v\in Q$.  Let $\mathcal E(Q)$ be the set of even currents on $G[Q]$; for
$Q=\varnothing$ it consists of the empty current.  We put
\[
  w(n)=\prod_{e}\frac{(2J_e)^{n_e}}{n_e!}\ \ge0,
  \qquad
  \chi_\epsilon(n)=\prod_e\epsilon_e^{\,n_e}\in\{\pm1\},
\]
products over the edges of $G[Q]$.  Note that
$\sum_{n}w(n)=\prod_e e^{2J_e}<\infty$, the sum over all currents on $G[Q]$.
The \emph{clusters} of $n$ are the edge sets of the connected components of
the graph $(V(\operatorname{supp}n),\operatorname{supp}n)$.  If $C$ is a
cluster, we write $n|_C$ for the current on $G[V(C)]$ that agrees with $n$ on
$C$ and vanishes elsewhere.  An edge of $G[V(C)]$ with $n_e>0$ shares an
endpoint with $C$ and therefore lies in $C$; so $n|_C$ is the restriction of
$n$ to $E(G[V(C)])$.  All edges of $\operatorname{supp}n$ at a vertex
$v\in V(C)$ lie in $C$, hence $d_{n|_C}(v)=d_n(v)$, and $n|_C$ is even if $n$
is.  Clearly $\chi_\epsilon(n)=\prod_C\chi_\epsilon(n|_C)$ and
$w(n)=\prod_Cw(n|_C)$, products over the clusters.

\paragraph{The coefficients.}
For a nonempty set $U\subseteq V$ let $\mathcal D_\epsilon(U)$ be the set of
even currents $n$ on $G[U]$ such that $\operatorname{supp}n$ is connected with
$V(\operatorname{supp}n)=U$ (that is, $\operatorname{supp}n$ is a single
cluster covering $U$) and $\chi_\epsilon(n)=-1$, and put
\begin{equation}\label{eq:double-D}
  D_\epsilon(U)=2^{\abs U+1}\sum_{n\in\mathcal D_\epsilon(U)}w(n).
\end{equation}
The series converges by the bound above.  The coefficient $D_\epsilon(U)$
depends only on the couplings on $G[U]$ and on $\epsilon|_{E(G[U])}$, not on
any field.

\begin{theorem}[Two-sheeted identity]\label{thm:double-identity}
Let $G=(V,E)$ be a graph, not necessarily connected, with couplings
$J_e\in[0,\infty)$, and let $H_\epsilon\to G$ be a two-sheeted cover with the
pulled-back couplings.  Then for all $\bh\in\C^V$
\begin{equation}\label{eq:double-identity}
  \ZZ_G(\bh)^2=\sum_{\mathcal U}
  \Bigl(\prod_{U\in\mathcal U}D_\epsilon(U)\Bigr)\,
  \ZZ_{H_{V\setminus\bigcup\mathcal U}}(\cov^*\bh),
\end{equation}
where $\mathcal U$ runs over all families of pairwise disjoint nonempty
subsets of $V$, including the empty family, and
$\bigcup\mathcal U=\bigcup_{U\in\mathcal U}U$.  The empty family contributes
$\ZZ_{H_\epsilon}(\cov^*\bh)$, and $D_\epsilon(U)\ge0$ for every $U$.
\end{theorem}

\begin{proof}
\emph{Step 1: two-replica variables.}  Write $\sigma_v$ and $\sigma'_v$ for the
spins at $v^1$ and $v^2$, and put $s_v=(\sigma_v+\sigma'_v)/2$,
$q_v=(\sigma_v-\sigma'_v)/2$.  This is a bijection from $\{\pm1\}^2$ onto
$\mathcal S=\{(1,0),(-1,0),(0,1),(0,-1)\}$, with inverse $\sigma_v=s_v+q_v$,
$\sigma'_v=s_v-q_v$.  For an edge $e=uv$ with $\epsilon_e=+1$ the two lifts
contribute
$\sigma_u\sigma_v+\sigma'_u\sigma'_v=2(s_us_v+q_uq_v)$ to the energy, and for
$\epsilon_e=-1$ they contribute
$\sigma_u\sigma'_v+\sigma'_u\sigma_v=2(s_us_v-q_uq_v)$.  The field at $v$
contributes $h_v(\sigma_v+\sigma'_v)=2h_vs_v$.  Therefore
\begin{equation}\label{eq:double-replica}
  \ZZ_{H_\epsilon}(\cov^*\bh)=\sum_{(s,q)\in\mathcal S^V}
  \exp\Bigl(2\sum_{e=uv\in E}J_e\bigl(s_us_v+\epsilon_eq_uq_v\bigr)
  +2\sum_{v\in V}h_vs_v\Bigr).
\end{equation}

\emph{Step 2: expansion in even currents.}  Group the terms of
\eqref{eq:double-replica} according to $Q=\{v:s_v=0\}=\{v:q_v\ne0\}$.  For
fixed $Q$, the vectors $s\in\{\pm1\}^{V\setminus Q}$ and $q\in\{\pm1\}^Q$
range independently.  For an edge $e=uv$ the term $s_us_v$ vanishes unless
$u,v\notin Q$, and $q_uq_v$ vanishes unless $u,v\in Q$; edges between $Q$ and
$V\setminus Q$ contribute nothing.  Hence the sum over $s$ and $q$ factorizes
and
\[
  \ZZ_{H_\epsilon}(\cov^*\bh)=\sum_{Q\subseteq V}A_{V\setminus Q}(\bh)\,B_\epsilon(Q),
\]
where for $R\subseteq V$
\begin{align*}
  A_R(\bh)&=\sum_{s\in\{\pm1\}^R}\exp\Bigl(2\sum_{e=uv\in E(G[R])}J_es_us_v
  +2\sum_{v\in R}h_vs_v\Bigr),\\
  B_\epsilon(Q)&=\sum_{q\in\{\pm1\}^Q}\prod_{e=uv\in E(G[Q])}e^{2J_e\epsilon_eq_uq_v},
\end{align*}
with $A_\varnothing=B_\epsilon(\varnothing)=1$.  Expanding each exponential in
$B_\epsilon(Q)$ as a power series and interchanging the finite sum over $q$
with the absolutely convergent sum over currents,
\[
  B_\epsilon(Q)=\sum_{n}\prod_e\frac{(2J_e\epsilon_e)^{n_e}}{n_e!}
  \prod_{v\in Q}\Bigl(\sum_{q_v=\pm1}q_v^{\,d_n(v)}\Bigr)
  =2^{\abs Q}\sum_{n\in\mathcal E(Q)}\chi_\epsilon(n)\,w(n),
\]
since $\sum_{q_v=\pm1}q_v^{d}$ equals $2$ for even $d$ and $0$ for odd $d$.
Thus
\begin{equation}\label{eq:double-expansion}
  \ZZ_{H_\epsilon}(\cov^*\bh)=\sum_{Q\subseteq V}2^{\abs Q}A_{V\setminus Q}(\bh)
  \sum_{n\in\mathcal E(Q)}\chi_\epsilon(n)\,w(n).
\end{equation}
This holds for every graph and every sign vector.  Applied to $G[W]$ and the
cover $H_W\to G[W]$ for $W\subseteq V$, it gives
\begin{equation}\label{eq:double-expansion-W}
  \ZZ_{H_W}(\cov^*\bh)=\sum_{Q\subseteq W}2^{\abs Q}A_{W\setminus Q}(\bh)
  \sum_{n\in\mathcal E(Q)}\chi_\epsilon(n)\,w(n),
\end{equation}
because $G[W][R]=G[R]$ for $R\subseteq W$.  Applied with $\epsilon\equiv+1$,
for which the cover is $G\sqcup G$, it gives
\begin{equation}\label{eq:double-square}
  \ZZ_G(\bh)^2=\sum_{Q\subseteq V}2^{\abs Q}A_{V\setminus Q}(\bh)
  \sum_{n\in\mathcal E(Q)}w(n).
\end{equation}

\emph{Step 3: selecting clusters of sign $-1$.}  In \eqref{eq:double-square},
for each $n$ write, with $\chi_C=\chi_\epsilon(n|_C)$,
\[
  1=\prod_{C}\bigl(\chi_C+2\cdot\mathbf 1[\chi_C=-1]\bigr)
   =\sum_{\mathcal C}2^{\abs{\mathcal C}}\prod_{C\notin\mathcal C}\chi_C ,
\]
where $C$ runs over the clusters of $n$ and $\mathcal C$ over the sets of
clusters of $n$ all of which satisfy $\chi_C=-1$.  (Each factor equals $1$:
it is $\chi_C=1$ if $\chi_C=1$, and $-1+2=1$ if $\chi_C=-1$.)  Hence
\begin{equation}\label{eq:double-omega}
  \ZZ_G(\bh)^2=\sum_{(Q,n,\mathcal C)\in\Omega}\omega(Q,n,\mathcal C),
  \qquad
  \omega(Q,n,\mathcal C)=2^{\abs Q}A_{V\setminus Q}(\bh)\,w(n)\,
  2^{\abs{\mathcal C}}\prod_{C\notin\mathcal C}\chi_\epsilon(n|_C),
\end{equation}
where $\Omega$ is the set of triples with $Q\subseteq V$, $n\in\mathcal E(Q)$
and $\mathcal C$ a set of clusters of $n$ of sign $-1$.  The series converges
absolutely, since a current has at most $\abs V$ clusters and
$\sum_nw(n)<\infty$; so it may be summed in any order.

\emph{Step 4: regrouping.}  Let $\Omega'$ be the set of tuples
$(\mathcal U,Q',n',(n_U)_{U\in\mathcal U})$ in which $\mathcal U$ is a family
of pairwise disjoint nonempty subsets of $V$, $Q'\subseteq
W:=V\setminus\bigcup\mathcal U$, $n'\in\mathcal E(Q')$, and
$n_U\in\mathcal D_\epsilon(U)$ for each $U\in\mathcal U$.  Define
$\Phi\colon\Omega\to\Omega'$ by
\[
  \mathcal U=\{V(C):C\in\mathcal C\},\quad n_{V(C)}=n|_C,\quad
  Q'=Q\setminus\textstyle\bigcup\mathcal U,\quad n'=n|_{E(G[Q'])}.
\]
This is well defined.  The sets $V(C)$ for distinct clusters are disjoint and
nonempty.  The current $n|_C$ is even, its support $C$ is connected with
vertex set $V(C)$, and $\chi_\epsilon(n|_C)=-1$, so
$n|_C\in\mathcal D_\epsilon(V(C))$.  If $v\in Q'$ and $e$ is an edge of
$G[Q]$ at $v$ with $n_e>0$, the other endpoint of $e$ is not in any $V(C)$
with $C\in\mathcal C$, for otherwise $e\in C$ and $v\in V(C)$; so all such
edges lie in $G[Q']$ and $d_{n'}(v)=d_n(v)$ is even.

Conversely, given an element of $\Omega'$, put
$Q=Q'\cup\bigcup\mathcal U$ and let $n$ be the current on $G[Q]$ equal to
$n'$ on $E(G[Q'])$, to $n_U$ on $E(G[U])$, and to $0$ on all other edges.
The pieces $\operatorname{supp}n'$ and $\operatorname{supp}n_U$ have pairwise
disjoint vertex sets, so no edge of one shares an endpoint with an edge of
another.  Hence $n$ is even, its clusters are the clusters of $n'$ together
with the sets $\operatorname{supp}n_U$ (each of which is connected), and with
$\mathcal C=\{\operatorname{supp}n_U\}$ we obtain an element of $\Omega$.  The
two constructions are inverse to each other, so $\Phi$ is a bijection.

Under $\Phi$ we have $\abs Q=\abs{Q'}+\sum_U\abs U$,
$V\setminus Q=W\setminus Q'$, $w(n)=w(n')\prod_Uw(n_U)$,
$\abs{\mathcal C}=\abs{\mathcal U}$, and the clusters not in $\mathcal C$ are
the clusters of $n'$, so that
$\prod_{C\notin\mathcal C}\chi_\epsilon(n|_C)=\chi_\epsilon(n')$.  Therefore
\[
  \omega(Q,n,\mathcal C)=\prod_{U\in\mathcal U}\Bigl(2^{\abs U+1}w(n_U)\Bigr)
  \cdot 2^{\abs{Q'}}A_{W\setminus Q'}(\bh)\,\chi_\epsilon(n')\,w(n').
\]
Summing first over the $n_U\in\mathcal D_\epsilon(U)$, which gives
$\prod_UD_\epsilon(U)$ by \eqref{eq:double-D}, and then over $Q'\subseteq W$
and $n'\in\mathcal E(Q')$, which gives $\ZZ_{H_W}(\cov^*\bh)$ by
\eqref{eq:double-expansion-W}, we obtain \eqref{eq:double-identity} from
\eqref{eq:double-omega}.  For $\mathcal U=\varnothing$ we have $W=V$ and the
term is $\ZZ_{H_\epsilon}(\cov^*\bh)$.  Finally $D_\epsilon(U)\ge0$ because
$w(n)\ge0$ when all $J_e\ge0$.
\end{proof}

The connectivity of $G$ plays no role in Theorem~\ref{thm:double-identity}.
It enters only through the positivity of the coefficient of the whole vertex
set, which we now characterize.

\begin{lemma}[The coefficients]\label{lem:double-coefficients}
Let $J_e\ge0$ for all $e$, let $H_\epsilon\to G$ be a two-sheeted cover and
let $U\subseteq V$ be nonempty.
\begin{enumerate}[label=\textup{(\roman*)}]
\item $D_\epsilon(U)$ does not change under relabelling; it depends only on
the cover $H_U\to G[U]$ and the couplings.
\item If $G[U]$ is disconnected, or if $H_U$ is disconnected, then
$D_\epsilon(U)=0$.  In particular $D_\epsilon(U)=0$ if $\abs U=1$.
\item If $G[U]$ and $H_U$ are connected and $J_e>0$ for all edges of $G[U]$,
then $D_\epsilon(U)>0$.
\end{enumerate}
In particular, if $G$ is connected, $J_e>0$ for all $e\in E$, and
$H_\epsilon$ is connected, then $D_\epsilon(V)>0$.
\end{lemma}

\begin{proof}
(i) A relabelling at $v$ multiplies $\chi_\epsilon(n)$ by $(-1)^{d_n(v)}$ if
$v\in U$ (only edges of $G[U]$ enter $\chi_\epsilon(n)$) and leaves it
unchanged otherwise; for an even current this factor is $1$.  So the set
$\mathcal D_\epsilon(U)$ is unchanged.

(ii) If $n\in\mathcal D_\epsilon(U)$, then $\operatorname{supp}n$ is a
connected set of edges of $G[U]$ with vertex set $U$, so $G[U]$ is connected;
and $U$ contains an endpoint of an edge, so $\abs U\ge2$.  If $G[U]$ is
connected but $H_U$ is not, Lemma~\ref{lem:double-connected} applied to
$H_U\to G[U]$ shows that after relabelling all signs on $E(G[U])$ are $+1$.
Then $\chi_\epsilon(n)=1$ for every current, so $\mathcal D_\epsilon(U)$ is
empty, and by (i) $D_\epsilon(U)=0$ for the original labelling as well.  If
$\abs U=1$, then $G[U]$ is connected and $H_U$ consists of two isolated
vertices.

(iii) By Lemma~\ref{lem:double-connected} applied to $H_U\to G[U]$ there is a
cycle $\Gamma$ of sign $-1$ in $G[U]$.  Let $\mathcal T$ be a spanning tree of
$G[U]$, which exists since $G[U]$ is connected; it has at least one edge,
because $\abs U\ge2$ (for $\abs U=1$ the cover $H_U$ consists of two isolated
vertices).  Let $n=\mathbf 1_\Gamma+2\cdot\mathbf 1_{\mathcal T}$, that
is, $n_e$ is $1$ on the edges of $\Gamma$ not in $\mathcal T$, $3$ on the edges of
$\Gamma$ in $\mathcal T$, $2$ on the other edges of $\mathcal T$, and $0$ elsewhere.
Each vertex meets $0$ or $2$ edges of $\Gamma$, so $d_n(v)$ is even.  The support
$\Gamma\cup\mathcal T$ is connected and has vertex set $U$, because $\mathcal T$
spans $U$ and $\Gamma$ has its vertices in $U$.  Since $\epsilon_e^2=1$ and
$\epsilon_e^3=\epsilon_e$, we get $\chi_\epsilon(n)=\prod_{e\in\Gamma}\epsilon_e=-1$.
Thus $n\in\mathcal D_\epsilon(U)$, and $w(n)>0$ because all couplings on
$G[U]$ are positive.  All terms of \eqref{eq:double-D} are nonnegative, so
$D_\epsilon(U)\ge 2^{\abs U+1}w(n)>0$.
\end{proof}

By Lemma~\ref{lem:double-coefficients}, when all couplings are positive the
sum in \eqref{eq:double-identity} effectively runs over the families
$\mathcal U$ of disjoint sets $U$ for which $G[U]$ and the induced subcover
$H_U$ are connected.

\begin{example}[A triangle and a double edge]\label{ex:double-triangle}
Let $G$ be the triangle with vertices $a,b,c$ and edges $e_1=bc$, $e_2=ca$,
$e_3=ab$ with couplings $J_1,J_2,J_3>0$, and let $\epsilon_{e_1}=\epsilon_{e_2}=+1$,
$\epsilon_{e_3}=-1$.  The cover $H_\epsilon$ is the hexagon
$a^1b^2c^2a^2b^1c^1a^1$, with couplings $J_3,J_1,J_2,J_3,J_1,J_2$ along it.  A
set $U$ with two vertices induces a single edge, whose two lifts are disjoint,
so $D_\epsilon(U)=0$ by Lemma~\ref{lem:double-coefficients}; the same holds for
singletons.  Hence only $\mathcal U=\varnothing$ and $\mathcal U=\{V\}$
contribute.  A current $n=(n_1,n_2,n_3)$ on the triangle is even if and only
if $n_1\equiv n_2\equiv n_3\pmod 2$, and $\chi_\epsilon(n)=(-1)^{n_3}$; so
$\mathcal D_\epsilon(V)$ consists of the currents with all $n_i$ odd, whose
support is the whole triangle.  Therefore \eqref{eq:double-identity} reads
\[
  \ZZ_{G}(\bh)^2=\ZZ_{C_6}(\cov^*\bh)+16\,\sinh(2J_1)\sinh(2J_2)\sinh(2J_3)
  \qquad(\bh\in\C^3).
\]
At $\bh=0$ and $J_i=J$, with $c=\cosh J$ and $s=\sinh J$, this is the
identity $64(c^3+s^3)^2=64(c^6+s^6)+128\,c^3s^3$ between the high-temperature
expansions $\ZZ_G(0)=8(c^3+s^3)$ and $\ZZ_{C_6}(0)=64(c^6+s^6)$.

Similarly, if $G$ has two vertices $a,b$ joined by two parallel edges $e,f$
and $\epsilon_e=+1$, $\epsilon_f=-1$, then $H_\epsilon$ is the $4$-cycle
$a^1b^1a^2b^2a^1$ with alternating couplings $J_e,J_f$, the even currents
with $\chi_\epsilon=-1$ are those with $n_e,n_f$ both odd, and
\[
  \ZZ_G(\bh)^2=\ZZ_{C_4}(\cov^*\bh)+8\,\sinh(2J_e)\sinh(2J_f)
  \qquad(\bh\in\C^2).
\]
In both examples the difference $\ZZ_G(\bh)^2-\ZZ_H(\cov^*\bh)$ is a positive
constant.  In general the terms with $\varnothing\ne\bigcup\mathcal U\ne V$
depend on $\bh$.
\end{example}

\begin{remark}[Real fields]\label{rem:double-real}
For real $\bh$ every partition function in \eqref{eq:double-identity} is
positive.  Hence $\ZZ_{H_\epsilon}(\cov^*\bh)\le\ZZ_G(\bh)^2$, which is the
two-sheeted case of Ruozzi's inequality \cite{Ruozzi12}, and the inequality
is strict when $G$ is connected, all $J_e>0$ and $H_\epsilon$ is connected,
since then the term $D_\epsilon(V)$ is positive by
Lemma~\ref{lem:double-coefficients}.
\end{remark}

\subsection{The strict comparison}\label{sec:double-strict}

For a direction $\lam$ on $V$ we write $\cov^*\lam$ for the pulled-back
direction, $(\cov^*\lam)_x=\lambda_{\cov(x)}$.  We first record that induced
subgraphs cannot have an earlier first zero.

\begin{lemma}[Induced subgraphs]\label{lem:double-subgraph}
Let $H$ be a graph with couplings $J_e\ge0$, let $\boldsymbol\mu$ be a
direction on $V(H)$, and let $X\subseteq V(H)$.  Then
$\ZZ_{H[X]}(it\boldsymbol\mu|_X)>0$ for $0\le t<\tz_H(\boldsymbol\mu)$ and
$\ZZ_{H[X]}(it\boldsymbol\mu|_X)\ge0$ for $0\le t\le\tz_H(\boldsymbol\mu)$.
\end{lemma}

\begin{proof}
Let $0\le t<\tz_H(\boldsymbol\mu)$.  Then $t\boldsymbol\mu\in\Kreg_H$ by the
definition of the first region, and Lemma~\ref{lem:setup-induced}, applied
with $U=V(H)\setminus X$, so that $H-U=H[X]$, gives
$t\boldsymbol\mu|_X\in\Kreg_{H[X]}$; in
particular $\ZZ_{H[X]}(it\boldsymbol\mu|_X)>0$.  The second assertion follows
by continuity in $t$.
\end{proof}

\begin{theorem}[Strict comparison for two sheets]\label{thm:double-strict}
Let $G$ be a connected graph with couplings $\bJ\in(0,\infty)^E$, let
$\lam\in[0,\infty)^V\setminus\{0\}$ be a direction (for instance
$\lam=\ones$; zero coordinates are allowed), and let $\cov\colon H\to G$ be a
two-sheeted cover with the pulled-back couplings.
\begin{enumerate}[label=\textup{(\roman*)}]
\item If $H$ is connected, then for $0\le t\le\tz_H(\cov^*\lam)$
\begin{equation}\label{eq:double-lower}
  \ZZ_G(it\lam)^2\ \ge\ \ZZ_H(it\,\cov^*\lam)+D_\epsilon(V)\ \ge\ D_\epsilon(V)\ >\ 0,
\end{equation}
and consequently $\tz_H(\cov^*\lam)<\tz_G(\lam)$.
\item If $H$ is disconnected, then $\ZZ_H(\cov^*\bh)=\ZZ_G(\bh)^2$ for all
$\bh$, and $\tz_H(\cov^*\lam)=\tz_G(\lam)$.
\end{enumerate}
\end{theorem}

\begin{proof}
Write $H=H_\epsilon$ for a labelling of the fibres.

(i) Apply Theorem~\ref{thm:double-identity} with $\bh=it\lam$, so that
$\cov^*\bh=it\,\cov^*\lam$.  Each $\ZZ_G(it\lam)$ and
$\ZZ_{H_W}(it\,\cov^*\lam)$ is real by Section~\ref{sec:setup-conventions}
(spin-flip symmetry and real couplings).  Let $0\le t\le\tz_H(\cov^*\lam)$.
For every $W\subseteq V$, the induced subcover $H_W$ is the induced subgraph
$H[\cov^{-1}(W)]$, so Lemma~\ref{lem:double-subgraph} with
$\boldsymbol\mu=\cov^*\lam$ gives $\ZZ_{H_W}(it\,\cov^*\lam)\ge0$; for
$W=\varnothing$ the value is $1$.  All coefficients in
\eqref{eq:double-identity} are nonnegative.  Keeping only the families
$\mathcal U=\varnothing$ and $\mathcal U=\{V\}$, the latter with
$W=\varnothing$, we obtain the first inequality in \eqref{eq:double-lower};
the second holds because $\ZZ_H(it\,\cov^*\lam)\ge0$; and $D_\epsilon(V)>0$ by
Lemma~\ref{lem:double-coefficients}, since $G$ and $H$ are connected and all
couplings are positive.  Hence $\ZZ_G(it\lam)\ne0$ for
$0\le t\le\tz_H(\cov^*\lam)$, so $\tz_G(\lam)>\tz_H(\cov^*\lam)$.

(ii) By Lemma~\ref{lem:double-connected}, after relabelling $H\cong G\sqcup G$
over $G$, and the pulled-back fields and couplings are those of two copies of
$G$.
\end{proof}

With $\lam=\ones$ (so that $\cov^*\lam=\ones$), part~(i) is the first
assertion of Theorem~\ref{thm:A}.  The strictness comes only from the term
$D_\epsilon(V)$.  The lower bound \eqref{eq:double-lower} does not depend on
$t$; for instance, for the hexagon over the triangle of
Example~\ref{ex:double-triangle} it gives
$\ZZ_G(it\ones)^2\ge16\prod_i\sinh(2J_i)$ for
$0\le t\le\tz_{C_6}$.

\subsection{Towers and \texorpdfstring{$2$}{2}-groups}\label{sec:double-towers}

A \emph{tower of two-sheeted covers} over $G$ is a sequence of graphs and maps
\[
  H=K_0\xrightarrow{\ \rho_1\ }K_1\xrightarrow{\ \rho_2\ }\cdots
  \xrightarrow{\ \rho_r\ }K_r=G,\qquad r\ge1,
\]
in which every $\rho_i$ is a two-sheeted cover.  The composite of covers is a
cover, so $H\to G$ is a cover with $2^r$ sheets; all $K_i$ are graphs without
loops, and we give each $K_i$ the couplings and the direction pulled back from
$G$, which agree with those pulled back step by step.

\begin{corollary}[Towers]\label{cor:double-tower}
Let $G$ be a connected graph with couplings $\bJ\in(0,\infty)^E$, let
$\lam\in[0,\infty)^V\setminus\{0\}$, and let $H=K_0\to\cdots\to K_r=G$ be a tower of
two-sheeted covers.  Then $\tz_H(\cov^*\lam)\le\tz_G(\lam)$, where
$\cov\colon H\to G$ is the composite.  If $H$ is connected, then
$\tz_H(\cov^*\lam)<\tz_G(\lam)$.
\end{corollary}

\begin{proof}
Write $\lam_i$ for the direction pulled back to $K_i$, and $\cov_i\colon
K_i\to G$ for the composite cover.  All couplings of $K_i$ are positive.
Every connected component of $K_i$ is a cover of the connected graph $G$ by
Lemma~\ref{lem:components}, applied to $\cov_i$, so it meets every fibre of
$\cov_i$; since $\lam\ne0$, the direction $\lam_i$ is nonzero on every
component of $K_i$.

Suppose first that $H$ is connected.  Each $\rho_i$ is surjective, since its
fibres are nonempty, so the composite $K_0\to K_i$ is a surjective graph map.
The image of a connected graph under a surjective graph map is connected, so
every $K_i$ is connected.  Thus $\rho_i\colon K_{i-1}\to K_i$ is a connected
two-sheeted cover of a connected graph, and
Theorem~\ref{thm:double-strict}(i) gives
$\tz_{K_{i-1}}(\lam_{i-1})<\tz_{K_i}(\lam_i)$ for $i=1,\dots,r$.  Chaining these
$r\ge1$ strict inequalities gives the claim.

In general, fix $i$ and let $C$ be a connected component of $K_i$.  The
restriction of $\rho_i$ to $\rho_i^{-1}(C)$ is a two-sheeted cover of $C$, and
$\rho_i^{-1}(C)$ is a union of components of $K_{i-1}$.  By
Theorem~\ref{thm:double-strict}, applied to $C$ (connected, with positive
couplings, and with the direction $\lam_i|_C\ne0$),
$\tz_{\rho_i^{-1}(C)}(\lam_{i-1})\le\tz_C(\lam_i)$.  The direction
$\lam_{i-1}$ is nonzero on every component of $K_{i-1}$, and $\lam_i$ on
every component of $K_i$, as shown above, so by Lemma~\ref{lem:components}
\[
  \tz_{K_{i-1}}(\lam_{i-1})=\min_C\tz_{\rho_i^{-1}(C)}(\lam_{i-1})
  \le\min_C\tz_C(\lam_i)=\tz_{K_i}(\lam_i),
\]
the minima over the components $C$ of $K_i$.  Chaining over $i$ gives
$\tz_H(\cov^*\lam)\le\tz_G(\lam)$.
\end{proof}

Thus in a tower the inequality is strict whenever the whole cover $H$ is
connected, and in general it is only the weak inequality: for a disconnected
$H$ equality can occur, for example for the trivial cover.

To pass from $2$-groups to towers we use quotients of a cover by invariant
partitions of the fibre.  Let $G$ be connected and let $\cov\colon H\to G$ be
an $m$-sheeted cover, described as in Section~\ref{sec:setup-covers} by a
spanning tree $\mathcal T$, an orientation of each edge, and permutations
$\tau_e\in S_m$, where we put $\tau_e=\mathrm{id}$ for $e\in\mathcal T$.  Thus
$H$ has vertex set $V\times[m]$, $[m]=\{1,\dots,m\}$, and for each edge $e$
oriented from $u$ to $v$ and each $j\in[m]$ an edge $(e,j)$ joining $(u,j)$
and $(v,\tau_e(j))$.  Let $P$ be the monodromy group, generated by the
$\tau_e$.  A partition $\mathcal P$ of $[m]$ is \emph{invariant} if every
$\tau_e$, and hence every element of $P$, maps blocks of $\mathcal P$ onto
blocks of $\mathcal P$.  For an invariant partition $\mathcal P$ define the
graph $G_{\mathcal P}$ with vertex set $V\times\mathcal P$ and, for each edge
$e$ oriented from $u$ to $v$ and each block $\beta\in\mathcal P$, an edge
$(e,\beta)$ joining $(u,\beta)$ and $(v,\tau_e(\beta))$.  For the partition
into singletons $G_{\mathcal P}=H$, and for the partition with one block
$G_{\mathcal P}=G$.

\begin{lemma}[Quotient covers]\label{lem:double-quotient}
Let $\mathcal P$ and $\mathcal Q$ be invariant partitions of $[m]$ such that
every block of $\mathcal Q$ is the union of exactly two blocks of
$\mathcal P$.  For $\beta\in\mathcal P$ let $\hat\beta$ be the block of
$\mathcal Q$ containing $\beta$.  Then
\[
  \phi\colon G_{\mathcal P}\to G_{\mathcal Q},\qquad
  (x,\beta)\mapsto(x,\hat\beta),\quad (e,\beta)\mapsto(e,\hat\beta),
\]
is a two-sheeted cover, and composing it with the projection
$G_{\mathcal Q}\to G$, $(x,\gamma)\mapsto x$, gives the projection
$G_{\mathcal P}\to G$.
\end{lemma}

\begin{proof}
Let $e$ be oriented from $u$ to $v$.  Since $\tau_e(\beta)\subseteq
\tau_e(\hat\beta)$ and $\tau_e(\hat\beta)$ is a block of $\mathcal Q$, we have
$\widehat{\tau_e(\beta)}=\tau_e(\hat\beta)$.  So $\phi$ maps the endpoints
$(u,\beta),(v,\tau_e(\beta))$ of $(e,\beta)$ to the endpoints
$(u,\hat\beta),(v,\tau_e(\hat\beta))$ of $(e,\hat\beta)$, and $\phi$ is a graph
map.  In $G_{\mathcal P}$, the edges at a vertex $(x,\beta)$ are the edges
$(e,\beta)$ for the edges $e$ of $G$ oriented out of $x$ and the edges
$(e,\tau_e^{-1}(\beta))$ for the edges $e$ oriented into $x$; since $G$ has no
loops this is exactly one edge for each edge $e$ of $G$ at $x$.  The same
description holds in $G_{\mathcal Q}$, and $\phi$ maps the edge at
$(x,\beta)$ indexed by $e$ to the edge at $(x,\hat\beta)$ indexed by $e$
(note $\widehat{\tau_e^{-1}(\beta)}=\tau_e^{-1}(\hat\beta)$ as above).  Hence
$\phi$ is a bijection from the edges at $(x,\beta)$ onto the edges at
$\phi(x,\beta)$, so it is a cover.  The fibre over $(x,\gamma)$ is
$\{(x,\beta):\beta\subseteq\gamma\}$, which has two elements.  The last
assertion is clear.
\end{proof}

\begin{lemma}[Subgroup chains in $2$-groups]\label{lem:double-chain}
Let $P$ be a finite $2$-group and $S\le P$ a subgroup.  Then there are
subgroups $S=P_0<P_1<\dots<P_r=P$ with $[P_i:P_{i-1}]=2$ for all $i$.
\end{lemma}

\begin{proof}
It suffices to show that every proper subgroup $R<P$ is contained in a
subgroup $R'$ with $[R':R]=2$; then one builds the chain upward from $S$, and
it reaches $P$ because the orders increase.  Let $R$ act on the set $P/R$ of
left cosets by left multiplication.  The orbits have sizes dividing $\abs R$,
hence powers of $2$, so the number of fixed cosets is congruent to
$\abs{P/R}=[P:R]$ modulo $2$, which is even.  The coset $R$ is fixed, so there
is another fixed coset $gR\ne R$.  Then $RgR=gR$, so $g^{-1}Rg\subseteq R$,
hence $g^{-1}Rg=R$ by finiteness, and $g$ lies in the normalizer $N$ of $R$ but not in $R$.  The quotient $N/R$
is a nontrivial $2$-group and so contains an element of order $2$ (a suitable
power of any nonidentity element).  Its preimage $R'$ in $N$ satisfies
$[R':R]=2$.
\end{proof}

\begin{corollary}[Monodromy $2$-groups]\label{cor:double-2group}
Let $G$ be a connected graph with couplings $\bJ\in(0,\infty)^E$, let
$\lam\in[0,\infty)^V\setminus\{0\}$, and let $\cov\colon H\to G$ be a connected cover with
$m\ge2$ sheets whose monodromy group $P$ is a $2$-group.  Then $H$ is the top
of a tower of two-sheeted covers over $G$, and
$\tz_H(\cov^*\lam)<\tz_G(\lam)$.
\end{corollary}

\begin{proof}
Since $H$ is connected, $P$ is transitive on $[m]$.  Let $S$ be the stabilizer
of $1$, and choose a chain $S=P_0<\dots<P_r=P$ as in
Lemma~\ref{lem:double-chain}.  For each $i$ let $\mathcal P_i$ be the
partition of $[m]$ into the sets $gP_i(1)=\{gp(1):p\in P_i\}$, $g\in P$.  These
sets form a partition: if $gp(1)=g'p'(1)$ then $p^{-1}g^{-1}g'p'\in S\subseteq
P_i$, so $g^{-1}g'\in P_i$ and $g'P_i(1)=gP_i(1)$; and by transitivity they
cover $[m]$.  The partition is invariant, since $k\cdot gP_i(1)=(kg)P_i(1)$ for
$k\in P$.  The block $gP_i(1)$ is the image under $g$ of the orbit of $1$
under $P_i$, whose stabilizer in $P_i$ is $S$; so every block of $\mathcal P_i$
has $[P_i:S]$ elements.  Thus $\mathcal P_0$ is the partition into singletons
and $\mathcal P_r=\{[m]\}$, because $[P:S]=m$.  Since $P_{i-1}\subseteq P_i$,
every block $gP_i(1)$ is the union of the blocks $gpP_{i-1}(1)$, $p\in P_i$,
and it consists of $[P_i:S]/[P_{i-1}:S]=2$ blocks of $\mathcal P_{i-1}$.  By
Lemma~\ref{lem:double-quotient},
\[
  H=G_{\mathcal P_0}\to G_{\mathcal P_1}\to\cdots\to G_{\mathcal P_r}=G
\]
is a tower of two-sheeted covers whose composite is $\cov$.  Here $r\ge1$
because $m=[P:S]=2^r\ge2$.  Corollary~\ref{cor:double-tower} applies, and $H$
is connected.
\end{proof}

\begin{corollary}[A gap that is uniform in the number of sheets]
\label{cor:double-gap}
Let $G$ be a connected graph that is not a tree, with couplings
$\bJ\in(0,\infty)^E$, and let $\lam\in[0,\infty)^V\setminus\{0\}$.  Up to
isomorphism over $G$ there are finitely many connected two-sheeted covers
$\varpi\colon K\to G$, and at least one.  Put
\[
  \delta_2(G,\bJ,\lam)=\tz_G(\lam)-\max_{K}\tz_K(\varpi^*\lam)>0,
\]
the maximum being over these covers.  Then
\[
  \tz_H(\cov^*\lam)\le\tz_G(\lam)-\delta_2(G,\bJ,\lam)
\]
for every cover $\cov\colon H\to G$ that is a composition of two-sheeted
covers and is not trivial, in particular for every connected cover with at
least two sheets whose monodromy group is a $2$-group.  The number of sheets
is arbitrary.  For fixed $\lam$ the function
$\bJ\mapsto\delta_2(G,\bJ,\lam)$ is continuous on $(0,\infty)^E$, hence bounded
below by a positive constant on every compact subset.
\end{corollary}

\begin{proof}
Fix a spanning tree of $G$ and an orientation of the edges outside it.  By
Section~\ref{sec:setup-covers} a two-sheeted cover is determined, up to
isomorphism over $G$, by the set of edges outside the tree that carry the
transposition, and it is connected if and only if this set is nonempty.
Since $G$ is not a tree there is such an edge, and there are finitely many
such sets.  For each of the resulting covers
$\tz_K(\varpi^*\lam)<\tz_G(\lam)$ by Theorem~\ref{thm:double-strict}, so
$\delta_2>0$.

Let first $H=K_0\to\cdots\to K_r=G$ be a tower of two-sheeted covers with $H$
connected and $r\ge1$.  As in the proof of Corollary~\ref{cor:double-tower}
every $K_i$ is connected.  Thus $K=K_{r-1}$ is a connected two-sheeted cover
of $G$, with covering map $\varpi$ say.  If $r=1$, then $H=K$.  If $r\ge2$,
then $H\to K$ is a tower of $r-1$ two-sheeted covers of the connected graph
$K$, whose couplings are positive and on which $\varpi^*\lam$ is a direction
(Lemma~\ref{lem:components}), and Corollary~\ref{cor:double-tower}, applied to
this tower, gives $\tz_H(\cov^*\lam)\le\tz_K(\varpi^*\lam)$.  In both cases
$\tz_H(\cov^*\lam)\le\tz_K(\varpi^*\lam)$, and
$\tz_K(\varpi^*\lam)\le\tz_G(\lam)-\delta_2$ by the definition of $\delta_2$.

Now let $H=K_0\to\cdots\to K_r=G$ be any tower of two-sheeted covers such
that $H\to G$ is not trivial, and let $H_1$ be a connected component of $H$
with at least two sheets over $G$.  Let $C_i$ be the connected component of
$K_i$ that contains the image of $H_1$; thus $C_0=H_1$ and $C_r=G$.  The map
$K_{i-1}\to K_i$ sends $C_{i-1}$ into $C_i$, and $C_{i-1}$ is a connected
component of the preimage of $C_i$, so $C_{i-1}\to C_i$ is a cover of the
connected graph $C_i$ by Lemma~\ref{lem:components}; it has one or two
sheets, and not all these numbers are one because $H_1$ has at least two
sheets over $G$.
Omitting the steps with one sheet, which are isomorphisms, we obtain a tower
of connected two-sheeted covers from $H_1$ to $G$ with at least one step.  By
the first case and Lemma~\ref{lem:components},
$\tz_H(\cov^*\lam)\le\tz_{H_1}(\cov^*\lam)\le\tz_G(\lam)-\delta_2$.
The case of a $2$-group is Corollary~\ref{cor:double-2group}.

The functions
$\bJ\mapsto\tz_G(\bJ,\lam)$ and $\bJ\mapsto\tz_K(\varpi^*\bJ,\varpi^*\lam)$ are
continuous on $(0,\infty)^E$ by Lemma~\ref{lem:continuity}, since the
pulled-back couplings $\varpi^*\bJ$ depend linearly on $\bJ$ and the finitely
many covers $K$ do not depend on $\bJ$; and a maximum of finitely many
continuous functions is continuous.
\end{proof}

\begin{proof}[Proof of Theorem~\ref{thm:A}]
Take $\lam=\ones$, so that all pulled-back directions are $\ones$.  The first
assertion is Theorem~\ref{thm:double-strict}(i).  The assertion for connected
covers that are compositions of two-sheeted covers is the strict part of
Corollary~\ref{cor:double-tower}, and the assertion for connected covers with
a $2$-group as monodromy group is Corollary~\ref{cor:double-2group}; here the
cover is assumed nontrivial, that is, $m\ge2$, since for $m=1$ the monodromy
group is trivial and $H=G$.
\end{proof}

\begin{remark}[General directions]\label{rem:double-integer}
Theorem~\ref{thm:double-strict} and Corollaries~\ref{cor:double-tower}
and~\ref{cor:double-2group} hold for every direction
$\lam\in[0,\infty)^V\setminus\{0\}$, $h_v=it\lambda_v$, including directions
with zero coordinates, and not only for the common field.  The identity
\eqref{eq:double-identity} holds for independent complex fields, so only its
specialization changes; the inputs used on the imaginary axis are
Lemma~\ref{lem:double-subgraph} (that is, Lemma~\ref{lem:setup-induced}) for
the pulled-back direction $\cov^*\lam$, the
reality of $\ZZ_G(it\lam)$ and of the partition functions of the induced
subcovers, and the positivity of $D_\epsilon(V)$, which does not depend on the
direction.  The case $\lam=\ones$ is Theorem~\ref{thm:A}.
\end{remark}

\providecommand{\lhpK}{\mathcal K}%
\providecommand{\lhpL}{\mathcal L}%
\providecommand{\lhpY}{\mathcal Y}%
\providecommand{\lhpeta}{\boldsymbol\eta}%
\providecommand{\lhpKK}{\mathbf K}%

\section{Zeros in the left half-plane}\label{sec:left}

In this section we prove Theorem~\ref{thm:B}.  The starting point is an
expansion of $-\log\ZZ$ around zero couplings and the imaginary field
$i\pi/4$ at every vertex.  Its coefficients are given by a signed count of
connected spanning subgraphs of a ``contact graph'' and are nonnegative
(Section~\ref{sec:left-contact}).  A parity argument shows that the
coefficients of a cover, with one marked lift, dominate those of the base
(Section~\ref{sec:left-expansion}).  This yields a comparison of two-point
functions, from which we obtain the first statement of Theorem~\ref{thm:B}
by deleting all lifts of one edge and restoring one of them
(Section~\ref{sec:left-one-lift}).  Truncating the expansion at a finite order
localizes the argument to a neighbourhood of bounded size of a lifted cycle;
this gives the uniform gap and the open neighbourhood of
Theorem~\ref{thm:B} (Section~\ref{sec:left-uniform}).  We then apply the
results to graphs with pendant leaves and to graphs with subdivided edges and
attached trees (Section~\ref{sec:left-core}), and to the two-row torus
(Section~\ref{sec:left-torus}).

\paragraph{Conventions for this section.}
In Sections~\ref{sec:left-contact} and~\ref{sec:left-expansion} a graph $X$
need not be connected, and couplings satisfy $J_e\ge0$.  When the couplings
vary we write $\ZZ_X(\bJ;\bh)$ and $F_X(\bJ;\by)=\ZZ_X(\bJ;i\by)$.  The function
$F_X$ is entire in $(\bJ,\by)\in\C^E\times\C^V$, and real for real arguments.
For real $\bJ,\by$ with $F_X(\bJ;\by)\ne0$ and a function $g$ of the spins put
\[
  \avg{g}_{X,\bJ,\by}
  =\frac1{F_X(\bJ;\by)}\sum_{\sigma\in\{\pm1\}^V}g(\sigma)\,
  \exp\Bigl(\sum_{e=ab}J_e\sigma_a\sigma_b+i\sum_{v}y_v\sigma_v\Bigr).
\]
The global spin flip $\sigma\mapsto-\sigma$ replaces every weight by its
complex conjugate.  Hence $\avg g$ is real when $g$ is even and purely
imaginary when $g$ is odd.  We write
\[
  c_X(a,b)=c_X(a,b;\bJ,\by)=\avg{\sigma_a\sigma_b}_{X,\bJ,\by}\in\R,\qquad
  \avg{\sigma_a}_{X,\bJ,\by}=i\,M_{X,a}(\bJ,\by),
\]
so that $M_{X,a}=-\partial_{y_a}\log F_X$ is the imaginary magnetization of
Lemma~\ref{lem:nonneg-expansion}.  Pullbacks along a cover $\cov$ are denoted
$\cov^*\bJ$, $\cov^*\by$, $\cov^*\lam$.  For an edge $e=ab$ the identity
$e^{J_e\sigma_a\sigma_b}=\cosh J_e\,(1+\tanh J_e\,\sigma_a\sigma_b)$ gives, whenever
$F_{X-e}(\bJ;\by)\ne0$,
\begin{equation}\label{eq:left-one-edge}
  F_X(\bJ;\by)=\cosh J_e\;F_{X-e}(\bJ;\by)\,
  \bigl(1+\tanh J_e\;c_{X-e}(a,b;\bJ,\by)\bigr).
\end{equation}

Finally, for $\by\in[0,\infty)^V\setminus\{0\}$ we have $\by\in\Kreg_X(\bJ)$ if
and only if $\tz_X(\bJ,\by)>1$, where $\by$ is used as a field direction.
Together with Theorem~\ref{thm:cjn} and Lemma~\ref{lem:direction}(i) this
shows that the first region shrinks neither when coordinates of $\by$ are
decreased nor when couplings are decreased:
\begin{equation}\label{eq:left-region-monotone}
  \by\in\Kreg_X(\bJ),\quad 0\le\by'\le\by,\quad 0\le\bJ'\le\bJ
  \quad\Longrightarrow\quad \by'\in\Kreg_X(\bJ').
\end{equation}
Neither statement requires $X$ to be connected or the couplings to be positive.

\subsection{The contact coefficient}\label{sec:left-contact}

Let $Q$ be a simple graph on the vertex set $[p]=\{1,\dots,p\}$, $p\ge1$.  Put
\begin{equation}\label{eq:left-K}
  \lhpK(Q)=(-1)^{p-1}\sum_{\substack{A\subseteq E(Q)\\ ([p],A)\ \text{connected}}}(-2)^{\abs A}.
\end{equation}
Thus $\lhpK(Q)=1$ if $p=1$, and $\lhpK(Q)=0$ if $Q$ is disconnected.  The
value depends only on the isomorphism class of $Q$.  For an edge $ij$ of $Q$
let $Q-ij$ be $Q$ with $ij$ deleted, and let $Q/ij$ be the simple graph on
$([p]\setminus\{i,j\})\cup\{*\}$ in which two old vertices are adjacent as in
$Q$, and an old vertex $k$ is adjacent to $*$ if and only if $k$ is adjacent in
$Q$ to exactly one of $i$ and $j$.  In other words, $Q/ij$ is obtained by
contracting $ij$, discarding the resulting loop, and deleting every pair of
parallel edges.

\begin{lemma}[Deletion and contraction]\label{lem:left-deletion-contraction}
For every edge $ij$ of $Q$,
\begin{equation}\label{eq:left-del-con}
  \lhpK(Q)=\lhpK(Q-ij)+2\,\lhpK(Q/ij).
\end{equation}
Consequently $\lhpK(Q)\ge0$ for every simple graph $Q$.
\end{lemma}

\begin{proof}
Split the sets $A$ in \eqref{eq:left-K} according to whether $ij\in A$.  The
sets with $ij\notin A$ are exactly the connected spanning edge sets of $Q-ij$,
and they contribute $\lhpK(Q-ij)$.

Let $ij\in A$ and $A'=A\setminus\{ij\}$.  Contracting $ij$ maps $E(Q)\setminus\{ij\}$
onto the edges of a multigraph $Q'$ on $([p]\setminus\{i,j\})\cup\{*\}$.  Since $Q$
is simple, the edges of $Q'$ form bundles of size one or two: a bundle of
size two consists of $ik$ and $jk$ for a vertex $k$ adjacent to both $i$ and $j$.
The graph $([p],A)$ is connected if and only if the image of $A'$ is a
connected spanning edge set of $Q'$, and this depends only on which bundles
meet $A'$.  For a bundle of size $k$, the nonempty subsets $S$ of the bundle
contribute $\sum_{S\ne\varnothing}(-2)^{\abs S}=(1-2)^k-1$, which is $-2$ for
$k=1$ and $0$ for $k=2$.  Hence the bundles of size two drop out, and the sum
over $A\ni ij$ equals
\[
  (-1)^{p-1}(-2)\sum_{\substack{A''\subseteq E(Q/ij)\\ \text{connected spanning}}}(-2)^{\abs{A''}}
  =2\,(-1)^{p-2}\sum_{A''}(-2)^{\abs{A''}}=2\,\lhpK(Q/ij),
\]
since $Q/ij$ has $p-1$ vertices.  This proves \eqref{eq:left-del-con}.  The
nonnegativity follows by induction on $\abs{E(Q)}$: a graph without edges has
$\lhpK\in\{0,1\}$, and both graphs on the right of \eqref{eq:left-del-con} have
fewer edges than $Q$.
\end{proof}

The inequality $\lhpK(Q)\ge0$ is a special case of a theorem of Jackson and
Sokal on the signs of the coefficients of the multivariate Tutte polynomial
$Z_Q(q,\mathbf v)=\sum_{A\subseteq E(Q)}q^{k(A)}\prod_{e\in A}v_e$, where
$k(A)$ is the number of components of $([p],A)$: by
\cite[Theorem~4.1(a)]{JacksonSokal09}, if $-2\le v_e\le0$ for all edges of a
loopless graph on $p$ vertices, then $(-1)^{p-1}$ times the coefficient of
$q$ is nonnegative, and $\lhpK(Q)$ is this number for $v_e=-2$.  We have
included the short proof because the identity \eqref{eq:left-del-con} is in
the form used here.

The next lemma is the combinatorial heart of the section.  It compares the
contact coefficient of a ``base'' graph with an average of contact coefficients
of ``lifted'' graphs, under a parity condition only; no perfect matchings or
symmetries are used.

\begin{lemma}[Parity lemma]\label{lem:left-parity}
Let $p\ge1$ and let $S_1,\dots,S_p$ be nonempty finite sets.  For $i\ne j$ let
$A_{ij}\colon S_i\times S_j\to\{0,1\}$ be relations with
$A_{ji}(b,a)=A_{ij}(a,b)$, and suppose that there are $b_{ij}=b_{ji}\in\{0,1\}$
such that every row sum $\sum_{b\in S_j}A_{ij}(a,b)$ and every column sum
$\sum_{a\in S_i}A_{ij}(a,b)$ is congruent to $b_{ij}$ modulo $2$.  Let $Q$ be the
graph on $[p]$ with $ij\in E(Q)$ if and only if $b_{ij}=1$, and for a
selection $s=(s_1,\dots,s_p)\in\prod_iS_i$ let $Q_s$ be the graph on $[p]$ with
$ij\in E(Q_s)$ if and only if $A_{ij}(s_i,s_j)=1$.  Then there are finitely
many finite multisets $R_1,\dots,R_r$ of selections, with multiplicity
functions $n_\ell(s)$, and weights $d_\ell\ge0$ such that
\begin{equation}\label{eq:left-parity-family}
  \sum_\ell d_\ell=\lhpK(Q),\qquad
  \sum_\ell d_\ell\,n_\ell(s)\le\lhpK(Q_s)\ \ \text{for all }s,\qquad
  \sum_{s:\,s_i=a}n_\ell(s)\ \text{is odd}
\end{equation}
for all $\ell$, all $i\in[p]$ and all $a\in S_i$.  In particular, for every
$i\in[p]$ and every $a\in S_i$,
\begin{equation}\label{eq:left-parity}
  \sum_{s\in\prod_kS_k:\ s_i=a}\lhpK(Q_s)\ \ge\ \lhpK(Q).
\end{equation}
\end{lemma}

\begin{proof}
The inequality \eqref{eq:left-parity} follows from \eqref{eq:left-parity-family}:
summing the pointwise bound over $s$ with $s_i=a$ gives
$\sum_{s_i=a}\lhpK(Q_s)\ge\sum_\ell d_\ell\sum_{s_i=a}n_\ell(s)\ge\sum_\ell d_\ell=\lhpK(Q)$,
because an odd number is at least one.

We prove \eqref{eq:left-parity-family} by induction on the pair
$(p,\abs{E(Q)})$ in lexicographic order.  If $p=1$, take the single multiset
containing every element of $S_1$ once, with weight $1$; then
$\lhpK(Q)=\lhpK(Q_s)=1$.  If $p\ge2$ and $Q$ is disconnected, then
$\lhpK(Q)=0$ and the empty family works, since $\lhpK(Q_s)\ge0$ by
Lemma~\ref{lem:left-deletion-contraction}.

Let $Q$ be connected with $p\ge2$ and choose an edge $ij$ of $Q$, so $b_{ij}=1$.

\emph{Deletion.}  Replace $A_{ij}$ by the zero relation.  The new system
satisfies the hypotheses with $b_{ij}$ replaced by $0$, its base graph is
$Q-ij$, and its graph at $s$ is $Q_s-ij$.  By induction there is a family
$(R'_\ell,d'_\ell)$ with $\sum d'_\ell=\lhpK(Q-ij)$,
$\sum d'_\ell n'_\ell(s)\le\lhpK(Q_s-ij)$, and the parity condition.

\emph{Contraction.}  Merge $i$ and $j$ into one label $*$ with state set
$S_*=\{(a,b)\in S_i\times S_j: A_{ij}(a,b)=1\}$.  It is nonempty because row
sums of $A_{ij}$ are odd.  For $k\ne i,j$ define
$A_{*k}((a,b),c)\equiv A_{ik}(a,c)+A_{jk}(b,c)\pmod2$, and keep the other
relations.  For fixed $(a,b)$ the row sum is congruent to $b_{ik}+b_{jk}$.  For
fixed $c\in S_k$ the column sum is
\[
  \sum_{(a,b)\in S_*}\bigl(A_{ik}(a,c)+A_{jk}(b,c)\bigr)
  =\sum_{a}A_{ik}(a,c)\,\#\{b:(a,b)\in S_*\}+\sum_bA_{jk}(b,c)\,\#\{a:(a,b)\in S_*\},
\]
and both counts are odd (they are a row sum and a column sum of $A_{ij}$), so the
column sum is also congruent to $b_{ik}+b_{jk}$.  Hence the contracted system
satisfies the hypotheses, its base graph is $Q/ij$, it has $p-1$ labels, and for
a selection $s$ with $A_{ij}(s_i,s_j)=1$ and the corresponding contracted
selection $s'$ (with $s'_*=(s_i,s_j)$) its graph is $Q_s/ij$.  By induction there
is a family $(R''_\ell,d''_\ell)$ for it with $\sum d''_\ell=\lhpK(Q/ij)$,
$\sum d''_\ell n''_\ell(s')\le\lhpK(Q_s/ij)$, and the parity condition.

\emph{Combination.}  Take the family $(R'_\ell,d'_\ell)$ together with the
multisets $R''_\ell$, each contracted selection $s'$ replaced by the
corresponding selection $s$, with weights $2d''_\ell$.  The total weight is
$\lhpK(Q-ij)+2\lhpK(Q/ij)=\lhpK(Q)$ by \eqref{eq:left-del-con}.  The parity
condition holds for the first part.  For the second part and a label
$k\ne i,j$ it is inherited; for the label $i$ and $a\in S_i$,
\[
  \sum_{s:\,s_i=a}n(s)=\sum_{b:\,(a,b)\in S_*}\ \sum_{s':\,s'_*=(a,b)}n''(s')
\]
is a sum of an odd number of odd numbers, hence odd, and similarly for $j$.
For the pointwise bound, let $s$ be a selection.  If $A_{ij}(s_i,s_j)=0$, only
the first part contributes, and $Q_s-ij=Q_s$, so the bound is
$\lhpK(Q_s)$.  If $A_{ij}(s_i,s_j)=1$, both parts contribute and the sum is at
most $\lhpK(Q_s-ij)+2\lhpK(Q_s/ij)=\lhpK(Q_s)$ by \eqref{eq:left-del-con}.
\end{proof}

\begin{remark}
The hypothesis forces $\abs{S_i}b_{ij}\equiv\abs{S_j}b_{ij}\pmod 2$, since the
sum of all row sums equals the sum of all column sums.  Perfect matchings
between the $S_i$ are not needed.  For example, let $p=2$,
$S_1=\{a_1,a_2,a_3\}$, $S_2=\{b_1,b_2,b_3\}$, and let the rows of $A_{12}$ be
$(1,0,0)$, $(1,0,0)$, $(1,1,1)$.  All row and column sums are odd, but $a_1$ and
$a_2$ are related only to $b_1$.  Here $\lhpK(Q)=2$, $\lhpK(Q_s)=2$ or $0$
according as $A_{12}(s)=1$ or $0$, and the multiset of the five related pairs,
each taken once, with weight $2$, satisfies \eqref{eq:left-parity-family}.
\end{remark}

\subsection{Expansion at angle \texorpdfstring{$\pi/4$}{pi/4}}\label{sec:left-expansion}

\paragraph{Labels and contact graphs.}
The \emph{labels} of a graph $X$ are its edges and its vertices,
$\lhpL(X)=E(X)\sqcup V(X)$.  The endpoint set of a label is
$\partial e=\{a,b\}$ for an edge $e=ab$ (two distinct vertices, as $X$ has no
loops) and $\partial v=\{v\}$ for a vertex.  To a label we attach the variable
$w_e=J_e$ for an edge and $w_v=\eta_v$ for a vertex, and the spin monomial
$X_e=\sigma_a\sigma_b$, respectively $X_v=i\sigma_v$.  For a finite sequence
$(\ell_1,\dots,\ell_n)$ of labels, repetitions allowed, the \emph{contact
graph} $Q_X(\ell_1,\dots,\ell_n)$ is the simple graph on $[n]$ in which $p\ne q$
are adjacent if and only if $\abs{\partial\ell_p\cap\partial\ell_q}$ is odd.  Two
occurrences of the same edge, or two parallel edges, share two endpoints and
are not adjacent; two occurrences of the same vertex are adjacent; a vertex and
an edge are adjacent if and only if the vertex is an endpoint of the edge.

Throughout, $y_0=\pi/4$ and $\ones$ is the all-ones vector.

\begin{lemma}[Expansion at angle $\pi/4$]\label{lem:left-cumulants}
Let $X$ be a graph.  The function
\[
  \Psi_X(\bJ;\lhpeta)=-\log\frac{F_X(\bJ;\,y_0\ones+\lhpeta)}{F_X(0;\,y_0\ones)}
\]
is holomorphic near $(0,0)\in\C^E\times\C^V$, where the logarithm is the branch
vanishing at the origin, and
\begin{equation}\label{eq:left-expansion}
  \Psi_X(\bJ;\lhpeta)=\sum_{n\ge1}\frac1{n!}\sum_{(\ell_1,\dots,\ell_n)\in\lhpL(X)^n}
  \lhpK\bigl(Q_X(\ell_1,\dots,\ell_n)\bigr)\,w_{\ell_1}\cdots w_{\ell_n}.
\end{equation}
In particular all Taylor coefficients of $\Psi_X$ at the origin are
nonnegative; the coefficient of $\bJ^\alpha\lhpeta^\beta$ is
$\lhpK(Q)/(\alpha!\,\beta!)$, where $Q$ is the contact graph of any sequence
containing each edge $e$ exactly $\alpha_e$ times and each vertex $v$ exactly
$\beta_v$ times.
\end{lemma}

\begin{proof}
We have $F_X(0;y_0\ones)=(2\cos y_0)^{\abs V}>0$ and
\[
  \frac{F_X(\bJ;\,y_0\ones+\lhpeta)}{F_X(0;\,y_0\ones)}
  =\mathbb E_0\Bigl[\exp\Bigl(\sum_{\ell\in\lhpL(X)}w_\ell X_\ell\Bigr)\Bigr],
\]
where $\mathbb E_0$ is the linear functional on functions of the spins given by
the complex product weight $\prod_v e^{iy_0\sigma_v}/(2\cos y_0)$.  Under
$\mathbb E_0$ the spins are independent, $\mathbb E_0[1]=1$,
$\mathbb E_0[\sigma_v^d]=1$ for even $d$ and
$\mathbb E_0[\sigma_v^d]=i\tan y_0=i$ for odd $d$.  The right-hand side is entire
and equals $1$ at the origin, so $\Psi_X$ is holomorphic near the origin.

\emph{Moments.}  Let $U=(\ell_1,\dots,\ell_n)$ be a sequence of labels, let $h$
be the number of its vertex labels, and let $d_v$ be the number of $p$ with
$v\in\partial\ell_p$.  Then $\prod_pX_{\ell_p}=i^h\prod_v\sigma_v^{d_v}$ and
$m(U):=\mathbb E_0[\prod_pX_{\ell_p}]=i^{h+o}$, where $o=\#\{v:d_v\text{ odd}\}$.
Since $\sum_vd_v=2(n-h)+h=2n-h$, we have
$o=\sum_v(d_v-2\lfloor d_v/2\rfloor)=2n-h-2\sum_v\lfloor d_v/2\rfloor$, and
therefore $m(U)=i^{2n-2\sum_v\lfloor d_v/2\rfloor}=(-1)^{n+\sum_v\lfloor d_v/2\rfloor}$.
Now $\lfloor d/2\rfloor\equiv\binom d2\pmod 2$ for every $d\ge0$, and
$\sum_v\binom{d_v}2=\sum_{p<q}\abs{\partial\ell_p\cap\partial\ell_q}$, which is
congruent modulo $2$ to the number of edges of $Q=Q_X(U)$.  Hence
\[
  m(U)=(-1)^n(-1)^{\abs{E(Q)}}=(-1)^n\prod_{pq\in E(Q)}(1-2)
  =(-1)^n\sum_{A\subseteq E(Q)}(-2)^{\abs A}.
\]
Grouping the sets $A$ according to the partition of $[n]$ into the vertex sets
of the connected components of $([n],A)$, and noting that $A$ is then the
disjoint union of connected spanning edge sets of the induced subgraphs on the
blocks, we get
\[
  m(U)=\sum_{\pi}\prod_{B\in\pi}\kappa(B),\qquad
  \kappa(B)=(-1)^{\abs B}\sum_{\substack{A\subseteq E(Q[B])\\ \text{connected spanning}}}(-2)^{\abs A}
  =-\lhpK(Q[B]),
\]
where $\pi$ runs over the set partitions of $[n]$ and $Q[B]$ is the induced
subgraph, which is the contact graph of the subsequence indexed by $B$.

\emph{Cumulants.}  Expanding the exponential,
$\mathbb E_0[\exp(\sum w_\ell X_\ell)]=\sum_{n\ge0}\frac1{n!}\sum_{U\in\lhpL(X)^n}m(U)\prod_pw_{\ell_p}$.
By the exponential formula for set partitions, the relation
$m(U)=\sum_\pi\prod_B\kappa(B)$, with $\kappa$ depending only on the
subsequence, says exactly that the logarithm of this series equals
$\sum_{n\ge1}\frac1{n!}\sum_U\kappa(U)\prod_pw_{\ell_p}$ as formal power
series.  Both sides converge near the origin, so \eqref{eq:left-expansion}
follows from $\kappa(U)=-\lhpK(Q_X(U))$.  The coefficient of a monomial is
obtained by counting the $n!/(\alpha!\beta!)$ sequences that produce it, all
of which have isomorphic contact graphs.  Nonnegativity is
Lemma~\ref{lem:left-deletion-contraction}.
\end{proof}

Because $\Psi_X$ differs from a branch of $-\log F_X$ by a constant, every
derivative of order at least one of $\Psi_X$ is the corresponding derivative of
$-\log F_X$, which is a polynomial in derivatives of $F_X$ divided by a power of
$F_X$ and is therefore defined wherever $F_X\ne0$.  In what follows,
$\partial_\ell$ denotes the derivative with respect to $w_\ell$, that is, with
respect to $J_e$ for an edge and with respect to $y_v$ (equivalently $\eta_v$)
for a vertex.  For instance
\begin{gather*}
  \partial_e(-\log F_X)=-c_X(a,b)\quad(e=ab\in E),\qquad
  \partial_v(-\log F_X)=M_{X,v},\\
  \partial_f\partial_g(-\log F_X)=-\bigl(\avg{X_fX_g}-\avg{X_f}\avg{X_g}\bigr).
\end{gather*}

The next lemma transfers the nonnegativity from the angle $\pi/4$ to any
fixed angle in $[\pi/4,\pi/2)$, as a statement about Taylor coefficients in the
couplings only.  It also contains the comparison between a cover and its base.

\begin{lemma}[Expansion in the couplings at fixed angles]\label{lem:left-fixed-angle}
Let $X$ be a graph and $\by\in[\pi/4,\pi/2)^V$.
\begin{enumerate}[label=\textup{(\roman*)}]
\item Let $r\ge1$ and $\ell_1,\dots,\ell_r\in\lhpL(X)$.  The function
$G(\bJ)=\partial_{\ell_1}\cdots\partial_{\ell_r}(-\log F_X)(\bJ;\by)$ is holomorphic near
$\bJ=0$ in $\C^E$, and its Taylor coefficients satisfy
\[
  [\bJ^\alpha]\,G\ \ge\ [\bJ^\alpha]\,G_{0}\ \ge\ 0\qquad(\alpha\in\N^E),
\]
where $G_0(\bJ)=\partial_{\ell_1}\cdots\partial_{\ell_r}\Psi_X(\bJ;0)$ is the same
derivative at the angles $y_0\ones$, whose coefficients are given by
Lemma~\ref{lem:left-cumulants}.
\item \textup{(Marked comparison.)}  Let $\cov\colon D\to X$ be a cover all of
whose fibres are nonempty, let $\ell_0\in\lhpL(X)$, and let $\tilde\ell_0$ be a
lift of $\ell_0$, that is, an edge or vertex of $D$ over $\ell_0$.  Put
\[
  G_X(\bJ)=\partial_{\ell_0}(-\log F_X)(\bJ;\by),\qquad
  G_D(\bJ)=\bigl[\partial_{\tilde\ell_0}(-\log F_D)\bigr](\cov^*\bJ;\cov^*\by).
\]
Both are holomorphic near $\bJ=0$ in $\C^E$, and
$[\bJ^\alpha]\,G_D\ge[\bJ^\alpha]\,G_X\ge0$ for every $\alpha\in\N^E$.
\end{enumerate}
\end{lemma}

In (ii) the variable of $\tilde\ell_0$ is differentiated as an independent
variable, and only afterwards are all variables of $D$, including that of
$\tilde\ell_0$, set equal to the pullbacks of the variables of $X$.

\begin{proof}
Let $\Delta=\{\lhpeta\in\C^V:\abs{\eta_v}<\pi/4\ \text{for all }v\}$.  For
$\lhpeta\in\Delta$ we have $F_X(0;y_0\ones+\lhpeta)=\prod_v2\cos(y_0+\eta_v)\ne0$,
because the zeros of $\cos(\pi/4+\eta)$ are at $\eta=\pi/4+k\pi$, all of modulus at
least $\pi/4$.  Hence $F_X(\bJ;y_0\ones+\lhpeta)\ne0$ on a neighbourhood of
$\{0\}\times\Delta$, and $G(\bJ;\lhpeta)=\partial_{\ell_1}\cdots\partial_{\ell_r}(-\log F_X)(\bJ;y_0\ones+\lhpeta)$
is holomorphic there.  Consequently
$g_\alpha(\lhpeta)=\frac1{\alpha!}\partial_{\bJ}^\alpha G(0;\lhpeta)$ is holomorphic on the
polydisc $\Delta$, and its Taylor series at $0$ converges to it on all of
$\Delta$.  By uniqueness of Taylor expansions at $(0,0)$, the Taylor
coefficients of $g_\alpha$ are the coefficients of $\bJ^\alpha\lhpeta^\beta$ in
$\partial_{\ell_1}\cdots\partial_{\ell_r}\Psi_X$, which are nonnegative by
Lemma~\ref{lem:left-cumulants}, since differentiation preserves
nonnegativity of coefficients.  For real $\lhpeta=\by-y_0\ones\in[0,\pi/4)^V$ all
terms $\lhpeta^\beta$ are nonnegative, so
$g_\alpha(\lhpeta)\ge g_\alpha(0)\ge0$.  This is (i).

For (ii) we first compare the coefficients at the angle $y_0$.  Differentiating
\eqref{eq:left-expansion} for $D$ with respect to $w_{\tilde\ell_0}$ and using the
symmetry of $\lhpK(Q_D(\cdot))$ under permutations of the sequence, we get
\[
  \partial_{\tilde\ell_0}\Psi_D=\sum_{n\ge1}\frac1{(n-1)!}
  \sum_{(f_2,\dots,f_n)\in\lhpL(D)^{n-1}}\lhpK\bigl(Q_D(\tilde\ell_0,f_2,\dots,f_n)\bigr)\,
  w_{f_2}\cdots w_{f_n}.
\]
Setting $w_f=w_{\cov(f)}$ for every label $f$ of $D$ gives
\[
  \sum_{n\ge1}\frac1{(n-1)!}\sum_{(\ell_2,\dots,\ell_n)\in\lhpL(X)^{n-1}}
  \Bigl[\sum_{f_k\in\cov^{-1}(\ell_k),\ 2\le k\le n}\lhpK\bigl(Q_D(\tilde\ell_0,f_2,\dots,f_n)\bigr)\Bigr]
  w_{\ell_2}\cdots w_{\ell_n},
\]
while $\partial_{\ell_0}\Psi_X$ is the same expression with the bracket replaced by
$\lhpK(Q_X(\ell_0,\ell_2,\dots,\ell_n))$.  It therefore suffices to show, for every
sequence $(\ell_1,\dots,\ell_n)$ with $\ell_1=\ell_0$,
\[
  \sum_{f_2,\dots,f_n}\lhpK\bigl(Q_D(\tilde\ell_0,f_2,\dots,f_n)\bigr)\ \ge\
  \lhpK\bigl(Q_X(\ell_1,\dots,\ell_n)\bigr).
\]
We apply Lemma~\ref{lem:left-parity} with $S_k=\cov^{-1}(\ell_k)$, nonempty by
assumption, with $A_{jk}(f,g)\equiv\abs{\partial f\cap\partial g}\pmod2$ for
$j\ne k$ (the positions $j,k$ are distinct even if $\ell_j=\ell_k$), and with
$b_{jk}\equiv\abs{\partial\ell_j\cap\partial\ell_k}\pmod2$.  Then
$Q=Q_X(\ell_1,\dots,\ell_n)$ and $Q_s=Q_D(s_1,\dots,s_n)$.  To check the parity
hypothesis, fix $f\in S_j$.  For each $x\in\partial f$ the vertex $\cov(x)$ is an
endpoint of $\ell_k$ at most once (no loops), and if it is, exactly one lift of
$\ell_k$ has $x$ as an endpoint: for an edge because $\cov$ is a bijection
between the edges at $x$ and at $\cov(x)$, for a vertex because the lift is $x$
itself.  Hence
\[
  \sum_{g\in S_k}\abs{\partial f\cap\partial g}
  =\sum_{x\in\partial f}\#\{g\in S_k:x\in\partial g\}
  =\#\{x\in\partial f:\cov(x)\in\partial\ell_k\}
  =\abs{\partial\ell_j\cap\partial\ell_k},
\]
using that $\cov$ is injective on $\partial f$.  Reducing modulo $2$ shows that all
row sums of $A_{jk}$ are congruent to $b_{jk}$; the column sums are row sums of
$A_{kj}$.  Now \eqref{eq:left-parity} with $i=1$ and $a=\tilde\ell_0$ is the
required inequality.

Finally, as in (i), $[\bJ^\alpha]G_D$ and $[\bJ^\alpha]G_X$, evaluated at the
angles $y_0\ones+\lhpeta$ and $y_0\ones+\cov^*\lhpeta$, are holomorphic functions of
$\lhpeta\in\Delta$ whose Taylor coefficients are the coefficients just compared.
At real $\lhpeta=\by-y_0\ones\in[0,\pi/4)^V$ the difference is a convergent series
of nonnegative terms, so $[\bJ^\alpha]G_D\ge[\bJ^\alpha]G_X$, and
$[\bJ^\alpha]G_X\ge0$ by (i).
\end{proof}

To evaluate these series at actual couplings we use Pringsheim's theorem: a
power series in one variable with nonnegative coefficients and finite radius
of convergence $R$ has no holomorphic continuation to any neighbourhood of the
point $R$.

\begin{lemma}[Evaluation]\label{lem:left-pringsheim}
Let $E$ be a finite set, let $\Phi$ be holomorphic near $0\in\C^E$ with Taylor
coefficients $a_\alpha\ge0$, and let $\bJ\in[0,\infty)^E$.  Suppose that there are
an open set $\Omega\subseteq\C$ containing $[0,1]$ and a holomorphic function
$\hat\phi$ on $\Omega$ with $\hat\phi(s)=\Phi(s\bJ)$ for all $s$ near $0$.  Then
$\sum_\alpha a_\alpha\bJ^\alpha$ converges and equals $\hat\phi(1)$.
\end{lemma}

\begin{proof}
We may assume that $\Omega$ is connected.  Put
$\phi(s)=\sum_{k\ge0}b_ks^k$ with $b_k=\sum_{\abs\alpha=k}a_\alpha\bJ^\alpha\ge0$.  For
small $\abs s$ the multiple series $\sum_\alpha a_\alpha(s\bJ)^\alpha$ converges
absolutely to $\Phi(s\bJ)$, so $\phi(s)=\Phi(s\bJ)=\hat\phi(s)$ there.  Let $R$ be the
radius of convergence of $\phi$ and suppose $R\le1$.  The connected component
$\Omega_R$ of $\Omega\cap\{\abs s<R\}$ containing $[0,R)$ contains a neighbourhood
of $0$, so $\phi=\hat\phi$ on $\Omega_R$.  Choose $\rho>0$ with
$\{\abs{s-R}<\rho\}\subseteq\Omega$.  The convex set
$\{\abs{s-R}<\rho\}\cap\{\abs s<R\}$ lies in $\Omega\cap\{\abs s<R\}$ and meets
$[0,R)$, hence lies in $\Omega_R$.  Thus $\hat\phi$ continues $\phi$ holomorphically
to a neighbourhood of $R$, contradicting Pringsheim's theorem.  Hence $R>1$,
the component of $\Omega\cap\{\abs s<R\}$ containing $[0,1]$ contains $0$, and
$\phi(1)=\hat\phi(1)$.  Since all terms are nonnegative,
$\sum_\alpha a_\alpha\bJ^\alpha=\sum_kb_k=\phi(1)$.
\end{proof}

We shall apply Lemma~\ref{lem:left-pringsheim} to derivatives of $-\log F_X$
along a segment $s\mapsto(s\bJ;\by)$ on which $F_X(s\bJ;\by)\ne0$ for
$s\in[0,1]$; such a derivative is a ratio of entire functions of $s$ whose
denominator, a power of $F_X(s\bJ;\by)$, does not vanish on a neighbourhood of
$[0,1]$.

\begin{proposition}[Two-point functions and magnetizations]\label{prop:left-two-point}
Let $\cov\colon D\to B$ be a finite cover of graphs, with all fibres nonempty;
$B$ need not be connected.  Let $\bJ\in[0,\infty)^{E(B)}$, give $D$ the
pulled-back couplings, and let $\by\in\Kreg_B(\bJ)$ satisfy
$\cov^*\by\in\Kreg_D(\cov^*\bJ)$ and $\min_vy_v\ge\pi/4$.  Then $y_v<\pi/2$ for all
$v$, and for all distinct $u,v\in V(B)$ and all $x\in\cov^{-1}(u)$,
$z\in\cov^{-1}(v)$,
\begin{equation}\label{eq:left-two-point}
  c_D(x,z)\ \le\ c_B(u,v)\ \le\ -\tan y_u\tan y_v,\qquad
  M_{D,x}\ \ge\ M_{B,u}\ \ge\ \tan y_u>0,
\end{equation}
where both sides are evaluated at $(\bJ,\by)$ on $B$ and at $(\cov^*\bJ,\cov^*\by)$
on $D$.
\end{proposition}

\begin{proof}
\emph{Angles below $\pi/2$.}  By \eqref{eq:left-region-monotone} the vector with
the single nonzero coordinate $y_v$ lies in $\Kreg_B(0)$.  At zero couplings
$F_B(0;s y_ve_v)=2^{\abs{V}-1}\cdot2\cos(sy_v)$, which is positive on $[0,1]$
only if $y_v<\pi/2$.

\emph{Positivity along the segment.}  By \eqref{eq:left-region-monotone},
$\by\in\Kreg_B(s\bJ)$ and $\cov^*\by\in\Kreg_D(s\cov^*\bJ)$ for $s\in[0,1]$; in
particular $F_B(s\bJ;\by)>0$ and $F_D(s\cov^*\bJ;\cov^*\by)>0$ for $s\in[0,1]$.

\emph{Magnetizations.}  Apply Lemma~\ref{lem:left-fixed-angle}(ii) with
$\ell_0=u$ and $\tilde\ell_0=x$.  Then $G_B=M_{B,u}$ and $G_D=M_{D,x}$ near
$\bJ=0$, with $[\bJ^\alpha]G_D\ge[\bJ^\alpha]G_B\ge0$.  By
Lemma~\ref{lem:left-pringsheim} and the positivity along the segment, both
Taylor series converge at $\bJ$ to $M_{D,x}$ and $M_{B,u}$, so $M_{D,x}\ge M_{B,u}$.
Moreover $M_{B,u}$ is at least the constant term of its series, which is its
value at zero couplings, $\tan y_u$.

\emph{Two-point functions, equal fibres.}  Suppose
$\abs{\cov^{-1}(u)}=\abs{\cov^{-1}(v)}$.  Let $B^*$ be $B$ with a new edge $e^*=uv$,
and $D^*$ be $D$ with the edges of a perfect matching between $\cov^{-1}(u)$ and
$\cov^{-1}(v)$ that contains the pair $xz$; such a matching exists because the
fibres have the same size.  Mapping the matching edges to $e^*$ makes $D^*\to
B^*$ a cover.  Apply Lemma~\ref{lem:left-fixed-angle}(ii) to it with $\ell_0=e^*$
and $\tilde\ell_0=xz$, and keep only the monomials not containing $J_{e^*}$, that
is, set $J_{e^*}=0$.  By \eqref{eq:left-one-edge}, or directly, the resulting
functions are $-c_B(u,v)$ and $-c_D(x,z)$ near $\bJ=0$.  As before
Lemma~\ref{lem:left-pringsheim} applies to both at the couplings $(\bJ,0)$, and
$-c_D(x,z)\ge-c_B(u,v)$.  The constant term of the series of $-c_B(u,v)$ is its
value at zero couplings, $-\avg{\sigma_u}\avg{\sigma_v}=-(i\tan y_u)(i\tan y_v)=\tan y_u\tan y_v$,
and all other terms are nonnegative.

\emph{Two-point functions, different fibres.}  If the fibres over $u$ and $v$
have different sizes, then $u$ and $v$ lie in different components of $B$, and
$x$ and $z$ lie in different components of $D$ (a component of $D$ maps onto a
component of $B$ with constant fibre size).  Since the measure factorizes over
components, $c_B(u,v)=\avg{\sigma_u}\avg{\sigma_v}=-M_{B,u}M_{B,v}$ and
$c_D(x,z)=-M_{D,x}M_{D,z}$.  By the magnetization inequalities
$M_{D,x}M_{D,z}\ge M_{B,u}M_{B,v}\ge\tan y_u\tan y_v>0$, which gives
\eqref{eq:left-two-point}.
\end{proof}

\begin{remark}[Why the angle $\pi/4$]
The restriction to angles $\ge\pi/4$ is where the method breaks down, already
for one edge.  For a single edge $uv$ with coupling $J$ and angle $t$ at both
ends, $\mathbb E[\sigma_u\sigma_v]=(i\tan t)^2=-q$ with $q=\tan^2t$ under the
independent weights, so
\[
  -\log\frac{F(J;t\ones)}{F(0;t\ones)}=-\log(\cosh J-q\sinh J)
  =qJ+\frac{q^2-1}2\,J^2+O(J^3).
\]
For $t<\pi/4$ the coefficient of $J^2$ is negative.  At $t=\pi/4$ it vanishes,
in accordance with Lemma~\ref{lem:left-cumulants}: two occurrences of the
same edge have a disconnected contact graph.  Thus the expansion in the
couplings with nonnegative coefficients, on which every comparison in this
section rests, holds exactly for angles in $[\pi/4,\pi/2)$.
\end{remark}

\subsection{Restoring one lift}\label{sec:left-one-lift}

\begin{theorem}[One restored lift]\label{thm:left-one-lift}
Let $G$ be a connected graph with couplings $\bJ\in(0,\infty)^E$, let
$\lam\in(0,\infty)^V$, put $T=\tz_G(\bJ,\lam)$, and assume $T\lambda_v\ge\pi/4$ for
every $v\in V$.  Let $\cov\colon H\to G$ be a finite cover.
\begin{enumerate}[label=\textup{(\roman*)}]
\item Let $e=uv$ be an edge of $G$ that is not a bridge, let
$D=H-\cov^{-1}(e)$ be $H$ with all lifts of $e$ deleted, and let $f$ be any lift of
$e$.  Then $\tz_{D+f}(\cov^*\bJ,\cov^*\lam)\le T$.
\item $\tz_H(\cov^*\lam)\le T$, with equality if and only if the cover is
trivial.
\end{enumerate}
\end{theorem}

Statement (i) concerns only the graph $D+f$ obtained by restoring one lift.
Nothing is claimed about $D$ itself, and $\tz_D>T$ can occur.  For instance,
let $G$ have two vertices and two parallel edges $e,e'$ with couplings $J,J'$,
and let $H$ be its connected double cover, a $4$-cycle.  For a two-vertex
graph with total coupling $K$, $\ZZ(it\ones)=2e^{K}\cos2t+2e^{-K}$, so its first
zero in the common field satisfies $\cos2t=-e^{-2K}$.  Hence
$\pi/4<T<\pi/2$.  Here $D$ consists of two disjoint copies of the edge $e'$,
and $\cos2\tz_D=-e^{-2J'}<-e^{-2(J+J')}=\cos2T$, so $\tz_D>T$; the graph $D+f$ is a
path with three edges.

\begin{proof}
If $G$ is a tree, every cover is trivial (Section~\ref{sec:setup-covers}), and
for a trivial $m$-sheeted cover $\ZZ_H(it\cov^*\lam)=\ZZ_G(it\lam)^m$, so
$\tz_H=T$; statement~(i) is void since every edge is a bridge.  Assume that $G$ is not a tree.

(i) Let $B=G-e$; it is connected.  By Lemma~\ref{lem:edge-sensitivity},
$T<\tz_B(\lam)$, so $\by=T\lam\in\Kreg_B(\bJ)$, and $\min_vy_v\ge\pi/4$ by
assumption.  Since $\ZZ_G(iT\lam)=0$ and $F_B(\bJ;\by)>0$, identity
\eqref{eq:left-one-edge} gives
\[
  c_B(u,v;\bJ,\by)=-\coth J_e .
\]
The deletion $D=H-\cov^{-1}(e)$ is a cover of $B$ with nonempty fibres, and $f$
joins some $x\in\cov^{-1}(u)$ to some $z\in\cov^{-1}(v)$.  Write $\tz_D$ for
$\tz_D(\cov^*\bJ,\cov^*\lam)$ and similarly for $D+f$.

If $\tz_D\le T$, then $\tz_{D+f}\le\tz_D\le T$ by Theorem~\ref{thm:cjn}, since
$D+f$ arises from $D$ by raising the coupling of $f$ from $0$ to $J_e$.

If $\tz_D>T$, then $\cov^*\by\in\Kreg_D(\cov^*\bJ)$, and
Proposition~\ref{prop:left-two-point} gives $c_D(x,z)\le c_B(u,v)=-\coth J_e$.  By
\eqref{eq:left-one-edge} for $D+f$,
\[
  F_{D+f}(\cov^*\bJ;\cov^*\by)=\cosh J_e\,F_D(\cov^*\bJ;\cov^*\by)\,
  \bigl(1+\tanh J_e\,c_D(x,z)\bigr)\le0 .
\]
The function $t\mapsto\ZZ_{D+f}(it\cov^*\lam)$ is real and continuous and positive at
$t=0$, so it vanishes somewhere in $(0,T]$; hence $\tz_{D+f}\le T$.  (The graph
$D+f$ may be disconnected; this plays no role.)

(ii) Let first $H$ be connected with $m\ge2$ sheets.  Choose a non-bridge $e$
of $G$ and two distinct lifts $f,f'$ of $e$.  The edge $e$ lies on a cycle $C$ of
$G$ (possibly of length two).  The preimage of $C$ is a cover of $C$, hence a
disjoint union of cycles, so $f'$ lies on a cycle of $H$ and is not a bridge.
The graph $H-f'$ contains $D+f$ with the same vertex set, so by
Theorem~\ref{thm:cjn} and (i), $\tz_{H-f'}\le\tz_{D+f}\le T$.  By
Lemma~\ref{lem:edge-sensitivity} applied to the connected graph $H$, with
positive couplings and the positive direction $\cov^*\lam$,
$\tz_H<\tz_{H-f'}$.  Hence $\tz_H<T$.

For general $H$, every component is a connected cover of $G$
(Lemma~\ref{lem:components}).  Components with one sheet are copies of $G$ and
have first zero $T$; components with at least two sheets have first zero
$<T$ by the previous paragraph.  Since $\tz_H$ is the minimum over the
components, $\tz_H\le T$, with equality exactly when every component has one
sheet, that is, when the cover is trivial.
\end{proof}

\begin{proof}[Proof of the first statement of Theorem~\textup{\ref{thm:B}}]
Take $\lam=\ones$ in Theorem~\ref{thm:left-one-lift}(ii): the hypothesis is
$\tz_G\ge\pi/4$, and the equality case is excluded for nontrivial covers.
Hence $\tz_H<\tz_G$ for every nontrivial finite cover.  This includes
irregular and disconnected covers, since no averaging over the fibres was
used.
\end{proof}

\subsection{A gap uniform in the number of sheets}\label{sec:left-uniform}

The proof of Theorem~\ref{thm:left-one-lift} uses the whole cover.  To obtain a
gap that does not depend on the number of sheets we truncate the expansion at a
finite order and restore two lifts instead of one.  Only a neighbourhood of
bounded size of a lifted cycle then enters.

\paragraph{Typed graphs.}
A \emph{$G$-typed graph} is a graph $Y$ together with a graph homomorphism
$\phi\colon Y\to G$ (a map on vertices and a map on edges compatible with
endpoints).  It carries the couplings $\phi^*\bJ$ and the direction $\phi^*\lam$,
and we write $\tz_Y(\bJ,\lam)$ for $\tz_Y(\phi^*\bJ,\phi^*\lam)$.  Isomorphisms of
typed graphs are graph isomorphisms commuting with the type maps; $\tz_Y$
depends only on the isomorphism class.  A subgraph of a cover $H\to G$ is
typed by the restriction of $\cov$.

\begin{lemma}[A moved cycle]\label{lem:left-moved-cycle}
Let $G$ be connected and not a tree, and fix a spanning tree $\mathcal T$.
For $e\notin\mathcal T$ with endpoints $u_e,v_e$ let $P_e$ be the path in $\mathcal T$
from $v_e$ to $u_e$, and let $\ell_e-1\ge1$ be its length.  Let $H\to G$ be a
connected cover with at least two sheets.  Then there are an edge
$e\notin\mathcal T$, two distinct lifts $f,g$ of $e$ and a lift $\tilde P$ of
$P_e$ such that $f,\tilde P,g$, in this order, form a simple path in $H$ with
$\ell_e+1$ edges.  In particular $f$ and $g$ have no common endpoint.
\end{lemma}

\begin{proof}
Label the fibres by sheets as in Section~\ref{sec:setup-covers}, write $(w,j)$
for the vertex over $w$ in sheet $j$, and orient each $e\notin\mathcal T$ from $u_e$
to $v_e$.  Since $H$ is connected with $m\ge2$ sheets it is not trivial, so
some $\tau_e$ is not the identity; fix such $e=u_ev_e$, write $u=u_e$, $v=v_e$,
$\tau=\tau_e$, and choose a sheet $a$ with $\tau a\ne a$.  Let $f$ be the lift of
$e$ from $(u,a)$ to $(v,\tau a)$.  The lift $\tilde P$ of $P_e$ starting at
$(v,\tau a)$ stays in sheet $\tau a$ and ends at $(u,\tau a)$.  Let $g$ be the lift
of $e$ from $(u,\tau a)$ to $(v,\tau^2a)$.  The vertices on this walk are $(u,a)$,
$(v,\tau a)$, the interior vertices of $\tilde P$, $(u,\tau a)$ and $(v,\tau^2a)$.  The
two vertices over $u$ are distinct because $a\ne\tau a$, the two over $v$ because
$\tau a\ne\tau^2a$; the interior vertices of $\tilde P$ lie over the interior
vertices of $P_e$, which are distinct and different from $u,v$.  Hence the walk
is a simple path.  Since $G$ has no loops, $u\ne v$ and $P_e$ has at least one
edge, so $\ell_e\ge2$; for an edge parallel to a tree edge, $\ell_e=2$.  The
lifts $f$ and $g$ are distinct since their endpoints over $u$ differ.
\end{proof}

\begin{proposition}[Local witnesses]\label{prop:left-witness}
Let $G$ be a connected graph which is not a tree, $\bJ\in(0,\infty)^E$,
$\lam\in(0,\infty)^V$, $T=\tz_G(\bJ,\lam)$, and assume $T\lambda_v\ge\pi/4$ for all
$v$.  There is a finite set $\lhpY$ of isomorphism classes of $G$-typed
graphs such that
\begin{enumerate}[label=\textup{(\alph*)}]
\item every connected finite cover $H\to G$ with at least two sheets contains a
typed subgraph whose class belongs to $\lhpY$, and
\item $\tz_Y(\bJ,\lam)<T$ for every $Y\in\lhpY$.
\end{enumerate}
The bound on the size of the members of $\lhpY$ depends only on $G$, $\bJ$
and $\lam$.
\end{proposition}

\begin{proof}
Fix a spanning tree $\mathcal T$ and use the notation of
Lemma~\ref{lem:left-moved-cycle}.  Put $\by=T\lam$.  For every edge $e$ of $G$,
Lemma~\ref{lem:edge-sensitivity} gives $T<\tz_{G-e}(\lam)$, and deleting all
edges (Theorem~\ref{thm:cjn}) gives $\tz_{G-e}(\lam)\le\pi/(2\max_v\lambda_v)$.
Hence $\by\in[\pi/4,\pi/2)^V$.

\emph{Step 1: the base series.}  Let $e=uv\notin\mathcal T$.  As in the proof of
Theorem~\ref{thm:left-one-lift}, $c_{G-e}(u,v;\bJ,\by)=-\coth J_e$.  By
Theorem~\ref{thm:cjn}, $\tz_{G-e}(s\bJ,\lam)\ge\tz_{G-e}(\bJ,\lam)>T$ for
$s\in[0,1]$, so $F_{G-e}(s\bJ;\by)>0$ on $[0,1]$.  Apply
Lemma~\ref{lem:left-fixed-angle}(i) to $X=G$, the label $e$ and the angles
$\by$, and set $J_e=0$: the function $\bJ\mapsto-c_{G-e}(u,v;\bJ,\by)$ has
nonnegative Taylor coefficients.  Write
\[
  -c_{G-e}(u,v;s\bJ,\by)=\sum_{k\ge0}b_{e,k}s^k,\qquad b_{e,k}\ge0,
\]
for small $s$.  By Lemma~\ref{lem:left-pringsheim}, $\sum_kb_{e,k}=\coth J_e$.
Put
\[
  K_e=2^{\ell_e}\prod_{b\in P_e}\frac{J_b}2>0 .
\]
There are finitely many edges $e\notin\mathcal T$.  Choose $\epsilon>0$ with
$\epsilon^2<\min_eK_e$, then an integer $N\ge1$ with
$\sum_{k\le N}b_{e,k}>\coth J_e-\epsilon/2$ for all $e\notin\mathcal T$, and then
$s_0\in[1/2,1)$ with
\begin{equation}\label{eq:left-truncation}
  \sum_{k=0}^Nb_{e,k}s_0^k>\coth J_e-\epsilon\qquad\text{for all }e\notin\mathcal T,
\end{equation}
which is possible because a polynomial is continuous at $s=1$.

\emph{Step 2: the local graph.}  Let $H\to G$ be a connected cover with at
least two sheets, and choose $e=uv$, $f$, $g$, $\tilde P$ as in
Lemma~\ref{lem:left-moved-cycle}.  Let $D=H-\cov^{-1}(e)$, let $W$ be the set of
vertices of $H$ at distance at most $N$ from the vertex set of the path
$f\tilde Pg$, let $D_W$ be the subgraph of $D$ induced on $W$, and let
$Y=D_W+f+g$, a typed subgraph of $H$.  All couplings and directions below are
pulled back from $G$ and we suppress them.  We show $\tz_Y<T$.

If $\tz_{D_W}<T$, then $\tz_Y\le\tz_{D_W}<T$ by Theorem~\ref{thm:cjn}.  Assume
from now on $\tz_{D_W}\ge T$.  Then $\tz_{D_W}(s_0\cov^*\bJ)>T$.  Indeed, an
isolated vertex $w$ of $D_W$ has first zero $\pi/(2\lambda_{\cov(w)})>T$.  A
component $C$ with edges is connected with positive couplings and positive
direction, so by Lemma~\ref{lem:edge-sensitivity} the function
$r\mapsto\tz_C(r\cov^*\bJ)$ is differentiable on $[s_0,1]$ with derivative
$\sum_{b}J_b\,\partial_{J_b}\tz_C<0$; hence $\tz_C(s_0\cov^*\bJ)>\tz_C(\cov^*\bJ)\ge T$.  By
Theorem~\ref{thm:cjn} it follows that
\begin{equation}\label{eq:left-DW-positive}
  F_{D_W}(s\,\cov^*\bJ;\cov^*\by)>0\qquad\text{for }0\le s\le s_0 .
\end{equation}
All expectations below are taken in $D_W$ with couplings $s_0\cov^*\bJ$ and
angles $\cov^*\by$; write $c_f=\avg{X_f}$, $c_g=\avg{X_g}$ for the expectations of
the spin products along $f$ and $g$ (both have endpoints in $W$), and
$a_e=\coth J_e$.

\emph{Claim 1: $-c_i>a_e-\epsilon$ for $i\in\{f,g\}$.}  Take $i=f$; the case
$g$ is identical, since $W$ contains the $N$-neighbourhoods of both.  Consider
the three functions of $\tilde\bJ\in\C^{E(D)}$, respectively $\C^{E(D_W)}$, near
$0$,
\[
  G_H(\tilde\bJ)=\bigl[\partial_f(-\log F_{D+f})\bigr](\tilde\bJ,J_f=0;\cov^*\by),\qquad
  G_{W}(\tilde\bJ)=\bigl[\partial_f(-\log F_{D_W+f})\bigr](\tilde\bJ,J_f=0;\cov^*\by),
\]
and the base function $\bJ\mapsto-c_{G-e}(u,v;\bJ,\by)$, and let
$b^D_k$, $b^W_k$ be the coefficients of $s^k$ in $G_H(s\cov^*\bJ)$ and
$G_W(s\cov^*\bJ)$.

(a) $b^D_k\ge b_{e,k}$ for all $k$.  Indeed, $G_H(\cov^*\bJ)$ is the function $G_D$
of Lemma~\ref{lem:left-fixed-angle}(ii) for the cover $H\to G$, the label $e$
and its lift $f$, restricted to $J_e=0$; the coefficients of monomials without
$J_e$ are compared there, and $b^D_k$, $b_{e,k}$ are the sums of these
coefficients times $\bJ^\alpha\ge0$ over $\abs\alpha=k$.

(b) $b^W_k=b^D_k$ for $k\le N$.  By Lemma~\ref{lem:left-cumulants}, at the
angles $y_0\ones+\lhpeta$ the coefficient of $\tilde\bJ^{\tilde\alpha}\lhpeta^{\tilde\beta}$ in
$G_H$ is $\lhpK(Q)/(\tilde\alpha!\tilde\beta!)$, where $Q$ is the contact graph of
$f$ together with the labels of $D$ recorded by $(\tilde\alpha,\tilde\beta)$; the
same holds for $G_W$ with labels of $D_W$.  Suppose $\abs{\tilde\alpha}=k\le N$ and
$\lhpK(Q)\ne0$, so that $Q$ is connected.  Let $\Gamma$ be the subgraph of $D+f$
formed by $f$ and the $k$ edge labels.  Two consecutive labels on a path in $Q$
share an endpoint, and consecutive vertex labels sit at the same vertex, so
deleting the vertex labels from a path in $Q$ from $f$ to an edge label
yields a chain of edges of $\Gamma$ in which consecutive edges share a vertex;
hence $\Gamma$ is connected.  Likewise every vertex label sits at a vertex of
$\Gamma$.  As $\Gamma$ is connected, every vertex of $\Gamma$ is joined to an endpoint
of $f$ by a path in $\Gamma-f\subseteq D$ with at most $k\le N$ edges, so it lies in
$W$.  Hence all labels are edges and vertices of $D_W$, and the contact graph
is the same in $D$ and $D_W$.  Thus, for $\abs{\tilde\alpha}\le N$, the coefficients
of $G_H$ and $G_W$ coincide (both vanish if the labels do not lie in $D_W$).
As in the proof of Lemma~\ref{lem:left-fixed-angle}, the coefficient of
$\tilde\bJ^{\tilde\alpha}$ at the angles $\cov^*\by$ is the sum of a convergent series
in $\lhpeta$ formed from these coefficients; so the coefficients of
$\tilde\bJ^{\tilde\alpha}$ in $G_H$ and $G_W$ agree for $\abs{\tilde\alpha}\le N$, and
summing over $\abs{\tilde\alpha}=k$ gives $b^W_k=b^D_k$.

(c) $b^W_k\ge0$ and $\sum_kb^W_ks_0^k=-c_f$.  The first statement is
Lemma~\ref{lem:left-fixed-angle}(i) for $D_W+f$, whose angles lie in
$[\pi/4,\pi/2)$.  For the second, $G_W(s s_0\cov^*\bJ)$ equals the ratio
$-\partial_{J_f}F_{D_W+f}/F_{D_W}$ at $J_f=0$, which is holomorphic near $s\in[0,1]$
by \eqref{eq:left-DW-positive}; apply Lemma~\ref{lem:left-pringsheim} at the
couplings $s_0\cov^*\bJ$.

Combining (a)--(c) with \eqref{eq:left-truncation},
\[
  -c_f=\sum_kb^W_ks_0^k\ge\sum_{k\le N}b^W_ks_0^k=\sum_{k\le N}b^D_ks_0^k
  \ge\sum_{k\le N}b_{e,k}s_0^k>a_e-\epsilon .
\]

\emph{Claim 2: $-\bigl(\avg{X_fX_g}-c_fc_g\bigr)\ge K_e$.}  The left side is
$\partial_f\partial_g(-\log F_Y)$ at $J_f=J_g=0$ and couplings $s_0\cov^*\bJ$ on $D_W$.
By Lemma~\ref{lem:left-fixed-angle}(i), as a function of the couplings of
$D_W$ at the angles $\cov^*\by$, its Taylor coefficients are nonnegative, and the
coefficient of the monomial $\prod_{b\in\tilde P}J_b$ is at least the coefficient
at the angle $y_0$.  By Lemma~\ref{lem:left-cumulants} the latter is
$\lhpK(Q)$, where $Q$ is the contact graph of the $\ell_e+1$ edges
$f,\tilde P,g$, each taken once.  Since $f\tilde Pg$ is a simple path, consecutive
edges share exactly one endpoint and others share none, so $Q$ is a path with
$\ell_e+1$ vertices.  Its only connected spanning edge set is $E(Q)$, and
$\lhpK(Q)=(-1)^{\ell_e}(-2)^{\ell_e}=2^{\ell_e}$.  The edges of $\tilde P$ lie in $D_W$
because their endpoints lie in $W$.  By \eqref{eq:left-DW-positive} and
Lemma~\ref{lem:left-pringsheim} applied at the couplings $s_0\cov^*\bJ$, the
Taylor series converges to the covariance term, and all its terms are
nonnegative, so
\[
  -\bigl(\avg{X_fX_g}-c_fc_g\bigr)\ \ge\ 2^{\ell_e}\prod_{b\in P_e}s_0J_b\ \ge\ K_e,
\]
using $s_0\ge1/2$.

\emph{Restoring $f$ and $g$.}  Let $Y'$ be $Y$ with couplings $s_0\cov^*\bJ$ on
$D_W$ and $J_e$ on $f$ and $g$.  Since $X_f^2=X_g^2=1$,
$e^{J_eX}=\cosh J_e+X\sinh J_e$ for $X=X_f,X_g$, and
\[
  \frac{F_{Y'}(\cov^*\by)}{F_{D_W}(s_0\cov^*\bJ;\cov^*\by)}
  =\avg{e^{J_e(X_f+X_g)}}
  =\sinh^2J_e\Bigl[(a_e+c_f)(a_e+c_g)+\avg{X_fX_g}-c_fc_g\Bigr],
\]
and similarly, with only $f$ restored,
$F_{D_W+f}/F_{D_W}=\sinh J_e\,(a_e+c_f)$, all quantities being real.  If
$a_e+c_f<0$, then $D_W+f$ with couplings $s_0\cov^*\bJ$ on $D_W$ and $J_e$ on $f$
has a negative partition function at time $T$, hence a first zero $<T$; raising
the couplings to those of $Y$ (Theorem~\ref{thm:cjn}) gives $\tz_Y<T$.  The same
applies if $a_e+c_g<0$.  Otherwise $0\le a_e+c_i<\epsilon$ for $i=f,g$ by Claim 1,
and by Claim 2 the bracket is less than $\epsilon^2-K_e<0$.  Then
$F_{Y'}(\cov^*\by)<0$, so $\tz_{Y'}<T$, and $\tz_Y\le\tz_{Y'}<T$ by
Theorem~\ref{thm:cjn}.

\emph{Step 3: finiteness.}  Let $\Delta$ be the maximum degree of $G$, which is
also the maximum degree of $H$, and $\ell_{\max}=\max_{e\notin\mathcal T}\ell_e$.  The
path $f\tilde Pg$ has at most $\ell_{\max}+2$ vertices, so
$\abs W\le(\ell_{\max}+2)\sum_{r=0}^N\Delta^r=:n_0$, and every vertex of $Y$ has degree at
most $\Delta$.  The numbers $N$ and $\ell_{\max}$ depend only on $G$, $\bJ$, $\lam$
(and the choice of $\mathcal T$, $\epsilon$, $N$, $s_0$, which are made once).
There are finitely many isomorphism classes of $G$-typed graphs with at most
$n_0$ vertices and maximum degree at most $\Delta$.  Let $\lhpY$ be the set of
classes of the graphs $Y$ constructed in Step 2, over all connected covers with
at least two sheets.  Then (a) holds by construction and (b) by Step 2.
\end{proof}

\begin{theorem}[Uniform gap]\label{thm:left-uniform}
Let $G$ be a connected graph, $\bJ\in(0,\infty)^E$, $\lam\in(0,\infty)^V$, and
assume $T\lambda_v\ge\pi/4$ for all $v$, where $T=\tz_G(\bJ,\lam)$.  There are an
open neighbourhood $U$ of $(\bJ,\lam)$ in $(0,\infty)^E\times(0,\infty)^V$ and
$\delta>0$ such that
\begin{equation}\label{eq:left-uniform}
  \tz_H(\cov^*\bJ',\cov^*\lam')\le\tz_G(\bJ',\lam')-\delta
\end{equation}
for all $(\bJ',\lam')\in U$ and every nontrivial finite cover $\cov\colon H\to G$,
that is, every finite cover with at least one connected component of at least
two sheets.
\end{theorem}

For the trivial cover, \eqref{eq:left-uniform} fails, since then
$\tz_H=\tz_G$.  The constant $\delta$ is the same for all numbers of sheets and
all wirings, and $\tz_G(\bJ',\lam')$ is not assumed to satisfy any bound on $U$.

\begin{proof}
If $G$ is a tree there are no nontrivial covers.  Otherwise let $\lhpY$ be as
in Proposition~\ref{prop:left-witness} and
$d=\min_{Y\in\lhpY}\bigl(T-\tz_Y(\bJ,\lam)\bigr)$, a minimum over a finite set of
positive numbers, so $d>0$.  For each $Y\in\lhpY$ the map
$(\bJ',\lam')\mapsto\tz_Y(\bJ',\lam')$ is continuous, by
Lemma~\ref{lem:continuity} composed with the linear pullback, and so is
$\tz_G$.  Hence
\[
  U=\bigl\{(\bJ',\lam')\in(0,\infty)^E\times(0,\infty)^V:\ \tz_G(\bJ',\lam')-\tz_Y(\bJ',\lam')>d/2
  \ \text{for all }Y\in\lhpY\bigr\}
\]
is open, being a finite intersection of open sets, and contains $(\bJ,\lam)$.
Let $(\bJ',\lam')\in U$ and let $H\to G$ be a connected cover with at least two
sheets.  By Proposition~\ref{prop:left-witness}(a), $H$ contains a typed
subgraph $Y$ of a class in $\lhpY$; the choice of $Y$ depends only on the
wiring of $H$ and not on $(\bJ',\lam')$.  The graph $H$ arises from the disjoint
union of $Y$ and the isolated vertices $V(H)\setminus V(Y)$ by adding edges, so by
Theorem~\ref{thm:cjn} and Lemma~\ref{lem:components},
$\tz_H(\bJ',\lam')\le\tz_Y(\bJ',\lam')<\tz_G(\bJ',\lam')-d/2$.  A nontrivial cover
that is not connected has a component with at least two sheets, which is a
connected cover of $G$ (Lemma~\ref{lem:components}), and its first zero bounds
$\tz_H$ from above.  Thus \eqref{eq:left-uniform} holds with $\delta=d/2$.
\end{proof}

\begin{proof}[Proof of the second statement of Theorem~\textup{\ref{thm:B}}]
Apply Theorem~\ref{thm:left-uniform} with $\lam=\ones$ and let $U_0$ be the open
set of $\bJ'\in(0,\infty)^E$ with $(\bJ',\ones)\in U$.  Then
$\tz_H(\bJ')\le\tz_G(\bJ')-\delta$ for all $\bJ'\in U_0$ and all nontrivial finite
covers.  Together with the proof of the first statement in
Section~\ref{sec:left-one-lift}, this completes the proof of
Theorem~\ref{thm:B}.
\end{proof}

\begin{remark}
If $\tz_G(\bJ)=\pi/4$ and $G$ has at least one edge, then for $r>1$ close to
$1$ the couplings $r\bJ$ lie in $U_0$, and $\tz_G(r\bJ)<\pi/4$ by
Lemma~\ref{lem:edge-sensitivity}.  Thus the second statement of
Theorem~\ref{thm:B} gives a strict comparison, uniform in the number of
sheets, at couplings with $\tz_G<\pi/4$.  The construction gives a
neighbourhood of each fixed base point; we do not claim a width common to all
graphs, nor a lower bound on the first zeros that can be reached in this way
from a given graph.  Graphs whose first zero is arbitrarily small are treated
in the next subsection.
\end{remark}

\subsection{Pendant leaves and the effective angles of a core}\label{sec:left-core}

\begin{proposition}[Pendant leaves]\label{prop:left-leaves}
Let $B$ be a connected graph with couplings $\bJ\in(0,\infty)^{E(B)}$ and
$T=\tz_B(\bJ)\ge\pi/4$; such couplings exist on every graph, for instance all
sufficiently small couplings, by Lemma~\ref{lem:continuity} and
$\tz_B(0)=\pi/2$.  For $k\ge1$ and $L>0$ let $B_k$ be the graph obtained by
attaching $k$ new vertices of degree one (leaves) to every vertex of $B$, by
edges of coupling $L$, and put $p=\tanh L$ and
$u_k(t)=t+k\arctan(p\tan t)$ for $0\le t<\pi/2$.  Then, in the common field,
\begin{enumerate}[label=\textup{(\roman*)}]
\item $\tz_{B_k}=u_k^{-1}(T)\le T/(1+kp)$;
\item there are an open neighbourhood $U_k$ of the couplings of $B_k$ in
$(0,\infty)^{E(B_k)}$, in which all couplings, including the $k\abs{V(B)}$ leaf
couplings, vary independently, and $\delta_k>0$ such that
$\tz_{H'}(\bJ')\le\tz_{B_k}(\bJ')-\delta_k$ for all $\bJ'\in U_k$ and every
nontrivial finite cover $H'\to B_k$.
\end{enumerate}
\end{proposition}

In particular $\tz_{B_k}\to0$ as $k\to\infty$, so for every graph with a cycle
the strict and uniform comparison holds on open sets of couplings with
arbitrarily small first zero.

\begin{proof}
For a leaf attached by coupling $L$ to a vertex with spin $\sigma$, summing over
the leaf spin $\tau$ in the field $it$ gives, for $0\le t<\pi/2$,
\begin{align*}
  \sum_{\tau=\pm1}e^{\tau(L\sigma+it)}&=2\cosh(L\sigma+it)
  =2\cosh L\,(\cos t+i\sigma p\sin t)\\
  &=2\cosh L\sqrt{\cos^2t+p^2\sin^2t}\;e^{i\sigma\arctan(p\tan t)} ,
\end{align*}
since $\cos t>0$.  Hence for every graph $Y$ and the graph $Y_k$ obtained by
attaching $k$ leaves with coupling $L$ to every vertex,
\begin{equation}\label{eq:left-leaves}
  \ZZ_{Y_k}(it\ones)=\bigl(2\cosh L\sqrt{\cos^2t+p^2\sin^2t}\bigr)^{k\abs{V(Y)}}\,
  \ZZ_Y\bigl(iu_k(t)\ones\bigr),\qquad 0\le t<\pi/2 .
\end{equation}
The function $u_k$ is continuous and strictly increasing, $u_k(0)=0$ and
$u_k(t)\to(1+k)\pi/2>\pi/2\ge\tz_Y$ as $t\to\pi/2$, for every graph $Y$ with at
least one vertex.  So \eqref{eq:left-leaves} shows $\tz_{Y_k}=u_k^{-1}(\tz_Y)$.  For $Y=B$ this is
the equality in (i).  Moreover
$\frac{d}{dt}\arctan(p\tan t)=p/(\cos^2t+p^2\sin^2t)\ge p$, since $p\le1$, so
$u_k(t)\ge(1+kp)t$ and $T=u_k(\tz_{B_k})\ge(1+kp)\tz_{B_k}$.

For (ii), a cover $H'\to B_k$ restricts over $B$ to a cover $H\to B$, and every
vertex $x$ of $H$ carries exactly $k$ leaves of $H'$, the lifts at $x$ of the
leaf edges at $\cov(x)$, whose far ends have degree one.  Thus $H'=H_k$, and the
components of $H'$ and of $H$ correspond with the same numbers of sheets; in
particular $H$ is nontrivial if $H'$ is.  If $B$ is a tree there is nothing to
prove.  Otherwise let $\lhpY$ be the set of Proposition~\ref{prop:left-witness}
for $B$, $\bJ$ and $\lam=\ones$.  For $Y\in\lhpY$ let $Y_k$ be $Y$ with $k$ leaves at
every vertex, typed over $B_k$ by sending the $j$th leaf at a vertex $w$ to the
$j$th leaf at the image of $w$.  At the original couplings $\tz_Y<T<\pi/2$, so
$\tz_{Y_k}=u_k^{-1}(\tz_Y)<u_k^{-1}(T)=\tz_{B_k}$.  Every connected component with at
least two sheets of a nontrivial cover $H'$ lies over a component of $H$ with at
least two sheets, which contains a typed copy of some $Y\in\lhpY$, and then
$H'$ contains the corresponding typed copy of $Y_k$.  The rest of the argument
is that of Theorem~\ref{thm:left-uniform}: $d_k=\min_Y(\tz_{B_k}-\tz_{Y_k})>0$ is a
minimum over a finite set, $\tz_{Y_k}$ and $\tz_{B_k}$ are continuous in all
couplings of $B_k$ by Lemma~\ref{lem:continuity}, and on the open set $U_k$
where all differences exceed $d_k/2$ we get $\tz_{H'}\le\tz_{Y_k}<\tz_{B_k}-d_k/2$
by Theorem~\ref{thm:cjn} and Lemma~\ref{lem:components}.  Take $\delta_k=d_k/2$.
\end{proof}

Proposition~\ref{prop:left-leaves} is a special case of a criterion in which
paths and trees are summed out and only the resulting angles on a core are
tested.  We use the following substitution lemma, which is proved in
Section~\ref{sec:base}.

\paragraph{Two-terminal substitution (Lemma~\ref{lem:small-two-terminal}).}
Let $X$ be a connected graph, the \emph{core}.  Let $G$ be obtained from $X$ by
replacing every edge $e=uv$ of $X$ by a connected graph $D_e$ that contains $u$
and $v$ and meets the rest of $G$ only in $\{u,v\}$, and by attaching at every
vertex $j$ of $X$ finitely many connected graphs, each meeting the rest of $G$
only in $j$; the parts have pairwise disjoint sets of internal vertices, a
part may consist of the single edge $e$, and parts may contain cycles.  For a
finite cover $\varpi\colon Y\to X$ let $H_Y\to G$ be the cover obtained by
performing the same substitution, with copies of the same parts, at every
edge and vertex of $Y$, with pulled-back couplings and direction.  Let
\[
  \Omega=\bigl\{(\bJ,\lam,t)\in(0,\infty)^{E(G)}\times(0,\infty)^{V(G)}\times[0,\infty):\ t\le\tz_G(\bJ,\lam)\bigr\}.
\]
Then there are maps $\lhpKK\colon\Omega\to(0,\infty)^{E(X)}$ and
$\lhpeta\colon\Omega\to[0,\infty)^{V(X)}$, \emph{continuous on $\Omega$ as functions of
$(\bJ,\lam,t)$}, with $\eta_j(\bJ,\lam,t)\ge t\lambda_j$ and $\lhpeta(\bJ,\lam,0)=0$,
and positive functions $L_G$ and $L_Y$ on $\Omega$, such that for all
$(\bJ,\lam,t)\in\Omega$ and every finite cover $Y\to X$
\begin{equation}\label{eq:left-substitution}
  \ZZ_G(\bJ;\,it\lam)=L_G\,\ZZ_X(\lhpKK;\,i\lhpeta),\qquad
  \ZZ_{H_Y}(\varpi^*\bJ;\,it\varpi^*\lam)=L_Y\,\ZZ_Y(\varpi^*\lhpKK;\,i\varpi^*\lhpeta),
\end{equation}
where $\lhpKK$ and $\lhpeta$ are evaluated at $(\bJ,\lam,t)$.  Here $K_e$ is the effective
coupling of $D_e$ and $\eta_j$ is $t\lambda_j$ plus the terminal phases at $j$ of
the parts attached to $j$.

\begin{theorem}[Effective angles of a core]\label{thm:left-core}
Let $X$ be a connected graph, and let $G$ be obtained from $X$ by replacing
every edge by a path of length at least one between its endpoints and then
attaching finitely many finite trees, each sharing exactly one vertex with the
subdivided graph.  Regard the path replacing $e$, together with the trees
attached at its internal vertices, as the part $D_e$, and the trees attached at
a vertex $j$ of $X$ as the parts attached at $j$.  Let $\bJ\in(0,\infty)^{E(G)}$,
$\lam\in(0,\infty)^{V(G)}$, $T=\tz_G(\bJ,\lam)$, and let $\lhpKK$, $\lhpeta$ be as in
Lemma~\ref{lem:small-two-terminal}.  If
\[
  \min_{j\in V(X)}\eta_j(\bJ,\lam,T)\ge\pi/4,
\]
then there are an open neighbourhood $U$ of $(\bJ,\lam)$ in
$(0,\infty)^{E(G)}\times(0,\infty)^{V(G)}$ and $\delta>0$ such that
$\tz_H(\bJ',\lam')\le\tz_G(\bJ',\lam')-\delta$ for all $(\bJ',\lam')\in U$ and every
nontrivial finite cover $H\to G$.
\end{theorem}

The hypothesis concerns the angles on the core at the first zero $T$ of $G$,
not $T$ itself, which may be smaller than $\pi/4$.  For the graphs $B_k$ of
Proposition~\ref{prop:left-leaves}, with $X=B$, one has
$\eta_j(t)=u_k(t)$ by \eqref{eq:left-leaves}, and the hypothesis reads
$\tz_B=u_k(\tz_{B_k})\ge\pi/4$.

\begin{proof}
\emph{Covers.}  Let $H\to G$ be a finite cover.  For each part $D$, the preimage
of $D$ is a cover of $D$: at a vertex over a vertex $w$ of $D$, the lifts of the
edges of $D$ at $w$ are exactly the edges of the preimage at that vertex.  Since
$D$ is a tree, its covers are trivial, so the preimage is a disjoint union of
copies of $D$.  Let $Y$ have vertex set $\cov^{-1}(V(X))$ and one edge for every
copy of a two-terminal part, joining the two lifts of its terminals; these are
distinct, so $Y$ has no loops.  At a vertex over $j$ there is exactly one copy of
$D_e$ for each edge $e$ at $j$ (the unique lift of the edge of $D_e$ at $j$), so
$Y\to X$ is a cover, and $H=H_Y$.  A path in $H$ between vertices over $V(X)$
crosses copies of parts and gives a walk in $Y$; hence components of $H$ and
of $Y$ correspond, with the same fibre sizes over the vertices of $X$.  If $H$
is nontrivial, so is $Y$.

\emph{Frozen first zeros.}  For $(\bJ,\lam,t)\in\Omega$ with $t>0$ and a cover
$Y\to X$, including $Y=X$, put
\[
  f_Y(\bJ,\lam,t)=\tz_Y\bigl(\varpi^*\lhpKK(\bJ,\lam,t),\,\varpi^*\lhpeta(\bJ,\lam,t)\bigr),
\]
the first zero of $s\mapsto\ZZ_Y(\varpi^*\lhpKK;\,is\varpi^*\lhpeta)$; the direction is
positive because $\eta_j\ge t\lambda_j>0$.  By Lemma~\ref{lem:continuity} and the
continuity of $\lhpKK,\lhpeta$, $f_Y$ is continuous on $\Omega\cap\{t>0\}$.  If $Y$ has
components with at most $m$ sheets and $m\sum_j\eta_j<\pi/2$, then for $s\in[0,1]$
every configuration of a component contributes a term of positive real part
to $\ZZ_Y(\varpi^*\lhpKK;is\varpi^*\lhpeta)$, so $f_Y>1$.  Since $\lhpeta\to0$ as $t\to0$,
$f_Y(\bJ,\lam,t)>1$ for all sufficiently small $t>0$.  Moreover $f_X(\bJ,\lam,t)>1$
for $0<t<\tz_G(\bJ,\lam)$ and $f_X=1$ at $t=\tz_G(\bJ,\lam)$.  Indeed, if
$f_X(t_1)\le1$ for some $t_1<\tz_G$, then by continuity $f_X(t_2)=1$ for some
$t_2\in(0,t_1]$, and \eqref{eq:left-substitution} gives
$\ZZ_G(it_2\lam)=0$, which is impossible.  At $t=\tz_G$ the value $s=1$ is a zero,
so $f_X\le1$, and $f_X\ge1$ by continuity from the left.  Finally, if
$f_Y(\bJ,\lam,t_*)<1$ for some $t_*\in(0,\tz_G(\bJ,\lam)]$, then there is
$t'\in(0,t_*)$ with $f_Y(\bJ,\lam,t')=1$, and by \eqref{eq:left-substitution}
$\ZZ_{H_Y}(it'\varpi^*\lam)=0$, so $\tz_{H_Y}(\bJ,\lam)<t_*$.

\emph{Choice of $t_*$.}  Write $\lhpKK(t)$, $\lhpeta(t)$ for the values at
$(\bJ,\lam,t)$.  At $t=T$ the core $X$ has couplings $\lhpKK(T)\in(0,\infty)^{E(X)}$,
the positive direction $\lhpeta(T)$, first zero $f_X(T)=1$, and
$1\cdot\eta_j(T)\ge\pi/4$ for all $j$.  Theorem~\ref{thm:left-uniform} applied to $X$
gives an open neighbourhood $V$ of $(\lhpKK(T),\lhpeta(T))$ and $d>0$ such that
$\tz_Y(\lhpKK',\lhpeta')\le\tz_X(\lhpKK',\lhpeta')-d$ for all $(\lhpKK',\lhpeta')\in V$ and all
nontrivial finite covers $Y\to X$.  By continuity in $t$, choose $t_*\in(0,T)$
with $(\lhpKK(t_*),\lhpeta(t_*))\in V$ and $f_X(\bJ,\lam,t_*)<1+d/2$.

\emph{Perturbation.}  By Lemma~\ref{lem:continuity} there is a neighbourhood of
$(\bJ,\lam)$ on which $\tz_G>(T+t_*)/2$; there $(\bJ',\lam',t_*)\in\Omega$.  By the
continuity of $\lhpKK$, $\lhpeta$ on $\Omega$ and of $\tz_X$, we may shrink it to an
open neighbourhood $U$ on which, in addition, $(\lhpKK,\lhpeta)(\bJ',\lam',t_*)\in V$ and
$f_X(\bJ',\lam',t_*)<1+d/2$.  For $(\bJ',\lam')\in U$ and a nontrivial cover
$H=H_Y$, the core cover $Y$ is nontrivial, so
$f_Y(\bJ',\lam',t_*)\le f_X(\bJ',\lam',t_*)-d<1-d/2<1$, and by the last part of
the previous paragraph $\tz_H(\bJ',\lam')<t_*$.  Hence
\[
  \tz_G(\bJ',\lam')-\tz_H(\bJ',\lam')>\frac{T+t_*}2-t_*=\frac{T-t_*}2=:\delta>0,
\]
for all $(\bJ',\lam')\in U$ and all nontrivial finite covers.
\end{proof}

\subsection{The two-row torus}\label{sec:left-torus}

For $N\ge2$ let $X_N$ be the graph with vertex set $\Z_N\times\Z_2$ in which every
vertex $(x,r)$ has a horizontal edge $h_{x,r}$ to $(x+1,r)$ and a vertical edge
$v_{x,r}$ to $(x,r+1)$; these $4N$ edges are distinct, so the two vertical
edges between $(x,0)$ and $(x,1)$ are parallel, and for $N=2$ so are the two
horizontal edges between $(0,r)$ and $(1,r)$.  Give every edge the coupling
$J=-\frac12\log a$ with $a\in(0,1]$, so that $a=e^{-2J}$ is the weight of a
disagreeing edge, and let
\[
  P_{N,a}(\zeta)=\sum_{\sigma}a^{\#\{\text{disagreeing edges}\}}\,\zeta^{\#\{v:\sigma_v=+1\}} ,
\]
a polynomial of degree $2N$ with constant and leading coefficient $1$; it is
defined also for $a=0$.  Then $\ZZ_{X_N}(it\ones)=e^{4NJ-2iNt}P_{N,a}(e^{2it})$.  Let
$A_N$ be the smallest $a\in[0,1]$ such that all zeros of $P_{N,a}$ lie in the
closed left half-plane.  In the notation of \cite{Mandap26} this is the
threshold $a_c(N-1)$ for circumference $N$.

\begin{corollary}[Thresholds along divisibility]\label{cor:left-torus}
For all $N\ge2$ the threshold $A_N$ exists and lies in $(0,1)$, and
$\tz_{X_N}=\pi/4$ at $a=A_N$.  For every integer $m\ge2$,
\[
  A_{mN}>A_N .
\]
\end{corollary}

\begin{proof}
For $a\in(0,1]$ write $\tz_N(a)$ for the first zero of $X_N$ in the common field.
Every zero $\zeta_0$ of $P_{N,a}$ is nonzero, and $\zeta_0=e^{2h}$ gives
$\ZZ_{X_N}(h\ones)=0$, so $h$ is imaginary by Corollary~\ref{cor:real-zeros} and
$\abs{\zeta_0}=1$.  Writing $\zeta_0=e^{2it}$ with $t\in(-\pi/2,\pi/2]$, the zero has
positive real part exactly when $\abs t<\pi/4$.  Since $t\mapsto\ZZ_{X_N}(it\ones)$
is even, all zeros lie in the closed left half-plane if and only if
$\tz_N(a)\ge\pi/4$.

As $a$ increases, $J$ decreases, so $\tz_N$ is nondecreasing by
Theorem~\ref{thm:cjn}, and it is continuous on $(0,1]$ by
Lemma~\ref{lem:continuity}.  At $a=1$ we have $J=0$ and $\tz_N(1)=\pi/2$, so
$\tz_N(a)\ge\pi/4$ for $a$ near $1$.  At $a=0$, since $X_N$ is connected, only
the two constant configurations survive and $P_{N,0}(\zeta)=1+\zeta^{2N}$, which has
the simple zero $e^{i\pi/(2N)}$ of positive real part; so $a=0$ does not qualify.
The coefficients of $P_{N,a}$ are continuous in $a\in[0,1]$, so by Hurwitz's
theorem $P_{N,a}$ has, for small $a>0$, a zero near $e^{i\pi/(2N)}$.  It lies on
the unit circle and has argument in $(0,\pi/2)$, hence positive real part, and
$\tz_N(a)<\pi/4$.  It follows that the set of admissible $a$ is an interval
$[A_N,1]$ with $0<A_N<1$, and continuity gives $\tz_N(A_N)=\pi/4$.

The map $X_{mN}\to X_N$, $(x,r)\mapsto(x\bmod N,r)$, $h_{x,r}\mapsto h_{x\bmod N,r}$,
$v_{x,r}\mapsto v_{x\bmod N,r}$, maps the four edges $h_{x,r}$, $h_{x-1,r}$, $v_{x,r}$,
$v_{x,r+1}$ at $(x,r)$ bijectively onto the four edges at the image vertex, also
when some of the latter are parallel.  Hence it is a covering with $m$ sheets,
and it is nontrivial since $X_{mN}$ is connected.  At $a=A_N$ the couplings
$J=-\frac12\log A_N$ are positive and finite and $\tz_{X_N}=\pi/4$, so the first
statement of Theorem~\ref{thm:B} gives $\tz_{X_{mN}}(A_N)<\pi/4$.  Since the first
zero of $X_{mN}$ is nondecreasing in $a$, it is $<\pi/4$ for all
$a\in(0,A_N]$, and $a=0$ is excluded as above.  Hence $A_{mN}>A_N$.
\end{proof}

\providecommand{\crlZ}{\mathcal Z}
\providecommand{\crlB}{\mathfrak B}
\providecommand{\crlr}{\mathfrak r}
\providecommand{\crlRun}{\operatorname{Run}}
\providecommand{\crlin}{\mathrm{in}}
\providecommand{\crlout}{\mathrm{out}}

\section{Correlation inequalities and fields on few vertices}\label{sec:corr}

In this section we prove Theorem~\ref{thm:D}.  Parts (i) and (ii) are
inequalities between correlations in real fields.  Both are proved by a single
combinatorial device: a switching map between pairs of random currents, one on
the base and one on the cover, which starts at a prescribed vertex $x$ of the
cover and moves the sources from the base to the cover along an exploration
tree lifted from the base (Sections~\ref{sec:corr-currents}--\ref{sec:corr-real}).
Part (iii) concerns imaginary fields.  We expand
$\ZZ_X(it\lam)$ in the zero-field cumulants and compare the two expansions
coefficientwise (Sections~\ref{sec:corr-cumulants}--\ref{sec:corr-three}).
The expansion of the base is multi-affine in the variables
$\tan(t\lambda_v)$, so that only cumulants of sets of distinct vertices of the
support occur.  For a support of at most three vertices these are two-point
functions, and part (i) supplies the comparison; no cumulant of four or more
distinct vertices is needed.  For larger
supports the same argument gives a sufficient condition in terms of finitely
many higher cumulants (Proposition~\ref{prop:corr-cumulant-criterion}); this
condition is taken up in Section~\ref{sec:stronger}.

\paragraph{Conventions.}
In this section $G=(V,E)$ is a graph with couplings $\bJ\in(0,\infty)^E$, and
$\cov\colon H\to G$ is a finite cover with the pulled-back couplings.  We say
explicitly when $G$ is assumed to be connected.  For a graph $X$ with
couplings and a real field $\bh\in\R^{V(X)}$ we write
\[
  \avg{f}_{X,\bh}=\frac1{\ZZ_X(\bh)}\sum_{\sigma\in\{\pm1\}^{V(X)}}f(\sigma)
  \exp\Bigl(\sum_{e=uv\in E(X)}J_e\sigma_u\sigma_v+\sum_{v}h_v\sigma_v\Bigr),
  \qquad \avg{f}_X=\avg{f}_{X,0},
\]
and $\sigma^A=\prod_{v\in A}\sigma_v$ for $A\subseteq V(X)$.  By the
symmetry $\sigma\mapsto-\sigma$, $\avg{\sigma^A}_X=0$ whenever $\abs A$ is odd;
in particular $\avg{\sigma_v}_X=0$.  When $G$ is connected, every connected
component $H_0$ of $H$ is a cover of $G$ (Lemma~\ref{lem:components}), and
$\abs{\cov^{-1}(b)\cap V(H_0)}$ is the number of sheets of $H_0$ for every
$b\in V$.  The cover is trivial precisely when every component has one sheet.
If $H_0$ has one sheet, then $\cov|_{H_0}\colon H_0\to G$ is an isomorphism of
graphs with couplings.

\subsection{Random currents}\label{sec:corr-currents}

\begin{definition}[Currents]\label{def:corr-currents}
Let $X$ be a graph with couplings $J_e>0$.  A \emph{current} on $X$ is a map
$n\colon E(X)\to\Z_{\ge0}$.  Its degree at $v$ is
$\deg_n(v)=\sum_{e\ni v}n(e)$, the sum over the edges incident to $v$, and its
set of \emph{sources} is $\partial n=\{v:\deg_n(v)\text{ odd}\}$.  Its weight
is $w_X(n)=\prod_{e}J_e^{n(e)}/n(e)!$.  For $A\subseteq V(X)$ put
\[
  \crlZ_X^A=\sum_{n:\ \partial n=A}w_X(n).
\]
For a path $P$ in $X$ we write $\ones_P$ for the current equal to $1$ on the
edges of $P$ and $0$ elsewhere.
\end{definition}

The series defining $\crlZ_X^A$ converges, since
$\sum_n w_X(n)=\exp(\sum_eJ_e)$.  If $P$ is a path with distinct vertices from
$u$ to $v\ne u$, then $\partial\ones_P=\{u,v\}$ and $w_X(\ones_P)>0$.

\begin{lemma}[Random current representation]\label{lem:corr-currents}
For every $A\subseteq V(X)$,
\[
  \sum_{\sigma\in\{\pm1\}^{V(X)}}\sigma^A
  \exp\Bigl(\sum_{e=uv}J_e\sigma_u\sigma_v\Bigr)=2^{\abs{V(X)}}\crlZ_X^A,
  \qquad\text{hence}\qquad
  \avg{\sigma^A}_X=\frac{\crlZ_X^A}{\crlZ_X^\varnothing}.
\]
In particular $\avg{\sigma_u\sigma_v}_X\ge0$ for all $u,v$, and
$\avg{\sigma_u\sigma_v}_X>0$ if $u$ and $v$ lie in the same connected
component of $X$.
\end{lemma}

\begin{proof}
Expanding $\exp(J_e\sigma_u\sigma_v)=\sum_{k\ge0}J_e^k(\sigma_u\sigma_v)^k/k!$
for every edge and multiplying out gives
$\exp(\sum_eJ_e\sigma_u\sigma_v)=\sum_n w_X(n)\prod_v\sigma_v^{\deg_n(v)}$, an
absolutely convergent series.  Multiply by $\sigma^A$ and sum over $\sigma$,
exchanging the two sums.  Since $\sum_{\sigma_v=\pm1}\sigma_v^k$ equals $2$ for
even $k$ and $0$ for odd $k$, the current $n$ contributes
$2^{\abs{V(X)}}w_X(n)$ if $\deg_n(v)+\ones_A(v)$ is even for every $v$, that
is, if $\partial n=A$, and $0$ otherwise.  This proves the identity; the
formula for $\avg{\sigma^A}_X$ follows by dividing by the case
$A=\varnothing$.  The last statement follows from $\crlZ_X^{\{u,v\}}\ge
w_X(\ones_P)>0$ for a path $P$ from $u$ to $v$ when $u\ne v$, and from
$\avg{\sigma_u^2}_X=1$.
\end{proof}

We shall compare products of current sums on two graphs.  The following
setting covers both applications.

\begin{definition}[Lifting pairs]\label{def:corr-lifting-pair}
A \emph{lifting pair} $(X,Y,p,\tau)$ consists of graphs $X$ and $Y$ with
positive couplings, a graph morphism $p\colon Y\to X$ (a map on vertices and a
map on edges such that an edge with endpoints $y,y'$ is mapped to an edge with
endpoints $p(y),p(y')$) with $J_{\tilde e}=J_{p(\tilde e)}$ for every
$\tilde e\in E(Y)$, and a vertex $\tau\in V(X)$, such that the following holds:
for every $y\in V(Y)$ with $p(y)\ne\tau$, the map $p$ is a bijection from the
edges of $Y$ incident to $y$ onto the edges of $X$ incident to $p(y)$.
\end{definition}

If $p(y)=u\ne\tau$ and $e$ is an edge of $X$ at $u$, the unique edge
$\tilde e$ of $Y$ at $y$ with $p(\tilde e)=e$ is the \emph{lift of $e$ at
$y$}.  Since $X$ has no loops, the endpoints $u,v$ of $e$ are distinct, and
the endpoint of $\tilde e$ other than $y$ lies over $v$.  Every cover
$\cov\colon H\to G$ gives a lifting pair $(G,H,\cov,\tau)$ for every
$\tau\in V$.

For $e\in E(X)$ let $\crlB_e=\{e\}\cup p^{-1}(e)$.  These sets, the
\emph{box classes}, partition $E(X)\sqcup E(Y)$, and all members of
$\crlB_e$ carry the coupling $J_e$.  For $N\in\Z_{\ge0}^{E(X)}$ a
\emph{labelled configuration with totals $N$} is a family
$\omega=(\omega_e)_{e\in E(X)}$ of maps
$\omega_e\colon\{1,\dots,N_e\}\to\crlB_e$.  We think of the elements of
$\{1,\dots,N_e\}$ as the labels of $e$ and of the members of $\crlB_e$ as
boxes; the label $\ell$ lies in the box $\omega_e(\ell)$.  The configuration
induces currents
\[
  n_X^\omega(e)=\abs{\omega_e^{-1}(e)}\quad(e\in E(X)),\qquad
  n_Y^\omega(\tilde e)=\abs{\omega_{p(\tilde e)}^{-1}(\tilde e)}\quad
  (\tilde e\in E(Y)).
\]
For $A\subseteq V(X)$ and $B\subseteq V(Y)$ let $\Omega_N(A,B)$ be the finite
set of labelled configurations with totals $N$, $\partial n_X^\omega=A$ and
$\partial n_Y^\omega=B$, and put $w(N)=\prod_{e\in E(X)}J_e^{N_e}/N_e!>0$.

\begin{lemma}[Labelled configurations]\label{lem:corr-labelled}
For $A\subseteq V(X)$ and $B\subseteq V(Y)$,
\[
  \crlZ_X^A\,\crlZ_Y^B=\sum_{N\in\Z_{\ge0}^{E(X)}}w(N)\,\abs{\Omega_N(A,B)} .
\]
\end{lemma}

\begin{proof}
The left side is $\sum w_X(n_X)w_Y(n_Y)$ over pairs of currents with
$\partial n_X=A$, $\partial n_Y=B$.  Fix such a pair and let
$N_e=n_X(e)+\sum_{\tilde e\in p^{-1}(e)}n_Y(\tilde e)$.  Since
$J_{\tilde e}=J_e$ for $\tilde e\in p^{-1}(e)$,
\[
  w_X(n_X)w_Y(n_Y)=\prod_{e\in E(X)}
  \frac{J_e^{N_e}}{n_X(e)!\prod_{\tilde e\in p^{-1}(e)}n_Y(\tilde e)!}
  =w(N)\prod_{e\in E(X)}\frac{N_e!}{n_X(e)!\prod_{\tilde e\in p^{-1}(e)}n_Y(\tilde e)!}.
\]
The last product is the number of labelled configurations with totals $N$
that induce $(n_X,n_Y)$, a product of multinomial coefficients.  Summing over
the pairs, which is legitimate for series of nonnegative terms, gives the
claim.
\end{proof}

\subsection{The exploration and the switching map}\label{sec:corr-switching}

Fix a lifting pair $(X,Y,p,\tau)$, a vertex $a\in V(X)$ with $a\ne\tau$, a
vertex $x\in p^{-1}(a)$, and a total order on $E(X)$.  An \emph{answer rule}
is a map $\crlr$ that assigns to every pair $(e,\tilde e)$ with
$e\in E(X)$ and $\tilde e\in p^{-1}(e)$ one of the answers \emph{success} or
\emph{failure}.  A labelled configuration $\omega$ defines the answer rule
$\crlr_\omega$: $\crlr_\omega(e,\tilde e)$ is success if and only if at least
one label of $e$ lies in the box $e$ or in the box $\tilde e$, that is, if and
only if $n_X^\omega(e)+n_Y^\omega(\tilde e)\ge1$.

\paragraph{The exploration.}
Given an answer rule $\crlr$, the exploration $\crlRun(\crlr)$ is the
following procedure.  It maintains a list $S$ of \emph{discovered} vertices of
$X$, a map $s$ from $S$ to $V(Y)$ with $p(s(u))=u$, a set $F$ of edges of $X$
(the tree edges), and for each $e\in F$ an edge $\tilde e\in p^{-1}(e)$ (its
recorded lift).
\begin{enumerate}[label=\textup{(E\arabic*)}]
\item Start with $S=(a)$, $s(a)=x$, $F=\varnothing$; no vertex is processed.
\item If $\tau\in S$, or if every vertex of $S$ is processed, stop.
Otherwise let $u$ be the first vertex of the list $S$ that is not processed.
\item Go through the edges $e$ of $X$ incident to $u$ in the fixed order.  Let
$v$ be the other endpoint of $e$.  If $v$ is already in $S$, pass to the next
edge.  Otherwise let $\tilde e$ be the lift of $e$ at $s(u)$ (it exists and is
unique because $p(s(u))=u\ne\tau$) and \emph{query} the pair $(e,\tilde e)$.
If $\crlr(e,\tilde e)$ is success, append $v$ to $S$, let $s(v)$ be the
endpoint of $\tilde e$ other than $s(u)$, add $e$ to $F$ with recorded lift
$\tilde e$, and say that $v$ is discovered from $u$; if moreover $v=\tau$,
stop the procedure.  If the answer is failure, pass to the next edge.
\item Mark $u$ as processed and return to step (E2).
\end{enumerate}
The procedure stops after finitely many steps, since every vertex is
discovered and processed at most once.  We write $\crlRun(\omega)$ for
$\crlRun(\crlr_\omega)$.  Note that $\tau$ is never processed: once it is
discovered the procedure stops.

\begin{lemma}[Properties of the exploration]\label{lem:corr-exploration}
Let $\crlr$ be an answer rule.
\begin{enumerate}[label=\textup{(\alph*)}]
\item Every edge of $X$ is queried at most once in $\crlRun(\crlr)$.
\item At the end, $F$ is the edge set of a tree with vertex set $S$.  If
$v\in S$ and $a=v_0,v_1,\dots,v_k=v$ is the path from $a$ to $v$ in this
tree, with edges $e_1,\dots,e_k$, then $v_i$ was discovered from $v_{i-1}$
through $e_i$, the recorded lift $\tilde e_i$ of $e_i$ joins $s(v_{i-1})$ and
$s(v_i)$, and $s(v_0),\dots,s(v_k)$ is a path in $Y$ with distinct vertices
and distinct edges $\tilde e_1,\dots,\tilde e_k$.
\item If $\crlr'$ is another answer rule that agrees with $\crlr$ on every
pair queried in $\crlRun(\crlr)$, then $\crlRun(\crlr')$ makes the same
queries, receives the same answers and produces the same $S$, $s$, $F$ and
recorded lifts as $\crlRun(\crlr)$.
\item If $\omega$ is a labelled configuration with
$\partial n_X^\omega=\{a,\tau\}$, then $\crlRun(\omega)$ stops because $\tau$
has been discovered.
\end{enumerate}
\end{lemma}

\begin{proof}
(a) An edge $e=uv$ is queried only while one of its endpoints, say $u$, is
being processed, and only if $v\notin S$ at that moment.  Each vertex is
processed once.  If $v$ is processed later, then $u\in S$ by then, and $e$ is
not queried again.

(b) Every discovered vertex $v\ne a$ enters $F$ together with exactly one edge
joining it to the vertex $u$ from which it was discovered, which was
discovered earlier.  Hence $F$ is a tree on $S$ in which the neighbour of $v$
on the path to $a$ is the vertex from which $v$ was discovered; this gives the
description of the path.  By construction $\tilde e_i$ is the lift of $e_i$ at
$s(v_{i-1})$ and its other endpoint is $s(v_i)$.  The vertices $s(v_i)$ are
distinct because $p(s(v_i))=v_i$ are distinct, and the edges $\tilde e_i$ are
distinct because $p(\tilde e_i)=e_i$ are distinct.

(c) The state of the procedure before the $j$-th query, and hence the $j$-th
queried pair, is determined by the answers to the first $j-1$ queries.  By
induction on $j$, the two runs make the same $j$-th query and, by assumption,
receive the same answer.  Hence the runs coincide, including the moment at
which they stop.

(d) Suppose that the run stops with $\tau\notin S$.  Then every vertex of $S$
has been processed.  Let $e=uv$ be an edge with $u\in S$ and $v\notin S$ at
the end.  When $u$ was processed, $v$ was not in $S$, so the pair $(e,\tilde
e)$ with $\tilde e$ the lift at $s(u)$ was queried, and the answer was failure
since $v$ was not added.  In particular $n_X^\omega(e)=0$.  Therefore
\[
  \sum_{v\in S}\deg_{n_X^\omega}(v)=2\sum_{e\subseteq S}n_X^\omega(e),
\]
the sum on the right over the edges with both endpoints in $S$, is even, and
$S$ contains an even number of sources of $n_X^\omega$.  But
$S\cap\partial n_X^\omega=\{a\}$, a contradiction.
\end{proof}

For $N\in\Z_{\ge0}^{E(X)}$ put
\[
  \Omega_N^{\crlin}=\Omega_N(\{a,\tau\},\varnothing),\qquad
  \Omega_N^{\crlout}=\bigcup_{y\in p^{-1}(\tau)}\Omega_N(\varnothing,\{x,y\}),
\]
a disjoint union.  Note that $x\ne y$ for $y\in p^{-1}(\tau)$, because
$p(x)=a\ne\tau$.

\begin{proposition}[Switching]\label{prop:corr-switching}
For every $N$ there is an injection
$\Phi\colon\Omega_N^{\crlin}\to\Omega_N^{\crlout}$ with the following
property: if $\omega'=\Phi(\omega)$, then $\crlRun(\omega')$ discovers $\tau$
and $\partial n_Y^{\omega'}=\{x,s(\tau)\}$, where $s$ is the map produced by
$\crlRun(\omega')$.  Consequently
\begin{equation}\label{eq:corr-switching}
  \sum_{y\in p^{-1}(\tau)}\crlZ_X^\varnothing\crlZ_Y^{\{x,y\}}
  -\crlZ_X^{\{a,\tau\}}\crlZ_Y^\varnothing
  =\sum_{N}w(N)\,\abs{\Omega_N^{\crlout}\setminus\Phi(\Omega_N^{\crlin})}\ \ge\ 0 .
\end{equation}
\end{proposition}

\begin{proof}
Let $\omega\in\Omega_N^{\crlin}$.  By
Lemma~\ref{lem:corr-exploration}(d), $\crlRun(\omega)$ discovers $\tau$.  Let
$a=v_0,\dots,v_k=\tau$ be the tree path, with edges $e_1,\dots,e_k$ and
recorded lifts $\tilde e_1,\dots,\tilde e_k$ as in
Lemma~\ref{lem:corr-exploration}(b); $k\ge1$ since $a\ne\tau$.  The query of
$(e_i,\tilde e_i)$ was successful, so the set $L_i$ of labels of $e_i$ lying in
the box $e_i$ or in the box $\tilde e_i$ is nonempty.  Let $\ell_i=\min L_i$.
Define $\Phi(\omega)=\omega'$ by moving, for each $i$, the label $\ell_i$ from
the box of $\{e_i,\tilde e_i\}$ in which it lies to the other one; all other
labels stay where they are.  The totals are unchanged.

\emph{The run is unchanged.}  We claim that $\crlr_{\omega'}$ agrees with
$\crlr_\omega$ on every pair queried in $\crlRun(\omega)$.  A queried pair
$(e,\tilde e)$ with $e\notin\{e_1,\dots,e_k\}$ involves only boxes of the class
$\crlB_e$, which $\omega$ and $\omega'$ fill in the same way.  By
Lemma~\ref{lem:corr-exploration}(a) the only queried pair involving $e_i$ is
$(e_i,\tilde e_i)$, and the set of labels of $e_i$ lying in its two boxes is
$L_i\ne\varnothing$ for both configurations.  By
Lemma~\ref{lem:corr-exploration}(c), $\crlRun(\omega')$ produces the same tree,
the same map $s$, the same path and the same recorded lifts as
$\crlRun(\omega)$.  In particular it discovers $\tau$.

\emph{Sources.}  If $n$ is a current and $P$ is a path with distinct vertices
from $u$ to $v\ne u$, then changing $n$ by $\pm1$ on each edge of $P$ (with
arbitrary signs) changes the parity of the degree exactly at $u$ and $v$:
an interior vertex of $P$ meets two edges of $P$, an endpoint meets one.
In $X$, $n_X$ changes by $\pm1$ on the edges of the tree path from $a$ to
$\tau$ and nowhere else, so $\partial n_X^{\omega'}=\{a,\tau\}\triangle\{a,\tau\}
=\varnothing$.  In $Y$, $n_Y$ changes by $\mp1$ on the edges of the path
$s(v_0),\dots,s(v_k)$ from $x$ to $s(\tau)$, which has distinct vertices by
Lemma~\ref{lem:corr-exploration}(b), so $\partial n_Y^{\omega'}=\{x,s(\tau)\}$
with $s(\tau)\in p^{-1}(\tau)$.  Thus $\omega'\in\Omega_N^{\crlout}$, and the
stated property of the image holds.

\emph{Injectivity.}  Let $\omega'=\Phi(\omega)$.  Running the exploration on
$\omega'$ recovers the path $e_1,\dots,e_k$ and the lifts $\tilde e_i$, as
shown above.  The set of labels of $e_i$ lying in $\{e_i,\tilde e_i\}$ is
$L_i$ in $\omega'$ as well, so $\ell_i=\min L_i$ is determined by $\omega'$;
moving each $\ell_i$ back to the other box returns $\omega$.  Hence $\omega$
is determined by $\Phi(\omega)$.

Finally, by Lemma~\ref{lem:corr-labelled} the left side of
\eqref{eq:corr-switching} equals
$\sum_Nw(N)(\abs{\Omega_N^{\crlout}}-\abs{\Omega_N^{\crlin}})$, which is the
middle expression because $\Phi$ is injective.
\end{proof}

\subsection{Two-point correlations at zero field}\label{sec:corr-two-point}

\begin{theorem}[Fibre sums of two-point correlations]\label{thm:corr-two-point}
Let $\cov\colon H\to G$ be a finite cover, $a,b\in V$ and $x\in\cov^{-1}(a)$.
Then
\begin{equation}\label{eq:corr-fibre-sum}
  \sum_{y\in\cov^{-1}(b)}\avg{\sigma_x\sigma_y}_H\ \ge\ \avg{\sigma_a\sigma_b}_G .
\end{equation}
Suppose that $G$ is connected, and let $H_0$ be the connected component of $H$
containing $x$.  If $H_0$ has at least two sheets, the inequality is strict
for every $b\in V$.  If $H_0$ has one sheet, equality holds for every
$b\in V$.
\end{theorem}

\begin{proof}
\emph{The case $a=b$.}  The term $y=x$ equals $1=\avg{\sigma_a^2}_G$, and the
other terms are nonnegative by Lemma~\ref{lem:corr-currents}.  If $G$ is
connected and $H_0$ has at least two sheets, there is $y\in\cov^{-1}(a)\cap
V(H_0)$ with $y\ne x$, and $\avg{\sigma_x\sigma_y}_H>0$ by
Lemma~\ref{lem:corr-currents}, so the inequality is strict.

\emph{The case $a\ne b$.}  Apply Proposition~\ref{prop:corr-switching} to the
lifting pair $(G,H,\cov,b)$ with the vertices $a$ and $x$.  Dividing
\eqref{eq:corr-switching} by $\crlZ_G^\varnothing\crlZ_H^\varnothing>0$ and
using Lemma~\ref{lem:corr-currents} gives \eqref{eq:corr-fibre-sum}.

Now let $G$ be connected and let $H_0$ have at least two sheets.  Let
$\crlr_1$ be the answer rule that answers success to every pair.  In
$\crlRun(\crlr_1)$ the set $S$ grows until $b$ is discovered: if the run
stopped with $b\notin S$ and all of $S$ processed, an edge of the connected
graph $G$ joining $S$ to its complement would have been queried with answer
failure.  Let $s_1$ be the map produced by $\crlRun(\crlr_1)$.  Since
$\abs{\cov^{-1}(b)\cap V(H_0)}\ge2$, we may choose $y\in\cov^{-1}(b)\cap
V(H_0)$ with $y\ne s_1(b)$, and a path $P$ in $H_0$ from $x$ to $y$ with
distinct vertices.  Consider a labelled configuration $\omega'$ inducing the
currents $n_G\equiv2$ and $n_H=\ones_P$; its totals are
$N_e=2+\abs{E(P)\cap\cov^{-1}(e)}$.  Then $\partial n_G=\varnothing$ and
$\partial n_H=\{x,y\}$, so $\omega'\in\Omega_N^{\crlout}$.  Every box $e$ of
the base contains two labels, so $\crlr_{\omega'}=\crlr_1$, and
$\crlRun(\omega')$ produces the map $s_1$.  If $\omega'$ were in the image of
$\Phi$, Proposition~\ref{prop:corr-switching} would give $\partial
n_H=\{x,s_1(b)\}$, which is false.  Hence the right side of
\eqref{eq:corr-switching} is at least $w(N)>0$, and \eqref{eq:corr-fibre-sum}
is strict.

\emph{One sheet.}  If $H_0$ has one sheet, then $\cov|_{H_0}$ is an
isomorphism onto $G$, and $\cov^{-1}(b)\cap V(H_0)$ consists of one vertex
$y_b$.  The Ising measure on $H$ is the product of the measures on the
components, so $\avg{\sigma_x\sigma_y}_H=\avg{\sigma_x}_H\avg{\sigma_y}_H=0$
for $y\notin V(H_0)$, while
$\avg{\sigma_x\sigma_{y_b}}_H=\avg{\sigma_x\sigma_{y_b}}_{H_0}
=\avg{\sigma_a\sigma_b}_G$.
\end{proof}

The inequality holds for each lift $x$ separately; no average over the fibre
of $a$ is taken.  Summing \eqref{eq:corr-fibre-sum} over $b$ with weights gives
the comparison of susceptibilities and of linear responses.

\begin{corollary}[Susceptibility and linear response]\label{cor:corr-susceptibility}
Let $G$ be connected, $\cov\colon H\to G$ a finite cover, $x\in\cov^{-1}(a)$,
and let $\chi_X(v)=\sum_{w\in V(X)}\avg{\sigma_v\sigma_w}_X$.  Then
$\chi_H(x)\ge\chi_G(a)$.  More generally, for every direction $\lam$ on $V$,
\[
  \frac{d}{dh}\Big|_{h=0}\avg{\sigma_x}_{H,h\cov^*\lam}
  =\sum_{y\in V(H)}\lambda_{\cov(y)}\avg{\sigma_x\sigma_y}_H
  \ \ge\ \sum_{b\in V}\lambda_b\avg{\sigma_a\sigma_b}_G
  =\frac{d}{dh}\Big|_{h=0}\avg{\sigma_a}_{G,h\lam}.
\]
Both inequalities are strict if the component of $H$ containing $x$ has at
least two sheets, and are equalities otherwise.
\end{corollary}

\begin{proof}
The derivative of $\avg{\sigma_x}_{X,h\boldsymbol\mu}$ at $h=0$ is
$\sum_y\mu_y(\avg{\sigma_x\sigma_y}_X-\avg{\sigma_x}_X\avg{\sigma_y}_X)
=\sum_y\mu_y\avg{\sigma_x\sigma_y}_X$.  Grouping the vertices $y$ of $H$ by
the fibres $\cov^{-1}(b)$ and applying Theorem~\ref{thm:corr-two-point} to
each $b$ with $\lambda_b>0$ gives the claim; there is at least one such $b$.
The susceptibility is the case $\lam=\ones$.
\end{proof}

\subsection{Magnetization in nonnegative real fields}\label{sec:corr-real}

\begin{theorem}[Magnetization of one lift]\label{thm:corr-magnetization}
Let $\cov\colon H\to G$ be a finite cover, $\bh\in[0,\infty)^V$, $a\in V$ and
$x\in\cov^{-1}(a)$.  Then
\begin{equation}\label{eq:corr-magnetization}
  \avg{\sigma_x}_{H,\cov^*\bh}\ \ge\ \avg{\sigma_a}_{G,\bh}.
\end{equation}
Suppose that $G$ is connected and let $H_0$ be the component of $H$ containing
$x$.  The inequality is strict if $\bh\ne0$ and $H_0$ has at least two sheets.
It is an equality if $\bh=0$ (both sides vanish) or if $H_0$ has one sheet.
\end{theorem}

The comparison is between the magnetization of one prescribed lift $x$ and
that of $a$; it is not an average over the fibre of $a$.

\paragraph{The auxiliary vertex.}
Let $V_+=\{v\in V:h_v>0\}$.  Let $G^+$ be $G$ with one new vertex $g$ and, for
each $v\in V_+$, a new edge $f_v=vg$ with coupling $h_v$.  Let $H^+$ be $H$
with \emph{one} new vertex $g'$ and, for each $y\in\cov^{-1}(V_+)$, a new edge
$f_y=yg'$ with coupling $h_{\cov(y)}$.  Note that $H^+$ is not a cover of
$G^+$: the vertex $g'$ has $\abs{\cov^{-1}(V_+)}$ edges.  Extend $\cov$ to a
graph morphism $p\colon H^+\to G^+$ by $p(g')=g$ and $p(f_y)=f_{\cov(y)}$.

\begin{lemma}\label{lem:corr-ghost}
$(G^+,H^+,p,g)$ is a lifting pair, and
$\avg{\sigma_a}_{G,\bh}=\avg{\sigma_a\sigma_g}_{G^+}$,
$\avg{\sigma_x}_{H,\cov^*\bh}=\avg{\sigma_x\sigma_{g'}}_{H^+}$.
\end{lemma}

\begin{proof}
The couplings agree along $p$ by construction.  Let $y\in V(H)$, so
$p(y)\ne g$.  The edges of $H^+$ at $y$ are the edges of $H$ at $y$, together
with $f_y$ when $\cov(y)\in V_+$; the edges of $G^+$ at $\cov(y)$ are the edges
of $G$ at $\cov(y)$, together with $f_{\cov(y)}$ when $\cov(y)\in V_+$.  Since
$\cov$ is a cover and $p(f_y)=f_{\cov(y)}$, $p$ is a bijection between these
sets.  The only vertex of $H^+$ over $g$ is $g'$, where nothing is required.

For the correlations, sum first over $\sigma_g=\pm1$.  Using
$\ZZ_G(-\bh)=\ZZ_G(\bh)$ (substitute $\sigma\mapsto-\sigma$),
\[
  \sum_{\sigma,\sigma_g}\exp\Bigl(\sum_{e}J_e\sigma_u\sigma_v
  +\sigma_g\sum_{v}h_v\sigma_v\Bigr)=\ZZ_G(\bh)+\ZZ_G(-\bh)=2\ZZ_G(\bh),
\]
and in the same way the sum with the extra factor $\sigma_a\sigma_g$ equals
$2\sum_\sigma\sigma_a\exp(\sum_eJ_e\sigma_u\sigma_v+\sum_vh_v\sigma_v)$.
The ratio is $\avg{\sigma_a}_{G,\bh}$.  The vertices with $h_v=0$ carry no
edge to $g$, which is consistent.  The same computation on $H^+$, where every
$y$ is joined to the single vertex $g'$ with coupling $h_{\cov(y)}$, gives the
second identity.
\end{proof}

\begin{proof}[Proof of Theorem~\ref{thm:corr-magnetization}]
By Lemma~\ref{lem:corr-ghost} and Proposition~\ref{prop:corr-switching} for
the lifting pair $(G^+,H^+,p,g)$ with the vertices $a\ne g$ and $x$, where
$p^{-1}(g)=\{g'\}$,
\[
  \crlZ_{G^+}^\varnothing\crlZ_{H^+}^{\{x,g'\}}-\crlZ_{G^+}^{\{a,g\}}\crlZ_{H^+}^\varnothing
  =\sum_Nw(N)\abs{\Omega_N^{\crlout}\setminus\Phi(\Omega_N^{\crlin})}\ge0 .
\]
Dividing by $\crlZ_{G^+}^\varnothing\crlZ_{H^+}^\varnothing$ and using
Lemma~\ref{lem:corr-currents} gives \eqref{eq:corr-magnetization}.

\emph{Strictness.}  Let $G$ be connected, $\bh\ne0$, and let $H_0$ have at
least two sheets.  Choose $b$ with $h_b>0$.  Let $\crlr_0$ be the answer rule
that answers success to the pairs $(e,\tilde e)$ with $e\in E(G)$ and failure
to the pairs $(f_v,f_y)$.  In $\crlRun(\crlr_0)$ the vertex $g$ is never
discovered, and, as in the proof of Theorem~\ref{thm:corr-two-point}, the run
discovers every vertex of the connected graph $G$; let $s_0$ be its map.
Choose $y\in\cov^{-1}(b)\cap V(H_0)$ with $y\ne s_0(b)$, and a path $P$ in
$H_0$ with distinct vertices from $x$ to $y$.  Since $s_0(a)=x$, we have $y\ne
x$ also when $b=a$, so $P$ has at least one edge.  Let $\omega'$ be a labelled
configuration inducing the currents
\[
  n_{G^+}(e)=2\ (e\in E(G)),\quad n_{G^+}(f_v)=0\ (v\in V_+),\qquad
  n_{H^+}=\ones_P+\ones_{\{f_y\}} .
\]
Then $\partial n_{G^+}=\varnothing$ and $\partial n_{H^+}=\{x,g'\}$: the vertex
$y$ meets one edge of $P$ and the edge $f_y$.  So $\omega'\in
\Omega_N^{\crlout}$, and $w(N)>0$ because all couplings involved are positive
(the class of $f_b$ has total $1$ and coupling $h_b>0$).

The rule $\crlr_{\omega'}$ agrees with $\crlr_0$ on every pair queried in
$\crlRun(\crlr_0)$.  Pairs with $e\in E(G)$ receive success from both rules,
since the box $e$ contains two labels.  A queried pair with a field edge has
the form $(f_u,f_{s_0(u)})$ with $u\in V_+$.  The box $f_u$ is empty in
$\omega'$, and the box $f_{s_0(u)}$ is nonempty only if $s_0(u)=y$, which
would force $u=\cov(y)=b$ and $s_0(b)=y$, contrary to the choice of $y$.  So
both rules answer failure.  By Lemma~\ref{lem:corr-exploration}(c),
$\crlRun(\omega')=\crlRun(\crlr_0)$ does not discover $g$, and by
Proposition~\ref{prop:corr-switching} $\omega'$ is not in the image of $\Phi$.
Hence the difference above is at least $w(N)>0$.

\emph{Equality cases.}  If $\bh=0$ both sides of \eqref{eq:corr-magnetization}
vanish by symmetry.  If $H_0$ has one sheet, the measure on $H$ with the field
$\cov^*\bh$ is a product over the components, and $\cov|_{H_0}$ is an
isomorphism onto $G$ carrying $\cov^*\bh$ to $\bh$, so
$\avg{\sigma_x}_{H,\cov^*\bh}=\avg{\sigma_x}_{H_0,\cov^*\bh}=\avg{\sigma_a}_{G,\bh}$.
\end{proof}

Integrating Theorem~\ref{thm:corr-magnetization} along rays gives a comparison
of partition functions in nonnegative fields.

\begin{corollary}[All-plus probabilities and partition functions]\label{cor:corr-partition}
Let $G$ be connected, let $\cov\colon H\to G$ have $m$ sheets, let
$\bh\in[0,\infty)^V$ and let $S\subseteq V$ be nonempty.  Then
\begin{equation}\label{eq:corr-all-plus}
  \Pr\nolimits_{H,\cov^*\bh}\bigl(\sigma_y=+1\text{ for all }y\in\cov^{-1}(S)\bigr)
  \ \ge\ \Pr\nolimits_{G,\bh}\bigl(\sigma_v=+1\text{ for all }v\in S\bigr)^m
\end{equation}
and
\begin{equation}\label{eq:corr-ruozzi}
  \ZZ_H(\cov^*\bh)\le\ZZ_G(\bh)^m .
\end{equation}
Both inequalities are strict if the cover is nontrivial, and are equalities
if it is trivial.
\end{corollary}

\begin{proof}
Let $D(\bh)=\log\ZZ_G(\bh)-m^{-1}\log\ZZ_H(\cov^*\bh)$, a smooth function on
$\R^V$.  Since $\partial_{h_v}\log\ZZ_G(\bh)=\avg{\sigma_v}_{G,\bh}$ and
$\partial_{h_v}\log\ZZ_H(\cov^*\bh)=\sum_{y\in\cov^{-1}(v)}\avg{\sigma_y}_{H,\cov^*\bh}$,
\[
  \partial_{h_v}D(\bh)=\frac1m\sum_{y\in\cov^{-1}(v)}
  \bigl(\avg{\sigma_v}_{G,\bh}-\avg{\sigma_y}_{H,\cov^*\bh}\bigr)\le0
  \qquad(\bh\in[0,\infty)^V)
\]
by Theorem~\ref{thm:corr-magnetization}, as $\abs{\cov^{-1}(v)}=m$.  If the
cover is nontrivial and $\bh\ne0$, then every fibre $\cov^{-1}(v)$ meets a
component with at least two sheets, and $\partial_{h_v}D(\bh)<0$ for every
$v$.

For $r\ge0$ let $\bh^{(r)}=\bh+r\ones_S$.  Then $r\mapsto D(\bh^{(r)})$ is
nonincreasing, and strictly decreasing on $[0,\infty)$ if the cover is
nontrivial, since $\bh^{(r)}\ne0$ for $r>0$.  As $r\to\infty$,
\[
  e^{-r\abs S}\ZZ_G(\bh^{(r)})=\sum_\sigma e^{\mathcal H_{G,\bh}(\sigma)}
  e^{r\sum_{v\in S}(\sigma_v-1)}\ \longrightarrow\
  \ZZ_G^{S+}(\bh):=\sum_{\sigma:\ \sigma_S\equiv+1}e^{\mathcal H_{G,\bh}(\sigma)},
\]
where $\mathcal H_{G,\bh}(\sigma)=\sum_eJ_e\sigma_u\sigma_v+\sum_vh_v\sigma_v$;
in the same way, since $\abs{\cov^{-1}(S)}=m\abs S$,
\[
  e^{-rm\abs S}\ZZ_H(\cov^*\bh^{(r)})\ \longrightarrow\
  \ZZ_H^{\cov^{-1}(S)+}(\cov^*\bh).
\]
The
factors $e^{-r\abs S}$ and $e^{-rm\abs S}$ cancel in $D$, so
\[
  D(\bh)\ \ge\ \lim_{r\to\infty}D(\bh^{(r)})
  =\log\ZZ_G^{S+}(\bh)-\frac1m\log\ZZ_H^{\cov^{-1}(S)+}(\cov^*\bh),
\]
with strict inequality for nontrivial covers, because
$D(\bh)>D(\bh^{(1)})\ge\lim_rD(\bh^{(r)})$.  Rearranging gives
\eqref{eq:corr-all-plus}, since the two probabilities are
$\ZZ_G^{S+}/\ZZ_G$ and $\ZZ_H^{\cov^{-1}(S)+}/\ZZ_H$.  For $S=V$ the only
configurations left are the all-plus ones, and
$\ZZ_G^{V+}(\bh)=\exp(\sum_eJ_e+\sum_vh_v)$, while
$\ZZ_H^{V(H)+}(\cov^*\bh)=\exp(m\sum_eJ_e+m\sum_vh_v)$ because every edge and
every vertex of $G$ has exactly $m$ preimages.  Hence the limit vanishes and
$D(\bh)\ge0$, strictly for nontrivial covers, which is
\eqref{eq:corr-ruozzi}.  For a trivial cover $H$ is $m$ disjoint copies of $G$
and both statements are equalities.
\end{proof}

\begin{remark}
Ruozzi \cite{Ruozzi12} proved \eqref{eq:corr-ruozzi} for all real fields, and
more generally for log-supermodular models; its two-sheeted case also follows
from the identity of Section~\ref{sec:double} (Remark~\ref{rem:double-real}).
Corollary~\ref{cor:corr-partition} recovers the case of nonnegative fields
from the pointwise comparison \eqref{eq:corr-magnetization}, which is stronger
than the comparison of fibre averages $\partial_{h_v}D\le0$ from which
\eqref{eq:corr-ruozzi} was derived above.  None of these statements concerns the
imaginary axis, where Conjecture~\ref{conj:main} lives.
\end{remark}

\subsection{Cumulant expansions}\label{sec:corr-cumulants}

For a graph $X$ and a nonempty set $A\subseteq V(X)$ let $\Pi(A)$ be the set of
partitions of $A$ into nonempty blocks.  The zero-field Ursell function
(joint cumulant) of the spins $\sigma_v$, $v\in A$, is
\[
  u_X(A)=\sum_{\varpi\in\Pi(A)}(-1)^{\abs\varpi-1}(\abs\varpi-1)!
  \prod_{B\in\varpi}\avg{\sigma^B}_X ,
\]
and by M\"obius inversion on the lattice of set partitions,
\begin{equation}\label{eq:corr-moment-cumulant}
  \avg{\sigma^B}_X=\sum_{\varpi\in\Pi(B)}\prod_{C\in\varpi}u_X(C)
  \qquad(B\ne\varnothing).
\end{equation}
If $\abs A$ is odd, every partition of $A$ has a block of odd size, whose
moment vanishes, so $u_X(A)=0$.  For $\abs A$ even and at least $2$ we put
\[
  c_X(A)=(-1)^{\abs A/2-1}u_X(A)\ \ge\ 0,
\]
where the sign is the sign rule of Theorem~\ref{thm:cjn} (with distinct
indices).  For two vertices, $c_X(\{u,v\})=\avg{\sigma_u\sigma_v}_X$.  The
cumulants are always computed in the whole graph $X$.

\begin{lemma}[Expansion in imaginary field]\label{lem:corr-expansion}
Let $X$ be a graph with positive couplings and $W\subseteq V(X)$.  Define the
polynomial
\[
  P_X(W;\mathbf z)=\Bigl\langle\prod_{j\in W}(1+iz_j\sigma_j)\Bigr\rangle_X
  \qquad(\mathbf z=(z_j)_{j\in W}).
\]
\begin{enumerate}[label=\textup{(\alph*)}]
\item $P_X(W;\mathbf z)=\sum_{\mathcal A}\prod_{A\in\mathcal A}\bigl(-c_X(A)\,\mathbf z^A\bigr)$,
where $\mathbf z^A=\prod_{j\in A}z_j$ and $\mathcal A$ runs over the families
of pairwise disjoint subsets of $W$ of even size at least $2$, the empty
family included.
\item If $\boldsymbol\mu\in[0,\infty)^{V(X)}$ vanishes outside $W$ and $t\in\C$
satisfies $\cos(t\mu_j)\ne0$ for all $j\in W$, then
\[
  \ZZ_X(it\boldsymbol\mu)=\ZZ_X(0)\prod_{j\in W}\cos(t\mu_j)\cdot
  P_X\bigl(W;(\tan(t\mu_j))_{j\in W}\bigr).
\]
\end{enumerate}
\end{lemma}

\begin{proof}
(a) Expanding the product, $P_X(W;\mathbf z)=\sum_{B\subseteq W}i^{\abs B}
\mathbf z^B\avg{\sigma^B}_X$.  By \eqref{eq:corr-moment-cumulant} and
$i^{\abs B}=\prod_{C\in\varpi}i^{\abs C}$,
$i^{\abs B}\avg{\sigma^B}_X=\sum_{\varpi\in\Pi(B)}\prod_{C\in\varpi}i^{\abs C}u_X(C)$.
Partitions with an odd block contribute zero, and for even $C$,
$i^{\abs C}u_X(C)=(-1)^{\abs C/2}u_X(C)=-c_X(C)$.  A subset $B$ together with a
partition of $B$ into even blocks is the same as a family $\mathcal A$ as in
the statement.

(b) $\ZZ_X(it\boldsymbol\mu)/\ZZ_X(0)=\avg{\prod_{j\in W}e^{it\mu_j\sigma_j}}_X$,
and for $\sigma_j=\pm1$,
$e^{i\theta\sigma_j}=\cos\theta+i\sigma_j\sin\theta=\cos\theta\,(1+i\sigma_j\tan\theta)$.
\end{proof}

\paragraph{Coefficientwise order.}
For a finite set $K$ let $\R[[\mathbf z]]$ be the ring of formal power series
in $(z_k)_{k\in K}$.  We write $f\succeq g$ if every coefficient of $f-g$ is
nonnegative.

\begin{lemma}\label{lem:corr-order}
Let $f,g,f',g'\in\R[[\mathbf z]]$.
\begin{enumerate}[label=\textup{(\alph*)}]
\item If $f\succeq g\succeq0$ and $f'\succeq g'\succeq0$, then
$ff'\succeq gg'\succeq0$.
\item If $f\succeq1$ and $g\succeq0$, then $fg\succeq g$; if $f\succeq1$ and
$g\succeq1$, then $fg\succeq1$.
\item If $f\succeq g\succeq0$ and both have zero constant term, then
$(1-f)^{-1}\succeq(1-g)^{-1}\succeq1$.
\end{enumerate}
\end{lemma}

\begin{proof}
(a) A product of series with nonnegative coefficients has nonnegative
coefficients, and $ff'-gg'=f(f'-g')+(f-g)g'$.  (b) $fg-g=(f-1)g$ and
$fg-1=(f-1)g+(g-1)$.  (c) $(1-f)^{-1}=\sum_{n\ge0}f^n$ converges formally, and
$f^n\succeq g^n\succeq0$ by (a).
\end{proof}

\begin{definition}[Weight systems]\label{def:corr-weight-system}
Let $K$ be a finite set.  A \emph{weight system over $K$} is a triple
$(L,q,c)$ where $L$ is a finite set, $q\colon L\to K$ is a map and $c$ assigns
a number $c(D)\ge0$ to every $D\subseteq L$ of even size at least $2$.  For
$W\subseteq L$ we put
\[
  P_c(W)=\sum_{\mathcal A}\prod_{D\in\mathcal A}\bigl(-c(D)\,\mathbf z^{q(D)}\bigr)
  \in\R[\mathbf z],\qquad \mathbf z^{q(D)}=\prod_{y\in D}z_{q(y)},
\]
with $\mathcal A$ as in Lemma~\ref{lem:corr-expansion}(a) but for subsets of
$W$, and for $a\in W$
\[
  R_c(W,a)=\frac{P_c(W\setminus\{a\})}{P_c(W)}\in\R[[\mathbf z]] .
\]
\end{definition}

The constant term of $P_c(W)$ is $1$, so the quotient is defined.  The two
weight systems we use are, for $K\subseteq V$ and $\widetilde K=\cov^{-1}(K)$,
\[
  (K,\mathrm{id},c_G)\qquad\text{and}\qquad(\widetilde K,\cov|_{\widetilde K},c_H).
\]
By Lemma~\ref{lem:corr-expansion}(a), the first gives $P_{c_G}(W)=P_G(W;\mathbf
z)$, and the second gives $P_{c_H}(W')=P_H(W';\cov^*\mathbf z)$, the
polynomial $P_H$ with $z_y$ replaced by $z_{\cov(y)}$.

\begin{lemma}[Deletion]\label{lem:corr-deletion}
Let $(L,q,c)$ be a weight system, $W\subseteq L$ and $a\in W$.
\begin{enumerate}[label=\textup{(\alph*)}]
\item $P_c(W)=P_c(W\setminus\{a\})-\sum_{D}c(D)\,\mathbf z^{q(D)}\,P_c(W\setminus D)$,
the sum over $D\subseteq W$ with $a\in D$ and $\abs D$ even, $\abs D\ge2$.
\item For such $D$, enumerate $D\setminus\{a\}=\{a_1,\dots,a_r\}$ and put
$W_0=W\setminus\{a\}$, $W_i=W_{i-1}\setminus\{a_i\}$.  Then
\begin{align*}
  Q_c(W,D)&:=\frac{P_c(W\setminus D)}{P_c(W\setminus\{a\})}
  =\prod_{i=1}^rR_c(W_{i-1},a_i),\\
  R_c(W,a)&=\Bigl(1-\sum_{D}c(D)\,\mathbf z^{q(D)}\,Q_c(W,D)\Bigr)^{-1}.
\end{align*}
\item $R_c(W,a)\succeq1$.
\item If $W''\subseteq W'\subseteq L$, then $P_c(W'')/P_c(W')\succeq1$ and
$1/P_c(W')\succeq1/P_c(W'')\succeq1$.
\end{enumerate}
\end{lemma}

\begin{proof}
(a) Split the families $\mathcal A$ according to whether one of their members
contains $a$.  Those that do not contribute $P_c(W\setminus\{a\})$.  Those
whose member containing $a$ is $D$ contribute $-c(D)\mathbf z^{q(D)}$ times the
sum over families in $W\setminus D$.

(b) The first identity is a telescoping product, since $W_r=W\setminus D$ and
$P_c(W_i)/P_c(W_{i-1})=R_c(W_{i-1},a_i)$.  The second follows from (a) after
division by $P_c(W\setminus\{a\})$.

(c) Induction on $\abs W$.  If $W=\{a\}$, then $P_c(W)=1=P_c(\varnothing)$ and
$R_c(W,a)=1$.  In general each $R_c(W_{i-1},a_i)$ in (b) has $\abs{W_{i-1}}<\abs
W$, so $Q_c(W,D)\succeq1\succeq0$ by the induction hypothesis and
Lemma~\ref{lem:corr-order}(b).  Hence the sum in (b) is $\succeq0$ and has zero
constant term, because $\abs D\ge2$; Lemma~\ref{lem:corr-order}(c) gives
$R_c(W,a)\succeq1$.

(d) Deleting the elements of $W'\setminus W''$ one at a time writes
$P_c(W'')/P_c(W')$ as a product of series $R_c(\cdot,\cdot)\succeq1$, which is
$\succeq1$ by Lemma~\ref{lem:corr-order}(b).  The case $W''=\varnothing$ gives
$1/P_c(W')\succeq1$.  Finally
$1/P_c(W')=(P_c(W'')/P_c(W'))\cdot(1/P_c(W''))\succeq1/P_c(W'')$ by
Lemma~\ref{lem:corr-order}(b).
\end{proof}

\begin{lemma}[Comparison of weight systems]\label{lem:corr-comparison}
Let $(K,\mathrm{id},c)$ and $(L,q,c')$ be weight systems over $K$ with $q$
surjective.  Assume the \emph{rooted condition}: for every $A\subseteq K$ of
even size at least $2$, every $a\in A$ and every $x\in q^{-1}(a)$,
\begin{equation}\label{eq:corr-rooted-abstract}
  \sum_{\substack{D\subseteq q^{-1}(A),\ x\in D\\ q|_D\colon D\to A\ \text{bijective}}}
  c'(D)\ \ge\ c(A).
\end{equation}
Then $R_{c'}(W',x)\succeq R_c(W,a)$ whenever $a\in W\subseteq K$,
$q^{-1}(W)\subseteq W'\subseteq L$ and $x\in q^{-1}(a)$.  Moreover
$1/P_{c'}(L)\succeq1/P_c(K)$.
\end{lemma}

\begin{proof}
We prove the first statement by induction on $\abs W$.  If $\abs W=1$, then
$R_c(W,a)=1$ and $R_{c'}(W',x)\succeq1$ by Lemma~\ref{lem:corr-deletion}(c).

Let $\abs W\ge2$.  By Lemma~\ref{lem:corr-deletion}(b),
$R_{c'}(W',x)=(1-f')^{-1}$ and $R_c(W,a)=(1-f)^{-1}$ with
\[
  f'=\sum_{D}c'(D)\,\mathbf z^{q(D)}Q_{c'}(W',D),\qquad
  f=\sum_{A}c(A)\,\mathbf z^{A}Q_c(W,A),
\]
over $D\subseteq W'$ with $x\in D$, respectively $A\subseteq W$ with $a\in A$,
of even size at least $2$.  All terms of $f'$ are $\succeq0$.  Discard those
$D$ that are not mapped bijectively by $q$ onto a subset of $W$; the remaining
$D$ are grouped according to $A=q(D)$, which contains $a$, and for them
$\mathbf z^{q(D)}=\mathbf z^A$.  Conversely, every $D\subseteq q^{-1}(A)$ with
$x\in D$ and $q|_D$ bijective onto $A$ lies in $q^{-1}(W)\subseteq W'$ and
occurs in $f'$.

Fix such $A$ and $D$.  Enumerate $A\setminus\{a\}=\{a_1,\dots,a_r\}$ and
$D\setminus\{x\}=\{x_1,\dots,x_r\}$ with $q(x_i)=a_i$, and put
$W_i=W\setminus\{a,a_1,\dots,a_i\}$, $W'_i=W'\setminus\{x,x_1,\dots,x_i\}$.
Then $a_i\in W_{i-1}$, $x_i\in q^{-1}(a_i)$, $\abs{W_{i-1}}<\abs W$, and
$q^{-1}(W_{i-1})\subseteq W'_{i-1}$: a vertex over $W_{i-1}$ lies in $W'$ and
is none of $x,x_1,\dots,x_{i-1}$, whose images $a,a_1,\dots,a_{i-1}$ are not
in $W_{i-1}$.  By the induction hypothesis
$R_{c'}(W'_{i-1},x_i)\succeq R_c(W_{i-1},a_i)\succeq0$, and by
Lemmas~\ref{lem:corr-deletion}(b) and \ref{lem:corr-order}(a),
$Q_{c'}(W',D)\succeq Q_c(W,A)\succeq0$.  Therefore, using
\eqref{eq:corr-rooted-abstract},
\[
  f'\succeq\sum_{A}\Bigl(\sum_{D\to A}c'(D)\Bigr)\mathbf z^AQ_c(W,A)
  \succeq\sum_Ac(A)\,\mathbf z^AQ_c(W,A)=f\succeq0 .
\]
Both $f$ and $f'$ have zero constant term, and Lemma~\ref{lem:corr-order}(c)
gives $R_{c'}(W',x)\succeq R_c(W,a)$.

For the last statement enumerate $K=\{k_1,\dots,k_r\}$ and choose
$x_j\in q^{-1}(k_j)$, which is possible since $q$ is surjective.  Put
$W_j=K\setminus\{k_1,\dots,k_j\}$ and $W'_j=L\setminus\{x_1,\dots,x_j\}$, so
that $q^{-1}(W_{j-1})\subseteq W'_{j-1}$.  Telescoping as in
Lemma~\ref{lem:corr-deletion}(b),
\[
  \frac1{P_c(K)}=\prod_{j=1}^rR_c(W_{j-1},k_j),\qquad
  \frac1{P_{c'}(L)}=\prod_{j=1}^rR_{c'}(W'_{j-1},x_j)\cdot\frac1{P_{c'}(W'_r)} .
\]
The first part gives $R_{c'}(W'_{j-1},x_j)\succeq R_c(W_{j-1},k_j)\succeq0$,
and $1/P_{c'}(W'_r)\succeq1$ by Lemma~\ref{lem:corr-deletion}(d).
Lemma~\ref{lem:corr-order}(a),(b) gives $1/P_{c'}(L)\succeq1/P_c(K)$.
\end{proof}

\subsection{From coefficients to the first zero}\label{sec:corr-radius}

Let $K$ be a finite set and $\lam\in[0,\infty)^K$.  The Taylor series
$\tan t=\sum_{n\ge0}\theta_nt^n$ has nonnegative coefficients: from
$\tan'=1+\tan^2$ and $\tan0=0$ one gets $\theta_0=0$ and
$(n+1)\theta_{n+1}=[n=0]+\sum_{i+j=n}\theta_i\theta_j$, and induction applies.
Let $\sigma_{\lam}\colon\R[[\mathbf z]]\to\R[[t]]$ be the substitution
$z_k\mapsto\tan(\lambda_kt)=\sum_n\theta_n\lambda_k^nt^n$.  It is a well
defined ring homomorphism, because each $\tan(\lambda_kt)$ has zero constant
term, and it preserves $\succeq$, because it maps every monomial to a series
with nonnegative coefficients.  If $f\succeq g\succeq0$ in $\R[[t]]$, then the
radius of convergence of $f$ is at most that of $g$.

For a graph $X$ with positive couplings, a direction $\boldsymbol\mu$ on $X$
and a finite set $W\supseteq\operatorname{supp}\boldsymbol\mu$, put
\[
  \varphi_{X,\boldsymbol\mu}(t)=\frac{\ZZ_X(0)\prod_{j\in W}\cos(t\mu_j)}{\ZZ_X(it\boldsymbol\mu)} .
\]
This is a meromorphic function on $\C$: numerator and denominator are entire,
and the denominator is $\ZZ_X(0)>0$ at $t=0$.  Its poles are among the zeros
of $t\mapsto\ZZ_X(it\boldsymbol\mu)$.

\begin{lemma}[Taylor series]\label{lem:corr-taylor}
Let $G$ be connected, $K\subseteq V$, $\widetilde K=\cov^{-1}(K)$, and let $\lam$ be a
direction on $V$ vanishing outside $K$.  The Taylor series at $0$ of
$\varphi_{G,\lam}$ (with $W=K$) is $\sigma_\lam(1/P_{c_G}(K))$, and that of
$\varphi_{H,\cov^*\lam}$ (with $W=\widetilde K$) is $\sigma_\lam(1/P_{c_H}(\widetilde K))$.  Both
have nonnegative coefficients.
\end{lemma}

\begin{proof}
For $\abs t$ small, Lemma~\ref{lem:corr-expansion}(b) gives
$1/\varphi_{G,\lam}(t)=P_G(K;(\tan(t\lambda_k))_k)$.  The right side is a
polynomial in convergent power series, so its Taylor series is
$\sigma_\lam(P_{c_G}(K))$; the Taylor series of the reciprocal is the formal
reciprocal $\sigma_\lam(P_{c_G}(K))^{-1}=\sigma_\lam(1/P_{c_G}(K))$.  For $H$
the same argument applies, because $\tan(t(\cov^*\lam)_y)=\tan(t\lambda_{\cov(y)})$,
so that $P_H(\widetilde K;(\tan(t\lambda_{\cov(y)}))_y)$ has Taylor series
$\sigma_\lam(P_{c_H}(\widetilde K))$.  Nonnegativity follows from
Lemma~\ref{lem:corr-deletion}(d) and the fact that $\sigma_\lam$ preserves
$\succeq$.
\end{proof}

\begin{lemma}[Radius of convergence]\label{lem:corr-radius}
Let $\varphi$ be meromorphic on $\C$ and analytic at $0$, with Taylor series
$f$ at $0$ of radius $\rho\in(0,\infty]$.
\begin{enumerate}[label=\textup{(\alph*)}]
\item If $\varphi$ has a pole at $t_0$, then $\rho\le\abs{t_0}$.
\item If $f\succeq0$ and $\rho<\infty$, then $\varphi$ has a pole at $\rho$.  In
particular, if $\varphi=\varphi_{X,\boldsymbol\mu}$, then
$\ZZ_X(i\rho\boldsymbol\mu)=0$ and $\tz_X(\boldsymbol\mu)\le\rho$.
\item Let $0<t_0<\infty$, and let $\psi$ be analytic on an open set containing
$[0,t_0)$, with Taylor series at $0$ having nonnegative coefficients, and
$\psi(t)\to+\infty$ as $t\uparrow t_0$.  Then the radius of the Taylor series
of $\psi$ at $0$ is at most $t_0$.
\end{enumerate}
\end{lemma}

\begin{proof}
On the disc $\{\abs t<\rho\}$ the sum of $f$ is analytic and agrees with
$\varphi$ near $0$, hence on the disc minus the discrete set of poles of
$\varphi$; so $\varphi$ has no poles in the open disc.

(a) If $\abs{t_0}<\rho$, the previous sentence is contradicted.

(b) By Pringsheim's theorem, a power series with nonnegative coefficients and
finite radius $\rho$ has a singular point at $t=\rho$: its sum admits no
analytic continuation to a neighbourhood of $\rho$.  If $\varphi$ were
analytic near $\rho$, it would provide such a continuation, because it agrees
with the sum of $f$ on the open disc.  So $\rho$ is a pole of $\varphi$.  For
$\varphi=\varphi_{X,\boldsymbol\mu}$ the numerator is entire, so a pole at
$\rho$ forces $\ZZ_X(i\rho\boldsymbol\mu)=0$; since $\rho>0$, the first zero
satisfies $\tz_X(\boldsymbol\mu)\le\rho$.

(c) Suppose the radius $r$ exceeds $t_0$, and let $F$ be the sum of the
series.  The union $U$ of small discs centred at points of $[0,t_0)$ on which
$\psi$ is analytic and which lie in $\{\abs t<r\}$ is connected, and $F=\psi$
on $U$ by the identity theorem.  For real $t\in[0,t_0)$, nonnegativity of the
coefficients gives $\psi(t)=F(t)\le F(t_0)<\infty$, contradicting
$\psi(t)\to+\infty$.
\end{proof}

\begin{proposition}[A sufficient condition in terms of cumulants]\label{prop:corr-cumulant-criterion}
Let $G$ be connected, $\cov\colon H\to G$ a finite cover and
$K\subseteq V$ nonempty, and put $\widetilde K=\cov^{-1}(K)$.  Suppose that for every
set $A\subseteq K$ of distinct vertices with $\abs A$ even and $\abs A\ge4$,
every $a\in A$ and every $x\in\cov^{-1}(a)$,
\begin{equation}\label{eq:corr-rooted}
  \sum_{\substack{D\subseteq\cov^{-1}(A),\ x\in D\\ \cov|_D\colon D\to A\ \text{bijective}}}
  c_H(D)\ \ge\ c_G(A).
\end{equation}
Then $\tz_H(\cov^*\lam)\le\tz_G(\lam)$ for every direction $\lam$ on $V$
vanishing outside $K$.
\end{proposition}

The hypothesis consists of finitely many inequalities between zero-field
cumulants, each rooted at one prescribed vertex $x$ of the cover.  For
$\abs A=2$ the same inequality holds automatically: with $A=\{a,b\}$ the sets
$D$ are the pairs $\{x,y\}$ with $y\in\cov^{-1}(b)$, and \eqref{eq:corr-rooted}
is \eqref{eq:corr-fibre-sum}.  The conclusion is only the weak inequality; the
proposition makes no claim about the equality case.

\begin{proof}
The weight systems $(K,\mathrm{id},c_G)$ and $(\widetilde K,\cov|_{\widetilde K},c_H)$ satisfy
the rooted condition \eqref{eq:corr-rooted-abstract}: for $\abs A\ge4$ by
hypothesis, and for $\abs A=2$ by Theorem~\ref{thm:corr-two-point}, since
$c_X$ of a pair is the two-point function.  The map $\cov|_{\widetilde K}\colon \widetilde K\to
K$ is surjective because $G$ is connected and $H$ is a nonempty cover.  By
Lemma~\ref{lem:corr-comparison}, $1/P_{c_H}(\widetilde K)\succeq1/P_{c_G}(K)$, and by
Lemma~\ref{lem:corr-taylor} and the monotonicity of $\sigma_\lam$ the Taylor
series of $\varphi_H=\varphi_{H,\cov^*\lam}$ and $\varphi_G=\varphi_{G,\lam}$
satisfy $\varphi_H\succeq\varphi_G\succeq0$.  Let $\rho_H$ and $\rho_G$ be
their radii, so $\rho_H\le\rho_G$.

Let $T=\pi/(2\max_k\lambda_k)$.  By Theorem~\ref{thm:cjn}, comparing with
vanishing couplings, for which $F_G(t\lam)=\prod_v2\cos(t\lambda_v)$ has first
zero $T$, we have $\tz_G(\lam)\le T$, and likewise $\tz_H(\cov^*\lam)\le T$
since $\cov^*\lam$ has the same maximum.

If $\tz_G(\lam)<T$, then $\cos(\tz_G(\lam)\lambda_k)>0$ for all $k$, so the
numerator of $\varphi_G$ does not vanish at $\tz_G(\lam)$ while the
denominator does: $\varphi_G$ has a pole there, and $\rho_G\le\tz_G(\lam)$ by
Lemma~\ref{lem:corr-radius}(a).  Hence $\rho_H<\infty$, and
Lemma~\ref{lem:corr-radius}(b) gives $\tz_H(\cov^*\lam)\le\rho_H\le
\rho_G\le\tz_G(\lam)$.  Otherwise $\tz_G(\lam)=T\ge\tz_H(\cov^*\lam)$.
\end{proof}

\begin{remark}
For $\abs A\ge4$ the cumulant $u_X(A)$ is a signed combination of products of
correlations, and the switching map of Section~\ref{sec:corr-switching}, which
compares two-point functions, does not give \eqref{eq:corr-rooted}.  Whether
\eqref{eq:corr-rooted} holds for all covers is one of the stronger conjectures
of Section~\ref{sec:stronger}.  For $K=V$ and $\lam=\ones$ the proposition
gives the inequality of Conjecture~\ref{conj:main} for the cover $H$.
\end{remark}

\subsection{Fields on at most three vertices}\label{sec:corr-three}

\begin{theorem}[Fields on at most three vertices]\label{thm:corr-three-vertices}
Let $G$ be connected, $\cov\colon H\to G$ a finite cover, and let $\lam$ be a
direction on $V$ whose support has at most three vertices.  Then
\[
  \tz_H(\cov^*\lam)\le\tz_G(\lam),
\]
with equality if and only if the cover is trivial.
\end{theorem}

\begin{proof}
Let $K=\operatorname{supp}\lam$.  A set of even size at least $4$ does not fit
in $K$, so the hypothesis of Proposition~\ref{prop:corr-cumulant-criterion} is
empty, and the weak inequality follows.

If the cover is trivial, every component of $H$ is isomorphic to $G$ with the
pulled-back direction, and $\tz_H(\cov^*\lam)=\tz_G(\lam)$ by
Lemma~\ref{lem:components}.  Suppose the cover is nontrivial and let $H_0$ be a
component with $m\ge2$ sheets.  It is a cover of $G$ on which $\cov^*\lam$ is
nonzero, so $\tz_H(\cov^*\lam)\le\tz_{H_0}(\cov^*\lam)$ by
Lemma~\ref{lem:components}.  It therefore suffices to prove
$\tz_{H}(\cov^*\lam)<\tz_G(\lam)$ when $H$ is connected with $m\ge2$ sheets,
which we now assume.  Write $t_G=\tz_G(\lam)$, $T=\pi/(2\max_k\lambda_k)$, and
let $\rho_H$ be the radius of the Taylor series of
$\varphi_H=\varphi_{H,\cov^*\lam}$ (with $W=\widetilde K$).  As in the proof of
Proposition~\ref{prop:corr-cumulant-criterion}, $t_G\le T$.

\emph{Case $t_G<T$.}  If $K=\{k\}$, then $P_G(K;\mathbf z)=1$ and
Lemma~\ref{lem:corr-expansion}(b) gives $\ZZ_G(it\lam)=\ZZ_G(0)\cos(t\lambda_k)$,
so $t_G=T$.  Hence $\abs K\in\{2,3\}$, and the families in
Lemma~\ref{lem:corr-expansion}(a) are the empty family and the single pairs:
\[
  P_G(K;\mathbf z)=1-\sum_{\{a,b\}\subseteq K}c_G(\{a,b\})\,z_az_b .
\]
By Theorem~\ref{thm:corr-two-point} and Lemma~\ref{lem:corr-currents}, for all
distinct $a,b\in K$ and $x\in\cov^{-1}(a)$ we have
\[
  \sum_{y\in\cov^{-1}(b)}\avg{\sigma_x\sigma_y}_H>\avg{\sigma_a\sigma_b}_G>0 .
\]
These are finitely many strict inequalities, so there is $d>1$ with
\[
  \sum_{y\in\cov^{-1}(b)}c_H(\{x,y\})\ \ge\ d^2c_G(\{a,b\})
\]
for all of them.  Let $c^d$ be the weight system on $K$ with
$c^d(\{a,b\})=d^2c_G(\{a,b\})$ (there are no larger even subsets of $K$).  It
satisfies the rooted condition \eqref{eq:corr-rooted-abstract} together with
$(\widetilde K,\cov|_{\widetilde K},c_H)$, and Lemma~\ref{lem:corr-comparison} gives
\[
  \frac1{P_{c_H}(\widetilde K)}\ \succeq\ \frac1{P_{c^d}(K)}
  =\Bigl(1-d^2\sum_{\{a,b\}\subseteq K}c_G(\{a,b\})\,z_az_b\Bigr)^{-1}.
\]
Apply $\sigma_\lam$.  With
$S(t)=\sum_{\{a,b\}\subseteq K}c_G(\{a,b\})\tan(t\lambda_a)\tan(t\lambda_b)$,
Lemma~\ref{lem:corr-taylor} shows that the Taylor series of $\varphi_H$
dominates that of $\psi(t)=1/(1-d^2S(t))$, and the latter has nonnegative
coefficients.

The function $S$ is continuous and nondecreasing on $[0,T)$, with $S(0)=0$.
At $t_G<T$ the cosines are positive and $\ZZ_G(it_G\lam)=0$, so
Lemma~\ref{lem:corr-expansion}(b) gives $1-S(t_G)=0$.  Since $1/d^2<1$, there
is a smallest $t_*\in(0,t_G)$ with $S(t_*)=1/d^2$.  On $[0,t_*)$ we have
$1-d^2S>0$, so $\psi$ is analytic on a neighbourhood of $[0,t_*)$, and
$\psi(t)\to+\infty$ as $t\uparrow t_*$.  By Lemma~\ref{lem:corr-radius}(c) the
Taylor series of $\psi$ has radius at most $t_*$, hence $\rho_H\le t_*$, and
Lemma~\ref{lem:corr-radius}(b) gives $\tz_H(\cov^*\lam)\le\rho_H\le t_*<t_G$.

\emph{Case $t_G=T$.}  Choose $k\in K$ with $\lambda_k=\Lambda:=\max\lam$ and
distinct $x,y\in\cov^{-1}(k)$, which exist since $m\ge2$.  In the weight
system $(\widetilde K,\cov|_{\widetilde K},c_H)$ we have $P_{c_H}(\{x,y\})=1-c\,z_k^2$ with
$c=\avg{\sigma_x\sigma_y}_H$, and $0<c\le1$ by Lemma~\ref{lem:corr-currents}
because $H$ is connected.  By Lemma~\ref{lem:corr-deletion}(d),
$1/P_{c_H}(\widetilde K)\succeq1/(1-cz_k^2)$.  Applying $\sigma_\lam$ and
Lemma~\ref{lem:corr-taylor}, the Taylor series of $\varphi_H$ dominates that
of $\psi_2(t)=1/(1-c\tan^2(\Lambda t))$, which has nonnegative coefficients.
Let $t_c=\Lambda^{-1}\arctan(c^{-1/2})\in(0,T)$.  The function $\psi_2$ is
analytic on a neighbourhood of $[0,t_c)$ and tends to $+\infty$ as $t\uparrow
t_c$, so by Lemma~\ref{lem:corr-radius}(c),(b),
$\tz_H(\cov^*\lam)\le\rho_H\le t_c<T=t_G$.
\end{proof}

\begin{remark}
The second case of the proof does not use the size of the support: for
connected $G$, every direction $\lam$ with $\tz_G(\lam)=\pi/(2\max\lam)$ and every nontrivial cover,
$\tz_H(\cov^*\lam)<\tz_G(\lam)$.  The first case uses $\abs K\le3$ only
through the fact that $P_G(K;\mathbf z)$ then involves two-point functions
alone; for larger $K$ the scaled comparison would require strict versions of
\eqref{eq:corr-rooted}.
\end{remark}

\subsection{Proof of Theorem~\ref{thm:D}}\label{sec:corr-proof-D}

Let $G$ be connected.  Part (i) is Theorem~\ref{thm:corr-two-point}, which
also shows that the inequality is strict for every $b$ exactly when the
component of $H$ containing $x$ has at least two sheets.  Part (ii) is
Theorem~\ref{thm:corr-magnetization}; the comparison is for the given lift
$x$, and it is strict exactly when $\bh\ne0$ and the component of $x$ has at
least two sheets.  Part (iii) is Theorem~\ref{thm:corr-three-vertices}, where
equality holds if and only if every component of $H$ has one sheet.
\qed

\providecommand{\smle}{\mathbf e}
\providecommand{\smlsupp}{\operatorname{supp}}
\providecommand{\smlarccot}{\operatorname{arccot}}
\providecommand{\smlby}{\mathbf w}

\section{Graphs of small cycle rank}\label{sec:small}

In this section we prove Theorem~\ref{thm:C}.  The proof has three layers.

First, a failure of the comparison $\tz_H(\cov^*\lam)\le\tz_G(\lam)$ is
recast as a \emph{rooted inversion}: a point of the first region of $G$ at
which the imaginary magnetization of one vertex $u$ is strictly larger than
that of a single lift $x$ of $u$, all other lifts of $u$ carrying no field
(Section~\ref{sec:small-inversions}).  A rooted inversion can be moved: an
edge from the root to a vertex with positive angle can be weakened or deleted,
and if all edges of the root end at one vertex without field, the root can be
transferred to a lift of that vertex (Section~\ref{sec:small-moves}).

Second, if the zero-field cumulants of $H$, summed over the lifts of a set
containing a given lift, dominate those of $G$ up to order $2h$, then a
rooted inversion supported on at most $2h+1$ vertices is impossible; combined
with the moves, this excludes rooted inversions on bases with at most $2h+3$
vertices (Section~\ref{sec:small-descent}).  For $h=1$ the input is
Theorem~\ref{thm:D}\,(i), which holds for every cover; together with two
elimination identities this gives the bases with five, six and seven vertices
(Section~\ref{sec:small-bases}).

Third, a base of cycle rank at most four has at most six vertices of degree
at least three after its leaves are pruned.  Lemmas~\ref{lem:small-pendant}
and~\ref{lem:small-two-terminal} reduce it to a base on these vertices, which
is covered by the second layer (Section~\ref{sec:small-rank}).

\subsection{Conventions and tools}\label{sec:small-conventions}

We use the conventions of Section~\ref{sec:setup-conventions}.  Throughout
this section $\cov\colon H\to G$ is a finite cover of a graph $G$, and
couplings $\bJ\in[0,\infty)^E$ on $G$ are pulled back to $H$; zero couplings
are allowed, an edge with zero coupling being the same as a deleted edge.
This lets us delete edges of the base without changing the graphs $G$ and
$H$.  An edge $e$ is \emph{positive} if $J_e>0$, and $E_+(\bJ)$ is the set of
positive edges.  For a vertex $j$ we write $\smle_j$ for the corresponding
unit vector, for $\by\in[0,\infty)^V$ we write
$\smlsupp\by=\{v:y_v>0\}$ and $\cov^*\by=(y_{\cov(z)})_{z\in V(H)}$, and
inequalities between vectors are coordinatewise.  For any graph $X$, any
couplings and any $\by\in\R^{V(X)}$ with $F_X(\by)\ne0$ we put
\[
  M_{X,j}(\by)=-\partial_{y_j}\log F_X(\by),\qquad\text{so that}\qquad
  \avg{\sigma_j}_{X,i\by}=i\,M_{X,j}(\by)
\]
by \eqref{eq:setup-imag-mag}; this is a real number.

We shall use the following facts repeatedly.  Since $s\mapsto F_X(s\by)$ is
continuous and positive at $s=0$, and $\tz_X(\by)$ is its first positive
zero,
\begin{equation}\label{eq:small-region}
  \Kreg_X=\{0\}\cup\bigl\{\by\in[0,\infty)^{V(X)}\setminus\{0\}:\ \tz_X(\by)>1\bigr\}.
\end{equation}
Hence, by Theorem~\ref{thm:cjn}, $\Kreg_X(\bJ')\subseteq\Kreg_X(\bJ)$ if
$0\le\bJ\le\bJ'$, where $\Kreg_X(\bJ)$ is the first region for the couplings
$\bJ$.  By Lemma~\ref{lem:direction}\,(i), $\Kreg_X$ is closed under
decreasing coordinates, and so is its closure $\overline{\Kreg_X}$ in
$[0,\infty)^{V(X)}$: if $\by_n\in\Kreg_X$, $\by_n\to\by$ and $\by'\le\by$, then
$\min(\by',\by_n)\in\Kreg_X$ converges to $\by'$.  By continuity
$F_X\ge0$ on $\overline{\Kreg_X}$.  By Lemma~\ref{lem:components}, applied to
the components of the graph of positive edges, $\by\in\Kreg_X$ if and only if
the restriction of $\by$ to each such component lies in the first region of
that component; and $M_{X,j}$ depends only on the component containing $j$.
By Lemma~\ref{lem:setup-induced}, $\by\in\Kreg_X$ implies
$\by|_{V\setminus U}\in\Kreg_{X-U}$ for every $U\subseteq V(X)$.

\subsubsection{Magnetizations}

\begin{lemma}[Series and monotonicity]\label{lem:small-series}
Let $X$ be a graph with couplings $\bJ\ge0$, $\by\in\Kreg_X$ and $j\in V(X)$.
\begin{enumerate}[label=\textup{(\roman*)}]
\item The function $s\mapsto M_{X,j}(s\by)$ is holomorphic on the disc
$\abs s<\tz_X(\by)$, which contains $s=1$, and its Taylor series at $s=0$ is
\eqref{eq:setup-mag-series} with $\lam=\by$; it has nonnegative coefficients
and converges to $M_{X,j}(s\by)$ on that disc.  In particular
$M_{X,j}(\by)\ge0$.
\item If $\bJ\le\bJ'$ and $\by\in\Kreg_X(\bJ')$, then $\by\in\Kreg_X(\bJ)$ and
$M_{X,j}(\bJ;\by)\le M_{X,j}(\bJ';\by)$, where $M_{X,j}(\bJ;\cdot)$ is computed
with the couplings $\bJ$.
\item If $U\subseteq V(X)$ and $j\notin U$, then
$0\le M_{X-U,j}(\by)\le M_{X,j}(\by)$.
\end{enumerate}
\end{lemma}

\begin{proof}
(i) If $\by=0$ then $M_{X,j}(s\by)=0$.  Otherwise, by
Corollary~\ref{cor:real-zeros} the zeros of $s\mapsto\ZZ_X(s\by)$ lie on the
imaginary axis, so the zeros of $s\mapsto F_X(s\by)=\ZZ_X(is\by)$ are real; as
$F_X(s\by)$ is even in $s$, they satisfy $\abs s\ge\tz_X(\by)$, and
$\tz_X(\by)>1$ by \eqref{eq:small-region}.  Hence $M_{X,j}(s\by)$ is
holomorphic on the disc, and equals its Taylor series there.  Near $s=0$ that
series is \eqref{eq:setup-mag-series}, whose coefficients are nonnegative by
Theorem~\ref{thm:cjn}; the derivation of \eqref{eq:setup-mag-series} does not
use connectivity (see the remark after Lemma~\ref{lem:nonneg-expansion}).
Evaluating at $s=1$ gives $M_{X,j}(\by)\ge0$.

(ii) The first claim was noted above.  By Theorem~\ref{thm:cjn} each signed
Ursell function in \eqref{eq:setup-mag-series} is nondecreasing in every
coupling, and $\by\ge0$, so the Taylor coefficients for $\bJ$ are at most
those for $\bJ'$.  Both series converge at $s=1$ by (i), and their sums are
the two magnetizations.

(iii) Let $\bJ^U$ agree with $\bJ$ except that the edges meeting $U$ get
coupling $0$.  Then $\by\in\Kreg_X(\bJ^U)$, and with the couplings $\bJ^U$
the graph $X$ is the disjoint union of $X-U$ and the isolated vertices of
$U$, so $M_{X,j}(\bJ^U;\by)=M_{X-U,j}(\by)$.  Apply (ii) and (i).
\end{proof}

\begin{lemma}[Paths in the first region]\label{lem:small-path}
Let $X$ be a graph with couplings $\bJ\ge0$, and let
$\gamma\colon[0,1]\to[0,\infty)^{V(X)}$ be continuous with
$\gamma(0)\in\Kreg_X$.
\begin{enumerate}[label=\textup{(\roman*)}]
\item If $F_X(\gamma(r))>0$ for all $r\in[0,1]$, then $\gamma(r)\in\Kreg_X$ for
all $r$.
\item If $F_X(\gamma(r))>0$ for $0\le r<1$ and $F_X(\gamma(1))=0$, then
$\gamma(1)\ne0$ and $\tz_X(\gamma(1))=1$.
\end{enumerate}
\end{lemma}

The point of the lemma is that the path may increase some coordinates, so
that it does not follow from the closedness of $\Kreg_X$ under decreasing
coordinates.

\begin{proof}
Let $X_1,\dots,X_q$ be the components of the graph of positive edges, and
$g_l(r,s)=F_{X_l}(s\gamma(r))$, so that $F_X(s\gamma(r))=\prod_lg_l(r,s)$.  Let
$R=\{r\in[0,1]:\gamma(r)\in\Kreg_X\}$.  It contains $0$, and it is open in
$[0,1]$: if $\gamma(r)\in\Kreg_X$, then $F_X(s\gamma(r))>0$ on the compact set
$s\in[0,1]$, hence $F_X(s\gamma(r'))>0$ for $s\in[0,1]$ and $r'$ near $r$.

\emph{Claim: if $r_n\in R$, $r_n\to r$, and $F_X(\gamma(r))>0$, then
$r\in R$.}  For each $l$ and $s\in[0,1]$ we have $g_l(r_n,s)>0$ (restriction
to a component, Lemma~\ref{lem:components}), hence $g_l(r,s)\ge0$; and
$g_l(r,1)>0$ for every $l$, since the product of these nonnegative numbers is
$F_X(\gamma(r))>0$.  Suppose that some $g_l(r,\cdot)$ has a zero in $(0,1)$,
and let $s_0$ be the smallest one.  Then $\gamma(r)|_{X_l}\ne0$ (otherwise
$g_l(r,\cdot)$ is constant and positive), and the point
$\zeta=s_0\gamma(r)|_{X_l}$ satisfies $\tz_{X_l}(\zeta)=1$.  Since $X_l$ is
connected with positive couplings, Lemma~\ref{lem:simple-zero} gives
$\partial_{y_v}F_{X_l}(\zeta)<0$ for all $v$, so
$\partial_sg_l(r,s_0)=\sum_v\gamma_v(r)\,\partial_{y_v}F_{X_l}(\zeta)<0$ and
$g_l(r,s)<0$ for $s$ slightly larger than $s_0$, a contradiction.  Hence
$g_l(r,s)>0$ for all $l$ and all $s\in[0,1]$, that is, $r\in R$.

(i) By the claim, $R$ is closed; being open, closed and nonempty, $R=[0,1]$.
(ii) Applying the same argument on $[0,1)$ gives $[0,1)\subseteq R$.  For
$r=1$ we still have $g_l(1,s)\ge0$ for all $l$ and $s\in[0,1]$, and the
argument of the claim shows that no $g_l(1,\cdot)$ vanishes in $(0,1)$.  Hence
$F_X(s\gamma(1))>0$ for $0\le s<1$ and $F_X(\gamma(1))=0$, which means
$\gamma(1)\ne0$ and $\tz_X(\gamma(1))=1$.
\end{proof}

\begin{lemma}[Adding an angle at one vertex]\label{lem:small-one-site}
Let $X$ be a graph with couplings $\bJ\ge0$, $j\in V(X)$, and
$\smlby\in[0,\infty)^{V(X)}$ with $w_j=0$ and $F_X(\smlby)\ne0$.  Then, with
$M=M_{X,j}(\smlby)$,
\begin{equation}\label{eq:small-one-site}
  F_X(\smlby+\theta\smle_j)=F_X(\smlby)\bigl(\cos\theta-M\sin\theta\bigr)
  \qquad(\theta\in\R).
\end{equation}
Suppose moreover that $\smlby\in\Kreg_X$, and let $0<\theta\le\pi/2$.
\begin{enumerate}[label=\textup{(\alph*)}]
\item $\smlby+\theta\smle_j\in\Kreg_X$ if and only if $M<\cot\theta$.
\item $F_X(\smlby+\theta\smle_j)=0$ if and only if $M=\cot\theta$, and then
$\tz_X(\smlby+\theta\smle_j)=1$.
\item If $\smlby'\in[0,\infty)^{V(X)}$, $\smlby'\le\smlby$ and $w'_j=0$, then
$\smlby'\in\Kreg_X$ and $M_{X,j}(\smlby')\le M_{X,j}(\smlby)$.
\item Every $\by\in\Kreg_X$ satisfies $y_v<\pi/2$ for all $v$.
\end{enumerate}
\end{lemma}

\begin{proof}
Since $e^{i\theta\sigma_j}=\cos\theta+i\sigma_j\sin\theta$,
$F_X(\smlby+\theta\smle_j)=F_X(\smlby)\bigl(\cos\theta+i\avg{\sigma_j}_{X,i\smlby}
\sin\theta\bigr)$, which is \eqref{eq:small-one-site}.  Let $\smlby\in\Kreg_X$;
then $M\ge0$ by Lemma~\ref{lem:small-series}, so
$g(\theta)=\cos\theta-M\sin\theta$ is strictly decreasing on $[0,\pi/2]$, with
$g>0$ exactly on $[0,\smlarccot M)$, where $\smlarccot M\in(0,\pi/2]$ and
$\smlarccot0=\pi/2$.

(a) If $M<\cot\theta$, then $g>0$ on $[0,\theta]$, and
Lemma~\ref{lem:small-path}\,(i) applied to
$\gamma(r)=\smlby+r\theta\smle_j$ gives $\smlby+\theta\smle_j\in\Kreg_X$.
Conversely, if $\smlby+\theta\smle_j\in\Kreg_X$, then $F_X>0$ there, so
$g(\theta)>0$, that is, $M<\cot\theta$.
(b) The first statement is \eqref{eq:small-one-site}.  If $M=\cot\theta$, then
$g>0$ on $[0,\theta)$ and Lemma~\ref{lem:small-path}\,(ii) applies to the same
path.
(c) $\smlby'\in\Kreg_X$ by Lemma~\ref{lem:direction}\,(i).  Suppose
$M_{X,j}(\smlby')>M$, and choose $m$ with $M<m<M_{X,j}(\smlby')$; then $m>0$
and $\theta=\smlarccot m\in(0,\pi/2)$.  By (a), $\smlby+\theta\smle_j\in
\Kreg_X$, hence $\smlby'+\theta\smle_j\in\Kreg_X$, and by (a) again
$M_{X,j}(\smlby')<m$, a contradiction.
(d) If $y_v\ge\pi/2$, put $\smlby=\by-y_v\smle_v$.  Then
$\smlby+\frac\pi2\smle_v\le\by$ lies in $\Kreg_X$, and (a) gives
$M_{X,v}(\smlby)<\cot\frac\pi2=0$, contradicting
Lemma~\ref{lem:small-series}.
\end{proof}

\subsubsection{Duplicated configurations}

The following expansion is the one used in the proof of
Lemma~\ref{lem:setup-reverse-fields}, with insertions.  Let $X$ be a graph
with couplings $\bJ\ge0$, $\by\in\R^{V(X)}$ and $\bh\in[0,\infty)^{V(X)}$, and
for $\sigma,\tau\in\{\pm1\}^{V(X)}$ put
\[
  \Omega(\sigma,\tau)=w_X(\sigma)w_X(\tau)\,
  e^{\sum_v(h_v+iy_v)\sigma_v+\sum_v(-h_v+iy_v)\tau_v},\qquad
  p=\tfrac12(\sigma+\tau),\quad q=\tfrac12(\sigma-\tau).
\]
Since $\ZZ_X(-\bh+i\by)=\ZZ_X(\bh-i\by)=\overline{\ZZ_X(\bh+i\by)}$,
\begin{equation}\label{eq:small-modulus}
  \sum_{\sigma,\tau}\Omega(\sigma,\tau)=\abs{\ZZ_X(\bh+i\by)}^2 .
\end{equation}

\begin{lemma}[Insertions]\label{lem:small-insertions}
In this situation, for every $I\subseteq V(X)$ there are numbers
$c_I(U)\ge0$, $U\supseteq I$, depending only on $I$, on the couplings of the
edges inside $U$ and on $\bh|_U$, such that, with $q^I=\prod_{v\in I}q_v$,
\begin{align}
  \sum_{\sigma,\tau}q^I\,\Omega(\sigma,\tau)
    &=\sum_{U\supseteq I}c_I(U)\,F_{X-U}(\by)^2,\label{eq:small-ins-q}\\
  \sum_{\sigma,\tau}q^I p_j\,\Omega(\sigma,\tau)
    &=-i\sum_{U\supseteq I,\ j\notin U}c_I(U)\,F_{X-U}(\by)\,
      \partial_{y_j}F_{X-U}(\by)\qquad(j\in V(X)).\label{eq:small-ins-qp}
\end{align}
Moreover $c_\varnothing(\varnothing)=1$.
\end{lemma}

\begin{proof}
As in the proof of Lemma~\ref{lem:setup-reverse-fields}, $(\sigma,\tau)\mapsto
(p,q)$ is a bijection onto the pairs with $\abs{p_v}+\abs{q_v}=1$ for all $v$,
and
\[
  \Omega=\prod_{e=ab}e^{2J_ep_ap_b}e^{2J_eq_aq_b}\prod_ve^{2iy_vp_v}e^{2h_vq_v}.
\]
Expand $e^{2J_eq_aq_b}$ and $e^{2h_vq_v}$ into power series with exponents
$n_e,k_v\ge0$.  For $(\mathbf n,\mathbf k)$ let $\Gamma$ be the graph on
$V(X)$ with the edges $e$ such that $n_e>0$, and let $U(\mathbf n,\mathbf k)$
be the union of the vertex sets of the components of $\Gamma$ that contain a
vertex $v$ with $k_v>0$ or a vertex of $I$.  Put
$d_v=[v\in I]+k_v+\sum_{e\ni v}n_e$; every $v\in U(\mathbf n,\mathbf k)$ has
$d_v>0$, so the term vanishes unless $q_v=\pm1$ and $p_v=0$ there.  Fix
$U\supseteq I$.  The pairs $(\mathbf n,\mathbf k)$ with
$U(\mathbf n,\mathbf k)=U$ are those for which $\mathbf k=0$ off $U$,
$n_e=0$ on the edges between $U$ and $V(X)\setminus U$, the restriction to
$U$ has the property that each component of its graph meets $I$ or contains
a vertex with $k_v>0$, and $\mathbf n$ is arbitrary on the edges inside
$V(X)\setminus U$.  On $U$ all factors involving $p$ equal $1$, and so do
the factors of the edges between $U$ and its complement; summing over the
signs $q_v$, $v\in U$, gives $2^{\abs U}$ if all $d_v$ ($v\in U$) are even and
$0$ otherwise.  In \eqref{eq:small-ins-qp} the factor $p_j$ vanishes if
$j\in U$.  Off $U$ there is no insertion of $q$ and no field term $k_v$, and
summing over $\mathbf n$ inside $V(X)\setminus U$ restores
$\prod e^{2J_e(p_ap_b+q_aq_b)}\prod e^{2iy_vp_v}$, that is, the duplicated
weight of $X-U$ with the field $i\by$ on both copies.  Its total is
$\ZZ_{X-U}(i\by)^2=F_{X-U}(\by)^2$, and with the insertion
$p_j=\frac12(\sigma_j+\tau_j)$ it is
$F_{X-U}(\by)\sum_\sigma\sigma_jw_{X-U}(\sigma)e^{i\langle\by,\sigma\rangle}
=F_{X-U}(\by)\cdot(-i)\partial_{y_j}F_{X-U}(\by)$.  The lemma follows with
\[
  c_I(U)=2^{\abs U}\sum\ \prod_{e\subseteq U}\frac{(2J_e)^{n_e}}{n_e!}
  \prod_{v\in U}\frac{(2h_v)^{k_v}}{k_v!}\ \ge0,
\]
the sum running over the $(\mathbf n,\mathbf k)$ on $U$ just described with all
$d_v$ even; all series converge absolutely.  For $I=U=\varnothing$ only
$\mathbf n=\mathbf k=0$ contributes, so $c_\varnothing(\varnothing)=1$.
\end{proof}

The next lemma is the extended form of the two-point bound that we need for
nonuniform angles.

\begin{lemma}[Imaginary part of the two-point function]
\label{lem:small-imaginary-correlation}
Let $X$ be a graph (not necessarily connected) with couplings $\bJ\ge0$, let
$\by\in\Kreg_X$, and let $\bh\in[0,\infty)^{V(X)}$.  Write
$m_v=\avg{\sigma_v}_{X,\bh+i\by}$.  Then
$\abs{\ZZ_X(\bh+i\by)}\ge F_X(\by)>0$, $\re m_v\ge0$ for all $v$, and for
distinct $j,k$
\begin{equation}\label{eq:small-W}
  \im\avg{\sigma_j\sigma_k}_{X,\bh+i\by}
  =\sum_{U\ni j,\ k\notin U}\omega_j(U)\,M_{X-U,k}(\by)
   +\sum_{U\ni k,\ j\notin U}\omega_k(U)\,M_{X-U,j}(\by),
\end{equation}
with weights $\omega_j(U)=c_{\{j\}}(U)F_{X-U}(\by)^2/\abs{\ZZ_X(\bh+i\by)}^2\ge0$
satisfying $\sum_{U\ni j}\omega_j(U)=\re m_j$.  Consequently
\[
  0\le\im\avg{\sigma_j\sigma_k}_{X,\bh+i\by}
  \le\re m_j\,M_{X-j,k}(\by)+\re m_k\,M_{X-k,j}(\by).
\]
\end{lemma}

\begin{proof}
By Lemma~\ref{lem:setup-induced}, $F_{X-U}(\by)>0$ and
$\by|_{V\setminus U}\in\Kreg_{X-U}$ for every $U$.  By
\eqref{eq:small-modulus} and \eqref{eq:small-ins-q} with $I=\varnothing$,
$\abs{\ZZ_X(\bh+i\by)}^2=\sum_Uc_\varnothing(U)F_{X-U}(\by)^2\ge F_X(\by)^2>0$.
Write $Z=\ZZ_X(\bh+i\by)$, $N_j=\sum_\sigma\sigma_jw_X(\sigma)
e^{\langle\bh+i\by,\sigma\rangle}$ and $N_{jk}$ likewise with $\sigma_j\sigma_k$.
The weight of $\tau$ in $\Omega$ is the complex conjugate of the weight of
$-\tau$ for the field $\bh+i\by$; hence
$\sum_{\sigma,\tau}\tau_j\Omega=-\overline{N_j}Z$ and
$\sum_{\sigma,\tau}\tau_j\tau_k\Omega=\overline{N_{jk}}Z$.  Therefore
\begin{align*}
  \sum_{\sigma,\tau}q_j\Omega&=\tfrac12\bigl(N_j\overline Z+\overline{N_j}Z\bigr)
  =\abs Z^2\re m_j,\\
  \sum_{\sigma,\tau}(p_jq_k+q_jp_k)\Omega
  &=\tfrac12\bigl(N_{jk}\overline Z-\overline{N_{jk}}Z\bigr)
  =i\abs Z^2\im\avg{\sigma_j\sigma_k}_{X,\bh+i\by},
\end{align*}
using $\sigma_j\sigma_k-\tau_j\tau_k=2(p_jq_k+q_jp_k)$.  By
\eqref{eq:small-ins-q} with $I=\{j\}$, $\abs Z^2\re m_j=\sum_{U\ni j}
c_{\{j\}}(U)F_{X-U}(\by)^2\ge0$, which gives $\re m_j\ge0$ and
$\sum_{U\ni j}\omega_j(U)=\re m_j$.  By \eqref{eq:small-ins-qp} with
$I=\{j\}$ and $-\partial_{y_k}F_{X-U}(\by)=F_{X-U}(\by)M_{X-U,k}(\by)$,
\[
  \sum_{\sigma,\tau}q_jp_k\Omega
  =i\sum_{U\ni j,\ k\notin U}c_{\{j\}}(U)F_{X-U}(\by)^2M_{X-U,k}(\by),
\]
and symmetrically for $p_jq_k$.  Dividing by $i\abs Z^2$ gives
\eqref{eq:small-W}.  By Lemma~\ref{lem:small-series}\,(iii), applied to the
graph $X-j$ with the point $\by|_{V\setminus\{j\}}\in\Kreg_{X-j}$ and the set
$U\setminus\{j\}$, we have $0\le M_{X-U,k}(\by)\le M_{X-j,k}(\by)$ for
$U\ni j$, $k\notin U$; this gives both bounds.
\end{proof}

The proof uses $\by\in\Kreg_X$, not merely $F_X(\by)>0$: it needs
$F_{X-U}(\by)\ne0$ and the signs and the monotonicity of the magnetizations
$M_{X-U,j}(\by)$ of the induced subgraphs.

\begin{corollary}[Covariance of two spins]\label{cor:small-covariance}
Let $X$ be a graph with couplings $\bJ\ge0$, $\by\in\R^{V(X)}$ with
$F_X(\by)\ne0$, and $j\ne k$.  Then
$\partial_{y_k}M_{X,j}(\by)=\avg{\sigma_j\sigma_k}_{X,i\by}
-\avg{\sigma_j}_{X,i\by}\avg{\sigma_k}_{X,i\by}\ge0$.
\end{corollary}

\begin{proof}
The equality follows from $M_{X,j}=-i\avg{\sigma_j}_{X,i\by}$ by
differentiation.  With $F=F_X(\by)$ and subscripts for partial derivatives,
$\partial_{y_k}M_{X,j}=(F_jF_k-FF_{jk})/F^2$, and
\[
  F_jF_k-FF_{jk}=\sum_{\sigma,\tau}w_X(\sigma)w_X(\tau)
  e^{i\langle\by,\sigma+\tau\rangle}\bigl(\sigma_j\sigma_k-\sigma_j\tau_k\bigr)
  =2\sum_{\sigma,\tau}q_jq_k\Omega
\]
for $\bh=0$, after symmetrizing in $(\sigma,\tau)$.  By \eqref{eq:small-ins-q}
with $I=\{j,k\}$ this is $2\sum_Uc_{\{j,k\}}(U)F_{X-U}(\by)^2\ge0$, the
values $F_{X-U}(\by)$ being real.
\end{proof}

\subsubsection{Concentrating a real field}

For a graph $X$ with couplings $\bJ\ge0$, $\boldsymbol\eta\in\Kreg_X$ and
$\mathbf r\in[0,\infty)^{V(X)}$, the function
$s\mapsto\ZZ_X(\mathbf r+is\boldsymbol\eta)$, $s\in[0,1]$, does not vanish by
Lemma~\ref{lem:small-imaginary-correlation} (as $s\boldsymbol\eta\in\Kreg_X$)
and is positive at $s=0$.  Let $\alpha_X(\mathbf r;\boldsymbol\eta)$ be the
value at $s=1$ of its continuous argument that vanishes at $s=0$.

\begin{lemma}[Concentration]\label{lem:small-concentrate}
Let $X$, $\bJ$, $\boldsymbol\eta\in\Kreg_X$ be as above, $S\subseteq V(X)$
nonempty, and $\mathbf r\in[0,\infty)^{V(X)}$ supported in $S$ with total
$R=\sum_vr_v$.  Then there is $z\in S$ with
$\alpha_X(R\smle_z;\boldsymbol\eta)\le\alpha_X(\mathbf r;\boldsymbol\eta)$.
Moreover $\alpha_X(R\smle_z;\boldsymbol\eta)
=\arctan\bigl(\tanh R\cdot M_{X,z}(\boldsymbol\eta)\bigr)\in[0,\pi/2)$.
\end{lemma}

\begin{proof}
We induct on the number of vertices where $\mathbf r$ is positive; if there is
at most one, take $z$ to be that vertex (any $z\in S$ if $\mathbf r=0$).
Otherwise let $j\ne k$ be two of them, and for $\xi\in[-r_j,r_k]$ put
$\mathbf r(\xi)=\mathbf r+\xi(\smle_j-\smle_k)\ge0$.  The function
$(\xi,s)\mapsto\ZZ_X(\mathbf r(\xi)+is\boldsymbol\eta)$ is continuous and
nonvanishing on the rectangle $[-r_j,r_k]\times[0,1]$ and positive on $s=0$, so it has
a continuous argument vanishing on $s=0$; its value at $s=1$ is
$\alpha(\xi)=\alpha_X(\mathbf r(\xi);\boldsymbol\eta)$, a smooth function of $\xi$
with $\alpha'=\im(\mathcal Z'/\mathcal Z)$, where
$\mathcal Z(\xi)=\ZZ_X(\mathbf r(\xi)+i\boldsymbol\eta)$.  Since
$\partial_\xi^2$ inserts $(\sigma_j-\sigma_k)^2=2-2\sigma_j\sigma_k$, we have
$\mathcal Z''=2\mathcal Z-2\mathcal Z\avg{\sigma_j\sigma_k}_{X,\mathbf r(\xi)+i\boldsymbol\eta}$,
and
\[
  \bigl(\abs{\mathcal Z}^2\alpha'\bigr)'=\bigl(\im(\overline{\mathcal Z}\mathcal Z')\bigr)'
  =\im\bigl(\overline{\mathcal Z}\mathcal Z''\bigr)
  =-2\abs{\mathcal Z}^2\im\avg{\sigma_j\sigma_k}_{X,\mathbf r(\xi)+i\boldsymbol\eta}\le0
\]
by Lemma~\ref{lem:small-imaginary-correlation}.  Thus
$\abs{\mathcal Z}^2\alpha'$ is nonincreasing on $[-r_j,r_k]$.  If $\alpha'(0)\le0$, then
$\alpha'\le0$ on $[0,r_k]$ and $\alpha(r_k)\le\alpha(0)$; otherwise
$\alpha'>0$ on $[-r_j,0]$ and $\alpha(-r_j)\le\alpha(0)$.  At the chosen end
point one of the two coordinates vanishes, the total is $R$ and the support
lies in $S$, so the induction hypothesis applies.

For the last statement,
\[
  \ZZ_X(R\smle_z+is\boldsymbol\eta)=\cosh R\,
  F_X(s\boldsymbol\eta)\bigl(1+\tanh R\,\avg{\sigma_z}_{X,is\boldsymbol\eta}\bigr)
  =\cosh R\,F_X(s\boldsymbol\eta)\bigl(1+i\tanh R\,M_{X,z}(s\boldsymbol\eta)\bigr)
\]
has positive real part for $s\in[0,1]$, and $M_{X,z}(\boldsymbol\eta)\ge0$.
\end{proof}

\subsection{Rooted inversions}\label{sec:small-inversions}

\begin{definition}[Rooted inversion]\label{def:small-inversion}
Let $\cov\colon H\to G$ be a finite cover and $\bJ\in[0,\infty)^E$.  A
\emph{rooted inversion} for $(\cov,\bJ)$ is a triple $(\by,u,x)$ with
$u\in V$, $x\in\cov^{-1}(u)$ and $\by\in[0,\infty)^V$ such that $y_u=0$,
\[
  \by\in\Kreg_G,\qquad \cov^*\by\in\Kreg_H,\qquad
  M_{H,x}(\cov^*\by)<M_{G,u}(\by).
\]
The vertex $u$ is the \emph{root} and $\smlsupp\by$ the set of
\emph{positive vertices}; the other vertices $v\ne u$ have $y_v=0$ and are
called \emph{zero vertices}.
\end{definition}

All lifts of $u$, including $x$, carry no field in $\cov^*\by$.  By
Lemma~\ref{lem:small-one-site}\,(a),(b), with $\theta=\smlarccot M_{G,u}(\by)$,
the condition says that $\by+\theta\smle_u$ lies on the first boundary of $G$
while the point of $H$ obtained from $\cov^*\by$ by adding the angle $\theta$
at the single lift $x$ lies in $\Kreg_H$: the root angle is kept on one lift
only.

\begin{remark}[Restriction to the component of the root]\label{rem:small-restrict}
Let $(\by,u,x)$ be a rooted inversion for $(\cov,\bJ)$, let $G_1$ be the
connected component of $G$ containing $u$ and $H_1=\cov^{-1}(G_1)$, a union of
components of $H$ and a cover of $G_1$.  Since $F_G$ and $F_H$ factor over
components, $(\by|_{G_1},u,x)$ is a rooted inversion for $H_1\to G_1$.
Similarly, if $(\by,u,x)$ is a rooted inversion and $H_1$ is the component of
$H$ containing $x$, then $(\by,u,x)$ is a rooted inversion for $H_1\to G$
when $G$ is connected.
\end{remark}

\begin{lemma}[A failure gives a rooted inversion]\label{lem:small-start}
Let $G$ be connected with $\bJ\in(0,\infty)^E$, let $\cov\colon H\to G$ be a
connected cover with at least two sheets, and $\lam$ a direction with
$\tz_H(\cov^*\lam)\ge\tz_G(\lam)=T$.  Let $u\in V$ with $\lambda_u>0$ and
$x\in\cov^{-1}(u)$.  Then $(\by,u,x)$ with $\by=T(\lam-\lambda_u\smle_u)$ is a
rooted inversion for $(\cov,\bJ)$.
\end{lemma}

\begin{proof}
Put $\theta=T\lambda_u$; then $0<\theta\le\pi/2$, since
$T\le\pi/(2\max_v\lambda_v)$ by the remark after
Definition~\ref{def:first-zero}.  As $\by\le T\lam$, $\by\ne T\lam$ and
$\tz_G(T\lam)=1$, Lemma~\ref{lem:direction}\,(ii) gives $\by\in\Kreg_G$ (if
$\by\ne0$; and $0\in\Kreg_G$).  Since $F_G(\by+\theta\smle_u)=F_G(T\lam)=0$,
Lemma~\ref{lem:small-one-site}\,(b) gives $M_{G,u}(\by)=\cot\theta$.

Let $\hat\by=\cov^*\by+\theta\smle_x$.  If $\tz_H(\cov^*\lam)>T$, then
$T\cov^*\lam\in\Kreg_H$ and $\hat\by\le T\cov^*\lam$, so $\hat\by\in\Kreg_H$.
If $\tz_H(\cov^*\lam)=T$, choose $x'\in\cov^{-1}(u)$, $x'\ne x$ (the fibres of
a connected cover have the common size, at least two).  Then $\hat\by\le
T\cov^*\lam$, the two differ at $x'$, $\hat\by\ne0$, and $H$ is connected
with positive couplings, so $\tz_H(\hat\by)>\tz_H(T\cov^*\lam)=1$ by
Lemma~\ref{lem:direction}\,(ii).  In both cases $\hat\by\in\Kreg_H$.  Hence $\cov^*\by\in\Kreg_H$ by
Lemma~\ref{lem:direction}\,(i), and Lemma~\ref{lem:small-one-site}\,(a) gives
$M_{H,x}(\cov^*\by)<\cot\theta=M_{G,u}(\by)$.
\end{proof}

We call a connected graph $G$ \emph{inversion-free} if for every finite cover
$\cov\colon H\to G$ and every $\bJ\in[0,\infty)^E$ there is no rooted
inversion for $(\cov,\bJ)$.

\begin{lemma}[No inversion gives the comparison]\label{lem:small-free-compare}
Let $G$ be connected and $\cov\colon H\to G$ a finite cover such that, for
every connected component $H_1$ of $H$ with at least two sheets, there is no
rooted inversion for $(\cov|_{H_1},\bJ)$ for any $\bJ\in(0,\infty)^E$.  Then
$\tz_H(\cov^*\lam)\le\tz_G(\lam)$ for all $\bJ\in(0,\infty)^E$ and all
directions $\lam$, with strict inequality if some component of $H$ has at
least two sheets.  In particular this holds for every cover of an
inversion-free graph.
\end{lemma}

\begin{proof}
Every component $H_1$ of $H$ is a cover of $G$ and $\cov^*\lam$ is nonzero
on it (Lemma~\ref{lem:components}).  If $H_1$ has one sheet, $\cov$ maps it
isomorphically onto $G$ and $\tz_{H_1}(\cov^*\lam)=\tz_G(\lam)$.  If it has at
least two sheets, Lemma~\ref{lem:small-start} shows
$\tz_{H_1}(\cov^*\lam)<\tz_G(\lam)$.  By Lemma~\ref{lem:components},
$\tz_H(\cov^*\lam)$ is the minimum over the components.  For an inversion-free
graph, Remark~\ref{rem:small-restrict} shows that no $H_1\to G$ has a rooted
inversion.
\end{proof}

\subsection{Moving a rooted inversion}\label{sec:small-moves}

Throughout this subsection $\cov\colon H\to G$ is a finite cover and
$(\by,u,x)$ a rooted inversion for $(\cov,\bJ)$, $\bJ\in[0,\infty)^E$.  We
write $\mu=M_{G,u}(\by)$; thus $\mu>M_{H,x}(\cov^*\by)\ge0$.

\begin{proposition}[An edge between positive angles]\label{prop:small-edge}
Suppose that the root $u$ is joined to a vertex $v$ with $y_v>0$ by a
positive edge $e$.  Let $z$ be the end of the lift of $e$ at $x$.  Then there
are $J_0\in[0,J_e)$, with $\bJ^\flat$ equal to $\bJ$ except that
$J^\flat_e=J_0$, and a rooted inversion $(\by',u',x')$ for $(\cov,\bJ^\flat)$
with $(u',x')\in\{(u,x),(v,z)\}$ and $\smlsupp\by'\subseteq\smlsupp\by$, such
that either $\smlsupp\by'=\smlsupp\by$ and $J_0=0$, or
$\abs{\smlsupp\by'}=\abs{\smlsupp\by}-1$.
\end{proposition}

\begin{proof}
\emph{The base.}  Let $\theta=\smlarccot\mu\in(0,\pi/2)$ and
$\mathbf Y=\by+\theta\smle_u$; by Lemma~\ref{lem:small-one-site}\,(b),
$F_G(\mathbf Y)=0$ and $\tz_G(\mathbf Y)=1$, so
$\mathbf Y\in\overline{\Kreg_G}$.  By Lemma~\ref{lem:small-one-site}\,(d),
$0<y_v<\pi/2$; put $\nu=\cot y_v>0$ and $p=\tanh J_e\in(0,1)$.  Let
\[
  \tau=\min\{p,1/(\mu\nu)\}\in(0,p],\qquad J_0=J_e-\artanh\tau\in[0,J_e),
  \qquad d=1-\tau\mu\nu\ge0 .
\]
By the addition formula for $\tanh$, $e^{J_es}=\cosh(\artanh\tau)\,
e^{J_0s}(1+\tau s)$ for $s=\pm1$.  Let $\bJ^\flat$ be as in the statement and
$\by^0=\by-y_v\smle_v$, which vanishes at $u$ and $v$.  We write
$\avg\cdot$ for expectations in $G$ with the couplings $\bJ^\flat$ at the
angles $\by^0$; this is legitimate since $\by^0\le\by\in\Kreg_G(\bJ)
\subseteq\Kreg_G(\bJ^\flat)$.  Put
\[
  a=-i\avg{\sigma_u},\qquad b=-i\avg{\sigma_v},\qquad
  c=\avg{\sigma_u\sigma_v}-\avg{\sigma_u}\avg{\sigma_v}.
\]
Then $a,b\ge0$ by Lemma~\ref{lem:small-series} and $c\ge0$ by
Corollary~\ref{cor:small-covariance}.  For $\alpha,\beta\in(0,\pi/2]$, using
$e^{i\alpha\sigma}=\sin\alpha\,(\cot\alpha+i\sigma)$ and
$\avg{\sigma_u\sigma_v}=c-ab$,
\begin{equation}\label{eq:small-two-angles}
  \frac{F_G(\bJ^\flat;\by^0+\alpha\smle_u+\beta\smle_v)}
       {F_G(\bJ^\flat;\by^0)\sin\alpha\sin\beta}
  =\avg{(\cot\alpha+i\sigma_u)(\cot\beta+i\sigma_v)}
  =(\cot\alpha-a)(\cot\beta-b)-c .
\end{equation}
We collect three inequalities.  First, $\by=\by^0+y_v\smle_v\in
\Kreg_G(\bJ^\flat)$, so Lemma~\ref{lem:small-one-site}\,(a) at $v$ gives
$b<\nu$.  Second, $\by^0+\theta\smle_u\le\mathbf Y$ lies in
$\overline{\Kreg_G(\bJ)}\subseteq\overline{\Kreg_G(\bJ^\flat)}$, where
$F_G(\bJ^\flat;\cdot)\ge0$; by \eqref{eq:small-one-site},
$\cos\theta-a\sin\theta\ge0$, that is, $\mu\ge a$.  Third,
$F_G(\bJ^\flat;\mathbf Y)\ge0$ and \eqref{eq:small-two-angles} give
$(\mu-a)(\nu-b)\ge c$.

Using the factorization of $e^{J_e\sigma_u\sigma_v}$ and
$e^{i\theta\sigma_u}e^{iy_v\sigma_v}=\sin\theta\sin y_v(\mu+i\sigma_u)(\nu+i\sigma_v)$,
\[
  F_G(\bJ;\mathbf Y)=\cosh(\artanh\tau)\sin\theta\sin y_v\,
  F_G(\bJ^\flat;\by^0)\,\avg{L(\sigma_u,\sigma_v)},
\]
where for $s,r\in\{\pm1\}$
\[
  L(s,r)=(1+\tau sr)(\mu+is)(\nu+ir)
  =(\mu\nu-\tau)+i\kappa_1s+i\kappa_2r-d\,sr,\qquad
  \kappa_1=\nu+\tau\mu,\quad \kappa_2=\mu+\tau\nu .
\]
Since $F_G(\bJ;\mathbf Y)=0$, we get $\avg{L(\sigma_u,\sigma_v)}=0$.  We now
write $L$ as a combination of terms with nonnegative coefficients, each of
which has expectation zero in the base.

\emph{Case $d>0$.}  Then $\tau=p$, so $J_0=0$.  Put
\[
  \nu_1=\kappa_1/d,\qquad \mu_1=a+\frac{c}{\nu_1-b},\qquad \rho=\kappa_2-d\mu_1 .
\]
We have $\nu_1-\nu=p\mu(1+\nu^2)/d>0$, so $\nu_1>\nu>b$; $\mu_1\ge a\ge0$;
$(\mu-a)(\nu_1-b)\ge(\mu-a)(\nu-b)\ge c$, so $\mu_1\le\mu$; and hence
$\rho\ge\kappa_2-d\mu=p\nu(1+\mu^2)>0$.  We claim that for $s,r\in\{\pm1\}$
\begin{equation}\label{eq:small-L-delete}
  L(s,r)=d\,(\mu_1+is)(\nu_1+ir)+\rho\,(b+ir).
\end{equation}
The coefficients of $sr$, $s$ and $r$ agree: $-d$, $id\nu_1=i\kappa_1$, and
$id\mu_1+i\rho=i\kappa_2$.  So the two sides differ by a constant.  Its
expectation is zero, because $\avg L=0$,
$\avg{(\mu_1+i\sigma_u)(\nu_1+i\sigma_v)}=(\mu_1-a)(\nu_1-b)-c=0$ (as in
\eqref{eq:small-two-angles}), and $\avg{b+i\sigma_v}=b-b=0$.  Hence the
constant vanishes.

\emph{Case $d=0$.}  Then $\tau=1/(\mu\nu)\le p$ and $J_0\ge0$.  Here
\begin{equation}\label{eq:small-L-linear}
  L(s,r)=\kappa_1(a+is)+\kappa_2(b+ir),
\end{equation}
since the coefficients of $s$ and $r$ agree, there is no $sr$ term, and both
sides have expectation zero ($\avg{a+i\sigma_u}=a-a=0$).

\emph{The cover.}  Let $\tilde e$ be the lift of $e$ at $x$, joining $x$ and
$z$.  Let $H^\natural$ be $H$ with the couplings $\cov^*\bJ$ except that the
lifts of $e$ other than $\tilde e$ get $J_0$, and $H^\flat$ the graph $H$ with
$\cov^*\bJ^\flat$ (all lifts of $e$ at $J_0$).  Put
$\hat\by=\cov^*\by+\theta\smle_x$ and
$\boldsymbol\eta=\cov^*\by-y_v\smle_z$, which vanishes on $\cov^{-1}(u)$ and
at $z$ and equals $y_v$ at the other lifts of $v$.  By
Lemma~\ref{lem:small-one-site}\,(a), $\hat\by\in\Kreg_H(\cov^*\bJ)\subseteq
\Kreg_{H^\natural}\subseteq\Kreg_{H^\flat}$, and
$\boldsymbol\eta\le\hat\by$, so $F_{H^\flat}(\boldsymbol\eta)>0$.  Writing
$\avg\cdot^\sharp$ for expectations in $H^\flat$ at $\boldsymbol\eta$ and
factorizing $\tilde e$ as above,
\[
  0<F_{H^\natural}(\hat\by)=\cosh(\artanh\tau)\sin\theta\sin y_v\,
  F_{H^\flat}(\boldsymbol\eta)\,\avg{L(\sigma_x,\sigma_z)}^\sharp,
\]
so $\avg{L(\sigma_x,\sigma_z)}^\sharp>0$.  Put
$a^\sharp=M_{H^\flat,x}(\boldsymbol\eta)$ and
$b^\sharp=M_{H^\flat,z}(\boldsymbol\eta)$, so that
$\avg{a+i\sigma_x}^\sharp=a-a^\sharp$ and $\avg{b+i\sigma_z}^\sharp=b-b^\sharp$.
By \eqref{eq:small-L-delete} or \eqref{eq:small-L-linear}, one of the terms
has positive expectation in $\avg\cdot^\sharp$.  Note that
$\cov^*\by^0\le\boldsymbol\eta$, both vanishing at $x$ and at $z$, and that
$\by^0\in\Kreg_G(\bJ^\flat)$, $\cov^*\by^0\in\Kreg_{H^\flat}$.

(1) $a-a^\sharp>0$ (case $d=0$).  By Lemma~\ref{lem:small-one-site}\,(c),
$M_{H^\flat,x}(\cov^*\by^0)\le a^\sharp<a=M_{G,u}(\bJ^\flat;\by^0)$.  Thus
$(\by^0,u,x)$ is a rooted inversion for $(\cov,\bJ^\flat)$, and
$\smlsupp\by^0=\smlsupp\by\setminus\{v\}$.

(2) $b-b^\sharp>0$ (either case).  In the same way
$M_{H^\flat,z}(\cov^*\by^0)\le b^\sharp<b=M_{G,v}(\bJ^\flat;\by^0)$, and
$(\by^0,v,z)$ is a rooted inversion for $(\cov,\bJ^\flat)$ with
$\smlsupp\by^0=\smlsupp\by\setminus\{v\}$.

(3) $\avg{(\mu_1+i\sigma_x)(\nu_1+i\sigma_z)}^\sharp>0$ (case $d>0$, so
$J_0=0$).  Let $\alpha=\smlarccot\mu_1\in(0,\pi/2]$ and
$\beta=\smlarccot\nu_1\in(0,y_v)$.  As in \eqref{eq:small-two-angles},
$F_{H^\flat}(\boldsymbol\eta+\alpha\smle_x+\beta\smle_z)>0$.  The point
$\smlby=\boldsymbol\eta+\beta\smle_z$ satisfies $\smlby\le\cov^*\by\in
\Kreg_{H^\flat}$, so $\smlby\in\Kreg_{H^\flat}$, and $w_x=0$.  By
\eqref{eq:small-one-site} the function
$\cos\alpha'-M_{H^\flat,x}(\smlby)\sin\alpha'$ is positive at $\alpha'=\alpha$;
it is decreasing on $[0,\pi/2]$, so $M_{H^\flat,x}(\smlby)<\cot\alpha=\mu_1$.
Let $\by^1=\by^0+\beta\smle_v$.  Then $\cov^*\by^1\le\smlby$ (the lifts of $v$
other than $z$ are lowered from $y_v$ to $\beta$), so by
Lemma~\ref{lem:small-one-site}\,(c), $\cov^*\by^1\in\Kreg_{H^\flat}$ and
$M_{H^\flat,x}(\cov^*\by^1)<\mu_1$.  In the base, $\by^1\le\by$ gives
$\by^1\in\Kreg_G(\bJ^\flat)$, and
\[
  M_{G,u}(\bJ^\flat;\by^1)
  =-i\,\frac{\avg{\sigma_u(\nu_1+i\sigma_v)}}{\avg{\nu_1+i\sigma_v}}
  =\frac{\nu_1a+c-ab}{\nu_1-b}=\mu_1 .
\]
Thus $(\by^1,u,x)$ is a rooted inversion for $(\cov,\bJ^\flat)$ with
$\smlsupp\by^1=\smlsupp\by$ and $J^\flat_e=0$.
\end{proof}

\begin{proposition}[All edges of the root end at one zero vertex]
\label{prop:small-collapse}
Suppose that $u$ has at least one positive edge, that all positive edges at
$u$ join $u$ to the same vertex $v$, and that $y_v=0$.  Let $\bJ'$ agree with
$\bJ$ except that all edges at $u$ get coupling $0$.  Then there is
$z\in\cov^{-1}(v)$ such that $(\by,v,z)$ is a rooted inversion for
$(\cov,\bJ')$.
\end{proposition}

\begin{proof}
Let $J=\sum_{e\in E(u,v)}J_e>0$, let $B=G-u$ and $D=H-\cov^{-1}(u)$, a cover
of $B$, and $\boldsymbol\eta=(\cov^*\by)|_{V(D)}$.  Summing over $\sigma_u$,
which carries no field, $\sum_{\sigma_u}e^{J\sigma_u\sigma_v}=2\cosh J$ and
$\sum_{\sigma_u}\sigma_ue^{J\sigma_u\sigma_v}=2\sinh J\,\sigma_v$, so
\[
  F_G(\by)=2\cosh J\,F_B(\by|_B),\qquad
  M_{G,u}(\by)=\tanh J\,M_{B,v}(\by|_B).
\]
With the couplings $\bJ'$, the vertex $u$ is isolated with angle $0$, so
$F_G(\bJ';\by)=2F_B(\by|_B)$ and $M_{G,v}(\bJ';\by)=M_{B,v}(\by|_B)$, and
likewise $M_{H,z}(\cov^*\bJ';\cov^*\by)=M_{D,z}(\boldsymbol\eta)$.  Moreover
$\by\in\Kreg_G(\bJ)\subseteq\Kreg_G(\bJ')$ and
$\cov^*\by\in\Kreg_H(\cov^*\bJ')$.  It therefore suffices to find
$z\in\cov^{-1}(v)$ with $\tanh J\,M_{D,z}(\boldsymbol\eta)\le
M_{H,x}(\cov^*\by)$, since then
$M_{D,z}(\boldsymbol\eta)<M_{G,u}(\by)/\tanh J=M_{B,v}(\by|_B)$.

Let $Y$ be the graph $H$ with the couplings $\cov^*\bJ$ except that the edges
at the lifts of $u$ other than $x$ get coupling $0$.  By
Lemma~\ref{lem:small-series}\,(ii), $\cov^*\by\in\Kreg_Y$ and
$M_{Y,x}(\cov^*\by)\le M_{H,x}(\cov^*\by)$.  In $Y$ the positive edges at $x$
are the lifts of the edges in $E(u,v)$, and they end at lifts of $v$; let
$r_{z'}$ be the sum of their couplings ending at $z'\in\cov^{-1}(v)$, and
$r_{z'}=0$ at the other vertices of $D$.  Since each edge in $E(u,v)$ has
exactly one lift at $x$, $\sum_{z'}r_{z'}=J$.  The lifts of $u$ other than $x$
are isolated in $Y$ with angle $0$.  Summing over $\sigma_x=\pm1$, and using
$\ZZ_D(-\mathbf r+is\boldsymbol\eta)=\overline{\ZZ_D(\mathbf r+is\boldsymbol\eta)}$,
\[
  F_Y(s\cov^*\by)=2^{m_u}\re\ZZ_D(\mathbf r+is\boldsymbol\eta),\qquad
  \avg{\sigma_x}_{Y,is\cov^*\by}
  =i\,\frac{\im\ZZ_D(\mathbf r+is\boldsymbol\eta)}{\re\ZZ_D(\mathbf r+is\boldsymbol\eta)},
\]
where $m_u=\abs{\cov^{-1}(u)}$.  For $s\in[0,1]$ the left side of the first
identity is positive, so $\re\ZZ_D(\mathbf r+is\boldsymbol\eta)>0$, the
continuous argument stays in $(-\pi/2,\pi/2)$, and
$M_{Y,x}(\cov^*\by)=\tan\alpha_D(\mathbf r;\boldsymbol\eta)$.  Now
$\boldsymbol\eta\in\Kreg_D$ (Lemma~\ref{lem:setup-induced}), so
Lemma~\ref{lem:small-concentrate} with $S=\cov^{-1}(v)$ gives $z$ with
\[
  \arctan\bigl(\tanh J\,M_{D,z}(\boldsymbol\eta)\bigr)
  =\alpha_D(J\smle_z;\boldsymbol\eta)\le\alpha_D(\mathbf r;\boldsymbol\eta),
\]
both values lying in $(-\pi/2,\pi/2)$.  Taking tangents,
$\tanh J\,M_{D,z}(\boldsymbol\eta)\le M_{Y,x}(\cov^*\by)\le M_{H,x}(\cov^*\by)$.
\end{proof}

The parallel edges of $E(u,v)$ may lift to edges from $x$ to different lifts
of $v$; this is why the real field has to be concentrated.

The last two lemmas of this subsection eliminate a zero vertex of small
degree.

\begin{lemma}[A root of degree two]\label{lem:small-average}
Suppose that $u$ has exactly two positive edges, $e_1\in E(u,v)$ and
$e_2\in E(u,w)$ with $v\ne w$, and $y_v=y_w=0$.  Let $z,z'$ be the ends of
the lifts of $e_1,e_2$ at $x$.  Then $(\by,v,z)$ or $(\by,w,z')$ is a rooted
inversion for $(\cov,\bJ)$.
\end{lemma}

\begin{proof}
Let $p_l=\tanh J_{e_l}\in(0,1)$.  For $s,r\in\{\pm1\}$,
\[
  \tanh(J_{e_1}s+J_{e_2}r)=\frac{p_1s+p_2r}{1+p_1p_2sr}
  =\beta_1s+\beta_2r,\qquad
  \beta_1=\frac{p_1(1-p_2^2)}{1-p_1^2p_2^2},\quad
  \beta_2=\frac{p_2(1-p_1^2)}{1-p_1^2p_2^2},
\]
as one checks by multiplying out with $s^2=r^2=1$.  The vertex $u$ carries no
field, so summing over $\sigma_u$ replaces $\sigma_u$ by
$\tanh(J_{e_1}\sigma_v+J_{e_2}\sigma_w)$, and
$M_{G,u}(\by)=\beta_1M_{G,v}(\by)+\beta_2M_{G,w}(\by)$.  In $H$ the vertex $x$
has exactly the positive edges $\tilde e_1=xz$, $\tilde e_2=xz'$ with the same
couplings, and no field, so $M_{H,x}(\cov^*\by)=\beta_1M_{H,z}(\cov^*\by)
+\beta_2M_{H,z'}(\cov^*\by)$.  Since $\beta_1,\beta_2>0$ and
$M_{H,x}<M_{G,u}$, either $M_{H,z}(\cov^*\by)<M_{G,v}(\by)$ or
$M_{H,z'}(\cov^*\by)<M_{G,w}(\by)$.  As $y_v=y_w=0$, this is the claim.
\end{proof}

\begin{lemma}[Summing out a zero vertex]\label{lem:small-eliminate}
Let $w\ne u$ be a zero vertex with at most three positive edges
$f_1,\dots,f_d$ ($d\le3$), joining $w$ to $t_1,\dots,t_d$ (not necessarily
distinct).  For $1\le l<l'\le d$ let $K_{ll'}>0$ be defined by
\begin{equation}\label{eq:small-star}
  e^{4K_{12}}=\frac{\cosh^2J_3+\sinh^2(J_1+J_2)}{\cosh^2J_3+\sinh^2(J_1-J_2)}
\end{equation}
and its permutations, where $J_l=J_{f_l}$ for $l\le d$ and $J_l=0$ for
$d<l\le3$.  Let $G'$ be obtained from $G-w$ by adding, for every pair $l<l'$
with $t_l\ne t_{l'}$, a new edge $g_{ll'}$ joining $t_l,t_{l'}$ with coupling
$K_{ll'}$, and let $H'$ be obtained from $H-\cov^{-1}(w)$ by adding, for every
$w'\in\cov^{-1}(w)$ and every such pair, an edge joining the ends of the
lifts of $f_l,f_{l'}$ at $w'$.  Then $H'\to G'$ is a cover with pulled-back
couplings, and $(\by|_{G'},u,x)$ is a rooted inversion for it.  If $G$ is
simple and $t_1,\dots,t_d$ are pairwise distinct and pairwise nonadjacent in
$G$, then $G'$ is simple.
\end{lemma}

\begin{proof}
For $\tau\in\{\pm1\}^3$ the function $\tau\mapsto\log2\cosh(J_1\tau_1+J_2\tau_2
+J_3\tau_3)$ is even, and the even functions on $\{\pm1\}^3$ are spanned by
$1,\tau_1\tau_2,\tau_1\tau_3,\tau_2\tau_3$.  Hence
$2\cosh(\sum_lJ_l\tau_l)=C\exp\bigl(\sum_{l<l'}K_{ll'}\tau_l\tau_{l'}\bigr)$
with $C>0$ and
$4K_{12}=\log\frac{\cosh(J_1+J_2+J_3)\cosh(J_1+J_2-J_3)}
{\cosh(J_1-J_2+J_3)\cosh(-J_1+J_2+J_3)}$; the identity
$\cosh(A+B)\cosh(A-B)=\cosh^2A+\sinh^2B$ gives \eqref{eq:small-star}.  For
$J_1,J_2>0$ we have $\sinh^2(J_1+J_2)>\sinh^2(J_1-J_2)$, so $K_{12}>0$; if
$J_3=0$ the formula gives $\tanh K_{12}=\tanh J_1\tanh J_2$.  (If $d\le1$ no
new edge arises.)

Summing over $\sigma_w$, which carries no field, with $\tau_l=\sigma_{t_l}$
gives $C\exp(\sum_{l<l'}K_{ll'}\sigma_{t_l}\sigma_{t_{l'}})$; a pair with
$t_l=t_{l'}$ contributes the constant $e^{K_{ll'}}$.  Hence
$F_G(\smlby)=C'F_{G'}(\smlby|_{G'})$ with a constant $C'>0$, for every
$\smlby\in\R^V$ vanishing at $w$.  In $H$ every $w'\in\cov^{-1}(w)$ has the
lifts of $f_1,\dots,f_d$ as positive edges, with the same couplings, and no
field, so summing over $\sigma_{w'}$ for all $w'$ gives
$F_H(\hat{\smlby})=C''F_{H^\sharp}(\hat{\smlby}|_{H^\sharp})$ with a constant
$C''>0$, for every $\hat{\smlby}\in\R^{V(H)}$ vanishing on $\cov^{-1}(w)$,
where $H^\sharp$ is $H'$ together with, for every pair $l<l'$ with
$t_l=t_{l'}$ and every $w'$, an edge of coupling $K_{ll'}$ between the ends of
the lifts of $f_l,f_{l'}$ at $w'$ (a constant factor $e^{K_{ll'}}$, absorbed
into $C''$, if the ends coincide).  These
constants do not affect first regions or magnetizations.  Hence
$\by|_{G'}\in\Kreg_{G'}$, $M_{G',u}(\by|_{G'})=M_{G,u}(\by)$,
$(\cov^*\by)|_{H^\sharp}\in\Kreg_{H^\sharp}$ and
$M_{H^\sharp,x}=M_{H,x}(\cov^*\by)$; here $u\ne w$.  Deleting the extra edges
of $H^\sharp$ gives $H'$, and by Lemma~\ref{lem:small-series}\,(ii) the point
stays in the first region and $M_{H',x}\le M_{H^\sharp,x}$.

$H'\to G'$ is a cover: for a new edge $g_{ll'}$, the map sending $w'$ to the
end of the lift of $f_l$ at $w'$ is a bijection $\cov^{-1}(w)\to
\cov^{-1}(t_l)$, so the lifts of $g_{ll'}$ form a perfect matching between
the fibres over $t_l$ and $t_{l'}$, and every other edge of $H'$ is a lift of
an edge of $G-w$.  The couplings are pulled back by construction.  Finally, if
$G$ is simple and the $t_l$ are distinct and pairwise nonadjacent, the new
edges join distinct nonadjacent pairs, so $G'$ is simple.
\end{proof}

\subsection{Cumulants and the descent}\label{sec:small-descent}

\subsubsection{Rooted cumulant comparisons}

For a graph $X$ with couplings $\bJ\ge0$ and a set $A$ of $2k\ge2$ distinct
vertices let $u_X(A)=u_{2k}(\sigma_{a})_{a\in A}$ be the zero-field Ursell
function and
\[
  c_X(A)=(-1)^{k-1}u_X(A)\ \ge0
\]
(Theorem~\ref{thm:cjn}).  For $\abs A=2$, $c_X(\{a,b\})=\avg{\sigma_a\sigma_b}_{X,0}$.

\begin{definition}[Rooted cumulant comparison]\label{def:small-rcc}
Let $\cov\colon H\to G$ be a finite cover, $\bJ\in[0,\infty)^E$ and
$A\subseteq V$ a set of even size at least two.  We say that $\cov$
\emph{compares rooted cumulants on $A$} (for $\bJ$) if for every $a\in A$ and
every $x\in\cov^{-1}(a)$
\begin{equation}\label{eq:small-rcc}
  \sum_{D}c_H(D)\ \ge\ c_G(A),
\end{equation}
the sum running over the sets $D\subseteq V(H)$ with $x\in D$ such that
$\cov$ maps $D$ bijectively onto $A$.  For $h\ge1$, $\cov$
\emph{compares rooted cumulants of order $2h$} if this holds for every such
$A$ with $\abs A\le2h$.
\end{definition}

\begin{remark}\label{rem:small-rcc}
(i) For $\abs A=2$, $A=\{a,b\}$, the left side of \eqref{eq:small-rcc} is
$\sum_{y\in\cov^{-1}(b)}\avg{\sigma_x\sigma_y}_{H,0}$.  If $G$ is connected,
Theorem~\ref{thm:D}\,(i) gives \eqref{eq:small-rcc} for every
$\bJ\in(0,\infty)^E$; since the zero-field cumulants are continuous in
$\bJ\in[0,\infty)^E$, also for every $\bJ\in[0,\infty)^E$.  Thus every cover
of a connected graph compares rooted cumulants of order two, for all
$\bJ\ge0$.  For the same reason, if \eqref{eq:small-rcc} holds for all
$\bJ\in(0,\infty)^E$, it holds for all $\bJ\in[0,\infty)^E$.

(ii) If $H_1$ is a component of $H$ containing $x$, a set $D\ni x$ that meets
another component has $c_H(D)=0$, because the spins of different components
are independent; and $c_H(D)=c_{H_1}(D)$ for $D\subseteq V(H_1)$.  So if
$\cov$ compares rooted cumulants on $A$, so does $\cov|_{H_1}\colon H_1\to G$
when $G$ is connected.
\end{remark}

\subsubsection{Moment expansion}

Let $X$ be a graph with couplings $\bJ\ge0$ and $W\subseteq V(X)$.  For
indeterminates $\mathbf z=(z_j)_{j\in W}$ put
\[
  P_X(W;\mathbf z)=\Bigl\langle\prod_{j\in W}(1+iz_j\sigma_j)\Bigr\rangle_{X,0}
  =\sum_{\mathcal A}\ \prod_{A\in\mathcal A}\bigl(-c_X(A)\,\mathbf z^A\bigr),
\]
where $\mathcal A$ runs over the families (including the empty one) of
pairwise disjoint subsets of $W$ of even size at least two, and
$\mathbf z^A=\prod_{j\in A}z_j$.  The second expression follows by expanding
the product, $\avg{\prod_{j\in S}\sigma_j}_{X,0}=\sum_{\pi}\prod_{B\in\pi}u_X(B)$
over the set partitions $\pi$ of $S$ (moment--cumulant formula; blocks of
odd size contribute zero), and $i^{2k}u_X(A)=-c_X(A)$ for $\abs A=2k$.
Since $e^{i\phi\sigma}=\cos\phi\,(1+i\tan\phi\,\sigma)$, for
$\boldsymbol\phi\in(-\pi/2,\pi/2)^{V(X)}$ vanishing off $W$,
\begin{equation}\label{eq:small-P-F}
  F_X(\boldsymbol\phi)=\ZZ_X(0)\prod_{j\in W}\cos\phi_j\cdot
  P_X\bigl(W;(\tan\phi_j)_{j\in W}\bigr).
\end{equation}
For $a\in W$, classifying the families by the block containing $a$,
\begin{equation}\label{eq:small-split}
  P_X(W)=P_X(W\setminus a)-z_a\,N_X(W,a),\qquad
  N_X(W,a)=\sum_{A\ni a}c_X(A)\,\mathbf z^{A\setminus a}\,P_X(W\setminus A),
\end{equation}
the sum running over the subsets $A\subseteq W$ of even size at least two
containing $a$.  In the ring of formal power series in $\mathbf z$ put
\[
  m_X(W,a)=\frac{N_X(W,a)}{P_X(W\setminus a)},\qquad
  R_X(W,a)=\frac{P_X(W\setminus a)}{P_X(W)}=\frac1{1-z_a\,m_X(W,a)};
\]
both denominators have constant term $1$, and $m_X(W,a)$ does not involve
$z_a$.  We write $f\succeq g$ if $f-g$ has nonnegative coefficients.  Setting
a variable $z_j$ ($j\in W$) equal to zero in $P_X(W)$ gives
$P_X(W\setminus j)$, and therefore turns $m_X(W,a)$ into $m_X(W\setminus j,a)$
for $j\ne a$.

\begin{lemma}[Formal comparison]\label{lem:small-formal}
\begin{enumerate}[label=\textup{(\roman*)}]
\item $m_X(W,a)\succeq0$ and $R_X(W,a)\succeq0$.
\item Let $\boldsymbol\phi\in\Kreg_X$ vanish off $W\setminus\{a\}$.
Substituting $z_j=\tan(s\phi_j)$ $(j\in W\setminus a)$ into $m_X(W,a)$ gives
the Taylor series at $s=0$ of $s\mapsto M_{X,a}(s\boldsymbol\phi)$, which
converges at $s=1$ to $M_{X,a}(\boldsymbol\phi)$.
\item Let $\cov\colon H\to G$ be a finite cover, $W\subseteq V(G)$, and
suppose that $\cov$ compares rooted cumulants on every $A\subseteq W$ of even
size at least two.  Let $W_1\subseteq W$, $a\in W_1$, $x\in\cov^{-1}(a)$, and
$W'$ with $\cov^{-1}(W_1)\subseteq W'\subseteq\cov^{-1}(W)$.  Write $f\circ\cov$
for the result of substituting $z_{y}\mapsto z_{\cov(y)}$ in a series $f$ in
the variables $(z_y)_{y\in W'}$.  Then
\[
  R_H(W',x)\circ\cov\succeq R_G(W_1,a),\qquad
  m_H(W',x)\circ\cov\succeq m_G(W_1,a).
\]
\end{enumerate}
\end{lemma}

\begin{proof}
For $A=\{a=a_1,a_2,\dots,a_r\}\subseteq W$ put $W_2=W\setminus a$ and
$W_{l+1}=W_l\setminus a_l$ ($2\le l\le r$).  Telescoping,
\begin{equation}\label{eq:small-telescope}
  \frac{P_X(W\setminus A)}{P_X(W\setminus a)}=\prod_{l=2}^rR_X(W_l,a_l).
\end{equation}

(i) Induction on $\abs W$.  If $\abs W=1$, then $N_X(W,a)=0$, $m_X=0$ and
$R_X=1$.  In general each $R_X(W_l,a_l)$ in \eqref{eq:small-telescope} is
$\succeq0$ by induction, so $m_X(W,a)=\sum_{A\ni a}c_X(A)\mathbf z^{A\setminus a}
\prod_lR_X(W_l,a_l)\succeq0$, and $R_X(W,a)=\sum_{n\ge0}(z_am_X(W,a))^n\succeq0$.

(ii) Put $\boldsymbol\phi_s=s\boldsymbol\phi$.  For real $\theta$ and small
$\abs s$, by \eqref{eq:small-P-F} and \eqref{eq:small-split} with
$z_a=\tan\theta$ and $z_j=\tan(s\phi_j)$,
\[
  F_X(\boldsymbol\phi_s+\theta\smle_a)
  =\ZZ_X(0)\prod_{j\ne a}\cos(s\phi_j)\,\bigl(\cos\theta\,P_X(W\setminus a)
   -\sin\theta\,N_X(W,a)\bigr),
\]
and $F_X(\boldsymbol\phi_s)=\ZZ_X(0)\prod_{j\ne a}\cos(s\phi_j)P_X(W\setminus a)$.
Comparing with \eqref{eq:small-one-site} gives
$M_{X,a}(\boldsymbol\phi_s)=N_X(W,a)/P_X(W\setminus a)$, evaluated at
$z_j=\tan(s\phi_j)$, for small $\abs s$.  Both sides are holomorphic near
$s=0$, and composing convergent power series without constant terms commutes
with taking Taylor series; this proves the first claim.  The second is
Lemma~\ref{lem:small-series}\,(i).

(iii) Induction on $\abs{W_1}$; the substitution $\circ\cov$ is a ring
homomorphism preserving $\succeq0$, and it sends $z_x$ to $z_a$.  If
$\abs{W_1}=1$, then $m_G(W_1,a)=0$, $R_G(W_1,a)=1$, and the claims follow
from (i).  In general, by (i) every term of $m_H(W',x)$ is $\succeq0$, so we
may drop terms.  Keep only the sets $D\ni x$, $D\subseteq W'$, that $\cov$
maps bijectively onto a set $A\subseteq W_1$ containing $a$; every $D$ that
$\cov$ maps bijectively onto such an $A$ lies in
$\cov^{-1}(W_1)\subseteq W'$.  For such $D$ enumerate
$A=\{a_1=a,\dots,a_r\}$ and $D=\{x_1=x,\dots,x_r\}$ with $\cov(x_l)=a_l$, and
let $W_{1,l}$, $W'_l$ be the sets of \eqref{eq:small-telescope} for
$(W_1,A)$ and $(W',D)$.  Then $\cov^{-1}(W_{1,l})\subseteq W'_l\subseteq
\cov^{-1}(W)$ for all $l$: for $l=2$ because $x\notin\cov^{-1}(W_1\setminus a)$,
and inductively since $W_{1,l+1}=W_{1,l}\setminus a_l$ and
$W'_{l+1}=W'_l\setminus x_l$.  By the induction hypothesis,
$R_H(W'_l,x_l)\circ\cov\succeq R_G(W_{1,l},a_l)\succeq0$, and by
\eqref{eq:small-telescope} and \eqref{eq:small-rcc}
\begin{align*}
  m_H(W',x)\circ\cov\ &\succeq\ \sum_{A}\Bigl(\sum_Dc_H(D)\Bigr)\mathbf z^{A\setminus a}
  \prod_lR_G(W_{1,l},a_l)\\
  &\succeq\ \sum_Ac_G(A)\mathbf z^{A\setminus a}
  \prod_lR_G(W_{1,l},a_l)=m_G(W_1,a).
\end{align*}
Finally $R_H(W',x)\circ\cov=\sum_n(z_a\,m_H(W',x)\circ\cov)^n\succeq
\sum_n(z_a\,m_G(W_1,a))^n=R_G(W_1,a)$.
\end{proof}

\begin{proposition}[Few positive vertices]\label{prop:small-few-sites}
Let $(\by,u,x)$ be a rooted inversion for $(\cov,\bJ)$ and
$W=\smlsupp\by\cup\{u\}$.  Then $\cov$ does not compare rooted cumulants on
every subset of $W$ of even size at least two (for $\bJ$).  In particular, if
$G$ is connected, then $\abs W\ge4$.
\end{proposition}

\begin{proof}
Suppose it does.  Apply Lemma~\ref{lem:small-formal}\,(iii) with $W_1=W$,
$a=u$, $W'=\cov^{-1}(W)$, and set $z_u=0$.  The right side $m_G(W,u)$ does not
involve $z_u$; on the left, setting the variables of the lifts of $u$ other
than $x$ to zero turns $m_H(\cov^{-1}(W),x)$ into $m_H(W_H,x)$ with
$W_H=\cov^{-1}(W\setminus u)\cup\{x\}$.  So $m_H(W_H,x)\circ\cov\succeq m_G(W,u)$.
Substitute $z_j=\tan(sy_j)$ for $j\in W\setminus u$; the series $\tan(sy_j)$
have nonnegative coefficients and no constant term, so we obtain two power
series in $s$ with nonnegative coefficients, the first dominating the second.
By Lemma~\ref{lem:small-formal}\,(ii), applied to $X=H$,
$\boldsymbol\phi=\cov^*\by$ (which vanishes off $W_H\setminus x$ and lies in
$\Kreg_H$) and to $X=G$, $\boldsymbol\phi=\by$, they are the Taylor series of
$M_{H,x}(s\cov^*\by)$ and $M_{G,u}(s\by)$, and they converge at $s=1$.
Hence $M_{H,x}(\cov^*\by)\ge M_{G,u}(\by)$, contradicting the definition.  If
$G$ is connected and $\abs W\le3$, the only even subsets of size at least two
are pairs, for which \eqref{eq:small-rcc} holds by
Remark~\ref{rem:small-rcc}\,(i).
\end{proof}

\subsubsection{Minimal rooted inversions}

\begin{lemma}[Minimal rooted inversions]\label{lem:small-minimal}
Let $G$ be connected and $\cov\colon H\to G$ a finite cover, and suppose that
$(\cov,\bJ)$ has a rooted inversion for some $\bJ\in[0,\infty)^E$.  Among all
such $\bJ$ and rooted inversions $(\by,u,x)$ choose one for which the pair
$(\abs{\smlsupp\by},\abs{E_+(\bJ)})$ is lexicographically minimal.  Then:
\begin{enumerate}[label=\textup{(\roman*)}]
\item $\abs{\smlsupp\by\cup\{u\}}\ge4$; if $\cov$ compares rooted cumulants of
order $2h$ for all $\bJ\in(0,\infty)^E$, then
$\abs{\smlsupp\by\cup\{u\}}\ge2h+2$;
\item $u$ has a positive edge, and every vertex joined to $u$ by a positive
edge is a zero vertex;
\item the positive edges at $u$ do not all end at the same vertex.
\end{enumerate}
\end{lemma}

\begin{proof}
(i) Proposition~\ref{prop:small-few-sites} and, for the second statement,
Remark~\ref{rem:small-rcc}\,(i): if $\abs{\smlsupp\by\cup\{u\}}\le2h+1$, every
even subset has at most $2h$ elements.
(ii) If $u$ has no positive edge, the component of $u$ in the graph of
positive edges is $\{u\}$ with angle $0$, so $M_{G,u}(\by)=0\le
M_{H,x}(\cov^*\by)$, which is impossible.  If a positive edge joins $u$ to a
positive vertex, Proposition~\ref{prop:small-edge} gives a rooted inversion
for $(\cov,\bJ^\flat)$ with a smaller pair: either the same number of
positive vertices and $E_+(\bJ^\flat)=E_+(\bJ)\setminus\{e\}$, or one positive
vertex less.
(iii) Otherwise, by (ii), Proposition~\ref{prop:small-collapse} applies and
gives a rooted inversion $(\by,v,z)$ for $(\cov,\bJ')$; it has the same
positive vertices, and $E_+(\bJ')$ is $E_+(\bJ)$ minus the edges at $u$.
\end{proof}

\begin{proposition}[Descent]\label{prop:small-no-inversion}
Let $h\ge1$, let $G$ be a connected graph with at most $2h+3$ vertices, and
let $\cov\colon H\to G$ be a finite cover that compares rooted cumulants of
order $2h$ for every $\bJ\in(0,\infty)^E$.  Then $(\cov,\bJ)$ has no rooted
inversion for any $\bJ\in[0,\infty)^E$.
\end{proposition}

\begin{proof}
Otherwise take a minimal rooted inversion as in Lemma~\ref{lem:small-minimal}.
By (i), at most one vertex of $G$ lies outside $\smlsupp\by\cup\{u\}$, so
there is at most one zero vertex other than $u$.  By (ii), $u$ has a positive
edge and all positive edges at $u$ end at zero vertices other than $u$; hence
such a vertex exists and all positive edges at $u$ end at it, contradicting
(iii).
\end{proof}

\begin{theorem}[Comparison from rooted cumulants]\label{thm:small-descent}
Let $h\ge1$, let $G$ be a connected graph with at most $2h+3$ vertices, and
let $\cov\colon H\to G$ be a finite cover that compares rooted cumulants of
order $2h$ (Definition~\ref{def:small-rcc}) for every $\bJ\in(0,\infty)^E$.
Then for all $\bJ\in(0,\infty)^E$ and all directions $\lam$,
\[
  \tz_H(\cov^*\lam)\le\tz_G(\lam),
\]
with strict inequality if some connected component of $H$ has at least two
sheets.
\end{theorem}

\begin{proof}
By Remark~\ref{rem:small-rcc}\,(ii), the restriction of $\cov$ to every
component $H_1$ of $H$ compares rooted cumulants of order $2h$, so by
Proposition~\ref{prop:small-no-inversion} it has no rooted inversion.  Apply
Lemma~\ref{lem:small-free-compare}.
\end{proof}

For $h=1$ the hypothesis holds for every cover (Remark~\ref{rem:small-rcc}),
which gives the bases with at most five vertices.  For $h\ge2$ the
hypothesis concerns cumulants of order at most $2h$ only; whether it holds for
all covers is open (see Section~\ref{sec:stronger}).

\subsection{Bases with few vertices}\label{sec:small-bases}

\begin{proposition}[Inversion-free graphs]\label{prop:small-bases}
The following connected graphs are inversion-free:
\begin{enumerate}[label=\textup{(\alph*)}]
\item every connected graph with at most five vertices;
\item every connected simple graph with six vertices;
\item every connected graph with six vertices in which every vertex is
incident with at most three edges, parallel edges counted with multiplicity;
\item every connected simple triangle-free graph with seven vertices that is
not isomorphic to $K_{3,4}$.
\end{enumerate}
\end{proposition}

\begin{proof}
(a) Every cover compares rooted cumulants of order two
(Remark~\ref{rem:small-rcc}), so Proposition~\ref{prop:small-no-inversion}
with $h=1$ applies.

For (b)--(d) let $G$ be as stated and suppose that some cover
$\cov\colon H\to G$ and some $\bJ\in[0,\infty)^E$ admit a rooted inversion.
Take a minimal one, $(\by,u,x)$ for $(\cov,\bJ)$, as in
Lemma~\ref{lem:small-minimal}.  We shall use the following consequence of
(a), (b) and Remark~\ref{rem:small-restrict}: \emph{if a rooted inversion
exists for a cover of a graph $G'$ whose component containing the root has at
most five vertices, or is simple with six vertices, we have a
contradiction.}  Note that Lemmas~\ref{lem:small-average}
and~\ref{lem:small-eliminate} keep the cover data and change only the base
as described there.

(b) By Lemma~\ref{lem:small-minimal}\,(i), $G$ has at most two zero vertices
other than $u$.  By (ii) and (iii) the root has positive edges to at least two
distinct zero vertices; since $G$ is simple, it has exactly two positive
edges, to distinct zero vertices $v,w$.  By Lemma~\ref{lem:small-average}, we
may pass to a rooted inversion $(\by,v,z)$ or $(\by,w,z')$ for the same
$(\cov,\bJ)$, in which $u$ is a zero vertex other than the root with two
positive edges.  Lemma~\ref{lem:small-eliminate}, applied to $u$, gives a
rooted inversion for a cover of a graph with five vertices, a contradiction.

(c) By Lemma~\ref{lem:small-minimal}\,(ii) the root has a positive edge to a
zero vertex $w\ne u$, which has at most three edges.
Lemma~\ref{lem:small-eliminate}, applied to $w$, gives a rooted inversion
with the same root $u$ for a cover of a graph with five vertices, a
contradiction.

(d) By Lemma~\ref{lem:small-minimal}\,(i), $G$ has at most three zero
vertices other than $u$.  Since $G$ is triangle-free, the neighbours of any
vertex are pairwise nonadjacent, so Lemma~\ref{lem:small-eliminate} applied
to a zero vertex $w\ne u$ with at most three positive edges yields a simple
graph with six vertices; this is a contradiction.  Hence every zero vertex
other than $u$ has at least four positive edges.  By (ii) and (iii) the root
has positive edges to at least two distinct zero vertices.  If it has exactly
two positive edges, Lemma~\ref{lem:small-average} turns $u$ into a zero vertex
other than the root with two positive edges, and eliminating it as before
gives a contradiction.  So $u$ has at least three positive edges, to
distinct zero vertices; hence there are exactly three zero vertices
$v_1,v_2,v_3$ besides $u$, all adjacent to $u$, and
$P=\smlsupp\by\cup\{u\}$ has four elements.  The $v_i$ have the common
neighbour $u$ and are therefore pairwise nonadjacent, so each $v_i$, having
at least four neighbours, is adjacent to all four vertices of $P$, by
positive edges.  Any two vertices of $P$ have the common neighbour $v_1$ and
are therefore nonadjacent.  So the edges of $G$ are exactly the twelve edges
between $\{v_1,v_2,v_3\}$ and $P$, and $G\cong K_{3,4}$, contrary to the
hypothesis.
\end{proof}

\begin{theorem}[Bases with few vertices]\label{thm:small-vertices}
Let $G$ be a connected graph of one of the kinds (a)--(d) of
Proposition~\ref{prop:small-bases}: at most five vertices; six vertices and
simple; six vertices and every vertex incident with at most three edges,
parallel edges counted; seven vertices, simple, triangle-free and not
isomorphic to $K_{3,4}$.  Let $\cov\colon H\to G$ be a finite cover with any
number of sheets.  Then for all $\bJ\in(0,\infty)^E$ and every direction
$\lam\in[0,\infty)^V\setminus\{0\}$,
\[
  \tz_H(\cov^*\lam)\le\tz_G(\lam),
\]
with strict inequality if some connected component of $H$ has at least two
sheets.
\end{theorem}

\begin{proof}
Proposition~\ref{prop:small-bases} and Lemma~\ref{lem:small-free-compare}.
\end{proof}

The strict inequality holds in every nonnegative nonzero direction, including
directions with zero coordinates, because Lemma~\ref{lem:small-start} allows
such directions.

\begin{corollary}[Subdivisions and attached trees]\label{cor:small-substitution}
Let $X$ be a connected graph of one of the kinds (a)--(d) of
Proposition~\ref{prop:small-bases}, and let $G$ be obtained from $X$ by
subdividing edges and attaching trees; that is, in the setting of
Section~\ref{sec:base-substitution}, $X$ is the core and every part is a tree.
Then for all $\bJ\in(0,\infty)^{E(G)}$, every positive direction
$\lam\in(0,\infty)^{V(G)}$ and every finite cover $\cov\colon H\to G$,
\[
  \tz_H(\cov^*\lam)\le\tz_G(\lam),
\]
with equality only if the cover is trivial.  In particular
Conjecture~\ref{conj:main} holds for $G$.
\end{corollary}

\begin{proof}
Every part is a tree, so by Lemma~\ref{lem:small-two-terminal}\,(b) the cover
$H\to G$ is isomorphic to $H_Y\to G$ for a finite cover
$\varpi\colon Y\to X$, and $Y\to X$ is nontrivial if $H\to G$ is.  By
Theorem~\ref{thm:small-vertices},
$\tz_Y(\varpi^*\bsrK',\varpi^*\bsreta')\le\tz_X(\bsrK',\bsreta')$ for all
$\bsrK'\in(0,\infty)^{E(X)}$ and $\bsreta'\in(0,\infty)^{V(X)}$, strictly if
$Y\to X$ is nontrivial.  Lemma~\ref{lem:small-two-terminal}\,(d) gives the
claim.
\end{proof}

\begin{remark}[The graph $K_{3,4}$]\label{rem:small-k34}
For $G=K_{3,4}$ the proof of Proposition~\ref{prop:small-bases}\,(d) stops
only in the last case: all twelve couplings are positive, the zero vertices
are the three vertices of degree four, and the root together with the
positive vertices is the set $P$ of the four vertices of degree three.  The
only even subsets of $P$ of size at least two are the pairs and $P$ itself.
Hence, if a cover $\cov\colon H\to K_{3,4}$ compares rooted cumulants on $P$
(Definition~\ref{def:small-rcc}) for every $\bJ\in(0,\infty)^{E}$, then
Proposition~\ref{prop:small-few-sites} excludes this case as well, and the
conclusion of Theorem~\ref{thm:small-vertices} holds for $\cov$.  Thus the
comparison of the rooted fourth cumulants of the four vertices of degree
three, for all positive couplings, is a sufficient condition for $K_{3,4}$.
We do not know whether it holds for all covers, and we do not claim that it
follows from the comparison of first zeros.  Theorem~\ref{thm:F}
settles the first-zero comparison for this base independently of the
fourth cumulants.
\end{remark}

\subsection{Cycle rank at most four}\label{sec:small-rank}

\begin{theorem}[Cycle rank at most four]\label{thm:small-cycle-rank}
Let $G$ be a connected graph with cycle rank $\abs E-\abs V+1\le4$, and let
$\cov\colon H\to G$ be a finite cover with any number of sheets.  Let
$\bJ\in(0,\infty)^E$.
\begin{enumerate}[label=\textup{(\roman*)}]
\item $\tz_H\le\tz_G$, with equality only if the cover is trivial.
\item $\tz_H(\cov^*\lam)\le\tz_G(\lam)$ for every direction
$\lam\in[0,\infty)^V\setminus\{0\}$.
\end{enumerate}
\end{theorem}

There is no restriction on the number of vertices, on the number of sheets,
or on the permutations along parallel edges.  Part~(ii) is a weak inequality:
we do not claim strict inequality for nontrivial covers in directions that
are not multiples of $\ones$, in particular in directions with zero
coordinates.

\begin{proof}[Proof of (i)]
Let $b=\abs E-\abs V+1$.  If $b=0$, $G$ is a tree, every cover is trivial
(Section~\ref{sec:setup-covers}), and $\tz_H=\tz_G$.

Let $b\ge1$.  Remove leaves (vertices of degree one, with their edges)
repeatedly until none is left, and call the result $C$.  Since $G$ contains a
cycle, which is never removed, $C$ is nonempty; it is connected, every vertex
has degree at least two in $C$, and $C$ has cycle rank $b$, since each step
removes one vertex and one edge.  The removed vertices form trees $T_c$, one
for each $c\in V(C)$ (possibly just $\{c\}$), with $V(T_c)\cap V(C)=\{c\}$,
pairwise disjoint, and $G=C\cup\bigcup_cT_c$.  Let
$W=\{c\in V(C):\deg_Cc\ge3\}$, degrees counting parallel edges.  Then
\begin{equation}\label{eq:small-branch}
  \sum_{c\in V(C)}(\deg_Cc-2)=2\abs{E(C)}-2\abs{V(C)}=2b-2 .
\end{equation}

\emph{The case $b=1$.}  Then all degrees in $C$ equal two and $C$ is a cycle,
of length at least two (two parallel edges form a cycle of length two).  Fix
$c\in V(C)$, let $G_0=T_c$ and $B_1=C\cup\bigcup_{c'\ne c}T_{c'}$.  These are
connected, share exactly the vertex $c$, and every edge lies in exactly one of
them.  Let $f$ be one of the two edges of $C$ at $c$.  Then $B_1-f$ is a tree,
hence connected, and the restriction of $\cov$ to it is trivial, so the
restriction of $\cov$ to $B_1$ is split at $c$, as required in
Lemma~\ref{lem:small-pendant}.  The restriction of $\cov$ to the tree $G_0$
is trivial.  By the strict part of Lemma~\ref{lem:small-pendant},
$\tz_H<\tz_G$ if the cover is nontrivial; if it is trivial, $\tz_H=\tz_G$.

\emph{The case $2\le b\le4$.}  By \eqref{eq:small-branch}, $W\ne\varnothing$
and $\abs W\le\sum_{c\in W}(\deg_Cc-2)=2b-2\le6$, with $\abs W=6$ only if
$b=4$ and $\deg_Cc=3$ for all $c\in W$.

Every vertex of $C$ outside $W$ has degree two in $C$.  Starting at a vertex
of $W$ along one of its edges in $C$ and continuing through vertices of
degree two, one reaches a vertex of $W$ again (a vertex of degree two cannot
be entered twice, and $C$ is finite).  Since $C$ is connected and
$W\ne\varnothing$, this decomposes $E(C)$ into \emph{$W$-paths}: paths whose
two ends lie in $W$ and whose inner vertices have degree two, together with
cycles through exactly one vertex of $W$ whose other vertices have degree two
(these have at least one inner vertex, since $G$ has no loops).  Call the
latter \emph{loops}.  For a $W$-path or loop $P$ let $P^+$ be $P$ together
with the trees $T_{c'}$ at its inner vertices $c'$.

Let $B_1,\dots,B_k$ be the graphs $P^+$ for the loops $P$, with $x_j$ the
vertex of $W$ on the loop, and let $G_0$ be the union of the $P^+$ for the
$W$-paths $P$ that are not loops and of the trees $T_c$, $c\in W$.  Every edge
of $G$ lies in exactly one of $G_0,B_1,\dots,B_k$; each $B_j$ is connected
and meets $G_0$ exactly in $x_j$; distinct $B_j$ meet only in a common
vertex of $W$; and $G_0$ is connected, because removing from the connected
graph $G$ the inner vertices of a loop together with their trees does not
disconnect it.  If $f_j$ is one of the two edges of the loop at $x_j$, then
$B_j-f_j$ is a tree, so the restriction of $\cov$ to $B_j$ is split at $x_j$.
Thus Lemma~\ref{lem:small-pendant} applies, with any number of loops at the
same vertex: in the common field
\begin{equation}\label{eq:small-pendant-step}
  \tz_H\le\tz_{\bar H},
\end{equation}
where $\bar H\to G$ agrees with $H$ over $G_0$ and consists of copies of $B_j$
over each $B_j$.

Let $X$ be the graph with vertex set $W$ and one edge $e_P$ joining the two
ends of every non-loop $W$-path $P$.  It is loopless, and connected because
$G_0$ is.  Since every edge of $X$ at $c$ comes from a different edge of $C$
at $c$, $\deg_Xc\le\deg_Cc$; so $X$ has at most five vertices, or six
vertices each incident with at most three edges.  The graph $G$ is obtained
from $X$ by replacing every edge $e_P$ by the two-terminal part $P^+$ (a tree
whose terminals are the distinct ends of $P$) and attaching at every $c\in W$
the one-terminal parts $T_c$ and the $B_j$ with $x_j=c$; this is the setting
of Lemma~\ref{lem:small-two-terminal}.  The restriction of $\bar H\to G$ to
every part is trivial: the $P^+$ and $T_c$ are trees, and over the $B_j$ the
cover $\bar H$ consists of copies by construction.  By
Lemma~\ref{lem:small-two-terminal}\,(b) there is a finite cover
$\varpi\colon Y\to X$ such that $\bar H\to G$ is isomorphic to $H_Y\to G$, and
$\bar H$ is trivial if and only if $Y$ is.  By
Theorem~\ref{thm:small-vertices}, applied to the base $X$, for all couplings
$\mathbf K\in(0,\infty)^{E(X)}$ and all directions
$\boldsymbol\eta\in(0,\infty)^{W}$ we have
$\tz_Y(\varpi^*\mathbf K,\varpi^*\boldsymbol\eta)\le
\tz_X(\mathbf K,\boldsymbol\eta)$, strictly if $Y$ is nontrivial.  This is
the hypothesis of Lemma~\ref{lem:small-two-terminal}\,(d), which gives, in the
common field, $\tz_{\bar H}\le\tz_G$, strictly if $Y$ is nontrivial.

If $Y$ is nontrivial, \eqref{eq:small-pendant-step} gives $\tz_H<\tz_G$.  If
$Y$ is trivial, then $\bar H$ is trivial, so the restriction of $\cov$ over
$G_0$, which coincides with that of $\bar H$, is trivial
(Lemma~\ref{lem:base-restriction}).  If moreover $H$ is nontrivial, the strict
part of Lemma~\ref{lem:small-pendant} gives $\tz_H<\tz_G$; if $H$ is trivial,
$\tz_H=\tz_G$.
\end{proof}

\begin{proof}[Proof of (ii)]
Let $\mathbf k$ have positive integer coordinates.  For $L>0$ let
$G^{(L)}$ be obtained from $G$ by attaching $k_v-1$ pendant edges of coupling
$L$ at each vertex $v$, and $H^{(L)}$ from $H$ by attaching $k_{\cov(z)}-1$
pendant edges of coupling $L$ at each vertex $z$; the covering map extends.
Attaching pendant edges preserves connectivity and the cycle rank, so (i)
gives $\tz_{H^{(L)}}\le\tz_{G^{(L)}}$.  As in the proof of
Theorem~\ref{thm:equiv-directions} (see \eqref{eq:equiv-leaves}), for
$X\in\{G,H\}$ the functions $s\mapsto e^{-LD_X}\ZZ_{X^{(L)}}(s\ones)$, with
$D_X$ the number of pendant vertices, converge as $L\to\infty$ to
$s\mapsto\ZZ_X(s\mathbf k)$ (with $\mathbf k$ pulled back on $H$), uniformly
on compact subsets of $\C$.  Their zeros lie on the imaginary axis
(Corollary~\ref{cor:real-zeros}), and $\tz_X(\mathbf k)<\infty$.  By
Lemma~\ref{lem:equiv-hurwitz}, $\tz_{G^{(L)}}\to\tz_G(\mathbf k)$ and
$\tz_{H^{(L)}}\to\tz_H(\cov^*\mathbf k)$, hence
$\tz_H(\cov^*\mathbf k)\le\tz_G(\mathbf k)$.  Since
$\tz_X(c\lam)=\tz_X(\lam)/c$ for $c>0$, the inequality holds for all
directions with positive rational coordinates, and by
Lemma~\ref{lem:continuity} for all directions.
\end{proof}

\begin{remark}[Cycle rank five]\label{rem:small-rank-five}
For $b=5$ the identity \eqref{eq:small-branch} allows up to eight vertices of
degree at least three in $C$, so the reduced base $X$ may have seven or eight
vertices, and it need not be simple or triangle-free.  Such bases are not
covered by Theorem~\ref{thm:small-vertices}, and the argument stops there.
Appendix~\ref{app:extensions} treats this case by studying the first
contact of the magnetizations.
\end{remark}

\subsection{Proof of Theorem~\ref{thm:C}}\label{sec:small-proof-C}

Let $G$ be connected and $\bJ\in(0,\infty)^E$.  If $G$ has cycle rank at most
four, Theorem~\ref{thm:small-cycle-rank}\,(i) gives $\tz_H\le\tz_G$ for every
finite cover, with equality only for trivial covers.  If $G$ has at most five
vertices, or is simple with six vertices, or is simple, triangle-free and
has seven vertices and is not isomorphic to $K_{3,4}$,
Theorem~\ref{thm:small-vertices} with $\lam=\ones$ gives $\tz_H\le\tz_G$,
strictly if some component of $H$ has at least two sheets, that is, if the
cover is nontrivial; for trivial covers $\tz_H=\tz_G$.  This proves
Theorem~\ref{thm:C}.  The statements for nonuniform directions are
Theorem~\ref{thm:small-vertices} (strict for nontrivial covers) and
Theorem~\ref{thm:small-cycle-rank}\,(ii) (weak).
Theorem~\ref{thm:F}\,(i) strengthens the latter conclusion.
\qed

\providecommand{\stgI}{\mathcal I}%
\providecommand{\stgB}{\mathfrak B}%
\providecommand{\stgP}{\mathcal P}%
\providecommand{\stgbeta}{\boldsymbol\beta}%
\providecommand{\stge}{\varepsilon}%

\section{Explicit ranges of couplings}\label{sec:strong}

In this section we prove Theorem~\ref{thm:E}.  Both parts compare a cover
with its base through a small subgraph or a small number of auxiliary
quantities, but the mechanisms are different.  For strong couplings
(Section~\ref{sec:strong-strong}) the partition function of a graph is
dominated by its two constant configurations, and a nontrivial cover contains
a tree with $2n$ vertices whose first zero is already earlier than that of
$G$.  For weak couplings (Section~\ref{sec:strong-weak}) we absorb the
couplings of the edges outside a spanning tree into angles at their end
points; the partition function then becomes a polynomial whose largest real
zero is the spectral radius of a nonnegative matrix, and this matrix for the
base is a principal submatrix of the one for any cover.

Throughout, $G=(V,E)$ is connected with $n=\abs V$ vertices and
$\bJ\in(0,\infty)^E$, covers carry the pulled-back couplings and field
directions, and we use the notation of Section~\ref{sec:setup}; in particular
$F_X(\by)=\ZZ_X(i\by)$ and $\tz_X(\lam)$ is the first zero of
$t\mapsto F_X(t\lam)$ (Definition~\ref{def:first-zero}).  Recall that a cover
of $G$ is \emph{nontrivial} if at least one of its connected components has
at least two sheets.  If the sheets are labelled along a spanning tree
$\mathcal T$ as in Section~\ref{sec:setup-covers}, a cover is nontrivial if
and only if $\tau_e\ne\mathrm{id}$ for some edge $e\notin\mathcal T$.  In
particular a tree has no nontrivial covers, and all statements below are
vacuous for trees.

\subsection{Strong couplings}\label{sec:strong-strong}

For a graph $X$ with couplings $J_f\ge0$ and $\sigma\in\{\pm1\}^{V(X)}$ we say
that $\sigma$ \emph{disagrees} on an edge $f=uv$ if $\sigma_u\ne\sigma_v$, and
we put
\[
  \hat w_X(\sigma)=\prod_{f\in E(X):\ \sigma\text{ disagrees on }f}e^{-2J_f},
  \qquad\text{so that}\qquad
  w_X(\sigma)=e^{\sum_{f\in E(X)}J_f}\,\hat w_X(\sigma).
\]
Thus $\hat w_X(\sigma)=1$ for the two constant configurations.  For a
direction $\lam$ on $X$ let
\begin{equation}\label{eq:strong-normalized}
  \hat F_X(t)=e^{-\sum_fJ_f}F_X(t\lam)
  =\sum_\sigma\hat w_X(\sigma)\cos\bigl(t\langle\lam,\sigma\rangle\bigr),
  \qquad
  \hat V_{X,v}(t)=\sum_\sigma\hat w_X(\sigma)\,\sigma_v\sin\bigl(t\langle\lam,\sigma\rangle\bigr).
\end{equation}
The first expression is real because $\hat w_X(-\sigma)=\hat w_X(\sigma)$, so
the imaginary parts of $e^{it\langle\lam,\sigma\rangle}$ cancel in pairs; for the
same reason
$\sum_\sigma\hat w_X(\sigma)\sigma_ve^{it\langle\lam,\sigma\rangle}=i\hat V_{X,v}(t)$.

\begin{lemma}[Nonconstant configurations]\label{lem:strong-nonconstant}
Let $X$ be a connected graph with couplings $J_f\ge0$ and $\mathcal T_X$ a
spanning tree of $X$.  Then
\[
  \sum_{\sigma\ \text{nonconstant}}\hat w_X(\sigma)\ \le\
  2\Bigl(\prod_{f\in\mathcal T_X}\bigl(1+e^{-2J_f}\bigr)-1\Bigr),
\]
with equality if $X=\mathcal T_X$ is a tree.
\end{lemma}

\begin{proof}
For $\sigma\in\{\pm1\}^{V(X)}$ let $D(\sigma)$ be the set of edges of
$\mathcal T_X$ on which $\sigma$ disagrees.  Since $\mathcal T_X$ is a
spanning tree, $\sigma$ is determined by $D(\sigma)$ and its value at one
vertex: walking along the tree, the spin changes exactly across the edges of
$D(\sigma)$.  Hence $\sigma\mapsto D(\sigma)$ is two-to-one onto the subsets of
$E(\mathcal T_X)$, the two preimages of a set being $\pm\sigma$, and
$D(\sigma)=\varnothing$ exactly for the constant configurations.  Every factor
$e^{-2J_f}$ is at most $1$, so
$\hat w_X(\sigma)\le\hat w_{\mathcal T_X}(\sigma)=\prod_{f\in D(\sigma)}e^{-2J_f}$,
with equality if $X=\mathcal T_X$.  Summing over the nonconstant $\sigma$
gives
$2\sum_{\varnothing\ne D\subseteq E(\mathcal T_X)}\prod_{f\in D}e^{-2J_f}
=2\bigl(\prod_{f\in\mathcal T_X}(1+e^{-2J_f})-1\bigr)$.
\end{proof}

\begin{lemma}[The base in a common field]\label{lem:strong-base}
Let $X$ be a graph with $k\ge2$ vertices and couplings $J_f\ge0$.  Then
$F_X(t\ones)>0$ for $0\le t\le\pi/(2k)$.  In particular $\tz_X>\pi/(2k)$.
\end{lemma}

\begin{proof}
By \eqref{eq:strong-normalized} with $\lam=\ones$,
$F_X(t\ones)=\sum_\sigma w_X(\sigma)\cos(tM(\sigma))$ with
$M(\sigma)=\sum_v\sigma_v$ and $\abs{M(\sigma)}\le k$.  For
$0\le t\le\pi/(2k)$ every term is nonnegative.  If $t<\pi/(2k)$, the
constant configurations contribute $2w_X(\ones)\cos(kt)>0$.  If
$t=\pi/(2k)$, the configuration that is $+1$ except at one vertex has
$\abs{M}=k-2<k$, so its term is
$w_X(\sigma)\cos(\pi(k-2)/(2k))>0$.
\end{proof}

\begin{theorem}[Strong couplings, common field]\label{thm:strong-common}
Let $G$ be connected with $n\ge2$ vertices and $\bJ\in(0,\infty)^E$.  Suppose
that for some spanning tree $\mathcal T$ of $G$ and every edge
$e\notin\mathcal T$,
\begin{equation}\label{eq:strong-product}
  P_e:=\bigl(1+e^{-2J_e}\bigr)\prod_{f\in\mathcal T}\bigl(1+e^{-2J_f}\bigr)^2\le2 .
\end{equation}
Then $\tz_H<\pi/(2n)<\tz_G$ for every nontrivial finite cover $H\to G$.
Condition~\eqref{eq:strong-product} holds for every spanning tree and every
$e\notin\mathcal T$ if
\begin{equation}\label{eq:strong-uniform}
  e^{2J_f}\ge\bigl(2^{1/(2n-1)}-1\bigr)^{-1}\qquad\text{for all }f\in E .
\end{equation}
\end{theorem}

Since $\tz_H=\tz_G$ for trivial covers, the theorem proves
Conjecture~\ref{conj:main} under \eqref{eq:strong-product}, with the uniform
bound $\tz_H/\tz_G<\pi/(2n\tz_G)<1$ for all nontrivial covers.

\begin{proof}
By Lemma~\ref{lem:strong-base}, $\tz_G>\pi/(2n)$.

Let $\cov\colon H\to G$ be a nontrivial cover with $m$ sheets, and label the
sheets along $\mathcal T$ (Section~\ref{sec:setup-covers}): the preimage of
$\mathcal T$ consists of disjoint copies $\mathcal T_1,\dots,\mathcal T_m$, and
each edge $e\notin\mathcal T$, oriented from $u$ to $v$, carries a
permutation $\tau_e$.  Since the cover is nontrivial, there are $e\notin\mathcal T$
and a sheet $i$ with $j=\tau_e(i)\ne i$.  Let $\tilde e$ be the lift of $e$
that joins the copy $u_i$ of $u$ in $\mathcal T_i$ to the copy $v_j$ of $v$ in
$\mathcal T_j$, and let $X$ be the subgraph of $H$ formed by $\mathcal T_i$,
$\mathcal T_j$ and $\tilde e$.  It is a tree with $2n$ vertices and $2n-1$
edges, and its couplings are those of $\mathcal T$ (twice) and $J_e$.

\emph{The first zero of $X$.}  By Lemma~\ref{lem:strong-nonconstant} with
$\mathcal T_X=X$, the nonconstant configurations of $X$ have total weight
$2\bigl(\prod_{f\in E(X)}(1+e^{-2J_f})-1\bigr)=2(P_e-1)$, and the constant ones
have magnetization $\pm2n$.  Hence, by \eqref{eq:strong-normalized} with
$\lam=\ones$,
\begin{equation}\label{eq:strong-tree-bound}
  \hat F_X(t)\le 2\cos(2nt)+2(P_e-1)\qquad(t\in\R).
\end{equation}
Since $J_e,J_f<\infty$ we have $1<P_e\le2$, so
$t_*=\arccos(1-P_e)/(2n)$ is well defined and $\pi/(4n)<t_*\le\pi/(2n)$; the
right side of \eqref{eq:strong-tree-bound} vanishes at $t_*$.  The inequality
is strict at $t_*$: let $\ell$ be a leaf of $X$ with incident edge $f$, and let
$\sigma$ be $+1$ except at $\ell$.  Then $\hat w_X(\sigma)=e^{-2J_f}>0$ and
$\langle\ones,\sigma\rangle=2n-2$, and $0<(2n-2)t_*<\pi$, so
$\cos((2n-2)t_*)<1$.  Hence $\hat F_X(t_*)<0$.  Since $F_X(0)>0$, the function
$t\mapsto F_X(t\ones)$ has a zero in $(0,t_*)$, and $\tz_X<t_*\le\pi/(2n)$.

\emph{Comparison with $H$.}  Lower the couplings of all edges of $H$ outside
$X$ to $0$.  By Theorem~\ref{thm:cjn} this does not decrease the first zero,
and the resulting graph consists of $X$ and isolated vertices, whose first
zero in the common field is $\pi/2$.  By Lemma~\ref{lem:components},
$\tz_H\le\min(\tz_X,\pi/2)=\tz_X<\pi/(2n)$.

Finally, \eqref{eq:strong-uniform} says $1+e^{-2J_f}\le2^{1/(2n-1)}$ for every
edge, and $P_e$ is a product of $2n-1$ such factors.
\end{proof}

\begin{remark}[Size of the threshold]\label{rem:strong-threshold}
The threshold in \eqref{eq:strong-uniform} depends on $n$ and increases with
$n$.  With $x=\log2/(2n-1)$ we have $1/(e^x-1)=1/x-\frac12+O(x)$, so
\[
  \bigl(2^{1/(2n-1)}-1\bigr)^{-1}=\frac{2n-1}{\log2}-\frac12+O(1/n),
\]
and the coupling required by \eqref{eq:strong-uniform} is
$\frac12\log\bigl(2n/\log2\bigr)+O(1/n)$ as $n\to\infty$.  Since
$e^x-1\ge x$, the simpler condition $e^{2J_f}\ge(2n-1)/\log2$ for all $f$
implies \eqref{eq:strong-uniform}.  Theorem~\ref{thm:strong-common} does not
provide a range of couplings that is independent of the number of vertices,
and it concerns only the common field $\ones$.
\end{remark}

The next theorem applies to every field direction.  It requires only the
couplings of one spanning tree to be large; the couplings of the remaining
edges are arbitrary.

\begin{theorem}[Strong spanning tree, all directions]\label{thm:strong-directions}
Let $G$ be connected with $n\ge2$ vertices, let $\mathcal T$ be a spanning
tree of $G$ with $r=\abs{E\setminus\mathcal T}\ge1$, and suppose that
\begin{equation}\label{eq:strong-R}
  R:=2\Bigl(\prod_{f\in\mathcal T}\bigl(1+e^{-2J_f}\bigr)-1\Bigr)\le\sqrt{\tanh\bigl(1/(2r)\bigr)} .
\end{equation}
Then for all couplings $J_e\in(0,\infty)$ of the edges $e\notin\mathcal T$,
every direction $\lam$ on $G$ and every nontrivial finite cover
$\cov\colon H\to G$,
\[
  \tz_H(\cov^*\lam)<\tz_G(\lam).
\]
\end{theorem}

\begin{proof}
Write $\tau_r=\tanh(1/(2r))$, $\abs\lam=\sum_v\lambda_v>0$, and let
$\hat F_X,\hat V_{X,v}$ be as in \eqref{eq:strong-normalized} with the
direction $\lam$ (pulled back where necessary).  Since $r\ge1$,
$\tau_r\le\tanh\frac12<\frac12$, so $R<1/\sqrt2$.

\emph{Step 1: the base.}  By Lemma~\ref{lem:strong-nonconstant} with
$\mathcal T_X=\mathcal T$, every spanning subgraph $B$ of $G$ that contains
$\mathcal T$ satisfies $\sum_{\sigma\text{ nonconstant}}\hat w_B(\sigma)\le R$.
The two constant configurations have weight $1$ and
$\langle\lam,\pm\ones\rangle=\pm\abs\lam$.  Hence, for real $t$,
\begin{equation}\label{eq:strong-base-split}
  \abs{\hat F_B(t)-2\cos(\abs\lam t)}\le R,\qquad
  \abs{\hat V_{B,v}(t)-2\sin(\abs\lam t)}\le R\quad(v\in V);
\end{equation}
for the second, note that both constant configurations contribute
$\sin(\abs\lam t)$ to $\hat V_{B,v}(t)$.  Let $T=\tz_G(\lam)$.  If
$\abs\lam t<\pi/2$, then $\abs{t\langle\lam,\sigma\rangle}<\pi/2$ for every
$\sigma$, so all terms of $\hat F_G(t)$ are positive; hence
$\abs\lam T\ge\pi/2$.  At $t_1=\arccos(-R/2)/\abs\lam$,
\eqref{eq:strong-base-split} with $B=G$ gives $\hat F_G(t_1)\le-R+R=0$, so
$T\le t_1$.  Thus
\[
  \pi/2\le\abs\lam T\le\arccos(-R/2)<\pi .
\]
(The lower bound may be an equality: if $\lam$ is supported on one vertex $v$,
then $F_G(t\lam)=\cos(t\lambda_v)F_G(0)$ and $\abs\lam T=\pi/2$.)  The sine is
decreasing on $[\pi/2,\arccos(-R/2)]$, so
$\sin(\abs\lam T)\ge\sin(\arccos(-R/2))=\sqrt{1-R^2/4}$, and by
\eqref{eq:strong-base-split}, for every $B\supseteq\mathcal T$ and every $v$,
\begin{equation}\label{eq:strong-Vstar}
  \hat V_{B,v}(T)\ge\sqrt{4-R^2}-R=:V_*>\frac{\sqrt7-1}{\sqrt2}>1 ;
\end{equation}
here we used that $\sqrt{4-R^2}-R$ is decreasing in $R$ and $R<1/\sqrt2$.

\emph{Step 2: a subgraph of the cover.}  Label the sheets of $H$ along
$\mathcal T$, let $D\ne\varnothing$ be the set of edges $e\notin\mathcal T$
with $\tau_e\ne\mathrm{id}$, and let $B$ be the spanning subgraph of $G$ with
edge set $E\setminus D$.  All edges of $B$ have identity permutations, so the
preimage of $B$ in $H$ is a disjoint union of copies $B_1,\dots,B_m$ of $B$,
the copy $B_k$ consisting of the vertices of sheet $k$.  Let
$J_*=\max_{e\in D}J_e$, attained at $e\in D$, oriented from $u$ to $v$, and
choose $i$ with $j=\tau_e(i)\ne i$.  Let $X$ be the subgraph of $H$ formed by
$B_i$, $B_j$ and the lift $\tilde e$ of $e$ from $u_i\in B_i$ to $v_j\in B_j$.
As in the proof of Theorem~\ref{thm:strong-common}, lowering all other
couplings of $H$ to $0$ and using Theorem~\ref{thm:cjn} and
Lemma~\ref{lem:components} gives $\tz_H(\cov^*\lam)\le\tz_X(\cov^*\lam)$.
(The direction $\cov^*\lam$ is nonzero on $X$, since it restricts to $\lam$
on $B_i$.)

\emph{Step 3: the sign of $F_X$ at $T$.}  Writing
$e^{J_*\sigma_{u_i}\sigma_{v_j}}=\cosh J_*\,(1+\tanh J_*\,\sigma_{u_i}\sigma_{v_j})$
and summing separately over the spins of $B_i$ and $B_j$,
\begin{equation}\label{eq:strong-X}
  \frac{F_X(t\cov^*\lam)}{\cosh J_*\,e^{2\sum_{f\in E(B)}J_f}}
  =\hat F_B(t)^2+\tanh J_*\,\bigl(i\hat V_{B,u}(t)\bigr)\bigl(i\hat V_{B,v}(t)\bigr)
  =\hat F_B(t)^2-\tanh J_*\,\hat V_{B,u}(t)\hat V_{B,v}(t).
\end{equation}
We bound $\hat F_B(T)$.  For every $\sigma$,
$\hat w_G(\sigma)=\hat w_B(\sigma)\prod e^{-2J_e}$, the product running over
the edges $e\in D$ on which $\sigma$ disagrees; there are at most $r$ such
edges, each with $J_e\le J_*$.  So
$0\le\hat w_B(\sigma)-\hat w_G(\sigma)\le\hat w_B(\sigma)(1-e^{-2rJ_*})
\le\hat w_B(\sigma)\min(2rJ_*,1)$, and the difference vanishes for constant
$\sigma$.  Since $\hat F_G(T)=0$,
\[
  \abs{\hat F_B(T)}=\abs{\hat F_B(T)-\hat F_G(T)}
  \le\min(2rJ_*,1)\sum_{\sigma\text{ nonconstant}}\hat w_B(\sigma)
  \le R\min(2rJ_*,1).
\]
Next, $\min(2rJ_*,1)^2\le\tanh J_*/\tau_r$.  Indeed, if $J_*\ge1/(2r)$ the
left side is $1$ and $\tanh J_*\ge\tau_r$.  If $J_*<1/(2r)$, concavity of
$\tanh$ on $[0,\infty)$ gives $\tanh J_*\ge2rJ_*\tau_r$, so
$(2rJ_*)^2\le2rJ_*\tanh J_*/\tau_r\le\tanh J_*/\tau_r$.  Using $R^2\le\tau_r$
and \eqref{eq:strong-Vstar} in \eqref{eq:strong-X},
\[
  \hat F_B(T)^2-\tanh J_*\,\hat V_{B,u}(T)\hat V_{B,v}(T)
  \le\frac{R^2}{\tau_r}\tanh J_*-V_*^2\tanh J_*
  \le\tanh J_*\,(1-V_*^2)<0 .
\]
Hence $F_X(T\cov^*\lam)<0<F_X(0)$, so $\tz_X(\cov^*\lam)<T$, and
$\tz_H(\cov^*\lam)\le\tz_X(\cov^*\lam)<\tz_G(\lam)$.
\end{proof}

\begin{remark}\label{rem:strong-tree-bound}
If all tree couplings satisfy $J_f\ge L$, then
$R\le2\bigl((1+e^{-2L})^{n-1}-1\bigr)$, so \eqref{eq:strong-R} holds as soon as
\[
  L\ge-\frac12\log\Bigl[\bigl(1+\tfrac12\sqrt{\tanh(1/(2r))}\bigr)^{1/(n-1)}-1\Bigr].
\]
This threshold depends on $n$ and on the cycle rank $r$.  The condition puts
no restriction on the size or the ratios of the couplings outside
$\mathcal T$; but Theorem~\ref{thm:strong-directions} gives no ratio
$\tz_H/\tz_G$ bounded away from $1$ uniformly in the cover.
\end{remark}

\subsection{Weak couplings}\label{sec:strong-weak}

\paragraph{Edge angles.}
The following identity replaces the factor of an edge, together with
imaginary fields at its end points, by a function that is affine in each of
the two spins.

\begin{lemma}[Edge identity]\label{lem:strong-edge-identity}
Let $J\in(0,\infty)$, $\tau=\tanh J$, and let $\phi,\phi'\in(0,\pi/2)$ satisfy
$\tan\phi\tan\phi'=\tau$.  Then for $\sigma,\sigma'\in\{\pm1\}$
\[
  e^{J\sigma\sigma'}e^{i(\phi\sigma+\phi'\sigma')}
  =k\,\bigl(1+i\gamma\sigma+i\gamma'\sigma'\bigr),
\]
where
\[
  k=(1-\tau^2)\cosh J\cos\phi\cos\phi'>0,\qquad
  \gamma=\frac{\tan\phi+\tau\tan\phi'}{1-\tau^2}>0,\qquad
  \gamma'=\frac{\tan\phi'+\tau\tan\phi}{1-\tau^2}>0 .
\]
The symmetric choice is $\phi=\phi'=\arctan\sqrt{\tanh J}=\frac12\arccos(e^{-2J})$.
\end{lemma}

\begin{proof}
Put $a=\tan\phi$, $b=\tan\phi'$.  For $\sigma=\pm1$ we have
$e^{J\sigma\sigma'}=\cosh J\,(1+\tau\sigma\sigma')$ and
$e^{i\phi\sigma}=\cos\phi\,(1+ia\sigma)$.  Using $\sigma^2=\sigma'^2=1$,
\[
  (1+\tau\sigma\sigma')(1+ia\sigma)(1+ib\sigma')
  =(1-ab\tau)+i(a+\tau b)\sigma+i(b+\tau a)\sigma'+(\tau-ab)\sigma\sigma' .
\]
Since $ab=\tau$, the last term vanishes and the constant term is $1-\tau^2>0$.
For the symmetric choice, $\tan^2\phi=\tau$ gives
$\cos2\phi=(1-\tau)/(1+\tau)=e^{-2J}$.
\end{proof}

\paragraph{Block expansion.}
Let $X$ be a graph with couplings $J_f\ge0$ and let $S\subseteq E(X)$ be a set
of edges with $J_e>0$ for $e\in S$.  Let $X_0$ be the spanning subgraph with
edge set $E(X)\setminus S$, and let
\[
  \stgI=\{(e,v):\ e\in S,\ v\text{ an end point of }e\}
\]
be the set of \emph{incidences}; each $e\in S$ has two of them, and parallel
edges have different incidences.  For $p=(e,v)$ write $e(p)=e$, $v(p)=v$, and
$\bar p$ for the other incidence of $e$.  A \emph{block} is a nonempty set
$B\subseteq\stgI$ whose incidences belong to pairwise distinct edges and whose
vertices $v(p)$, $p\in B$, all lie in one connected component $C_B$ of $X_0$.
Vertices may repeat within a block.  We write
$\stge(B)=\{e(p):p\in B\}$, so $\abs{\stge(B)}=\abs B$.  Given
$\stgbeta\in\Kreg_{X_0}$ we put
\begin{equation}\label{eq:strong-kappa}
  \kappa(B)=\kappa(B;\stgbeta)
  =-\Bigl(\prod_{p\in B}\partial_{y_{v(p)}}\Bigr)\log F_{C_B}(\by)\Big|_{\by=\stgbeta|_{C_B}} .
\end{equation}
This is well defined: $\stgbeta|_{C}\in\Kreg_C$ for every component $C$ by
Lemma~\ref{lem:components}, so $F_C(\stgbeta|_C)>0$.

\begin{lemma}[Block expansion]\label{lem:strong-blocks}
In this setting let $\phi_p\in(0,\pi/2)$, $p\in\stgI$, satisfy
$\tan\phi_p\tan\phi_{\bar p}=\tanh J_{e(p)}$, let $\stgbeta\in\Kreg_{X_0}$, and
put $y_v=\beta_v+\sum_{p\in\stgI:\,v(p)=v}\phi_p$.  Let $k_e$ and
$\gamma_p=\gamma_{(e,v)}$ be the constants of
Lemma~\ref{lem:strong-edge-identity} for the edge $e$ with the angles
$\phi_{(e,u)},\phi_{(e,v)}$ at its end points, and let
$\omega_B=\kappa(B)\prod_{p\in B}\gamma_p$.  For $U\subseteq S$ put
\begin{equation}\label{eq:strong-Phi}
  \Phi_U(z)=\sum_{\stgP}\ \prod_{B\in\stgP}(-\omega_B)\;
  z^{\abs U-\sum_{B\in\stgP}\abs B},
\end{equation}
where $\stgP$ runs over the finite families of blocks (including the empty
family) whose edge sets $\stge(B)$ are pairwise disjoint and contained in $U$.
Then
\begin{equation}\label{eq:strong-expansion}
  F_X(\by)=\prod_{e\in S}k_e\ \prod_{C}F_C(\stgbeta|_C)\ \Phi_S(1),
\end{equation}
the second product running over the components of $X_0$.  Moreover
$\kappa(B)\ge0$ for every block, and $\kappa(B)>0$ for every block with
$\abs B=2$ if all couplings of $X_0$ are positive.
\end{lemma}

\begin{proof}
For $e\in S$ with end points $u,v$, Lemma~\ref{lem:strong-edge-identity} gives
$e^{J_e\sigma_u\sigma_v}e^{i(\phi_{(e,u)}\sigma_u+\phi_{(e,v)}\sigma_v)}
=k_e(1+i\gamma_{(e,u)}\sigma_u+i\gamma_{(e,v)}\sigma_v)$.  Since
$\langle\by,\sigma\rangle=\langle\stgbeta,\sigma\rangle
+\sum_{e\in S}(\phi_{(e,u)}\sigma_u+\phi_{(e,v)}\sigma_v)$,
\[
  F_X(\by)=\prod_{e\in S}k_e\sum_\sigma w_{X_0}(\sigma)e^{i\langle\stgbeta,\sigma\rangle}
  \prod_{e\in S}\bigl(1+i\gamma_{(e,u)}\sigma_u+i\gamma_{(e,v)}\sigma_v\bigr).
\]
Expanding the product amounts to choosing, for every $e\in S$, either the
term $1$ or one of its two incidences.  For a set $Q\subseteq\stgI$ containing
at most one incidence of every edge, the corresponding term is
$\prod_{p\in Q}\gamma_p\cdot\sum_\sigma w_{X_0}(\sigma)e^{i\langle\stgbeta,\sigma\rangle}
\prod_{p\in Q}(i\sigma_{v(p)})$, and the sum over $\sigma$ factorizes over the
components $C$ of $X_0$, with $Q_C=\{p\in Q:v(p)\in C\}$.

Fix $C$ and $Q_C$, and for real variables $\eta=(\eta_p)_{p\in Q_C}$ near $0$
let $\psi(\eta)=\log F_C\bigl(\stgbeta|_C+\sum_{p\in Q_C}\eta_p\mathbf e_{v(p)}\bigr)$,
where $\mathbf e_v$ is the unit vector at $v$; this is defined since
$F_C(\stgbeta|_C)>0$.  Differentiating under the finite sum,
$\bigl(\prod_{p\in Q_C}\partial_{\eta_p}\bigr)e^{\psi}\big|_{\eta=0}
=\sum_\sigma w_C(\sigma)e^{i\langle\stgbeta,\sigma\rangle}\prod_{p\in Q_C}(i\sigma_{v(p)})$,
and for $B\subseteq Q_C$ the chain rule gives
$\bigl(\prod_{p\in B}\partial_{\eta_p}\bigr)\psi\big|_{\eta=0}=-\kappa(B)$.  The
moment--cumulant formula
$\partial^{Q}e^{\psi}=e^{\psi}\sum_{\pi}\prod_{B\in\pi}\partial^B\psi$, where
$\pi$ runs over the set partitions of $Q$ and $\partial^B=\prod_{p\in B}\partial_{\eta_p}$
(it follows by induction on $\abs Q$ from the Leibniz rule), therefore gives
\[
  \sum_\sigma w_C(\sigma)e^{i\langle\stgbeta,\sigma\rangle}\prod_{p\in Q_C}(i\sigma_{v(p)})
  =F_C(\stgbeta|_C)\sum_{\pi}\prod_{B\in\pi}\bigl(-\kappa(B)\bigr),
\]
the sum over the partitions $\pi$ of $Q_C$.  Each part of such a partition is a
block.  Multiplying over $C$ and including the factors $\gamma_p$, the term
of $Q$ becomes $\prod_CF_C(\stgbeta|_C)$ times the sum of
$\prod_{B}(-\omega_B)$ over the partitions of $Q$ into blocks.  The pairs
($Q$, partition of $Q$ into blocks) correspond bijectively to the families
$\stgP$ in \eqref{eq:strong-Phi} with $U=S$, via $Q=\bigcup\stgP$; this proves
\eqref{eq:strong-expansion}.

By Lemma~\ref{lem:mag-signs}\,(ii), applied to $C_B$ at the point
$\stgbeta|_{C_B}\in\Kreg_{C_B}$, all derivatives of positive order of
$-\log F_{C_B}$ are nonnegative there, so $\kappa(B)\ge0$.  If $B=\{p,p'\}$,
then $\kappa(B)=-\partial_{y_{v(p)}}\partial_{y_{v(p')}}\log F_{C_B}$ at
$\stgbeta|_{C_B}$, the covariance $C_{C_B;v(p),v(p')}$ of
Section~\ref{sec:setup}.  By Lemma~\ref{lem:mag-signs}\,(iii) it is at
least the zero-field two-point function
$\avg{\sigma_{v(p)}\sigma_{v(p')}}_{C_B,0}$, which equals $1$ if
$v(p)=v(p')$ and is otherwise at least the product of $\tanh J_f$ along a path
in $C_B$ joining $v(p)$ to $v(p')$; this is positive when the couplings of
$X_0$ are positive.
\end{proof}

\paragraph{Nonnegative matrices.}
For a square matrix $N$ with nonnegative entries let $\rho(N)$ be its
spectral radius.  $N$ is \emph{irreducible} if the directed graph with an
arrow $a\to b$ whenever $N_{ab}>0$ is strongly connected ($1\times1$ matrices
are irreducible).  We use the following classical facts.
\begin{enumerate}[label=\textup{(N\arabic*)}]
\item\label{it:strong-N1} If $0\le N'\le N$ entrywise, then
$\rho(N')\le\rho(N)$; the spectral radius of a principal submatrix of $N$ is at
most $\rho(N)$.
\item\label{it:strong-N2} For real $z>\rho(N)$,
$(z-N)^{-1}=\sum_{j\ge0}N^jz^{-j-1}$; in particular $(z-N)^{-1}$ has
nonnegative entries and its diagonal entries are at least $1/z$.
\item\label{it:strong-N3} $\rho(N)$ depends continuously on the entries of $N$.
\item\label{it:strong-N4} (Perron--Frobenius.)  If $N$ is irreducible, then
$\rho(N)$ is an eigenvalue of $N$ with an eigenvector whose entries are all
positive, and $\rho(N')<\rho(N)$ whenever $0\le N'\le N$ and $N'\ne N$.
\end{enumerate}
In \ref{it:strong-N1} the second statement follows from the first, applied to
the principal submatrix extended by zeros.

\paragraph{Trees of cycles.}
We now describe the polynomials \eqref{eq:strong-Phi} abstractly.  A
\emph{block system} consists of a finite totally ordered set $S$, a finite set
$\stgB$ of \emph{blocks}, each $B\in\stgB$ with a nonempty \emph{support}
$\stge(B)\subseteq S$ (several blocks may have the same support), and weights
$\omega_B\ge0$.  We write $\abs B=\abs{\stge(B)}$.  For $U\subseteq S$,
$\Phi_U(z)$ is defined by \eqref{eq:strong-Phi}, where now $\stgP$ runs over
the subfamilies of $\stgB$ whose supports are pairwise disjoint and contained
in $U$; thus $\Phi_\varnothing=1$.  For $e\in S$ put
$d_e=\sum_{B\in\stgB:\ \stge(B)=\{e\}}\omega_B$.

For $U\subseteq S$ and $e\in U$ we define a finite weighted directed graph
$\Gamma_{U,e}$, whose nodes carry labels in $S$, by recursion on $\abs U$.
It has a \emph{root} with label $e$.  For every $B\in\stgB$ with $\abs B=k\ge2$
and $e\in\stge(B)\subseteq U$, write $\stge(B)\setminus\{e\}=\{b_1<\dots<b_{k-1}\}$
and $U_j=U\setminus\{e,b_1,\dots,b_{j-1}\}$ for $1\le j\le k-1$; take new
disjoint copies of $\Gamma_{U_j,b_j}$, $1\le j\le k-1$, with roots
$r_1,\dots,r_{k-1}$, and add the directed cycle
$\mathrm{root}\to r_1\to\dots\to r_{k-1}\to\mathrm{root}$, each of whose $k$
arrows has weight $\omega_B^{1/k}$.  We say that this cycle is \emph{attached}
at the root and that $r_1,\dots,r_{k-1}$ are its \emph{new nodes}.  Let
$N_{U,e}$ be the matrix indexed by the nodes, with $(N_{U,e})_{ab}$ the
weight of the arrow $a\to b$ (there is at most one), and with diagonal entry
$d_\ell$ at a node of label $\ell$.  Every arrow lies on exactly one cycle and
is incident with a new node of that cycle.  If $\omega_B>0$ for all blocks with
$\abs B\ge2$, then $N_{U,e}$ is irreducible, by induction on $\abs U$: every
cycle joins the root to the roots of the strongly connected subgraphs
attached to it.

\begin{lemma}[Trees of cycles]\label{lem:strong-cycle-tree}
For a block system:
\begin{enumerate}[label=\textup{(\alph*)}]
\item If $U'\subseteq U\subseteq S$ and $f\in U'$, then $\Gamma_{U',f}$ is
isomorphic, with labels and weights, to the subgraph of $\Gamma_{U,f}$
induced on a set of nodes that contains the root; hence $N_{U',f}$ is a
principal submatrix of $N_{U,f}$ and $\rho(N_{U',f})\le\rho(N_{U,f})$.
\item Let $U\ne\varnothing$ and $\rho_U=\max_{f\in U}\rho(N_{U,f})$.  For every
real $z>\rho_U$ we have $\Phi_U(z)>0$, and for every $e\in U$
\[
  \bigl[(z-N_{U,e})^{-1}\bigr]_{\mathrm{root},\mathrm{root}}
  =\frac{\Phi_{U\setminus\{e\}}(z)}{\Phi_U(z)} .
\]
\item If $N_{U,e}$ is irreducible, then $\Phi_U\bigl(\rho(N_{U,e})\bigr)=0$.
\end{enumerate}
In particular, if $\omega_B>0$ for all blocks with $\abs B\ge2$, then $\rho_U$
is the largest real zero of $\Phi_U$.
\end{lemma}

\begin{proof}
\emph{Deletion identity.}  Let $e\in U$.  The families $\stgP$ in
$\Phi_U$ in which no support contains $e$ are the families of $\Phi_{U\setminus\{e\}}$,
with one more factor $z$.  Every other family contains exactly one block $B$
with $e\in\stge(B)$, and the remaining blocks form a family of
$\Phi_{U\setminus\stge(B)}$.  Hence
\begin{equation}\label{eq:strong-deletion}
  \Phi_U(z)=(z-d_e)\,\Phi_{U\setminus\{e\}}(z)
  -\sum_{B\in\stgB:\ \abs B\ge2,\ e\in\stge(B)\subseteq U}\omega_B\,\Phi_{U\setminus\stge(B)}(z).
\end{equation}

(a) Induction on $\abs{U'}$.  Map the root to the root.  Every block $B$ with
$\abs B\ge2$ and $f\in\stge(B)\subseteq U'$ also satisfies
$\stge(B)\subseteq U$, with the same ordered list $b_1<\dots<b_{k-1}$, and the
residual sets satisfy $U'_j\subseteq U_j$.  By induction, each attached copy
of $\Gamma_{U'_j,b_j}$ maps into the corresponding copy of
$\Gamma_{U_j,b_j}$; together with the cycle of $B$ this defines an injective
map that preserves labels, arrows and weights.  The image is an induced
subgraph: an arrow of $\Gamma_{U,f}$ between two image nodes lies on a cycle
one of whose new nodes is in the image, and a new node in the image is a new
node of the image of a cycle of $\Gamma_{U',f}$; so the arrow lies on that
image cycle.  The diagonal entries depend only on the labels.  The last
assertion is \ref{it:strong-N1}.

(b) Induction on $\abs U$.  If $U=\{e\}$, then $N_{U,e}=(d_e)$,
$\Phi_U(z)=z-d_e$ and $\Phi_\varnothing=1$, and both claims are clear.  Let
$\abs U\ge2$, $e\in U$, $z>\rho_U$, and write $N=N_{U,e}$, $\mathrm r$ for the root.
For every $V'\subsetneq U$ and $f\in V'$, (a) gives
$\rho(N_{V',f})\le\rho(N_{U,f})\le\rho_U$, so $\rho_{V'}\le\rho_U<z$ and the
induction hypothesis applies to all nonempty proper subsets of $U$.  In
particular $\Phi_{U\setminus\{e\}}(z)>0$.

Since $z>\rho_U\ge\rho(N)$, the matrix $z-N$ is invertible and, by
\ref{it:strong-N2}, $g:=[(z-N)^{-1}]_{\mathrm r\mathrm r}\ge1/z>0$.  Let $N'$ be
the principal submatrix of $N$ on the nodes other than $\mathrm r$; by
\ref{it:strong-N1} $\rho(N')<z$.  By the Schur complement formula,
\[
  \frac1g=z-d_e-\sum_{a,b\ne\mathrm r}N_{\mathrm r a}\bigl[(z-N')^{-1}\bigr]_{ab}N_{b\mathrm r}.
\]
Removing the root separates the cycles attached at it, so $N'$ is block
diagonal with one block $N'_B$ for each such cycle.  The nodes of $N'_B$ are
those of the copies of $\Gamma_{U_j,b_j}$, $1\le j\le k-1$, and the only
arrows between different copies are $r_j\to r_{j+1}$.  Ordering the copies
by $j$, $z-N'_B$ is block upper bidiagonal, with diagonal blocks
$z-N_{U_j,b_j}$ and with the single off-diagonal entries $-\omega_B^{1/k}$ at
$(r_j,r_{j+1})$.  Hence the $(r_1,r_{k-1})$ entry of its inverse is
$g_1\,\omega_B^{1/k}\,g_2\cdots\omega_B^{1/k}g_{k-1}$, with
$g_j=[(z-N_{U_j,b_j})^{-1}]_{r_jr_j}$.  The only arrows at the root that lie on
the cycle of $B$ are $\mathrm r\to r_1$ and $r_{k-1}\to\mathrm r$, of weight
$\omega_B^{1/k}$ each, so the cycle of $B$ contributes
$\omega_B\prod_{j=1}^{k-1}g_j$ to the sum.  By the induction hypothesis
$g_j=\Phi_{U_j\setminus\{b_j\}}(z)/\Phi_{U_j}(z)$.  Since
$U_{j+1}=U_j\setminus\{b_j\}$, $U_1=U\setminus\{e\}$ and
$U_{k-1}\setminus\{b_{k-1}\}=U\setminus\stge(B)$, the product telescopes to
$\Phi_{U\setminus\stge(B)}(z)/\Phi_{U\setminus\{e\}}(z)$.  By
\eqref{eq:strong-deletion},
\[
  \frac1g=z-d_e-\sum_B\omega_B\frac{\Phi_{U\setminus\stge(B)}(z)}{\Phi_{U\setminus\{e\}}(z)}
  =\frac{\Phi_U(z)}{\Phi_{U\setminus\{e\}}(z)} .
\]
Thus $g=\Phi_{U\setminus\{e\}}(z)/\Phi_U(z)$, and
$\Phi_U(z)=\Phi_{U\setminus\{e\}}(z)/g>0$.

(c) Let $\rho=\rho(N)$ with $N=N_{U,e}$ irreducible, and let $x$ be an
eigenvector with positive entries (\ref{it:strong-N4}).  For $z>\rho$ put
$R(z)=(z-N)^{-1}$, so $R(z)x=x/(z-\rho)$.  For $k\ge0$, \ref{it:strong-N2}
gives $R(z)N^k=z^k\sum_{i\ge k}N^iz^{-i-1}\le z^kR(z)$ entrywise.  By
irreducibility, for every node $b$ there is $k_b\ge0$ with
$c_b=(N^{k_b})_{b\mathrm r}>0$, and then
$R_{\mathrm r\mathrm r}(z)\ge z^{-k_b}(R(z)N^{k_b})_{\mathrm r\mathrm r}\ge z^{-k_b}c_bR_{\mathrm rb}(z)$.
Averaging over the $\abs\Gamma$ nodes $b$, for $\rho<z\le\rho+1$,
\[
  R_{\mathrm r\mathrm r}(z)\ge c_0\sum_bR_{\mathrm rb}(z)x_b
  =\frac{c_0x_{\mathrm r}}{z-\rho},\qquad
  c_0=\frac1{\abs\Gamma}\min_b\frac{(\rho+1)^{-k_b}c_b}{x_b}>0 .
\]
The function $R_{\mathrm r\mathrm r}$ is rational in $z$, and by (b) the
identity $\Phi_U(z)R_{\mathrm r\mathrm r}(z)=\Phi_{U\setminus\{e\}}(z)$ holds for
$z>\rho_U$, hence for all $z>\rho$.  Letting $z\downarrow\rho$, the polynomial
$\Phi_{U\setminus\{e\}}$ stays bounded while $R_{\mathrm r\mathrm r}\to\infty$,
so $\Phi_U(\rho)=0$.

The final statement follows from (b) and (c), applied to an $e$ with
$\rho(N_{U,e})=\rho_U$.
\end{proof}

\paragraph{Lifting to covers.}
Let $\cov\colon H\to G$ be a cover of the connected graph $G$ and $G_0$ a
spanning subgraph of $G$.  We say that the cover is \emph{trivial over $G_0$}
if for every connected component $C$ of $G_0$ the subgraph $\cov^{-1}(C)$ of
$H$ (the vertices over $C$ and the lifts of the edges of $C$) is a disjoint
union of subgraphs, the \emph{copies} of $C$, each of which $\cov$ maps
isomorphically onto $C$.  Then the components of $\cov^{-1}(G_0)$ are exactly
the copies.  If $G_0$ is a forest, every cover is trivial over $G_0$: for a
component $C$, the restriction $\cov^{-1}(C)\to C$ is a cover of the tree $C$,
and covers of trees are trivial (Section~\ref{sec:setup-covers}).  If a cover
is trivial over $G_0$, so is each of its connected components $H'$, since
$\cov^{-1}(C)\cap H'$ is a union of copies.

We now fix the data of the main theorem below.  Let $\lam$ be a direction,
$\by=\tz_G(\lam)\lam$, $\varnothing\ne S\subseteq E$, $G_0=(V,E\setminus S)$,
$\stgI$ the incidences of $S$, and let $\phi_p\in(0,\pi/2)$, $p\in\stgI$,
satisfy
\begin{equation}\label{eq:strong-angles}
  \tan\phi_p\tan\phi_{\bar p}=\tanh J_{e(p)}\quad(p\in\stgI),\qquad
  \sum_{p\in\stgI:\ v(p)=v}\phi_p\le y_v\quad(v\in V).
\end{equation}
Put $\beta_v=y_v-\sum_{p:\,v(p)=v}\phi_p\ge0$.  Then $\stgbeta\in\Kreg_{G_0}$:
this is clear if $\stgbeta=0$; otherwise $\stgbeta\le\by$, and
$\stgbeta\ne\by$ because $S\ne\varnothing$ and the angles are positive, so
Lemma~\ref{lem:direction}\,(ii) gives $\tz_G(\stgbeta)>\tz_G(\by)=1$, and
deleting the edges of $S$ does not decrease the first zero
(Theorem~\ref{thm:cjn}), so $\tz_{G_0}(\stgbeta)>1$.  Since $\Kreg_{G_0}$ is
closed under decreasing coordinates (Lemma~\ref{lem:direction}\,(i)),
$\theta\stgbeta\in\Kreg_{G_0}$ for $0\le\theta\le1$.

For $s\in[0,1]$ and $p\in\stgI$ let
\begin{equation}\label{eq:strong-homotopy}
  \phi_p(s)=\arctan\bigl(s\tan\phi_p\bigr),\qquad
  J_e(s)=\artanh\bigl(s^2\tanh J_e\bigr)\quad(e\in S),
\end{equation}
so that $\tan\phi_p(s)\tan\phi_{\bar p}(s)=\tanh J_{e(p)}(s)$, and let
$\gamma_p(s)=\bigl(s\tan\phi_p+s^3\tanh J_e\tan\phi_{\bar p}\bigr)/\bigl(1-s^4\tanh^2J_e\bigr)$,
$e=e(p)$, be the constant of Lemma~\ref{lem:strong-edge-identity} for these
angles.  It is continuous and increasing in $s$, with $\gamma_p(0)=0$.

The base block system has ground set $S$ (with a fixed total order) and the
set $\stgB_G$ of blocks $B$ (with respect to $G_0$) such that
$\kappa(B;\stgbeta)>0$, with weights
\[
  \omega_B(\theta,s)=\kappa(B;\theta\stgbeta)\prod_{p\in B}\gamma_p(s),
  \qquad\theta\in(0,1],\ s\in[0,1] .
\]
Blocks with $\kappa(B;\stgbeta)=0$ are omitted: for them
$\kappa(B;\theta\stgbeta)=0$ for all $\theta\le1$, since
$\kappa(B;\cdot)$ is nondecreasing on $\Kreg_{C_B}$
(Lemma~\ref{lem:mag-signs}\,(ii)).  For $B\in\stgB_G$ the function
$\theta\mapsto\kappa(B;\theta\stgbeta)$ is continuous on $[0,1]$ and positive on
$(0,1]$: by Lemma~\ref{lem:mag-signs}\,(i) the Taylor series of
$-\log F_{C_B}$ at $0$, with nonnegative coefficients, converges absolutely on a
polydisc containing $\stgbeta|_{C_B}$, so $\kappa(B;\theta\stgbeta)=\sum_{k\ge0}b_k\theta^k$
with $b_k\ge0$ and $\sum_kb_k=\kappa(B;\stgbeta)>0$.  Consequently
$\omega_B(\theta,s)>0$ for $\theta,s\in(0,1]$.  We write $\Phi^G_U$,
$\Gamma^G_{U,e}$ and $N^G_{U,e}(\theta,s)$ for the objects of this block system.
By Lemma~\ref{lem:strong-blocks}, applied for $s\in(0,1]$ to $G$ with the angles
$\phi_p(s)$, the couplings $J_e(s)$ on $S$ and the residual field
$\theta\stgbeta$,
\begin{equation}\label{eq:strong-base-expansion}
  F_G\bigl(\bJ(s);\,\theta\stgbeta+\textstyle\sum_p\phi_p(s)\mathbf e_{v(p)}\bigr)
  =\prod_{e\in S}k_e(s)\prod_CF_C(\theta\stgbeta|_C)\,\Phi^G_S(1;\theta,s),
\end{equation}
with $k_e(s)>0$, where $\bJ(s)$ agrees with $\bJ$ off $S$ and $\mathbf e_v$
denotes the unit vector at $v$.

Let $\cov\colon H\to G$ be a connected cover that is trivial over $G_0$.  Put
$\tilde S=\cov^{-1}(S)$, $H_0=\cov^{-1}(G_0)$, whose components are the copies
$\tilde C$ of the components $C$ of $G_0$, and pull back the angles, the
residual field and the functions $\gamma_p(s)$.  Since a copy $\tilde C$ is
isomorphic to $C$ by $\cov$, with the same couplings and fields, the
cumulant \eqref{eq:strong-kappa} of a block $\tilde B$ of $H$ equals the value
of the right side of \eqref{eq:strong-kappa} for $C=\cov(\tilde C)$ and the
list of vertices $\cov(v(\tilde p))$, $\tilde p\in\tilde B$; this list need not
come from a block of $G$, because two incidences of $\tilde B$ may lie over the
same edge.  We order $\tilde S$ so that $\tilde e<\tilde f$ whenever
$\cov(\tilde e)<\cov(\tilde f)$, and define the cover block system $\stgB_H$,
$\Phi^H_U$, $\Gamma^H_{U,\tilde e}$, $N^H_{U,\tilde e}(\theta,s)$ in the same way;
\eqref{eq:strong-base-expansion} holds for $H$ with the pulled-back data.

\begin{lemma}[Lifting the tree]\label{lem:strong-lift}
Let $\cov\colon H\to G$ be a connected cover with at least two sheets that is
trivial over $G_0$, let $e\in S$ and let $\tilde e$ be a lift of $e$.
\begin{enumerate}[label=\textup{(\roman*)}]
\item There is an injective map $\iota$ from the nodes of $\Gamma^G_{S,e}$ to
the nodes of $\Gamma^H_{\tilde S,\tilde e}$, independent of $(\theta,s)$, such
that $N^G_{S,e}(\theta,s)$ is the principal submatrix of
$N^H_{\tilde S,\tilde e}(\theta,s)$ on the image of $\iota$, for all
$\theta\in(0,1]$ and $s\in[0,1]$.
\item There are a node $\nu$ of $\Gamma^G_{S,e}$ with label $f$, incidences
$p\ne p'$ of $G$ with $e(p)=f$ and with $v(p),v(p')$ in the same component $C$
of $G_0$, and a node $\xi$ of $\Gamma^H_{\tilde S,\tilde e}$ outside the image of
$\iota$, such that $\Gamma^H_{\tilde S,\tilde e}$ has the arrows
$\iota(\nu)\to\xi\to\iota(\nu)$, both of weight
\[
  \Bigl(\kappa_C\bigl(v(p),v(p');\theta\stgbeta\bigr)\gamma_p(s)\gamma_{p'}(s)\Bigr)^{1/2},
\]
where $\kappa_C(v,v';\by)=-\partial_{y_v}\partial_{y_{v'}}\log F_C(\by)$.
\end{enumerate}
\end{lemma}

\begin{proof}
(i) \emph{Lifting a block.}  Let $f\in S$, let $\tilde f$ be a lift of $f$,
and let $B$ be a block of $G$ with $f\in\stge(B)$.  Let $(f,x)$ be the
incidence of $B$ at $f$, let $\tilde x$ be the end point of $\tilde f$ over $x$,
and let $\tilde C$ be the copy of $C_B$ containing $\tilde x$.  For
$p=(g,w)\in B$ let $\tilde w$ be the unique vertex of $\tilde C$ over $w$ and
$\tilde g$ the edge at $\tilde w$ that corresponds to $g$ under the bijection
between the edges at $\tilde w$ and those at $w$; put $\tilde p=(\tilde g,\tilde w)$.
For $p=(f,x)$ this gives $(\tilde f,\tilde x)$.  The edges $\tilde g$ are
distinct because their images are, so $\tilde B=\{\tilde p:p\in B\}$ is a block
of $H$ with $\cov(\tilde B)=B$.  By the remark before the lemma,
$\kappa(\tilde B;\theta\stgbeta)=\kappa(B;\theta\stgbeta)$, and the factors
$\gamma$ are pulled back, so $\tilde B\in\stgB_H$ and
$\omega_{\tilde B}=\omega_B$.  Distinct blocks $B$ at $f$ have distinct lifts
$\tilde B$ at $\tilde f$, and since $\cov$ is order preserving on edges of
different types, the ordered list of $\stge(\tilde B)\setminus\{\tilde f\}$
consists of the lifts of the ordered list of $\stge(B)\setminus\{f\}$.

\emph{The map.}  We show by induction on $\abs U$: if $U\subseteq S$, $f\in U$,
$\tilde U\subseteq\tilde S$ with $\cov^{-1}(U)\subseteq\tilde U$, and
$\tilde f\in\tilde U$ is a lift of $f$, then $\Gamma^G_{U,f}$ maps injectively
into $\Gamma^H_{\tilde U,\tilde f}$, preserving weights and the labels up to
$\cov$, onto an induced subgraph.  Map the root to the root.  For a block
$B$ at the root of $\Gamma^G_{U,f}$, the lift $\tilde B$ has
$\stge(\tilde B)\subseteq\cov^{-1}(U)\subseteq\tilde U$, so it is a block at the
root of $\Gamma^H_{\tilde U,\tilde f}$.  If $b_1<\dots<b_{k-1}$ and
$\tilde b_1<\dots<\tilde b_{k-1}$ are the corresponding lists, then
$\tilde U_j=\tilde U\setminus\{\tilde f,\tilde b_1,\dots,\tilde b_{j-1}\}\supseteq
\cov^{-1}(U_j)$, because only lifts of $f,b_1,\dots,b_{j-1}$ were removed.  By
induction each copy of $\Gamma^G_{U_j,b_j}$ maps into the corresponding copy
of $\Gamma^H_{\tilde U_j,\tilde b_j}$, and the cycle of $B$ maps to the cycle of
$\tilde B$ with the same weights.  The diagonal entry of a node labelled
$\tilde\ell$ is the sum of $\omega$ over the one-element blocks
$\{(\tilde\ell,\tilde x)\}$, one for each end point of $\tilde\ell$, and these
weights equal those of $\{(\ell,\cov(\tilde x))\}$ with $\ell=\cov(\tilde\ell)$;
so the diagonal entries agree.  The image is an induced subgraph by the
argument in the proof of Lemma~\ref{lem:strong-cycle-tree}\,(a): a new node
in the image belongs to the image of a cycle.  Taking $U=S$,
$\tilde U=\tilde S$ and $\tilde f=\tilde e$ proves (i).

(ii) Contract each copy of each component of $G_0$ in $H$ to a point.  The
result is a connected graph (as $H$ is connected) whose edges are the edges of
$\tilde S$.  Call two distinct edges of $\tilde S$ \emph{adjacent} if they have
end points in a common copy; this is adjacency in the line graph of the
contracted graph, which is connected.  As $H$ has at least two sheets, $e$ has
a lift $\tilde e'\ne\tilde e$.  Choose a shortest sequence
$\tilde e=\tilde e_0,\tilde e_1,\dots,\tilde e_\ell=\tilde e'$ of consecutively
adjacent edges; its members are distinct.  Put $e_i=\cov(\tilde e_i)$ and let
$k\le\ell$ be the least index with $e_k\in\{e_0,\dots,e_{k-1}\}$; it exists
since $e_\ell=e_0$.  For $i<k$ let $\tilde x_i$ and $\tilde x_{i+1}'$ be end
points of $\tilde e_i$ and $\tilde e_{i+1}$ in a common copy $\tilde C_i$, and
put $p_i=(e_i,\cov(\tilde x_i))$, $p'_{i+1}=(e_{i+1},\cov(\tilde x'_{i+1}))$.

For $i<k-1$ the edges $e_i\ne e_{i+1}$ are distinct, so
$B_i=\{p_i,p'_{i+1}\}$ is a block of $G$ with $\abs{B_i}=2$; it lies in
$\stgB_G$ by the last statement of Lemma~\ref{lem:strong-blocks}.  Let
$\nu_0$ be the root of $\Gamma^G_{S,e}$, and for $i<k-1$ let $\nu_{i+1}$ be the
root of the copy of $\Gamma^G_{U_i\setminus\{e_i\},e_{i+1}}$ attached at $\nu_i$
through $B_i$, where $U_0=S$ and $U_{i+1}=U_i\setminus\{e_i\}$; this is possible
because $e_{i+1}\notin\{e_0,\dots,e_i\}$, so $\stge(B_i)\subseteq U_i$.  By
construction of $\iota$, the lift of $B_i$ at $\tilde e_i$ is computed in the copy
$\tilde C_i$ containing $\tilde x_i$, and the edge over $e_{i+1}$ at the vertex
$\tilde x'_{i+1}$ of $\tilde C_i$ is $\tilde e_{i+1}$; hence the lift is
$\{(\tilde e_i,\tilde x_i),(\tilde e_{i+1},\tilde x'_{i+1})\}$, and by
induction $\iota(\nu_i)$ has label $\tilde e_i$ and residual set
$\tilde S\setminus\{\tilde e_0,\dots,\tilde e_{i-1}\}$.

Now consider $\nu=\nu_{k-1}$, with label $f=e_{k-1}$, and
$\tilde B=\{(\tilde e_{k-1},\tilde x_{k-1}),(\tilde e_k,\tilde x'_k)\}$.  The
edges $\tilde e_{k-1}\ne\tilde e_k$ are distinct and have end points in the
copy $\tilde C_{k-1}$, so $\tilde B$ is a block of $H$; it lies in $\stgB_H$
because its cumulant is a two-point cumulant of a connected graph with
positive couplings.  As $\tilde e_k\notin\{\tilde e_0,\dots,\tilde e_{k-1}\}$,
its support lies in the residual set of $\iota(\nu)$, so its cycle, of length
$2$, is attached at $\iota(\nu)$; let $\xi$ be its new node.  The cycle is not
the image of a cycle at $\nu$: every edge other than $e_{k-1}$ of a block of $G$
at $\nu$ lies in $U_{k-1}\setminus\{e_{k-1}\}$, which contains none of
$e_0,\dots,e_{k-1}$, so a lifted block at $\iota(\nu)$ contains no edge over
$e_0,\dots,e_{k-1}$ other than $\tilde e_{k-1}$; but $\tilde e_k\ne\tilde e_{k-1}$
lies over $e_k\in\{e_0,\dots,e_{k-1}\}$.  Hence $\xi$ is not in the image of $\iota$.  Put
$p=p_{k-1}$ and $p'=p'_k$.  Then $p\ne p'$: if $e_k=e_{k-1}$ and
$\cov(\tilde x'_k)=\cov(\tilde x_{k-1})$, then $\tilde x'_k=\tilde x_{k-1}$
(the copy contains one vertex over each vertex of $C$), and the edge over
$e_{k-1}$ at this vertex is unique, so $\tilde e_k=\tilde e_{k-1}$, which is
false.  The arrows of the cycle have weight $\omega_{\tilde B}^{1/2}$, which
is the displayed quantity.
\end{proof}

\paragraph{The comparison theorem.}

\begin{theorem}[Edge angles]\label{thm:strong-angles}
Let $G$ be connected with $\bJ\in(0,\infty)^E$, let $\lam$ be a direction and
$\by=\tz_G(\lam)\lam$, let $\varnothing\ne S\subseteq E$ and
$G_0=(V,E\setminus S)$, and suppose that angles $\phi_p\in(0,\pi/2)$ satisfy
\eqref{eq:strong-angles}.  Then there is $q<1$, depending only on $G$, $\bJ$,
$\lam$, $S$ and the angles, such that
\[
  \tz_H(\cov^*\lam)\le q\,\tz_G(\lam)
\]
for every nontrivial finite cover $\cov\colon H\to G$ that is trivial over
$G_0$.  If $G_0$ is a forest, this applies to every nontrivial finite cover.
\end{theorem}

\begin{proof}
We use the notation introduced above.

\emph{Step 1: the base.}  At $(\theta,s)=(1,1)$ the angles and couplings are
the original ones and the argument of $F_G$ in \eqref{eq:strong-base-expansion}
is $\by$, where $F_G(\by)=0$.  Since $k_e(1)>0$ and $F_C(\stgbeta|_C)>0$, we get
$\Phi^G_S(1;1,1)=0$.  By Lemma~\ref{lem:strong-cycle-tree}\,(b),
$\Phi^G_S(z)>0$ for real $z>\rho_S$, so $\rho_S\ge1$, and we fix $e\in S$ with
\[
  \rho\bigl(N^G_{S,e}(1,1)\bigr)\ge1 .
\]

\emph{Step 2: finitely many extensions.}  For every triple
$(\nu,p,p')$ as in Lemma~\ref{lem:strong-lift}\,(ii) (a node $\nu$ of
$\Gamma^G_{S,e}$ with label $f$, and incidences $p\ne p'$ with $e(p)=f$ and
$v(p),v(p')$ in one component $C$ of $G_0$) let $E_{\nu,p,p'}(\theta,s)$ be the
matrix obtained from $N^G_{S,e}(\theta,s)$ by adding one node with diagonal
entry $0$ and arrows from $\nu$ to it and back, both of weight
$\bigl(\kappa_C(v(p),v(p');\theta\stgbeta)\gamma_p(s)\gamma_{p'}(s)\bigr)^{1/2}$.
There are finitely many such triples.  The entries of $E_{\nu,p,p'}$ are
continuous in $(\theta,s)\in(0,1]\times[0,1]$.  At $(1,1)$ all weights are
positive (the two-point cumulant is positive, as in
Lemma~\ref{lem:strong-blocks}), so $E_{\nu,p,p'}(1,1)$ is irreducible, and
$N^G_{S,e}(1,1)$, extended by zeros, is entrywise at most and different from
it.  By \ref{it:strong-N4},
\[
  \rho\bigl(E_{\nu,p,p'}(1,1)\bigr)>\rho\bigl(N^G_{S,e}(1,1)\bigr)\ge1 .
\]
For $\theta\in(0,1]$ let $s_\theta=\min_{p\in\stgI}\tan(\theta\phi_p)/\tan\phi_p$;
it is continuous in $\theta$, $s_\theta\in(0,1]$, $s_1=1$, and
$\phi_p(s)\le\theta\phi_p$ for all $p$ and $0\le s\le s_\theta$.  By
\ref{it:strong-N3} and the finiteness of the set of triples, there is
$\theta_0\in(0,1)$ such that
\begin{equation}\label{eq:strong-theta0}
  \rho\bigl(E_{\nu,p,p'}(\theta_0,s_{\theta_0})\bigr)>1\qquad\text{for all triples }(\nu,p,p').
\end{equation}
We put $q=\theta_0$.  It depends only on the data in the statement (and on
choices made from them: the order of $S$ and the edge $e$).

\emph{Step 3: a connected cover.}  Let $\cov\colon H\to G$ be a connected cover
with at least two sheets that is trivial over $G_0$, and let $\tilde e$ be a
lift of $e$.  Write $N^H(\theta,s)=N^H_{\tilde S,\tilde e}(\theta,s)$.  By
Lemma~\ref{lem:strong-lift}, for the triple $(\nu,p,p')$ and the node $\xi$
given by part~(ii) of that lemma, the principal
submatrix of $N^H(\theta,s)$ on the image of $\iota$ together with $\xi$
is entrywise at least $E_{\nu,p,p'}(\theta,s)$: the entries on the image of
$\iota$ agree, the arrows between $\iota(\nu)$ and $\xi$ agree, and the remaining
entries of $E_{\nu,p,p'}$ are $0$.  By \ref{it:strong-N1} and
\eqref{eq:strong-theta0}, $\rho(N^H(\theta_0,s_{\theta_0}))>1$.  On the other
hand $N^H(\theta_0,0)=0$, since $\gamma_p(0)=0$.  The function
$s\mapsto\rho(N^H(\theta_0,s))$ is continuous by \ref{it:strong-N3}, so there is
$s'\in(0,s_{\theta_0})$ with $\rho(N^H(\theta_0,s'))=1$.  Since $s'>0$ and
$\theta_0>0$, all weights of $\stgB_H$ are positive, so $N^H(\theta_0,s')$ is
irreducible, and Lemma~\ref{lem:strong-cycle-tree}\,(c) gives
$\Phi^H_{\tilde S}(1;\theta_0,s')=0$.

By \eqref{eq:strong-base-expansion} for $H$, the partition function of $H$
with the couplings $\bJ(s')$ (that is, $J_{\cov(\tilde e)}(s')$ on the edges of
$\tilde S$ and the original couplings elsewhere) vanishes at the point
\[
  \by^H=\theta_0\cov^*\stgbeta+\sum_{\tilde p}\phi_{\cov(\tilde p)}(s')\,\mathbf e_{v(\tilde p)} .
\]
This is a direction, so $\tz_H(\bJ(s');\by^H)\le1$, and since
$\bJ(s')\le\bJ$, Theorem~\ref{thm:cjn} gives $\tz_H(\bJ;\by^H)\le1$.  As
$s'\le s_{\theta_0}$, each angle satisfies $\phi_p(s')\le\theta_0\phi_p$, so
$\by^H\le\theta_0\cov^*\by$ coordinatewise.  By
Lemma~\ref{lem:direction}\,(i),
$\tz_H(\theta_0\cov^*\by)\le\tz_H(\by^H)\le1$.  Since
$\tz_X(c\boldsymbol\mu)=\tz_X(\boldsymbol\mu)/c$ for $c>0$ and
$\by=\tz_G(\lam)\lam$, this says $\tz_H(\cov^*\lam)\le\theta_0\,\tz_G(\lam)$.

\emph{Step 4: general covers.}  Let $\cov\colon H\to G$ be a nontrivial cover
that is trivial over $G_0$.  Some component $H'$ has at least two sheets; it is
a connected cover of $G$ (Lemma~\ref{lem:components}) and is trivial over
$G_0$.  By Step 3 and Lemma~\ref{lem:components},
$\tz_H(\cov^*\lam)\le\tz_{H'}(\cov^*\lam)\le q\,\tz_G(\lam)$.  The last
sentence of the theorem was shown before Lemma~\ref{lem:strong-lift}.
\end{proof}

\begin{remark}\label{rem:strong-angles}
Condition \eqref{eq:strong-angles} involves the first zero $\tz_G(\lam)$ of
the base itself, not only the couplings.  The angles are placed only at the
edges of $S$; the couplings of $G_0$, for example those of a spanning tree, may
be arbitrary.  The proof gives no explicit value of $q$, and we make no claim
about it.  The theorem does not apply to all couplings: in the common field
$\lam=\ones$ every angle satisfies $\phi_p\le y_{v(p)}=\tz_G$, so
\eqref{eq:strong-angles} forces $\tan^2\tz_G\ge\tanh J_e$ for every $e\in S$.
\end{remark}

\paragraph{A coupling range for the common field.}
To turn \eqref{eq:strong-angles} into a condition on the couplings alone we
need a lower bound for $\tz_G$.  For an edge $f$ let
$\phi_f=\arctan\sqrt{\tanh J_f}=\frac12\arccos(e^{-2J_f})$ be its symmetric
angle (Lemma~\ref{lem:strong-edge-identity}).

\begin{lemma}[A lower bound for the first zero]\label{lem:strong-angle-bound}
Let $G$ be connected with $\bJ\in(0,\infty)^E$.  Then
\[
  \tz_G\ \ge\ \frac\pi2-\max_{v\in V}\sum_{f\ni v}\phi_f ,
\]
where the sum runs over the edges at $v$, parallel edges counted separately.
\end{lemma}

\begin{proof}
Let $\alpha_f=2\phi_f=\arccos(e^{-2J_f})\in(0,\pi/2)$ and, for $0<r\le1$, let
$\bJ(r)$ be the couplings with $\arccos(e^{-2J_f(r)})=r\alpha_f$, that is
$J_f(r)=-\frac12\log\cos(r\alpha_f)$; these are positive and real-analytic in
$r$.  Put $g(r)=\tz_G(\bJ(r))$ (common field).  By
Lemma~\ref{lem:setup-implicit} with $\lam=\ones$, $g$ is differentiable on
$(0,1]$, with $g'(r)=\sum_f\alpha_f\,\partial_{\alpha_f}\tz_G$ evaluated at
$\bJ(r)$, where $\partial_{\alpha_f}$ is the derivative with respect to
$\alpha_f$ when $J_f$ is expressed through $\alpha_f$.

Fix $r$, write $T=\tz_G(\bJ(r))$ and drop $r$ from the notation.  Let
$A_k=A_{G,k}(T\ones)$, so that $A_k=i\abs{A_k}$ and
$D=-2\sum_k\abs{A_k}$ by \eqref{eq:setup-pinned-at-zero}; put
$\mathcal N=\sum_k\abs{A_k}>0$.  Let $f\in E(x,w)$.  Let $\mathfrak a$ be the
sum over the configurations with $\sigma_x=\sigma_w=+1$ of
$w_G(\sigma)e^{iT\langle\ones,\sigma\rangle}$, that is
$\mathfrak a=A_{G,\{x,w\}}(T\ones)$, and $\mathfrak b$ the same sum over
$\sigma_x=+1$, $\sigma_w=-1$.  By the global flip
(Lemma~\ref{lem:setup-two-terminal}\,(i)) the sums over $\sigma_x=-1$,
$\sigma_w=\pm1$ are $\overline{\mathfrak a}$ and $\overline{\mathfrak b}$, so
$A_x=\mathfrak a+\mathfrak b$ and $A_w=\mathfrak a+\overline{\mathfrak b}$.
As both are purely imaginary,
\[
  \re\mathfrak a=-\re\mathfrak b,\qquad
  \abs{A_x}=\im\mathfrak a+\im\mathfrak b,\qquad
  \abs{A_w}=\im\mathfrak a-\im\mathfrak b .
\]
By Lemmas~\ref{lem:setup-implicit} and~\ref{lem:setup-two-terminal}\,(ii), and
since $F_G(T\ones)=0$,
\[
  -\frac{\partial\tz_G}{\partial J_f}=\frac{(\partial_{J_f}F_G)(T\ones)}{D}
  =\frac{4\re\mathfrak a}{-2\mathcal N}=\frac{2\re\mathfrak b}{\mathcal N}.
\]

We claim $\abs{\mathfrak a}\ge e^{2J_f}\abs{\mathfrak b}$.  Let $G'=G-f$ (the
edge $f$ deleted, couplings $J\ge0$) and let $\mathfrak a',\mathfrak b'$ be the
corresponding sums for $G'$; then $\mathfrak a=e^{J_f}\mathfrak a'$ and
$\mathfrak b=e^{-J_f}\mathfrak b'$.  Let $\Xi_{G'}$ be the activity polynomial
of Section~\ref{sec:setup} and write
$\Xi_{G'}|_{z_x=0}=a+bz_w$ with $a,b$ polynomials in the remaining variables.
By \eqref{eq:setup-activity}, at the point $\zeta_u=e^{2iT}$ ($u\ne x$), the sums over $\sigma_x=-1$ with $\sigma_w=-1$ and with
$\sigma_w=+1$ are $e^{-inT}a(\zeta)$ and $e^{-inT}b(\zeta)\zeta_w$, that is,
$\overline{\mathfrak a'}$ and $\overline{\mathfrak b'}$.  For $0<\varrho<1$,
$\Xi_{G'}$ does not vanish on the open polydisc
(Lemma~\ref{lem:setup-open-polydisk}), so $a(\varrho\zeta)+b(\varrho\zeta)\omega\ne0$
for $\abs\omega<1$, which forces $\abs{b(\varrho\zeta)}\le\abs{a(\varrho\zeta)}$;
letting $\varrho\to1$ gives $\abs{\mathfrak b'}\le\abs{\mathfrak a'}$, and the
claim follows.

Write $E_f=e^{2J_f}$.  The claim gives
$(\re\mathfrak b)^2+(\im\mathfrak a)^2\ge E_f^2\bigl((\re\mathfrak b)^2+(\im\mathfrak b)^2\bigr)$,
hence
\[
  (E_f^2-1)(\re\mathfrak b)^2\le(\im\mathfrak a)^2-E_f^2(\im\mathfrak b)^2
  \le(\im\mathfrak a)^2-(\im\mathfrak b)^2=\abs{A_x}\abs{A_w} .
\]
Since $\alpha_f=\arccos(1/E_f)$, we have $dJ_f/d\alpha_f=\frac12\sqrt{E_f^2-1}$,
and therefore
\[
  -\frac{\partial\tz_G}{\partial\alpha_f}
  =\frac{2\re\mathfrak b}{\mathcal N}\cdot\frac{\sqrt{E_f^2-1}}2
  \le\frac{\sqrt{\abs{A_x}\abs{A_w}}}{\mathcal N}
  \le\frac{\abs{A_x}+\abs{A_w}}{2\mathcal N}.
\]
Summing over the edges, each edge $f\in E(x,w)$ contributing to its two end
points,
\[
  g'(r)\ge-\frac1{2\mathcal N}\sum_f\alpha_f\bigl(\abs{A_x}+\abs{A_w}\bigr)
  =-\frac1{2\mathcal N}\sum_v\abs{A_v}\sum_{f\ni v}\alpha_f
  \ge-\max_v\sum_{f\ni v}\phi_f=:-\mu .
\]
Hence $g(1)\ge g(r)-(1-r)\mu$ for $0<r<1$.  As $r\to0$, $\bJ(r)\to0$, and by
Lemma~\ref{lem:continuity} $g(r)\to\tz_G(0)=\pi/2$, the first zero of
$F_G(t\ones)=(2\cos t)^n$.  Thus $\tz_G=g(1)\ge\pi/2-\mu$.
\end{proof}

\begin{theorem}[Weak couplings]\label{thm:strong-weak}
Let $G$ be connected and not a tree, let $\Delta\ge2$ be its maximum degree,
counting parallel edges, and suppose that
\begin{equation}\label{eq:strong-weak-range}
  \tanh J_e\le\tan^2\frac{\pi}{2(2\Delta-1)}\qquad\text{for all }e\in E .
\end{equation}
Then there is $q<1$, depending only on $G$ and $\bJ$, such that
$\tz_H\le q\,\tz_G$ for every nontrivial finite cover $H\to G$.
\end{theorem}

\begin{proof}
If $G$ is a tree there is nothing to prove, so let $G$ have a cycle; then
$\Delta\ge2$.  Fix a spanning tree $\mathcal T$ and put $S=E\setminus\mathcal T\ne\varnothing$,
so that $G_0=\mathcal T$ is a forest.  We apply Theorem~\ref{thm:strong-angles}
with $\lam=\ones$ and the symmetric angles $\phi_{(e,u)}=\phi_{(e,v)}=\phi_e$,
which satisfy the first part of \eqref{eq:strong-angles}.  Let
$\phi_{\max}=\max_e\phi_e$; condition \eqref{eq:strong-weak-range} says
$\phi_{\max}\le\pi/(2(2\Delta-1))$.  Every vertex $v$ meets at least one edge of
$\mathcal T$ (as $n\ge2$), so it meets at most $\Delta-1$ edges of $S$, and
$\sum_{p:\,v(p)=v}\phi_p\le(\Delta-1)\phi_{\max}$.  By
Lemma~\ref{lem:strong-angle-bound}, $\tz_G\ge\pi/2-\Delta\phi_{\max}$.  Hence
\[
  \sum_{p:\,v(p)=v}\phi_p\le(\Delta-1)\phi_{\max}
  \le\frac\pi2-\Delta\phi_{\max}\le\tz_G=y_v ,
\]
where the middle inequality is $(2\Delta-1)\phi_{\max}\le\pi/2$.  So
\eqref{eq:strong-angles} holds, and Theorem~\ref{thm:strong-angles} gives $q$,
depending on $G$, $\bJ$ and the choice of $\mathcal T$; we fix one $\mathcal T$
for each $G$.
\end{proof}

The range \eqref{eq:strong-weak-range} depends only on $\Delta$: not on the
number of vertices, the cycle rank, the ratios of the couplings or the number
of sheets.  The ratio $q$, however, depends on $G$ and $\bJ$, and we do not
claim a value for it.  For $\Delta=3$ the condition reads
$\tanh J_e\le\tan^2(\pi/10)$.

\begin{proof}[Proof of Theorem~\ref{thm:E}]
Part~(i) is Theorem~\ref{thm:strong-common}, including the sufficient
condition \eqref{eq:strong-uniform}.  Part~(ii) is
Theorem~\ref{thm:strong-weak}.
\end{proof}

\begin{remark}[Relation to Theorem~\ref{thm:B}]\label{rem:strong-vs-B}
Theorem~\ref{thm:B} assumes $\tz_G\ge\pi/4$, a condition on the first zero of
$G$.  Both parts of Theorem~\ref{thm:E} are conditions on the couplings, and
neither is covered by the hypothesis $\tz_G\ge\pi/4$ of
Theorem~\ref{thm:B}.

(ii) Under \eqref{eq:strong-weak-range}, Lemma~\ref{lem:strong-angle-bound}
gives only
$\tz_G\ge\pi/2-\Delta\pi/(2(2\Delta-1))=\pi(\Delta-1)/(2(2\Delta-1))$, which is
$\pi/6$ for $\Delta=2$.  At the threshold the first zero can indeed lie below
$\pi/4$.  For $\Delta=2$ the threshold is $\tanh J=\tan^2(\pi/6)=1/3$, that is
$e^{2J}=2$.  For the cycle $C_4$ with this coupling on every edge, grouping
configurations by the number of disagreeing edges,
\[
  F_{C_4}(t\ones)=2e^{4J}\cos4t+8\cos2t+4+2e^{-4J},
\]
which equals $-8+0+4+\frac12<0$ at $t=\pi/4$; for the triangle,
$F_{C_3}(t\ones)=2e^{3J}\cos3t+6e^{-J}\cos t$, which equals
$\sqrt2\,e^{-J}(3-e^{4J})=-\sqrt2\,e^{-J}<0$ at $t=\pi/4$.  So
$\tz_{C_4},\tz_{C_3}<\pi/4$; numerically $\tz_{C_4}\approx0.643$ and
$\tz_{C_3}\approx0.723$, while $\pi/4\approx0.785$.  Conversely,
Theorem~\ref{thm:B} applies to couplings outside \eqref{eq:strong-weak-range}:
for instance, every connected graph with two vertices has $\tz_G>\pi/4$ (with
the merged coupling $J$, $\tz_G=\frac12(\pi-\arccos e^{-2J})$; see
Remark~\ref{rem:setup-continuity-rate}), for arbitrarily large couplings.

(i) If $G$ is not a tree and \eqref{eq:strong-product} holds, then
$\prod_{f\in\mathcal T}(1+e^{-2J_f})<\sqrt2$, so by
Lemma~\ref{lem:strong-nonconstant} and \eqref{eq:strong-normalized},
$\hat F_G(t)\le2\cos(nt)+2(\sqrt2-1)$, which is $\le0$ for
$nt=\arccos(1-\sqrt2)<2$.  Hence $\tz_G<2/n<\pi/4$ when $n\ge3$.

Both Theorem~\ref{thm:B} and part~(ii) of Theorem~\ref{thm:E} give a gap that
is uniform in the number of sheets and the wiring: an additive $\delta$ in
Theorem~\ref{thm:B}, a ratio $q<1$ here, and in part~(i) the explicit
separation $\tz_H<\pi/(2n)<\tz_G$.
\end{remark}

\providecommand{\lmtI}{\mathcal I}%
\providecommand{\lmtR}{\mathcal R}%
\providecommand{\lmtw}{\mathbf w}%
\providecommand{\lmtpr}{T^{\mathrm{pr}}}%
\providecommand{\lmtmu}{\mu}%

\section{Two limiting models}\label{sec:limits}

In this section we prove the two theorems announced in the introduction for
limiting models: the first negative zero of the independence polynomial and
the largest root of the matching polynomial behave under covers as
Conjecture~\ref{conj:main} predicts for the first Lee--Yang zero
(Theorems~\ref{thm:limits-hardcore} and~\ref{thm:limits-matching}).  The
matching polynomial governs the Ising model in the limit of weak couplings
(Proposition~\ref{prop:limits-weak-coupling}), so the conjecture holds in that
limit, uniformly in the number of sheets.  The hard-core model arises from the
Ising model in a limit of strong \emph{antiferromagnetic} couplings; in
Section~\ref{sec:limits-ferro} we explain why this limit gives no information
on Conjecture~\ref{conj:main}, and why the tree argument used for hard-core
does not carry over to complex Ising fields.

Both proofs compare trees of self-avoiding paths.  We first record two facts
about lifting paths that are used repeatedly.  In a graph $G$ (finite, without
loops, possibly with multiple edges) a \emph{walk} from $x_0$ is an
alternating sequence $x_0,e_1,x_1,\dots,e_k,x_k$ of vertices and edges, where
$e_i$ joins $x_{i-1}$ and $x_i$; it is a \emph{self-avoiding path} if
$x_0,\dots,x_k$ are pairwise distinct.  If $\cov\colon H\to G$ is a cover and
$\tilde x_0$ lies over $x_0$, every walk from $x_0$ has a unique \emph{lift}
from $\tilde x_0$, that is, a walk in $H$ from $\tilde x_0$ mapped onto it by
$\cov$: the edges at $\tilde x_{i-1}$ are in bijection with the edges at
$x_{i-1}$, which determines $\tilde e_i$ and hence $\tilde x_i$.  The lift of a
self-avoiding path is self-avoiding, since $\tilde x_i=\tilde x_j$ implies
$x_i=x_j$.

\begin{lemma}[A cycle whose lift does not close]\label{lem:limits-cycle-lift}
Let $G$ be a connected graph and $\cov\colon H_0\to G$ a cover such that
$H_0$ is connected and has at least two sheets.  Then there are a closed walk
$c_0,e_1,c_1,\dots,e_\ell,c_\ell=c_0$ in $G$ with $c_0,\dots,c_{\ell-1}$
pairwise distinct and $2\le\ell\le\abs{V(G)}$, and a vertex $\tilde c_0$ of
$H_0$ over $c_0$, such that the lift $\tilde c_0,\tilde e_1,\dots,\tilde
e_\ell,\tilde c_\ell$ of this walk from $\tilde c_0$ satisfies $\tilde
c_\ell\ne\tilde c_0$.  In particular this lift is a self-avoiding path in $H_0$
whose projection is not self-avoiding.  If $G$ is simple, then $\ell\ge3$.
\end{lemma}

\begin{proof}
Fix a spanning tree $\mathcal T$ of $G$ and label the fibres of $H_0$ by sheets
as in Section~\ref{sec:setup-covers}; lifts of edges of $\mathcal T$ join
vertices with the same label.  Since $H_0$ is connected and has at least two
sheets, $\cov$ is not injective, so the cover is not trivial and $\tau_e\ne
\mathrm{id}$ for some edge $e\notin\mathcal T$.  Orient $e$ from $x$ to $y$
and choose a sheet $j$ with $\tau_e(j)\ne j$.  Let $y=c_1,c_2,\dots,c_\ell=x$
be the path from $y$ to $x$ in $\mathcal T$, and put $c_0=x$, $e_1=e$.  The
vertices $c_1,\dots,c_\ell$ are distinct, hence so are $c_0=c_\ell,c_1,\dots,
c_{\ell-1}$, and $\ell\le\abs{V(G)}$; moreover $\ell\ge2$ because $x\ne y$ ($G$
has no loops), and $\ell\ge3$ if $G$ is simple, since otherwise the tree edge
from $y$ to $x$ would be parallel to $e$.  Let $\tilde c_0$ be the vertex over
$x$ in sheet $j$.  The lift of $e$ from $\tilde c_0$ ends in sheet $\tau_e(j)$,
and the lifts of the tree edges keep the sheet, so $\tilde c_\ell$ is the
vertex over $x$ in sheet $\tau_e(j)$, which differs from $\tilde c_0$.  The
vertices $\tilde c_1,\dots,\tilde c_{\ell-1}$ lie over the distinct vertices
$c_1,\dots,c_{\ell-1}\ne x$, so $\tilde c_0,\dots,\tilde c_\ell$ are pairwise
distinct, while the projection visits $x$ twice.
\end{proof}

\subsection{The hard-core model}\label{sec:limits-hardcore}

In this subsection graphs are \emph{simple}.  For a finite simple graph
$X=(V,E)$ and activities $\lmtw=(w_x)_{x\in V}\in\C^V$ let
\[
  \lmtI_X(\lmtw)=\sum_{S}\prod_{x\in S}w_x ,
\]
the sum over the independent sets $S\subseteq V$ (including $\emptyset$).  For
$\Lambda\subseteq V$ we write $\lmtI_\Lambda(\lmtw)$ for the same sum over
independent sets contained in $\Lambda$, so that $\lmtI_\emptyset=1$ and
$\lmtI_\Lambda(\lmtw)=\lmtI_X(\lmtw\ones_\Lambda)$, where $\ones_\Lambda$ is
the indicator vector of $\Lambda$ and the product is coordinatewise.  The
univariate independence polynomial is $I_X(\lambda)=\lmtI_X(\lambda\ones)$.
If $V\ne\emptyset$ we put
\[
  r_X=\min\{r>0:\ I_X(-r)=0\};
\]
this minimum exists and $0<r_X\le1$ by Lemma~\ref{lem:limits-diagonal}
below.  Since $I_{X_1\sqcup X_2}=I_{X_1}I_{X_2}$, $r_X$ is the minimum of
$r_{X'}$ over the connected components $X'$ of $X$.  If $\cov\colon H\to G$
is a cover and $G$ is simple, then $H$ is simple: two parallel edges or a loop
at a vertex of $H$ would be mapped, by the bijection between the edges at
that vertex and at its image, to two parallel edges or a loop of $G$.

\begin{theorem}[First negative zero of the independence polynomial]
\label{thm:limits-hardcore}
Let $G$ be a nonempty finite simple graph and $\cov\colon H\to G$ a finite
cover such that every connected component of $G$ contains the image of a
vertex of $H$.  Then
\[
  r_H\le r_G .
\]
If $G$ is connected, then $r_H=r_G$ if and only if the cover is trivial.
\end{theorem}

\begin{remark}\label{rem:limits-hardcore-disconnected}
If $G$ is disconnected, then $r_H=r_G$ if and only if $r_{H'}\ge r_G$ for
every component $H'$ of $H$.  By the connected case this requires in
particular that the part of the cover over every component $G_i$ with
$r_{G_i}=r_G$ is trivial.
\end{remark}

\paragraph{Results of Scott and Sokal.}
Following \cite[Definition~2.14]{ScottSokal05}, let $\lmtR(X)$ be the set of
$\mathbf R\in[0,\infty)^V$ such that $\lmtI_X(\lmtw)>0$ for every real
$\lmtw$ with $-\mathbf R\le\lmtw\le0$ coordinatewise.  We use the following
statements of \cite{ScottSokal05}, specialized to the hard-core interaction of
a simple graph (their $W(x,y)=0$ if $x=y$ or $xy\in E$ and $W(x,y)=1$
otherwise).  The closure $\overline{\lmtR(X)}$ is taken in $[0,\infty)^V$,
and $\operatorname{supp}\mathbf R=\{x:R_x>0\}$.

\begin{theorem}[Scott--Sokal \cite{ScottSokal05}]\label{thm:limits-ss}
Let $X$ be a finite simple graph.
\begin{enumerate}[label=\textup{(\alph*)}]
\item \textup{(\cite[Theorem~2.10, (a)$\Leftrightarrow$(b)]{ScottSokal05})}
$\mathbf R\in\lmtR(X)$ if and only if there is a connected set
$C\subseteq(-\infty,0]^V$ containing $0$ and $-\mathbf R$ on which
$\lmtI_X>0$.
\item \textup{(\cite[Proposition~2.15(a),(b) and the Remark following
it]{ScottSokal05})} $\lmtR(X)$ is open in $[0,\infty)^V$ and is a down-set:
$\mathbf R\in\lmtR(X)$ and $0\le\mathbf R'\le\mathbf R$ imply
$\mathbf R'\in\lmtR(X)$.  For $\Lambda\subseteq V$ and
$\mathbf R\in[0,\infty)^\Lambda$, one has $\mathbf R\in\lmtR(X[\Lambda])$ if
and only if $(\mathbf R,0)\in\lmtR(X)$.
\item \textup{(\cite[Corollary~2.19]{ScottSokal05})} Let
$\mathbf R\in\overline{\lmtR(X)}$ be such that the induced subgraph
$X[\operatorname{supp}\mathbf R]$ is connected.  If $0\le\mathbf R'\le\mathbf
R$ and $R'_x<R_x$ for at least one $x$, then $\mathbf R'\in\lmtR(X)$.
\item \textup{(\cite[Algorithm~T and Theorem~3.2]{ScottSokal05})} Let $T$ be a
finite tree with a chosen root and $\mathbf R\in[0,\infty)^{V(T)}$.  Define
numbers $w^{\mathrm{eff}}_P$, $P\in V(T)$, from the leaves upwards by
\begin{equation}\label{eq:limits-algT}
  w^{\mathrm{eff}}_P=-R_P\prod_{Q\ \text{child of}\ P}
  \frac{1}{1+w^{\mathrm{eff}}_Q},
\end{equation}
the recursion failing if $w^{\mathrm{eff}}_Q=-1$ for some $Q$.  Then
$\mathbf R\in\lmtR(T)$ if and only if the recursion does not fail and
$-1<w^{\mathrm{eff}}_P\le0$ for every $P$.
\end{enumerate}
\end{theorem}

In (d), \eqref{eq:limits-algT} is \cite[(3.49)]{ScottSokal05} for the
hard-core interaction on the tree, for which $W=0$ on the edges of $T$.

\begin{lemma}[The diagonal]\label{lem:limits-diagonal}
Let $X$ be a nonempty finite simple graph.  Then $I_X(-s)$ has a zero in
$(0,1]$, so that $r_X\in(0,1]$ is defined.  For $r\ge0$ one has
$r\ones\in\lmtR(X)$ if and only if $r<r_X$.  If $r<r_X$, then
$\lmtI_\Lambda(-r\ones)>0$ for every $\Lambda\subseteq V$.
\end{lemma}

\begin{proof}
Suppose that $I_X(-s)>0$ for all $s\in[0,1]$.  The segment
$\{-s\ones:0\le s\le1\}$ is connected and contains $0$ and $-\ones$, so
$\ones\in\lmtR(X)$ by Theorem~\ref{thm:limits-ss}(a).  For a vertex $x$ the
vector $\lmtw=-\ones_{\{x\}}$ satisfies $-\ones\le\lmtw\le0$, but
$\lmtI_X(\lmtw)=1-1=0$, a contradiction.  Hence $I_X(-s)\le0$ for some
$s\in(0,1]$, and as $I_X(0)=1$, the intermediate value theorem shows that
$I_X(-s)$ vanishes somewhere in $(0,1]$; since $I_X(0)=1$ and $I_X$ is a nonzero polynomial, the minimum
$r_X$ exists and is positive.  If $r<r_X$, then $I_X(-s)>0$ for $0\le s\le r$
by continuity, and the segment from $0$ to $-r\ones$ shows $r\ones\in
\lmtR(X)$ by Theorem~\ref{thm:limits-ss}(a).  Conversely, if $r\ones\in
\lmtR(X)$, then $I_X(-s)=\lmtI_X(-s\ones)>0$ for $0\le s\le r$ by definition,
so $r<r_X$.  Finally, if $r<r_X$ and $\Lambda\subseteq V$, then
$-r\ones\le-r\ones_\Lambda\le0$, so
$\lmtI_\Lambda(-r\ones)=\lmtI_X(-r\ones_\Lambda)>0$.
\end{proof}

\paragraph{The pruned tree of self-avoiding walks.}
We recall the construction of \cite[Section~6.2]{ScottSokal05}.  Let $X$ be a
finite simple graph and $x_1\in V$.  The nodes of the tree of self-avoiding
walks from $x_1$ are the self-avoiding paths $P=x_1x_2\cdots x_k$ ($k\ge1$),
written as vertex sequences since $X$ is simple, and the parent of
$x_1\cdots x_k$ ($k\ge2$) is $x_1\cdots x_{k-1}$.  Choose, for every node, an
ordering of its children; since $X$ is simple, the children of $x_1\cdots
x_{i-1}$ have distinct end vertices.  For $2\le i\le k$ let
$S(x_1\cdots x_i)$ be the set of vertices $x$ such that $x_1\cdots x_{i-1}x$
is a child of $x_1\cdots x_{i-1}$ preceding $x_1\cdots x_i$.  The
\emph{pruned tree} $\lmtpr(X,x_1)$ consists of the paths $x_1\cdots x_k$ such
that $x_j\notin S(x_1\cdots x_i)$ for all $2\le i<j\le k$.  The condition for
a path implies the condition for each of its initial segments, so
$\lmtpr(X,x_1)$ is a rooted subtree; we regard it as a simple graph (a tree).
For a node $P=x_1\cdots x_k$ put
\[
  \Lambda(P)=V\setminus\{x_1,\dots,x_{k-1}\}\setminus
  \bigcup_{i=2}^kS(x_1\cdots x_i)
  \qquad\text{\cite[(6.6)]{ScottSokal05}}.
\]
Then $x_k\in\Lambda(P)$: it is not among $x_1,\dots,x_{k-1}$, it is not in
$S(x_1\cdots x_i)$ for $i<k$ by the pruning condition, and it is not in
$S(x_1\cdots x_k)$ because siblings have distinct end vertices.  The children
of $P$ in $\lmtpr(X,x_1)$ are the paths $Py$ with $y\in N(x_k)\cap\Lambda(P)$:
a path $Py$ is self-avoiding and pruned exactly when $y\in N(x_k)$, $y\notin
\{x_1,\dots,x_k\}$ and $y\notin S(x_1\cdots x_i)$ for $2\le i\le k$.  If these
children are $Py_1,\dots,Py_l$ in their order, then
\begin{equation}\label{eq:limits-Lambda}
  \Lambda(Py_i)=\Lambda(P)\setminus\{x_k,y_1,\dots,y_{i-1}\}
  \qquad\text{\cite[(6.10)]{ScottSokal05}},
\end{equation}
because $S(Py_i)$ consists of $y_1,\dots,y_{i-1}$ and of end vertices of
earlier children of $P$ in the full tree that are not pruned children; the
latter lie in some $S(x_1\cdots x_{i'})$, $2\le i'\le k$, hence outside
$\Lambda(P)$.

For $x\in\Lambda\subseteq V$ and $\lmtw$ with
$\lmtI_{\Lambda\setminus\{x\}}(\lmtw)\ne0$ let
\[
  K_{x,\Lambda}(\lmtw)=\frac{\lmtI_{\Lambda\setminus N[x]}(\lmtw)}
  {\lmtI_{\Lambda\setminus\{x\}}(\lmtw)}
  \qquad\text{\cite[(3.7)]{ScottSokal05}},
\]
where $N[x]=N(x)\cup\{x\}$.  Splitting the independent sets in $\Lambda$
according to whether they contain $x$ gives
$\lmtI_\Lambda=\lmtI_{\Lambda\setminus\{x\}}+w_x\lmtI_{\Lambda\setminus N[x]}$
\cite[(3.5)]{ScottSokal05}, hence
\begin{equation}\label{eq:limits-ratio}
  \frac{\lmtI_\Lambda(\lmtw)}{\lmtI_{\Lambda\setminus\{x\}}(\lmtw)}
  =1+w_xK_{x,\Lambda}(\lmtw)
  \qquad\text{\cite[(3.15)]{ScottSokal05}}.
\end{equation}

\begin{lemma}[Scott--Sokal {\cite[Proposition~6.3]{ScottSokal05}} at a point]
\label{lem:limits-pruned}
Let $X$ be a finite simple graph, $x_1\in V$, orderings as above, and
$\lmtw\in\C^V$ such that $\lmtI_\Lambda(\lmtw)\ne0$ for every
$\Lambda\subseteq V$.  Give the node $P=x_1\cdots x_k$ of $\lmtpr(X,x_1)$ the
activity $\hat w_P=w_{x_k}$.  Then the recursion
\[
  \hat w^{\mathrm{eff}}_P=\hat w_P\prod_{Q\ \text{child of}\ P}
  \frac1{1+\hat w^{\mathrm{eff}}_Q}
\]
from the leaves upwards never divides by zero, and for every node $P$
\begin{equation}\label{eq:limits-pruned}
  \hat w^{\mathrm{eff}}_P=w_{x_k}K_{x_k,\Lambda(P)}(\lmtw),\qquad
  1+\hat w^{\mathrm{eff}}_P=\frac{\lmtI_{\Lambda(P)}(\lmtw)}
  {\lmtI_{\Lambda(P)\setminus\{x_k\}}(\lmtw)} .
\end{equation}
Moreover, if $y_1,\dots,y_l$ are the neighbours of $x_1$,
\begin{equation}\label{eq:limits-root}
  \frac{\lmtI_X(\lmtw)}{\lmtI_{V\setminus N[x_1]}(\lmtw)}
  =\bigl(1+\hat w^{\mathrm{eff}}_{x_1}\bigr)
  \prod_{i=1}^l\bigl(1+\hat w^{\mathrm{eff}}_{x_1y_i}\bigr).
\end{equation}
\end{lemma}

\begin{proof}
Let $x\in\Lambda$, let $y_1,\dots,y_l$ be the vertices of $N(x)\cap\Lambda$ in
any order, and put $\Lambda_i=\Lambda\setminus\{x,y_1,\dots,y_i\}$, so that
$\Lambda_0=\Lambda\setminus\{x\}$ and $\Lambda_l=\Lambda\setminus N[x]$.
Since $y_i\in\Lambda_{i-1}$ and $\Lambda_i=\Lambda_{i-1}\setminus\{y_i\}$,
the telescoping product and \eqref{eq:limits-ratio} give
\begin{equation}\label{eq:limits-telescope}
  K_{x,\Lambda}=\prod_{i=1}^l\frac{\lmtI_{\Lambda_i}}{\lmtI_{\Lambda_{i-1}}}
  =\prod_{i=1}^l\frac1{1+w_{y_i}K_{y_i,\Lambda_{i-1}}}
  \qquad\text{\cite[(3.14)]{ScottSokal05}},
\end{equation}
all quantities being defined because every $\lmtI_{\Lambda'}(\lmtw)$ is
nonzero.  Now argue by induction from the leaves.  Let $P=x_1\cdots x_k$ have
the children $Py_1,\dots,Py_l$ in order ($l=0$ for a leaf), and assume
\eqref{eq:limits-pruned} for the children.  With $\Lambda=\Lambda(P)$ and
$x=x_k$, \eqref{eq:limits-Lambda} says $\Lambda(Py_i)=\Lambda_{i-1}$, and
$\{y_1,\dots,y_l\}=N(x_k)\cap\Lambda(P)$.  Hence
$1+\hat w^{\mathrm{eff}}_{Py_i}=\lmtI_{\Lambda_{i-1}}/\lmtI_{\Lambda_i}\ne0$,
the recursion is defined at $P$, and by \eqref{eq:limits-telescope}
$\hat w^{\mathrm{eff}}_P=w_{x_k}K_{x_k,\Lambda(P)}$.  The second identity in
\eqref{eq:limits-pruned} is then \eqref{eq:limits-ratio}.  For a leaf,
$N(x_k)\cap\Lambda(P)=\emptyset$, both sides of the first identity equal
$w_{x_k}$.  For \eqref{eq:limits-root}, note $\Lambda(x_1)=V$, so the
children of the root are all $x_1y_i$ with $y_i\in N(x_1)$; by
\eqref{eq:limits-pruned} the right-hand side of \eqref{eq:limits-root} equals
\[
  \frac{\lmtI_V}{\lmtI_{V\setminus\{x_1\}}}\prod_{i=1}^l
  \frac{\lmtI_{\Lambda_{i-1}}}{\lmtI_{\Lambda_i}}
  =\frac{\lmtI_V}{\lmtI_{V\setminus\{x_1\}}}\cdot
  \frac{\lmtI_{V\setminus\{x_1\}}}{\lmtI_{V\setminus N[x_1]}},
\]
with $\Lambda_i=V\setminus\{x_1,y_1,\dots,y_i\}$.
\end{proof}

For a tree $T$ we write $r\ones_T$ for the vector with all entries $r$ on
$V(T)$.  The next lemma is the diagonal case of the statement at the end of
\cite[Section~6.2]{ScottSokal05} that the pruned tree computes the region
exactly.  We give the proof, because the two directions are used separately
and the second one needs connectedness: the tree $\lmtpr(X,x_1)$ only sees the
component of $x_1$.

\begin{lemma}[One root suffices]\label{lem:limits-one-root}
Let $X$ be a nonempty finite simple graph, $x_1\in V(X)$, orderings as above,
$T=\lmtpr(X,x_1)$ and $r\ge0$.
\begin{enumerate}[label=\textup{(\roman*)}]
\item If $r<r_X$, then $r\ones_T\in\lmtR(T)$.
\item If $X$ is connected and $r\ones_T\in\lmtR(T)$, then $r<r_X$.
\end{enumerate}
Consequently, if $X$ is connected, $\{r\ge0:r\ones_T\in\lmtR(T)\}=[0,r_X)$.
\end{lemma}

\begin{proof}
(i) For $r=0$ this is clear, since $\lmtI_T(0)=1$.  Let $0<r<r_X$.  By
Lemma~\ref{lem:limits-diagonal}, $\lmtI_\Lambda(-r\ones)>0$ for every
$\Lambda\subseteq V$, so Lemma~\ref{lem:limits-pruned} applies at
$\lmtw=-r\ones$.  The recursion of Lemma~\ref{lem:limits-pruned} with $\hat
w_P=-r$ is the recursion \eqref{eq:limits-algT} on $T$ for $\mathbf
R=r\ones_T$, and by \eqref{eq:limits-pruned}
\[
  \hat w^{\mathrm{eff}}_P=-r\,K_{x_k,\Lambda(P)}(-r\ones),\qquad
  1+\hat w^{\mathrm{eff}}_P=\frac{\lmtI_{\Lambda(P)}(-r\ones)}
  {\lmtI_{\Lambda(P)\setminus\{x_k\}}(-r\ones)}>0 ,
\]
with $K_{x_k,\Lambda(P)}(-r\ones)>0$ as a quotient of positive numbers.  Thus
$-1<\hat w^{\mathrm{eff}}_P<0$ for every $P$, and
Theorem~\ref{thm:limits-ss}(d) gives $r\ones_T\in\lmtR(T)$.

(ii) Suppose $r\ones_T\in\lmtR(T)$ and $r_X\le r$.  By the down-set property,
$s\ones_T\in\lmtR(T)$ for every $s\in[0,r_X]$, so by
Theorem~\ref{thm:limits-ss}(d) the recursion \eqref{eq:limits-algT} for
$\mathbf R=s\ones_T$ gives numbers $q_P(s)=-w^{\mathrm{eff}}_P\in[0,1)$ for all
$P$.  They satisfy $q_P(s)=s\prod_Q(1-q_Q(s))^{-1}$, so by induction from the
leaves each $q_P$ is continuous on $[0,r_X]$.  For $s\in[0,r_X)$,
Lemma~\ref{lem:limits-diagonal} and \eqref{eq:limits-root} at $\lmtw=-s\ones$
give
\[
  \frac{I_X(-s)}{\lmtI_{V\setminus N[x_1]}(-s\ones)}
  =\bigl(1-q_{x_1}(s)\bigr)\prod_{y\in N(x_1)}\bigl(1-q_{x_1y}(s)\bigr).
\]
As $s\uparrow r_X$ the right-hand side tends to a positive number.  On the
left, $I_X(-s)\to I_X(-r_X)=0$.  We claim that the denominator tends to a
positive limit, which gives a contradiction.  Indeed, $\mathbf R=r_X\ones$ is
the limit of $s\ones\in\lmtR(X)$, so $\mathbf R\in\overline{\lmtR(X)}$, and
$X[\operatorname{supp}\mathbf R]=X$ is connected.  The vector $\mathbf
R'=r_X\ones_{V\setminus N[x_1]}$ satisfies $0\le\mathbf R'\le\mathbf R$ and
$R'_{x_1}=0<R_{x_1}$, so $\mathbf R'\in\lmtR(X)$ by
Theorem~\ref{thm:limits-ss}(c), and therefore
$\lmtI_{V\setminus N[x_1]}(-r_X\ones)=\lmtI_X(-\mathbf R')>0$.  (If
$V=N[x_1]$, the denominator is $1$.)
\end{proof}

\begin{lemma}[Lifting pruned paths]\label{lem:limits-lift-pruned}
Let $\cov\colon H\to G$ be a cover of finite simple graphs.  Fix for every
vertex $x$ of $G$ an ordering of $N(x)$, and order $N(\tilde x)$ for $\tilde
x\in V(H)$ by the bijection $N(\tilde x)\to N(\cov(\tilde x))$ induced by
$\cov$.  Order the children of a node $x_1\cdots x_k$ of a tree of
self-avoiding walks, in $G$ or in $H$, by the order of their end vertices in
$N(x_k)$.  Let $v\in V(G)$ and let $\tilde v$ lie over $v$.  Then lifting
paths from $\tilde v$ maps $\lmtpr(G,v)$ isomorphically onto a rooted subtree
of $\lmtpr(H,\tilde v)$.
\end{lemma}

\begin{proof}
Lifting is injective (projection is its inverse), maps self-avoiding paths to
self-avoiding paths, preserves the root and commutes with taking the parent,
so it suffices to show that the lift $\tilde P=\tilde x_1\cdots\tilde x_k$ of
a pruned path $P=x_1\cdots x_k$ is pruned.  Suppose $\tilde x_j\in
S_H(\tilde x_1\cdots\tilde x_i)$ for some $2\le i<j\le k$, that is, $\tilde
x_j$ is a neighbour of $\tilde x_{i-1}$ outside $\{\tilde x_1,\dots,\tilde
x_{i-1}\}$ that precedes $\tilde x_i$ in $N(\tilde x_{i-1})$.  Projecting,
$x_j$ is a neighbour of $x_{i-1}$ that precedes $x_i$ in $N(x_{i-1})$, since
the orders correspond; and $x_j\notin\{x_1,\dots,x_{i-1}\}$ since $P$ is
self-avoiding and $j>i-1$.  Hence $x_1\cdots x_{i-1}x_j$ is a child of
$x_1\cdots x_{i-1}$ preceding $x_1\cdots x_i$, so $x_j\in S_G(x_1\cdots x_i)$,
contradicting $P\in\lmtpr(G,v)$.  (Vertices of $H$ over vertices already
visited in $G$, but in other sheets, may belong to $S_H$; this does not affect
the argument.)
\end{proof}

\begin{proof}[Proof of Theorem~\ref{thm:limits-hardcore}]
\emph{Connected base and connected cover.}  Let $G$ and $H$ be connected, fix
orderings as in Lemma~\ref{lem:limits-lift-pruned}, a vertex $v$ and $\tilde
v$ over it, and let $T_H=\lmtpr(H,\tilde v)$ and $T'\subseteq T_H$ the image
of $\lmtpr(G,v)$.  The subtree $T'$ is an induced subgraph of $T_H$ (a
connected subgraph of a tree is induced).  Let $0\le r<r_H$.  By
Lemma~\ref{lem:limits-one-root}(i), $r\ones_{T_H}\in\lmtR(T_H)$; by the
down-set property and the section statement of
Theorem~\ref{thm:limits-ss}(b), $r\ones_{T'}\in\lmtR(T')$; as $T'\cong
\lmtpr(G,v)$, Lemma~\ref{lem:limits-one-root}(ii) gives $r<r_G$.  Hence
$r_H\le r_G$.

\emph{General case.}  A component of $H$ is mapped into one component $G_i$
of $G$, and the restriction of $\cov$ to $\cov^{-1}(G_i)$ is a cover of the
connected graph $G_i$.  By Lemma~\ref{lem:components}, applied to these
restrictions, every component of $H$ is a connected cover of a component of
$G$, and by hypothesis every component of
$G$ is covered by some component of $H$.  Let $G_0$ be a component with
$r_{G_0}=r_G$ and $H_0$ a component of $H$ over $G_0$.  Then
$r_H\le r_{H_0}\le r_{G_0}=r_G$.

\emph{Equality.}  Let $G$ be connected.  For the trivial $m$-sheeted cover
$I_H=I_G^m$ and $r_H=r_G$.  Conversely, let $H_0$ be a component of $H$ with
at least two sheets.  Lemma~\ref{lem:limits-cycle-lift} gives a closed walk
$c_0c_1\cdots c_\ell$ ($\ell\ge3$) and $\tilde c_0$ over $c_0$ whose lift
$\tilde c_0\cdots\tilde c_\ell$ is a self-avoiding path in $H_0$ with
$\tilde c_\ell\ne\tilde c_0$.  Choose the orderings in $G$ so that $c_{i+1}$
is the first neighbour of $c_i$ for $0\le i\le\ell-1$; this is possible since
$c_0,\dots,c_{\ell-1}$ are distinct.  Use the pulled-back orderings on $H_0$
and the root $\tilde c_0$ over $v=c_0$.  At each step of $\tilde
c_0\cdots\tilde c_\ell$ the next vertex is the first child, so all sets
$S_{H_0}$ along this path are empty and the path lies in
$T_{H_0}=\lmtpr(H_0,\tilde c_0)$.  Its projection is not self-avoiding, so it
is not a lift of a node of $\lmtpr(G,c_0)$: the image $T'$ of
Lemma~\ref{lem:limits-lift-pruned} is a proper subtree of $T_{H_0}$.

Put $\bar r=r_{H_0}>0$.  By Lemma~\ref{lem:limits-one-root}(i),
$s\ones_{T_{H_0}}\in\lmtR(T_{H_0})$ for $s<\bar r$, so $\bar
r\ones_{T_{H_0}}\in\overline{\lmtR(T_{H_0})}$; its support is the whole tree,
which is connected.  The vector $\bar r\ones_{T'}$ (extended by $0$) is
smaller and strictly smaller at the nodes outside $T'$, so $\bar
r\ones_{T'}\in\lmtR(T_{H_0})$ by Theorem~\ref{thm:limits-ss}(c).  Since
$\lmtR(T_{H_0})$ is open in $[0,\infty)^{V(T_{H_0})}$, there is $\delta>0$
with $(\bar r+\delta)\ones_{T'}\in\lmtR(T_{H_0})$, hence $(\bar
r+\delta)\ones_{T'}\in\lmtR(T')$ by Theorem~\ref{thm:limits-ss}(b).
Lemma~\ref{lem:limits-one-root}(ii) for the connected graph $G$ gives $\bar
r+\delta<r_G$.  Therefore $r_H\le r_{H_0}<r_G$.
\end{proof}

\begin{remark}
Scott and Sokal \cite[Example~8.4]{ScottSokal05} compare the threshold of a
periodic strip with that of $\Z^2$ by embedding its pruned tree into the
pruned tree of $\Z^2$, lifting paths to the universal cover.
Theorem~\ref{thm:limits-hardcore} applies the same idea to finite covers;
the equality case is the additional observation that a cycle whose lift does
not close produces a node outside the image.
\end{remark}

\subsection{Matching polynomials}\label{sec:limits-matching}

Now graphs may again have multiple edges (but no loops).  Let $X=(V,E)$ be a
graph with edge weights $\kappa=(\kappa_e)_{e\in E}\in(0,\infty)^E$.  A
\emph{matching} is a set $M\subseteq E$ of edges no two of which share an
endpoint (parallel edges are distinct edges, and two of them never form a
matching).  The \emph{weighted matching polynomial} is
\[
  \lmtmu_\kappa(X,x)=\sum_{M}(-1)^{\abs M}\kappa^M x^{\abs V-2\abs M},
  \qquad \kappa^M=\prod_{e\in M}\kappa_e ,
\]
with $\lmtmu_\kappa(\emptyset,x)=1$.  We omit $\kappa$ when it is clear.
Sorting matchings by whether they cover a vertex $v$, and if so by the edge
covering it,
\begin{equation}\label{eq:limits-mu-rec}
  \lmtmu(X)=x\,\lmtmu(X-v)-\sum_{e=vu}\kappa_e\,\lmtmu(X-v-u),
\end{equation}
the sum over the edges at $v$, counted with multiplicity.  For disjoint
unions $\lmtmu(X_1\sqcup X_2)=\lmtmu(X_1)\lmtmu(X_2)$, and $\lmtmu(X,-x)=
(-1)^{\abs V}\lmtmu(X,x)$.

The \emph{path tree} $T(X,v)$ has as nodes the self-avoiding paths from $v$
(sequences of vertices and edges, so parallel edges give different nodes,
including the path of length $0$), the parent of a path being obtained by
deleting its last edge and vertex; the tree edge from $P$ to $P,e,y$ has the
weight $\kappa_e$.  It is a finite tree.  For a forest $F$ with positive edge
weights let $A_F$ be the symmetric matrix indexed by $V(F)$ with entry
$\sqrt{\kappa_f}$ for each edge $f$ and $0$ otherwise, and let
$\lambda_{\max}$ denote the largest eigenvalue of a real symmetric matrix.

\begin{lemma}\label{lem:limits-forest}
For a forest $F$ with positive edge weights,
$\det(xI-A_F)=\lmtmu_\kappa(F,x)$.
\end{lemma}

\begin{proof}
In the permutation expansion of $\det(xI-A_F)$ a permutation contributes only
if each of its cycles of length at least two follows edges of $F$; since $F$
has no cycles, these are transpositions of the two ends of edges, forming a
matching $M$.  Such a permutation has sign $(-1)^{\abs M}$ and contributes
$(-1)^{\abs M}\prod_{f\in M}(-\sqrt{\kappa_f})^2\,x^{\abs V-2\abs M}
=(-1)^{\abs M}\kappa^Mx^{\abs V-2\abs M}$.
\end{proof}

\begin{lemma}[Perron--Frobenius for symmetric matrices]\label{lem:limits-perron}
Let $A$ be a real symmetric matrix with nonnegative entries, indexed by a
finite set $U$, such that the graph on $U$ with edges $\{u,u'\}$ for
$A_{uu'}>0$ is connected.  Then $\lambda_{\max}(A)$ is a simple eigenvalue
with an eigenvector whose entries are all positive.  If $\emptyset\ne
U'\subseteq U$ and $A'$ is the principal submatrix indexed by $U'$, then
$\lambda_{\max}(A')\le\lambda_{\max}(A)$, with strict inequality if
$U'\ne U$.
\end{lemma}

\begin{proof}
Write $\lambda=\lambda_{\max}(A)=\max_{\abs y=1}y^{\top}Ay$; the maximizers
are exactly the unit eigenvectors for $\lambda$.  For a unit eigenvector $y$,
$\abs y^{\top}A\abs y\ge y^{\top}Ay$ because $A\ge0$, so $\abs y$ (taken
entrywise) is also a maximizer and an eigenvector.  If $\abs y$ had a zero
entry, connectedness would give $u,u'$ with $A_{uu'}>0$, $\abs y_u=0<\abs
y_{u'}$, and then $0=\lambda\abs y_u=(A\abs y)_u\ge A_{uu'}\abs y_{u'}>0$, a
contradiction.  So no eigenvector for $\lambda$ has a zero entry; as a
two-dimensional eigenspace would contain one, $\lambda$ is simple, and
$\abs y$ is a positive eigenvector.  For the second statement let $y'$ be a
unit eigenvector of $A'$ for $\lambda_{\max}(A')$ and $z$ the extension of
$\abs{y'}$ by zero.  Then $\lambda_{\max}(A)\ge z^{\top}Az\ge
{y'}^{\top}A'y'=\lambda_{\max}(A')$.  If equality holds and $U'\ne U$, then $z$
is a maximizer, hence an eigenvector for $\lambda_{\max}(A)$ with a zero
entry, which is impossible.
\end{proof}

The following facts are classical: the path tree and its relation to the
matching polynomial are due to Godsil \cite{Godsil81}, and the reality of the
roots of the matching polynomial to Heilmann and Lieb \cite{HeilmannLieb72};
for weighted graphs with multiple edges they are stated in
\cite[Section~2.1]{JungSpier25}.  We include proofs in the form needed
below.

\begin{lemma}[Path trees]\label{lem:limits-path-tree}
Let $X$ be a connected graph with positive edge weights, $v\in V(X)$ and
$T=T(X,v)$.
\begin{enumerate}[label=\textup{(\alph*)}]
\item As rational functions,
$\lmtmu(X-v)/\lmtmu(X)=\lmtmu(T-v)/\lmtmu(T)$, where $T-v$ is the forest
obtained by deleting the root.
\item $\lmtmu(X)$ divides $\lmtmu(T)$.  In particular all roots of $\lmtmu(X)$
are real.
\item The largest root $\rho_\kappa(X)$ of $\lmtmu(X)$ equals
$\lambda_{\max}(A_T)$; in particular it does not depend on $v$.
\end{enumerate}
\end{lemma}

\begin{proof}
Both (a) and (b) are proved by induction on $\abs{V(X)}$; for one vertex
$X=T$ is a single vertex.  Let $\abs{V(X)}\ge2$.  The children of the root of
$T$ correspond to the edges $e=vu$ at $v$, and the subtree $T_e$ below the
child $v,e,u$ is isomorphic, as a weighted tree, to $T(X-v,u)=T(K,u)$, where
$K$ is the component of $X-v$ containing $u$.  Thus $T-v=\bigsqcup_eT_e$, and
\eqref{eq:limits-mu-rec} at the root of $T$ gives
\[
  \frac{\lmtmu(T)}{\lmtmu(T-v)}=x-\sum_{e=vu}\kappa_e
  \frac{\lmtmu(T_e-u)}{\lmtmu(T_e)},\qquad
  \frac{\lmtmu(X)}{\lmtmu(X-v)}=x-\sum_{e=vu}\kappa_e
  \frac{\lmtmu(X-v-u)}{\lmtmu(X-v)} .
\]
The other components of $X-v$ cancel in the last quotient, which equals
$\lmtmu(K-u)/\lmtmu(K)$, and by the induction hypothesis (a) for the connected
graph $K$ this is $\lmtmu(T(K,u)-u)/\lmtmu(T(K,u))=\lmtmu(T_e-u)/\lmtmu(T_e)$.
This proves (a).  For (b), (a) gives
$\lmtmu(T)=\lmtmu(X)\,\lmtmu(T-v)/\lmtmu(X-v)$ with
$\lmtmu(T-v)=\prod_e\lmtmu(T_e)$.  Since $X$ is connected, every component $K$
of $X-v$ contains a neighbour $u_K$ of $v$; choose an edge $e_K=vu_K$ for each
$K$, these edges being distinct.  By the induction hypothesis (b),
$\lmtmu(X-v)=\prod_K\lmtmu(K)$ divides $\prod_K\lmtmu(T_{e_K})$, which divides
$\lmtmu(T-v)$.  Hence $\lmtmu(X)$ divides $\lmtmu(T)$, and the roots of
$\lmtmu(T)=\det(xI-A_T)$ (Lemma~\ref{lem:limits-forest}) are real.

(c) By (b), $\rho_\kappa(X)\le\lambda_{\max}(A_T)$.  Conversely, by Cramer's
rule and Lemma~\ref{lem:limits-forest},
$\lmtmu(T-v)/\lmtmu(T)=((xI-A_T)^{-1})_{vv}=\sum_i\psi_i(v)^2/(x-\lambda_i)$
for an orthonormal eigenbasis $(\psi_i)$ of $A_T$.  By
Lemma~\ref{lem:limits-perron} ($T$ is connected) $\lambda_{\max}(A_T)$ is
simple with a positive eigenvector, so this rational function has a pole at
$\lambda_{\max}(A_T)$ with residue $\psi(v)^2>0$.  By (a) it equals
$\lmtmu(X-v)/\lmtmu(X)$, so $\lmtmu(X)$ vanishes at $\lambda_{\max}(A_T)$.
\end{proof}

For a disconnected graph $X$ the roots of $\lmtmu(X)$ are those of its
components, hence real, and $\rho_\kappa(X)$ is the maximum over the
components.  By the symmetry $\lmtmu(X,-x)=\pm\lmtmu(X,x)$, $\rho_\kappa(X)$
is the largest absolute value of a root.  If $X$ has an edge $f$, then
$\rho_\kappa(X)\ge\sqrt{\kappa_f}>0$: in the path tree of an endpoint of $f$
the unit vector with entries $2^{-1/2}$ on the root and the child along $f$
gives $y^{\top}A_Ty=\sqrt{\kappa_f}$.

\begin{theorem}[Largest root of the matching polynomial]\label{thm:limits-matching}
Let $G$ be a connected graph with edge weights $\kappa\in(0,\infty)^E$, and
let $\cov\colon H\to G$ be a finite cover with the pulled-back weights.
\begin{enumerate}[label=\textup{(\roman*)}]
\item $\rho_\kappa(H)\ge\rho_\kappa(G)$, with equality for the trivial cover.
\item If $G$ is not a tree and $H$ has a connected component with at least
two sheets, then $\rho_\kappa(H)>\rho_\kappa(G)$.
\end{enumerate}
\end{theorem}

Since a tree has only trivial covers, (ii) says that for a connected base
equality holds exactly for the trivial covers.

\begin{proof}
(i) Let $H'$ be a component of $H$; by Lemma~\ref{lem:components} it is a
connected cover of $G$.  Fix $v\in V(G)$ and $\tilde v\in V(H')$ over $v$.
Lifting self-avoiding paths from $\tilde v$ is an injective map from the nodes
of $T(G,v)$ to those of $T(H',\tilde v)$ that preserves the root, the parent
relation and the weights; its image $T'$ is a subtree containing the root,
hence an induced subgraph, and $A_{T(G,v)}$ is the principal submatrix of
$A_{T(H',\tilde v)}$ indexed by $T'$.  By Lemmas~\ref{lem:limits-perron}
and~\ref{lem:limits-path-tree}(c), $\rho(G)\le\rho(H')$, and $\rho(H)$ is the
maximum of $\rho(H')$ over the components.  For the trivial $m$-sheeted cover
$\lmtmu(H)=\lmtmu(G)^m$.

(ii) Let $H_0$ be a component with at least two sheets, and take $c_0$,
$\tilde c_0$ and the lifted path from Lemma~\ref{lem:limits-cycle-lift}.  This
path is a node of $T(H_0,\tilde c_0)$; its projection is not self-avoiding, so
it is not in the image of $T(G,c_0)$.  Thus the image is a proper subtree, and
Lemmas~\ref{lem:limits-perron} and~\ref{lem:limits-path-tree}(c) give
$\rho(G)<\rho(H_0)\le\rho(H)$.
\end{proof}

If $G$ is disconnected and every component of $G$ is covered, then (i)
applied to a component $G_0$ with $\rho(G_0)=\rho(G)$ and a component of $H$
over it gives $\rho(H)\ge\rho(G)$.

\begin{remark}[Line graphs]\label{rem:limits-line-graph}
For a simple graph $X$ with unit weights, the matchings of size $k$, whose
number we denote by $m_k$, are the independent $k$-sets of the line graph
$L(X)$, so
$\lmtmu_1(X,x)=x^{\abs{V(X)}}I_{L(X)}(-x^{-2})$.  As the roots of
$I_{L(X)}(y)=\sum_km_ky^k$ are the numbers $-\lambda^{-2}$ for the nonzero
roots $\lambda$ of $\lmtmu_1(X)$, one has $r_{L(X)}=\rho_1(X)^{-2}$ when $X$
has an edge.  A cover $H\to G$ of simple graphs induces a cover $L(H)\to L(G)$:
the neighbours of $\tilde e=\tilde x\tilde y$ in $L(H)$ are the other edges at
$\tilde x$ and the other edges at $\tilde y$, two disjoint sets that the cover
maps bijectively onto the corresponding disjoint sets for $e=xy$.  For simple
graphs and unit weights, Theorem~\ref{thm:limits-matching} is therefore also a
consequence of Theorem~\ref{thm:limits-hardcore}.  The direct proof above
covers weights and multiple edges, for which $L(H)\to L(G)$ need not be a
cover.
\end{remark}

\subsection{The weak coupling limit}\label{sec:limits-weak}

We now return to the Ising model.  This subsection describes the limit
$\bJ\to0$ along a ray; an explicit range of weak couplings in which
Conjecture~\ref{conj:main} holds is Theorem~\ref{thm:E}(ii), proved in
Section~\ref{sec:strong}, and it is a different statement.  For a graph $X$
and $F\subseteq E(X)$ let $\partial F$ be the set of vertices of odd degree in
$(V(X),F)$; $\abs{\partial F}$ is even.

\begin{lemma}[High-temperature expansion]\label{lem:limits-ht}
Let $X$ be a graph with $N$ vertices and couplings $J_e\ge0$, and put
$w_e=\tanh J_e$,
\[
  E_k=\sum_{F\subseteq E:\ \abs{\partial F}=2k}\ \prod_{e\in F}w_e ,\qquad
  Q_X(u)=\sum_{k\ge0}E_ku^k .
\]
Then for every $t\in\C$ with $\cos t\ne0$
\begin{equation}\label{eq:limits-ht}
  \ZZ_X(it\ones)=2^N\prod_{e\in E}\cosh J_e\,(\cos t)^N\,Q_X(-\tan^2t).
\end{equation}
All roots of $Q_X$ are negative real numbers.  If some $J_e>0$, then $Q_X$ is
not constant, $\tz_X<\pi/2$, and $\tan^2\tz_X=\abs{u_1}$, where $u_1$ is the
root of $Q_X$ of smallest absolute value.
\end{lemma}

\begin{proof}
Write $e^{J_e\sigma_u\sigma_v}=\cosh J_e(1+w_e\sigma_u\sigma_v)$ and
$e^{it\sigma_v}=\cos t+i\sigma_v\sin t$, and expand the product over edges as
a sum over $F\subseteq E$.  For fixed $F$, the sum over $\sigma_v=\pm1$ of
$\sigma_v^{d_F(v)}(\cos t+i\sigma_v\sin t)$ is $2\cos t$ if the degree
$d_F(v)$ is even and $2i\sin t$ if it is odd.  Hence
\[
  \ZZ_X(it\ones)=2^N\prod_e\cosh J_e\sum_{F}\prod_{e\in F}w_e\,
  (\cos t)^{N-\abs{\partial F}}(i\sin t)^{\abs{\partial F}},
\]
and $i^{\abs{\partial F}}=(-1)^{\abs{\partial F}/2}$ gives
\eqref{eq:limits-ht}.  The coefficients satisfy $E_k\ge0$ and $E_0\ge1$
(from $F=\emptyset$), so $Q_X(0)>0$ and $Q_X(1)>0$.  Let $u$ be a root of
$Q_X$; then $u\ne1$, so $-u\ne-1$ and there is $\tau\in\C\setminus\{\pm i\}$
with $\tau^2=-u$, and $t\in\C$ with $\cos t\ne0$ and $\tan t=\tau$.  By
\eqref{eq:limits-ht}, $\ZZ_X(it\ones)=0$, and Corollary~\ref{cor:real-zeros}
(with $\lam=\ones$) shows that $it$ is imaginary, that is, $t\in\R$.  Hence
$u=-\tan^2t\le0$, and $u\ne0$.  If $J_f>0$, the set $F=\{f\}$ has
$\abs{\partial F}=2$ (there are no loops), so $E_1\ge\tanh J_f>0$ and $Q_X$
has a root.  For $t\in[0,\pi/2)$ the map $t\mapsto-\tan^2t$ is a decreasing
bijection onto $(-\infty,0]$ and $\cos t>0$, so by \eqref{eq:limits-ht} the
smallest positive zero of $t\mapsto\ZZ_X(it\ones)$ in $[0,\pi/2)$ is
$\arctan\sqrt{\abs{u_1}}$, and $\tz_X$ equals it.
\end{proof}

Fix weights $\kappa\in(0,\infty)^E$ and, for $0<\varepsilon<1/\max_e\kappa_e$,
the couplings
\[
  J_e(\varepsilon)=\artanh(\varepsilon\kappa_e),\qquad\text{that is,}\qquad
  \tanh J_e=\varepsilon\kappa_e .
\]
On covers and subgraphs the weights and couplings are pulled back, so the same
$\varepsilon$ is used.  Write $\tz_X(\varepsilon)$ for the first zero and
$\theta_X(\varepsilon)=2\tz_X(\varepsilon)$ for the corresponding angle in the
activity $z=e^{2h}$.

\begin{proposition}[Weak coupling limit]\label{prop:limits-weak-coupling}
\begin{enumerate}[label=\textup{(\roman*)}]
\item Let $X$ be a graph with at least one edge and weights
$\kappa\in(0,\infty)^{E(X)}$.  Then
\[
  \lim_{\varepsilon\to0^+}\varepsilon\tan^2\tz_X(\varepsilon)
  =\lim_{\varepsilon\to0^+}\varepsilon\tan^2\tfrac{\theta_X(\varepsilon)}2
  =\rho_\kappa(X)^{-2},
\]
equivalently $\tz_X(\varepsilon)=\pi/2-\rho_\kappa(X)\sqrt\varepsilon+
o(\sqrt\varepsilon)$.
\item Let $G$ be a connected graph that is not a tree, with weights
$\kappa\in(0,\infty)^E$.  There are $\varepsilon_0>0$ and $c>0$, depending
only on $G$ and $\kappa$, such that for $0<\varepsilon<\varepsilon_0$ and
every nontrivial finite cover $H\to G$, whatever its number of sheets,
\[
  \tz_H(\varepsilon)\le\tz_G(\varepsilon)-c\sqrt\varepsilon .
\]
In particular Conjecture~\ref{conj:main}, including the equality case, holds
for $G$ with the couplings $\bJ(\varepsilon)$, $0<\varepsilon<\varepsilon_0$.
\end{enumerate}
\end{proposition}

\begin{proof}
(i) Let $N=\abs{V(X)}$ and $m_k=\sum_{\abs M=k}\kappa^M$, the sum over
matchings of size $k$.  If $\abs{\partial F}=2k$, every vertex of $\partial F$
has degree at least one in $F$, so $2\abs F\ge\sum_vd_F(v)\ge2k$, with
equality if and only if every vertex has $d_F(v)\le1$, that is, $F$ is a
matching of size $k$.  With $w_e=\varepsilon\kappa_e$ this gives
$E_k=\varepsilon^k\bigl(m_k+\varepsilon r_k(\varepsilon)\bigr)$ with
polynomials $r_k$.  Hence
\[
  \widehat Q_\varepsilon(y):=Q_X(y/\varepsilon)
  =\sum_{0\le k\le N/2}\bigl(m_k+\varepsilon r_k(\varepsilon)\bigr)y^k
  \ \longrightarrow\ \widehat\mu(y):=\sum_km_ky^k
  \qquad(\varepsilon\to0^+),
\]
coefficientwise with bounded degree, hence uniformly on compact subsets of
$\C$.  The roots of $\widehat Q_\varepsilon$ are $\varepsilon u$ for the roots
$u$ of $Q_X$; by Lemma~\ref{lem:limits-ht} they are negative, and the one of
smallest absolute value is $\varepsilon u_1(\varepsilon)$, where
$\abs{u_1(\varepsilon)}=\tan^2\tz_X(\varepsilon)$.  On the other hand
$\lmtmu_\kappa(X,x)=x^N\widehat\mu(-x^{-2})$, and $\widehat\mu(0)=1$.  So the
roots of $\widehat\mu$ are the numbers $-\lambda^{-2}$ for the nonzero roots
$\lambda$ of $\lmtmu_\kappa(X)$, which are real; $\widehat\mu$ has a root
since $m_1>0$, and its root of smallest absolute value is
$y_*=-\rho_\kappa(X)^{-2}$, because $\rho_\kappa(X)>0$ is the largest absolute
value of a root of $\lmtmu_\kappa(X)$.  Let $\delta>0$ be smaller than
$\abs{y_*}$ and than the distance from $y_*$ to the other roots of
$\widehat\mu$.  Then $\widehat\mu$ has no zero on the disc
$\abs y\le\abs{y_*}-\delta$ and exactly one zero, of positive multiplicity,
inside the circle $\abs{y-y_*}=\delta$, and none on it.  By Hurwitz's theorem,
for small $\varepsilon$, $\widehat Q_\varepsilon$ has no zero in
$\abs y\le\abs{y_*}-\delta$ and has a zero in $\abs{y-y_*}<\delta$.  Since all
zeros of $\widehat Q_\varepsilon$ are negative reals,
$\abs{\varepsilon u_1(\varepsilon)}\in(\abs{y_*}-\delta,\abs{y_*}+\delta)$.
Hence $\varepsilon\tan^2\tz_X(\varepsilon)\to\rho_\kappa(X)^{-2}$.  Then
$\cot\tz_X(\varepsilon)=\sqrt\varepsilon\,(\rho_\kappa(X)+o(1))$, and
$\pi/2-\tz_X=\arctan(\cot\tz_X)$ gives the second form.

(ii) Let $n=\abs{V(G)}$ and let $\Delta$ be the maximum degree of $G$,
counting parallel edges.  Let $H\to G$ be a nontrivial finite cover, and
$H_0$ a component with at least two sheets; by Lemma~\ref{lem:components},
$\tz_H\le\tz_{H_0}$.  Take $c_0$, $\tilde c_0\in V(H_0)$ and the lifted path
from Lemma~\ref{lem:limits-cycle-lift}, and let $B$ be the subgraph of $H_0$
induced by the vertices at distance at most $n$ from $\tilde c_0$, with the
pulled-back weights.  It is connected.  Every self-avoiding path in $G$ from
$c_0$ has length at most $n-1$, so its lift from $\tilde c_0$ lies in $B$, and
so does the lifted path of Lemma~\ref{lem:limits-cycle-lift}, which has length
$\ell\le n$.  As in the proof of Theorem~\ref{thm:limits-matching}, $T(G,c_0)$
is isomorphic to a proper subtree of $T(B,\tilde c_0)$, and
Lemmas~\ref{lem:limits-perron} and~\ref{lem:limits-path-tree}(c) give
$\rho_\kappa(B)>\rho_\kappa(G)$.

The graph $B$ has at most $1+\Delta+\dots+\Delta^n$ vertices, all of degree at
most $\Delta$, and its vertices and edges are labelled by the vertices and
edges of $G$ through the covering map; the weights of $B$ are determined by
the edge labels.  Hence the weighted graphs $B$ that arise in this way, from
all nontrivial covers of $G$ with any number of sheets, belong to a finite set
$\mathcal B$ of isomorphism types, and
\[
  d_*=\min_{B\in\mathcal B}\bigl(\rho_\kappa(B)-\rho_\kappa(G)\bigr)>0 .
\]
By (i), applied to the finitely many graphs in $\mathcal B\cup\{G\}$, there is
$\varepsilon_0\in(0,1/\max_e\kappa_e]$ such that
$\abs{(\pi/2-\tz_X(\varepsilon))/\sqrt\varepsilon-\rho_\kappa(X)}<d_*/4$ for
all these $X$ and all $0<\varepsilon<\varepsilon_0$.  Then
\[
  \tz_G(\varepsilon)-\tz_B(\varepsilon)\ge
  \bigl(\rho_\kappa(B)-\rho_\kappa(G)-d_*/2\bigr)\sqrt\varepsilon
  \ge\tfrac{d_*}2\sqrt\varepsilon .
\]
Finally, setting the couplings of the edges of $H_0$ outside $B$ to zero does
not decrease the first zero (Theorem~\ref{thm:cjn}), and the resulting graph
is $B$ together with isolated vertices.  An isolated vertex has first zero
$\pi/2$ and $\tz_B<\pi/2$ by Lemma~\ref{lem:limits-ht}, so by
Lemma~\ref{lem:components} $\tz_{H_0}(\varepsilon)\le\tz_B(\varepsilon)$.
Altogether $\tz_H\le\tz_{H_0}\le\tz_B\le\tz_G-c\sqrt\varepsilon$ with
$c=d_*/2$.  For trivial covers $\ZZ_H=\ZZ_G^m$ and $\tz_H=\tz_G$.
\end{proof}

\begin{remark}\label{rem:limits-weak}
(a) The same proof applies to the couplings $J_e=\varepsilon\kappa_e$: then
$w_e=\varepsilon\kappa_e\,g(\varepsilon\kappa_e)$ with $g(s)=\tanh(s)/s$
analytic and $g(0)=1$, so again $E_k=\varepsilon^k(m_k+O(\varepsilon))$.

(b) Conversely, Proposition~\ref{prop:limits-weak-coupling}(i) shows that the
inequality $\rho_\kappa(H)\ge\rho_\kappa(G)$ of
Theorem~\ref{thm:limits-matching} is a necessary condition for
Conjecture~\ref{conj:main}: if $\tz_H(\varepsilon)\le\tz_G(\varepsilon)$ for
all small $\varepsilon$, multiplying $\tan^2$ of both sides by $\varepsilon$
and letting $\varepsilon\to0^+$ gives $\rho_\kappa(H)^{-2}\le
\rho_\kappa(G)^{-2}$.

(c) At the other end, for uniform couplings $J_e=J\to\infty$ on a connected
graph $X$ with $N\ge2$ vertices, $\ZZ_X(it\ones)e^{-J\abs E}\to2\cos(Nt)$
locally uniformly (every configuration other than the two constant ones has a
disagreeing edge), so $\tz_X\to\pi/(2N)$ by Hurwitz's theorem and
Corollary~\ref{cor:real-zeros}; since a connected $m$-sheeted cover has $mN$
vertices, Conjecture~\ref{conj:main} holds for each fixed bound on the number
of sheets once $J$ is large enough.  Theorem~\ref{thm:E}(i) gives an explicit
range of strong couplings that is uniform in the number of sheets.
\end{remark}

\subsection{Why the ferromagnetic case is different}\label{sec:limits-ferro}

In this subsection the formula \eqref{eq:Z} is used for arbitrary real
couplings $J_e$.

\begin{lemma}[Occupation variables]\label{lem:limits-occupation}
For every graph $G$, real couplings $\bJ$ and complex fields $\bh$,
\begin{equation}\label{eq:limits-occupation}
  \ZZ_G(\bh)=\exp\Bigl(\sum_eJ_e-\sum_vh_v\Bigr)
  \sum_{S\subseteq V}\ \prod_{v\in S}w_v\prod_{e\in E(S)}e^{4J_e},
  \qquad w_v=\exp\Bigl(2h_v-2\sum_{e\ni v}J_e\Bigr),
\end{equation}
where $E(S)$ is the set of edges with both endpoints in $S$ and the sum over
$e\ni v$ counts the edges at $v$ with multiplicity.
\end{lemma}

\begin{proof}
Put $n_v=(1+\sigma_v)/2\in\{0,1\}$ and $S=\{v:n_v=1\}$.  Then
$\sigma_u\sigma_v=4n_un_v-2n_u-2n_v+1$ and $h_v\sigma_v=2h_vn_v-h_v$; collect
the terms linear in $n_v$.
\end{proof}

Fix activities $w_v\in\C\setminus\{0\}$ and choose
$h_v=\tfrac12\log w_v+\sum_{e\ni v}J_e$ for some branch of the logarithm.
Letting all $J_e\to-\infty$, the factors $e^{4J_e}$ tend to $0$, and by
\eqref{eq:limits-occupation} the normalized partition function
$\exp(-\sum_eJ_e+\sum_vh_v)\ZZ_G(\bh)$ tends to the multivariate independence
polynomial of the underlying simple graph, coefficientwise in $\lmtw$.  Under a
cover the couplings and fields pull back, and so do the activities, since the
cover preserves the edges at each vertex.  The first negative zero $-r_G$
corresponds to fields with $\im h_v=\pi/2$ and
$\re h_v=\tfrac12\log r+\sum_{e\ni v}J_e$.  In this sense
Theorem~\ref{thm:limits-hardcore} is the analogue of
Conjecture~\ref{conj:main} in a limit of strong antiferromagnetic couplings.

\paragraph{The cross ratio.}
For an edge $e=uv$, the factor $\exp(J_e\sigma_u\sigma_v)$, as a function
$\phi_e(n_u,n_v)$ of the occupation variables, has the cross ratio
\[
  \frac{\phi_e(0,0)\,\phi_e(1,1)}{\phi_e(0,1)\,\phi_e(1,0)}=e^{4J_e},
\]
and multiplying $\phi_e$ by nonzero single-site factors $a(n_u)b(n_v)$, which
is all that a redistribution of the fields does, leaves the cross ratio
unchanged.  The hard-core edge factor $1-n_un_v$ has cross ratio $0$.  Thus
the route above, adjusting the fields and passing to a limit of the
couplings, reaches the hard-core model only when $e^{4J_e}\to0$, that is,
$J_e\to-\infty$.  For ferromagnetic couplings $J_e>0$ the cross ratio exceeds
$1$ (and $J_e\to+\infty$ forbids disagreeing edges instead, as in
Remark~\ref{rem:limits-weak}(c)).  Hence Conjecture~\ref{conj:main} cannot be
obtained from Theorem~\ref{thm:limits-hardcore} along this limit.  We do not
claim anything about other ways of relating the two statements.

On a bipartite graph with parts $A$ and $B$, the substitution
$\sigma_v\mapsto-\sigma_v$ for $v\in B$ turns couplings $J_e$ into $-J_e$ and
fields $h_v$ into $-h_v$ on $B$, so antiferromagnetic couplings become
ferromagnetic.  At the fields above with $w_v=-r$, the resulting fields are
$\tfrac12\log r+\sum_{e\ni v}J_e+i\pi/2$ on $A$ and its negative on $B$.  The
imaginary parts agree modulo $\pi$ (a shift of $h_v$ by $i\pi$ only changes
the sign of $\ZZ_G$), but for large $\abs{J_e}$ the real parts at the
non-isolated vertices are nonzero and of opposite signs on the two sides.
This lies outside the setting of Conjecture~\ref{conj:main}, in which the
field is purely imaginary along a common direction.

\paragraph{Tree representations for complex fields.}
The proof of Theorem~\ref{thm:limits-hardcore} rests on two features of the
pruned tree: the vertices that would close a cycle are removed (``spurned''),
and by Lemma~\ref{lem:limits-lift-pruned} removal in $G$ implies removal in
the cover, so that the tree of $G$ is a subtree of the tree of $H$ with the
same activities; the region $\lmtR$ is monotone under passing to subtrees.
For the complex Ising model on a connected graph with a uniform coupling,
Peters and Regts
\cite[Section~4]{PetersRegts20} express the ratio of the partition functions
with the spin at a root fixed to its two values as the corresponding ratio on
a tree of self-avoiding walks from the root, in which the walks that close a
cycle are kept as leaves whose spin is fixed, the value depending on an
ordering of the edges, while the other vertices carry the common complex
activity.  Under a cover, a walk that closes a cycle in $G$ may lift to a walk
that does not close in $H$; then a leaf with a fixed spin in the tree of $G$
corresponds to the root of a free subtree in the tree of $H$.  The two trees
therefore differ in their boundary conditions, not only by the addition of
subtrees.  To compare first zeros one would have to control the complex
ratios that result from replacing leaves of either fixed value by free
subtrees, and the cancellations that may occur when passing from the ratio
back to the partition function.  We do not know how to do this up to the
first zero, and the argument of Section~\ref{sec:limits-hardcore} does not
extend directly.

\providecommand{\eqvW}{\textup{(W)}}
\providecommand{\eqvWdir}{\textup{(W$_{\mathrm{dir}}$)}}
\providecommand{\eqvWthree}{\textup{(W$_{3}$)}}
\providecommand{\eqvWm}{\textup{(W$_{m}$)}}
\providecommand{\eqvz}{\mathbf z}

\section{Reductions of the conjecture}\label{sec:equiv}

The equivalences in this section between the conjecture and other statements
(Theorems~\ref{thm:equiv-directions}, \ref{thm:equiv-degree-three}
and~\ref{thm:equiv-restoration}) are equivalences between \emph{universal}
statements, quantified over all base graphs, all couplings and all covers
(possibly with the number of sheets fixed).  They are not equivalences for a
fixed base graph: in each reduction a counterexample over a base $G$ is
transported to a counterexample over a different base, obtained from $G$ by
attaching pendant edges, by replacing vertices by paths, or by passing to an
intermediate cover.  Moreover, the reductions that pass through limits concern
the \emph{weak} inequality $\tz_H\le\tz_G$; limits do not preserve strict
inequalities, and the equality clause of Conjecture~\ref{conj:main} is not
transported by them.  Strict counterexamples $\tz_H>\tz_G$, on the other hand,
are transported, since a strict inequality survives small perturbations.

We use the following names.  In each of them $G$ ranges over connected graphs,
$\bJ$ over $(0,\infty)^E$, and $\cov\colon H\to G$ over finite covers with the
pulled-back couplings; $H$ need not be connected.
\begin{description}[font=\normalfont,leftmargin=3.6em,style=nextline]
\item[\eqvW] $\tz_H\le\tz_G$ for all $G,\bJ,H$.
\item[\eqvWdir] $\tz_H(\cov^*\lam)\le\tz_G(\lam)$ for all $G,\bJ,H$ and all
  field directions $\lam\in[0,\infty)^V\setminus\{0\}$.
\item[\eqvWthree] $\tz_H\le\tz_G$ for all $G,\bJ,H$ such that $G$ is simple,
  bipartite and of maximum degree at most three.
\item[\eqvWm] for a fixed integer $m\ge1$: $\tz_H\le\tz_G$ for all $G,\bJ$ and
  all $m$-sheeted covers $H\to G$, connected or not.
\end{description}
Conjecture~\ref{conj:main} is \eqvW{} together with the equality clause.  By
Lemma~\ref{lem:components}, \eqvW{} is unchanged if only connected covers are
allowed, because $\tz_H$ is the minimum of $\tz$ over the components of $H$,
each of which is a cover of $G$.

\subsection{First zeros of limits}

For $g$ an entire function we write
$\tau(g)=\inf\{t>0:\ g(it)=0\}\in(0,\infty]$ whenever $g(0)\ne0$.  Thus
$\tau(s\mapsto\ZZ_X(s\lam))=\tz_X(\lam)$ for every graph $X$ and direction
$\lam$.

\begin{lemma}[First zeros of limits]\label{lem:equiv-hurwitz}
Let $f$ and $f_n$ $(n\ge1)$ be entire functions with $f_n\to f$ uniformly on
compact subsets of $\C$.  Assume that $f(0)\ne0$, that $T=\tau(f)<\infty$, and
that every zero of every $f_n$ lies on the imaginary axis.  Then
$\tau(f_n)\to T$ (here $\tau(f_n)$ is defined for all large $n$, since
$f_n(0)\to f(0)\ne0$); in particular $\tau(f_n)<\infty$ for all large $n$.
\end{lemma}

\begin{proof}
Let $0<\varepsilon<T$.  The function $t\mapsto f(it)$ has no zero on the
compact interval $[0,T-\varepsilon]$, so $\delta=\min_{0\le t\le T-\varepsilon}
\abs{f(it)}>0$.  For $n$ so large that $\abs{f_n-f}<\delta$ on this segment of
the imaginary axis, $f_n(it)\ne0$ for $0\le t\le T-\varepsilon$, hence
$\tau(f_n)>T-\varepsilon$.

Since $f\not\equiv0$, the zero $iT$ of $f$ is isolated; choose
$0<r<\varepsilon$ such that $f$ has no zero on the circle $\abs{s-iT}=r$.  By
Hurwitz's theorem, $f_n$ has a zero $s_n$ with $\abs{s_n-iT}<r$ for all large
$n$.  By assumption $s_n=it_n$ with $t_n$ real, and $\abs{t_n-T}<r<T$ gives
$t_n>0$.  Hence $\tau(f_n)\le t_n<T+\varepsilon$ for all large $n$.
\end{proof}

We shall apply the lemma to $f_n(s)=c_n\ZZ_{X_n}(s\mu_n)$ with constants
$c_n>0$, graphs $X_n$ with nonnegative couplings and directions $\mu_n$; the
hypothesis on the zeros then holds by Corollary~\ref{cor:real-zeros}.

\subsection{Field directions}

\begin{theorem}[All field directions]\label{thm:equiv-directions}
Statements \eqvW{} and \eqvWdir{} are equivalent.  More precisely, suppose that
$G$ is connected with couplings $\bJ\in(0,\infty)^E$, that $\cov\colon H\to G$
is a finite cover and that $\lam$ is a direction with
$\tz_H(\cov^*\lam)>\tz_G(\lam)$.  Then there are a connected graph $G'$
obtained from $G$ by attaching pendant edges, couplings
$\bJ'\in(0,\infty)^{E(G')}$ extending $\bJ$, and a cover $H'\to G'$ extending
$\cov$, with the same number of sheets and with $H'$ connected if and only if
$H$ is, such that $\tz_{H'}>\tz_{G'}$.
\end{theorem}

The base $G'$ of the transported counterexample is not $G$, so the theorem does
not say that \eqvW{} for one fixed base implies \eqvWdir{} for the same base.
It concerns the weak inequality only.

\begin{proof}
\eqvWdir{} implies \eqvW{} by taking $\lam=\ones$.  For the converse we treat
directions of increasing generality.  Throughout, $G$, $\bJ$ and
$\cov\colon H\to G$ are fixed, $H$ carries the pulled-back couplings, and for a
direction $\mu$ on $G$ we use $\cov^*\mu$ on $H$.

\emph{Step 1: positive integer directions.}  Let $\mathbf k\in\{1,2,\dots\}^V$.
For $K>0$ let $G^{(K)}$ be the graph obtained from $G$ by attaching to each
vertex $v$ exactly $k_v-1$ new pendant vertices, each joined to $v$ by an edge
of coupling $K$.  Let $H^{(K)}$ be obtained from $H$ in the same way, attaching
$k_{\cov(x)}-1$ pendant edges of coupling $K$ at each vertex $x$ of $H$.
Extending $\cov$ by a bijection between the pendant vertices at $x$ and those
at $\cov(x)$ gives a covering map $H^{(K)}\to G^{(K)}$: at $x$ the pendant
edges correspond bijectively, and a pendant vertex has a single edge.  It has
the same number of sheets as $\cov$, its couplings are pulled back, $G^{(K)}$ is
connected, and $H^{(K)}$ is connected if and only if $H$ is.

For a pendant vertex $\ell$ attached to $x$, with spin $s$ and field $h$,
\[
  \sum_{s=\pm1}e^{K\sigma_x s+hs}=2\cosh(K+h\sigma_x)
  =e^{K+h\sigma_x}\bigl(1+e^{-2K-2h\sigma_x}\bigr),
\]
because $K\sigma_xs+hs=\sigma_xs(K+h\sigma_x)$.  Summing over all pendant
spins, for $X\in\{G,H\}$ with $\mathbf k$ pulled back to $H$ and $D_X$ the
number of pendant vertices of $X^{(K)}$,
\begin{equation}\label{eq:equiv-leaves}
  e^{-KD_X}\ZZ_{X^{(K)}}(h\ones)
  =\sum_{\sigma\in\{\pm1\}^{V(X)}}w_X(\sigma)\,
  e^{h\sum_x k_x\sigma_x}\prod_{x\in V(X)}
  \bigl(1+e^{-2K}e^{-2h\sigma_x}\bigr)^{k_x-1}.
\end{equation}
As $K\to\infty$ each product tends to $1$ uniformly for $h$ in compact subsets
of $\C$, so the left-hand side tends to $\ZZ_X(h\mathbf k)$ uniformly on compact
sets.  By Lemma~\ref{lem:equiv-hurwitz} (applicable by
Corollary~\ref{cor:real-zeros}, and since $\tz_X(\mathbf k)<\infty$ by the
remark after Definition~\ref{def:first-zero}),
\[
  \tz_{G^{(K)}}\to\tz_G(\mathbf k),\qquad
  \tz_{H^{(K)}}\to\tz_H(\cov^*\mathbf k)\qquad(K\to\infty).
\]
Statement \eqvW{} applied to $H^{(K)}\to G^{(K)}$ gives
$\tz_{H^{(K)}}\le\tz_{G^{(K)}}$ for every $K$, hence
$\tz_H(\cov^*\mathbf k)\le\tz_G(\mathbf k)$ in the limit.  Conversely, if
$\tz_H(\cov^*\mathbf k)>\tz_G(\mathbf k)$, then
$\tz_{H^{(K)}}>\tz_{G^{(K)}}$ for all large $K$.

\emph{Step 2: positive rational directions.}  Every vector with positive
rational coordinates has the form $\mathbf k/q$ with $\mathbf k$ as in Step~1
and $q\in\{1,2,\dots\}$.  Since $F_X(t\,\mathbf k/q)=F_X((t/q)\mathbf k)$ we
have $\tz_X(\mathbf k/q)=q\,\tz_X(\mathbf k)$ for $X\in\{G,H\}$, so both the
inequality and its strict reversal pass between $\mathbf k$ and $\mathbf k/q$.

\emph{Step 3: arbitrary directions.}  Let $\lam\in[0,\infty)^V\setminus\{0\}$
and choose positive rational vectors $\lam^{(n)}\to\lam$.  Then
$\cov^*\lam^{(n)}\to\cov^*\lam\ne0$, and Lemma~\ref{lem:continuity} (on $G$ and
on $H$, with the couplings fixed) gives $\tz_G(\lam^{(n)})\to\tz_G(\lam)$ and
$\tz_H(\cov^*\lam^{(n)})\to\tz_H(\cov^*\lam)$.  The inequality for the
$\lam^{(n)}$ therefore passes to $\lam$.  Conversely, a strict inequality
$\tz_H(\cov^*\lam)>\tz_G(\lam)$ persists for $\lam^{(n)}$ with $n$ large, then
for the integer vector $\mathbf k=q\lam^{(n)}$ by Step~2, and finally for
$H^{(K)}\to G^{(K)}$ with $K$ large by Step~1.  This is the transported
counterexample.
\end{proof}

\subsection{Maximum degree three}

\begin{theorem}[Simple bipartite bases of maximum degree three]
\label{thm:equiv-degree-three}
Statements \eqvW{} and \eqvWthree{} are equivalent.  More precisely, let $G$ be
connected with couplings $\bJ\in(0,\infty)^E$ and let $\cov\colon H\to G$ be a
finite cover with $\tz_H>\tz_G$.  Then there are a connected, simple, bipartite
graph $G^\star$ of maximum degree at most three, couplings
$\bJ^\star\in(0,\infty)^{E(G^\star)}$ and a cover $H^\star\to G^\star$ with the
same number of sheets and the same monodromy group as $\cov$, with $H^\star$
connected if and only if $H$ is, such that $\tz_{H^\star}>\tz_{G^\star}$.  In
particular the equivalence remains true if both statements are restricted to
covers with a given number of sheets, or to connected covers.
\end{theorem}

\begin{proof}
\eqvW{} implies \eqvWthree{} trivially.  A connected graph without edges is a
single vertex, all of whose covers are trivial; so let $G$ have an edge, let
$\Delta\ge1$ be its maximum degree and put $L=2\Delta$.

\emph{Construction.}  Orient every edge of $G$ arbitrarily.  At each vertex
$v$, assign to the edges leaving $v$ distinct odd numbers in $\{1,\dots,L\}$
and to the edges entering $v$ distinct even numbers in $\{1,\dots,L\}$, their
\emph{ports} at $v$; this is possible because there are $\Delta$ numbers of
each parity and $v$ has at most $\Delta$ incident edges.  Parallel edges
receive different ports.  For $K>0$ the graph $G^\star_K$ has vertex set
$V\times\{1,\dots,L\}$; for each $v$ the path
$(v,1),(v,2),\dots,(v,L)$ with $L-1$ edges of coupling $K$; and for each edge
$e$ of $G$ from $u$ to $w$ one edge, of coupling $J_e$, between $(u,p)$ and
$(w,p')$, where $p$ is the port of $e$ at $u$ and $p'$ its port at $w$.

$G^\star_K$ is connected, since every path is connected and $G$ is connected.
Colouring $(v,i)$ by the parity of $i$, path edges join consecutive indices and
the edge of $e$ joins an odd index to an even one, so $G^\star_K$ is
bipartite.  Each vertex carries at most one edge coming from $E$, because ports
are used at most once; since $G$ has no loops this edge joins two different
paths.  Hence there are no loops, two edges coming from $E$ never join the
same pair of vertices, and a path edge (inside one path) is never parallel to
an edge coming from $E$ (between two paths): $G^\star_K$ is simple.  Every
vertex has at most two path edges and at most one edge from $E$, so the
maximum degree is at most three.

For the cover, orient every edge of $H$ as its image and give it the ports of
its image; at a vertex $x$ of $H$ over $v$, the edges leaving (entering) $x$
correspond bijectively to those leaving (entering) $v$, so the ports at $x$
are again distinct.  Define $H^\star_K$ from $H$ by the same rule, with the same
$L$, and map $(x,i)\mapsto(\cov(x),i)$, path edges to path edges and the edge of
$\tilde e$ to the edge of $\cov(\tilde e)$.  At $(x,i)$ the path edges
correspond to those at $(\cov(x),i)$, and the edge from $E(H)$ at $(x,i)$, if
any, is the unique edge at $x$ with port $i$, which the local bijection at $x$
matches with the unique edge at $\cov(x)$ with port $i$.  Thus
$H^\star_K\to G^\star_K$ is a cover with the pulled-back couplings and the same
fibre sizes.  $H^\star_K$ is connected if and only if $H$ is, since contracting
the paths recovers $H$.  If $\mathcal T$ is a spanning tree of $G$ used to label
the sheets as in Section~\ref{sec:setup-covers}, then all path edges together
with the edges coming from $\mathcal T$ form a spanning tree $\mathcal T^\star$
of $G^\star_K$; labelling $(x,i)$ by the sheet of $x$, the edges of
$G^\star_K$ outside $\mathcal T^\star$ are those coming from
$e\notin\mathcal T$, with the same permutations $\tau_e$.  So the monodromy
groups coincide.

\emph{Limit $K\to\infty$.}  Let $X\in\{G,H\}$ and let $N_X=\abs{V(X)}(L-1)$ be
the number of path edges of $X^\star_K$.  Writing each path factor as
$e^{K\sigma\sigma'}=e^K e^{K(\sigma\sigma'-1)}$,
\[
  e^{-KN_X}\ZZ_{X^\star_K}(h\ones)
  =\sum_{\sigma}\exp\Bigl(\sum_{\tilde e}J_{\tilde e}\sigma\sigma
  +h\sum_{(x,i)}\sigma_{(x,i)}\Bigr)
  \prod_{\text{path edges}}e^{K(\sigma\sigma'-1)},
\]
where the first sum in the exponent runs over the edges coming from $E(X)$.
The configurations that are constant on every path, $\sigma_{(x,i)}=s_x$,
contribute $\sum_s w_X(s)e^{Lh\sum_x s_x}=\ZZ_X(Lh\ones)$.  Every other
configuration has a factor $e^{-2K}$ and its weight is bounded by
$e^{-2K}\exp\bigl(\sum_{\tilde e}J_{\tilde e}+L\abs{V(X)}\abs{\re h}\bigr)$.
There are finitely many configurations, so
$e^{-KN_X}\ZZ_{X^\star_K}(h\ones)\to\ZZ_X(Lh\ones)$ uniformly for $h$ in
compact subsets of $\C$.  The first zero of $t\mapsto\ZZ_X(itL\ones)$ is
$\tz_X/L$, and Lemma~\ref{lem:equiv-hurwitz} gives
$\tz_{X^\star_K}\to\tz_X/L$ for $X=G$ and $X=H$.

If \eqvWthree{} holds, then $\tz_{H^\star_K}\le\tz_{G^\star_K}$ for every $K$,
and letting $K\to\infty$ gives $\tz_H\le\tz_G$; the value of $L$ is the same
for $G$ and $H$, so the factor $1/L$ does not affect the comparison.  If
$\tz_H>\tz_G$, then $\tz_{H^\star_K}>\tz_{G^\star_K}$ for all large $K$, and
$G^\star=G^\star_K$, $H^\star=H^\star_K$ are as claimed.  The construction
preserves the number of sheets and connectivity, which gives the last
sentence.
\end{proof}

\begin{remark}
Combined with Theorem~\ref{thm:equiv-directions}, the reduction also applies to
\eqvWdir{}: a strict counterexample for some direction yields, after attaching
pendant edges (which keeps the graph connected but may raise the maximum
degree) and applying Theorem~\ref{thm:equiv-degree-three}, a strict
counterexample in the common field over a simple bipartite base of maximum
degree at most three.  The class of simple bipartite graphs of maximum degree
at most three is closed under taking covers: a proper $2$-colouring pulls back,
degrees are preserved, and two parallel edges in a cover would map either to
one edge (impossible by the local bijection) or to two parallel edges.
\end{remark}

\subsection{Covers that are trivial away from one vertex}

For a vertex $v$ of $G$ and a cover $\cov\colon H\to G$, removing the fibre
$\cov^{-1}(v)$ and the edges at it gives a cover
$\cov^{-1}(G-v)\to G-v$, where $G-v$ may be disconnected.  We call this
restricted cover \emph{trivial} if every connected component of
$\cov^{-1}(G-v)$ is mapped isomorphically onto a component of $G-v$.

\begin{theorem}[Covers trivial away from one vertex]\label{thm:equiv-one-vertex}
Let $G$ be connected with couplings $\bJ\in(0,\infty)^E$, let $v\in V$, and let
$\cov\colon H\to G$ be a finite cover whose restriction over $G-v$ is trivial.
Then for every direction $\lam\in[0,\infty)^V\setminus\{0\}$,
\[
  \tz_H(\cov^*\lam)\le\tz_G(\lam),
\]
with equality if and only if the cover $\cov$ is trivial.
\end{theorem}

\begin{proof}
The inequality, and the fact that equality forces the cover to be trivial, are
Proposition~\ref{prop:setup-off-vertex}.  Conversely, if $\cov$ is trivial,
every component of $H$ is a copy of $G$ with the direction $\lam$, and
$\tz_H(\cov^*\lam)=\tz_G(\lam)$ by Lemma~\ref{lem:components}.
\end{proof}

Zero coordinates of $\lam$, including $\lambda_v=0$, are allowed.

\begin{corollary}\label{cor:equiv-apex-forest}
If $G$ is connected and has a vertex $v$ such that $G-v$ is a forest, then for
all couplings $\bJ\in(0,\infty)^E$, every finite cover $H\to G$ and every
direction $\lam$, $\tz_H(\cov^*\lam)\le\tz_G(\lam)$, with equality only for
trivial covers.
\end{corollary}

\begin{proof}
Every cover of a tree is trivial (Section~\ref{sec:setup-covers}), hence so is
every cover of a forest, component by component.  Apply
Theorem~\ref{thm:equiv-one-vertex}.
\end{proof}

For example, this applies to $K_{2,n}$ and to every graph with a vertex
whose removal leaves a forest, such as unicyclic graphs (remove a vertex of
the cycle).

\subsection{Minimal counterexamples}

\begin{proposition}[Shape of a minimal counterexample]\label{prop:equiv-minimal}
Suppose that \eqvW{} fails.  Let $m$ be the least number of sheets of a cover
$\cov\colon H\to G$ with $\tz_H>\tz_G$, where the minimum is taken over
\emph{all} connected base graphs $G$, all couplings $\bJ\in(0,\infty)^E$ and
all finite covers, and let $(G,\bJ,H)$ attain it.  Then:
\begin{enumerate}[label=\textup{(\roman*)}]
\item $H$ is connected;
\item $m\ge3$;
\item there is no factorization of $\cov$ as a composition of covers
  $H\to K\to G$ with $K$ connected and both covers having fewer than $m$
  sheets;
\item the monodromy group of $\cov$ is a primitive permutation group on the
  $m$ sheets.
\end{enumerate}
Moreover, such a minimal counterexample can be chosen with $G$ simple,
bipartite and of maximum degree at most three.
\end{proposition}

The minimum must be taken over all bases: in (iii) the intermediate graph $K$
serves as a base, and it is different from $G$.

\begin{proof}
(i) If $H$ is disconnected, its components $H_1,\dots,H_r$ $(r\ge2)$ are covers
of $G$ with $m_i<m$ sheets (Lemma~\ref{lem:components}), and
$\tz_H=\min_i\tz_{H_i}$.  Then $\tz_{H_1}\ge\tz_H>\tz_G$, so $H_1\to G$ is a
counterexample with fewer sheets, contrary to minimality.

(ii) A connected one-sheeted cover is an isomorphism, so $\tz_H=\tz_G$.  For a
connected two-sheeted cover $\tz_H<\tz_G$ by Theorem~\ref{thm:double-strict}
(with $\lam=\ones$).  By (i),
$m\ge3$.

(iii) Let $\cov=\cov_2\circ\cov_1$ with covers $\cov_1\colon H\to K$,
$\cov_2\colon K\to G$, $K$ connected, with $m_1$ and $m_2$ sheets.  Every fibre
of $\cov$ is the union of $m_2$ fibres of $\cov_1$, so $m=m_1m_2$.  Give $K$
the couplings $\cov_2^*\bJ$; then $\cov_1^*\cov_2^*\bJ=\cov^*\bJ$.  If
$m_1,m_2<m$, minimality applied to the base $K$ and to the base $G$ gives
$\tz_H\le\tz_K$ and $\tz_K\le\tz_G$, hence $\tz_H\le\tz_G$, a contradiction.

(iv) By (i) the monodromy group $\Gamma\le S_m$ is transitive.  Suppose it
preserves a partition of $\{1,\dots,m\}$ into blocks $B_1,\dots,B_r$ of a
common size $b$ with $1<b<m$, so $1<r=m/b<m$.  Label the sheets by a spanning
tree $\mathcal T$ as in Section~\ref{sec:setup-covers}, set $\tau_e=\mathrm{id}$
for $e\in\mathcal T$, and write $\ell(j)$ for the index of the block containing
$j$.  Then $H$ has vertex set $V\times\{1,\dots,m\}$ and, for each edge $e$ of
$G$ oriented from $v$ to $w$ and each $j$, an edge $\tilde e_j$ from $(v,j)$
to $(w,\tau_e(j))$.  Each $\tau_e$ maps blocks to blocks and so induces
$\bar\tau_e\in S_r$ with $\tau_e(B_\ell)=B_{\bar\tau_e(\ell)}$.  Let $K$ be the
$r$-sheeted cover of $G$ defined by the family $(\bar\tau_e)$: vertex set
$V\times\{1,\dots,r\}$ and edges $\bar e_\ell$ from $(v,\ell)$ to
$(w,\bar\tau_e(\ell))$; in the notation of Section~\ref{sec:double} this is
the quotient $G_{\mathcal P}$ by the invariant partition
$\mathcal P=\{B_1,\dots,B_r\}$.  Define $\phi\colon H\to K$ by
$\phi(v,j)=(v,\ell(j))$ and $\phi(\tilde e_j)=\bar e_{\ell(j)}$.  This is a
graph map, since $\ell(\tau_e(j))=\bar\tau_e(\ell(j))$.  At $(v,j)$ the edges
over a given edge $e$ of $G$ are one edge, $\tilde e_j$ if $e$ leaves $v$ and
$\tilde e_{\tau_e^{-1}(j)}$ if $e$ enters $v$; their images are
$\bar e_{\ell(j)}$ and $\bar e_{\bar\tau_e^{-1}(\ell(j))}$, which are the edges
at $(v,\ell(j))$ over $e$.  Hence $\phi$ is a cover with $b$ sheets, $K$ is
connected as the image of $H$, and $\cov$ factors as $H\to K\to G$ with $b$
and $r$ sheets, both less than $m$.  This contradicts (iii).

For the last statement, Theorem~\ref{thm:equiv-degree-three} turns the minimal
counterexample into a counterexample over a simple bipartite base of maximum
degree at most three with the same number $m$ of sheets, which is again
minimal; (i)--(iv) apply to it.
\end{proof}

\begin{remark}[An obstruction for odd numbers of sheets]\label{rem:equiv-odd}
The proof of Theorem~\ref{thm:A} rests on an identity that expresses
$\ZZ_G(\bh)^2-\ZZ_H(\cov^*\bh)$ as a combination with nonnegative coefficients
of partition functions of induced subcovers.  For an odd number $M$ of sheets
there is no nontrivial identity of the simplest analogous form
\begin{equation}\label{eq:equiv-odd-identity}
  \ZZ_G(\bh)^M=\ZZ_H(\cov^*\bh)+\sum_{\emptyset\ne U\subseteq V}c_U\,
  \ZZ_{H[V\setminus U]}(\cov^*\bh),\qquad c_U\ge0,
\end{equation}
valid for all $\bh\in\C^V$, where $H[V\setminus U]$ is the subgraph of $H$
induced on $\cov^{-1}(V\setminus U)$ and the $c_U$ do not depend on $\bh$.
Indeed, replacing $h_v$ by $h_v+i\pi$ multiplies each spin weight
$e^{h_v\sigma_v}$ by $-1$; hence it multiplies $\ZZ_G^M$ and $\ZZ_H$ by
$(-1)^M=-1$, the terms with $v\notin U$ by $(-1)^M=-1$, and leaves the terms
with $v\in U$ unchanged.  Adding the shifted identity to the original one and
setting $\bh=0$ gives $\sum_{U\ni v}2c_U\ZZ_{H[V\setminus U]}(0)=0$, where all
partition functions are positive; so $c_U=0$ whenever $v\in U$.  Letting $v$
range over $V$, all $c_U$ vanish and \eqref{eq:equiv-odd-identity} reduces to
$\ZZ_H=\ZZ_G^M$.  This fails, for instance, for the triangle and its connected
three-sheeted cover, the $9$-cycle: at zero field
$\ZZ_{C_n}(0)=(2\cosh J)^n(1+\tanh^nJ)$ for uniform coupling $J$, and
$(1+\tanh^3J)^3>1+\tanh^9J$.  The obstruction concerns only the form
\eqref{eq:equiv-odd-identity}; it gives no counterexample to
Conjecture~\ref{conj:main}.
\end{remark}

\subsection{Restoring the lifts of one edge}

In this subsection the number $m$ of sheets is fixed, and covers need not be
connected.  For a graph $X$, real $t$ with $0\le t<\tz_X$ and a function $f$ of
the spins we write
\[
  \avg{f}_{X,it}=\frac{1}{\ZZ_X(it\ones)}\sum_{\sigma}f(\sigma)\,w_X(\sigma)\,
  e^{it\sum_x\sigma_x},
\]
which is well defined because $\ZZ_X(it\ones)>0$ for $0\le t<\tz_X$.  These are
normalized sums with real but not necessarily positive weights: by the spin
flip the numerator is real when $f(-\sigma)=f(\sigma)$, but
$\avg{\cdot}_{X,it}$ is not a probability measure.  For a real polynomial $P$
put
\[
  R(P)=\max\bigl(\{1\}\cup\{z\in\R:\ z>1,\ P(z)=0\}\bigr).
\]

\begin{lemma}[Restoring edges]\label{lem:equiv-criterion}
Let $Y$ be a graph, not necessarily connected, with couplings in
$(0,\infty)$, let $0<t<\tz_Y$, and let $(x_i,y_i)_{i\in S}$ be $k\ge1$ pairs of
distinct vertices of $Y$.  For $J'\ge0$ let $Y+S(J')$ be the graph obtained by
adding, for each $i\in S$, a new edge between $x_i$ and $y_i$ with coupling
$J'$, and put
\[
  L_S(z)=\Bigl\langle\prod_{i\in S}(z+\sigma_{x_i}\sigma_{y_i})
  \Bigr\rangle_{Y,it}.
\]
Then $L_S$ is a monic real polynomial of degree $k$,
\begin{equation}\label{eq:equiv-restore}
  \ZZ_{Y+S(J')}(it\ones)=(\sinh J')^k\,\ZZ_Y(it\ones)\,L_S(\coth J')
  \qquad(J'>0),
\end{equation}
and for every $J>0$,
\[
  \tz_{Y+S(J)}\le t\iff L_S\ \text{has a real zero in }[\coth J,\infty)
  \iff R(L_S)\ge\coth J.
\]
\end{lemma}

\begin{proof}
The product $\prod_{i\in S}(z+\sigma_{x_i}\sigma_{y_i})$ is invariant under
the spin flip, so its expectation has real coefficients, and the coefficient
of $z^k$ is $\avg1=1$.  For a new edge,
$e^{J'\sigma_x\sigma_y}=\cosh J'+\sigma_x\sigma_y\sinh J'
=\sinh J'(\coth J'+\sigma_x\sigma_y)$; multiplying these factors into the sum
defining $\ZZ_Y(it\ones)$ gives \eqref{eq:equiv-restore}.

Let $f(J')=\tz_{Y+S(J')}$ for $J'\in[0,J]$.  By Lemma~\ref{lem:continuity},
applied to the fixed graph $Y+S$ with only the new couplings varying, $f$ is
continuous; by Theorem~\ref{thm:cjn} it is nonincreasing; and
$f(0)=\tz_Y>t$, because edges of coupling $0$ can be deleted.  By
\eqref{eq:equiv-restore}, since $\ZZ_Y(it\ones)>0$ and $\sinh J'>0$, for
$J'>0$ we have $\ZZ_{Y+S(J')}(it\ones)=0$ if and only if $L_S(\coth J')=0$.

If $L_S(z)=0$ for some real $z\ge\coth J$, put $J'=\arcoth z\in(0,J]$.  Then
$\ZZ_{Y+S(J')}(it\ones)=0$, so $f(J')\le t$, and $f(J)\le f(J')\le t$.
Conversely, if $f(J)\le t<f(0)$, the intermediate value theorem gives
$J'\in(0,J]$ with $f(J')=t$; then $\ZZ_{Y+S(J')}(it\ones)=0$ and $L_S$ vanishes
at $\coth J'\ge\coth J$.  Since $\coth J>1$, the existence of a real zero in
$[\coth J,\infty)$ is equivalent to $R(L_S)\ge\coth J$.
\end{proof}

\begin{definition}[Restoration data]\label{def:equiv-datum}
An \emph{$m$-sheeted restoration datum} consists of a connected graph $B$
with couplings in $(0,\infty)$, two distinct vertices $u\ne v$ of $B$, an
$m$-sheeted cover $D\to B$ with the pulled-back couplings, not necessarily
connected, a labelling $x_1,\dots,x_m$ of the fibre over $u$ and
$y_1,\dots,y_m$ of the fibre over $v$ (that is, a bijection $x_i\mapsto y_i$
between the two fibres), and a time $t$ with $0<t<\min(\tz_B,\tz_D)$.  To it
we associate
\begin{equation}\label{eq:equiv-aL}
  a=-\avg{\sigma_u\sigma_v}_{B,it},\qquad
  X_i=\sigma_{x_i}\sigma_{y_i},\qquad
  L(z)=\Bigl\langle\prod_{i=1}^m(z+X_i)\Bigr\rangle_{D,it},
\end{equation}
and, for $S\subseteq\{1,\dots,m\}$,
$L_S(z)=\avg{\prod_{i\in S}(z+X_i)}_{D,it}$.  Here $a$ is real and $L$ is a
monic real polynomial of degree $m$.
\end{definition}

If $a>1$, put $J_a=\arcoth a$, let $G=B+e$ be $B$ with a new edge $e=uv$ of
coupling $J_a$, and let $H$ be $D$ with the $m$ new edges $x_iy_i$ of coupling
$J_a$.  Mapping $x_iy_i$ to $e$ extends $D\to B$ to an $m$-sheeted cover
$H\to G$ with pulled-back couplings: each vertex over $u$ or over $v$ receives
exactly one new edge, because $x_i\mapsto y_i$ is a bijection, and $u\ne v$
excludes loops.  We call $H\to G$ the cover \emph{restored} from the datum.
Its coupling $J_a$ is not part of the datum; it is determined by $a$.

\begin{theorem}[Edge restoration]\label{thm:equiv-restoration}
Fix $m\ge1$.  Statement \eqvWm{} holds if and only if every $m$-sheeted
restoration datum with $a>1$ satisfies
\begin{equation}\label{eq:equiv-root}
  R(L)\ge a.
\end{equation}
Moreover, for each datum with $a>1$, inequality \eqref{eq:equiv-root} holds if
and only if
\begin{equation}\label{eq:equiv-signs}
  \min_{1\le k\le m}b_k(a)\le0,\qquad
  b_k(a)=[s^{m-k}]\,L(a+s)=\sum_{\abs S=k}
  \Bigl\langle\prod_{i\in S}(a+X_i)\Bigr\rangle_{D,it},
\end{equation}
and \eqref{eq:equiv-root} is equivalent to $\tz_H\le\tz_G=t$ for the restored
cover $H\to G$.
\end{theorem}

The conditions \eqref{eq:equiv-signs} are finitely many sign conditions on
expectations at the single time $t$.  Since $a>1$ and $X_i=\pm1$, every
$a+X_i$ is positive configuration by configuration; but because
$\avg{\cdot}_{D,it}$ is not a positive measure, this does not determine the
signs of the $b_k(a)$.

The partner of the equivalence is \eqvWm, which includes disconnected
$m$-sheeted covers.  By Lemma~\ref{lem:components}, \eqvWm{} follows from the
inequality $\tz_H\le\tz_G$ for all connected covers with at most $m$ sheets,
and it implies the inequality for all connected $m$-sheeted covers.  The proof
below does not relate the restoration condition to connected $m$-sheeted
covers alone: in one direction the restored cover $H$ may be disconnected, and
in the other the cover $D$ obtained by deleting edges may be.

\begin{proof}
\emph{The restored base.}  Let a datum with $a>1$ be given, and let $H\to G$ be
the restored cover.  Apply Lemma~\ref{lem:equiv-criterion} to $Y=B$ and the
single pair $(u,v)$; then $L_{\{(u,v)\}}(z)=z-a$.  For $0<J'<J_a$ we have
$\coth J'>a$, so $z-a$ has no zero in $[\coth J',\infty)$ and
$\tz_{B+e(J')}>t$.  For $J'=J_a$ the zero $a=\coth J_a$ gives
$\tz_G\le t$.  By the continuity in $J'$ (Lemma~\ref{lem:continuity}),
$\tz_G=\lim_{J'\uparrow J_a}\tz_{B+e(J')}\ge t$.  Hence $\tz_G=t$.

\emph{Root condition and the restored cover.}  Apply
Lemma~\ref{lem:equiv-criterion} to $Y=D$, all $m$ pairs and $J=J_a$; this is
allowed since $t<\tz_D$.  It gives
\[
  \tz_H\le t=\tz_G\iff R(L)\ge\coth J_a=a.
\]
This is the last assertion of the theorem.

\emph{\eqvWm{} implies \eqref{eq:equiv-root}.}  The restored cover $H\to G$ is an
$m$-sheeted cover of the connected graph $G$, so \eqvWm{} gives
$\tz_H\le\tz_G$, hence $R(L)\ge a$.

\emph{\eqref{eq:equiv-root} implies \eqvWm.}  Suppose \eqvWm{} fails and choose
a counterexample $\cov\colon H\to G$ with $m$ sheets, $\tz_H>\tz_G$, for which
$\abs{E(G)}$ is minimal among all connected bases with couplings in
$(0,\infty)$ and all $m$-sheeted covers.  $G$ is not a tree, since every cover
of a tree is trivial and then $\tz_H=\tz_G$ by Lemma~\ref{lem:components}.
Hence $G$ has an edge $e=uv$ that is not a bridge (parallel edges are never
bridges), $u\ne v$, and $B=G-e$ is connected.  Let $D=H-\cov^{-1}(e)$, an
$m$-sheeted cover of $B$, possibly disconnected.  The $m$ lifts of $e$ join the
fibre over $u$ to the fibre over $v$, each vertex of either fibre lying on
exactly one of them; this defines a bijection $x_i\mapsto y_i$, and $H$ is $D$
with the edges $x_iy_i$ of coupling $J_e$ added.  Put $t=\tz_G>0$.  Deleting
edges does not decrease the first zero (Theorem~\ref{thm:cjn}), and $D\to B$
is not a counterexample by minimality of $\abs{E(G)}$; hence
\[
  t<\tz_H\le\tz_D\le\tz_B,
\]
and $(B,u,v,D,(x_i,y_i),t)$ is a restoration datum.  By
\eqref{eq:equiv-restore} for $Y=B$ and the pair $(u,v)$,
$0=\ZZ_G(it\ones)=\sinh J_e\,\ZZ_B(it\ones)(\coth J_e-a)$ with
$\ZZ_B(it\ones)>0$, so $a=\coth J_e>1$, $J_a=J_e$, and the restored cover is
$H\to G$ itself.  Since $\tz_H>t$, the second step gives $R(L)<a$, violating
\eqref{eq:equiv-root}.

\emph{The sign conditions.}  Expanding the product,
$L(a+s)=\avg{\prod_i(s+(a+X_i))}_{D,it}=\sum_{k=0}^m b_k(a)s^{m-k}$ with
$b_0=1$ and $b_k(a)=\sum_{\abs S=k}L_S(a)$, which is the formula in
\eqref{eq:equiv-signs}.  Suppose $R(L)<a$.  Then $\tz_H>t$ by the second step.
For every nonempty $S\subseteq\{1,\dots,m\}$ the graph $D+S(J_a)$ is obtained
from $H$ by deleting edges, so $\tz_{D+S(J_a)}\ge\tz_H>t$ by
Theorem~\ref{thm:cjn}, and Lemma~\ref{lem:equiv-criterion} shows that the monic
polynomial $L_S$ has no zero in $[a,\infty)$; hence $L_S(a)>0$.  Summing,
$b_k(a)>0$ for all $k$.  Conversely, if $b_k(a)>0$ for $1\le k\le m$, then
$L(a+s)>0$ for all $s\ge0$, so $L$ has no zero in $[a,\infty)$, and since
$a>1$ this means $R(L)<a$.
\end{proof}

\begin{proposition}[Subsets of the restored edges]\label{prop:equiv-subsets}
For every $m$-sheeted restoration datum and every
$S\subseteq\{1,\dots,m\}$, $R(L_S)\le R(L)$.  In particular, with
$g_i=\avg{X_i}_{D,it}$ and $c_{ij}=\avg{X_iX_j}_{D,it}-g_ig_j$,
\[
  R(L)\ge R(z+g_i),\qquad
  R(L)\ge R\bigl((z+g_i)(z+g_j)+c_{ij}\bigr)\quad(i\ne j).
\]
Consequently, if $a>1$ and $c_{ij}\le-(a+g_i)(a+g_j)$ for some $i\ne j$, then
$\tz_H\le\tz_G$ for the restored cover.
\end{proposition}

\begin{proof}
If $R(L_S)=1$ there is nothing to prove.  Otherwise put
$J_S=\arcoth R(L_S)>0$.  By Lemma~\ref{lem:equiv-criterion} for $Y=D$ and the
pairs in $S$, $\tz_{D+S(J_S)}\le t$.  Adding the remaining pairs with the same
coupling amounts to raising couplings from $0$ to $J_S$, so by
Theorem~\ref{thm:cjn} $\tz_{D+\{1,\dots,m\}(J_S)}\le t$, and
Lemma~\ref{lem:equiv-criterion} for all pairs gives $R(L)\ge\coth J_S=R(L_S)$.
The two displayed bounds are the cases $S=\{i\}$ and $S=\{i,j\}$, for which
$L_{\{i\}}(z)=z+g_i$ and
$L_{\{i,j\}}(z)=z^2+(g_i+g_j)z+\avg{X_iX_j}_{D,it}=(z+g_i)(z+g_j)+c_{ij}$.  If
$c_{ij}\le-(a+g_i)(a+g_j)$, the monic quadratic $L_{\{i,j\}}$ is $\le0$ at
$a$, so it has a zero in $[a,\infty)$ and $R(L)\ge R(L_{\{i,j\}})\ge a$; by
Theorem~\ref{thm:equiv-restoration}, $\tz_H\le\tz_G$.
\end{proof}

The edge-restoration test can also be applied to one given cover, without
passing to a minimal counterexample.

\begin{proposition}[A given cover]\label{prop:equiv-fixed-cover}
Let $G$ be connected with couplings $\bJ\in(0,\infty)^E$, let $\cov\colon H\to G$
be an $m$-sheeted cover, and let $e=uv$ be an edge of $G$ that is not a bridge.
Put $B=G-e$, $D=H-\cov^{-1}(e)$, $t=\tz_G$, and let $x_i\mapsto y_i$ be the
bijection between the fibres over $u$ and $v$ given by the lifts of $e$.
\begin{enumerate}[label=\textup{(\roman*)}]
\item If $\tz_D\le\tz_G$, then $\tz_H\le\tz_G$.
\item If $\tz_D>\tz_G$, then $(B,u,v,D,(x_i,y_i),t)$ is a restoration datum
  with $a=\coth J_e>1$, its restored cover is $H\to G$, and
  \[
    \tz_H\le\tz_G\iff R(L)\ge a\iff\min_{1\le k\le m}b_k(a)\le0.
  \]
\end{enumerate}
\end{proposition}

\begin{proof}
(i) follows from $\tz_H\le\tz_D$ (Theorem~\ref{thm:cjn}).  For (ii), the
common field $\ones$ has all coordinates positive, so
Lemma~\ref{lem:edge-sensitivity} gives $t=\tz_G<\tz_{G-e}=\tz_B$.  Together
with $t<\tz_D$ this makes the data a restoration datum.  As in the proof of
Theorem~\ref{thm:equiv-restoration}, $\ZZ_G(it\ones)=0$ and
\eqref{eq:equiv-restore} give $a=\coth J_e>1$, so the restored cover is $H\to G$,
and the equivalences are those of Theorem~\ref{thm:equiv-restoration}.
\end{proof}

\providecommand{\mage}{\mathbf e}
\providecommand{\magb}{\mathbf b}
\providecommand{\mageta}{\boldsymbol\eta}

\section{The magnetization form and an explicit bound}\label{sec:equiv-mag}

This section gives two further reformulations of
Conjecture~\ref{conj:main}, together with some unconditional consequences.

The first reformulation (Theorem~\ref{thm:mag-equivalence}) replaces the
comparison of first zeros by a comparison of imaginary magnetizations inside
the first regions.  For a fixed number $m$ of sheets, the inequality
$\tz_H\le\tz_G$ for all $m$-sheeted covers of all connected graphs is
equivalent to the inequality $\overline M_{H,a}\ge M_{G,a}$ between the
average of the imaginary magnetization over a fibre and the magnetization of
the base, again for all connected graphs and all $m$-sheeted covers.  This is
an equivalence between two universal statements.  We do not claim that, for one
graph and one cover, the comparison of first zeros is equivalent to the
comparison of magnetizations.  The proof turns a magnetization deficit on one
graph into a reversal of the first zeros on another graph, assembled from many
copies of the first one joined by weak bridges to a single new vertex.  As
consequences, the weak universal inequality implies the equality statement of
Conjecture~\ref{conj:main} (Corollary~\ref{cor:mag-strict}), and the
magnetization comparison holds unconditionally for all covers of cacti
(Theorem~\ref{thm:mag-cactus}).

The second reformulation (Theorem~\ref{thm:mag-explicit-bound} and
Corollary~\ref{cor:mag-bound-equivalence}) is an explicit bound.  For a
connected base $G$ that is not a tree (every cover of a tree is trivial) and
every vertex $a$ with $\lambda_a>0$ there is a time $s_a<\tz_G(\lam)$, computed from
$G$, its couplings and the direction alone, such that a connected
multi-sheeted cover with $\tz_H(\cov^*\lam)>s_a$ produces, on a different
finite base, a strict counterexample with the same number of sheets.  Hence
the conjecture is equivalent to the bound $\tz_H\le\min_a s_a$ for all
connected multi-sheeted covers, and this bound holds unconditionally for towers
of two-sheeted covers.  Quantitative versions follow: a relative gap
$\varepsilon$ depending only on the number of vertices and the smallest
coupling (Corollary~\ref{cor:mag-uniform-ratio}), and a deficit in zero-field
cumulants of bounded order that any reversal $\tz_H>\tz_G$ would have to
produce (Theorem~\ref{thm:mag-finite-order}).

\subsection{Notation and lemmas on the first region}\label{sec:mag-prelim}

Throughout this section graphs are finite, loopless and may have multiple
edges, as in Section~\ref{sec:setup}.  For a graph $X$ we write
$w_X(\sigma)=\exp(\sum_{e=uv}J_e\sigma_u\sigma_v)$, so that
$F_X(\by)=\ZZ_X(i\by)=\sum_\sigma w_X(\sigma)e^{i\by\cdot\sigma}$.  Where
$F_X(\by)\ne0$ we use the normalized complex average
\[
  \avg{f}_{X,i\by}=F_X(\by)^{-1}\sum_\sigma w_X(\sigma)e^{i\by\cdot\sigma}f(\sigma).
\]
On the first region $\Kreg_X$ we use the imaginary magnetization and the
covariance
\[
  M_{X,v}(\by)=-\partial_{y_v}\log F_X(\by)=-i\avg{\sigma_v}_{X,i\by},\qquad
  C_{X;u,v}(\by)=-\partial_{y_u}\partial_{y_v}\log F_X(\by).
\]
Since $\partial_{y_v}^2F_X=-F_X$, we have
\begin{equation}\label{eq:mag-self}
  C_{X;v,v}=\partial_{y_v}M_{X,v}=1+M_{X,v}^2 .
\end{equation}
The zero-field two-point function is $g_X(u,v)=\avg{\sigma_u\sigma_v}_{X,0}$.
We write $\mage_v$ for the unit vector at $v$, $\ones_S$ for the indicator
vector of a set $S$ of vertices, $\by^{(-v)}$ for $\by$ with its $v$-coordinate
replaced by $0$, and similarly $\lam^{(-v)}$ for a direction.  Partial
derivatives of $F_X$ are abbreviated $F_j=\partial_{y_j}F_X$,
$F_{jk}=\partial_{y_j}\partial_{y_k}F_X$.

For a cover $\cov\colon H\to G$ of a connected graph with $m$ sheets and a
vertex $a$ of $G$, let $I_a=\cov^{-1}(a)$.  For $\mageta\in\Kreg_H$, which
need not be pulled back from $G$, the \emph{fibre average} is
\[
  \overline M_{H,a}(\mageta)=\frac1m\sum_{x\in I_a}M_{H,x}(\mageta).
\]
By Lemma~\ref{lem:direction}\,(i), the first region of every graph is closed
under decreasing coordinates.  We use this fact many times and refer to it as
\emph{downward closedness}.  The first region is also star-shaped with respect
to $0$, by definition.

We use Lemma~\ref{lem:mag-signs} throughout: on $\Kreg_X$ every partial
derivative of $-\log F_X$ of positive order is nonnegative and nondecreasing,
and $C_{X;u,v}\ge g_X(u,v)$.  If $U\subseteq V(X)$, then $X-U$ denotes the
induced subgraph on $V\setminus U$, with the restricted angles, and
$F_\varnothing=1$.  By Lemma~\ref{lem:setup-induced},
\begin{equation}\label{eq:mag-delete}
  \by\in\Kreg_X\ \Longrightarrow\ \by|_{V\setminus U}\in\Kreg_{X-U}.
\end{equation}

The next lemma is an expansion over two independent copies of the same graph,
of the type used for two-sheeted covers in Section~\ref{sec:double}.

\begin{lemma}[Two replicas]\label{lem:mag-replica}
Let $X$ be a graph with couplings $J_e\ge0$ and let $j,k$ be distinct
vertices.
\begin{enumerate}[label=\textup{(\roman*)}]
\item There are numbers $b^{jk}_U\ge0$, depending only on the couplings, such
that for all $\by\in\R^V$
\[
  D_{jk}(\by):=F_jF_k-F_XF_{jk}=\sum_{U\supseteq\{j,k\}}b^{jk}_U\,F_{X-U}(\by)^2 .
\]
\item If $\by\in\Kreg_X$ or $\by$ is a limit of points of $\Kreg_X$, then
$\partial_{y_i}D_{jk}(\by)\le0$ for every vertex $i$.
\end{enumerate}
\end{lemma}

\begin{proof}
(i) Since $F_j=\sum_\sigma w_X(\sigma)e^{i\by\cdot\sigma}\,i\sigma_j$, we have
$F_jF_k-F_XF_{jk}=\sum_{\sigma,\tau}w_X(\sigma)w_X(\tau)e^{i\by\cdot(\sigma+\tau)}
(\tau_j\tau_k-\sigma_j\tau_k)$, and symmetrizing in $\sigma,\tau$ gives
\[
  D_{jk}=\tfrac12\sum_{\sigma,\tau}w_X(\sigma)w_X(\tau)e^{i\by\cdot(\sigma+\tau)}
         (\sigma_j-\tau_j)(\sigma_k-\tau_k)
        =2\sum_{\sigma,\tau}q_jq_k\,w_X(\sigma)w_X(\tau)e^{i\by\cdot(\sigma+\tau)},
\]
with $q=(\sigma-\tau)/2$.  This is the sum expanded in
Lemma~\ref{lem:small-insertions}, with $\bh=0$ and $I=\{j,k\}$; by
\eqref{eq:small-ins-q} the claim holds with $b^{jk}_U=2c_{\{j,k\}}(U)$, and for
$\bh=0$ these numbers depend only on the couplings.

(ii) By \eqref{eq:mag-delete} and Lemma~\ref{lem:mag-signs}\,(ii), for
$\by\in\Kreg_X$ every $F_{X-U}(\by)$ is positive and
$\partial_{y_i}F_{X-U}(\by)=-M_{X-U,i}F_{X-U}\le0$ when $i\notin U$, while
$F_{X-U}$ does not depend on $y_i$ when $i\in U$.  Differentiating (i) gives
$\partial_{y_i}D_{jk}\le0$ on $\Kreg_X$, and by continuity at limits of points
of $\Kreg_X$.
\end{proof}

For $\by\in\Kreg_X$ and a vertex $u$, define the \emph{positive-pin phase}
\[
  \psi_{X,u}(\by)=\arctan M_{X,u}(\by)\in[0,\pi/2).
\]

\begin{lemma}[Pin phases]\label{lem:mag-pin}
Let $X$ be a graph with couplings $J_e\ge0$, let $u$ be a vertex and let
$Z^+_u(\by)=\sum_{\sigma:\sigma_u=+1}w_X(\sigma)e^{i\by\cdot\sigma}$.
\begin{enumerate}[label=\textup{(\roman*)}]
\item On $\Kreg_X$, $Z^+_u=\tfrac12F_X(1+iM_{X,u})$, so $\psi_{X,u}=\arg Z^+_u$,
and $\psi_{X,u}(\by)=y_u+\psi_{X,u}(\by^{(-u)})$.  If $\by\in\Kreg_X$ and $y_u=0$,
then $F_X(\by+s\mage_u)=F_X(\by)\cos(s+\psi_{X,u}(\by))/\cos\psi_{X,u}(\by)$
for $s\in\R$, and
\[
  \{s\ge0:\ \by+s\mage_u\in\Kreg_X\}=[0,\pi/2-\psi_{X,u}(\by)).
\]
\end{enumerate}
Assume from now on that $X$ is connected and all $J_e>0$.
\begin{enumerate}[label=\textup{(\roman*)},resume]
\item Let $\lam$ be a direction, $T=\tz_X(\lam)$, $a$ a vertex with
$\lambda_a>0$ and $\magb=T\lam^{(-a)}$.  Then $\magb\in\Kreg_X$,
$0<T\lambda_a\le\pi/2$, and
\[
  \psi_{X,a}(\magb)=\pi/2-T\lambda_a,\qquad M_{X,a}(\magb)=\cot(T\lambda_a).
\]
\item Let $\by\in\Kreg_X$ with $y_u=0$, and let
$\mathbf p=\by+(\pi/2-\psi_{X,u}(\by))\mage_u$.  Then $\mathbf p$ is the first
zero on its ray, all $F_j(\mathbf p)<0$, and for distinct vertices $j,k\ne u$
\[
  \partial_{y_j}\psi_{X,u}(\by)=\frac{F_j(\mathbf p)}{F_u(\mathbf p)},\qquad
  \partial_{y_j}\partial_{y_k}\psi_{X,u}(\by)
   =-\frac{\partial_{y_u}D_{jk}(\mathbf p)}{F_u(\mathbf p)^2}\ \ge0 .
\]
Consequently $\partial_{y_j}\partial_{y_k}\psi_{X,u}\ge0$ on $\Kreg_X$ for all
distinct $u,j,k$.
\item For distinct $u,v$ and $\by\in\Kreg_X$,
\[
  \partial_{y_v}\psi_{X,u}(\by)=\frac{C_{X;u,v}(\by)}{1+M_{X,u}(\by)^2}\ \ge\ g_X(u,v).
\]
\item For distinct $u,v$ and $\by\in\Kreg_X$, $M_{X,v}(\by)\ge g_X(u,v)\,M_{X,u}(\by)$.
\end{enumerate}
\end{lemma}

\begin{proof}
(i) For real $\by$, the spin flip shows that the sum over $\sigma_u=-1$ is
$\overline{Z^+_u}$.  Hence $F_X=2\re Z^+_u$ and
$\partial_{y_u}F_X=iZ^+_u-i\overline{Z^+_u}=-2\im Z^+_u$, so
$M_{X,u}=\im Z^+_u/\re Z^+_u$.  On $\Kreg_X$, $\re Z^+_u=F_X/2>0$, which gives
$Z^+_u=\tfrac12F_X(1+iM_{X,u})$, and $\arg Z^+_u=\psi_{X,u}$ since
$M_{X,u}\ge0$.  Since $Z^+_u(\by)=e^{iy_u}Z^+_u(\by^{(-u)})$, the difference
$\psi_{X,u}(\by)-y_u-\psi_{X,u}(\by^{(-u)})$ lies in $2\pi\Z$.  It is continuous on
the star-shaped set $\Kreg_X$ (we use downward closedness for
$\by^{(-u)}\in\Kreg_X$) and vanishes at $0$, so it vanishes identically.

Now let $y_u=0$ and $\psi=\psi_{X,u}(\by)$.  Then
$F_X(\by+s\mage_u)=2\re(e^{is}Z^+_u(\by))=2\abs{Z^+_u}\cos(s+\psi)$, and
$F_X(\by)=2\abs{Z^+_u}\cos\psi$.  The set $S$ of $s\ge0$ with
$\by+s\mage_u\in\Kreg_X$ is an interval containing $0$, by downward closedness,
and relatively open, by Lemma~\ref{lem:mag-signs}\,(i).  Since
$F_X(\by+s\mage_u)>0$ on $S$, we have $S\subseteq[0,\pi/2-\psi)$.  Suppose
$s_1=\sup S<\pi/2-\psi$.  Then $\by+s_1\mage_u\notin\Kreg_X$, so
$F_X(r(\by+s_1\mage_u))=0$ for some $r\in[0,1]$.  For $r<1$ we have
$r(\by+s_1\mage_u)\le\by+rs_1\mage_u\in\Kreg_X$, so this point is in $\Kreg_X$
and $F_X$ is positive there.  Thus $r=1$ and $\cos(s_1+\psi)=0$, a
contradiction.

(ii) If $\lam^{(-a)}\ne0$, then $\lam^{(-a)}\le\lam$ and
$\lam^{(-a)}\ne\lam$, so Lemma~\ref{lem:direction}\,(ii) gives
$\tz_X(\lam^{(-a)})>T$, that is, $\magb\in\Kreg_X$; if $\lam^{(-a)}=0$, then
$\magb=0\in\Kreg_X$.  In the same way, for $0\le s<T\lambda_a$ the point
$\magb+s\mage_a=T(\lam^{(-a)}+(s/T)\mage_a)$ lies in $\Kreg_X$, since the
direction in brackets is at most $\lam$ and differs from it.  The point
$\magb+T\lambda_a\mage_a=T\lam$ is not in $\Kreg_X$.  By (i), the interval
$[0,T\lambda_a)$ is contained in $[0,\pi/2-\psi_{X,a}(\magb))$, and
$T\lambda_a$ is not in it.  Hence $T\lambda_a=\pi/2-\psi_{X,a}(\magb)$, which
lies in $(0,\pi/2]$, and $M_{X,a}(\magb)=\tan\psi_{X,a}(\magb)=\cot(T\lambda_a)$.

(iii) Put $h(\by)=\pi/2-\psi_{X,u}(\by)>0$.  By (i), $F_X(\mathbf p)=0$, and for
$0\le r<1$ the point $r\mathbf p\le\by+rh\mage_u$ lies in $\Kreg_X$.  Thus
$\mathbf p\ne0$ is the first zero on its ray, and
Lemma~\ref{lem:simple-zero} (with direction $\mathbf p$) gives $F_j(\mathbf p)<0$
for every $j$.  For real $\by'$ near $\by$ with $y'_u=0$, the formula
$F_X(\by'+s\mage_u)=2\abs{Z^+_u(\by')}\cos(s+\arg Z^+_u(\by'))$ still holds, and
$\arg Z^+_u(\by')=\arctan M_{X,u}(\by')$ because $\re Z^+_u(\by')>0$ there.  By
the implicit function theorem ($F_u(\mathbf p)\ne0$), $h$ is real-analytic near
$\by$ and satisfies $F_X(\by'+h(\by')\mage_u)=0$.  Differentiating this
identity in $y_j$ gives $F_j+F_u\,\partial_jh=0$ at $\mathbf p$, so
$\partial_j\psi_{X,u}=-\partial_jh=F_j/F_u$.  Differentiating
$F_j(\by'+h\mage_u)+F_u(\by'+h\mage_u)\,\partial_jh=0$ in $y_k$, and using
$F_{uu}=-F_X=0$ at $\mathbf p$, gives
\[
  F_u^2\,\partial_j\partial_kh=F_{ju}F_k+F_jF_{ku}-F_uF_{jk}\qquad\text{at }\mathbf p .
\]
Since $F_X(\mathbf p)=0$, the right-hand side equals $\partial_{y_u}D_{jk}(\mathbf p)$,
and $\mathbf p$ is a limit of the points $r\mathbf p\in\Kreg_X$.
Lemma~\ref{lem:mag-replica}\,(ii) gives $\partial_{y_u}D_{jk}(\mathbf p)\le0$, so
$\partial_j\partial_k\psi_{X,u}=-\partial_j\partial_kh\ge0$.  For general
$\by\in\Kreg_X$, by (i) the derivatives of $\psi_{X,u}$ in the coordinates
$j,k\ne u$ at $\by$ are those at $\by^{(-u)}\in\Kreg_X$.

(iv) The equality is $\partial_v\arctan M_{X,u}=\partial_vM_{X,u}/(1+M_{X,u}^2)$
with $\partial_vM_{X,u}=C_{X;u,v}$.  By (i) the left-hand side does not depend
on $y_u$.  For $0\le r\le1$, let $\mathbf z(r)$ have coordinates $ry_k$ for
$k\notin\{u,v\}$, $y_v$ at $v$, and $0$ at $u$.  Then
$\mathbf z(r)\le\by$, so $\mathbf z(r)\in\Kreg_X$, and by (iii)
\[
  \frac{d}{dr}\,\partial_v\psi_{X,u}(\mathbf z(r))
  =\sum_{k\notin\{u,v\}}y_k\,\partial_k\partial_v\psi_{X,u}(\mathbf z(r))\ \ge0 .
\]
Hence $\partial_v\psi_{X,u}(\by)\ge\partial_v\psi_{X,u}(y_v\mage_v)$.  With
$g=g_X(u,v)$, the conditional mean of $\sigma_v$ given $\sigma_u=+1$ at zero
field is $g$, so $Z^+_u(y_v\mage_v)=Z^+_u(0)(\cos y_v+ig\sin y_v)$ and
$\psi_{X,u}(y_v\mage_v)=\arctan(g\tan y_v)$; here $y_v<\pi/2$ because
$F_X(y_v\mage_v)=\ZZ_X(0)\cos y_v>0$.  Its derivative is
$g/(\cos^2y_v+g^2\sin^2y_v)\ge g$, because $0\le g\le1$.

(v) By (i), $Z^+_u(\by)=e^{iy_u}\ZZ_{X-u}(\mathbf r+i\by|_{V\setminus u})$ with
the real fields $r_w=\sum_{e=uw}J_e\ge0$.  Hence
$\partial_{y_v}\log Z^+_u=i\,m$ with
$m=\avg{\sigma_v}_{X-u,\mathbf r+i\by|_{V\setminus u}}$.  On the other hand
$\log Z^+_u=\log(F_X/2)+\log\sqrt{1+M_{X,u}^2}+i\psi_{X,u}$.  Comparing real
parts of the $y_v$-derivatives gives
\[
  M_{X,v}=M_{X,u}\,\partial_{y_v}\psi_{X,u}+\im m .
\]
Since $\by|_{V\setminus u}\in\Kreg_{X-u}$ by \eqref{eq:mag-delete},
Lemma~\ref{lem:setup-imag-part} gives $\im m\ge0$.  The claim follows from
(iv) and $M_{X,u}\ge0$.
\end{proof}

Finally, we use the transfer of strict reversals from a direction to the
common field.  This is Theorem~\ref{thm:equiv-directions}: if $G$ is connected
with positive couplings, $\cov\colon H\to G$ is a finite cover and
$\tz_H(\cov^*\lam)>\tz_G(\lam)$ for some direction $\lam$, then there is a
connected graph $G'$, obtained from $G$ by attaching pendant edges, with
positive couplings extending those of $G$, and a cover $H'\to G'$ extending
$\cov$ with the same number of sheets, $H'$ connected if and only if $H$ is,
such that $\tz_{H'}>\tz_{G'}$.  We note that attaching pendant edges to a cactus
gives a cactus.

\subsection{The bridge construction}\label{sec:mag-bridge}

Let $B$ be a connected graph with couplings in $(0,\infty)$, let
$\cov\colon D\to B$ be an $m$-sheeted cover (possibly disconnected) and let
$a\in V(B)$, with fibre $I_a=\{x_0,\dots,x_{m-1}\}$; indices of the $x_i$ are
read modulo $m$.  Fix $g>0$ and a positive multiple $k$ of $m$.

\begin{itemize}
\item $G_k$ consists of $k$ disjoint copies $B^{(0)},\dots,B^{(k-1)}$ of $B$, a
new vertex $o$, and for each $j$ one edge of coupling $g/k$ joining the copy
$a^{(j)}$ of $a$ to $o$.
\item $H_k$ consists of $k$ disjoint copies $D^{(0)},\dots,D^{(k-1)}$ of $D$, new
vertices $o_0,\dots,o_{m-1}$, and for each $j$ and each $i$ one edge of
coupling $g/k$ joining $o_i$ to the copy $x^{(j)}_{i+j}$.
\end{itemize}

\begin{lemma}\label{lem:mag-bridge-cover}
The map sending $o_i$ to $o$ and $D^{(j)}$ to $B^{(j)}$ by $\cov$ is an
$m$-sheeted cover $H_k\to G_k$, and the couplings of $H_k$ are pulled back.  The
graph $G_k$ is connected, and it is a cactus if $B$ is.  If $D$ is connected,
so is $H_k$.
\end{lemma}

\begin{proof}
Over the copies of $B$ the map is $\cov$, and every bridge is new.  At $o_i$
there is exactly one bridge to each copy, as at $o$.  At $x^{(j)}_l$ there is
exactly one bridge, the one from $o_{l-j}$, and $a^{(j)}$ has exactly one
bridge; vertices of $D^{(j)}$ outside $I_a$ have none, like the vertices of
$B^{(j)}$ other than $a^{(j)}$.  Thus the map is a local bijection on edges,
and every fibre has $m$ points.  The blocks of $G_k$ are those of the copies of
$B$ together with $k$ bridges.  If $D$ is connected, the copy $D^{(0)}$ joins
all the $o_i$ through the $x_i$, and every other copy is connected and
attached to them.
\end{proof}

Let $\by\in\Kreg_B$ with $\cov^*\by\in\Kreg_D$, and for $0\le s\le1$ put
\[
  M(s)=M_{B,a}(s\by),\qquad \overline M(s)=\overline M_{D,a}(s\cov^*\by).
\]
These functions are nonnegative and nondecreasing by
Lemma~\ref{lem:mag-signs}\,(ii).  For $\alpha\ge0$ let $\hat\by$ be the direction
on $G_k$ equal to $\by$ on every copy of $B$ and to $\alpha$ at $o$, and let
$\cov^*\hat\by$ be its pullback.

\begin{proposition}[Bridge limits]\label{prop:mag-bridge-limit}
As $k\to\infty$ through multiples of $m$, uniformly for $s\in[0,1]$,
\begin{align}
  \frac{F_{G_k}(s\hat\by)}{F_B(s\by)^k}&\longrightarrow 2\cos\bigl(s\alpha+gM(s)\bigr),
  \label{eq:mag-limit-base}\\
  \frac{F_{H_k}(s\cov^*\hat\by)}{F_D(s\cov^*\by)^k}&\longrightarrow
  \bigl[2\cos\bigl(s\alpha+g\overline M(s)\bigr)\bigr]^m .\label{eq:mag-limit-cover}
\end{align}
\end{proposition}

\begin{proof}
Fix the spin $\eta=\sigma_o$.  Summing each copy of $B$ separately and using
$e^{c\eta\sigma}=\cosh c+\eta\sigma\sinh c$ and
$\avg{\sigma_a}_{B,is\by}=iM(s)$, we get the exact formula
\[
  \frac{F_{G_k}(s\hat\by)}{F_B(s\by)^k}
  =\sum_{\eta=\pm1}e^{is\alpha\eta}\bigl(\cosh\tfrac gk+i\eta\sinh\tfrac gk\,M(s)\bigr)^k
  =2\re\Bigl[e^{is\alpha}\bigl(\cosh\tfrac gk+i\sinh\tfrac gk\,M(s)\bigr)^k\Bigr].
\]
Since $M(s)\in[0,M(1)]$, we have
$\log(\cosh c+i\mu\sinh c)=i\mu c+O(c^2)$ uniformly for $\mu\in[0,M(1)]$,
so the $k$-th power with $c=g/k$ converges to $e^{igM(s)}$ uniformly in $s$.
This proves \eqref{eq:mag-limit-base}.

For \eqref{eq:mag-limit-cover} fix $\eta_i=\sigma_{o_i}$ and put
$U_j=\sum_i\eta_i\sigma_{x_{i+j}}$, so that $\abs{U_j}\le m$.  Let
\[
  K^*=\max_{0\le s\le1}\frac{\sum_\sigma w_D(\sigma)}{F_D(s\cov^*\by)},
\]
which is finite because $F_D(s\cov^*\by)>0$ on $[0,1]$.  Then
$\abs{\avg f_{D,is\cov^*\by}}\le K^*\max\abs f$.  With $c=g/k$ and
$\abs{e^{cU}-1-cU}\le\tfrac12(cm)^2e^{cm}$, the contribution of copy $j$,
normalized by $F_D(s\cov^*\by)$, is
\[
  \avg{e^{cU_j}}_{D,is\cov^*\by}
  =1+ic\sum_i\eta_iM_{D,x_{i+j}}(s\cov^*\by)+O(k^{-2}),
\]
uniformly in $s$, $j$ and $\eta$.  Taking logarithms and summing over
$j=0,\dots,k-1$, we use that $k$ is a multiple of $m$, so that every residue
class occurs $k/m$ times:
\[
  \sum_{j=0}^{k-1}\sum_i\eta_iM_{D,x_{i+j}}=\frac km\sum_i\eta_i\sum_lM_{D,x_l}
  =k\,\overline M(s)\sum_i\eta_i .
\]
Hence the product over the copies converges to
$\exp(ig\overline M(s)\sum_i\eta_i)$ uniformly.  Multiplying by the field factor
$e^{is\alpha\sum_i\eta_i}$ of the vertices $o_i$ and summing over
$\eta\in\{\pm1\}^m$ gives
$\prod_i2\cos(s\alpha+g\overline M(s))$.
\end{proof}

\begin{proposition}[From a magnetization deficit to a counterexample]
\label{prop:mag-deficit}
Let $B$ be connected with couplings in $(0,\infty)$, let $D\to B$ be an
$m$-sheeted cover, $a\in V(B)$, $\by\in\Kreg_B$ with $\cov^*\by\in\Kreg_D$, and
suppose
\[
  M_{B,a}(\by)>\overline M_{D,a}(\cov^*\by).
\]
Then there are a connected graph $G'$ with positive couplings, obtained from
some $G_k$ by attaching pendant edges, and an $m$-sheeted cover $H'\to G'$,
connected if $D$ is connected, such that $\tz_{H'}>\tz_{G'}$ in the common
field.  If $B$ is a cactus, so is $G'$.
\end{proposition}

\begin{proof}
Write $M=M(1)$ and $\overline M=\overline M(1)$, so $M>\overline M\ge0$.
Choose $g>0$ with $g(M+\overline M)<\pi$ and put
\[
  \alpha=\frac\pi2-\frac g2(M+\overline M)>0,\qquad
  \delta=\frac g2(M-\overline M)\in(0,\pi/2).
\]
At $s=1$ the angle in \eqref{eq:mag-limit-base} is $\alpha+gM=\pi/2+\delta$,
so the limit equals $-2\sin\delta<0$.  For $s\in[0,1]$ the angle in
\eqref{eq:mag-limit-cover} lies in $[0,\alpha+g\overline M]=[0,\pi/2-\delta]$,
because $\overline M(\cdot)$ is nondecreasing, so the limit is at least
$(2\sin\delta)^m>0$ on $[0,1]$.  By uniform convergence there is a multiple $k$
of $m$ with $F_{G_k}(\hat\by)<0$ and $F_{H_k}(s\cov^*\hat\by)>0$ for all
$s\in[0,1]$.  Hence $\tz_{G_k}(\hat\by)<1<\tz_{H_k}(\cov^*\hat\by)$; note that
$\hat\by$ is a direction since $\alpha>0$.  By
Lemma~\ref{lem:mag-bridge-cover} and Theorem~\ref{thm:equiv-directions} this
reversal is transferred to the common field on a graph $G'$ obtained from
$G_k$ by attaching pendant edges, with the same number of sheets and with
connectedness preserved.
\end{proof}

\subsection{The magnetization form}\label{sec:mag-form}

\begin{theorem}[Magnetization form]\label{thm:mag-equivalence}
Fix $m\ge1$.  The following four statements are equivalent.  In each of them
the quantifiers range over all connected graphs $G$ (with no bound on the
number of vertices), all couplings $\bJ\in(0,\infty)^E$ and all $m$-sheeted
covers $\cov\colon H\to G$, connected or not.
\begin{enumerate}[label=\textup{(\alph*)}]
\item $\tz_H\le\tz_G$.
\item $\tz_H(\cov^*\lam)\le\tz_G(\lam)$ for every direction $\lam$.
\item For every $a\in V(G)$ and every $\by\in\Kreg_G$ with
$\cov^*\by\in\Kreg_H$,
\begin{equation}\label{eq:mag-mag}
  \overline M_{H,a}(\cov^*\by)\ \ge\ M_{G,a}(\by).
\end{equation}
\item For every $\by\in\Kreg_G$ with $\cov^*\by\in\Kreg_H$,
\begin{equation}\label{eq:mag-ratio}
  \frac{F_H(\cov^*\by)}{F_H(0)}\ \le\ \Bigl(\frac{F_G(\by)}{F_G(0)}\Bigr)^m .
\end{equation}
\end{enumerate}
\end{theorem}

The equivalence is between universal statements.  The proof of
(a)$\Rightarrow$(c) uses (a) on graphs other than $G$, namely those of
Proposition~\ref{prop:mag-deficit}.  We do not assert that, for one fixed $G$
and one fixed cover, $\tz_H\le\tz_G$ implies \eqref{eq:mag-mag}.

\begin{proof}
(a)$\Rightarrow$(c): if \eqref{eq:mag-mag} failed for some data,
Proposition~\ref{prop:mag-deficit} would give an $m$-sheeted cover of a
connected graph violating (a).

(c)$\Rightarrow$(d): for $0\le s\le1$ we have $s\by\in\Kreg_G$ and
$s\cov^*\by\in\Kreg_H$, since first regions are star-shaped.  By the chain rule,
\[
  \frac{d}{ds}\Bigl(\frac1m\log F_H(s\cov^*\by)-\log F_G(s\by)\Bigr)
  =-\sum_{a\in V(G)}y_a\bigl(\overline M_{H,a}(s\cov^*\by)-M_{G,a}(s\by)\bigr)\ \le0 .
\]
Integrating from $0$ to $1$ and exponentiating gives \eqref{eq:mag-ratio}.

(d)$\Rightarrow$(b): suppose $T=\tz_G(\lam)<\tz_H(\cov^*\lam)$.  For $s<T$,
$\by=s\lam$ satisfies the hypotheses of (d).  As $s\uparrow T$ the right-hand
side of \eqref{eq:mag-ratio} tends to $0$, while the left-hand side tends to
$F_H(T\cov^*\lam)/F_H(0)>0$, a contradiction.

(b)$\Rightarrow$(a): take $\lam=\ones$.
\end{proof}

\begin{remark}\label{rem:mag-connected}
The same equivalence holds if all four statements are restricted to
\emph{connected} $m$-sheeted covers.  The implications (c)$\Rightarrow$(d)
$\Rightarrow$(b)$\Rightarrow$(a) are proved cover by cover, and in
(a)$\Rightarrow$(c) Proposition~\ref{prop:mag-deficit} produces a connected
cover when $D$ is connected.
\end{remark}

The magnetization form can be reduced to the case in which the root itself
carries no angle.  The following comparison is unconditional.

\begin{proposition}[The angle at the root]\label{prop:mag-root-angle}
Let $G$ be connected with couplings in $(0,\infty)$, $\cov\colon H\to G$ an
$m$-sheeted cover, $a\in V(G)$, and $\by\in\Kreg_G$ with $\cov^*\by\in\Kreg_H$.
Then
\[
  \arctan\overline M_{H,a}(\cov^*\by)-\arctan M_{G,a}(\by)\ \ge\
  \arctan\overline M_{H,a}(\cov^*\by^{(-a)})-\arctan M_{G,a}(\by^{(-a)}),
\]
with strict inequality if $y_a>0$ and the cover is nontrivial.  Consequently,
statement (c) of Theorem~\ref{thm:mag-equivalence} holds if and only if it holds
for all data with $y_a=0$; and if it holds, then \eqref{eq:mag-mag} is strict
whenever $y_a>0$ and the cover is nontrivial.
\end{proposition}

\begin{proof}
For $0\le u\le y_a$ let $\by(u)$ be $\by$ with its $a$-coordinate replaced by
$u$.  By downward closedness $\by(u)\in\Kreg_G$ and $\cov^*\by(u)\in\Kreg_H$.
Put $M(u)=M_{G,a}(\by(u))$, $M_x(u)=M_{H,x}(\cov^*\by(u))$ for $x\in I_a$, and
let $\overline M(u)$ be their average.  By \eqref{eq:mag-self},
$M'=1+M^2$, so $(\arctan M)'=1$.  In $H$ the variable $u$ is the common angle of
all $x\in I_a$, hence, by \eqref{eq:mag-self} again,
\[
  \overline M'=\frac1m\sum_{x\in I_a}(1+M_x^2)+\frac1m\sum_{\substack{x,x'\in I_a\\x\ne x'}}
  C_{H;x,x'}\ \ge\ 1+\overline M^2+\frac1m\sum_{x\ne x'}C_{H;x,x'} ,
\]
by convexity of the square.  The covariances are nonnegative
(Lemma~\ref{lem:mag-signs}\,(ii)), so $(\arctan\overline M)'\ge1$, and
integrating over $[0,y_a]$ proves the inequality.  If the cover is nontrivial,
some connected component of $H$ has at least two sheets and so contains two
distinct points $x,x'\in I_a$; for them
$C_{H;x,x'}(\cov^*\by(u))\ge g_H(x,x')>0$ by Lemma~\ref{lem:mag-signs}\,(iii).
Then $(\arctan\overline M)'>1$ on $[0,y_a]$, and the inequality is strict when
$y_a>0$.  The last two assertions follow, since $\arctan$ is increasing.
\end{proof}

\begin{corollary}[The weak inequality implies the equality statement]
\label{cor:mag-strict}
Fix $m\ge1$ and assume statement~(a) of Theorem~\ref{thm:mag-equivalence}.
Then for every connected graph $G$ with couplings $\bJ\in(0,\infty)^E$, every
nontrivial $m$-sheeted cover $\cov\colon H\to G$ and every direction $\lam$,
\[
  \tz_H(\cov^*\lam)<\tz_G(\lam).
\]
\end{corollary}

This is a consequence of the weak inequality for \emph{all} $m$-sheeted covers
of \emph{all} connected graphs, not an unconditional statement about a single
cover.  It justifies including the equality statement in
Conjecture~\ref{conj:main}: for each $m$, the weak form of the conjecture for
$m$-sheeted covers implies the full form for $m$-sheeted covers.

\begin{proof}
By Theorem~\ref{thm:mag-equivalence}, statements (b) and (d) hold.  Suppose
$\tz_H(\cov^*\lam)=\tz_G(\lam)=T$.  By Lemma~\ref{lem:simple-zero}, $T$ is a
simple zero of $t\mapsto F_G(t\lam)$.  Let $H_1,\dots,H_r$ be the connected
components of $H$.  Each is a connected cover of $G$ with positive couplings,
and $\cov^*\lam$ does not vanish on it (Lemma~\ref{lem:components}).  By the
same lemma $\tz_{H_c}(\cov^*\lam)\ge\tz_H(\cov^*\lam)=T$, so if the factor
$F_{H_c}(t\cov^*\lam)$ vanishes at $t=T$, then $T$ is its first zero, which is
simple by Lemma~\ref{lem:simple-zero}.  Hence each factor is either nonzero at
$T$ or has a simple zero there.  Since the cover is nontrivial, some component has at least two
sheets, and so $r\le m-1$.  Thus $F_H(t\cov^*\lam)$ vanishes at $T$ to order at
most $m-1$, while $F_G(t\lam)^m$ vanishes to order $m$.  For $0\le t<T$ both
are positive, and \eqref{eq:mag-ratio} with $\by=t\lam$ gives
$F_H(t\cov^*\lam)/F_G(t\lam)^m\le F_H(0)/F_G(0)^m$.  The left-hand side tends
to $+\infty$ as $t\uparrow T$, a contradiction.
\end{proof}

\subsection{Cacti}\label{sec:mag-cactus}

Recall from Section~\ref{sec:base} that a \emph{cactus} is a connected graph
in which every block is a bridge or a cycle, a pair of parallel edges counting
as a cycle of length two.  By Corollary~\ref{cor:small-cactus}, every finite
cover $H\to G$ of a cactus satisfies $\tz_H\le\tz_G$.  Together with the
results of this section this gives all forms of the comparison for cacti.

\begin{theorem}[Magnetization form for cacti]\label{thm:mag-cactus}
Let $G$ be a cactus with couplings $\bJ\in(0,\infty)^E$, let $m\ge1$ and let
$\cov\colon H\to G$ be any $m$-sheeted cover.  Then \eqref{eq:mag-mag} holds
for every $a\in V(G)$ and every $\by\in\Kreg_G$ with $\cov^*\by\in\Kreg_H$,
strictly if $y_a>0$ and the cover is nontrivial; \eqref{eq:mag-ratio} holds for
the same $\by$; and $\tz_H(\cov^*\lam)\le\tz_G(\lam)$ for every direction
$\lam$.
\end{theorem}

\begin{proof}
If \eqref{eq:mag-mag} failed, Proposition~\ref{prop:mag-deficit} would give an
$m$-sheeted cover of a cactus $G'$ with $\tz_{H'}>\tz_{G'}$, contradicting
Corollary~\ref{cor:small-cactus}.  Strictness follows from
Proposition~\ref{prop:mag-root-angle}, applied with \eqref{eq:mag-mag} at
$\by^{(-a)}$.  The proofs of (c)$\Rightarrow$(d)$\Rightarrow$(b) in
Theorem~\ref{thm:mag-equivalence} use only the given cover of the given graph,
so they apply here.
\end{proof}

For a regular cover all lifts $x\in I_a$ have the same magnetization, so in
that case \eqref{eq:mag-mag} compares each lift with the base.  For
nonregular covers the theorem concerns the fibre average only.

\subsection{Graphs with few vertices}\label{sec:mag-small}

For the inversion-free graphs of Section~\ref{sec:small-inversions}, in
particular for the graphs with few vertices of
Proposition~\ref{prop:small-bases}, the same forms of the comparison hold,
and the magnetizations can be compared lift by lift.

\begin{theorem}[Comparison on the first region for inversion-free graphs]
\label{thm:mag-small}
Let $G$ be an inversion-free connected graph, for instance one of the graphs
of Proposition~\ref{prop:small-bases}, with couplings $\bJ\in(0,\infty)^E$,
and let $\cov\colon H\to G$ be a finite cover with $m$ sheets.  Let
$\by\in[0,\infty)^V$ with $\cov^*\by\in\Kreg_H$.  Then $\by\in\Kreg_G$, and
the following hold.
\begin{enumerate}[label=\textup{(\roman*)}]
\item For every vertex $u$ with $y_u=0$ and every $x\in\cov^{-1}(u)$,
\[
  M_{H,x}(\cov^*\by)\ \ge\ M_{G,u}(\by).
\]
\item For every $a\in V$, $\overline M_{H,a}(\cov^*\by)\ge M_{G,a}(\by)$,
with strict inequality if $y_a>0$ and the cover is nontrivial.
\item One has
\[
  \frac{F_H(\cov^*\by)}{F_H(0)}\ \le\ \Bigl(\frac{F_G(\by)}{F_G(0)}\Bigr)^m ,
  \qquad\text{and hence}\qquad
  0<\ZZ_H(i\cov^*\by)\le\ZZ_G(i\by)^m .
\]
\end{enumerate}
\end{theorem}

\begin{proof}
By Lemma~\ref{lem:small-free-compare},
$\tz_H(\cov^*\lam)\le\tz_G(\lam)$ for every direction $\lam$.  If $\by\ne0$
and $\cov^*\by\in\Kreg_H$, then $\tz_H(\cov^*\by)>1$, hence $\tz_G(\by)>1$ and
$\by\in\Kreg_G$; and $0\in\Kreg_G$.

(i) Otherwise $(\by,u,x)$ would be a rooted inversion for $(\cov,\bJ)$
(Definition~\ref{def:small-inversion}), and $G$ is inversion-free.

(ii) Let first $y_a=0$.  Averaging (i) over $x\in I_a$ gives
$\overline M_{H,a}(\cov^*\by)\ge M_{G,a}(\by)$.  In general
$\by^{(-a)}\in\Kreg_G$ and $\cov^*\by^{(-a)}\in\Kreg_H$ by downward
closedness, so the right-hand side of the inequality of
Proposition~\ref{prop:mag-root-angle} is nonnegative by the case already
treated.  Hence so is its left-hand side, which is the claim, and the
proposition gives strictness if $y_a>0$ and the cover is nontrivial.

(iii) For $0\le s\le1$ we have $s\cov^*\by\in\Kreg_H$, so (ii) applies to
$s\by$.  The computation in the proof of (c)$\Rightarrow$(d) of
Theorem~\ref{thm:mag-equivalence} uses only the given cover of the given
graph, and gives the first inequality.  The second follows because
$F_H(0)=\ZZ_H(0)\le\ZZ_G(0)^m=F_G(0)^m$ by \eqref{eq:corr-ruozzi} and
$F_G(\by)>0$; and $F_H(\cov^*\by)>0$ since $\cov^*\by\in\Kreg_H$.
\end{proof}

The second inequality in (iii) is the form that Ruozzi's inequality
$\ZZ_H(\cov^*\bh)\le\ZZ_G(\bh)^m$ takes for imaginary fields, on the first
region of the cover.  Part (i) compares every lift with the base, also for
covers that are not regular; for cacti in general we know this only for the
fibre average (Theorem~\ref{thm:mag-cactus}).

\subsection{Restoring the field on a whole fibre}\label{sec:mag-restoration}

Let $X$ be a graph with couplings in $(0,\infty)$, let $\mageta\in\Kreg_X$ and let
$x_1,\dots,x_m$ be distinct vertices, $I=\{x_1,\dots,x_m\}$.  Define the
\emph{restoration polynomial}
\[
  Q(w)=\Bigl\langle\prod_{i=1}^m(w+i\sigma_{x_i})\Bigr\rangle_{X,i\mageta},
\]
and let $\rho$ be its largest real root.

\begin{lemma}[Restoration]\label{lem:mag-restoration}
\begin{enumerate}[label=\textup{(\roman*)}]
\item For $0<s<\pi$,
$F_X(\mageta+s\ones_I)=F_X(\mageta)(\sin s)^mQ(\cot s)$.
\item $Q$ is monic of degree $m$ with real coefficients, and all its roots are
real.
\item If $0<s\le\pi/2$ and $\mageta+s\ones_I\in\Kreg_X$, then $\rho<\cot s$.
\end{enumerate}
\end{lemma}

\begin{proof}
(i) For $\sigma=\pm1$, $e^{is\sigma}=\cos s+i\sigma\sin s=\sin s\,(\cot s+i\sigma)$.

(ii) The leading coefficient is $\avg1=1$.  For real $w$, the spin flip and
complex conjugation show $\overline{Q(w)}=Q(w)$, so the coefficients are real.
Consider the multivariate polynomial
$Q(\mathbf w)=\avg{\prod_i(w_i+i\sigma_{x_i})}_{X,i\mageta}$, and let $X'$ be $X$
with new vertices $o_1,\dots,o_m$, an edge of coupling $\epsilon>0$ between
$o_i$ and $x_i$, field $i(\pi/2-\epsilon w_i)$ at $o_i$, and fields
$i\mageta$ on $X$.  If $\im w_i>0$ for all $i$, every component of $X'$
containing some $o_i$ has a vertex whose field has positive real part
$\epsilon\im w_i$, and all other fields are imaginary, so its partition
function is nonzero by Lemma~\ref{lem:boundary-ly}.  The other components are
components of $X$, whose factors are positive by Lemma~\ref{lem:components}.
Summing over the spins at the $o_i$, and using
$2\cosh(\epsilon\sigma+i\pi/2-i\epsilon w)=2i\sinh(\epsilon(\sigma-iw))$,
\[
  \frac{\ZZ_{X'}}{(2i\epsilon)^mF_X(\mageta)}
  =\Bigl\langle\prod_i\frac{\sinh(\epsilon(\sigma_{x_i}-iw_i))}{\epsilon}\Bigr\rangle_{X,i\mageta}
  \longrightarrow(-i)^mQ(\mathbf w)\qquad(\epsilon\downarrow0),
\]
uniformly on compact subsets of $\C^m$.  If $Q(\mathbf w^0)=0$ with all
$\im w^0_i>0$, then $\zeta\mapsto Q(\mathbf w^0+\zeta\ones)$ is a monic
polynomial vanishing at $0$, the limit of functions without zeros on a small
disc around $0$, which contradicts Hurwitz's theorem.  Hence
$Q(w,\dots,w)$ has no zeros in the upper half-plane, and, having real
coefficients, none in the lower half-plane either.

(iii) By downward closedness $\mageta+r\ones_I\in\Kreg_X$ for $0\le r\le s$, so
by (i) $Q(\cot r)\ne0$ for $r\in(0,s]$.  Thus $Q$ has no root in
$[\cot s,\infty)$.
\end{proof}

For nonempty $A\subseteq\{1,\dots,m\}$ put
$u_A=-\partial_{x_A}\log F_X(\mageta)$, the mixed derivative in the distinct
coordinates $x_i$, $i\in A$.  Thus $u_{\{i\}}=M_{X,x_i}(\mageta)$,
$u_{\{i,j\}}=C_{X;x_i,x_j}(\mageta)$, and $u_A\ge0$ by
Lemma~\ref{lem:mag-signs}\,(ii).

\begin{lemma}[A matching lower bound]\label{lem:mag-matching}
Let $L$ be a forest on $\{1,\dots,m\}$ and let $A_L$ be the real symmetric
matrix with diagonal entries $u_{\{i\}}$, entries $\sqrt{u_{\{i,j\}}}$ for
$ij\in L$, and $0$ otherwise.  Then $\rho\ge\lambda_{\max}(A_L)$, and in
particular
\[
  \rho\ \ge\ \frac1m\Bigl(\sum_iu_{\{i\}}+2\sum_{ij\in L}\sqrt{u_{\{i,j\}}}\Bigr).
\]
\end{lemma}

\begin{proof}
For distinct coordinates, the moments of the complex average are
$\avg{\prod_{i\in S}i\sigma_{x_i}}=\partial_{x_S}F_X(\mageta)/F_X(\mageta)$,
and the formula for derivatives of an exponential in distinct variables gives
$\partial_{x_S}F_X/F_X=\sum_\pi\prod_{A\in\pi}\partial_{x_A}\log F_X$, the sum
over partitions $\pi$ of $S$.  Hence
\[
  z^mQ(1/z)=P(z):=\sum_{\mathcal A}\prod_{A\in\mathcal A}\bigl(-u_Az^{\abs A}\bigr),
\]
where $\mathcal A$ runs over the families of pairwise disjoint nonempty subsets
of $\{1,\dots,m\}$, including the empty family.  Define $P_I$ in the same way
for families of subsets of $I\subseteq\{1,\dots,m\}$, with $P_\varnothing=1$.

\emph{Claim: if the $u_A$ are treated as indeterminates, the coefficients of
the formal power series $1/P_I(z)$ are polynomials in the $u_A$ with
nonnegative integer coefficients.}  For $j\in I$, separating the families
according to the member containing $j$,
\[
  P_I=P_{I-j}-\sum_{A\ni j,\,A\subseteq I}u_Az^{\abs A}P_{I-A},\qquad
  \frac{P_{I-j}}{P_I}=\Bigl(1-\sum_{A\ni j}u_Az^{\abs A}\frac{P_{I-A}}{P_{I-j}}\Bigr)^{-1}.
\]
The ratio $P_{I-A}/P_{I-j}$ is a product of ratios $P_{J-k}/P_J$ with
$\abs J<\abs I$, obtained by removing the points of $A-j$ one at a time.  By
induction on $\abs I$ these have nonnegative coefficients, and the bracket is
$1$ minus a series with nonnegative coefficients and no constant term, so its
inverse is a geometric series with nonnegative coefficients.  Since $1/P_I$ is
the product of such ratios along a chain from $I$ down to $\varnothing$, the
claim follows.

By the claim, the coefficients of $1/P$ are nonnegative and nondecreasing in
each $u_A\ge0$.  The radius of convergence $R$ of $1/P$ is the smallest modulus
of a zero of $P$, and these zeros are the reciprocals of the nonzero roots of
$Q$.  By Pringsheim's theorem $z=R$ is a singular point when $R<\infty$, so
$1/R$ is a positive root of $Q$ of maximal modulus; hence $1/R=\rho$, with
$\rho=0$ if $R=\infty$.  Replacing $u_A$ by $0$ for $\abs A\ge3$ and for pairs
outside $L$ decreases every coefficient of $1/P$ and therefore does not
decrease the radius.  For the forest $L$ the resulting polynomial is
\[
  \sum_N\prod_{ij\in N}\bigl(-u_{\{i,j\}}z^2\bigr)\prod_{i\notin V(N)}\bigl(1-u_{\{i\}}z\bigr)
  =\det(\mathrm{Id}-zA_L),
\]
the sum over matchings $N$ of $L$: in the expansion of the determinant, only
permutations made of fixed points and transpositions along edges of $L$
contribute, because $L$ has no cycles.  The radius of convergence of
$1/\det(\mathrm{Id}-zA_L)$ is $1/\lambda_{\max}(A_L)$, since $A_L$ is symmetric
with nonnegative entries, so its spectral radius is $\lambda_{\max}(A_L)$.
Hence $\rho\ge\lambda_{\max}(A_L)$.  The last inequality is the Rayleigh
quotient of $A_L$ at the vector $\ones$.
\end{proof}

We now specialize to a fibre.  Let $G$ be connected, not a tree, with
couplings in $(0,\infty)$; let $n=\abs{V(G)}$ and $p=\min_e\tanh J_e$.  For a
spanning tree $\mathcal D$ of $G$ and $u\in V$, let $P_{\mathcal D}(a,u)$ be the
product of $\tanh J_f$ over the edges $f$ of the path in $\mathcal D$ from $a$
to $u$ (the empty product is $1$).  Define
\[
  q_a=\max_{\mathcal D}\ \min_{e=uv\notin\mathcal D}
      P_{\mathcal D}(a,u)\,\tanh J_e\,P_{\mathcal D}(v,a),\qquad
  \gamma_{a,m}=2\Bigl(1-\frac1m\Bigr)\sqrt{q_a}.
\]
The minimum is over a nonempty set because $G$ is not a tree.  Each product is
the weight of the fundamental closed walk of $e$ at $a$, of length at most
$2n-1$, so $p^{2n-1}\le q_a<1$; and $\gamma_{a,m}\ge\sqrt{q_a}$ for $m\ge2$.
The number $q_a$ depends only on $G$ and its couplings.

\begin{lemma}\label{lem:mag-fibre-tree}
If $H\to G$ is a connected cover with $m\ge2$ sheets, there is a spanning tree
$L$ on $I_a$ such that $g_H(x,x')\ge q_a$ for every edge $xx'$ of $L$.
\end{lemma}

\begin{proof}
Take a spanning tree $\mathcal D$ attaining the maximum and label the fibres as
in Section~\ref{sec:setup-covers}, with permutations $\tau_e$ for
$e\notin\mathcal D$.  The lift of the fundamental closed walk of $e$ starting
at the point of $I_a$ with label $j$ ends at the point with label $\tau_e(j)$.
Since $H$ is connected, the $\tau_e$ generate a transitive group, so the graph
on $I_a$ with edges $\{j,\tau_e(j)\}$, $j\ne\tau_e(j)$, is connected; let $L$
be a spanning tree of it.  For an edge of $L$ the lifted walk joins its two
distinct endpoints and has weight at least $q_a$; it contains a path between
them, using each of its edges at most once, whose weight is at least that of
the walk.  Lemma~\ref{lem:mag-signs}\,(iii) gives $g_H\ge q_a$.
\end{proof}

\begin{proposition}[Fibre restoration bound]\label{prop:mag-fibre-bound}
Let $G$ be connected and not a tree, with couplings in $(0,\infty)$, let
$\cov\colon H\to G$ be a connected cover with $m\ge2$ sheets, $a\in V(G)$, and
$\mageta\in\Kreg_H$ with $\eta_x=0$ for all $x\in I_a$.  Let $Q$ and $\rho$ be
the restoration polynomial and its largest root for $X=H$ and $I=I_a$, and put
$\overline M=\overline M_{H,a}(\mageta)$.  Then
\begin{equation}\label{eq:mag-fibre-bound}
  \rho\ \ge\ \overline M+\gamma_{a,m}\sqrt{1+\overline M^2}.
\end{equation}
Consequently, if $0<s\le\pi/2$ and $\mageta+s\ones_{I_a}\in\Kreg_H$, then
$\overline M+\gamma_{a,m}\sqrt{1+\overline M^2}<\cot s$.
\end{proposition}

\begin{proof}
Write $M_x=M_{H,x}(\mageta)$ and $h_x=\sqrt{1+M_x^2}$.  Let $x,x'\in I_a$ be
distinct.  Both coordinates vanish at $\mageta$, and
Lemma~\ref{lem:mag-pin}\,(iv), applied to the connected graph $H$, gives
$C_{H;x,x'}\ge g_H(x,x')(1+M_x^2)$, and the same with $x,x'$ exchanged.  Hence
$\sqrt{C_{H;x,x'}}\ge\sqrt{g_H(x,x')}\max(h_x,h_{x'})$.  Take $L$ from
Lemma~\ref{lem:mag-fibre-tree} and root it at a point $x_*$ with minimal $h$.
Assigning to every other point the edge to its parent,
\[
  \sum_{xx'\in L}\max(h_x,h_{x'})\ \ge\sum_{x\ne x_*}h_x\ \ge\
  \Bigl(1-\frac1m\Bigr)\sum_{x\in I_a}h_x\ \ge\ (m-1)\sqrt{1+\overline M^2},
\]
the last step by convexity of $u\mapsto\sqrt{1+u^2}$.  Inserting this into
Lemma~\ref{lem:mag-matching} gives \eqref{eq:mag-fibre-bound}.  The last
assertion follows from Lemma~\ref{lem:mag-restoration}\,(iii).
\end{proof}

\subsection{An explicit bound}\label{sec:mag-explicit}

\begin{lemma}[The time $s_a$]\label{lem:mag-sa}
Let $G$ be connected and not a tree, with couplings in $(0,\infty)$, let $\lam$
be a direction, $T=\tz_G(\lam)$, and $a$ a vertex with $\lambda_a>0$.  For
$s\in[0,T]$ we have $s\lam^{(-a)}\in\Kreg_G$, and the function
\[
  \Phi_a(s)=s\lambda_a+\psi_{G,a}(s\lam^{(-a)})+\arcsin\bigl(\sqrt{q_a}\sin(s\lambda_a)\bigr)
\]
is continuous and strictly increasing on $[0,T]$, with $\Phi_a(0)=0$ and
$\Phi_a(T)>\pi/2$.  Let $s_a=s_a(G,\bJ,\lam)\in(0,T)$ be the unique solution of
$\Phi_a(s)=\pi/2$.  With $\magb=s_a\lam^{(-a)}$,
\begin{equation}\label{eq:mag-sa-cot}
  \cot(s_a\lambda_a)=M_{G,a}(\magb)+\sqrt{q_a}\sqrt{1+M_{G,a}(\magb)^2}.
\end{equation}
\end{lemma}

The time $s_a$ is computed from $G$, its couplings and $\lam$ alone; it does
not involve any cover, nor the number of sheets.

\begin{proof}
For $s<T$, $s\lam^{(-a)}\le s\lam\in\Kreg_G$; for $s=T$ use
Lemma~\ref{lem:mag-pin}\,(ii), which also gives $T\lambda_a\le\pi/2$ and
$T\lambda_a+\psi_{G,a}(T\lam^{(-a)})=\pi/2$.  The first term of $\Phi_a$ is
strictly increasing, the second is nondecreasing by
Lemma~\ref{lem:mag-signs}\,(ii), and the third is nondecreasing because
$s\lambda_a\in[0,\pi/2]$.  At $s=T$ the first two terms sum to $\pi/2$ and the
third is positive.  For \eqref{eq:mag-sa-cot}, the equation $\Phi_a(s_a)=\pi/2$
says $\cos(s_a\lambda_a+\psi)=\sqrt{q_a}\sin(s_a\lambda_a)$ with
$\psi=\psi_{G,a}(\magb)$.  Divide by $\sin(s_a\lambda_a)\cos\psi>0$ and use
$\tan\psi=M_{G,a}(\magb)$.
\end{proof}

\begin{theorem}[Explicit bound]\label{thm:mag-explicit-bound}
Let $G$ be connected and not a tree, with couplings $\bJ\in(0,\infty)^E$, let
$\lam$ be a direction, $a$ a vertex with $\lambda_a>0$, and $m\ge2$.  Suppose
that some connected $m$-sheeted cover $\cov\colon H\to G$ satisfies
\[
  \tz_H(\cov^*\lam)>s_a(G,\bJ,\lam).
\]
Then there are a connected graph $G'$ with positive couplings and a connected
$m$-sheeted cover $H'\to G'$ such that $\tz_{H'}>\tz_{G'}$ in the common field.
Here $G'$ is obtained from finitely many copies of $G$, joined by bridges to one
new vertex, by attaching pendant edges; it is not $G$ itself.  The hypothesis
does not require $\tz_H(\cov^*\lam)>\tz_G(\lam)$.
\end{theorem}

\begin{proof}
Put $\magb=s_a\lam^{(-a)}$ and $s=s_a\lambda_a\in(0,\pi/2]$.  By hypothesis
$s_a\cov^*\lam\in\Kreg_H$, so by downward closedness $\cov^*\magb\in\Kreg_H$,
and $\cov^*\magb+s\ones_{I_a}=s_a\cov^*\lam\in\Kreg_H$.  The coordinates of
$\cov^*\magb$ on $I_a$ vanish.  With $f(u)=u+\sqrt{q_a}\sqrt{1+u^2}$,
Proposition~\ref{prop:mag-fibre-bound}, $\gamma_{a,m}\ge\sqrt{q_a}$ and
\eqref{eq:mag-sa-cot} give
\[
  f\bigl(\overline M_{H,a}(\cov^*\magb)\bigr)\ <\ \cot s\ =\ f\bigl(M_{G,a}(\magb)\bigr).
\]
Since $f$ is strictly increasing on $[0,\infty)$,
$\overline M_{H,a}(\cov^*\magb)<M_{G,a}(\magb)$.  As $\magb\in\Kreg_G$
(Lemma~\ref{lem:mag-sa}), Proposition~\ref{prop:mag-deficit} applies.
\end{proof}

\begin{corollary}[The conjecture as an explicit bound]\label{cor:mag-bound-equivalence}
\begin{enumerate}[label=\textup{(\roman*)}]
\item Fix $m\ge2$ and assume statement~(a) of Theorem~\ref{thm:mag-equivalence}
for $m$.  Then for every connected graph $G$ that is not a tree, all couplings,
every direction $\lam$ and every connected $m$-sheeted cover $H\to G$,
\begin{equation}\label{eq:mag-bound}
  \tz_H(\cov^*\lam)\ \le\ \min_{a:\lambda_a>0}s_a(G,\bJ,\lam)\ <\ \tz_G(\lam).
\end{equation}
\item Conjecture~\ref{conj:main} holds if and only if \eqref{eq:mag-bound}
holds for all connected graphs $G$ that are not trees, all couplings, all
directions and all connected covers with at least two sheets.
\item Unconditionally, \eqref{eq:mag-bound} holds for every connected graph $G$
that is not a tree, all couplings, every direction $\lam$, and every connected
cover $H\to G$ that is a composition of two-sheeted covers
$H=H_r\to\cdots\to H_1\to G$, $r\ge1$.
\end{enumerate}
\end{corollary}

\begin{proof}
(i) is the contrapositive of Theorem~\ref{thm:mag-explicit-bound}.

(ii) If the conjecture holds, then statement~(a) holds for every $m$ and (i)
applies.  Conversely, let $H\to G$ be a cover of a connected graph.  If $G$ is a
tree, the cover is trivial.  Otherwise, by Lemma~\ref{lem:components},
$\tz_H$ is the minimum over the components of $H$; components with one sheet
are copies of $G$, and components with at least two sheets satisfy
$\tz\le\min_as_a<\tz_G$ by \eqref{eq:mag-bound} with $\lam=\ones$.  Hence
$\tz_H\le\tz_G$ for all covers, and Corollary~\ref{cor:mag-strict} gives the
equality statement.

(iii) For $m=2$, statement~(a) holds: a connected two-sheeted cover satisfies
$\tz_H<\tz_G$ by Theorem~\ref{thm:double-strict} with $\lam=\ones$, and a
disconnected two-sheeted cover of a connected graph is a pair of copies of it.
By (i), $\tz_{H_1}(\lam_1)\le\min_as_a$, where $\lam_1$ is the pullback of
$\lam$.  Every $H_i$ is connected, being the image of the connected graph $H$.
By statement~(b) of Theorem~\ref{thm:mag-equivalence} for $m=2$, applied to the
cover $H_{i+1}\to H_i$ of the connected graph $H_i$ with the pulled-back
direction, $\tz_{H_{i+1}}\le\tz_{H_i}$.  Hence
$\tz_H(\cov^*\lam)\le\tz_{H_1}(\lam_1)$.
\end{proof}

\subsection{A uniform relative gap}\label{sec:mag-uniform}

\begin{lemma}[Slope of the root phase]\label{lem:mag-slope}
Let $G$ be connected with $n=\abs{V(G)}\ge2$ vertices and couplings in
$(0,\infty)$, and let $p=\min_e\tanh J_e$.  Let $\lam$ be a direction,
$T=\tz_G(\lam)$, $a$ a vertex with $\lambda_a=\max_v\lambda_v$, $y_a=T\lambda_a$
and $\magb=T\lam^{(-a)}$.  Put
\[
  L=1+(n-1)p^{-(n-1)},\qquad h_0=1+\frac{p^{n-1}}{2(n-1)}.
\]
\begin{enumerate}[label=\textup{(\roman*)}]
\item $\pi/(2n)\le y_a\le\pi/2$.
\item For $u\in[0,1]$, $u\magb\in\Kreg_G$, and $\Phi(u)=uy_a+\psi_{G,a}(u\magb)$
satisfies $\Phi(1)=\pi/2$ and $0\le\Phi'(u)\le y_aL\le\pi L/2$.
\item $h_0\magb\in\Kreg_G$ and $M_{G,a}(h_0\magb)\le\cot(y_a/2)$.
\end{enumerate}
\end{lemma}

\begin{proof}
(i) The upper bound is Lemma~\ref{lem:mag-pin}\,(ii).  Since
$F_G(t\lam)=\sum_\sigma w_G(\sigma)\cos(t\lam\cdot\sigma)>0$ when
$t\sum_v\lambda_v<\pi/2$, we have $T\ge\pi/(2\sum_v\lambda_v)\ge\pi/(2n\lambda_a)$.

Write $b_v$ for the coordinates of $\magb$, so $b_a=0$.
For $s\ge0$ with $s\magb\in\Kreg_G$, let $\alpha(s)=\pi/2-\psi_{G,a}(s\magb)\in(0,\pi/2]$.
We show
\begin{equation}\label{eq:mag-slope}
  0\le-\alpha'(s)\le D_a:=\sum_{v\ne a}\frac{b_v}{g_G(a,v)}\le(n-1)p^{-(n-1)}y_a .
\end{equation}
Indeed $-\alpha'(s)=\sum_{v\ne a}b_v\partial_v\psi_{G,a}(s\magb)$, and by
Lemma~\ref{lem:mag-pin}\,(iii), $\partial_v\psi_{G,a}(s\magb)=F_v(\mathbf p)/F_a(\mathbf p)$,
where $\mathbf p$ is the first-zero point above $s\magb$ and both derivatives are
negative.  By Lemma~\ref{lem:mag-pin}\,(v) with the roles $u=v$, $v=a$, at
points of $\Kreg_G$ we have $-F_a=M_{G,a}F_G\ge g_G(a,v)M_{G,v}F_G=-g_G(a,v)F_v$.
Since $\mathbf p$ is a limit of points $r\mathbf p\in\Kreg_G$, also
$-F_a(\mathbf p)\ge g_G(a,v)(-F_v(\mathbf p))$, that is,
$0<F_v(\mathbf p)/F_a(\mathbf p)\le1/g_G(a,v)$.  Finally
$g_G(a,v)\ge p^{n-1}$ by Lemma~\ref{lem:mag-signs}\,(iii), applied to a path
with at most $n-1$ edges, and $b_v=T\lambda_v\le y_a$.

(ii) $u\magb\in\Kreg_G$ since $\magb\in\Kreg_G$ (Lemma~\ref{lem:mag-pin}\,(ii));
$\Phi(1)=\pi/2$ by the same lemma; and
$\Phi'=y_a-\alpha'\in[y_a,y_a+D_a]\subseteq[0,y_aL]$ by \eqref{eq:mag-slope}.

(iii) If $\magb=0$ there is nothing to prove.  Otherwise let $s_1$ be the
first zero of $s\mapsto F_G(s\magb)$; then $s_1>1$, and $s\magb\in\Kreg_G$
exactly for $s<s_1$.  Suppose $s_1\le h_0$.  For $1\le s<s_1$,
\eqref{eq:mag-slope} and $\alpha(1)=y_a$ give
$\alpha(s)\ge y_a-(h_0-1)D_a\ge y_a/2$.  On the other hand, as $s\uparrow s_1$,
$F_G(s\magb)\downarrow0$ while $-F_a(s\magb)$ tends to
$-F_a(s_1\magb)>0$ by Lemma~\ref{lem:simple-zero}, so $M_{G,a}(s\magb)\to\infty$
and $\alpha(s)\to0$, a contradiction.  Hence $s_1>h_0$, $h_0\magb\in\Kreg_G$, and
$\alpha(h_0)\ge y_a/2$, so $M_{G,a}(h_0\magb)=\cot\alpha(h_0)\le\cot(y_a/2)$.
\end{proof}

\begin{corollary}[A uniform relative gap]\label{cor:mag-uniform-ratio}
For $n\ge2$ and $p\in(0,1)$ put
\[
  \varepsilon_{n,p}=\frac{2p^{\,n-1/2}\sin(\pi/(4n))}{\pi\bigl(1+(n-1)p^{-(n-1)}\bigr)}\in(0,1/2).
\]
Let $G$ be connected and not a tree, with $n$ vertices and couplings in
$(0,\infty)$ with $\min_e\tanh J_e\ge p$, let $\lam$ be a direction and $a$ a
vertex with $\lambda_a=\max_v\lambda_v$.  Then
$s_a(G,\bJ,\lam)\le(1-\varepsilon_{n,p})\tz_G(\lam)$.  Consequently:
\begin{enumerate}[label=\textup{(\roman*)}]
\item if statement~(a) of Theorem~\ref{thm:mag-equivalence} holds for $m\ge2$,
then every connected $m$-sheeted cover satisfies
$\tz_H(\cov^*\lam)\le(1-\varepsilon_{n,p})\tz_G(\lam)$;
\item unconditionally, if some connected $m$-sheeted cover of such a $G$
satisfies $\tz_H(\cov^*\lam)>(1-\varepsilon_{n,p})\tz_G(\lam)$, then there is a
strict common-field counterexample with $m$ sheets as in
Theorem~\ref{thm:mag-explicit-bound}.
\end{enumerate}
\end{corollary}

The number $\varepsilon_{n,p}$ involves neither the number of edges, nor an
upper bound on the couplings, nor the number of sheets, nor the support of
$\lam$.  It is increasing in $p$, so the bound in (i) is uniform over all
couplings bounded below by a fixed positive number.

\begin{proof}
Let $p_0=\min_e\tanh J_e\ge p$.  Since $\varepsilon_{n,\cdot}$ is increasing,
it suffices to treat $p=p_0$.  As $L\ge n\ge2$, $\varepsilon_{n,p}\le1/\pi<1/2$.
Put $u=1-\varepsilon_{n,p}\in(1/2,1)$, so that $uy_a\in[\pi/(4n),\pi/2]$ by
Lemma~\ref{lem:mag-slope}\,(i).  In the notation of that lemma
$\Phi_a(uT)=\Phi(u)+\arcsin(\sqrt{q_a}\sin(uy_a))$, and
\[
  \Phi(u)\ge\frac\pi2-\varepsilon_{n,p}\frac{\pi L}2,\qquad
  \arcsin\bigl(\sqrt{q_a}\sin(uy_a)\bigr)\ge p^{\,n-1/2}\sin\frac{\pi}{4n}
  =\varepsilon_{n,p}\frac{\pi L}2,
\]
using Lemma~\ref{lem:mag-slope}\,(ii) and $\sqrt{q_a}\ge p^{n-1/2}$.  Hence
$\Phi_a(uT)\ge\pi/2$, and since $\Phi_a$ is increasing, $s_a\le uT$.  Parts (i)
and (ii) follow from Corollary~\ref{cor:mag-bound-equivalence}\,(i) and
Theorem~\ref{thm:mag-explicit-bound}.
\end{proof}

\subsection{Reversals are visible in cumulants of bounded order}
\label{sec:mag-cumulants}

Let $G$ be connected and not a tree, with couplings in $(0,\infty)$, let $\lam$
be a direction and $T=\tz_G(\lam)$.  For a vertex $a$ with $\lambda_a>0$ put
$\magb=T\lam^{(-a)}$, $\magb_G=\magb$ and $\magb_H=\cov^*\magb$ for a cover
$\cov\colon H\to G$.  For $X\in\{G,H\}$ and $x\in V(X)$ let
\begin{equation}\label{eq:mag-A}
  A_{X,x,j}=\frac{(-1)^j}{(2j+1)!}\,
  \kappa_{X,0}\bigl(\sigma_x,\underbrace{S_X,\dots,S_X}_{2j+1}\bigr),\qquad
  S_X=\sum_{v\in V(X)}(\magb_X)_v\sigma_v ,
\end{equation}
where $\kappa_{X,0}$ is the joint cumulant at zero field.  By
Lemma~\ref{lem:mag-signs} (and the cumulant expansion in its proof),
$A_{X,x,j}\ge0$ and
\begin{equation}\label{eq:mag-series}
  M_{X,x}(u\magb_X)=\sum_{j\ge0}A_{X,x,j}\,u^{2j+1}\qquad\text{whenever }u\magb_X\in\Kreg_X,\ u\ge0 .
\end{equation}
Write $P_{X,x,k}=\sum_{j=0}^kA_{X,x,j}$.  When $\lambda_a=\max_v\lambda_v$ we
also use the quantities
\[
  B_{X,x,j}=\frac{(-1)^j}{(2j+1)!}\,\kappa_{X,0}\bigl(\sigma_x,W_X,\dots,W_X\bigr),\qquad
  W_X=\frac1{\lambda_a}\sum_{v\in V(X)}(\lam^{(-a)}_X)_v\sigma_v ,
\]
with $2j+1$ copies of $W_X$ and $\lam^{(-a)}_H=\cov^*\lam^{(-a)}$.  They do not
involve $T$: in the common field $W_G=\sum_{v\ne a}\sigma_v$ and
$W_H=\sum_{x\notin I_a}\sigma_x$.  Since $\magb=y_a\lam^{(-a)}/\lambda_a$ with
$y_a=T\lambda_a$, we have $A_{X,x,j}=y_a^{2j+1}B_{X,x,j}$.

\begin{theorem}[Cumulant deficits]\label{thm:mag-finite-order}
Let $G$, $\bJ$, $\lam$ and $T$ be as above, $n=\abs{V(G)}$,
$p=\min_e\tanh J_e$, and let $\cov\colon H\to G$ be a connected cover with
$m\ge2$ sheets such that $\tz_H(\cov^*\lam)>T$.  No conjecture is assumed.
\begin{enumerate}[label=\textup{(\roman*)}]
\item Let $a$ be any vertex with $\lambda_a>0$, let $h>1$ with $h\magb\in\Kreg_G$
(such $h$ exist), and let $k\ge1$ be an integer with
\begin{equation}\label{eq:mag-k-condition}
  h^{-(2k+3)}M_{G,a}(h\magb)\le\tfrac12\sqrt{q_a}.
\end{equation}
Then
\begin{equation}\label{eq:mag-partial-deficit}
  P_{G,a,k}-\frac1m\sum_{x\in I_a}P_{H,x,k}\ >\ \tfrac12\sqrt{q_a},
\end{equation}
and there is $j\in\{1,\dots,k\}$ with
$A_{G,a,j}-\frac1m\sum_{x\in I_a}A_{H,x,j}>\sqrt{q_a}/(2k)$.
\item Let $a$ be a vertex with $\lambda_a=\max_v\lambda_v$, and let
\[
  h_0=1+\frac{p^{n-1}}{2(n-1)},\qquad d_0=p^{\,n-1/2},\qquad
  k=\min\Bigl\{j\ge1:\ h_0^{-(2j+3)}\cot\frac{\pi}{4n}\le\frac{d_0}2\Bigr\}.
\]
Then there is $j\in\{1,\dots,k\}$ with
\begin{equation}\label{eq:mag-B-deficit}
  B_{G,a,j}-\frac1m\sum_{x\in I_a}B_{H,x,j}\ >\ \frac{d_0}{2k(\pi/2)^{2j+1}} .
\end{equation}
\end{enumerate}
\end{theorem}

The two parts differ in what the order and the quantities depend on.  In (i),
the admissible $k$ depends on $h$, on the couplings and on $\lam$ through $T$,
and the coefficients $A_{X,x,j}$ involve $\magb=T\lam^{(-a)}$, hence the first
zero of the base.  In (ii), with the root at a vertex of maximal $\lambda_a$,
the order $k$ depends only on $n$ and $p$, and \eqref{eq:mag-B-deficit} involves
only zero-field cumulants and the direction, not $T$.  Neither part depends on
the number of sheets or on the wiring of the cover.  The cumulants that occur
have orders $4,\dots,2k+2$.

\begin{proof}
(i) Since $\magb\in\Kreg_G$ (Lemma~\ref{lem:mag-pin}\,(ii)) and $\Kreg_G$ is
relatively open, some $h>1$ has $h\magb\in\Kreg_G$.  Since $\tz_H>T$, we have
$T\cov^*\lam\in\Kreg_H$, hence $\cov^*\magb\in\Kreg_H$, and
$\cov^*\magb+y_a\ones_{I_a}=T\cov^*\lam\in\Kreg_H$ with $y_a=T\lambda_a\in(0,\pi/2]$.
By Proposition~\ref{prop:mag-fibre-bound} and Lemma~\ref{lem:mag-pin}\,(ii),
\begin{equation}\label{eq:mag-gap}
  M_{G,a}(\magb)-\overline M_{H,a}(\cov^*\magb)\ >\
  \gamma_{a,m}\sqrt{1+\overline M_{H,a}(\cov^*\magb)^2}\ \ge\ \sqrt{q_a}.
\end{equation}
By \eqref{eq:mag-series} with $u=1$ and $u=h$, and since every omitted index
$j\ge k+1$ has $2j+1\ge2k+3$,
\[
  M_{G,a}(\magb)-P_{G,a,k}=\sum_{j>k}A_{G,a,j}\le h^{-(2k+3)}\sum_{j>k}A_{G,a,j}h^{2j+1}
  \le h^{-(2k+3)}M_{G,a}(h\magb)\le\tfrac12\sqrt{q_a}.
\]
On the cover the omitted terms are nonnegative, so
$P_{H,x,k}\le M_{H,x}(\cov^*\magb)$.  Subtracting and using \eqref{eq:mag-gap}
gives \eqref{eq:mag-partial-deficit}.  The term $j=0$ is
$A_{X,x,0}=\sum_v(\magb_X)_v\,g_X(x,v)$, and by Theorem~\ref{thm:D}\,(i), for
every $x\in I_a$,
\[
  A_{H,x,0}=\sum_{v\in V(G)}b_v\sum_{z\in I_v}g_H(x,z)\ \ge\ \sum_vb_v\,g_G(a,v)=A_{G,a,0}.
\]
Hence the sum of the $k$ differences with $1\le j\le k$ exceeds
$\frac12\sqrt{q_a}$, and one of them exceeds $\sqrt{q_a}/(2k)$.

(ii) By Lemma~\ref{lem:mag-slope}\,(iii) and (i), $h_0\magb\in\Kreg_G$ and
$M_{G,a}(h_0\magb)\le\cot(y_a/2)\le\cot(\pi/(4n))$.  Since
$\sqrt{q_a}\ge d_0$, the integer $k$ of (ii) satisfies
\eqref{eq:mag-k-condition} with $h=h_0$.  By part~(i) some $j\in\{1,\dots,k\}$
has a difference of the $A$'s larger than $\sqrt{q_a}/(2k)\ge d_0/(2k)$.
Dividing by $y_a^{2j+1}\le(\pi/2)^{2j+1}$ gives \eqref{eq:mag-B-deficit}.
\end{proof}

\begin{remark}\label{rem:mag-finite-order}
\begin{enumerate}[label=\textup{(\roman*)}]
\item To prove $\tz_H(\cov^*\lam)\le\tz_G(\lam)$ for a given connected cover,
it suffices to find one vertex $a$ with $\lambda_a>0$ and one admissible pair
$(h,k)$ for which the reverse of \eqref{eq:mag-partial-deficit} holds, that is,
a finite-order inequality between zero-field cumulants.  We do not claim that
the reverse inequality holds order by order, nor that finitely many zero-field
cumulants characterize the comparison.
\item If $\lam$ is supported on a single vertex $a$, then $\magb=0$, all
$A_{X,x,j}$ vanish, and \eqref{eq:mag-partial-deficit} cannot hold; this
recovers, for such directions and for the covers considered in this section,
the inequality of Theorem~\ref{thm:D}\,(iii) in the case of one vertex, but not
its equality statement.
\end{enumerate}
\end{remark}

\providecommand{\stcP}{\mathcal P}
\providecommand{\stcLT}{\textup{(LT)}}
\providecommand{\stcLTavg}{\textup{(LT-avg)}}
\providecommand{\stcLTzero}{\textup{(LT-0)}}
\providecommand{\stcLTp}{\textup{(LT$'$)}}

\section{Stronger conjectures and numerical evidence}\label{sec:stronger}

This section states three conjectures that are stronger than
Conjecture~\ref{conj:main}, proves that each of them implies it, and reports
computer searches for counterexamples.  It ends with a question about all
zeros, not only the first one, and with a summary of the numerical evidence
for Conjecture~\ref{conj:main} itself.

We state the three conjectures tentatively.  We are less confident of them
than of Conjecture~\ref{conj:main}, for two reasons that apply to each of
them: there are families of examples along which the inequality, although it
continues to hold, becomes tight, and the searches are finite and in part
carried out in floating-point arithmetic.  For each conjecture we say
precisely which comparisons were exact.  The searches concern finitely many
graphs, covers and couplings and prove nothing beyond them; their inputs and
methods are listed in Appendix~\ref{app:searches}.  Natural strengthenings
that are false are collected in Section~\ref{sec:failed}.

Throughout the section the field is the common one unless a direction is
mentioned, and we write $P_{X,x}(t)=P_{X,x}(t;\ones)$ and
$\psi_{X,x}(t)=\psi_{X,x}(t;\ones)$ for the pinned sum and its continuous
argument (Section~\ref{sec:setup-pinned}).  For a vertex $x$ we write
$\mathbf e_x$ for the corresponding unit vector.

\subsection{The pinned phase at the first zero of the base}
\label{sec:stronger-phase}

Let $G$ be connected with couplings in $(0,\infty)$.  By
Lemma~\ref{lem:setup-pinned-phase}(ii), $\psi_{G,v}(\tz_G)=\pi/2$ for every
vertex $v$ of $G$: at the first zero of the base, every pinned phase of the
base has made a quarter turn.  The first conjecture says that at the same
time every pinned phase of a connected multi-sheeted cover has made at least a
half turn.

\begin{conjecture}[Pinned phase; tentative]\label{conj:stronger-phase}
Let $G$ be a connected graph with couplings $\bJ\in(0,\infty)^E$, and let
$\cov\colon H\to G$ be a connected cover with at least two sheets, carrying the
pulled-back couplings.  Then
\begin{equation}\label{eq:stronger-phase}
  \psi_{H,x}(\tz_G)\ \ge\ \pi\qquad\text{for every vertex $x$ of $H$.}
\end{equation}
\end{conjecture}

Conjecture~\ref{conj:main} amounts to the same statement with $\pi/2$ in
place of $\pi$ and strict inequality (Proposition~\ref{prop:stronger-phase}
below), so Conjecture~\ref{conj:stronger-phase} asks for an additional quarter
turn.  The value $\pi$ is attained by two-sheeted covers
(Proposition~\ref{prop:stronger-phase-two}), so there is no room for a
uniform margin, and in the searches the margin also came close to zero for
three-sheeted covers (Remark~\ref{rem:stronger-phase-margin}).  This is why we
regard the conjecture as more tentative than Conjecture~\ref{conj:main}.

For a vertex $x$ of a graph $H$ let $\Xi_H^{[x]}(z)$ be the polynomial obtained
from $\Xi_H$ by setting $z_v=z$ for $v\ne x$ and $z_x=-z$; in words, the
activity of $x$ alone is replaced by $-z$.

\begin{proposition}[Equivalent forms]\label{prop:stronger-phase}
Let $G$ be connected with couplings $\bJ\in(0,\infty)^E$, let $\cov\colon
H\to G$ be a connected cover with the pulled-back couplings, and let $x\in
V(H)$.
\begin{enumerate}[label=\textup{(\roman*)}]
\item $\tz_H\le\tz_G$ if and only if $\psi_{H,x}(\tz_G)\ge\pi/2$, and
$\tz_H<\tz_G$ if and only if $\psi_{H,x}(\tz_G)>\pi/2$.  Consequently
Conjecture~\ref{conj:main} holds if and only if $\psi_{H,x}(\tz_G)>\pi/2$ for
every connected cover $H$ with at least two sheets of every connected graph
$G$, all couplings and some (equivalently, every) vertex $x$ of $H$.
\item The following are equivalent:
\begin{enumerate}[label=\textup{(\alph*)}]
\item $\psi_{H,x}(\tz_G)\ge\pi$;
\item the function $t\mapsto\im P_{H,x}(t)$ has a zero in $(0,\tz_G]$;
\item the function $t\mapsto\ZZ_H\bigl(it\ones+\tfrac{i\pi}2\mathbf e_x\bigr)$,
in which the field at $x$ alone is shifted by $i\pi/2$, has a zero in
$(0,\tz_G]$;
\item the polynomial $\Xi_H^{[x]}$ has a zero $e^{i\theta}$ with
$0<\theta\le2\tz_G$.
\end{enumerate}
All zeros of $\Xi_H^{[x]}$ lie on the unit circle, and $z=1$ is one of them.
\item Conjecture~\ref{conj:stronger-phase} implies
Conjecture~\ref{conj:main}.  More precisely, if \eqref{eq:stronger-phase}
holds at one vertex of every connected component of $H$ with at least two
sheets, then $\tz_H\le\tz_G$, with equality only if the cover is trivial.
\end{enumerate}
\end{proposition}

\begin{proof}
(i) $H$ is connected with positive couplings, so by
Lemma~\ref{lem:setup-pinned-phase}(i),(ii) the phase $\psi_{H,x}$ is
continuous and strictly increasing, with $\psi_{H,x}(0)=0$ and
$\psi_{H,x}(\tz_H)=\pi/2$.  Hence $\psi_{H,x}(\tz_G)\ge\pi/2$ if and only if
$\tz_G\ge\tz_H$, and likewise with strict inequalities.  For the consequence,
let $H\to G$ be any finite cover of a connected graph.  By
Lemma~\ref{lem:components}, $\tz_H$ is the minimum of $\tz_{H'}$ over the
connected components $H'$ of $H$; a component with one sheet is a copy of
$G$, and a component with at least two sheets is a connected cover of $G$.
So Conjecture~\ref{conj:main} is the statement $\tz_{H'}<\tz_G$ for all
connected covers $H'$ with at least two sheets, which is the stated condition
by the first part.

(ii) By Lemma~\ref{lem:setup-pinned-phase}(i), $P_{H,x}(t)\ne0$ and
$\im P_{H,x}(t)=\abs{P_{H,x}(t)}\sin\psi_{H,x}(t)$.  Since $\psi_{H,x}$ is
strictly increasing from $\psi_{H,x}(0)=0$, the positive zeros of
$\im P_{H,x}$ are the times at which $\psi_{H,x}\in\pi\Z$, and the first of
them is the time at which $\psi_{H,x}=\pi$.  This gives (a)$\Leftrightarrow$(b).
For (b)$\Leftrightarrow$(c), note that $e^{i(\pi/2)\sigma_x}=i\sigma_x$, so
\[
  \ZZ_H\bigl(it\ones+\tfrac{i\pi}2\mathbf e_x\bigr)
  =i\sum_\sigma\sigma_x\,w_H(\sigma)e^{it\langle\ones,\sigma\rangle}
  =i\bigl(P_{H,x}(t)-\overline{P_{H,x}(t)}\bigr)=-2\im P_{H,x}(t),
\]
where we used that the configurations with $\sigma_x=-1$ contribute
$\overline{P_{H,x}(t)}$ (Lemma~\ref{lem:setup-two-terminal}(i)).  For
(c)$\Leftrightarrow$(d), \eqref{eq:setup-activity} with $h_v=it$ for $v\ne x$
and $h_x=it+i\pi/2$ gives
$\ZZ_H(it\ones+\tfrac{i\pi}2\mathbf e_x)=e^{-i(nt+\pi/2)}\,\Xi_H^{[x]}(e^{2it})$,
$n=\abs{V(H)}$, because $e^{2h_x}=-e^{2it}$.  So the zeros $t$ of the function
in (c) correspond to the zeros $e^{2it}$ of $\Xi_H^{[x]}$ on the unit circle,
and $t\in(0,\tz_G]$ corresponds to $\theta=2t\in(0,2\tz_G]$.

If $\abs z>1$, all coordinates of the point at which $\Xi_H$ is evaluated
have modulus larger than $1$, and $\Xi_H^{[x]}(z)\ne0$ by
Theorem~\ref{thm:lee-yang} in the activity form stated after
Lemma~\ref{lem:boundary-ly}; if $\abs z<1$, $\Xi_H^{[x]}(z)\ne0$ by
Lemma~\ref{lem:setup-open-polydisk}.  Finally $\im P_{H,x}(0)=0$, so $z=1$ is
a zero.

(iii) Let $H'$ be a component with at least two sheets and $x$ a vertex of
$H'$ at which \eqref{eq:stronger-phase} holds for the connected cover
$H'\to G$ (Lemma~\ref{lem:components}).  Then $\psi_{H',x}(\tz_G)\ge\pi>\pi/2$,
so $\tz_{H'}<\tz_G$ by (i).  Components with one sheet have first zero
$\tz_G$, and Lemma~\ref{lem:components} gives the claim.
\end{proof}

Thus Conjecture~\ref{conj:stronger-phase} at a single vertex of a connected
cover already gives the strict inequality $\tz_H<\tz_G$ for that cover; no
averaging over a fibre and no universal quantifier over other graphs is
involved.  By (ii)(d), the conjecture is a statement about the zeros on the
unit circle of one polynomial per vertex, which can be counted exactly; the
searches below use this form.

\subsubsection*{Two-sheeted covers and the equality case}

For two-sheeted covers the one-point phase is tied to the phase of a whole
pinned fibre.

\begin{proposition}[Two sheets]\label{prop:stronger-phase-two}
Let $G$ be connected with couplings $\bJ\in(0,\infty)^E$, let $\cov\colon
H\to G$ be a connected two-sheeted cover, let $v\in V(G)$ and
$\cov^{-1}(v)=S=\{x,x'\}$.
\begin{enumerate}[label=\textup{(\roman*)}]
\item $\im P_{H,x}(t)=\im P_{H,S}(t)=\im P_{H,x'}(t)$ for all real $t$; in
particular $\sin\psi_{H,x}(t)$ and $\sin\Psi_{H,S}(t)$ have the same sign.
\item If the cover is trivial over $G-v$, then $\psi_{H,x}(\tz_G)=\pi$, so
\eqref{eq:stronger-phase} holds with equality at $x$ and $x'$.  Moreover
$\psi_{H,x}(t)<\pi$ for $0\le t<\tz_G$.
\end{enumerate}
\end{proposition}

\begin{proof}
(i) Let $\tau$ be the map of $V(H)$ that exchanges the two vertices of every
fibre.  For each edge $e$ of $G$ joining $u$ and $w$, the two lifts of $e$
form a perfect matching between $\cov^{-1}(u)$ and $\cov^{-1}(w)$, since the
edges at each vertex of $H$ correspond bijectively to those at its image.
Exchanging both fibres maps this matching to itself, so $\tau$ is an
automorphism of $H$ that preserves the pulled-back couplings.  Put
$\phi(\sigma)=-\sigma\circ\tau$.  Then $w_H(\phi(\sigma))=w_H(\sigma)$,
$\langle\ones,\phi(\sigma)\rangle=-\langle\ones,\sigma\rangle$, and $\phi$ maps
the set of configurations with $\sigma_x=+1$, $\sigma_{x'}=-1$ bijectively to
itself.  Hence the sum $P_{+-}(t)$ of
$w_H(\sigma)e^{it\langle\ones,\sigma\rangle}$ over this set satisfies
$P_{+-}(t)=\overline{P_{+-}(t)}$, that is, it is real.  Since
$P_{H,x}=P_{H,S}+P_{+-}$, we get $\im P_{H,x}=\im P_{H,S}$, and the same for
$x'$.  The statement about signs follows from
$\im P_{H,x}=\abs{P_{H,x}}\sin\psi_{H,x}$ and
$\im P_{H,S}=\abs{P_{H,S}}\sin\Psi_{H,S}$, where both moduli are positive by
Lemma~\ref{lem:setup-pinned-phase}(i).

(ii) By Lemma~\ref{lem:setup-pinned-cover}, $\Psi_{H,S}=2\psi_{G,v}$.  For
$0<t<\tz_G$ we have $0<\psi_{G,v}(t)<\pi/2$
(Lemma~\ref{lem:setup-pinned-phase}), so $\sin\Psi_{H,S}(t)>0$, and by (i)
$\sin\psi_{H,x}(t)>0$.  Since $\psi_{H,x}$ is continuous with
$\psi_{H,x}(0)=0$ and strictly increasing, it cannot reach $\pi$ on
$(0,\tz_G)$; so $0<\psi_{H,x}(t)<\pi$ there.  At $t=\tz_G$ we have
$\Psi_{H,S}(\tz_G)=\pi$, so $\im P_{H,x}(\tz_G)=0$ by (i), that is,
$\psi_{H,x}(\tz_G)\in\pi\Z$.  By continuity $0<\psi_{H,x}(\tz_G)\le\pi$, hence
$\psi_{H,x}(\tz_G)=\pi$.
\end{proof}

In particular, if $G-v$ is a forest for some vertex $v$, then every connected
two-sheeted cover of $G$ attains equality in \eqref{eq:stronger-phase} at the
two lifts of $v$.  Every two-sheeted cover satisfies
Conjecture~\ref{conj:main} by Theorem~\ref{thm:A}, but we do not know a proof
of Conjecture~\ref{conj:stronger-phase} for all two-sheeted covers.  In the
exact searches with two sheets the converse of (ii) also held: equality
occurred at the lifts of $v$ exactly when the cover was trivial over $G-v$
(741 pairs of a cover and a base vertex; see
Table~\ref{tab:searches-phase}).  We have no proof of this converse.

\begin{remark}[The constant $\pi$ and the size of the margin]
\label{rem:stronger-phase-margin}
Write $\delta_x=\psi_{H,x}(\tz_G)/\pi-1$ for the margin in
\eqref{eq:stronger-phase}.
\begin{enumerate}[label=\textup{(\roman*)}]
\item By Proposition~\ref{prop:stronger-phase-two}(ii) the constant $\pi$
cannot be increased for two-sheeted covers.  For three or more sheets one
might hope for $\psi_{H,x}(\tz_G)\ge\pi+\tz_G$, which is consistent with the
heuristic in (iii) below; this strengthening is false, by an example of a
three-sheeted cover of two vertices joined by four parallel edges with
nonuniform weak couplings (Section~\ref{sec:failed}).
\item In the searches no three-sheeted cover attained equality, but they
suggest that the margin has no positive lower bound; see (iii).  (Some
four-sheeted covers of small
bases did attain equality.)  The smallest margin found for three
sheets was $\delta_x\approx0.0925$, at a lift of a vertex attached by two
very weak edges ($e^{-2J}=1-10^{-6}$) to a triangular prism whose edges have
$e^{-2J}=3/10$; there
$\tz_G/\pi\approx0.0925$ as well.
\item The following identity explains the size $\delta_x\approx\tz_G/\pi$ at
pendant vertices.  Let $x$ be a vertex of degree one in $H$, joined to $w$ by
an edge with coupling $J$.  Writing $e^{J\sigma_w}=\cosh J\,(1+\tanh J\,\sigma_w)$
and summing over $\sigma_x=+1$,
\begin{equation}\label{eq:stronger-leaf}
  P_{H,x}(t)=e^{it}\cosh J\,\bigl(F_{H-x}(t\ones)+2i\tanh J\,\im P_{H-x,w}(t)\bigr).
\end{equation}
If $J$ is small, the bracket is close to the real number $F_{H-x}(t\ones)$,
whose sign changes at the zeros of $H-x$; so, heuristically,
$\psi_{H,x}(\tz_G)$ is close to $\tz_G+N\pi$, where $N$ is the number of zeros
of $t\mapsto F_{H-x}(t\ones)$ in $(0,\tz_G)$.  When $N=1$ this gives
$\delta_x\approx\tz_G/\pi$, which is small when $\tz_G$ is small, for instance
for large or strongly coupled bases.  The searches agree with this picture,
but we have not made it rigorous.
\end{enumerate}
\end{remark}

\subsubsection*{Searches}

The searches decide \eqref{eq:stronger-phase} through
Proposition~\ref{prop:stronger-phase}(ii)(d): for each vertex $x$ they count
the zeros of $\Xi_H^{[x]}(z)/(z-1)$ on the closed arc
$\{e^{i\theta}:0<\theta\le2\tz_G\}$.  The details are in
Appendix~\ref{app:searches-phase}; we summarize them here.
\begin{itemize}
\item \emph{Small bases, exact.}  Thirteen bases with at most five vertices,
edge weights from a fixed grid of rationals: all connected two-sheeted covers
in a spanning-tree gauge (204 covers, 1482 vertices), 2342 connected
three-sheeted covers (23562 vertices) and 353 connected four-sheeted covers
(3780 vertices).  All counts were done in exact rational arithmetic.
\item \emph{Families aimed at a violation, exact.}  6029 connected covers with
79358 vertices, chosen to make a violation likely: two-sheeted covers next to
the equality case of Proposition~\ref{prop:stronger-phase-two}, vertices on
no negative cycle, rounded local minimizers of the margin, nearly trivial
three- and four-sheeted covers, pendant vertices, and ladders.  All exact.
\item \emph{Large cycle rank, mostly floating point.}  Eighteen bases of cycle
rank $5$ to $9$ (among them $K_5$, the octahedron, wheels, $K_{3,4}$ and
multigraphs with many parallel edges), eleven coupling patterns each; for
four and five sheets, five small bases of cycle rank $3$ and $4$ were added
($\theta_4$, $\theta_5$, the triangle with doubled edges, $K_4$, and $C_4$
with two doubled edges).  In all: $17050$ connected two-sheeted covers,
$376211$ three-sheeted, $64636$ four-sheeted and $24695$ five-sheeted ones,
$7{,}450{,}487$ vertices, and $760$ local minimizations of the margin over
the couplings.  For all but a few couplings $\tz_G<\pi/4$, so the bases lie
outside the range of Theorem~\ref{thm:B}.  Thirteen of the eighteen bases
have at most five vertices or are simple with six vertices, and so are
covered by Theorem~\ref{thm:C}, as are the five small bases; the other five
have seven vertices.  One of them, $W_5$ with a pendant vertex, is covered by
Corollary~\ref{cor:small-substitution}.  The remaining four ($W_6$,
$K_{3,4}$, and $K_{3,3}$ plus an edge and the prism, each with a vertex
hanging from two adjacent vertices) have cycle rank
at most six and hence fall under Theorem~\ref{thm:F}.  Here the number of zeros of $\ZZ_H$
before $\tz_G$ was counted exactly; the margin was computed in floating point
on the branch fixed by this exact count, and every vertex with margin below
$10^{-2}$, every vertex whose floating-point phase did not fit the branch,
all vertices of $204$ covers with the smallest margins, and the end points
of all minimizations were decided exactly.
\end{itemize}
No violation of \eqref{eq:stronger-phase} was found.  Equality occurred for
two-sheeted covers (as above) and also at some vertices of four-sheeted covers
of small bases, but never for three sheets.  The smallest margins were: for
three sheets $0.0925$ (the
example in Remark~\ref{rem:stronger-phase-margin}(ii)), $0.187$ after
minimization over the couplings on the bases of cycle rank at least five, and $0.406$ when all
$\tanh J_e$ were restricted to $[0.3,0.95]$; for four and five sheets, $0.511$
and $1.058$, both found by minimization on the small bases of cycle rank $3$
and $4$ added for these numbers of sheets.  Apart from the cases of equality, the margin
became small only near the equality case for two sheets and at weakly
attached vertices for three sheets; no other family
along which it tends to zero was found.  Not examined: six or more sheets,
covers with more than $24$ vertices, the extreme ranges $\tanh J_e<10^{-3}$
and $\tanh J_e>0.999$ in the large-base search, and the complete set of
three-sheeted covers of the largest bases (these were sampled).

\subsection{Rooted cumulants}\label{sec:stronger-cumulants}

Recall from Section~\ref{sec:corr-cumulants} that for a graph $X$ and a set
$A\subseteq V(X)$ of even size $\abs A\ge2$,
$c_X(A)=(-1)^{\abs A/2-1}u_X(A)\ge0$ is the absolute value of the zero-field
joint cumulant of the spins in $A$.  Proposition~\ref{prop:corr-cumulant-criterion}
deduces the comparison of first zeros from rooted inequalities between these
numbers.  The second conjecture is that all these inequalities hold.

\begin{conjecture}[Rooted cumulants; tentative]\label{conj:stronger-cumulants}
Let $G$ be a connected graph with couplings $\bJ\in(0,\infty)^E$ and let
$\cov\colon H\to G$ be a finite cover with the pulled-back couplings.  For
every set $A\subseteq V$ of distinct vertices with $\abs A$ even and
$\abs A\ge4$, every $a\in A$ and every $x\in\cov^{-1}(a)$,
\begin{equation}\label{eq:stronger-cumulants}
  \sum_{\substack{D\subseteq\cov^{-1}(A),\ x\in D\\ \cov|_D\colon D\to A\ \text{bijective}}}
  c_H(D)\ \ge\ c_G(A).
\end{equation}
\end{conjecture}

The sum runs over the $m^{\abs A-1}$ sets obtained by keeping $x$ and choosing
one vertex in the fibre of every other point of $A$.  The statement involves
only zero-field correlations; for a given cover and given couplings it is a
finite list of inequalities.  For $\abs A=2$ the same inequality is
Theorem~\ref{thm:corr-two-point}.

\begin{proposition}\label{prop:stronger-cumulants}
Let $G$ be connected with couplings $\bJ\in(0,\infty)^E$.
\begin{enumerate}[label=\textup{(\roman*)}]
\item If \eqref{eq:stronger-cumulants} holds for a finite cover $\cov\colon
H\to G$ and all $A$, $a$, $x$ as in Conjecture~\ref{conj:stronger-cumulants},
then $\tz_H(\cov^*\lam)\le\tz_G(\lam)$ for every direction $\lam$.
\item Conjecture~\ref{conj:stronger-cumulants} implies
Conjecture~\ref{conj:main}, including the statement on equality.
\end{enumerate}
\end{proposition}

\begin{proof}
(i) is Proposition~\ref{prop:corr-cumulant-criterion} with $K=V$.  (ii) By
(i) with $\lam=\ones$, Conjecture~\ref{conj:stronger-cumulants} gives
statement~(a) of Theorem~\ref{thm:mag-equivalence} for every number $m$ of
sheets, and Corollary~\ref{cor:mag-strict} then gives $\tz_H<\tz_G$ for every
nontrivial cover.
\end{proof}

The strict inequality in (ii) is obtained from the weak inequality for all
covers of all graphs; Proposition~\ref{prop:corr-cumulant-criterion} alone
does not give strictness for a single cover.

\paragraph{What is proved.}
For $\abs A=2$ the rooted inequality holds for every finite cover and is
strict when the component of $x$ has at least two sheets
(Theorem~\ref{thm:corr-two-point}).  As a consequence, the conclusion of
Proposition~\ref{prop:stronger-cumulants}(i) holds without any hypothesis for
directions supported on at most three vertices, with equality only for
trivial covers (Theorem~\ref{thm:corr-three-vertices}).  For $\abs A\ge4$
the comparison remains open for arbitrary finite covers.

\begin{remark}[Repeated marks]\label{rem:stronger-repeated}
A stronger form allows repeated points.  For a sequence
$(a,b_2,\dots,b_{2k})$ of vertices of $G$, with repetitions allowed, and
$x\in\cov^{-1}(a)$, put $S_b=\sum_{y\in\cov^{-1}(b)}\sigma_y$ and compare
\begin{equation}\label{eq:stronger-repeated}
  (-1)^{k-1}\kappa_H\bigl(\sigma_x,S_{b_2},\dots,S_{b_{2k}}\bigr)\ \ge\
  (-1)^{k-1}\kappa_G\bigl(\sigma_a,\sigma_{b_2},\dots,\sigma_{b_{2k}}\bigr),
\end{equation}
where $\kappa_X$ is the zero-field joint cumulant.  By multilinearity, when
$a,b_2,\dots,b_{2k}$ are distinct the left side is the left side of
\eqref{eq:stronger-cumulants} (each term has the sign $(-1)^{k-1}$ by
Theorem~\ref{thm:cjn}), so \eqref{eq:stronger-repeated} contains
Conjecture~\ref{conj:stronger-cumulants}.  Again by multilinearity,
\eqref{eq:stronger-repeated} for all sequences would give
$A_{H,x,j}\ge A_{G,a,j}$ for all $j$ in the notation of \eqref{eq:mag-A},
that is, a coefficientwise comparison at the single vertex $x$ of the series
\eqref{eq:mag-series}.  No counterexample to \eqref{eq:stronger-repeated} was
found in the searches below, but we do not state it as a conjecture.
\end{remark}

In a random $m$-sheeted cover, the matching over each edge is chosen
independently and uniformly.  For a fixed base $G$ of cycle rank at least
two, Cao and Xiao~\cite[Theorem~1.1]{CaoXiao26} proved that with probability
$1-O_G(m^{-1})$ the strict form of \eqref{eq:stronger-repeated} holds
simultaneously for all roots, all even orders and all positive couplings.
They also proved that if $G$ contains a cycle and some ball
of radius $3\abs{V(G)}$ in $H$ induces a tree, then
$\tz_H(\cov^*\lam)<\tz_G(\lam)$ for every nonzero nonnegative
direction $\lam$~\cite[Theorem~1.2]{CaoXiao26}.

\subsubsection*{Searches}

The search (Appendix~\ref{app:searches-cumulants}) covered nineteen bases,
among them theta graphs with paths of lengths up to three, $K_4$, $K_5$,
$K_{3,3}$, $K_{3,4}$, the triangular prism, the octahedron and multigraphs
with doubled edges; two to five sheets (all two-sheeted covers, and all or a
sample of the three-sheeted ones depending on the base); and couplings with
$\tanh J_e\in[0.05,0.99]$.  In total $10{,}759{,}716$ rooted comparisons were
made on a grid ($1{,}839{,}984$ with four distinct points, $160{,}224$ with six
distinct points, the rest for repeated marks), $601{,}638$ more with all
$\tanh J_e\ge0.3$, and $244$ local minimizations over the couplings.  These
comparisons used double-precision arithmetic without interval control.  The
$130$ comparisons with the smallest ratios (including the smallest one for
each base, number of sheets and size of $A$) were recomputed in exact
rational arithmetic, and all were strict.  No ratio below $1$ was found.  For
the base $K_{3,4}$, the four-point sets on the side of degree three were
included for three and four sheets, cyclic and noncyclic; see
Remark~\ref{rem:small-k34} for the relevance of this particular set.

The ratio of the two sides of \eqref{eq:stronger-cumulants} tends to $1$, while
staying above $1$, in three families: as all couplings tend to $0$ (the
smallest ratio found, $1+2.69\times10^{-6}$ for four points, occurred for the
theta graph with paths of lengths $2,3,3$, two sheets and $\tanh J_e=0.05$);
for theta graphs whose shortest cycle grows, at fixed coupling; and when only
the twisted edges are weak.  With all $\tanh J_e\ge0.3$, the smallest ratio was
$1.0285$ for four points and $1.1448$ for six points, and for the four-point
sets of $K_{3,4}$ it was $1.5304$.  Sets of eight or more points, more than
five sheets, six-point sets for four or five sheets, and six-point sets for
three sheets of $K_{3,4}$ were not examined.  Two related inequalities that are false, a fibre-product
inequality and a four-point sum restricted to the lifts of one edge, are
discussed in Section~\ref{sec:failed}.

\subsection{Coefficients at infinite field}\label{sec:stronger-moments}

The third conjecture compares the magnetization of one lift with that of its
image, expanded around infinite field.  We first show that the magnetization
in the common field is the Cauchy transform of a positive measure on the
Lee--Yang zeros.

\paragraph{The rooted zero measure.}
For a graph $X$ with couplings $J_e>0$ and $n=\abs{V(X)}$ vertices let
\[
  \xi_X(z)=\Xi_X(z,\dots,z)=\sum_{S\subseteq V(X)}w_X(\sigma^S)z^{\abs S},\qquad
  N_{X,x}(z)=\sum_{S\ni x}w_X(\sigma^S)z^{\abs S}\quad(x\in V(X)),
\]
and $J(X)=\sum_eJ_e$.  By \eqref{eq:setup-activity},
$\ZZ_X(h\ones)=e^{-nh}\xi_X(e^{2h})$ and
$\avg{\sigma_x}_{X,h\ones}=m_{X,x}(e^{2h})$ whenever $\xi_X(e^{2h})\ne0$, where
\[
  m_{X,x}(z)=\frac{2N_{X,x}(z)}{\xi_X(z)}-1 .
\]
For $\zeta$ on the unit circle put $\pi_\zeta=\abs{1+\zeta}^2/4$, so that
$\pi_\zeta=\cos^2(\theta/2)$ for $\zeta=e^{i\theta}$.

\begin{lemma}[Zeros in the common field]\label{lem:stronger-zeros}
Let $X$ be a graph with couplings $J_e>0$.  All zeros of $\xi_X$ lie on the
unit circle, none of them equals $1$, and
$\xi_X(z)=e^{J(X)}\prod_{j=1}^n(z-\zeta_j)$, where $\zeta_1,\dots,\zeta_n$ are
the zeros listed with multiplicity.  Moreover
$\max_j\pi_{\zeta_j}=\cos^2\tz_X$.
\end{lemma}

\begin{proof}
For $\abs z>1$, $\xi_X(z)\ne0$ by Theorem~\ref{thm:lee-yang} in the activity
form, and for $\abs z<1$ by Lemma~\ref{lem:setup-open-polydisk}.  The
coefficients are positive, so $\xi_X(1)>0$.  The leading coefficient is
$w_X(\sigma^V)=e^{J(X)}$.  A point $e^{2is}$, $s\in(-\pi/2,\pi/2]$, is a zero
if and only if $F_X(s\ones)=e^{-ins}\xi_X(e^{2is})$ vanishes, and then
$\pi_{e^{2is}}=\cos^2s$.  Since $s\mapsto F_X(s\ones)$ is even, the largest
value of $\cos^2s$ over its zeros in $(-\pi/2,\pi/2]$ is attained at
$\abs s=\tz_X$.
\end{proof}

\begin{lemma}[Rooted zero measure]\label{lem:stronger-measure}
Let $X$ be a graph with couplings $J_e>0$ and $x\in V(X)$.  There is a unique
probability measure $\mu_{X,x}$ on the set of zeros of $\xi_X$ such that
\begin{equation}\label{eq:stronger-herglotz}
  m_{X,x}(z)=\sum_\zeta\mu_{X,x}(\zeta)\,\frac{z+\zeta}{z-\zeta}
\end{equation}
as rational functions, the sum running over the distinct zeros.  It satisfies
$\mu_{X,x}(\overline\zeta)=\mu_{X,x}(\zeta)$, and
$\sum_{x\in V(X)}\mu_{X,x}(\zeta)$ is the multiplicity of $\zeta$ as a zero of
$\xi_X$.  If $X$ is connected, then $\mu_{X,x}(e^{2i\tz_X})>0$ for every
$x\in V(X)$.
\end{lemma}

\begin{proof}
\emph{Positivity of the real part.}  Fix $z$ with $\abs z>1$ and write
$\Xi_X$, with $z_v=z$ for $v\ne x$ and $z_x=u$, as $A+Bu$.  Then
$\xi_X(z)=A+Bz$ and $N_{X,x}(z)=Bz$.  By \eqref{eq:setup-flip},
$A+Bu=z^{n-1}u\,\Xi_X(\mathbf z')$, where $z'_v=1/z$ for $v\ne x$ and
$z'_x=1/u$; comparing the coefficients of $u$ gives
$B=z^{n-1}\Xi_X(\mathbf z'')$, where $\mathbf z''$ has coordinates $1/z$ off
$x$ and $0$ at $x$.  This point lies in $\mathbb D^V$, so $B\ne0$ by
Lemma~\ref{lem:setup-open-polydisk}.  If $\abs A>\abs B$, then $u_0=-A/B$
satisfies $\abs{u_0}>1$ and $\Xi_X$ vanishes at a point all of whose
coordinates have modulus larger than $1$, contradicting
Theorem~\ref{thm:lee-yang}.  Hence $\abs A\le\abs B$, and
$\rho=A/(Bz)$ satisfies $\abs\rho\le1/\abs z<1$.  Now
$N_{X,x}(z)/\xi_X(z)=1/(1+\rho)$ has real part larger than $1/2$, so
\[
  \re m_{X,x}(z)>0\qquad(\abs z>1).
\]

\emph{Poles.}  The poles of the rational function $m_{X,x}$ are among the
zeros of $\xi_X$, hence on the unit circle.  Let $\zeta$ be a pole of order
$k\ge1$, so $m_{X,x}(z)=c(z-\zeta)^{-k}(1+o(1))$ as $z\to\zeta$ with $c\ne0$.
For $\varphi\in(-\pi/2,\pi/2)$ and small $\varepsilon>0$ the point
$z=\zeta(1+\varepsilon e^{i\varphi})$ satisfies $\abs z>1$, and
$m_{X,x}(z)=c\zeta^{-k}\varepsilon^{-k}e^{-ik\varphi}(1+o(1))$ as
$\varepsilon\to0$.  Writing $c\zeta^{-k}=\abs c e^{i\beta}$, positivity of
the real part gives $\cos(\beta-k\varphi)\ge0$ for all
$\varphi\in(-\pi/2,\pi/2)$.  The numbers $\beta-k\varphi$ fill an open
interval of length $k\pi$; if $k\ge2$ it contains points where the cosine is
negative, and if $k=1$ it must be $(\beta-\pi/2,\beta+\pi/2)$ with
$\beta\in2\pi\Z$.  So every pole is simple, with residue $c=r_\zeta\zeta$ for
some $r_\zeta>0$.

\emph{Normalization.}  $N_{X,x}$ and $\xi_X$ have the same degree $n$ and the
same leading coefficient $w_X(\sigma^V)$, so $m_{X,x}(z)\to1$ as
$z\to\infty$.  The rational function $m_{X,x}(z)-\sum_\zeta r_\zeta\zeta/(z-\zeta)$
has no poles and is bounded at infinity, hence is the constant $1$.  At
$z=0$ we have $N_{X,x}(0)=0$ and $\xi_X(0)=w_X(\sigma^\varnothing)>0$, so
$m_{X,x}(0)=-1$, which gives $\sum_\zeta r_\zeta=2$.  Put
$\mu_{X,x}(\zeta)=r_\zeta/2$ at the poles and $\mu_{X,x}(\zeta)=0$ at the
other zeros of $\xi_X$.  Then $\mu_{X,x}$ is a probability measure and
\[
  m_{X,x}(z)=1+\sum_\zeta\frac{2\mu_{X,x}(\zeta)\zeta}{z-\zeta}
  =\sum_\zeta\mu_{X,x}(\zeta)\Bigl(1+\frac{2\zeta}{z-\zeta}\Bigr),
\]
which is \eqref{eq:stronger-herglotz}.  Uniqueness holds because
$2\mu_{X,x}(\zeta)\zeta$ is the residue of $m_{X,x}$ at $\zeta$.

\emph{Symmetry and sum.}  $m_{X,x}$ has real coefficients, so its residue at
$\overline\zeta$ is the conjugate of its residue at $\zeta$, which gives
$\mu_{X,x}(\overline\zeta)=\mu_{X,x}(\zeta)$.  Since
$\sum_xN_{X,x}(z)=z\xi_X'(z)$,
\[
  \sum_{x\in V(X)}m_{X,x}(z)=\frac{2z\xi_X'(z)}{\xi_X(z)}-n
  =\sum_{j=1}^n\Bigl(\frac{2z}{z-\zeta_j}-1\Bigr)
  =\sum_{j=1}^n\frac{z+\zeta_j}{z-\zeta_j},
\]
and comparing residues gives the statement on the sum.

\emph{The first zero.}  Let $X$ be connected.  For $0\le t<\tz_X$,
$m_{X,x}(e^{2it})=\avg{\sigma_x}_{X,it\ones}=i\tan\psi_{X,x}(t)$ by
Lemma~\ref{lem:setup-pinned-phase}(iii), and $\psi_{X,x}(t)\to\pi/2$ as
$t\uparrow\tz_X$ by part~(ii) of the same lemma.  So $m_{X,x}$ is unbounded
near $e^{2i\tz_X}$, which is therefore a pole, and
$\mu_{X,x}(e^{2i\tz_X})>0$.
\end{proof}

For a disconnected graph the measure $\mu_{X,x}$ is that of the component of
$x$, since $m_{X,x}$ is the same function for $X$ and for that component.

\paragraph{The expansion at infinite field.}
Put $\lambda=(z-1)/(z+1)$ and $w=4z/(1+z)^2$; for $z=e^{2h}$ with $h$ real
these are $\tanh h$ and $\operatorname{sech}^2h$, so $w\to0$ as $h\to\pm\infty$
and $w=1$ at $h=0$.  For $\zeta=e^{i\theta}$ and its conjugate,
\[
  \frac12\Bigl(\frac{z+\zeta}{z-\zeta}+\frac{z+\overline\zeta}{z-\overline\zeta}\Bigr)
  =\frac{z^2-1}{z^2-2z\cos\theta+1}=\frac{\lambda}{1-w\pi_\zeta},
\]
because $z^2-2z\cos\theta+1=(1+z)^2(1-w\cos^2(\theta/2))$; for $\zeta=-1$
the left side is $\lambda$ and $\pi_\zeta=0$.  Averaging
\eqref{eq:stronger-herglotz} over $\zeta$ and $\overline\zeta$ we obtain, with
\[
  g_{X,x}(w)=\sum_\zeta\frac{\mu_{X,x}(\zeta)}{1-w\pi_\zeta},
\]
the identity of rational functions of $z$
\begin{equation}\label{eq:stronger-g}
  m_{X,x}(z)=\lambda\,g_{X,x}(w).
\end{equation}
In particular $\avg{\sigma_x}_{X,h\ones}=\tanh h\cdot
g_{X,x}(\operatorname{sech}^2h)$ for real $h$.  The Taylor series of
$g_{X,x}$ at $w=0$ is
\begin{equation}\label{eq:stronger-q}
  g_{X,x}(w)=\sum_{k\ge0}q_k(X,x)\,w^k,\qquad
  q_k(X,x)=\sum_\zeta\mu_{X,x}(\zeta)\,\pi_\zeta^k\ \ge0,
\end{equation}
and since all terms are nonnegative its radius of convergence is
$1/\max\{\pi_\zeta:\mu_{X,x}(\zeta)>0\}$ (infinite if this maximum is $0$).
Thus $q_k(X,x)$ is the $k$-th moment of the rooted zero measure in the
variable $\pi_\zeta=\abs{1+\zeta}^2/4$, and the coefficients describe the
magnetization of $x$ near infinite field.

\begin{lemma}\label{lem:stronger-radius}
Let $G$ be connected with couplings in $(0,\infty)$ and at least one edge, and
$a\in V(G)$.  The radius of convergence of $\sum_kq_k(G,a)w^k$ is
$\sec^2\tz_G$.  For every graph $X$ with positive couplings and every
$x\in V(X)$, the radius of convergence of $\sum_kq_k(X,x)w^k$ is at least
$\sec^2\tz_X$ (understood as $+\infty$ if $\tz_X=\pi/2$).
\end{lemma}

\begin{proof}
By Lemma~\ref{lem:stronger-zeros}, $\pi_\zeta\le\cos^2\tz_X$ for every zero
$\zeta$ of $\xi_X$, which gives the second statement.  For $G$, the measure
$\mu_{G,a}$ charges $e^{2i\tz_G}$ (Lemma~\ref{lem:stronger-measure}), where
$\pi_\zeta=\cos^2\tz_G$; and $\tz_G<\pi/2$ because $G$ has an edge.  Indeed,
if $\tz_G=\pi/2$, every zero of $\xi_G$ equals $-1$, so
$\xi_G(z)=e^{J(G)}(1+z)^n$ by Lemma~\ref{lem:stronger-zeros}, and the
coefficient of $z$ would be $ne^{J(G)}$; but it is
$\sum_vw_G(\sigma^{\{v\}})=\sum_ve^{J(G)}\prod_{e\ni v}e^{-2J_e}<ne^{J(G)}$.
\end{proof}

We note two exact values.  Since $q_0(X,x)=\sum_\zeta\mu_{X,x}(\zeta)=1$, and
since near $z=0$, by \eqref{eq:stronger-herglotz},
$m_{X,x}(z)=-1-2z\sum_\zeta\mu_{X,x}(\zeta)\overline\zeta+O(z^2)$ while
$m_{X,x}(z)=-1+2z\,w_X(\sigma^{\{x\}})/w_X(\sigma^\varnothing)+O(z^2)$, we get
$\sum_\zeta\mu_{X,x}(\zeta)\cos\theta_\zeta=-b_x$ with
$b_x=\prod_{e\ni x}e^{-2J_e}$, and hence
\begin{equation}\label{eq:stronger-q1}
  q_1(X,x)=\tfrac12(1-b_x).
\end{equation}
For a cover, $b_x=b_{\cov(x)}$, because the edges at $x$ correspond to those
at $\cov(x)$ and carry the same couplings.

\begin{conjecture}[Coefficients at infinite field; tentative]
\label{conj:stronger-moments}
Let $G$ be a connected graph with couplings $\bJ\in(0,\infty)^E$ and let
$\cov\colon H\to G$ be a finite cover with the pulled-back couplings.  Then
for every vertex $x$ of $H$ and every $k\ge0$,
\begin{equation}\label{eq:stronger-LT}
  q_k(H,x)\ \ge\ q_k(G,\cov(x)).
\end{equation}
\end{conjecture}

We refer to \eqref{eq:stronger-LT} for a given cover, vertex and all $k$ as
\stcLT.  Equivalently, the power series $g_{H,x}-g_{G,\cov(x)}$ in $w$ has
nonnegative coefficients; in terms of the rooted zero measures, the moments
of $\pi_\zeta$ under $\mu_{H,x}$ dominate those under $\mu_{G,\cov(x)}$.  By
$q_0=1$ and \eqref{eq:stronger-q1}, equality holds for $k=0$ and $k=1$.

The conjecture is tentative for the same reasons as before.  In the searches
the relative difference of the two sides of \eqref{eq:stronger-LT} became
very small at strong couplings, where the low-order coefficients of base and
cover nearly coincide, and after normalization by the first nonzero
difference it tended to zero along a family with one strong double edge and
weak other edges.  The searches are exact but reach only finitely many $k$.

Three weaker forms are natural.  For an $m$-sheeted cover $H\to G$ of a
connected graph put $s_k(X)=\sum_{j}\pi_{\zeta_j}^k$, the sum over the zeros
of $\xi_X$ with multiplicity, and
\[
  \stcP_X(w)=\prod_{\{\zeta,\overline\zeta\}}(1-w\pi_\zeta),
\]
the product over the pairs of conjugate nonreal zeros, each pair taken once
with its multiplicity.  By Lemma~\ref{lem:stronger-zeros} and
$(z-\zeta)(z-\overline\zeta)=(1+z)^2(1-w\pi_\zeta)$, and since the only
possible real zero is $-1$,
\begin{equation}\label{eq:stronger-P}
  \stcP_X(w)=\frac{\xi_X(z)}{e^{J(X)}(1+z)^n},\qquad
  -\log\stcP_X(w)=\sum_{k\ge1}\frac{s_k(X)}{2k}\,w^k .
\end{equation}
The weaker forms are:
\begin{itemize}
\item[\stcLTavg] $\sum_{x\in\cov^{-1}(a)}q_k(H,x)\ge m\,q_k(G,a)$ for all
$a\in V$ and $k\ge0$;
\item[\stcLTzero] $s_k(H)\ge m\,s_k(G)$ for all $k\ge1$;
\item[\stcLTp] the power series $\stcP_G(w)^m/\stcP_H(w)-1$ has nonnegative
coefficients.
\end{itemize}
\stcLTzero{} and \stcLTp{} involve only the zeros of $\xi_H$ and $\xi_G$, not
the rooted measures.

\begin{proposition}\label{prop:stronger-moments}
Let $G$ be connected with couplings $\bJ\in(0,\infty)^E$ and $\cov\colon H\to
G$ an $m$-sheeted cover with the pulled-back couplings.
\begin{enumerate}[label=\textup{(\roman*)}]
\item If \stcLT{} holds at every vertex of $H$, then \stcLTavg{} holds;
\stcLTavg{} implies \stcLTzero, and \stcLTzero{} implies \stcLTp.
\item If \stcLTp{} holds, then $\tz_H\le\tz_G$.
\item If \stcLT{} holds at one vertex $x$ of $H$ and $H_0$ is the component of
$x$, then $\tz_{H_0}\le\tz_G$, and
$M_{H_0,x}(t\ones)\ge M_{G,\cov(x)}(t\ones)$ for $0\le t<\tz_{H_0}$.
\item Conjecture~\ref{conj:stronger-moments} implies
Conjecture~\ref{conj:main}, including the statement on equality.  The same
holds if \stcLTp{} is assumed for all covers of all connected graphs.
\end{enumerate}
\end{proposition}

\begin{proof}
(i) The first implication is summation over $\cov^{-1}(a)$.  By
Lemma~\ref{lem:stronger-measure}, $\sum_x\mu_{X,x}$ is the zero-counting
measure, so $s_k(X)=\sum_{x\in V(X)}q_k(X,x)$; summing \stcLTavg{} over $a$
gives \stcLTzero.  By \eqref{eq:stronger-P},
$m\log\stcP_G-\log\stcP_H=\sum_{k\ge1}(s_k(H)-m\,s_k(G))w^k/(2k)$, which has
nonnegative coefficients under \stcLTzero; the exponential of a power series
with nonnegative coefficients and zero constant term is $1$ plus such a
series.

(ii) If $\tz_G=\pi/2$ there is nothing to prove, since $\tz_H\le\pi/2$.  Let
$\tz_G<\pi/2$ and suppose $\tz_H>\tz_G$.  The rational function
$Q=\stcP_G^m/\stcP_H$ has its poles among the zeros $1/\pi_\zeta$ of
$\stcP_H$, all of which satisfy $1/\pi_\zeta\ge\sec^2\tz_H$ by
Lemma~\ref{lem:stronger-zeros}.  So $Q$ is analytic on the disc
$\{\abs w<\sec^2\tz_H\}$ and equals the sum of its Taylor series there.  The
point $w_0=\sec^2\tz_G$ lies in this disc.  By \stcLTp, the Taylor series has
constant term $1$ and nonnegative coefficients, so $Q(w_0)\ge1$.  But
$e^{2i\tz_G}$ is a nonreal zero of $\xi_G$ with $\pi_\zeta=\cos^2\tz_G$, so
$\stcP_G(w_0)=0$, while $\stcP_H(w_0)\ne0$; hence $Q(w_0)=0$, a
contradiction.

(iii) We may assume $\tz_G<\pi/2$: otherwise $G$ has no edge (proof of
Lemma~\ref{lem:stronger-radius}), so $G$ and $H_0$ are single vertices and
both claims hold with equality.  The series $g_{H,x}$ is that of $H_0$.
By \stcLT, its coefficients dominate those of $g_{G,a}$, $a=\cov(x)$, which
are nonnegative, so its radius of convergence is at most that of $g_{G,a}$.
By Lemma~\ref{lem:stronger-radius}, $\sec^2\tz_{H_0}\le\sec^2\tz_G$, that is,
$\tz_{H_0}\le\tz_G$.  For $z=e^{2it}$ with $0\le t<\tz_{H_0}$ we have
$\lambda=i\tan t$ and $w=\sec^2t$, and \eqref{eq:stronger-g} gives
$M_{X,y}(t\ones)=-i\avg{\sigma_y}_{X,it\ones}=\tan t\cdot g_{X,y}(\sec^2t)$
for $(X,y)=(H_0,x)$ and $(G,a)$.  Since $\sec^2t<\sec^2\tz_{H_0}$, both series
converge at $\sec^2t$ (Lemma~\ref{lem:stronger-radius}), and the comparison
of coefficients gives the comparison of values.

(iv) By (i) and (ii), Conjecture~\ref{conj:stronger-moments} gives
$\tz_H\le\tz_G$ for every finite cover of every connected graph, that is,
statement~(a) of Theorem~\ref{thm:mag-equivalence} for every $m$.
Corollary~\ref{cor:mag-strict} gives strict inequality for nontrivial
covers.  The same argument applies under \stcLTp.
\end{proof}

\begin{remark}\label{rem:stronger-moments}
\begin{enumerate}[label=\textup{(\roman*)}]
\item Evaluating \eqref{eq:stronger-q} at $w=\operatorname{sech}^2h\le1$ shows
that \stcLT{} at $x$ implies
$\avg{\sigma_x}_{H,h\ones}\ge\avg{\sigma_{\cov(x)}}_{G,h\ones}$ for real
$h\ge0$; this comparison is proved unconditionally in
Theorem~\ref{thm:corr-magnetization}.  Thus \stcLT{} is a coefficientwise
refinement, at infinite field, of a known inequality.
\item The comparison in (iii) is for a single lift and the common field; it
is the pointwise form of statement~(c) of Theorem~\ref{thm:mag-equivalence}
along the diagonal, without the average over the fibre.
\item The analogous coefficientwise comparison of the partition functions
themselves, namely that $1-\stcP_H/\stcP_G^m$ has nonnegative coefficients in
$w$, is false, although in the same example the coefficients of
$2\log\stcP_G-\log\stcP_H$, whose nonnegativity is \stcLTzero{} for this
cover, were found nonnegative up to $w^{30}$; see Section~\ref{sec:failed}.
\end{enumerate}
\end{remark}

\subsubsection*{Searches}

The search (Appendix~\ref{app:searches-moments}) decided \stcLT{} and the three
weaker forms in exact rational arithmetic for all roots of $874$ connected
covers of eighteen bases with at most six vertices (among them $K_4$, $K_5$,
$K_{2,3}$, $K_{3,3}$, the prism, and multigraphs with doubled edges): all
nontrivial two-sheeted covers, and all or a sample of the three- and
four-sheeted covers, depending on the base,
with covers of at most $20$ vertices.  The couplings ranged over a grid and
random points with $e^{-2J_e}\in[1/100,99/100]$; in total $194{,}796$ pairs of
a root and a coupling were tested for all $k\le80$, and for $24$ covers up to
$k=200$.  The coefficients were also recomputed for three of the extreme
examples by an independent high-temperature expansion, with identical
rational results.  The searched covers include those in which all
nontrivial permutations sit on the edges at a single vertex of the base, and
many that are not of this form.

No violation of \stcLT{} or of the weaker forms was found.  The smallest
relative difference $(q_k(H,x)-q_k(G,a))/q_k(G,a)$ among the nonzero ones was
$7.5\times10^{-14}$ (two-sheeted cover of $K_5$, twisted edges with
$e^{-2J}=1/2$, the others with $e^{-2J}=1/100$, $k=3$), at strong coupling.
Normalized by the first nonzero difference, the relative difference tended to
zero, linearly in the coupling of the weak edges, in the family where one
double edge is strong and the remaining edges are weak.  Five or more sheets,
covers with more than $20$ vertices and degrees $k>200$ were not examined, and
the couplings were sampled, not covered continuously.  Since only finitely
many $k$ were checked, these computations do not by themselves verify
$\tz_H\le\tz_G$ for the covers involved.

\subsection{All zeros}\label{sec:stronger-counts}

The first conjecture compares only first zeros.  For a graph $X$ let
$N_X(t)$ be the number of zeros of $s\mapsto\ZZ_X(is\ones)$ in $(0,t]$,
counted with multiplicity.

\begin{problem}[Question]\label{prob:stronger-all-zeros}
Let $G$ be a connected graph with couplings $\bJ\in(0,\infty)^E$ and
$\cov\colon H\to G$ a finite cover with the pulled-back couplings.  Is
\[
  N_H(t)\ \ge\ N_G(t)\qquad\text{for all }t\in(0,\pi/2)\,?
\]
Equivalently: for every $k$, does the $k$-th zero of $G$ (with multiplicity)
lie at or after the $k$-th zero of $H$?
\end{problem}

For $k=1$ this is the inequality $\tz_H\le\tz_G$ of
Conjecture~\ref{conj:main}.  Newton~\cite[Theorem~1]{Newton26} answered
Problem~\ref{prob:stronger-all-zeros} affirmatively for connected
two-sheeted covers in which no two vertex-disjoint cycles of $G$ both
switch sheets.  In fact, exactly $2j-1$ positive zeros of $H$ precede
the $j$-th positive zero of $G$ for every $j\ge1$.  For each $j\ge2$,
Newton~\cite[Proposition~2]{Newton26} also constructed a connected
two-sheeted cover of a simple graph for which this count is exactly $j$.

In a floating-point search over $440$ connected
covers with two to four sheets of small bases (eleven pairs of a base and a
number of sheets, $40$ random covers each, at most nine vertices, $\tanh
J_e$ drawn uniformly from $(0.08,0.92)$), including bases with two double
edges joined by a bridge and a path with all edges doubled, no violation was
found.  Two natural strengthenings are false (Section~\ref{sec:failed}): the
comparison $N_H(t)\ge m\,N_G(t)$ for $m$-sheeted covers, and the separation
statement that between two consecutive zeros of the base there is always a
zero of a connected cover.

\subsection{Numerical evidence for Conjecture~\ref{conj:main}}
\label{sec:stronger-evidence}

The searches above bear on Conjecture~\ref{conj:main} in different ways.
\begin{itemize}
\item The searches for Conjecture~\ref{conj:stronger-phase} count exactly,
for every cover, the zeros of $\ZZ_H(it\ones)$ before $\tz_G$; at least one
such zero means $\tz_H<\tz_G$.  This held for all $482{,}592$ connected
covers with two to five sheets of the eighteen bases of cycle rank $5$ to
$9$ and the five small bases added for four and five sheets, nearly all
with $\tz_G<\pi/4$, and at the end points of the $760$ minimizations, as
well as for the $2{,}899+810$ connected covers of the exact search on small
bases and the $6{,}029$ of the special families.  These counts are exact.
Many of these covers are covered by proved theorems: the two-sheeted ones by
Theorem~\ref{thm:A}, and those of bases with at most five vertices or simple
with six vertices by Theorem~\ref{thm:C}.  Of the $94{,}116$ three-sheeted
cases over the five bases with seven vertices in the search on large cycle
rank, the $16{,}302$ over $W_5$ with a pendant vertex are covered by
Corollary~\ref{cor:small-substitution}; the other $77{,}814$ fall under
Theorem~\ref{thm:F}\,(i).  Thus all $482{,}592$ first-zero comparisons
in this scan now follow from the theorems.  The phase inequality tested
in the same scan remains a separate question.
\item The searches for Conjectures~\ref{conj:stronger-cumulants}
and~\ref{conj:stronger-moments} found no violation, but they test finitely
many sets $A$ and finitely many coefficients, so they do not verify
Conjecture~\ref{conj:main} for the covers involved; they support it
indirectly through Propositions~\ref{prop:stronger-cumulants}
and~\ref{prop:stronger-moments}.
\item The search for Problem~\ref{prob:stronger-all-zeros} includes the
case $k=1$ for $440$ covers (floating point).
\item The explicit bound $\tz_H\le\min_as_a$ of
Corollary~\ref{cor:mag-bound-equivalence}, which for all connected
multi-sheeted covers is equivalent to Conjecture~\ref{conj:main}, was
compared in floating point for $6{,}274$ pairs of a connected cover (two to
four sheets, at most $12$ vertices, small bases) and a direction, including
nonuniform directions and directions with zero coordinates.  No cover with
$\tz_H>\min_as_a$ was found; in the closest case
$(\min_as_a-\tz_H)/\tz_G=0.037$.
\end{itemize}
In addition, the proved Theorems~\ref{thm:B}, \ref{thm:C} and~\ref{thm:E}
were checked numerically within their ranges on several thousand covers
(Table~\ref{tab:searches-main}); these checks test the proofs and do not
extend the proved ranges.  No counterexample to Conjecture~\ref{conj:main}
has been found.  All of this concerns finitely many graphs, covers and
couplings and is not a proof.

\providecommand{\fldQ}{\mathcal Q}%
\providecommand{\fldP}{\mathcal P}%

\section{Strengthenings that fail}\label{sec:failed}

Conjecture~\ref{conj:main} compares only the first zeros, and only through a
weak inequality for each cover.  In this section we list statements that
would strengthen it, or would sharpen inequalities proved in this paper, and
that are false.  By a \emph{strengthening} we mean a statement about all
finite (or all connected) covers of all graphs which either implies
Conjecture~\ref{conj:main} for the covers it applies to, or sharpens an
inequality valid for all covers, such as Ruozzi's inequality
\eqref{eq:corr-ruozzi} or Theorem~\ref{thm:D}, or would be a step in a
natural approach to a proof.  Each counterexample is small, and in each of
them Conjecture~\ref{conj:main} itself holds: every cover below falls under
Theorem~\ref{thm:A} or Theorem~\ref{thm:C}, and we also report the first
zeros.  The examples show why the conjecture is stated for the first zero
only, as an inequality between two numbers for each cover, and not as a
coefficientwise comparison or as the end point of a monotone sequence of
local moves.

All values below were obtained by exact enumeration of spin configurations
in exact rational arithmetic.  Zeros were located by isolation of the real
roots of polynomials with rational coefficients, and all comparisons between
zeros are exact; decimal values are rounded.  The only exception is
Example~\ref{ex:failed-phase}, where the phases are computed in floating point
with $50$ significant digits while the zero counts on which they depend are
exact.

\paragraph{Conventions.}
The sheets of an $m$-sheeted cover are labelled $0,1,\dots,m-1$.  As in
Section~\ref{sec:setup-covers} we describe a cover by a family of
permutations: each edge $e$ of $G$ is oriented from $u$ to $v$ and carries
$\tau_e\in S_m$, and the lifts of $e$ join $(u,j)$ to $(v,\tau_e(j))$ for
$j=0,\dots,m-1$, where $(v,j)$ denotes the vertex of $H$ over $v$ in sheet
$j$.  Here we do not normalize $\tau_e$ to be the identity on a
spanning tree.  Permutations are written in cycle notation, and
$\mathrm{id}$ is the identity.  For a graph $X$ we write
\[
  N_X(t)=\#\{s\in(0,t]:\ \ZZ_X(is\ones)=0\}\qquad(0<t<\pi/2),
\]
counted with multiplicity.  Thus $N_X(t)=0$ for $t<\tz_X$.

\paragraph{The even-subgraph polynomial.}
For a graph $X$ with $n$ vertices and couplings $\bJ$, put
$\vartheta_e=\tanh J_e$ and
\begin{equation}\label{eq:failed-Q}
  \fldQ_X(u)=\sum_{F\subseteq E(X)}\Bigl(\prod_{e\in F}\vartheta_e\Bigr)(-u)^{\abs{\partial F}/2},
\end{equation}
where $\partial F$ is the set of vertices of odd degree in the spanning
subgraph $(V(X),F)$; $\abs{\partial F}$ is even.  In the notation of
Lemma~\ref{lem:limits-ht}, where $\tanh J_e$ is written $w_e$,
$\fldQ_X(u)=Q_X(-u)$.  Writing
$e^{J\sigma_u\sigma_v}=\cosh J\,(1+\tanh J\,\sigma_u\sigma_v)$ and
$e^{it\sigma_v}=\cos t\,(1+i\tan t\,\sigma_v)$ and summing over $\sigma$ gives
the high-temperature expansion
\begin{equation}\label{eq:failed-ht}
  \ZZ_X(it\ones)=2^n\Bigl(\prod_e\cosh J_e\Bigr)\cos^nt\ \fldQ_X(\tan^2t)
  \qquad(\abs t<\pi/2),
\end{equation}
and in the same way
$\ZZ_X(h\ones)=2^n(\prod_e\cosh J_e)\cosh^nh\,\fldQ_X(-\tanh^2h)$ for every
$h\in\C$ with $\cosh h\ne0$.  Hence the zeros of $t\mapsto\ZZ_X(it\ones)$ in $(0,\pi/2)$ correspond,
with multiplicities, to the positive roots $u=\tan^2t$ of $\fldQ_X$.  In
fact every root of $\fldQ_X$ is of this form: $\fldQ_X(0)>0$ and
$\fldQ_X(-1)=\prod_e(1+\vartheta_e)>0$, and if $\fldQ_X(u)=0$ with $u\ne-1$, write
$u=-\tanh^2h$ with $\cosh h\ne0$; then $\ZZ_X(h\ones)=0$, so $h=it$ with $t$
real by the Lee--Yang theorem, and $u=\tan^2t>0$.  Consequently, if
$\tz_X=t_1\le t_2\le\dots\le t_d$ are the zeros in $(0,\pi/2)$, with
multiplicity, and $d=\deg\fldQ_X$, then
\begin{equation}\label{eq:failed-P}
  \fldP_X(w):=\frac{\fldQ_X(w-1)}{\fldQ_X(-1)}=\prod_{j=1}^d\bigl(1-w\cos^2t_j\bigr),
  \qquad
  \fldP_X(\operatorname{sech}^2h)=\frac{\ZZ_X(h\ones)}{(2\cosh h)^n\prod_ee^{J_e}}
  \quad(h\in\R).
\end{equation}
The first identity follows from $\fldQ_X(u)=\fldQ_X(0)\prod_j(1-u/\tan^2t_j)$
and $1+\tan^2t_j=\sec^2t_j$; the second from
$\cosh J_e(1+\tanh J_e)=e^{J_e}$.

\subsection{Zeros beyond the first}\label{sec:failed-zeros}

The first zero is the only zero that Conjecture~\ref{conj:main} compares.  The
comparison of all zeros rank by rank, $N_H(t)\ge N_G(t)$ for all
$t\in(0,\pi/2)$, that is, the $k$-th zero of $H$ comes no later than the
$k$-th zero of $G$ for every $k$, has no known counterexample; it is stated as
Problem~\ref{prob:stronger-all-zeros} and is \emph{not} one of the
strengthenings that fail.  The next two statements, which control the later
zeros more tightly, are false.

\begin{example}[Separation of zeros]\label{ex:failed-separation}
\emph{Claim.}  Let $G$ be connected and $H\to G$ a connected cover.  Between
any two consecutive zeros $t'<t''$ of $t\mapsto\ZZ_G(it\ones)$ in
$(0,\pi/2)$ there is a zero of $t\mapsto\ZZ_H(it\ones)$.

\emph{Counterexample.}  Let $G$ be the dumbbell with vertices $0,1,2,3$, edges
$e_1,e_2$ joining $0$ and $1$, $e_3$ joining $1$ and $2$, and $e_4,e_5$ joining
$2$ and $3$, and
\[
  (\tanh J_{e_1},\dots,\tanh J_{e_5})=\bigl(\tfrac7{20},\tfrac{12}{25},\tfrac1{10},\tfrac9{10},\tfrac9{10}\bigr).
\]
Let $H$ be the two-sheeted cover with $\tau_{e_1}=\tau_{e_4}=(0\,1)$ and
$\tau_{e_2}=\tau_{e_3}=\tau_{e_5}=\mathrm{id}$; it has $8$ vertices and is
connected.  By \eqref{eq:failed-Q},
\[
  \fldQ_G(u)=\tfrac{13213}{6250}-\tfrac{2162989}{500000}\,u+\tfrac{747}{500}\,u^2,
  \qquad
  u=\frac{2162989\mp\sqrt{1520085894121}}{1494000}\approx0.62254,\ 2.27303,
\]
so $G$ has exactly two zeros in $(0,\pi/2)$, at $t\approx0.66800$ and
$t\approx0.98514$, and both satisfy $\tan^2t\in(\frac{11}{20},3)$.  The
polynomial $\fldQ_H$ has degree $4$, with the coefficients in
Table~\ref{tab:failed-separation}.  It takes the signs $+,-,+,+,-,+$ at
$u=0,\frac15,\frac{11}{20},3,5,40$, so its four roots lie one in each of the
intervals $(0,\frac15)$, $(\frac15,\frac{11}{20})$, $(3,5)$, $(5,40)$, at
$u\approx0.12733$, $0.49128$, $3.67141$, $12.88842$, that is,
$t\approx0.34275$, $0.61134$, $1.08979$, $1.29913$.  In particular $\fldQ_H$ has
no root with $\tan^2t\in[\frac{11}{20},3]$: both zeros of $G$ lie strictly
between the second and the third zero of $H$, and there is no zero of $H$
between them.

In the same example $\tz_H\approx0.34275<\tz_G\approx0.66800$, as
Theorem~\ref{thm:A} requires, and the second zeros also satisfy
$0.61134<0.98514$, so $N_H\ge N_G$ holds on $(0,\pi/2)$.
\end{example}

\begin{table}[ht]
\centering
\caption{Coefficients of $\fldQ_H(u)=\sum_kq_ku^k$ in
Example~\ref{ex:failed-separation}.}\label{tab:failed-separation}
\begin{tabular}{@{}cr@{}}
\toprule
$k$ & $q_k$\\
\midrule
$0$ & $133459763/78125000$\\
$1$ & $-109322475133/6250000000$\\
$2$ & $8314467993721/250000000000$\\
$3$ & $-12392977731/1250000000$\\
$4$ & $1442853/2500000$\\
\bottomrule
\end{tabular}
\end{table}

\begin{example}[Counting zeros $m$ at a time]\label{ex:failed-mfold}
\emph{Claim.}  Let $G$ be connected and $H\to G$ a connected $m$-sheeted
cover.  Then $N_H(t)\ge m\,N_G(t)$ for all $t\in(0,\pi/2)$.

\emph{Counterexample.}  Let $G$ have two vertices joined by two parallel edges
$e,f$ with $e^{2J_e}=e^{2J_f}=2$, and let $H$ be the connected two-sheeted
cover with $\tau_e=\mathrm{id}$, $\tau_f=(0\,1)$, which is the $4$-cycle with
all $e^{2J}=2$.  Directly from \eqref{eq:Z},
\[
  \ZZ_G(it\ones)=4\cos2t+1,\qquad
  \ZZ_H(it\ones)=8\cos4t+8\cos2t+\tfrac92=16c^2+8c-\tfrac72\quad(c=\cos2t),
\]
in accordance with the identity
$\ZZ_G^2-\ZZ_{C_4}=8\sinh(2J_e)\sinh(2J_f)=\frac92$ of
Example~\ref{ex:double-triangle}.  The only zero of $G$ in $(0,\pi/2)$ is
$\tz_G\approx0.91174$, with $\cos2\tz_G=-\frac14$, and the zeros of $H$ are
given by $\cos2t=(-2\pm3\sqrt2)/8$, that is, $t\approx0.64333$ and
$t\approx1.23299$.  Hence $N_H(\tz_G)=1<2=2N_G(\tz_G)$.  The same happens for
the theta graph (three parallel edges, all $e^{2J}=2$) and its connected
two-sheeted cover with one transposition: the zero of $G$ is at
$t\approx0.84806$ and the zeros of $H$ at $t\approx0.54193$ and $1.18581$.

In both cases $\tz_H<\tz_G$, as Theorem~\ref{thm:A} requires.
\end{example}

\subsection{Coefficientwise comparisons}\label{sec:failed-coefficients}

Several inequalities of this paper hold for real numbers but not
coefficient by coefficient in natural expansions.

\begin{example}[High-temperature coefficients of the susceptibility]\label{ex:failed-high-temperature}
For a graph $X$ with $n$ vertices let
\[
  A_X(r)=[t^{2r}]\Bigl(-\log\frac{\ZZ_X(it\ones)}{\ZZ_X(0)}\Bigr)\qquad(r\ge1).
\]
By \eqref{eq:failed-ht},
$\ZZ_X(it\ones)/\ZZ_X(0)=\cos^nt\,\fldQ_X(\tan^2t)/\fldQ_X(0)$, and
$\fldQ_X(0)=\sum_{\partial F=\varnothing}\prod_{e\in F}\vartheta_e$, so $A_X(r)$ is a
rational function of the $\vartheta_e=\tanh J_e$, regular at $\vartheta=0$.  The
coefficient of $t^2$ gives
\[
  A_X(1)=\frac n2+\frac{\sum_{\abs{\partial F}=2}\prod_{e\in F}\vartheta_e}{\sum_{\partial F=\varnothing}\prod_{e\in F}\vartheta_e}
  =\frac12\,\chi_X,\qquad \chi_X=\sum_{u,v\in V(X)}\avg{\sigma_u\sigma_v}_X ,
\]
by the high-temperature expansion of $\avg{\sigma_u\sigma_v}_X$.  For an
$m$-sheeted cover $H\to G$ with pulled-back couplings, put
$\Delta_r=A_H(r)/m-A_G(r)$, a function of the base variables
$(\vartheta_e)_{e\in E(G)}$.  Summing Corollary~\ref{cor:corr-susceptibility} over
the vertices of $H$ gives $\Delta_1=\frac12(\chi_H/m-\chi_G)\ge0$.

\emph{Claim.}  For every connected cover of a connected graph and every
$r\ge1$, all Taylor coefficients of $\Delta_r$ in the variables
$(\vartheta_e)_{e\in E(G)}$ are nonnegative.

\emph{Counterexample} ($r=1$).  Let $G$ be the triangle with
$(\vartheta_e)=(a,b,c)$ and $H$ its connected two-sheeted cover, the hexagon with
$a,b,c,a,b,c$ along it.  Then
\[
  \Delta_1=\frac{z\,(3+3z+2S)}{(1+z)(1+z^2)},\qquad z=abc,\quad
  S=a+b+c+ab+bc+ca .
\]
This is positive for $a,b,c>0$, but the coefficients of $a^3b^2c^2$,
$a^2b^3c^2$ and $a^2b^2c^3$ equal $-2$; these are the first negative
coefficients, in total degree $7$.  For equal variables,
\[
  \Delta_1(q,q,q)=3q^3+6q^4+6q^5-6q^7-6q^8-3q^9+O(q^{13}).
\]
So the comparison of susceptibilities, which holds for all couplings, is not
a coefficientwise comparison in the high-temperature variables.  The
conjecture holds here by Theorem~\ref{thm:A}.
\end{example}

\begin{example}[The ratio of partition functions at infinite field]\label{ex:failed-ratio}
Let $H\to G$ be an $m$-sheeted cover and $\fldP_X$ as in
\eqref{eq:failed-P}.  Since $\abs{V(H)}=m\abs V$ and every edge of $G$ has $m$
lifts, the normalizing factors in \eqref{eq:failed-P} are multiplicative, and
\[
  B(w):=1-\frac{\fldP_H(w)}{\fldP_G(w)^m}
  =1-\frac{\ZZ_H(h\ones)}{\ZZ_G(h\ones)^m}\ \ge\ 0
  \qquad(w=\operatorname{sech}^2h\in(0,1])
\]
by Ruozzi's inequality \eqref{eq:corr-ruozzi} \cite{Ruozzi12}.  The point
$w=0$ corresponds to infinite field.

\emph{Claim.}  For every connected cover of a connected graph, all Taylor
coefficients of $B$ at $w=0$ are nonnegative.

By \eqref{eq:failed-P},
$-\log\fldP_X(w)=\sum_{k\ge1}\frac{w^k}{k}\,p_k(X)$ with
$p_k(X)=\sum_j\cos^{2k}t_j$, the sum over the zeros of
$t\mapsto\ZZ_X(it\ones)$ in $(0,\pi/2)$.  Since
$m\log\fldP_G-\log\fldP_H=-\log(1-B)=\sum_{k\ge1}B^k/k$, the claim would
imply the weaker statement
\begin{equation}\label{eq:failed-power-sums}
  p_k(H)\ \ge\ m\,p_k(G)\qquad(k\ge1),
\end{equation}
that is, the nonnegativity of the coefficients of
$m\log\fldP_G-\log\fldP_H$.  This weaker statement is a summed form of the
coefficientwise comparison at infinite field in Section~\ref{sec:stronger}.

\emph{Counterexample.}  Take the dumbbell and the cover $H$ of
Example~\ref{ex:failed-separation}, with $e^{-2J_e}=\frac1{10}$ on the four
parallel edges $e_1,e_2,e_4,e_5$ and $e^{-2J_{e_3}}=\frac9{10}$ on the bridge
(that is, $\tanh J_e=\frac9{11}$ and $\tanh J_{e_3}=\frac1{19}$).  Then
\begin{align*}
  \fldP_G(w)&=1-\tfrac{1981}{2000}\,w+\tfrac{186219}{800000}\,w^2,\\
  \fldP_H(w)&=1-\tfrac{1981}{1000}\,w+\tfrac{4904461}{4000000}\,w^2
  -\tfrac{388501839}{1600000000}\,w^3+\tfrac{17386787781}{1280000000000}\,w^4 .
\end{align*}
The coefficients $[w^k]B$ vanish for $k=0,1$ and are positive for
$2\le k\le8$, but
\[
  [w^9]B=-\frac{95056355040536231229119067}{51200000000000000000000000000}
  \approx-1.857\times10^{-3},
\]
and $[w^k]B<0$ for all $9\le k\le30$, the range we computed.  In the same
example the coefficients of $2\log\fldP_G-\log\fldP_H$ are nonnegative up to
$w^{30}$.  This is a check of finitely many coefficients, not a proof of
\eqref{eq:failed-power-sums} for this cover.  The conjecture holds by
Theorem~\ref{thm:A}, and an exact comparison of the roots confirms
$\tz_H<\tz_G$.
\end{example}

\subsection{Monotone local moves}\label{sec:failed-moves}

Any $m$-sheeted cover can be joined to the trivial one by a finite sequence
of the following moves, since transpositions generate $S_m$.  Given a cover
$(\tau_e)$, an edge $e$ of $G$ oriented from $u$ to $v$, and sheets $i\ne j$,
let $H'$ be the cover with $\tau'_e=\tau_e\circ(i\,j)$ and $\tau'_f=\tau_f$
for $f\ne e$: the two lifts of $e$ that start at $(u,i)$ and $(u,j)$ exchange
their endpoints.  We call $H'$ a \emph{switch} of $H$; there are
$\abs E\binom m2$ switches.

\begin{example}[No switch delays the first zero]\label{ex:failed-switch}
\emph{Claim.}  Every connected nontrivial cover $H$ of a connected graph has a
switch $H'$ with $\tz_{H'}>\tz_H$.

\emph{Counterexample 1.}  Let $G$ be the doubled triangle: vertices $0,1,2$,
and two parallel edges oriented $0\to1$, two oriented $1\to2$ and two oriented
$2\to0$, all with $e^{2J}=2$.  Let $H$ be the three-sheeted cover with
$\tau=\mathrm{id}$ on the four edges $0\to1$ and $1\to2$, and $\tau(j)=j+1
\pmod 3$ on both edges $2\to0$; it is the $9$-cycle with doubled edges.  Here
\[
  \ZZ_G(it\ones)=16\cos3t+3\cos t=\cos t\,(64\cos^2t-45),
\]
so $\cos2\tz_G=\frac{13}{32}$ and $\tz_G\approx0.576225$, while
$\tz_H\approx0.306034$.  All $18$ switches are connected, and every one of
them has $\tz_{H'}\approx0.295291<\tz_H$.

\emph{Counterexample 2 (a simple graph).}  Let $G=K_5$ with vertex set
$\Z/5$, where the edges $\{k,k+1\}$ have $e^{2J}=3$ and the edges $\{k,k+2\}$
have $e^{2J}=2$, and let $H$ be the graph on $\Z/15$ with the same rule,
mapped to $G$ by reduction modulo $5$; it is a connected three-sheeted cover.
Here $\tz_G\approx0.338336$ and $\tz_H\approx0.140745$.  All $30$ switches are
connected, and $\tz_{H'}\approx0.136567$ for the switches on the edges
$\{k,k+1\}$ and $\tz_{H'}\approx0.139783$ for those on the edges
$\{k,k+2\}$, in every case $<\tz_H$.

The comparisons $\tz_{H'}<\tz_H$ are exact.  Since there are finitely many
switches and $\tz_X$ depends continuously on the couplings
(Lemma~\ref{lem:continuity}), the same conclusion holds for all couplings in
a neighbourhood of the ones given.  In both examples $\tz_H<\tz_G$, and the
conjecture holds by Theorem~\ref{thm:C}: the doubled triangle has cycle rank
$4$, and $K_5$ has five vertices.
\end{example}

Consequently Conjecture~\ref{conj:main} cannot be proved by joining a cover
to the trivial cover through switches along which the first zero never
decreases: from the covers above, every first step moves the first zero
strictly closer to the origin.

\subsection{Real partition functions and correlations}\label{sec:failed-real}

The next two statements concern real quantities at zero field, not
Lee--Yang zeros.

\begin{example}[Fibre products]\label{ex:failed-fibre}
For covers $H_1\to G$ and $H_2\to G$ with $m_1$ and $m_2$ sheets, given by
$(\tau^{(1)}_e)$ and $(\tau^{(2)}_e)$, the fibre product $K=H_1\times_GH_2$
is the $m_1m_2$-sheeted cover with sheet set
$\{0,\dots,m_1-1\}\times\{0,\dots,m_2-1\}$ and permutations
$\tau^{(1)}_e\times\tau^{(2)}_e$.  For an $m$-sheeted cover $H$ let
$D_G(H)=\log\ZZ_G(0)-\frac1m\log\ZZ_H(0)$, which is nonnegative by
\eqref{eq:corr-ruozzi}.

\emph{Claim.}  For all finite covers $H_1,H_2$ of a connected graph,
$D_G(H_1\times_GH_2)\le D_G(H_1)+D_G(H_2)$; equivalently,
\[
  \ZZ_{K}(0)\,\ZZ_G(0)^{m_1m_2}\ \ge\ \ZZ_{H_1}(0)^{m_2}\,\ZZ_{H_2}(0)^{m_1}.
\]
This is an inequality between positive real numbers in the spirit of
Ruozzi's inequality; it says nothing about zeros.

\emph{Counterexample.}  Let $G$ be the path $0,1,2,3$ with each consecutive
pair joined by two parallel edges: $f_1,f_2$ joining $0,1$; $e_1,e_2$ joining
$1,2$; $g_1,g_2$ joining $2,3$; all with $e^{2J}=2$.  Let $H_1$ be the
two-sheeted cover with $\tau_{f_2}=\tau_{g_2}=(0\,1)$ and $H_2$ the
two-sheeted cover with $\tau_{e_2}=(0\,1)$, all other permutations being the
identity.  Then $K=H_1\times_GH_2$ has four sheets and $16$ vertices, and
$G,H_1,H_2,K$ are connected.  Put
$\tilde\ZZ_X=\sum_\sigma\prod_{e=uv}2^{[\sigma_u=\sigma_v]}=e^{J\abs{E(X)}}\ZZ_X(0)$.
Exact enumeration gives
\[
  \tilde\ZZ_G=250,\qquad \tilde\ZZ_{H_1}=42754,\qquad
  \tilde\ZZ_{H_2}=51250,\qquad \tilde\ZZ_K=1223809666 .
\]
Both sides of the claimed inequality involve $24+24$ edges, so the factors
$e^{J\abs{E(X)}}$ cancel, and
\[
  \frac{\ZZ_K(0)\,\ZZ_G(0)^4}{\ZZ_{H_1}(0)^2\,\ZZ_{H_2}(0)^2}
  =\frac{764881041250}{768176872849}\approx0.995710<1 .
\]
The first zeros are $\tz_{H_1}\approx0.36145$, $\tz_{H_2}\approx0.39693$ and
$\tz_K\approx0.24138$, all smaller than $\tz_G\approx0.55535$, in accordance
with Theorem~\ref{thm:A} ($K$ has monodromy group $\Z/2\times\Z/2$).
\end{example}

\begin{example}[Four-point cumulants on the lifts of one edge]\label{ex:failed-four-point}
We use the cumulants $c_X(A)=(-1)^{\abs A/2-1}u_X(A)\ge0$ of
Section~\ref{sec:corr-cumulants}; for four vertices $c_X(A)=-u_X(A)$.  The
rooted inequality \eqref{eq:corr-rooted} sums $c_H(D)$ over \emph{all} sets
$D\ni x$ that map bijectively onto $A$.  Fix an edge $e$ of $G$ with ends
$u,v$, distinct vertices $a,b\notin\{u,v\}$, and $x\in\cov^{-1}(a)$, and sum
only over the sets $D=\{x,y\}\cup\tilde e$ with $y\in\cov^{-1}(b)$ and
$\tilde e$ the pair of ends of a lift of $e$.  This sum arises when the
fibre sum of Theorem~\ref{thm:corr-two-point} is differentiated with respect
to the common coupling of all lifts of $e$: at zero field
$\partial_{J_e}\avg{\sigma_a\sigma_b}_G=-c_G(\{a,b,u,v\})
+\avg{\sigma_a\sigma_u}_G\avg{\sigma_b\sigma_v}_G
+\avg{\sigma_a\sigma_v}_G\avg{\sigma_b\sigma_u}_G$, and similarly on the
cover.  An induction that switches on the couplings one base edge at a time
would use an upper bound on the four-point part.

\emph{Claim.}  For every finite cover $\cov\colon H\to G$ and all
$e,a,b,x$ as above,
\[
  \sum_{y\in\cov^{-1}(b)}\ \sum_{\tilde e\text{ lift of }e}
  c_H\bigl(\{x,y\}\cup\tilde e\bigr)\ \le\ c_G(\{a,b,u,v\}).
\]

\emph{Counterexample.}  Let $G$ be the $4$-cycle $0,1,2,3$ with all
$\tanh J=\frac12$ (that is, $e^{2J}=3$), and $H$ its connected two-sheeted
cover, the $8$-cycle.  Take $e=\{3,0\}$, $a=2$, $b=1$.  In $G$,
$\avg{\sigma_0\sigma_1\sigma_2\sigma_3}_G=\frac8{17}$, the two-point
function is $\frac{10}{17}$ for adjacent and $\frac8{17}$ for opposite
vertices, and $c_G(\{0,1,2,3\})=\frac{128}{289}$.  The ratio of the left side
of the claim to the right side is
\[
  \frac{279463}{264196}\approx1.0578>1 .
\]
Adding the diagonal $\{0,2\}$ to $G$ (all $e^{2J}=3$) and taking the
two-sheeted cover with the transposition on the diagonal only, the same
choice $e=\{3,0\}$, $a=2$, $b=1$ gives the ratio
$3938571/2046550\approx1.9245$.  Both covers are two-sheeted, and the
conjecture holds by Theorem~\ref{thm:A}.
\end{example}

\subsection{Pinned phases with three or more sheets}\label{sec:failed-phase}

Let $\psi_{X,x}$ be the pinned phase of Lemma~\ref{lem:setup-pinned-phase}
for the direction $\lam=\ones$.  Section~\ref{sec:stronger} conjectures that
$\psi_{H,x}(\tz_G)\ge\pi$ for every connected cover $H\to G$ with at least two
sheets and every vertex $x$ of $H$.  At a single vertex this already implies
$\tz_H<\tz_G$, because $\psi_{H,x}$ is strictly increasing and
$\psi_{H,x}(\tz_H)=\pi/2$ by Lemma~\ref{lem:setup-pinned-phase}(ii).

\begin{example}[The phase $\pi+\tz_G$]\label{ex:failed-phase}
\emph{Claim.}  For every connected cover $H\to G$ with at least three sheets
and every vertex $x$ of $H$, $\psi_{H,x}(\tz_G)\ge\pi+\tz_G$.

\emph{Counterexample.}  Let $G$ have two vertices $0,1$ joined by four
parallel edges $e_1,\dots,e_4$, oriented from $1$ to $0$, with
\[
  (\tanh J_{e_1},\dots,\tanh J_{e_4})=\bigl(\tfrac1{1000},\tfrac3{100},\tfrac1{20},\tfrac1{1000}\bigr),
\]
and let $H$ be the three-sheeted cover with $\tau_{e_1}=\mathrm{id}$,
$\tau_{e_2}=\tau_{e_3}=(1\,2)$ and $\tau_{e_4}(j)=j+1\pmod3$; the lifts of
$e_k$ join $(1,j)$ and $(0,\tau_{e_k}(j))$.  Its monodromy group is $S_3$, so
$H$ is connected.  Here $\tz_G/\pi\approx0.411294$, and
$t\mapsto\ZZ_H(it\ones)$ has exactly one zero in $(0,\tz_G)$ and does not
vanish at $\tz_G$.  By Lemma~\ref{lem:setup-pinned-phase}(ii) this gives
$\psi_{H,x}(\tz_G)\in(\frac\pi2,\frac{3\pi}2)$ for every $x$, and
$\psi_{H,x}(\tz_G)=\pi+\arctan\bigl(\im P_{H,x}(\tz_G)/\re P_{H,x}(\tz_G)\bigr)$,
where $2\re P_{H,x}(\tz_G)=\ZZ_H(i\tz_G\ones)\ne0$.  Evaluating $P_{H,x}$ at
$\tz_G$ gives, at the two vertices $x=(0,1)$ and $x=(1,2)$,
\[
  \psi_{H,x}(\tz_G)/\pi\approx1.368162<1.411294\approx1+\tz_G/\pi ,
\]
so $\psi_{H,x}(\tz_G)-\pi\approx0.895\,\tz_G$.  At the other four vertices
$\psi_{H,x}(\tz_G)/\pi\approx1.498984$.  Thus
$\psi_{H,x}(\tz_G)\ge\pi$ holds at every vertex, and the strengthening fails
at two of them.  Since $H$ has a zero before $\tz_G$, $\tz_H<\tz_G$; the
conjecture also follows from Theorem~\ref{thm:C}, as $G$ has cycle rank $3$.
Here the value $\tz_G$ was located in an exact isolating interval of width
$10^{-48}$, and the phases were evaluated at its midpoint with $50$
significant digits; the zero count is exact.
\end{example}

We did not find a violation with equal couplings.  For the theta graphs with
three and four parallel edges and equal couplings $\tanh J\in\{10^{-3},
10^{-2},10^{-1}\}$, every connected three-sheeted cover for which $\tz_G$ is
not a zero of $\ZZ_H(it\ones)$ satisfies $\psi_{H,x}(\tz_G)-\pi\ge1.0003\,\tz_G$
at every vertex.  This is a finite search, not a proof.

\appendix
\providecommand{\cubxWM}{\textup{(W$_M$)}}
\providecommand{\cubxU}[2]{\textup{(U$_M(#1,#2)$)}}
\providecommand{\cubxC}[3]{\textup{(C$_M(#1,#2,#3)$)}}
\providecommand{\cubxgirth}{\operatorname{girth}}
\providecommand{\cubxP}{\mathbb P}
\providecommand{\cubxE}{\mathbb E}

\section{Reduction to cubic bipartite graphs with a fixed coupling}
\label{app:cubic}

In this appendix we show that the weak inequality of
Conjecture~\ref{conj:main}, as a statement about all graphs, is equivalent to
its restriction to graphs in which every edge carries one and the same
coupling, and even to simple bipartite cubic graphs with one fixed coupling,
arbitrarily large girth and arbitrarily large cyclic edge-connectivity.  The
equivalences hold for every fixed number of sheets.  As in
Section~\ref{sec:equiv}, all of them are equivalences between universal
statements: a counterexample over one base graph is transported to a
counterexample over a different, larger base graph.  The reductions pass
through limits, so they concern the weak inequality $\tz_H\le\tz_G$ only.

\subsection{Statement}

The \emph{girth} $\cubxgirth(X)$ of a graph $X$ is the smallest length of a
cycle in $X$ ($\infty$ if $X$ is a forest); two parallel edges form a cycle of
length two.  For a set $S$ of vertices, $\partial_XS$ is the set of edges with
exactly one endpoint in $S$, and $X[S]$ is the induced subgraph.  Let $W$ be a
connected graph.  An edge cut $\partial_WS$, $\varnothing\ne S\subsetneq V(W)$,
is \emph{cyclic} if both $W[S]$ and $W[V(W)\setminus S]$ contain a cycle.  For
an integer $k\ge1$ we say that a graph $X$, connected or not, is
\emph{cyclically $k$-edge-connected} if every cyclic edge cut of every
connected component of $X$ has at least $k$ edges.  For a cubic graph the
three edges at a vertex form an edge cut, so the ordinary edge-connectivity of
a cubic graph is at most three; a lower bound beyond three can only be imposed
on cyclic edge cuts.

Fix an integer $M\ge1$.  We consider the following statements; in each of them
$G$ ranges over connected graphs and $H$ over $M$-sheeted covers $\cov\colon
H\to G$, connected or not, with the pulled-back couplings.
\begin{description}[font=\normalfont,leftmargin=3.6em,style=nextline]
\item[\cubxWM] $\tz_H\le\tz_G$ for all $G$, all $\bJ\in(0,\infty)^E$ and all
  $H$.
\item[\cubxU{J_*}{g}] for given $J_*>0$ and $g\ge3$: $\tz_H\le\tz_G$ for all
  $G$ that are simple, bipartite and of girth at least $g$, with $J_e=J_*$
  for every edge, and all $H$.
\item[\cubxC{J}{g}{k}] for given $J>0$, $g\ge3$ and $k\ge1$: $\tz_H\le\tz_G$
  for all $G$ that are simple, bipartite, cubic, of girth at least $g$ and
  cyclically $k$-edge-connected, with $J_e=J$ for every edge, and all $H$ that
  are cyclically $k$-edge-connected.
\end{description}
Statement \cubxWM{} is the weak inequality of Conjecture~\ref{conj:main}
restricted to $M$-sheeted covers; the conjunction of \cubxWM{} over all $M$ is
the weak inequality for all finite covers.  Covers of a simple, bipartite or
cubic graph of girth at least $g$ are again simple, bipartite, cubic and of
girth at least $g$ (Lemma~\ref{lem:cubic-inherit} below), so in
\cubxU{J_*}{g} and \cubxC{J}{g}{k} the only condition imposed on $H$ beyond
being a cover is the cyclic edge-connectivity in \cubxC{J}{g}{k}.

\begin{theorem}\label{thm:cubic-main}
Let $M\ge1$.
\begin{enumerate}[label=\textup{(\roman*)}]
\item For every $J_*>0$ and every $g\ge3$, \cubxWM{} is equivalent to
\cubxU{J_*}{g}.
\item For every $J>0$ with $2\tanh J>1$, every $g\ge3$ and every $k\ge1$,
\cubxWM{} is equivalent to \cubxC{J}{g}{k}.
\end{enumerate}
More precisely, if $G$ is connected with couplings $\bJ\in(0,\infty)^E$ and
$\cov\colon H\to G$ is an $M$-sheeted cover with $\tz_H>\tz_G$, then for the
given parameters there is an $M$-sheeted cover $H'\to G'$ in the class of
\textup{(i)}, respectively of \textup{(ii)}, with $\tz_{H'}>\tz_{G'}$, and
$H'$ is connected if and only if $H$ is.
\end{theorem}

Since the statements hold for each $M$, the weak inequality of
Conjecture~\ref{conj:main} for all covers of all graphs is equivalent to its
restriction to the class in (i), and to its restriction to the class in (ii),
for every choice of the parameters.  For instance $J=\log2$ is admissible in
(ii), since $\tanh(\log 2)=3/5$.

\begin{remark}\label{rem:cubic-weak}
The equivalences concern the weak inequality only.  The transported
counterexample is obtained from a limit, and limits do not preserve
inequalities that are not strict.  In particular, Theorem~\ref{thm:cubic-main}
does not say that the equality clause of Conjecture~\ref{conj:main} (equality
only for trivial covers) for the classes in (i) or (ii) implies the equality
clause in general.  The equality clause is recovered from the weak inequality
by a different argument: \cubxWM{} implies that $\tz_H<\tz_G$ for every
nontrivial $M$-sheeted cover (Corollary~\ref{cor:mag-strict}).  Hence
\cubxU{J_*}{g}, or \cubxC{J}{g}{k}, for one choice of the parameters implies
Conjecture~\ref{conj:main}, including the equality clause, for $M$-sheeted
covers.  The theorem also gives no statement for a fixed base graph: the
base $G'$ is built from $G$ and is much larger.
\end{remark}

\begin{remark}\label{rem:cubic-theta}
Every simple bipartite cubic graph $X$ is a cover of the graph $\Theta$ with
two vertices $\theta_1,\theta_2$ and three parallel edges $f_1,f_2,f_3$.  In a
bipartite $3$-regular graph with sides $L,R$, a set $A\subseteq L$ is incident
with $3\abs A$ edges, which end in its neighbourhood $N(A)$, and $N(A)$ is
incident with $3\abs{N(A)}$ edges, so $\abs{N(A)}\ge\abs A$; by Hall's theorem
there is a perfect matching.  Removing it leaves a $2$-regular bipartite
graph, a disjoint union of even cycles, which splits into two perfect
matchings.  Mapping $L$ to $\theta_1$, $R$ to $\theta_2$ and the edges of the
$i$-th matching to $f_i$ is a local bijection on edges.  Composing, every cover
$H\to G$ in (ii) is the upper step of a tower $H\to G\to\Theta$, and with all
couplings equal, \cubxC{J}{g}{k} compares the first zeros of two consecutive
steps of towers over the fixed graph $\Theta$.
\end{remark}

\begin{remark}
Theorem~\ref{thm:equiv-degree-three} gives a different reduction, to simple
bipartite graphs of maximum degree at most three with nonuniform couplings; it
also preserves the monodromy group.  It is not used here: the constructions
below accept arbitrary connected base graphs.
\end{remark}

\subsection{Preliminaries}

\begin{lemma}[Covers inherit local properties]\label{lem:cubic-inherit}
Let $\cov\colon H\to G$ be a cover.  If $G$ is simple, bipartite or cubic,
then so is $H$, and $\cubxgirth(H)\ge\cubxgirth(G)$.
\end{lemma}

\begin{proof}
Degrees are preserved by the local bijection on edges.  A proper
$2$-colouring of $G$ pulls back to one of $H$.  If two edges of $H$ joined the
same vertices $x,y$, they would be distinct edges at $x$, mapped to distinct
edges at $\cov(x)$ joining $\cov(x)$ and $\cov(y)$; as $G$ has no loops,
$\cov(x)\ne\cov(y)$ and $G$ would not be simple.  Let $x_0,e_1,x_1,\dots,
e_\ell,x_\ell=x_0$ be a cycle in $H$.  Its image is a closed walk
$v_0,f_1,\dots,f_\ell,v_\ell=v_0$ in $G$ in which any two cyclically
consecutive edges $f_i,f_{i+1}$ are distinct, because $e_i\ne e_{i+1}$ are
edges at $x_i$ and the local bijection at $x_i$ is injective.  If
$v_0,\dots,v_{\ell-1}$ are distinct, this walk is a cycle of length $\ell$.
Otherwise choose $0\le i<j<\ell$ with $v_i=v_j$ and $j-i$ minimal.  Then
$j-i\ge2$ since $G$ has no loops, $v_i,\dots,v_{j-1}$ are distinct, and
$f_{i+1},\dots,f_j$ form a cycle of length $j-i<\ell$: for $j-i=2$ the two
edges are distinct and join the same two vertices, and for $j-i\ge3$ they join
distinct pairs of vertices.  Hence $G$ has a cycle of length at most $\ell$.
\end{proof}

All first zeros in this appendix are taken in the common field.  The following
lemma is the tool for transporting first zeros through limits.

\begin{lemma}[Transport of first zeros]\label{lem:cubic-transfer}
Let $X$ be a graph with at least one vertex and couplings in $[0,\infty)$, and
let $\lam$ be a direction on $X$.  Let $X_j$ $(j\ge1)$ be graphs with couplings
in $[0,\infty)$, and $b_j,c_j>0$ constants such that
\[
  c_j\,\ZZ_{X_j}\bigl((h/b_j)\ones\bigr)\longrightarrow \ZZ_X(h\lam)
\]
uniformly for $h$ in compact subsets of $\C$.  Then
$b_j\,\tz_{X_j}\to\tz_X(\lam)$.  Consequently, if $X,X'$ are two such graphs
with directions $\lam,\lam'$ and approximating sequences $X_j,X'_j$ with the
\emph{same} scales $b_j$, and if $\tz_{X'}(\lam')>\tz_X(\lam)$, then
$\tz_{X'_j}>\tz_{X_j}$ for all large $j$.
\end{lemma}

\begin{proof}
Put $f_j(s)=c_j\ZZ_{X_j}((s/b_j)\ones)$ and $f(s)=\ZZ_X(s\lam)$.  These are
entire functions, $f(0)>0$, and $T=\tz_X(\lam)<\infty$ by the remark after
Definition~\ref{def:first-zero}.  By Corollary~\ref{cor:real-zeros}, applied to
$X_j$ with the direction $\ones$, every zero of $f_j$ lies on the imaginary
axis, and the first positive zero of $t\mapsto f_j(it)$ is $b_j\tz_{X_j}$.
Lemma~\ref{lem:equiv-hurwitz} gives $b_j\tz_{X_j}\to T$.  The last statement
follows, since $b_j\tz_{X'_j}-b_j\tz_{X_j}\to\tz_{X'}(\lam')-\tz_X(\lam)>0$
and $b_j>0$.
\end{proof}

We shall use the lemma with $\lam=\ones$, with $X=G$ and $X'=H$ for a cover
$H\to G$, and with $X_j,X'_j$ obtained from $G$ and $H$ by one and the same
local replacement.

\begin{lemma}[Paths at zero field]\label{lem:cubic-path}
Let $J>0$, $s=\tanh J$, and let $P$ be a path of length $L\ge1$ with end
vertices $u\ne v$ and coupling $J$ on every edge.  For $\sigma_u,\sigma_v\in
\{\pm1\}$, the sum of $\prod_{e=xy\in P}e^{J\sigma_x\sigma_y}$ over the spins
of the $L-1$ inner vertices equals
\[
  2^{L-1}\cosh^LJ\,\bigl(1+s^L\sigma_u\sigma_v\bigr)
  =\gamma_L\,e^{j_L\sigma_u\sigma_v},\qquad
  j_L=\artanh(s^L),\quad
  \gamma_L=\frac{2^{L-1}\cosh^LJ}{\cosh j_L}.
\]
\end{lemma}

\begin{proof}
Write $e^{J\sigma\sigma'}=\cosh J\,(1+s\sigma\sigma')$ and expand the product
over the $L$ edges.  A term survives the summation over an inner spin
$\sigma_x$ only if it contains $\sigma_x$ an even number of times, that is,
only if it contains both edges at $x$ or neither.  Hence only the empty
product and the product over all edges survive; the latter equals
$s^L\sigma_u\sigma_v$ since every inner spin appears squared.  Each surviving
term contributes the factor $2^{L-1}$.  The second form follows from
$e^{j\sigma\sigma'}=\cosh j\,(1+\tanh j\,\sigma\sigma')$.
\end{proof}

\subsection{One coupling: paths and pendant vertices}

Fix $J_*>0$ and put $s=\tanh J_*$, $j_L=\artanh(s^L)$.  Let $W$ be a graph with
couplings $J_e\in(0,\infty)$.  For an even integer $L\ge2$ and an integer
$n\ge1$ let
\[
  m_e(L)=\max\bigl(1,\lfloor J_e/j_L\rfloor\bigr)\quad(e\in E(W)),\qquad
  D_L(W)=(L-1)\sum_{e\in E(W)}m_e(L),
\]
and define the graph $W^{[L,n]}$, all of whose edges carry the coupling $J_*$,
as follows.  Fix an orientation of every edge of $W$.  Keep the vertices of
$W$ (the \emph{original vertices}).  Replace every edge $e$ from $u$ to $v$ by
$m_e(L)$ paths $P_{e,1},\dots,P_{e,m_e(L)}$ of length $L$ from $u$ to $v$,
with new inner vertices, pairwise disjoint and disjoint from everything else.
Attach to every original vertex $n$ new pendant vertices.  Thus $D_L(W)$ is the
number of inner vertices of the paths.

\begin{lemma}\label{lem:cubic-paths}
Let $W$ be a graph with couplings in $(0,\infty)$, $L\ge2$ even and $n\ge1$.
\begin{enumerate}[label=\textup{(\alph*)}]
\item $W^{[L,n]}$ is simple and bipartite, every cycle of it contains at least
two of the paths $P_{e,i}$ entirely, and $\cubxgirth(W^{[L,n]})\ge2L$.  It is
connected if and only if $W$ is.
\item Let $\cov\colon Y\to W$ be a cover with the pulled-back couplings and
the pulled-back orientations.  Then $Y^{[L,n]}$ (with the same $L$ and $n$) is
a cover of $W^{[L,n]}$ with the same number of sheets over each component, by
the map that is $\cov$ on original vertices, sends $P_{\tilde e,i}$ to
$P_{\cov(\tilde e),i}$ step by step, and sends the $i$-th pendant vertex at
$x$ to the $i$-th pendant vertex at $\cov(x)$.
\item Let $L$ run through the even integers and let $n=n_L$ satisfy
$n_L\to\infty$ and $D_L(W)/n_L\to0$.  Put $b_L=s\,n_L$ and
$C_L(W)=(2\cosh J_*)^{n_L\abs{V(W)}}\prod_{e}\gamma_L^{m_e(L)}$ with
$\gamma_L$ as in Lemma~\textup{\ref{lem:cubic-path}} for $J=J_*$.  Then
\[
  C_L(W)^{-1}\,\ZZ_{W^{[L,n_L]}}\bigl((h/b_L)\ones\bigr)\longrightarrow
  \ZZ_W(h\ones)
\]
uniformly for $h$ in compact subsets of $\C$.
\end{enumerate}
\end{lemma}

\begin{proof}
(a) Colour the original vertices white, the inner vertices of each path
alternately black and white starting with black next to the end vertices
(possible since $L$ is even, so both ends of a path are white), and the pendant
vertices black.  Every edge joins the two colours.  Pendant vertices have
degree one and inner vertices degree two.  Distinct paths have no common inner
vertex, and a path has $L\ge2$ edges, so no two edges join the same pair of
vertices; pendant edges are not parallel to anything.  A cycle avoids the
pendant vertices and, entering a path, must traverse it entirely, so it is a
cyclic sequence of whole paths with consecutive ones sharing an original
vertex.  One path is not closed, since its ends are the two distinct ends of
an edge of $W$.  Hence the cycle contains at least two paths and has length at
least $2L$.  Contracting every path to an edge and deleting the pendant
vertices gives back $W$ with each edge $e$ repeated $m_e(L)\ge1$ times, which
proves the statement on connectivity.

(b) The number of paths $m_{\tilde e}(L)=m_{\cov(\tilde e)}(L)$ depends only on
the coupling, which is pulled back, so the map is well defined.  At an original
vertex $x$ of $Y^{[L,n]}$ the edges are the first or last edges of the paths of
the edges $\tilde e$ at $x$, and $n$ pendant edges; the local bijection of
$\cov$ at $x$ and the labels $i$ match them bijectively with the edges at
$\cov(x)$.  Inner and pendant vertices have the same degree as their images,
and the map is bijective on the edges there.  The fibres over original
vertices are the fibres of $\cov$, and every other fibre is in bijection with
a fibre of $\cov$ over an edge or a vertex, which has the same size.

(c) Fix $\sigma\in\{\pm1\}^{V(W)}$ on the original vertices and sum over all
other spins of $W^{[L,n]}$ in $\ZZ_{W^{[L,n]}}(x\ones)$, $x=h/b_L$.

\emph{Pendant vertices.}  For a pendant vertex at $v$,
\[
  \sum_{\tau=\pm1}e^{J_*\sigma_v\tau+x\tau}=2\cosh(J_*\sigma_v+x)
  =2\cosh J_*\,\bigl(\cosh x+s\sigma_v\sinh x\bigr),
\]
using $\cosh(J_*\sigma_v)=\cosh J_*$ and $\sinh(J_*\sigma_v)=\sigma_v\sinh
J_*$.  Let $\phi_L(\sigma_v,h)=(\cosh x+s\sigma_v\sinh x)^{n_L}$.  For
$\abs h\le R$ we have $\abs x\le R/(sn_L)$.  For $\abs x\le1$,
$\cosh x+s\sigma_v\sinh x=1+s\sigma_vx+\epsilon(x)$ with
$\abs{\epsilon(x)}\le\abs{\cosh x-1}+\abs{\sinh x-x}\le2\abs x^2$.  Hence, for
$n_L$ so large that $\abs{s\sigma_vx+\epsilon(x)}\le\tfrac12$, the principal
logarithm satisfies
$\abs{\log(1+s\sigma_vx+\epsilon(x))-s\sigma_vx}\le
\abs{\epsilon(x)}+\abs{s\sigma_vx+\epsilon(x)}^2\le C\abs x^2$ with an absolute
constant $C$, and since $n_Ls\sigma_vx=\sigma_vh$,
\[
  \bigl\lvert n_L\log(1+s\sigma_vx+\epsilon(x))-\sigma_vh\bigr\rvert
  \le C n_L\abs x^2\le \frac{CR^2}{s^2n_L}\longrightarrow0 .
\]
Thus $\phi_L(\sigma_v,h)\to e^{h\sigma_v}$ uniformly for $\abs h\le R$.

\emph{Paths.}  For the inner vertices let $\omega_0\ge0$ denote the product of
the edge factors $e^{J_*\sigma\sigma'}$ of all paths, as a function of the
inner spins (with $\sigma$ fixed on the original vertices).  By
Lemma~\ref{lem:cubic-path}, $\sum\omega_0=\prod_e\gamma_L^{m_e}
e^{m_ej_L\sigma_u\sigma_v}$, the sum over all inner spins.  With the field, the
sum is $\sum\omega_0\,e^{x\Sigma}$, where $\Sigma$ is the sum of the inner
spins, $\abs\Sigma\le D_L(W)$.  Since $\abs{e^a-1}\le e^{\abs a}-1$,
\[
  \Bigl\lvert\sum\omega_0e^{x\Sigma}-\sum\omega_0\Bigr\rvert
  \le\bigl(e^{\abs x D_L(W)}-1\bigr)\sum\omega_0,\qquad
  \abs xD_L(W)\le \frac{R\,D_L(W)}{s\,n_L}\longrightarrow0 .
\]

\emph{Original vertices.}  Their own field factor is $e^{x\sum_v\sigma_v}$,
and $\abs{x\sum_v\sigma_v}\le R\abs{V(W)}/(sn_L)\to0$.

Combining, $C_L(W)^{-1}\ZZ_{W^{[L,n_L]}}(x\ones)$ is the sum over
$\sigma\in\{\pm1\}^{V(W)}$ of
\[
  e^{x\sum_v\sigma_v}\prod_v\phi_L(\sigma_v,h)
  \prod_{e=uv}e^{m_e(L)j_L\sigma_u\sigma_v}\,\bigl(1+\rho_L(\sigma,h)\bigr),
  \qquad \abs{\rho_L(\sigma,h)}\le e^{RD_L(W)/(sn_L)}-1 .
\]
Since $j_L\to0$, for large $L$ we have $J_e/j_L\ge1$ and
$J_e-j_L<m_e(L)j_L\le J_e$, so $m_e(L)j_L\to J_e$.  Each of the finitely many
terms therefore converges, uniformly for $\abs h\le R$, to
$e^{h\sum_v\sigma_v}\prod_{e=uv}e^{J_e\sigma_u\sigma_v}$, whose sum over
$\sigma$ is $\ZZ_W(h\ones)$.
\end{proof}

For a cover $\cov\colon Y\to W$ with $M$ sheets over a connected $W$ we have
$D_L(Y)=M\,D_L(W)$, since every edge of $W$ has $M$ lifts with the same
$m_e(L)$.  Hence if $n_L$ is chosen for $W$, for instance
$n_L=(D_L(W)+L)^2$, then $D_L(Y)/n_L\le M/(D_L(W)+L)\to0$, and
Lemma~\ref{lem:cubic-paths}(c) applies to $W$ and to $Y$ with the same $n_L$
and the same scale $b_L=s\,n_L$.

\begin{proof}[Proof of Theorem~\textup{\ref{thm:cubic-main}(i)}]
The class in \cubxU{J_*}{g} consists of connected graphs and their covers, so
\cubxWM{} implies \cubxU{J_*}{g}.  Conversely let $G$ be connected with
couplings $\bJ\in(0,\infty)^E$ and $\cov\colon H\to G$ an $M$-sheeted cover with
$\tz_H>\tz_G$.  Let $L$ run through the even integers with $2L\ge g$ and put
$n_L=(D_L(G)+L)^2$, $G_L=G^{[L,n_L]}$, $H_L=H^{[L,n_L]}$, where $H$ carries
the orientations pulled back from $G$.  By
Lemma~\ref{lem:cubic-paths}(a),(b), $G_L$ is connected, simple, bipartite, of
girth at least $2L\ge g$, with all couplings equal to $J_*$, and $H_L\to G_L$
is an $M$-sheeted cover, connected if and only if $H$ is.  By
Lemma~\ref{lem:cubic-paths}(c) applied to $G$ and to $H$, with the common scale
$b_L=s\,n_L$, and by Lemma~\ref{lem:cubic-transfer}, $\tz_{H_L}>\tz_{G_L}$ for
all large $L$.  This contradicts \cubxU{J_*}{g}.
\end{proof}

\subsection{The plus phase of cubic expanders of large girth}

For part (ii) every vertex of a base graph is replaced by a large cubic
expander of large girth, from which a few edges are removed.  At a coupling
$J$ with $2\tanh J>1$ such a graph has two phases, and in each phase its total
magnetization is concentrated and the spins at the removed edges are
asymptotically independent.  We use the following results.  Let $k\ge3$.  The
infinite $k$-regular tree is $T_k$, with root $\varnothing$, and $T_k(t)$ is
the ball of radius $t$ around the root.  For $\beta>0$, let $\nu^t_+$ be the
Ising measure on $T_k(t)$ with coupling $\beta$ on every edge and with all
spins at distance exactly $t$ from the root fixed to $+1$.  The
\emph{plus measure} $\nu_+$ on $\{\pm1\}^{V(T_k)}$ is the limit of $\nu^t_+$
as $t\to\infty$; the limit exists and is monotone decreasing
\cite[Section~2.2]{MontanariMosselSly12}.  For a finite graph $X$ and a vertex
$i$, $B_i(t)$ is the set of vertices at distance at most $t$ from $i$, also
viewed as an induced subgraph.

\begin{theorem}[Montanari--Mossel--Sly
{\cite[Definitions~2.1--2.3, Theorems~2.4(II) and~2.5, Lemma~4.1]{MontanariMosselSly12}}]
\label{thm:cubic-mms}
Let $(X_n)$ be a sequence of $k$-regular graphs whose numbers of vertices
$\abs{V(X_n)}$ tend to infinity, and assume:
\textup{(1)} $(X_n)$ converges locally to $T_k$, that is, for every $t$ the
proportion of vertices $i$ with $B_i(t)$ isomorphic to $T_k(t)$, by an
isomorphism mapping $i$ to the root, tends to $1$;
\textup{(2)} there is $\lambda>0$ with $\abs{\partial S}\ge\lambda\abs S$ for
all $S\subseteq V(X_n)$ with $\abs S\le\abs{V(X_n)}/2$;
\textup{(3)} $(k-1)\tanh\beta>1$.
Let $\mu_n$ be the Ising measure on $X_n$ at zero field with coupling $\beta$
on every edge, and $\mu_{n,+}=\mu_n(\,\cdot\mid\sum_i\sigma_i>0)$.
\begin{enumerate}[label=\textup{(\alph*)}]
\item \textup{(Theorem~2.4(II).)}  $\mu_{n,+}$ converges locally in
probability to $\nu_+$: for every $t$ and $\varepsilon>0$, the proportion of
vertices $i$ for which $B_i(t)$ is not isomorphic to $T_k(t)$, or the law of
$\sigma_{B_i(t)}$ under $\mu_{n,+}$ has total variation distance larger than
$\varepsilon$ from the marginal of $\nu_+$ on $T_k(t)$, tends to $0$.
\item \textup{(Theorem~2.5.)}  For every $\ell$ and every family of functions
$f_{i,n}\colon\{\pm1\}^{B_i(\ell)}\to[-1,1]$,
\[
  \frac1{\abs{V(X_n)}}\sum_{i}\bigl(f_{i,n}(\sigma_{B_i(\ell)})
  -\mu_{n,+}(f_{i,n})\bigr)\longrightarrow0
  \quad\text{in probability under }\mu_{n,+}.
\]
\end{enumerate}
Moreover \textup{(Lemma~4.1)}: for a Markov random field
$\mu(\sigma)\propto\prod_{ij\in E(X)}\psi_{ij}(\sigma_i,\sigma_j)$ on a finite
graph $X$ of maximum degree $k$ with a finite spin alphabet and
$0<\psi_{\min}\le\psi_{ij}\le\psi_{\max}$, the probability that a given spin
value occurs exactly $\ell$ times is at most $C/\sqrt{I(X)}$ for every $\ell$,
where $C$ depends only on $k$ and $\psi_{\max}/\psi_{\min}$, and $I(X)$ is the
largest size of an independent set of $X$.
\end{theorem}

In (a) the marginal of $\nu_+$ on $T_k(t)$ is invariant under the
automorphisms of $T_k(t)$ fixing the root, so the choice of the isomorphism
does not matter.  We use Lemma~4.1 only through the fact that the bound tends
to zero as $I(X)\to\infty$.

\begin{theorem}[Bordenave {\cite[Definition~22 and Corollary~24]{Bordenave20}}]
\label{thm:cubic-bordenave}
Let $X$ be a finite $d$-regular graph with $d\ge3$.  For $n\ge1$ let $X_n$ be
the random $n$-lift of $X$: an $n$-sheeted cover in which, after an orientation
of the edges of $X$ is fixed, the lift of every edge is given by a uniformly
random permutation in $S_n$, independently for different edges.  The spectrum
of the adjacency matrix of $X_n$ contains that of $X$, with multiplicities;
call the remaining eigenvalues \emph{new}.  If $\mu_1$ is a new eigenvalue of
largest absolute value, then for every $\varepsilon>0$,
$\cubxP\bigl(\abs{\mu_1}\ge2\sqrt{d-1}+\varepsilon\bigr)\to0$ as $n\to\infty$.
\end{theorem}

\begin{lemma}[Cubic expanders of large girth]\label{lem:cubic-expanders}
There are $c>0$ and connected simple bipartite cubic graphs $B_\ell$
$(\ell=1,2,\dots)$ such that $N_\ell=\abs{V(B_\ell)}\to\infty$,
$\cubxgirth(B_\ell)\to\infty$, and $\abs{\partial S}\ge c\abs S$ for all
$S\subseteq V(B_\ell)$ with $\abs S\le N_\ell/2$.
\end{lemma}

\begin{proof}
Let $Y_n$ be the random $n$-lift of $K_{3,3}$ (Theorem~\ref{thm:cubic-bordenave}
with $d=3$).  By Lemma~\ref{lem:cubic-inherit}, $Y_n$ is simple, bipartite and
cubic, with $6n$ vertices.

\emph{Expansion.}  The adjacency eigenvalues of $K_{3,3}$ are $3,0,0,0,0,-3$.
Fix $\varepsilon>0$ with $\lambda_0:=2\sqrt2+\varepsilon<3$.  By
Theorem~\ref{thm:cubic-bordenave}, with probability tending to one all new
eigenvalues of $Y_n$ have absolute value less than $\lambda_0$; then the
eigenvalue $3$ of $Y_n$ is simple and every other eigenvalue is at most
$\lambda_0$.  On this event let $S\subseteq V(Y_n)$, $N=6n$, and
$f=\ones_S-(\abs S/N)\ones$.  Then $f\perp\ones$, the eigenvector of the
eigenvalue $3$, and with $A$ the adjacency matrix,
\[
  \abs{\partial S}=\sum_{xy\in E(Y_n)}(f_x-f_y)^2=\langle f,(3I-A)f\rangle
  \ge(3-\lambda_0)\lVert f\rVert^2=(3-\lambda_0)\abs S\Bigl(1-\frac{\abs S}N\Bigr).
\]
Thus $\abs{\partial S}\ge c\abs S$ for $\abs S\le N/2$, with
$c=(3-\lambda_0)/2$, and $Y_n$ is connected (take $S$ a component).

\emph{Short cycles.}  Fix $L_0\ge4$ and let $D$ be the number of cycles of
length at most $L_0$ in $Y_n$.  We show $\liminf_n\cubxP(D=0)>0$.  A closed
walk $W=(w_0,f_1,w_1,\dots,f_j,w_j=w_0)$ in $K_{3,3}$ is
\emph{non-backtracking} if cyclically consecutive edges are distinct.  For such
a walk let $a_v$ be the number of indices $0\le r<j$ with $w_r=v$, and $b_f$
the number of indices with $f_r=f$; thus $\sum_va_v=\sum_fb_f=j$.  A cycle of
length $j$ in $Y_n$ with a chosen starting vertex and direction projects to a
non-backtracking closed walk of length $j$ (see the proof of
Lemma~\ref{lem:cubic-inherit}).  Conversely, given $W$, a choice of distinct
vertices of $Y_n$ over $w_0,\dots,w_{j-1}$ (that is, of distinct sheets over
each $v$) yields a cycle of $Y_n$ exactly if each edge $f$ of $K_{3,3}$ lifts
in the $b_f$ prescribed ways.  These prescriptions have distinct sources and
distinct targets, since the vertices are distinct and two traversals of $f$
at consecutive positions are excluded by the non-backtracking condition, so
their probability is
$1/(n)_{b_f}$, where $(n)_b=n(n-1)\cdots(n-b+1)$.  Since a cycle of length
$j$ has $2j$ starting points and directions,
\[
  \cubxE D=\sum_{j=4}^{L_0}\frac1{2j}\sum_{W}
  \frac{\prod_v(n)_{a_v}}{\prod_f(n)_{b_f}}
  \longrightarrow\Lambda:=\sum_{j=4}^{L_0}\frac{w_j}{2j},
\]
where the inner sum runs over the $w_j<\infty$ non-backtracking closed walks of
length $j$, and each ratio tends to $1$ because numerator and denominator are
products of $j$ factors $n-O(1)$.  (Cycles of length below $4$ do not occur
since $Y_n$ is simple and bipartite.)

For a fixed $q\ge1$, the factorial moment $\cubxE[(D)_q]$ is the expected
number of ordered $q$-tuples of distinct cycles of length at most $L_0$.
Split it into tuples of pairwise vertex-disjoint cycles and the rest.  For the
first part, apply the same computation to $q$ walks $W^1,\dots,W^q$ of lengths
$j_1,\dots,j_q$ at once, with $a_v=\sum_ia^i_v$ and $b_f=\sum_ib^i_f$: a choice
of sheets that are distinct within every fibre, over all $\sum_ij_i$ positions
together, gives $q$ vertex-disjoint (hence distinct) cycles exactly if the
$b_f$ prescriptions for every $f$ hold, and these again have distinct sources
and targets.  Hence the first part equals
\[
  \sum_{W^1,\dots,W^q}\ \prod_{i=1}^q\frac1{2j_i}\cdot
  \frac{\prod_v(n)_{a_v}}{\prod_f(n)_{b_f}}\ \longrightarrow\ \Lambda^q ,
\]
since numerator and denominator are products of $\sum_ij_i$ factors $n-O(1)$.
For the rest, the
union $U$ of the $q$ cycles has a component containing two distinct cycles,
so $\abs{E(U)}\ge\abs{V(U)}+1$, because every component of $U$ contains a
cycle and one of them has cycle rank at least two.  The isomorphism type of
$U$ together with its projection to $K_{3,3}$ ranges over a finite set,
independent of $n$, since $\abs{V(U)}\le qL_0$.  For a fixed type, there are at
most $n^{\abs{V(U)}}$ ways to choose the sheets of the vertices of $U$, and the
probability that all edges of $U$ are present is
$\prod_f1/(n)_{c_f}\le(2/n)^{\abs{E(U)}}$ for $n\ge2qL_0$, where $c_f$ is the
number of edges of $U$ over $f$ (again with distinct sources and targets).
Hence the rest is $O(n^{\abs{V(U)}-\abs{E(U)}})=O(1/n)$, and
$\cubxE[(D)_q]\to\Lambda^q$ for every $q$.

For an integer $D\ge0$ and every $r\ge0$,
$\sum_{q=0}^{2r+1}(-1)^q\binom Dq\le\mathbf 1_{D=0}$: for $D=0$ both sides
equal $1$, and for $D\ge1$ the left-hand side equals
$(-1)^{2r+1}\binom{D-1}{2r+1}\le0$.  Taking expectations,
\[
  \liminf_{n\to\infty}\cubxP(D=0)\ge\sum_{q=0}^{2r+1}(-1)^q\frac{\Lambda^q}{q!}
  \qquad\text{for every }r,
\]
and letting $r\to\infty$ gives $\liminf_n\cubxP(D=0)\ge e^{-\Lambda}>0$.

\emph{Conclusion.}  For every $L_0$ and all large $n$, the probability that
$Y_n$ has no cycle of length at most $L_0$ and all its new eigenvalues are
smaller than $\lambda_0$ in absolute value is positive.  Choosing for
$\ell=1,2,\dots$ such a lift $B_\ell$ with $L_0=\ell+3$ and $n\ge\ell$ gives the
lemma.
\end{proof}

In the rest of this appendix we fix $J>0$ with $2\tanh J>1$ and write
$s=\tanh J$.  Define
\[
  b=\frac{\sqrt{2s-1}}{s}\in(0,1],\qquad m=\tanh\bigl(3\artanh(sb)\bigr)\in(0,1),
\]
where $sb=\sqrt{2s-1}\in(0,1)$, and $b\le1$ is equivalent to $(s-1)^2\ge0$.

\begin{lemma}[The plus measure on the cubic tree]\label{lem:cubic-tree}
Let $\nu_+$ be the plus measure on $T_3$ with coupling $J$, and let $y$ be a
neighbour of the root $\varnothing$.  Then $\nu_+(\sigma_\varnothing)=
\nu_+(\sigma_y)=m$, and the law of $(\sigma_\varnothing,\sigma_y)$ under
$\nu_+$ is
\[
  \varpi(x,x')=\frac{e^{Jxx'}(1+bx)(1+bx')}{Z_\varpi},\qquad x,x'\in\{\pm1\},
\]
with $Z_\varpi$ the normalizing constant.
\end{lemma}

\begin{proof}
For $r\ge0$ let $T'(r)$ be the rooted binary tree of depth $r$ (every vertex at
depth less than $r$ has two children), with the spins at depth $r$ fixed to
$+1$, and let $b_r$ be the magnetization of its root; $b_0=1$.  Summing out a
child subtree of a vertex with spin $\sigma$, whose root has the law
$\propto1+b_{r-1}\tau$ when its parent edge is removed, gives
$\sum_\tau\cosh J(1+s\sigma\tau)(1+b_{r-1}\tau)=2\cosh J(1+sb_{r-1}\sigma)$.
Hence the root of $T'(r)$ has the law $\propto(1+sb_{r-1}\sigma)^2$ and
\[
  b_r=\varphi(b_{r-1}),\qquad \varphi(\beta)=\frac{2s\beta}{1+s^2\beta^2}.
\]
On $[0,1]$, $\varphi$ is increasing (its derivative has the sign of
$1-s^2\beta^2>0$) and $\varphi(1)=2s/(1+s^2)\le1$.  The positive fixed point of
$\varphi$ solves $1+s^2\beta^2=2s$, that is, $\beta=b$, and $b\le1$.  By
induction $b\le b_r\le b_{r-1}$, so $b_r$ decreases to a fixed point in
$[b,1]$, which is $b$.  Note $(1+sb\sigma)^2=(1+s^2b^2)(1+\varphi(b)\sigma)
=(1+s^2b^2)(1+b\sigma)$.

In $T_3(t)$ with plus boundary at distance $t$, removing the edge
$\varnothing y$ leaves the root with two subtrees $T'(t-1)$ and $y$ with two
subtrees $T'(t-2)$.  Hence under $\nu^t_+$ the law of
$(\sigma_\varnothing,\sigma_y)$ is proportional to
$e^{J\sigma_\varnothing\sigma_y}(1+sb_{t-1}\sigma_\varnothing)^2
(1+sb_{t-2}\sigma_y)^2$, which converges to
$e^{J\sigma_\varnothing\sigma_y}(1+sb\sigma_\varnothing)^2(1+sb\sigma_y)^2
\propto\varpi$.  Similarly the root has the law
$\propto(1+sb_{t-1}\sigma)^3\to(1+sb\sigma)^3$, with mean
$\tanh(3\artanh(sb))=m$.  Summing out $\sigma_\varnothing$ in $\varpi$, with
$\sum_xe^{Jxx'}(1+bx)=2\cosh J\,(1+sbx')$, gives $\sigma_y$ the law
$\propto(1+b\sigma_y)(1+sb\sigma_y)$, which is proportional to
$(1+sb\sigma_y)^3=(1+s^2b^2)(1+b\sigma_y)(1+sb\sigma_y)$; so
$\nu_+(\sigma_y)=m$ as well.  Since $\nu_+$ is the limit of $\nu^t_+$, these
are the marginals of $\nu_+$.
\end{proof}

Let $(B_\ell)$ and $c$ be as in Lemma~\ref{lem:cubic-expanders}; we write
$B_N$ for $B_\ell$ and $N=N_\ell$, and all limits $N\to\infty$ are along this
sequence.  Since $\cubxgirth(B_N)\to\infty$, every ball of a fixed radius in
$B_N$ is a tree for large $N$, so $(B_N)$ converges locally to $T_3$.  Each
colour class of the bipartite cubic graph $B_N$ has $N/2$ vertices (count the
edges from each side) and is an independent set.  Let $\mu_N$ be the Ising
measure on $B_N$ at zero field with coupling $J$, $U=\sum_x\sigma_x$, and
$\mu_{N,+}=\mu_N(\,\cdot\mid U>0)$.

\begin{lemma}[Terminals]\label{lem:cubic-terminals}
Fix an integer $d\ge1$.  For all large $N$ there are edges $x_1y_1,\dots,
x_dy_d$ of $B_N$, with $x_i$ in one colour class and $y_i$ in the other, whose
pairwise distances tend to infinity as $N\to\infty$, such that the following
holds.  Let $B^-_N$ be $B_N$ with these $d$ edges removed, $\mu^-_N$ its Ising
measure at zero field with coupling $J$, and
$\Theta=(\sigma_{x_1},\sigma_{y_1},\dots,\sigma_{x_d},\sigma_{y_d})$.  Then
$\mu^-_N(U>0)=\mu^-_N(U<0)$, $\mu^-_N(U=0)\to0$, and under
$\mu^-_N(\,\cdot\mid U>0)$
\[
  U/N\to m\ \text{ in probability},\qquad
  \Theta\ \text{converges in law to } \Pi_b ,
\]
where $\Pi_c$ denotes the law of $2d$ independent spins with mean $c$ each.
\end{lemma}

\begin{proof}
\emph{The undeleted graph.}  Apply Theorem~\ref{thm:cubic-mms} with $k=3$,
$\beta=J$ (so $(k-1)\tanh\beta=2s>1$) and $\lambda=c$.  By (a) with $t=0$ and
Lemma~\ref{lem:cubic-tree}, for every $\varepsilon>0$ the proportion of
vertices $i$ with $\abs{\mu_{N,+}(\sigma_i)-m}>\varepsilon$ tends to $0$; since
also $\abs{\mu_{N,+}(\sigma_i)-m}\le2$, the average
$N^{-1}\sum_i\mu_{N,+}(\sigma_i)$ tends to $m$.  By (b) with $\ell=0$ and
$f_{i,N}(\sigma)=\sigma_i$, $U/N-N^{-1}\sum_i\mu_{N,+}(\sigma_i)\to0$ in
probability under $\mu_{N,+}$.  Hence $U/N\to m$ in probability under
$\mu_{N,+}$.  By Lemma~4.1 with $\psi_{ij}(x,x')=e^{Jxx'}$ and $I(B_N)\ge N/2$,
$\mu_N(U=0)\to0$, and by the spin-flip symmetry $\mu_N(U>0)=\mu_N(U<0)$.

\emph{Choice of the edges.}  Choose $\varepsilon_N\to0$ so slowly that the
proportion $\beta_N$ of vertices $i$ with
$\abs{\mu_{N,+}(\sigma_i)-m}>\varepsilon_N$ tends to $0$ (a diagonal choice).
At most $3\beta_NN$ of the $3N/2$ edges have such a bad endpoint.  Measure the
distance of two edges by the smallest distance between their endpoints.  An
edge has at most $6\cdot2^{D}$ edges at distance less than $D$ from it, since
at most $2(2^D-1)$ vertices lie at distance at most $D-1$ from its endpoints.  Choose $D_N\to\infty$
with $d\cdot6\cdot2^{D_N}+3\beta_NN<3N/2$ for large $N$.  Then $d$ edges with
both endpoints good and pairwise distances at least $D_N$ can be chosen one
after the other.  Label the endpoints so that all $x_i$ lie in one colour class.

\emph{Joint law before deletion.}  Fix $R\ge1$.  For large $N$ the balls
$B_{x_i}(R+1)$ are trees and pairwise at distance at least $2$.  Let
$V_{\rm in}=\bigcup_iB_{x_i}(R)$, so $\abs{V_{\rm in}}\le d(1+3\cdot2^R)$, and
let $A$ be the event that $\sum_{j\notin V_{\rm in}}\sigma_j>\abs{V_{\rm in}}$.
Since $A\supseteq\{U>2\abs{V_{\rm in}}\}$, $\mu_{N,+}(A^c)\to0$.  On $A$ the
condition $U>0$ holds for every choice of the spins in $V_{\rm in}$, so given
the spins $\xi$ outside $V_{\rm in}$ with $\xi\in A$, the spins in $V_{\rm in}$
under $\mu_{N,+}$ have the law $\mu^\xi$ of the Ising model on $V_{\rm in}$
with boundary condition $\xi$, which is a product over the balls.  Let
$\nu^{(R)}$ be the Ising measure on a ball $B_{x_i}(R)$ with all boundary spins
(those at distance $R+1$) equal to $+1$; it is $\nu^{R+1}_+$ restricted to
$T_3(R)$.

For a ferromagnetic Ising model on a finite graph with boundary conditions
$\xi\le\xi'$ there is a coupling $(X,Y)$ with $X\sim\mu^\xi$,
$Y\sim\mu^{\xi'}$ and $X\le Y$ coordinatewise.  Indeed, the heat-bath dynamics
that updates a uniformly chosen site using a uniform random variable $u$
(setting $\sigma_v=+1$ if $u$ is less than the conditional probability of
$+1$) is monotone, because this conditional probability is nondecreasing in
the neighbouring spins and in the boundary; running two copies from the
all-minus configuration with the same random choices keeps them ordered, each
copy converges in law to its stationary measure, and a subsequential limit of
the joint laws is the required coupling.  For such a coupling and a spin $v$,
$\cubxP(X_v\ne Y_v)=\cubxE(Y_v-X_v)/2$.  Applying this to each ball with
$\xi'\equiv+1$, the law of $\Theta$ under $\mu^\xi$ is within total variation
$\sum_v(\nu^{(R)}(\sigma_v)-\mu^\xi(\sigma_v))/2$ of
$Q_R=\bigotimes_i(\text{law of }(\sigma_{x_i},\sigma_{y_i})\text{ under }
\nu^{(R)})$, the sum over the $2d$ terminal vertices $v$.  Averaging over $\xi$
under $\mu_{N,+}(\cdot\mid A)$, and using $\abs{\mu_{N,+}(\sigma_v\mid A)-
\mu_{N,+}(\sigma_v)}\le2\mu_{N,+}(A^c)$ and $\mu_{N,+}(\sigma_v)\ge
m-\varepsilon_N$, the total variation distance between the law of $\Theta$
under $\mu_{N,+}$ and $Q_R$ is at most
\[
  \mu_{N,+}(A^c)+\sum_v\frac{\nu^{(R)}(\sigma_v)-m+\varepsilon_N
  +2\mu_{N,+}(A^c)}2 .
\]
As $N\to\infty$ this tends to $\sum_v(\nu^{(R)}(\sigma_v)-m)/2$.  As
$R\to\infty$, $\nu^{(R)}$ converges to $\nu_+$ on every fixed finite set, so
$\nu^{(R)}(\sigma_v)\to m$ and $Q_R\to\varpi^{\otimes d}$ by
Lemma~\ref{lem:cubic-tree}.  Since the left-hand side does not depend on $R$,
the law of $\Theta$ under $\mu_{N,+}$ converges to $\varpi^{\otimes d}$.

\emph{Deleting the edges.}  The measure $\mu^-_N$ has density
$\varphi/\mu_N(\varphi)$ with respect to $\mu_N$, where
$\varphi=\prod_ie^{-J\sigma_{x_i}\sigma_{y_i}}\in[e^{-dJ},e^{dJ}]$ is a
function of $\Theta$.  Hence $\mu^-_N(U=0)\le e^{2dJ}\mu_N(U=0)\to0$, and
$\mu^-_N(U>0)=\mu^-_N(U<0)$ by the spin-flip symmetry of $B^-_N$.  For events
$E\subseteq\{U>0\}$, $\mu^-_N(E\mid U>0)\le e^{4dJ}\mu_{N,+}(E)$, so $U/N\to m$
in probability under $\mu^-_N(\cdot\mid U>0)$.  Finally
$\mu^-_N(\Theta=\theta\mid U>0)=\mu_{N,+}(\Theta=\theta)\varphi(\theta)/
\mu_{N,+}(\varphi)$, which converges to
$\varpi^{\otimes d}(\theta)\varphi(\theta)$ normalized.  Since
$\varpi(x,x')e^{-Jxx'}\propto(1+bx)(1+bx')$, the limit is $\Pi_b$.
\end{proof}

\begin{lemma}[A gadget is one spin]\label{lem:cubic-gadget}
In the situation of Lemma~\textup{\ref{lem:cubic-terminals}}, for every
function $f\colon\{\pm1\}^{2d}\to\C$,
\[
  \cubxE_{\mu^-_N}\bigl[e^{hU/(mN)}f(\Theta)\bigr]\longrightarrow
  \frac12\sum_{\tau=\pm1}e^{h\tau}\,\cubxE_{\Pi_{\tau b}}[f]
\]
uniformly for $h$ in compact subsets of $\C$.
\end{lemma}

\begin{proof}
Let $\abs h\le R$ and write $\cubxE_\pm$ for the expectations under
$\mu^-_N(\cdot\mid\pm U>0)$.  Since $\abs U\le N$ and $m\le1$, the exponents
$hU/(mN)$ and $h$ have modulus at most $R/m$, and
$\abs{e^a-e^{a'}}\le e^{R/m}\abs{a-a'}$ for such exponents.  Hence
\[
  \bigl\lvert\cubxE_+[e^{hU/(mN)}f(\Theta)]-e^h\cubxE_+[f(\Theta)]\bigr\rvert
  \le\max\abs f\,e^{R/m}\frac Rm\,\cubxE_+\Bigl\lvert\frac UN-m\Bigr\rvert ,
\]
which tends to $0$ because $\abs{U/N-m}\le2$ and $U/N\to m$ in probability.
Moreover $\cubxE_+[f(\Theta)]\to\cubxE_{\Pi_b}[f]$.  By the spin-flip symmetry,
$\cubxE_-[g(U,\Theta)]=\cubxE_+[g(-U,-\Theta)]$, so the same holds under
$\cubxE_-$ with $e^{-h}$ and $\Pi_{-b}$.  The configurations with $U=0$
contribute at most $\mu^-_N(U=0)\,e^{R/m}\max\abs f\to0$, and
$\mu^-_N(U>0)=\mu^-_N(U<0)\to\frac12$.
\end{proof}

\subsection{Gluing gadgets}

Fix an integer $r\ge1$ and let $X$ be a connected graph with at least one edge
and with couplings $K\in(0,\infty)$ on all edges, where
\[
  \tanh\frac K{2r}=sb^2 .
\]
Note $sb^2=(2s-1)/s\in(0,1)$.  For each value $d$ of $r\deg_X(v)$, $v\in V(X)$,
fix the edges of Lemma~\ref{lem:cubic-terminals}; this is a finite number of
choices for each $N$.  Fix an orientation of every edge of $X$, and at every
vertex $v$ a bijection between the $r\deg_X(v)$ removed edges of a copy of
$B^-_N$ and the pairs $(e,i)$ with $e$ an edge at $v$ and $1\le i\le r$.

\begin{definition}[Glued graph]\label{def:cubic-glued}
The graph $X^\sharp_N$ consists of a copy $P_v$ of $B^-_N$, with
$d=r\deg_X(v)$ removed edges, for every $v\in V(X)$, and of the following
\emph{connecting edges}: for every edge $e$ of $X$ from $u$ to $v$ and every
$1\le i\le r$, if $x y$ is the removed edge of $P_u$ labelled $(e,i)$ and
$x'y'$ the removed edge of $P_v$ labelled $(e,i)$ (with $x,x'$ in the first
colour class), the two edges $xy'$ and $x'y$.  All edges carry the coupling
$J$.  For a cover $\cov\colon Y\to X$ (with the orientations and labels pulled
back through the local bijections) the graph $Y^\sharp_N$ is defined in the
same way, with $P_{\tilde v}$ a copy of the gadget of $\cov(\tilde v)$.
\end{definition}

\begin{lemma}\label{lem:cubic-glue}
\begin{enumerate}[label=\textup{(\alph*)}]
\item $X^\sharp_N$ is simple, bipartite and cubic, and
$\cubxgirth(X^\sharp_N)\to\infty$ as $N\to\infty$.
\item If $\cov\colon Y\to X$ is an $M$-sheeted cover, the map that is the
identity from $P_{\tilde v}$ to $P_{\cov(\tilde v)}$ and maps the connecting
edges of $(\tilde e,i)$ to those of $(\cov(\tilde e),i)$ is an $M$-sheeted
cover $Y^\sharp_N\to X^\sharp_N$.
\item Put $b_N=mN$.  There are constants $C_N(X)>0$ such that
$C_N(X)^{-1}\ZZ_{X^\sharp_N}((h/b_N)\ones)\to\ZZ_X(h\ones)$ uniformly for $h$
in compact subsets of $\C$, and the same holds for $Y$ in place of $X$ with
constants $C_N(Y)>0$ and the same $b_N$.
\end{enumerate}
\end{lemma}

\begin{proof}
(a) Colour all gadgets by the colour classes of $B_N$.  A connecting edge
joins a vertex of the first class to one of the second, so $X^\sharp_N$ is
bipartite.  Every endpoint of a removed edge lost one edge and receives exactly
one connecting edge, so the graph is cubic.  Connecting edges join different
gadgets, since $X$ has no loops, and each endpoint carries only one of them;
inside a gadget the graph is simple.  Hence $X^\sharp_N$ is simple.  Inside a
gadget, the distance between two distinct endpoints of removed edges is at
least $\cubxgirth(B_N)-1$ if they belong to the same removed edge, and at least
the distance between the removed edges otherwise; both tend to infinity.  A
cycle either lies inside one gadget, and has length at least
$\cubxgirth(B_N)$, or uses a connecting edge; then it enters some gadget
through the connecting edge at one endpoint and leaves it through the
connecting edge at another endpoint, so it contains a path inside the gadget
between two distinct endpoints.  In both cases the length tends to infinity.

(b) At a vertex of $P_{\tilde v}$ that is not an endpoint of a removed edge,
all edges lie inside the gadget.  At an endpoint labelled $(\tilde e,i)$ the
connecting edge is that of $(\tilde e,i)$ and is mapped to the connecting edge
at the corresponding endpoint labelled $(\cov(\tilde e),i)$, because the
labels and orientations are pulled back.  So the map is a local bijection on
edges, and its fibres have the size of the fibres of $\cov$.

(c) Let $Z^0_v$ be the zero-field partition function of $P_v$, write
$e^{J\sigma\sigma'}=\cosh J(1+s\sigma\sigma')$ for each connecting edge, and
let $\kappa$ be the number of connecting edges.  Then
\[
  \frac{\ZZ_{X^\sharp_N}((h/b_N)\ones)}{(\cosh J)^\kappa\prod_vZ^0_v}
  =\cubxE_{\otimes_v\mu^-_{v}}\Bigl[\prod_ve^{hU_v/(mN)}
  \prod_{xy'}\bigl(1+s\sigma_x\sigma_{y'}\bigr)\Bigr],
\]
where $\mu^-_v$ is the zero-field measure of $P_v$, $U_v$ its total spin, and
the second product runs over the connecting edges.  Expanding the second
product writes it as a finite sum of products $\prod_vf_v(\Theta_v)$ of
functions of the terminal spins $\Theta_v$ of the individual gadgets.  The
gadgets are independent under the product measure, so by
Lemma~\ref{lem:cubic-gadget} the right-hand side converges, uniformly for $h$
in compact sets, to
\[
  2^{-\abs{V(X)}}\sum_{\tau\in\{\pm1\}^{V(X)}}e^{h\sum_v\tau_v}\,
  \cubxE_{\otimes_v\Pi_{\tau_vb}}\Bigl[\prod_{xy'}(1+s\sigma_x\sigma_{y'})\Bigr].
\]
Under $\otimes_v\Pi_{\tau_vb}$ all terminal spins are independent, with mean
$\tau_vb$ in the gadget $P_v$, and every terminal lies on exactly one
connecting edge.  The expectation is therefore
$\prod_{xy'}(1+sb^2\tau_u\tau_v)$, where $u,v$ are the gadgets of $x,y'$.  Each
edge $e=uv$ of $X$ has $2r$ connecting edges, and with
$\kappa_0=\artanh(sb^2)=K/(2r)$,
\[
  (1+sb^2\tau_u\tau_v)^{2r}=(\cosh\kappa_0)^{-2r}e^{2r\kappa_0\tau_u\tau_v}
  =(\cosh\kappa_0)^{-2r}e^{K\tau_u\tau_v}.
\]
So the limit is $2^{-\abs{V(X)}}(\cosh\kappa_0)^{-2r\abs{E(X)}}\ZZ_X(h\ones)$,
and $C_N(X)$ is the product of the normalizing constants.  The same computation
applies to $Y$, whose gadgets are copies of those of $X$ and whose couplings
are pulled back.
\end{proof}

\begin{lemma}[Small edge cuts]\label{lem:cubic-cuts}
Let $k\ge1$ and $2r\ge k$.  There is $N_1$, depending only on $k$, $r$, the
maximum degree of $X$ and the sequence $(B_N)$, such that for $N\ge N_1$ and
every cover $\cov\colon Y\to X$ (including $Y=X$), the graph $Y^\sharp_N$ is
cyclically $k$-edge-connected, and $Y^\sharp_N$ is connected if $Y$ is.  More
precisely, for every connected component $Y_0$ of $Y$, the union $W$ of the
gadgets $P_{\tilde v}$, $\tilde v\in V(Y_0)$, with the connecting edges between
them is connected, and for every $S\subseteq V(W)$ with $\abs{\partial_WS}<k$
one of $W[S]$, $W[V(W)\setminus S]$ has no cycle.
\end{lemma}

\begin{proof}
Let $\Delta$ be the maximum degree of $X$, so every gadget has at most
$r\Delta$ removed edges, and put $s_0=(k+r\Delta)/c$.  Take $N_1$ such that for
$N\ge N_1$: $N>2s_0$, $\cubxgirth(B_N)>s_0$, and any two distinct endpoints of
removed edges in a gadget are at distance more than $s_0$ inside the gadget
(see the proof of Lemma~\ref{lem:cubic-glue}(a)).

Let $F=\partial_WS$ with $\abs F<k$.  For a gadget $P=P_{\tilde v}$, let
$\hat P$ be the copy of $B_N$ obtained by restoring its removed edges.  The
edges of $\partial_{\hat P}(S\cap P)$ are edges of $F$ inside $P$ or restored
edges, so there are fewer than $k+r\Delta$ of them, and the expansion of $B_N$
gives $\min(\abs{S\cap P},\abs{P\setminus S})\le s_0<N/2$.  Call the smaller
of $S\cap P$ and $P\setminus S$ the \emph{minority} $Q_P$ of $P$, and the other
one its majority.  Since $\cubxgirth(B_N)>s_0$, $P[Q_P]$ is a forest, and each
of its components $T$ contains at most one endpoint of a removed edge, because
two such endpoints would be joined by a path of length less than $s_0$ in $P$.

Let $T$ have $l$ vertices and $p\le1$ endpoints of removed edges.  All degrees
in $W$ are three, so exactly $3l-2(l-1)=l+2$ edges leave $T$.  Of these, $p$
are connecting edges, and the other $l+2-p$ go to the majority of $P$ (they
stay in $P$ and leave the component $T$ of $P[Q_P]$), which lies on the other
side of the cut; so these $l+2-p$ edges belong to $F$.  Moving $T$ to the other
side of the cut removes these edges from the cut and adds at most $p$
connecting edges; since $l+2-p>p$, the cut does not grow.  Moving all such
trees, one after another, we obtain $S'$ with $\abs{\partial_WS'}\le\abs F<k$
such that every gadget lies entirely on one side.  If two gadgets joined by
connecting edges were on different sides, the $2r\ge k$ connecting edges of
the corresponding edge of $Y_0$ would be cut.  As $Y_0$ is connected, all
gadgets lie on the same side.

Consequently, in the original cut all majorities lie on the same side, and
the other side is the union of all minorities.  This union induces a graph in
which every component tree $T$ of every $P[Q_P]$ carries at most one
connecting edge; contracting each tree to a point gives a graph of maximum
degree at most one, so the union has no cycle.  This proves the statement on
cuts.  If $W$ were disconnected, a connected component $S$ of $W$ would give a
cut with $\partial_WS=\varnothing$ and $k\ge1$, while both sides, being finite
cubic graphs, contain cycles; this contradicts what we proved.  So $W$ is
connected, and $W$ is a connected component of $Y^\sharp_N$.
\end{proof}

\begin{proof}[Proof of Theorem~\textup{\ref{thm:cubic-main}(ii)}]
The class in \cubxC{J}{g}{k} consists of connected graphs and their covers, so
\cubxWM{} implies \cubxC{J}{g}{k}.  Conversely suppose that $\cov\colon H\to
G$ is an $M$-sheeted cover of a connected graph with $\tz_H>\tz_G$.  Then $G$
has an edge, since a graph with one vertex has only trivial covers.  Choose
$r\ge1$ with $2r\ge k$ and let $K>0$ be given by $\tanh(K/2r)=sb^2$.  By
part~(i), applied with $J_*=K$ and any girth bound, there is an $M$-sheeted
cover $Y\to X$ with $X$ connected, simple and bipartite, all couplings equal to
$K$, $Y$ connected if and only if $H$ is, and $\tz_Y>\tz_X$; for the same
reason as for $G$, $X$ has an edge.  By
Lemma~\ref{lem:cubic-glue}(c) and Lemma~\ref{lem:cubic-transfer} with the
common scale $b_N=mN$, $\tz_{Y^\sharp_N}>\tz_{X^\sharp_N}$ for all large $N$.
By Lemmas~\ref{lem:cubic-glue} and~\ref{lem:cubic-cuts}, for large $N$ the
graph $X^\sharp_N$ is connected, simple, bipartite, cubic, of girth at least
$g$ and cyclically $k$-edge-connected, all its couplings equal $J$, and
$Y^\sharp_N\to X^\sharp_N$ is an $M$-sheeted cover which is cyclically
$k$-edge-connected and is connected if and only if $Y$ is (each component of
$Y$ gives one component of $Y^\sharp_N$).  This contradicts \cubxC{J}{g}{k}.
\end{proof}

\begin{remark}
In Lemma~\ref{lem:cubic-cuts} the cuts are bounded in size, not in proportion
to the smaller side.  The glued graphs are not expanders: the $2r$ connecting
edges between two gadgets form a cut whose size does not grow with $N$.  The
expansion of $B_N$ is used only inside the gadgets, to identify the two phases
and to control small cuts.
\end{remark}

\providecommand{\expxh}{\operatorname{h}}
\providecommand{\expxY}{\mathcal Y}
\providecommand{\expxgirth}{\operatorname{girth}}
\providecommand{\expxW}{\textup{(W)}}
\providecommand{\expxE}{\mathbb E}

\section{Covers with prime degree, full symmetric monodromy and expansion}
\label{app:expander}

If Conjecture~\ref{conj:main} fails, how special must a counterexample be?
In this appendix we show that a single counterexample, with any number of
sheets, produces counterexamples over one fixed base graph for \emph{all}
large numbers of sheets, with a gap $\tz_H-\tz_G$ that does not shrink as the
number of sheets grows, and that these covers can be taken to have the full
symmetric group as monodromy group and a uniform edge expansion.  In
particular a counterexample exists if and only if it exists with a prime
number of sheets, arbitrarily large.  We then turn the comparison of first
zeros for such covers into the comparison of one rational coefficient of
order logarithmic in the number of sheets.

Throughout, \expxW{} denotes the weak inequality of Conjecture~\ref{conj:main}:
$\tz_H\le\tz_G$ for every connected graph $G$, all couplings
$\bJ\in(0,\infty)^E$ and every finite cover $H\to G$.  By
Corollary~\ref{cor:mag-strict}, \expxW{} implies the equality clause, so
Conjecture~\ref{conj:main} holds if and only if \expxW{} holds, and a
counterexample to the conjecture exists if and only if some cover of a
connected graph has $\tz_H>\tz_G$.  For a graph $X$ with at
least two vertices, its \emph{edge expansion} is
\[
  \expxh(X)=\min\Bigl\{\frac{\abs{\partial_XS}}{\abs S}:\
  S\subseteq V(X),\ 0<\abs S\le\abs{V(X)}/2\Bigr\},
\]
where $\partial_XS$ is the set of edges with exactly one endpoint in $S$.  The
monodromy group $\Mon(Y\to B)\le S_N$ of an $N$-sheeted cover of a connected
graph is defined in Section~\ref{sec:setup-covers}; it depends on the choice
of a spanning tree and of the labels only up to conjugation in $S_N$, so the
statement $\Mon(Y\to B)=S_N$ does not depend on these choices.  Girth is as in
Appendix~\ref{app:cubic}.

\subsection{Statements}

\begin{theorem}\label{thm:expander-main}
Fix a coupling $J_*>0$ and an integer $g\ge3$.  If \expxW{} fails, then there
are a connected simple bipartite graph $B$ of girth at least $g$ with $J_e=J_*$
for every edge, a number $\delta>0$ and an integer $N_0$ such that for every
integer $N\ge N_0$ there is a connected $N$-sheeted cover $Y_N\to B$ with
\[
  \tz_{Y_N}>\tz_B+\delta,\qquad \Mon(Y_N\to B)=S_N,\qquad
  \expxh(Y_N)\ge\frac1{14\,\abs{V(B)}} .
\]
\end{theorem}

The order of the quantifiers matters: $J_*$ and $g$ are chosen first; $B$,
$\delta$ and $N_0$ depend on them and on the counterexample; and then the
statement holds for every $N\ge N_0$, with the same $B$ and the same $\delta$.
The covers $Y_N$ are simple, bipartite and of girth at least $g$ by
Lemma~\ref{lem:cubic-inherit}.

For a connected graph $B$ with couplings $J_*$, a number $N\ge2$ and the
constant $\expxh_B=1/(14\abs{V(B)})$, let $\expxY_N(B)$ be the set of
$N$-sheeted covers $Y\to B$ with $\Mon(Y\to B)=S_N$ and $\expxh(Y)\ge\expxh_B$;
these covers are connected, since $S_N$ is transitive.  For a prime $p$ put
\[
  E_p(B)=\max\Bigl(\{0\}\cup\{\tz_Y-\tz_B:\ Y\in\expxY_p(B)\}\Bigr),
\]
a maximum over finitely many covers up to isomorphism.

\begin{corollary}\label{cor:expander-prime}
Fix $J_*>0$ and $g\ge3$.  Then \expxW{} holds if and only if
\[
  \liminf_{p\to\infty,\ p\text{ prime}}E_p(B)=0
\]
for every connected simple bipartite graph $B$ of girth at least $g$ with all
couplings equal to $J_*$.
\end{corollary}

\begin{proof}
If \expxW{} holds, then $E_p(B)=0$ for all $B$ and $p$.  If it fails, the graph
$B$ of Theorem~\ref{thm:expander-main} satisfies $E_p(B)\ge\tz_{Y_p}-\tz_B>
\delta$ for every prime $p\ge N_0$, so the $\liminf$ is at least $\delta>0$.
\end{proof}

The covers in $\expxY_p(B)$ are connected covers of prime degree with
primitive (indeed full symmetric) monodromy and with uniformly expanding total
space.  Corollary~\ref{cor:expander-prime} says that the conjecture is
equivalent to the statement that over each such base, along some sequence of
primes, the largest excess of the first zero among these covers tends to zero.
It is an equivalence between universal statements; for a single base graph
the two conditions are not compared.

The second part of this appendix (Section~\ref{sec:expander-coefficient})
replaces the first zeros by one coefficient of a power series computed from
the graph, of order logarithmic in the number of sheets.

\subsection{Two covers over one base}

\begin{lemma}\label{lem:expander-two-covers}
If \expxW{} fails, then there are an integer $m\ge2$, a connected graph $A$
with couplings in $(0,\infty)$, an $m$-sheeted cover $X_m\to A$ and an
$(m+1)$-sheeted cover $X_{m+1}\to A$, with the pulled-back couplings, such
that
\begin{equation}\label{eq:expander-two}
  \tz_A<\min\bigl(\tz_{X_m},\tz_{X_{m+1}}\bigr).
\end{equation}
\end{lemma}

\begin{proof}
\emph{Two covers with a magnetization deficit.}  Let $\cov\colon H\to G$ be a
cover of a connected graph with $\tz_H>\tz_G$.  By Lemma~\ref{lem:components}
some connected component $D$ of $H$ is a cover of $G$ with $\tz_D\ge\tz_H>\tz_G$;
let $m$ be its number of sheets.  A connected one-sheeted cover is an
isomorphism, so $m\ge2$.  Let $D'=D\sqcup G$, mapped to $G$ by $\cov$ on $D$
and by the identity on $G$; this is an $(m+1)$-sheeted cover, and
$\tz_{D'}=\min(\tz_D,\tz_G)=\tz_G$ by Lemma~\ref{lem:components}.

For $0\le t<\tz_G$ we have $t\ones\in\Kreg_G$, and
$\sum_{a\in V}M_{G,a}(t\ones)=-\frac{d}{dt}\log F_G(t\ones)$.  By
Lemma~\ref{lem:simple-zero}, $\frac{d}{dt}F_G(t\ones)=\sum_v\partial_{y_v}
F_G(t\ones)<0$ at $t=\tz_G$, while $F_G(t\ones)\downarrow0$; hence this sum
tends to $+\infty$ as $t\uparrow\tz_G$.  On the other hand $F_D(t\ones)>0$ for
$0\le t\le\tz_G<\tz_D$, so the fibre averages
$\overline M_{D,a}(t\ones)$ of Section~\ref{sec:equiv-mag} are continuous, hence
bounded, on $[0,\tz_G]$.  So for some $0<t_0<\tz_G$ the sum over $a\in V$ of
$M_{G,a}(t_0\ones)$ exceeds that of $\overline M_{D,a}(t_0\ones)$, and
there is $a\in V$ with
\[
  \overline M_{D,a}(t_0\ones)<M_{G,a}(t_0\ones).
\]
Since $F_{D'}=F_DF_G$, the fibre of $D'$ over $a$ consists of the fibre of $D$
and the vertex $a$ of $G$, and
$\overline M_{D',a}(t_0\ones)=\bigl(m\overline M_{D,a}(t_0\ones)
+M_{G,a}(t_0\ones)\bigr)/(m+1)<M_{G,a}(t_0\ones)$.  Moreover
$\by=t_0\ones\in\Kreg_G$, and $\cov^*\by\in\Kreg_D$, $\cov^*\by\in\Kreg_{D'}$
because $t_0<\tz_G=\tz_{D'}<\tz_D$.

\emph{Bridges.}  We use the construction of Section~\ref{sec:mag-bridge} with
$G$ in the role of the base graph there, the vertex $a$, the point $\by=t_0\ones$,
a bridge coupling $\beta>0$ (denoted $g$ there) and a number $k$ of copies that
is a multiple of $m(m+1)$.  The base graph $G_k$ depends only on $G$, $a$,
$\beta$ and $k$, so the two covers $D$ and $D'$ give two covers
$H^{(m)}_k\to G_k$ and $H^{(m+1)}_k\to G_k$ of the same graph, with $m$ and
$m+1$ sheets (Lemma~\ref{lem:mag-bridge-cover}).  Let
\[
  M_*=M_{G,a}(t_0\ones),\qquad
  \overline M_*=\max\bigl(\overline M_{D,a}(t_0\ones),
  \overline M_{D',a}(t_0\ones)\bigr)<M_* ,
\]
choose $\beta>0$ with $\beta(M_*+\overline M_*)<\pi$, and put
$\alpha=\frac\pi2-\frac\beta2(M_*+\overline M_*)>0$ and
$\delta_0=\frac\beta2(M_*-\overline M_*)\in(0,\pi/2)$.  Let $\hat\by$ be the
direction on $G_k$ equal to $t_0$ on the copies of $G$ and to $\alpha$ at the
new vertex; all its coordinates are positive.

By Proposition~\ref{prop:mag-bridge-limit}, uniformly for $s\in[0,1]$ as $k\to
\infty$ through multiples of $m(m+1)$, $F_{G_k}(s\hat\by)/F_G(st_0\ones)^k$
tends to $2\cos(s\alpha+\beta M(s))$, and for $X=D,D'$ with $q=m,m+1$,
$F_{H^{(q)}_k}(s\cov^*\hat\by)/F_X(st_0\ones)^k$ tends to
$[2\cos(s\alpha+\beta\overline M_X(s))]^q$; here $M(s)=M_{G,a}(st_0\ones)$ and
$\overline M_X(s)=\overline M_{X,a}(st_0\ones)$, and the denominators are
positive.  At $s=1$ the first limit is $2\cos(\pi/2+\delta_0)=-2\sin\delta_0<0$.
By Lemma~\ref{lem:mag-signs}(ii), $\overline M_X$ is nonnegative and
nondecreasing, so for $s\in[0,1]$ the angle $s\alpha+\beta\overline M_X(s)$
lies in $[0,\alpha+\beta\overline M_*]=[0,\pi/2-\delta_0]$ and the second
limit is at least $(2\sin\delta_0)^q>0$.  Hence, for a suitable multiple $k$
of $m(m+1)$, $F_{G_k}(\hat\by)<0$ and $F_{H^{(q)}_k}(s\cov^*\hat\by)>0$ for all
$s\in[0,1]$ and both $q$.  Consequently
\[
  \tz_{G_k}(\hat\by)<1<\tz_{H^{(q)}_k}(\cov^*\hat\by)\qquad(q=m,m+1).
\]

\emph{Common field.}  The proof of Theorem~\ref{thm:equiv-directions} transports
a strict reversal for a direction to the common field by three operations
performed on the base graph and copied on the cover: approximating the
direction by a positive rational one (Step~3, which uses
Lemma~\ref{lem:continuity}), multiplying it by a common denominator (Step~2),
and attaching pendant edges of a large coupling to realize the resulting
integer direction (Step~1).  Each operation depends only on the base graph and
on a parameter that must be close enough to its limit, and each preserves a
strict reversal for all parameters close enough to the limit.  Performing these
operations with the same parameters for the two covers $H^{(m)}_k\to G_k$ and
$H^{(m+1)}_k\to G_k$, which have the same base, we obtain a connected graph
$A$ (obtained from $G_k$ by attaching pendant edges) with positive couplings,
and covers $X_m\to A$ and $X_{m+1}\to A$ with $m$ and $m+1$ sheets and
$\tz_A<\tz_{X_q}$ for $q=m,m+1$.
\end{proof}

In the proof the cover $D'$ is disconnected; this is allowed in
Section~\ref{sec:mag-bridge} and in Theorem~\ref{thm:equiv-directions}.

\subsection{A zero-free region for weakly linked blocks}

\begin{lemma}\label{lem:expander-cluster}
Let $\mathfrak B$ be a finite set of \emph{blocks}.  Each block $\beta$ has a
finite state space $\Omega_\beta$ and a complex measure $\mu_\beta$ on it with
$\mu_\beta(\Omega_\beta)=1$ and total variation
$\sum_{\omega}\abs{\mu_\beta(\omega)}\le\kappa$, where $\kappa\ge1$.  Let
$\mathfrak L$ be a finite set of \emph{links}; each link $\ell$ has two
endpoint blocks $\beta_\ell,\beta'_\ell$, possibly equal, and a function
$v_\ell$ of the states of its endpoint blocks with $\abs{v_\ell}\le\eta$.  In
the multigraph $\Gamma$ on $\mathfrak B$ whose edges are the links (a link
with equal endpoints is a loop and counts twice in the degree), let every
degree be at most $d\ge1$.  If
\[
  6\,d^2\kappa^2\eta<1,
\]
then $\mathcal Z=\sum_{\omega}\bigl(\prod_{\beta}\mu_\beta(\omega_\beta)\bigr)
\prod_{\ell\in\mathfrak L}\bigl(1+v_\ell(\omega)\bigr)\ne0$, the sum running over
$\omega\in\prod_\beta\Omega_\beta$.
\end{lemma}

The bound does not depend on the number of blocks or links.

\begin{proof}
Expanding the product, $\mathcal Z=\sum_{F\subseteq\mathfrak L}
\expxE_\mu\prod_{\ell\in F}v_\ell$, where $\expxE_\mu$ is integration against
$\bigotimes_\beta\mu_\beta$; blocks not met by $F$ integrate to
$\mu_\beta(\Omega_\beta)=1$.  Call $P\subseteq\mathfrak L$ \emph{connected} if it
is nonempty and connected as a set of edges of $\Gamma$, and let $V(P)$ be the
set of blocks it meets.  Every $F$ is uniquely a union of connected sets with
pairwise disjoint block sets (its components), and conversely the union of a
family of connected sets with pairwise disjoint block sets has exactly these
sets as its components.  The integral factorizes over components, so with
$w(P)=\expxE_\mu\prod_{\ell\in P}v_\ell$,
\[
  \mathcal Z=\Xi(\mathfrak B),\qquad
  \Xi(S)=\sum_{\{P_1,\dots,P_r\}}\prod_iw(P_i)\quad(S\subseteq\mathfrak B),
\]
the sum over families ($r\ge0$) of connected sets with pairwise disjoint block
sets contained in $S$.  Here $\abs{w(P)}\le\kappa^{\abs{V(P)}}\eta^{\abs P}\le
(\kappa^2\eta)^{\abs P}$, because $\abs{V(P)}\le\abs P+1\le2\abs P$ and
$\kappa\ge1$.

The number of connected sets $P$ with $\abs P=l$ and $x\in V(P)$ is at most
$d^{2l}$.  Indeed, doubling every link of $P$ gives a connected multigraph with
even degrees, which has a closed walk from $x$ using each of the $2l$ doubled
links once.  The walk is determined by the sequence of link ends chosen at the
successive blocks, at most $d$ choices at each of the $2l$ steps, and $P$ is
the set of links it uses.

Separating the families according to the member containing a fixed
$x\in S$, if any,
\[
  \Xi(S)=\Xi(S\setminus\{x\})+\sum_{P:\ x\in V(P)\subseteq S}
  w(P)\,\Xi(S\setminus V(P)).
\]
We show by induction on $\abs S$ that $\Xi(S)\ne0$ and
$\abs{\Xi(S)/\Xi(S\setminus\{x\})-1}\le\frac12$ for every $x\in S$; for
$S=\varnothing$, $\Xi=1$.  Let $x\in S$ and assume the claim for all proper
subsets of $S$.  For $P$ as in the sum, write
$V(P)\setminus\{x\}=\{y_1,\dots,y_j\}$, $j\le\abs P$, and telescope
$\Xi(S\setminus V(P))/\Xi(S\setminus\{x\})$ as a product of $j$ ratios
$\Xi(S'\setminus\{y\})/\Xi(S')$ with $S'\subsetneq S$; each of them has modulus
at most $2$, since $\abs{\Xi(S')/\Xi(S'\setminus\{y\})}\ge\frac12$.  Hence,
with $\theta=2d^2\kappa^2\eta<\frac13$,
\[
  \Bigl\lvert\frac{\Xi(S)}{\Xi(S\setminus\{x\})}-1\Bigr\rvert
  \le\sum_{l\ge1}d^{2l}(\kappa^2\eta)^l2^l=\frac\theta{1-\theta}<\frac12 ,
\]
so in particular $\Xi(S)\ne0$.
\end{proof}

\subsection{Permutations with expansion}

\begin{lemma}\label{lem:expander-perm}
For every $N\ge2$ there are $\rho_1,\dots,\rho_{12}\in S_N$ such that for every
$I\subseteq\{1,\dots,N\}$ with $1\le\abs I\le N/2$,
\[
  \sum_{j=1}^{12}\abs{\{i\in I:\ \rho_j(i)\notin I\}}>\abs I .
\]
\end{lemma}

\begin{proof}
Let $\rho_1,\dots,\rho_{12}$ be independent and uniform in $S_N$.  Suppose that
some $I$ with $\abs I=k$, $1\le k\le N/2$, violates the inequality.  Among the
$12k$ pairs $(i,j)\in I\times\{1,\dots,12\}$ at most $k$ have
$\rho_j(i)\notin I$; choose a set $\mathcal X$ of exactly $k$ pairs containing
all of them.  For each $j$, the $l_j$ pairs $(i,j)\notin\mathcal X$ prescribe
that $\rho_j$ maps $l_j$ given points into $I$, which has probability
$(k)_{l_j}/(N)_{l_j}\le(k/N)^{l_j}$, where $(n)_l=n(n-1)\cdots(n-l+1)$.  Since
$\sum_jl_j=11k$ and the $\rho_j$ are independent, the union bound over $I$ and
$\mathcal X$ gives a failure probability at most
\[
  \sum_{k=1}^{\lfloor N/2\rfloor}\binom Nk\binom{12k}k\Bigl(\frac kN\Bigr)^{11k}
  \le\sum_{k\ge1}\Bigl(\frac{eN}k\Bigr)^k(12e)^k\Bigl(\frac kN\Bigr)^{11k}
  \le\sum_{k\ge1}\Bigl(\frac{12e^2}{2^{10}}\Bigr)^k<1,
\]
using $\binom nk\le(en/k)^k$ and $k/N\le\frac12$; numerically
$12e^2/2^{10}<0.087$.  Hence some choice has the property.
\end{proof}

\subsection{Proof of Theorem~\ref{thm:expander-main}}

\emph{Step 1: the data.}  Let $m$, $A$, $X_m$, $X_{m+1}$ be as in
Lemma~\ref{lem:expander-two-covers}.  The first zero of $t\mapsto F_A(t\ones)$
is simple by Lemma~\ref{lem:simple-zero}, since $A$ is connected with positive
couplings, so $F_A(t\ones)$ changes sign at $\tz_A$.  Fix $u,T$ with
\[
  \tz_A<u<T<\min(\tz_{X_m},\tz_{X_{m+1}}),\qquad F_A(u\ones)<0 .
\]
Fix two distinct vertices $p_1,p_2$ of $A$ (the graph $A$ has at least two
vertices).  Put $N_0=m(m-1)\ge2$.  Every $N\ge N_0$ can be written as
$N=n_1m+n_2(m+1)$ with integers $n_1,n_2\ge0$: if $N=qm+r$ with $0\le r<m$,
then $q\ge m-1\ge r$, and $N=(q-r)m+r(m+1)$.  For such $N$ let $W_N$ be the
disjoint union of $n_1$ copies of $X_m$ and $n_2$ copies of $X_{m+1}$; it is an
$N$-sheeted cover of $A$.

\emph{Step 2: one coupling.}  Let $s_*=\tanh J_*$.  For even $L\ge2$ apply the
construction of Lemma~\ref{lem:cubic-paths} with the coupling $J_*$ and
$n_L=(D_L(A)+L)^2$ to $A$, $X_m$ and $X_{m+1}$, and let $c_L=s_*n_L$ be the
common scale.  Since $D_L(X_q)=q\,D_L(A)$, Lemma~\ref{lem:cubic-paths}(c)
applies to all three graphs, and dividing by the values at $h=0$,
\[
  \frac{\ZZ_{X^{[L,n_L]}}((h/c_L)\ones)}{\ZZ_{X^{[L,n_L]}}(0)}\longrightarrow
  \frac{\ZZ_X(h\ones)}{\ZZ_X(0)}\qquad(X=A,X_m,X_{m+1})
\]
uniformly for $h$ in compact sets.  As $F_{X_q}(t\ones)>0$ on $[0,T]$, there
are $L_1$ and $\kappa\ge1$ such that for all even $L\ge L_1$ and $q=m,m+1$,
\begin{equation}\label{eq:expander-kappa}
  F_{X_q^{[L,n_L]}}\bigl((t/c_L)\ones\bigr)>0\quad\text{and}\quad
  \frac{\ZZ_{X_q^{[L,n_L]}}(0)}{F_{X_q^{[L,n_L]}}((t/c_L)\ones)}\le\kappa
  \qquad(0\le t\le T).
\end{equation}
Only three fixed graphs are approximated here, so $\kappa$ does not depend on
$N$.  We write $A^L=A^{[L,n_L]}$ and $X_q^L=X_q^{[L,n_L]}$.

\emph{Step 3: the base and the covers.}  Let $B$ be $A^L$ together with $14$
new paths $Q_1,\dots,Q_{14}$ of length $L$ from $p_1$ to $p_2$, with new inner
vertices and coupling $J_*$ on all edges, and without pendant vertices.  By
the argument of Lemma~\ref{lem:cubic-paths}(a), $B$ is connected, simple and
bipartite, and every cycle contains at least two whole paths of length $L$, so
$\expxgirth(B)\ge2L$.  Let $f_i$ be the edge of $Q_i$ at $p_2$, and let
$\mathcal T$ be a spanning tree of $B-\{f_1,\dots,f_{14}\}$; this graph is
connected (it is $A^L$ with $14$ pendant paths attached at $p_1$), so $\mathcal T$ is a spanning
tree of $B$ containing all edges of the $Q_i$ other than the $f_i$, and
$\mathcal T\cap A^L$ is a spanning tree of $A^L$.

Let $N\ge N_0$.  The cover $W_N^{[L,n_L]}\to A^L$ (Lemma~\ref{lem:cubic-paths}(b))
labels the fibre over every vertex of $A^L$ by $\{1,\dots,N\}$, through the
lift of $\mathcal T\cap A^L$ (Section~\ref{sec:setup-covers}).  For
$\boldsymbol\tau=(\tau_1,\dots,\tau_{14})\in S_N^{14}$ let $Y_N(\boldsymbol\tau)$
consist of $W_N^{[L,n_L]}$ and, for each $i$ and each label $c$, a copy of
$Q_i$ starting at the vertex over $p_1$ labelled $c$, whose last edge (over
$f_i$) ends at the vertex over $p_2$ labelled $\tau_i(c)$.  This is an
$N$-sheeted cover of $B$, and with respect to $\mathcal T$ and these labels,
the permutation of $f_i$, oriented towards $p_2$, is $\tau_i$.  We take
\[
  \tau_1=(1\,2\,\cdots\,N),\qquad\tau_2=(1\,2),\qquad
  \tau_{2+j}=\rho_j\quad(1\le j\le12),
\]
with $\rho_j$ from Lemma~\ref{lem:expander-perm}, and put $Y_N=Y_N(\boldsymbol
\tau)$.  The estimates of Steps~4 and~5 hold for every $\boldsymbol\tau$.

\emph{Step 4: the covers have no zero before $T/c_L$.}  For a path $Q$ of
length $L$ with end spins $\sigma,\sigma'$ and field $it/c_L$ at its $L-1$
inner vertices, let $\Phi_t(\sigma,\sigma')$ be the sum over the inner spins.
By Lemma~\ref{lem:cubic-path}, $\Phi_0(\sigma,\sigma')=C_L(1+s_*^L\sigma
\sigma')$ with $C_L=2^{L-1}\cosh^LJ_*$, and since all weights at zero field are
positive and $\abs{e^{ix}-1}\le\abs x$,
\[
  \frac{\Phi_t(\sigma,\sigma')}{C_L}=1+v_t(\sigma,\sigma'),\qquad
  \abs{v_t}\le s_*^L+(1+s_*^L)\frac{T(L-1)}{c_L}=:\eta_L\qquad(0\le t\le T).
\]
As $c_L\ge s_*L^2$, $\eta_L\to0$.  Now fix $0\le t\le T$ and apply
Lemma~\ref{lem:expander-cluster} to $Y_N$: the blocks are the $n_1+n_2$ copies of
$X_m^L$ and $X_{m+1}^L$ in $W_N^{[L,n_L]}$, a block $\beta$ carrying the
measure $\mu_\beta(\omega)=w_\beta(\omega)e^{(it/c_L)\sum_x\omega_x}/
F_\beta((t/c_L)\ones)$ on its spin configurations; the links are the $14N$
lifts of the paths $Q_i$, with the functions $v_t$ of their end spins.  Then
$\mu_\beta$ has total mass $1$ and, by \eqref{eq:expander-kappa}, total
variation $\ZZ_\beta(0)/F_\beta((t/c_L)\ones)\le\kappa$.  A block covering
$A^L$ with $q\le m+1$ sheets has $q$ vertices over $p_1$ and $q$ over $p_2$,
each the end of exactly $14$ links, so every degree in the link multigraph is
at most $d=28(m+1)$.  The fields at the ends of the links are counted in the
blocks.  Therefore
\[
  F_{Y_N}\bigl((t/c_L)\ones\bigr)=C_L^{14N}\prod_\beta F_\beta\bigl((t/c_L)\ones
  \bigr)\cdot\mathcal Z,
\]
with $\mathcal Z$ as in Lemma~\ref{lem:expander-cluster}.  Since $d$ and
$\kappa$ do not depend on $L$ and $\eta_L\to0$, there is $L_2\ge L_1$ with
$6d^2\kappa^2\eta_L<1$ for every even $L\ge L_2$; let $L$ be such.  Then $F_{Y_N}((t/c_L)\ones)\ne0$ for
$0\le t\le T$, for every $N\ge N_0$ and every $\boldsymbol\tau$.  As this real
function is positive at $t=0$, it is positive on $[0,T]$, and
$\tz_{Y_N}>T/c_L$.

\emph{Step 5: the base has a zero before $u/c_L$.}  For $B$ there are only the
$14$ paths $Q_i$.  Dividing by $C_L^{14}\ZZ_{A^L}(0)$ and writing
$\tilde\mu(\omega)=w_{A^L}(\omega)e^{(iu/c_L)\sum_x\omega_x}/\ZZ_{A^L}(0)$,
whose total variation is $1$,
\[
  \Bigl\lvert\frac{F_B((u/c_L)\ones)}{C_L^{14}\ZZ_{A^L}(0)}
  -\frac{F_{A^L}((u/c_L)\ones)}{\ZZ_{A^L}(0)}\Bigr\rvert
  =\Bigl\lvert\sum_\omega\tilde\mu(\omega)\Bigl(\prod_{i=1}^{14}(1+v_u)-1\Bigr)
  \Bigr\rvert\le(1+\eta_L)^{14}-1 .
\]
The second quotient tends to $F_A(u\ones)/\ZZ_A(0)<0$ as $L\to\infty$.
Hence there is $L_3\ge L_2$ such that $F_B((u/c_L)\ones)<0$, and so
$\tz_B<u/c_L$, for every even $L\ge L_3$.  We now fix an even $L\ge L_3$ with
$2L\ge g$; the conclusions of Steps~4 and~5 hold for it.  Then $L$ is fixed; put $\delta=(T-u)/c_L>0$.  Then, for every
$N\ge N_0$,
\[
  \tz_{Y_N}>\frac T{c_L}=\frac u{c_L}+\delta>\tz_B+\delta .
\]
The graph $B$ is connected, simple, bipartite, of girth at least $2L\ge g$,
and all its couplings equal $J_*$.

\emph{Step 6: monodromy and expansion.}  The monodromy group of $Y_N\to B$
contains $\tau_1=(1\,2\,\cdots\,N)$ and $\tau_2=(1\,2)$.  Conjugating $(1\,2)$
by powers of $\tau_1$ gives all transpositions $(i\ i{+}1)$, which generate
$S_N$; hence $\Mon(Y_N\to B)=S_N$, and $Y_N$ is connected.

For the expansion, the vertex set of $Y_N$ is the disjoint union of the $N$
lifts $\mathcal T_1,\dots,\mathcal T_N$ of $\mathcal T$, $\mathcal T_c$
consisting of the vertices labelled $c$; each has $\abs{V(B)}$ vertices.  Let
$S\subseteq V(Y_N)$ with $0<\abs S\le N\abs{V(B)}/2$, let $f$ be the number of
lifts contained in $S$ and $p$ the number of lifts meeting both $S$ and its
complement.  Every lift of the second kind is a tree meeting both sides, hence
contains an edge of $\partial S$; these edges are distinct, so
$p\le\abs{\partial S}$.  Also $f\abs{V(B)}\le\abs S$, so $f\le N/2$.  Let $I$
be the set of labels of the lifts contained in $S$.  If $f\ge1$,
Lemma~\ref{lem:expander-perm} gives more than $f$ pairs $(c,j)$ with $c\in I$
and $\rho_j(c)\notin I$; each corresponds to a distinct edge of $Y_N$, the lift
of $f_{2+j}$ starting in $\mathcal T_c$ and ending in $\mathcal T_{\rho_j(c)}$.
At most $12p$ of these end in lifts meeting both sides, since each lift is the
end of at most one such edge for each $j$.  The others end in lifts disjoint
from $S$ and belong to $\partial S$; they are not tree edges.  Hence
$\abs{\partial S}\ge p+(f+1-12p)$ when $f\ge1$, and in all cases
$f\le\abs{\partial S}+12p$.  Consequently
\[
  \abs S\le\abs{V(B)}(f+p)\le\abs{V(B)}(\abs{\partial S}+13p)
  \le14\abs{V(B)}\,\abs{\partial S},
\]
that is, $\expxh(Y_N)\ge1/(14\abs{V(B)})$.  This completes the proof.
\qed

\begin{remark}\label{rem:expander-no-limit}
The coupling of the $14$ connecting paths is $J_*$, and their length $L$ is
fixed once and for all in Step~5; no coupling is sent to zero as $N$ grows.
The uniformity in $N$ comes from Lemma~\ref{lem:expander-cluster}, whose bound
involves the maximal number of links at a block and the total variation of the
block measures, but not the number of blocks.  The covers $Y_N$ contain many
copies of the two fixed covers $X_m^L$, $X_{m+1}^L$, and hence cycles of length
bounded independently of $N$.
\end{remark}

\subsection{A criterion by one coefficient}\label{sec:expander-coefficient}

In this subsection every edge carries the coupling $J_*$ with $\tanh J_*=1/2$,
that is, $e^{-2J_*}=1/3$.  For a graph $X$ let $F$ be a random subset of
$E(X)$ containing each edge independently with probability $1/3$, and let
$\partial F$ be the set of vertices of odd degree in $(V(X),F)$.  Put
\[
  P_X(w)=\expxE\bigl[(1-w)^{\abs{\partial F}/2}\bigr]
  =3^{-\abs{E(X)}}\sum_{F\subseteq E(X)}2^{\abs{E(X)}-\abs F}
  (1-w)^{\abs{\partial F}/2},
\]
a polynomial in $w$ with rational coefficients, of degree at most
$\abs{V(X)}/2$, with $P_X(0)=1$, and define the rational numbers
\[
  s_k(X)=-2\,[w^{k-1}]\,\frac{P'_X(w)}{P_X(w)}\qquad(k\ge1),
\]
using the formal expansion at $w=0$.  Equivalently,
$\log P_X(w)=-\sum_{k\ge1}s_k(X)w^k/(2k)$.

\begin{lemma}[Power sums of the zeros]\label{lem:expander-power-sums}
Let $X$ be a graph with $n\ge1$ vertices and all couplings equal to $J_*$.  Let
$e^{i\theta_1},\dots,e^{i\theta_n}$ be the zeros of the polynomial
$z\mapsto\Xi_X(z\ones)$ of Section~\textup{\ref{sec:setup-conventions}}, with
multiplicity.  Then
\[
  s_k(X)=\sum_{j=1}^n\cos^{2k}(\theta_j/2)\qquad(k\ge1).
\]
With $r_X=\cos^2\tz_X$ one has $r_X^k\le s_k(X)\le n\,r_X^k$, and
$s_1(X)=\expxE\abs{\partial F}=\frac12\sum_{v}\bigl(1-3^{-\deg_X(v)}\bigr)$.
\end{lemma}

\begin{proof}
Let $s=\tanh J_*=\frac12$.  For real $h$, writing $e^{J_*\sigma\sigma'}=\cosh
J_*(1+s\sigma\sigma')$ and $e^{h\sigma}=\cosh h\,(1+\sigma\tanh h)$ and
expanding, only the products in which every spin appears an even number of
times survive the summation; for a set $F$ of edges these are the terms with
the factor $\tanh h$ at exactly the vertices of $\partial F$.  Hence
\[
  \ZZ_X(h\ones)=2^n\cosh^{\abs E}J_*\cosh^nh\sum_{F\subseteq E}2^{-\abs F}
  (\tanh h)^{\abs{\partial F}}
  =2^n\Bigl(\tfrac32\cosh J_*\Bigr)^{\abs E}\cosh^nh\;P_X(1-\tanh^2h),
\]
since $2^{-\abs F}=(3/2)^{\abs E}3^{-\abs E}2^{\abs E-\abs F}$.  With
$z=e^{2h}$ we have $\cosh h=e^{-h}(1+z)/2$ and $1-\tanh^2h=4z/(1+z)^2$, and
$\ZZ_X(h\ones)=e^{-nh}\Xi_X(z\ones)$ by \eqref{eq:setup-activity}.  Therefore
\begin{equation}\label{eq:expander-xi-p}
  \Xi_X(z\ones)=c_X\,(1+z)^n\,P_X\Bigl(\frac{4z}{(1+z)^2}\Bigr),\qquad
  c_X=\Bigl(\tfrac32\cosh J_*\Bigr)^{\abs E}>0,
\end{equation}
for all $z>0$, hence identically, both sides being polynomials in $z$ (as
$\deg P_X\le n/2$).

Let $P_X(w)=\prod_{r=1}^{\delta}(1-w/w_r)$ with $\delta=\deg P_X$ and the roots
$w_r\ne0$ listed with multiplicity.  Then
$-2[w^{k-1}]P'_X/P_X=2\sum_rw_r^{-k}$, and by \eqref{eq:expander-xi-p}
\[
  \Xi_X(z\ones)=c_X(1+z)^{n-2\delta}\prod_{r=1}^\delta\Bigl((1+z)^2-\frac{4z}{w_r}
  \Bigr).
\]
The left-hand side has degree $n$, its leading coefficient being
$w_X(\ones)>0$, and its constant term is $w_X(-\ones)\ne0$.  Its zeros are
$z=-1$ with multiplicity $n-2\delta$, for which $(1+z)^2/(4z)=0$, and the two
zeros of each quadratic factor, for which $(1+z)^2/(4z)=1/w_r$.  Hence
$\sum_j\bigl((1+z_j)^2/(4z_j)\bigr)^k=2\sum_rw_r^{-k}=s_k(X)$, the sum over
the $n$ zeros $z_j$ with multiplicity.  Every $z\ne0$ has the form $e^{2h}$, and
$\Xi_X(e^{2h}\ones)=0$ forces $\ZZ_X(h\ones)=0$, so $h$ is purely imaginary by
Corollary~\ref{cor:real-zeros} and $\abs z=1$.  For $z=e^{i\theta}$,
$(1+z)^2/(4z)=\cos^2(\theta/2)$, which proves the formula for $s_k$.

Take $\theta_j\in(-\pi,\pi]$.  Then $\ZZ_X((i\theta_j/2)\ones)=0$, that is,
$F_X((\theta_j/2)\ones)=0$, so $\abs{\theta_j}/2\ge\tz_X$; since
$\abs{\theta_j}/2\le\pi/2$ and $\cos^2$ decreases on $[0,\pi/2]$, every
term is at most $r_X$.  Conversely $\tz_X\le\pi/2$ (the remark after
Definition~\ref{def:first-zero}), and $\theta=2\tz_X\in(0,\pi]$ is a zero, so
one term equals $r_X$.  Both bounds follow, as all terms are nonnegative.
Finally $s_1(X)=2\sum_rw_r^{-1}=-2P'_X(0)=\expxE\abs{\partial F}$, and a vertex
$v$ has odd degree in $F$ with probability
$\frac12(1-\expxE[(-1)^{\deg_F(v)}])=\frac12(1-3^{-\deg_X(v)})$.
\end{proof}

\begin{lemma}[Below the girth]\label{lem:expander-girth}
Let $B$ be a connected graph with all couplings $J_*$ and
$\cov\colon Y\to B$ a $p$-sheeted cover, connected or not.  Then
$s_j(Y)=p\,s_j(B)$ for $1\le j<\expxgirth(B)$.
\end{lemma}

\begin{proof}
For a graph $X$ put $\tilde\Xi_X(\mathbf z)=\Xi_X(\mathbf z)/w_X(-\ones)$.
Since $w_X(\sigma^S)/w_X(-\ones)=e^{-2J_*\abs{\partial_XS}}$,
\[
  \tilde\Xi_X(\mathbf z)=\sum_{S\subseteq V(X)}e^{-2J_*\abs{\partial_XS}}
  \prod_{x\in S}z_x ,
\]
a polynomial with constant term $1$, so $\log\tilde\Xi_X$ is a formal power
series in the variables $z_x$.  Setting some variables to zero commutes with
taking the logarithm, so the coefficient of a monomial $\mathbf z^\alpha$ in
$\log\tilde\Xi_X$ is its coefficient in $\log(\tilde\Xi_X|_{U})$ for any set
$U$ containing the support of $\alpha$, where $|_U$ means that the variables
outside $U$ are set to zero.

Let $U\subseteq V(B)$ induce a forest.  The restriction of $\cov$ to the induced
subgraphs $Y[\cov^{-1}(U)]\to B[U]$ is a cover with $p$ sheets over each
component, and a cover of a tree is trivial (Section~\ref{sec:setup-covers}).
Hence $Y[\cov^{-1}(U)]$ is the disjoint union of $p$ copies $C^{(1)},\dots,
C^{(p)}$ of every component $C$ of $B[U]$, each mapped isomorphically onto
$C$.  For $S\subseteq\cov^{-1}(U)$,
$\abs{\partial_YS}=\sum_{x\in S}\deg_Y(x)-2\abs{E(Y[S])}$, the degrees are
those of the images, and the edges of $Y[S]$ lie in the copies; so
$\abs{\partial_YS}=\sum_{C,c}\abs{\partial_B\cov(S\cap C^{(c)})}$.  Doing the
same in $B$, we obtain
\[
  \tilde\Xi_Y|_{\cov^{-1}(U)}=\prod_{C}\prod_{c=1}^p\tilde\Xi_B|_C
  \bigl(\mathbf z^{(C,c)}\bigr),\qquad
  \tilde\Xi_B|_U=\prod_C\tilde\Xi_B|_C ,
\]
where $\mathbf z^{(C,c)}$ is the vector of variables on $C^{(c)}$, transported
to $C$.  Taking logarithms, a monomial supported in $\cov^{-1}(U)$ has a
nonzero coefficient in $\log\tilde\Xi_Y$ only if its support lies in a single
copy $C^{(c)}$, and then the coefficient equals that of its image in
$\log\tilde\Xi_B$; likewise a monomial of $B$ supported in $U$ has a nonzero
coefficient only if its support lies in one component $C$.

Let $1\le i<\expxgirth(B)$ and let $\mathbf z^\alpha$ be a monomial of total
degree $i$ in the variables of $Y$, with support $S'$ and $U=\cov(S')$.  Then
$\abs U\le i$, so $B[U]$ has no cycle.  By the above, the coefficient of
$\mathbf z^\alpha$ in $\log\tilde\Xi_Y$ vanishes unless $S'$ lies in one copy
$C^{(c)}$ of a component $C$ of $B[U]$; as $\cov(S')=U$, then $C=B[U]$ is a
tree and $\cov$ maps $S'$ bijectively onto $U$.  Conversely every monomial of
$B$ of degree $i$ whose support $U$ induces a tree has exactly $p$ such lifts,
one in each copy, with the same coefficient, and the monomials of $B$ whose
support induces a disconnected forest have coefficient zero.  Summing over all
monomials of degree $i$,
\[
  [z^i]\log\tilde\Xi_Y(z\ones)=p\,[z^i]\log\tilde\Xi_B(z\ones)
  \qquad(1\le i<\expxgirth(B)).
\]
By \eqref{eq:expander-xi-p} and $\tilde\Xi_X(0)=P_X(0)=1$,
$\log\tilde\Xi_X(z\ones)=\abs{V(X)}\log(1+z)+\log P_X(\omega(z))$ with
$\omega(z)=4z/(1+z)^2$.  Since $\abs{V(Y)}=p\abs{V(B)}$, the power series
$\mathcal D(w)=\log P_Y(w)-p\log P_B(w)$ satisfies
$\mathcal D(\omega(z))=O(z^{\expxgirth(B)})$.  As $\omega(z)=4z+O(z^2)$ is
invertible near $0$, with inverse $w/4+O(w^2)$, also
$\mathcal D(w)=O(w^{\expxgirth(B)})$.  Comparing with
$\log P_X(w)=-\sum_ks_k(X)w^k/(2k)$ gives the claim.  (If $B$ is a tree,
every cover is trivial and the claim holds for all $j$.)
\end{proof}

For a connected graph $B$ with all couplings $J_*$, $\tanh J_*=\frac12$, and a
prime $p$, consider the condition
\begin{equation}\label{eq:expander-coef}
  p\,s_k(Y)\ \ge\ s_k(B)\quad\text{for every }Y\in\expxY_p(B),\qquad
  k=l\,\lceil\log_2p\rceil ,
\end{equation}
where $l\ge1$ is an integer.  For each $p$ and $l$ it concerns a single
coefficient.

\begin{theorem}\label{thm:expander-coefficient}
Let $\tanh J_*=\frac12$ and $g\ge3$.  Then \expxW{} holds if and only if, for
every connected simple bipartite graph $B$ of girth at least $g$ with all
couplings $J_*$ and every integer $l\ge1$, condition
\eqref{eq:expander-coef} holds for infinitely many primes $p$.
\end{theorem}

\begin{proof}
Let $n=\abs{V(B)}$.  If \expxW{} holds, every cover $Y\to B$ has
$\tz_Y\le\tz_B\le\pi/2$ (the last inequality by the remark after
Definition~\ref{def:first-zero}), hence $r_Y=\cos^2\tz_Y\ge r_B$, and by
Lemma~\ref{lem:expander-power-sums}
$p\,s_k(Y)\ge p\,r_Y^k\ge p\,r_B^k\ge(p/n)\,s_k(B)$.  So
\eqref{eq:expander-coef} holds for all primes $p\ge n$ and all $l$.

If \expxW{} fails, let $B$, $\delta$, $N_0$ and $Y_N$ be as in
Theorem~\ref{thm:expander-main} for $J_*$ and $g$.  Since $B$ is connected
with at least two vertices, every vertex has positive degree, and
Lemma~\ref{lem:expander-power-sums} gives $n\,r_B\ge s_1(B)\ge n/3$, so
$r_B>0$.  For primes $p\ge N_0$ we have $Y_p\in\expxY_p(B)$
and $\tz_B+\delta<\tz_{Y_p}\le\pi/2$, so
\[
  0<q:=\frac{\cos^2(\tz_B+\delta)}{r_B}<1,\qquad r_{Y_p}\le q\,r_B .
\]
By Lemma~\ref{lem:expander-power-sums}, with $\abs{V(Y_p)}=pn$,
\[
  \frac{p\,s_k(Y_p)}{s_k(B)}\le\frac{p\cdot pn\,r_{Y_p}^k}{r_B^k}
  \le p^2n\,q^k\le n\,p^{\,2-l\log_2(1/q)},
\]
since $k\ge l\log_2p$.  Choose $l$ with $l\log_2(1/q)>2$.  Then the right-hand
side is less than $1$ for all large primes $p$, and \eqref{eq:expander-coef}
fails for them, with $Y=Y_p$.
\end{proof}

The following ranges of $k$ are
unconditional: there \eqref{eq:expander-coef} holds for all covers, without
any condition on $p$, on the monodromy or on the expansion.

\begin{proposition}\label{prop:expander-unconditional}
Let $B$ be a connected graph with $n\ge2$ vertices and all couplings $J_*$,
$\tanh J_*=\frac12$, and let $Y\to B$ be a $p$-sheeted cover, $p\ge1$,
connected or not.
\begin{enumerate}[label=\textup{(\roman*)}]
\item If $3^k\le p^2$, then $p\,s_k(Y)\ge s_k(B)$.  In particular, for $l=1$
condition \eqref{eq:expander-coef} holds for every prime $p\ne5$.
\item If $1\le j<\expxgirth(B)$, $k\ge j$ and $n^{k/j}\le p^2$, then
$p\,s_k(Y)\ge s_k(B)$.
\end{enumerate}
\end{proposition}

\begin{proof}
Write $x_1,\dots,x_{pn}\in[0,1]$ for the numbers $\cos^2(\theta/2)$ of
Lemma~\ref{lem:expander-power-sums} for $Y$, so that $s_k(Y)=\sum_ix_i^k$.

(i) Every vertex of $B$ has degree at least one, so
Lemma~\ref{lem:expander-power-sums} gives $s_1(B)\ge n/3$, and $s_1(Y)=p\,s_1(B)$
because degrees are preserved.  By convexity of $x\mapsto x^k$,
\[
  s_k(Y)\ge pn\Bigl(\frac{s_1(Y)}{pn}\Bigr)^k=pn\Bigl(\frac{s_1(B)}n\Bigr)^k
  \ge pn\,3^{-k},
\]
and $s_k(B)\le n\,r_B^k\le n$.  Hence $p\,s_k(Y)\ge p^2n3^{-k}\ge n\ge s_k(B)$.
For $l=1$, $k=\lceil\log_2p\rceil\le\log_2p+1$, so $3^k\le3p^{\log_23}$, which
is at most $p^2$ once $p^{2-\log_23}\ge3$, in particular for $p\ge15$; for the
primes $p\le13$ one checks $3^{\lceil\log_2p\rceil}\le p^2$ directly except
for $p=5$, where $27>25$.

(ii) By Lemma~\ref{lem:expander-girth}, $s_j(Y)=p\,s_j(B)$.  By convexity of
$x\mapsto x^{k/j}$ applied to the numbers $x_i^j$, and by
Lemma~\ref{lem:expander-power-sums} for $B$,
\[
  s_k(Y)\ge pn\Bigl(\frac{p\,s_j(B)}{pn}\Bigr)^{k/j}
  \ge pn\Bigl(\frac{r_B^j}n\Bigr)^{k/j}=p\,n^{1-k/j}r_B^k
  \ge p\,n^{-k/j}s_k(B).
\]
Hence $p\,s_k(Y)\ge p^2n^{-k/j}s_k(B)\ge s_k(B)$.
\end{proof}

To prove Conjecture~\ref{conj:main} through Theorem~\ref{thm:expander-coefficient}
one would need \eqref{eq:expander-coef} for arbitrarily large fixed $l$.
Proposition~\ref{prop:expander-unconditional} reaches $l=1$, and a range of
$k$ governed by the girth and the size of $B$.

\providecommand{\asyP}{\mathbb P}
\providecommand{\asyE}{\mathbb E}
\providecommand{\asyVar}{\operatorname{Var}}
\providecommand{\asyCov}{\operatorname{Cov}}
\providecommand{\asyH}{\mathcal H}

\section{Asymptotic forms of the conjecture}\label{app:asymptotic}

In this appendix we show that the weak inequality of
Conjecture~\ref{conj:main} is equivalent to two asymptotic statements about
explicit families of base graphs.  In the first family the base graphs are
simple regular graphs of degree $L-1\to\infty$ in which every edge carries one
coupling $j_L$ that depends only on $L$.  In the second they are two long
paths joined by a perfect matching, with three couplings that depend only on a
parameter $q\to\infty$.  In both cases the statement is a bound
$\tz_{H'}\le(1+\varepsilon)\tz_{G'}$ that holds, at every sufficiently late
stage, for the whole family simultaneously.

The mechanism is the same in both cases.  Each vertex of a given graph is
replaced by a block of strongly aligned spins: a slightly supercritical
complete graph in the first case, a strongly coupled segment of a path in the
second.  After rescaling the field, the block behaves like a single spin, and
the partition function of the large graph converges to that of the given graph
(Propositions~\ref{prop:asym-regular-limit} and~\ref{prop:asym-two-paths-limit}).
The first zeros converge with it, so a counterexample to the conjecture
produces, at all late stages, a member of the family that violates the bound.

\subsection{Statements}\label{sec:asym-statements}

For a graph $G$, not necessarily connected, a cover $\cov\colon H\to G$ is
\emph{$m$-sheeted} if every fibre has exactly $m$ elements; for connected $G$
this agrees with the definition in the introduction.  For an integer $m\ge1$
we consider the following statements.
\begin{description}[font=\normalfont]
\item[\textup{(C$_m$)}] For every connected graph $G$, all couplings
  $\bJ\in(0,\infty)^E$ and every $m$-sheeted cover $H\to G$ with the
  pulled-back couplings, $\tz_H\le\tz_G$.
\item[\textup{(C$_m^{\mathrm{conn}}$)}] The same for every \emph{connected}
  $m$-sheeted cover $H\to G$.
\end{description}
The weak inequality of Conjecture~\ref{conj:main} is the statement that
\textup{(C$_m$)} holds for every $m\ge1$.

\begin{lemma}\label{lem:asym-connected}
\begin{enumerate}[label=\textup{(\alph*)}]
\item \textup{(C$_1$)} holds.
\item For every $m\ge2$, \textup{(C$_m$)} implies \textup{(C$_m^{\mathrm{conn}}$)},
  and the statements \textup{(C$_{m'}^{\mathrm{conn}}$)} for $2\le m'\le m$
  together imply \textup{(C$_m$)}.
\item The weak inequality of Conjecture~\ref{conj:main} holds if and only if
  \textup{(C$_m^{\mathrm{conn}}$)} holds for every $m\ge2$.
\end{enumerate}
\end{lemma}

\begin{proof}
(a) Let $\cov\colon H\to G$ be a one-sheeted cover of a connected graph.  It
is bijective on vertices.  An edge $e$ of $G$ with an end $u$ has exactly one
lift at the unique vertex over $u$, and every edge of $H$ is a lift of its
image, so $\cov$ is also bijective on edges.  Thus $H\cong G$ with the same
couplings and $\tz_H=\tz_G$.

(b) The first implication is trivial.  For the second, let $H\to G$ be an
$m$-sheeted cover of a connected graph and let $H_1$ be a connected component
of $H$.  By Lemma~\ref{lem:components}, $H_1$ is a connected cover of $G$,
with some number $m_1\le m$ of sheets, and $\tz_H\le\tz_{H_1}$, since $\tz_H$
is the minimum of $\tz$ over the components and $\ones$ does not vanish on any
of them.  If $m_1=1$ then $\tz_{H_1}=\tz_G$ by (a); otherwise
$\tz_{H_1}\le\tz_G$ by \textup{(C$_{m_1}^{\mathrm{conn}}$)}.  In both cases
$\tz_H\le\tz_G$.

(c) follows from (a) and (b).
\end{proof}

For even $L\ge16$ we put
\begin{equation}\label{eq:asym-sequences}
  a_L=(\log\log L)^{-1/2},\qquad
  \beta_L=\frac{\artanh(a_L)}{a_L},\qquad
  j_L=\frac{\beta_L}{L}=\frac{\artanh(a_L)}{a_L L}.
\end{equation}
Since $\log\log16>1$, we have $0<a_L<1$, so these numbers are well defined, and
$\beta_L>1$.  As $L\to\infty$, $a_L\to0$ and $\beta_L\to1$.  These sequences
do not depend on any graph.

\begin{theorem}[Regular graphs of diverging degree]\label{thm:asym-regular}
For $m\ge2$ let \textup{(R$_m$)} be the following statement.
\begin{quote}
For every $\varepsilon>0$ there is $L_0=L_0(m,\varepsilon)$ such that for every
even $L\ge L_0$, every finite connected simple $(L-1)$-regular graph $G'$ in
which every edge carries the coupling $j_L$, and every connected $m$-sheeted
cover $H'\to G'$ with the pulled-back couplings,
\[
  \tz_{H'}\le(1+\varepsilon)\,\tz_{G'}.
\]
\end{quote}
Then for each fixed $m\ge2$, \textup{(R$_m$)} is equivalent to
\textup{(C$_m^{\mathrm{conn}}$)}.  Consequently the statement
\begin{enumerate}[label=\textup{(\roman*)}]
\item \textup{(R$_m$)} holds for every $m\ge2$
\end{enumerate}
is equivalent to the weak inequality of Conjecture~\ref{conj:main}.
\end{theorem}

For the second family we fix the following graphs.

\begin{definition}\label{def:asym-two-paths}
Let $q,N\ge1$ be integers.  Let $P^1,P^2$ be two vertex-disjoint paths with
vertices $v^r_1,\dots,v^r_{3qN}$ in this order ($r=1,2$), and divide each into
the $N$ \emph{segments} $\{v^r_{3q(k-1)+1},\dots,v^r_{3qk}\}$,
$1\le k\le N$.  The path edge $v^r_sv^r_{s+1}$ carries the coupling
$2\log(q+1)$ if both ends lie in the same segment and the coupling $1/(q+1)$
otherwise (a \emph{seam}).  Add a perfect matching between $V(P^1)$ and
$V(P^2)$, each of whose edges carries the coupling $(\log2)/q$.  We write
$\mathcal P_{q,N}$ for the set of graphs with couplings obtained in this way,
one for each perfect matching.
\end{definition}

Every $G'\in\mathcal P_{q,N}$ is simple (path edges lie inside one path and
matching edges join the two paths), has maximum degree three, and is
connected.  A cover $H'\to G'$ is \emph{trivial over the path edges} if its
restriction to the preimage of $P^1\sqcup P^2$ is a trivial cover of
$P^1\sqcup P^2$.

\begin{theorem}[Two paths and a matching]\label{thm:asym-two-paths}
For $m\ge2$ let \textup{(P$_m$)} be the following statement.
\begin{quote}
For every $\varepsilon>0$ there is $q_0=q_0(m,\varepsilon)$ such that for all
$q\ge q_0$ and $N\ge1$, every $G'\in\mathcal P_{q,N}$ and every $m$-sheeted
cover $H'\to G'$ that is trivial over the path edges (connected or not), with
the pulled-back couplings,
\[
  \tz_{H'}\le(1+\varepsilon)\,\tz_{G'}.
\]
\end{quote}
Then for each fixed $m\ge2$, \textup{(P$_m$)} is equivalent to
\textup{(C$_m$)}.  Consequently the statement
\begin{enumerate}[label=\textup{(\roman*)},start=2]
\item \textup{(P$_m$)} holds for every $m\ge2$
\end{enumerate}
is equivalent to the weak inequality of Conjecture~\ref{conj:main}.  The
implication from \textup{(P$_m$)} to \textup{(C$_m$)} uses the reduction to
simple bipartite cubic graphs with a fixed coupling,
Theorem~\ref{thm:cubic-main}, in its form with a fixed number of sheets.
\end{theorem}

\begin{remark}[Quantifiers]\label{rem:asym-quantifiers}
\begin{enumerate}[label=\textup{(\alph*)}]
\item \emph{Uniformity.}  In \textup{(R$_m$)} the threshold $L_0$ depends only
  on $m$ and $\varepsilon$, and at each stage $L\ge L_0$ the bound is required
  for all pairs $(G',H')$ of the class simultaneously.  Equivalently,
  $\limsup_{L\to\infty}\sup\tz_{H'}/\tz_{G'}\le1$, where $L$ runs through the
  even integers and the supremum is over the whole class at stage $L$.  The
  quantifiers are in the order
  $\forall m\ \forall\varepsilon\ \exists L_0(m,\varepsilon)\ \forall L\ge L_0\
  \forall(G',H')$.  The rate at which the supremum approaches $1$ may depend
  on $m$; nothing uniform in the number of sheets is required.  The same
  applies to \textup{(P$_m$)}, with the supremum over $N$, $G'$ and $H'$ at
  stage $q$.
\item \emph{Replacing $1+\varepsilon$ by $1$.}  If
  \textup{(C$_m^{\mathrm{conn}}$)} holds, then every pair in the class of
  \textup{(R$_m$)} satisfies $\tz_{H'}\le\tz_{G'}$ at every stage, since
  $G'$ is a connected graph with positive couplings.  Hence
  \textup{(R$_m$)} remains equivalent to \textup{(C$_m^{\mathrm{conn}}$)} if
  $1+\varepsilon$ is replaced by $1$, whether the bound is then required for
  all even $L\ge16$ or only for all even $L$ beyond some threshold.  The same
  holds for \textup{(P$_m$)} and \textup{(C$_m$)}.
\item \emph{What depends on the input.}  Only the sequences
  \eqref{eq:asym-sequences}, and in Definition~\ref{def:asym-two-paths} the
  couplings $2\log(q+1)$, $1/(q+1)$ and $(\log2)/q$, are independent of any
  input; this is what makes the classes at a given stage independent of the
  graphs to be compared.  The stage from which a given input $(G,\bJ,H)$ is
  represented in the class does depend on it.  For instance, the construction
  of Lemma~\ref{lem:asym-regular-construction} needs $\ell_e\ge1$ for every
  edge, that is $a_L\artanh(a_L)<2J_e$; since $a\artanh a\ge a^2$, this
  forces $\log\log L>1/(2\min_eJ_e)$.
\item \emph{Pointwise versus uniform.}  For a fixed input $(G,\bJ,H)$ the
  proofs below produce sequences with $\tz_{H_L}/\tz_{G_L}\to\tz_H/\tz_G$.
  The statement that this limit is at most $1$ for each fixed input is
  therefore the same as $\tz_H\le\tz_G$ for that input.  The reformulations
  carry new information only in the uniform form of (a).
\item \emph{Connected and disconnected covers.}  The class in
  \textup{(R$_m$)} contains only connected covers, and from it one obtains the
  conjecture for connected $m$-sheeted covers.  The components of a
  disconnected $m$-sheeted counterexample may have fewer sheets, so
  \textup{(C$_m$)} follows from \textup{(R$_{m'}$)} for $2\le m'\le m$ by
  Lemma~\ref{lem:asym-connected}; when all $m$ are taken together the
  distinction disappears.  The class in \textup{(P$_m$)} contains disconnected
  covers, and \textup{(P$_m$)} corresponds to \textup{(C$_m$)}.
\end{enumerate}
\end{remark}

\begin{remark}[Only the weak inequality]\label{rem:asym-weak}
Theorems~\ref{thm:asym-regular} and~\ref{thm:asym-two-paths} concern the weak
inequality.  The limits in their proofs preserve a strict violation
$\tz_H>\tz_G$ at all late stages, but a strict inequality at every finite
stage yields only $\tz_H\le\tz_G$ in the limit, so the equality clause of
Conjecture~\ref{conj:main} is not addressed here.  Its relation to the weak
inequality is discussed in Section~\ref{sec:equiv}.
\end{remark}

\begin{remark}[Trivial over the path edges]\label{rem:asym-paths-trivial}
The restriction of a cover of $G'$ to the preimage of a subgraph is a cover of
that subgraph, and a connected tree has only trivial covers
(Section~\ref{sec:setup-covers}).  Since $P^1$ and $P^2$ are trees, every
$m$-sheeted cover of $G'\in\mathcal P_{q,N}$ is trivial over the path edges.
The condition in \textup{(P$_m$)} is thus automatic; it records the shape of
$H'$: $m$ copies of $P^1$ and $m$ copies of $P^2$, joined by the lift of the
matching determined by one permutation in $S_m$ for each matching edge.
\end{remark}

\begin{remark}[The two families]\label{rem:asym-families}
In Theorem~\ref{thm:asym-regular} the degree diverges and one coupling is used.
Each block of the construction below is a complete graph $K_L$ with coupling
$j_L$, slightly above the critical point of the Curie--Weiss model in the
sense that $Lj_L=\beta_L>1$ and $\beta_L\to1$; its magnetization concentrates
at $\pm a_L$ (Lemma~\ref{lem:asym-curie-weiss}), and the weighted degree
$(L-1)j_L$ tends to $1$.  In Theorem~\ref{thm:asym-two-paths} the degree is at
most three and the couplings vary with $q$; compare the reduction of
Appendix~\ref{app:cubic}, where both the degree and the coupling are fixed.
All convergence statements below are qualitative; in the first family the
convergence is very slow, since $a_L\to0$ only like $(\log\log L)^{-1/2}$.
\end{remark}

\subsection{First zeros of limits}\label{sec:asym-zeros}

We use the function $\tau$ and Lemma~\ref{lem:equiv-hurwitz} of
Section~\ref{sec:equiv}: for an entire function $g$ with $g(0)\ne0$,
$\tau(g)=\inf\{t>0: g(it)=0\}$, and if entire functions $f_n$, all of whose
zeros lie on the imaginary axis, converge to $f$ uniformly on compact subsets
of $\C$, with $f(0)\ne0$ and $\tau(f)<\infty$, then $\tau(f_n)\to\tau(f)$.
For a graph $X$ we have $\tau(s\mapsto\ZZ_X(s\ones))=\tz_X$, and for constants
$c>0$, $\omega>0$,
\begin{equation}\label{eq:asym-tau-scaling}
  \tau\bigl(s\mapsto c\,\ZZ_X(\omega^{-1}s\ones)\bigr)=\omega\,\tz_X .
\end{equation}
The zeros of $s\mapsto c\,\ZZ_X(\omega^{-1}s\ones)$ lie on the imaginary axis
by Corollary~\ref{cor:real-zeros}.  In particular no simplicity of the first
zero is needed.

\subsection{Regular graphs: block estimates}\label{sec:asym-blocks}

We write $\asyH(p)=-p\log p-(1-p)\log(1-p)$ for $p\in[0,1]$, with
$\asyH(0)=\asyH(1)=0$.

\begin{lemma}[Curie--Weiss blocks]\label{lem:asym-curie-weiss}
Let $L\ge4$ be even, $0<a\le1/4$ and $\beta=\artanh(a)/a$.  Let $x$ be a
random variable with values in $\Lambda_L=\{2k/L-1:\ 0\le k\le L\}$ and
\[
  \asyP\bigl(x=2k/L-1\bigr)\ \propto\ \binom Lk\exp\Bigl(\frac{L\beta}{2}
  \Bigl(\frac{2k}{L}-1\Bigr)^2\Bigr).
\]
Then the law of $x$ is symmetric under $x\mapsto-x$, and for $0<\delta\le a$,
\begin{equation}\label{eq:asym-cw-tail}
  \asyP\bigl(\abs{\abs x-a}>\delta\bigr)\le e^2(L+1)^2
  \exp\Bigl(-\frac{La^2\delta^2}{12}\Bigr).
\end{equation}
\end{lemma}

\begin{proof}
Symmetry follows from $\binom Lk=\binom L{L-k}$.  Put
$\Phi(x)=\asyH\bigl(\tfrac{1+x}2\bigr)+\tfrac\beta2x^2$ for $x\in[-1,1]$; it is
even and continuous.

\emph{Binomial bounds.}  For $0\le k\le L$ and $p=k/L$,
\begin{equation}\label{eq:asym-binomial}
  \frac{e^{L\asyH(p)}}{L+1}\le\binom Lk\le e^{L\asyH(p)}.
\end{equation}
For $k\in\{0,L\}$ both sides are trivial.  Otherwise let
$b_i=\binom Li p^i(1-p)^{L-i}$, so that $\sum_ib_i=1$ and
$b_k=\binom Lk e^{-L\asyH(p)}$.  The upper bound is $b_k\le1$.  For the lower
bound, $b_{i+1}/b_i=\frac{(L-i)k}{(i+1)(L-k)}$, which is less than $1$ for
$i\ge k$ and greater than $1$ for $i<k$: for $i<k$ we have
$(L-i)k\ge(L-k+1)k>(L-k)k\ge(L-k)(i+1)$, and for $i\ge k$ we have
$(L-i)k\le(L-k)k<(L-k)(i+1)$.  Hence $b_k$ is the largest of
the $L+1$ numbers $b_i$, and $b_k\ge1/(L+1)$.

\emph{The entropy bound.}  We claim
\begin{equation}\label{eq:asym-entropy}
  \Phi(a)-\Phi(x)\ge\frac{(x^2-a^2)^2}{12},\qquad x\in[-1,1].
\end{equation}
By evenness let $x\ge0$.  On $(-1,1)$,
$\frac{d}{dx}\asyH\bigl(\frac{1+x}2\bigr)=\frac12\log\frac{1-x}{1+x}=-\artanh x$,
so $\Phi'(u)=\beta u-\artanh u=u\bigl(f(a)-f(u)\bigr)$ with
$f(u)=\artanh(u)/u=\sum_{k\ge0}u^{2k}/(2k+1)$ for $0<\abs u<1$, $f(0)=1$, and
$f(a)=\beta$.  In
$f(u)-f(a)=\sum_{k\ge1}(u^{2k}-a^{2k})/(2k+1)$ every term has the sign of
$u^2-a^2$, and the term $k=1$ is $(u^2-a^2)/3$; hence
$(f(u)-f(a))\sgn(u^2-a^2)\ge\abs{u^2-a^2}/3$.  For $0\le x<a$,
\[
  \Phi(a)-\Phi(x)=\int_x^au\bigl(f(a)-f(u)\bigr)\,du
  \ge\frac13\int_x^au(a^2-u^2)\,du=\frac{(a^2-x^2)^2}{12},
\]
and for $a<x<1$,
\[
  \Phi(a)-\Phi(x)=\int_a^xu\bigl(f(u)-f(a)\bigr)\,du
  \ge\frac13\int_a^xu(u^2-a^2)\,du=\frac{(x^2-a^2)^2}{12}.
\]
The case $x=1$ follows by continuity of $\Phi$.

\emph{The tail.}  Let $w(x)$ denote the unnormalized weight of
$x=2k/L-1\in\Lambda_L$.  Since $\asyH(k/L)=\asyH((1+x)/2)$,
\eqref{eq:asym-binomial} gives $e^{L\Phi(x)}/(L+1)\le w(x)\le e^{L\Phi(x)}$.
The points of $\Lambda_L$ are $2/L$ apart, so some $x^*\in\Lambda_L$ satisfies
$\abs{x^*-a}\le1/L$; then $a$ and $x^*$ lie in $[-1/2,1/2]$, where
$\abs{\Phi'(u)}\le\beta/2+\artanh(1/2)\le2$ (note $\beta=f(a)\le f(1/4)<2$
and $\artanh(1/2)=\frac12\log3<1$).  Hence $L\Phi(x^*)\ge L\Phi(a)-2$ and
$\sum_{x\in\Lambda_L}w(x)\ge w(x^*)\ge e^{L\Phi(a)-2}/(L+1)$.  If
$\abs{\abs x-a}>\delta$, then
$\abs{x^2-a^2}=\abs{\abs x-a}\,(\abs x+a)>\delta a$, and
\eqref{eq:asym-entropy} gives $w(x)\le e^{L\Phi(a)-La^2\delta^2/12}$.  There
are at most $L+1$ such points, and dividing by the lower bound for the total
weight gives \eqref{eq:asym-cw-tail}.
\end{proof}

\begin{lemma}[Sampling without replacement]\label{lem:asym-urn}
Let a finite family of blocks of $L$ sites each carry random spins, the blocks
being independent, and the configuration of each block being uniformly
distributed among the configurations with a prescribed number of $+1$ spins.
Let $P,Q$ be disjoint sets of sites with $\abs{P\cup Q}\le4$, and put
$\xi_P=\prod_{p\in P}\sigma_p$, $\xi_Q=\prod_{p\in Q}\sigma_p$.  Then
$\abs{\asyCov(\xi_P,\xi_Q)}\le36/L$.
\end{lemma}

\begin{proof}
In one block, a uniform configuration with a prescribed number of $+1$ spins
is a uniformly random arrangement of a fixed multiset of $L$ signs, so the
spins at $r$ prescribed distinct sites are distributed as $r$ draws without
replacement from that multiset.  Compare with $r$ draws with replacement,
i.e.\ with indices $I_1,\dots,I_r$ independent and uniform in the block:
conditionally on the indices being distinct, the two laws agree, so their
total variation distance is at most the probability $\binom r2/L$ that two
indices coincide.  Doing this independently in each block, the joint law of
the spins on $P\cup Q$ is within total variation distance
$\sum_b\binom{r_b}2/L\le\binom42/L=6/L$ of a law under which they are
independent, $r_b$ denoting the number of sites of $P\cup Q$ in block $b$.
Under the latter law $\xi_P$ and $\xi_Q$ are functions of disjoint sets of
independent variables, so their covariance vanishes.  Since $\xi_P$,
$\xi_Q$, $\xi_P\xi_Q$ take values in $\{\pm1\}$, each of their expectations
changes by at most twice the total variation distance, so the covariance
changes by at most $2\cdot\frac6L+2\cdot\frac6L+2\cdot\frac6L=\frac{36}L$.
\end{proof}

\subsection{Regular graphs: the limit of the partition function}
\label{sec:asym-regular-limit}

For a graph $X$, positive integers $(\ell_e)_{e\in E(X)}$ and a vertex $v$ we
write $d_v=\sum_{e\ni v}\ell_e$ (each edge at $v$ counted once; there are no
loops).

\begin{proposition}\label{prop:asym-regular-limit}
Let $X$ be a graph with $n\ge1$ vertices and couplings $\bJ\in(0,\infty)^{E(X)}$.
For every sufficiently large even $L$ let positive integers
$\ell_e=\ell_e(L)$ be given such that
\[
  J'_e:=\beta_La_L^2\,\ell_e\longrightarrow J_e\qquad(L\to\infty)
\]
for every edge $e$, and $d_v\le L-1$ for every vertex $v$.  Let $X_L$ be a
graph with vertex set $V(X)\times\Z/L\Z$, all of whose edges carry the
coupling $j_L$, such that, writing $B_v=\{v\}\times\Z/L\Z$ for the
\emph{block} of $v$:
\begin{enumerate}[label=\textup{(\alph*)}]
\item for each $v$, the edges with both ends in $B_v$ are those of the complete
  graph on $B_v$ with $d_v$ pairwise disjoint perfect matchings of $B_v$
  removed;
\item the remaining edges are, for each edge $e$ of $X$ with ends $v,w$, the
  edges of $\ell_e$ perfect matchings between $B_v$ and $B_w$ (counted with
  multiplicity), and no others.
\end{enumerate}
Let $B_L=\sum_{\sigma\in\{\pm1\}^L}\exp\bigl(j_L\sum_{1\le k<k'\le L}
\sigma_k\sigma_{k'}\bigr)$ and $c_{X,L}=\exp\bigl(-\sum_{e}J'_e\bigr)$.  Then,
uniformly on compact subsets of $\C$,
\begin{equation}\label{eq:asym-regular-limit}
  \frac{\ZZ_{X_L}\bigl(\frac{s}{a_LL}\ones\bigr)}{B_L^{\,n}\,c_{X,L}}
  \longrightarrow 2^{-n}\ZZ_X(s\ones),
\end{equation}
where $\ZZ_X$ is taken with the couplings $\bJ$.  Consequently
$a_LL\,\tz_{X_L}\to\tz_X$ as $L\to\infty$ through the even integers.
\end{proposition}

\begin{proof}
Write $a=a_L$, $\beta=\beta_L$, $\delta=L^{-1/8}$, $S=\sum_e\ell_e$ and
$\Gamma=\sum_e(J_e+1)$.  We take $L$ so large that $\log\log L\ge16$ (so
$a\le1/4$ and $1/a\le\log\log L$), $\delta<a$, and $\abs{J'_e-J_e}\le1$ for
all $e$.  Then $\beta\le2$, $d_v\le S$ for all $v$,
\begin{equation}\label{eq:asym-S-bound}
  \beta S=a^{-2}\sum_eJ'_e\le\Gamma\log\log L,
  \qquad c_{X,L}\ge e^{-\Gamma}.
\end{equation}
Fix $R>0$; all estimates below are uniform in $\abs s\le R$.

\emph{Decomposition.}  Let $E_{\mathrm{full}}$ be the set of all pairs of
distinct sites in a common block, $E_{\mathrm{rem}}$ the multiset of edges of
the removed matchings in (a), and $E_{\mathrm{out}}$ the multiset of edges in
(b).  The edges of $X_L$ inside blocks are
$E_{\mathrm{full}}\setminus E_{\mathrm{rem}}$.  With
\[
  Y(\sigma)=\sum_{pp'\in E_{\mathrm{out}}}\sigma_p\sigma_{p'}
  -\sum_{pp'\in E_{\mathrm{rem}}}\sigma_p\sigma_{p'}
\]
we get
\begin{equation}\label{eq:asym-decomposition}
  \ZZ_{X_L}\bigl(\tfrac{s}{aL}\ones\bigr)
  =B_L^{\,n}\,\asyE\Bigl[\exp\Bigl(j_LY+\frac sa\sum_vx_v\Bigr)\Bigr],
\end{equation}
where $\asyE$ refers to the product over the $n$ blocks of the measures
$\propto\exp(j_L\sum_{k<k'}\sigma_{v,k}\sigma_{v,k'})$, and
$x_v=L^{-1}\sum_k\sigma_{v,k}$ is the magnetization of $B_v$; indeed
$\frac{s}{aL}\sum_{v,k}\sigma_{v,k}=\frac sa\sum_vx_v$.  Since
$\sum_{k<k'}\sigma_{v,k}\sigma_{v,k'}=(L^2x_v^2-L)/2$, the weight of a block
configuration is $e^{-\beta/2}e^{L\beta x_v^2/2}$, and there are $\binom Lk$
configurations with $x_v=2k/L-1$.  Hence under $\asyP$ the $x_v$ are
independent with the law of Lemma~\ref{lem:asym-curie-weiss}, and
conditionally on $\mathbf x=(x_v)_v$ the blocks are independent and each is
uniform among the configurations with the given magnetization.

\emph{Conditional mean.}  For sites $p\in B_v$, $p'\in B_w$ with $v\ne w$,
conditional independence and exchangeability give
$\asyE[\sigma_p\sigma_{p'}\mid\mathbf x]=x_vx_w$; a perfect matching between
$B_v$ and $B_w$ therefore contributes $Lx_vx_w$.  For two distinct sites of
$B_v$, $\asyE[\sigma_p\sigma_{p'}\mid\mathbf x]=\frac{(Lx_v)^2-L}{L(L-1)}
=\frac{Lx_v^2-1}{L-1}$, by averaging
$\sum_{k\ne k'}\sigma_{v,k}\sigma_{v,k'}=(Lx_v)^2-L$ over the $L(L-1)$ ordered
pairs; the removed matchings in $B_v$ have $d_vL/2$ edges.  Since $j_LL=\beta$,
\begin{equation}\label{eq:asym-conditional-mean}
  j_L\,\asyE[Y\mid\mathbf x]
  =\beta\sum_{e=vw}\ell_e\,x_vx_w-\frac\beta2\sum_vd_v\,\frac{Lx_v^2-1}{L-1}.
\end{equation}

\emph{Conditional variance.}  Write $Y=\sum_{f\in F}\pm\xi_f$, where $F$ is
the multiset $E_{\mathrm{out}}\cup E_{\mathrm{rem}}$ and $\xi_f$ is the product
of the two spins of $f$.  Then $\abs F=LS+\frac L2\sum_vd_v=2LS$, and each site
of $B_v$ lies in exactly $2d_v\le2S$ members of $F$.  In
$\asyVar(Y\mid\mathbf x)\le\sum_{f,f'\in F}\abs{\asyCov(\xi_f,\xi_{f'}\mid
\mathbf x)}$, the ordered pairs sharing a site number at most
$nL(2S)^2$ and contribute at most $1$ each; the other pairs number at most
$\abs F^2=4L^2S^2$ and contribute at most $36/L$ each by
Lemma~\ref{lem:asym-urn}, applied conditionally on $\mathbf x$.  Hence
\begin{equation}\label{eq:asym-variance}
  \asyVar(Y\mid\mathbf x)\le(4n+144)\,LS^2 .
\end{equation}

\emph{Replacing $Y$ by its conditional mean.}  Put
$\Psi=\exp(\frac sa\sum_vx_v)$, $W=e^{j_LY}\Psi$ and
$\widetilde W=e^{j_L\asyE[Y\mid\mathbf x]}\Psi$.  We have
$\abs\Psi\le e^{nR/a}$, and $\abs{j_LY}$, $\abs{j_L\asyE[Y\mid\mathbf x]}$ are
at most $j_L\abs F=2\beta S$.  From $\abs{e^A-e^B}\le
e^{\max(\abs A,\abs B)}\abs{A-B}$ for real $A,B$, conditional Cauchy--Schwarz,
\eqref{eq:asym-variance} and \eqref{eq:asym-S-bound},
\begin{equation}\label{eq:asym-replacement}
  \asyE\abs{W-\widetilde W}
  \le e^{nR/a+2\beta S}\,\frac\beta L\,
  \asyE\bigl[\asyVar(Y\mid\mathbf x)^{1/2}\bigr]
  \le\sqrt{4n+144}\;\Gamma\log\log L\;(\log L)^{nR+2\Gamma}\,L^{-1/2},
\end{equation}
using $e^{nR/a}\le e^{nR\log\log L}=(\log L)^{nR}$ and $\beta S\le\Gamma\log\log L$.
The right side tends to $0$.

\emph{The bad event.}  Let $A$ be the event that
$\abs{\abs{x_v}-a}\le\delta$ for every $v$.  By
Lemma~\ref{lem:asym-curie-weiss},
$\asyP(A^c)\le ne^2(L+1)^2\exp(-L^{3/4}/(12\log\log L))$, since
$La^2\delta^2=L^{3/4}/\log\log L$.  As $\widetilde W$ is a function of
$\mathbf x$ with $\abs{\widetilde W}\le e^{2\beta S+nR/a}
\le(\log L)^{2\Gamma+nR}$,
\[
  \asyE\bigl[\abs{\widetilde W}\,\mathbf 1_{A^c}\bigr]
  \le(\log L)^{2\Gamma+nR}\,ne^2(L+1)^2e^{-L^{3/4}/(12\log\log L)}
  \longrightarrow0 .
\]

\emph{The good event.}  On $A$ we have $x_v\ne0$, as $\delta<a$; put
$\eta_v=\sgn x_v$.  Then $\abs{x_v-a\eta_v}\le\delta$, $\abs{x_v}\le2a$ and
$\abs{x_v^2-a^2}\le\delta(2a+\delta)\le3a\delta$.  Hence
$\abs{x_vx_w-a^2\eta_v\eta_w}\le\abs{x_v-a\eta_v}\abs{x_w}
+a\abs{x_w-a\eta_w}\le3a\delta$, and
$\bigl|\frac{Lx_v^2-1}{L-1}-a^2\bigr|\le\abs{x_v^2-a^2}
+\frac{1-x_v^2}{L-1}\le3a\delta+\frac1{L-1}$.  Since $\beta\ell_ea^2=J'_e$ and
$\frac{\beta a^2}2\sum_vd_v=\beta a^2S=\sum_eJ'_e$,
\eqref{eq:asym-conditional-mean} gives, on $A$,
\[
  j_L\,\asyE[Y\mid\mathbf x]=\sum_{e=vw}J'_e\eta_v\eta_w-\sum_eJ'_e+\epsilon_1,
  \qquad
  \abs{\epsilon_1}\le\sum_eJ'_e\Bigl(\frac{6\delta}a+\frac1{a^2(L-1)}\Bigr),
\]
and $\frac sa\sum_vx_v=s\sum_v\eta_v+\epsilon_2$ with
$\abs{\epsilon_2}\le nR\delta/a$.  Let
\[
  \Xi(\boldsymbol\eta)=\exp\Bigl(\sum_{e=vw}J'_e\eta_v\eta_w+s\sum_v\eta_v\Bigr),
  \qquad \boldsymbol\eta\in\{\pm1\}^{V(X)} .
\]
Then on $A$, $\widetilde W=c_{X,L}\,\Xi(\boldsymbol\eta)\,e^{\epsilon}$ with
$\epsilon=\epsilon_1+\epsilon_2$, and
$\abs{c_{X,L}\Xi(\boldsymbol\eta)}\le e^{-\sum J'_e}e^{\sum J'_e+nR}=e^{nR}$.
With $\kappa_L=\Gamma(6\delta/a+1/(a^2(L-1)))+nR\delta/a$, which tends to $0$
because $\delta/a=L^{-1/8}(\log\log L)^{1/2}$ and $a^{-2}=\log\log L$,
\begin{equation}\label{eq:asym-good-event}
  \bigl|\widetilde W-c_{X,L}\,\Xi(\boldsymbol\eta)\bigr|
  \le e^{nR}\kappa_Le^{\kappa_L}\qquad\text{on }A .
\end{equation}

\emph{Symmetry.}  The events
$\{\abs{\abs{x_v}-a}\le\delta\}$ are invariant under $x_v\mapsto-x_v$, the
$x_v$ are independent and symmetric, so conditionally on $A$ the signs
$\eta_v$ are independent and uniform on $\{\pm1\}$.  Therefore
\[
  \asyE\bigl[\Xi(\boldsymbol\eta)\mathbf 1_A\bigr]
  =\asyP(A)\,2^{-n}\sum_{\boldsymbol\eta}\Xi(\boldsymbol\eta)
  =\asyP(A)\,2^{-n}\ZZ_{X,\bJ'}(s\ones),
\]
where $\ZZ_{X,\bJ'}$ is the partition function of $X$ with couplings $\bJ'$.

\emph{Conclusion.}  Combining \eqref{eq:asym-decomposition},
\eqref{eq:asym-replacement}, the bad event and \eqref{eq:asym-good-event},
\[
  \Bigl|\frac{\ZZ_{X_L}(\frac s{aL}\ones)}{B_L^{\,n}}
  -c_{X,L}\,\asyP(A)\,2^{-n}\ZZ_{X,\bJ'}(s\ones)\Bigr|
  \le\asyE\abs{W-\widetilde W}+\asyE\bigl[\abs{\widetilde W}\mathbf 1_{A^c}\bigr]
  +e^{nR}\kappa_Le^{\kappa_L}\longrightarrow0 .
\]
Divide by $c_{X,L}\ge e^{-\Gamma}$.  Moreover $\asyP(A)\to1$, and
$\ZZ_{X,\bJ'}(s\ones)\to\ZZ_X(s\ones)$ uniformly on $\abs s\le R$, because both
are finite sums of the functions $e^{s\sum_v\eta_v}$, bounded by $e^{nR}$
there, with coefficients $e^{\sum_eJ'_e\eta_v\eta_w}\to e^{\sum_eJ_e\eta_v\eta_w}$.
This proves \eqref{eq:asym-regular-limit}.

For the last statement apply Lemma~\ref{lem:equiv-hurwitz} to the left side
of \eqref{eq:asym-regular-limit} as a function of $s$.  Its zeros lie on the
imaginary axis by Corollary~\ref{cor:real-zeros}, and by
\eqref{eq:asym-tau-scaling} its value of $\tau$ is $a_LL\,\tz_{X_L}$.  The
limit $2^{-n}\ZZ_X(s\ones)$ is positive at $s=0$ and has
$\tau=\tz_X<\infty$.
\end{proof}

\subsection{Regular graphs: the construction}\label{sec:asym-regular-construction}

\begin{lemma}\label{lem:asym-regular-construction}
Let $G$ be a connected graph with couplings $\bJ\in(0,\infty)^E$.  There is
$L_1=L_1(G,\bJ)$ such that for every even $L\ge L_1$ and every $m$-sheeted
cover $\cov\colon H\to G$ (connected or not) there are graphs $G_L$, $H_L$ and
a map $\cov_L\colon H_L\to G_L$ with the following properties.
\begin{enumerate}[label=\textup{(\arabic*)}]
\item $G_L$ and $H_L$ are simple and $(L-1)$-regular, and all their edges
  carry the coupling $j_L$.
\item $\cov_L$ is an $m$-sheeted cover, and the couplings of $H_L$ are the
  pulled-back ones.
\item The connected components of $H_L$ correspond bijectively to those of
  $H$; in particular $G_L$ is connected, and $H_L$ is connected if and only if
  $H$ is.
\item With $\ell_e=\ell_e(L)$ the nearest integer to $J_e/(\beta_La_L^2)$ (the
  smaller one in case of a tie), $G_L$ satisfies the hypotheses of
  Proposition~\ref{prop:asym-regular-limit} for $X=G$, and $H_L$ satisfies them
  for $X=H$ with the pulled-back couplings and the integers
  $\ell_{\tilde e}=\ell_{\cov(\tilde e)}$.
\end{enumerate}
\end{lemma}

\begin{proof}
Write $a=a_L$, $\beta=\beta_L$.  Since $\beta a^2=a\artanh(a)\to0$, we have
$\ell_e\to\infty$ and $\abs{\beta a^2\ell_e-J_e}\le\beta a^2/2\to0$, and
$S=\sum_e\ell_e\le\sum_e\bigl(J_e/(\beta a^2)+1\bigr)
\le\log\log L\sum_e(J_e+1)$ as $\beta a^2\ge a^2$.  Choose $L_1$ so that for
even $L\ge L_1$ every $\ell_e\ge1$ and $S\le L/2-1$.  It depends only on
$(G,\bJ)$.  Then $d_v\le S\le L/2-1$ for every vertex.

\emph{Shifts.}  For each unordered pair $\{u,v\}$ of vertices of $G$ joined by
at least one edge, fix an orientation $(u,v)$ and choose residues
$c_{e,i}\in\Z/L\Z$, for the edges $e$ joining $u$ and $v$ and $1\le i\le\ell_e$,
that are pairwise distinct; this is possible since their number is at most
$S\le L$.

\emph{A one-factorization.}  Identify $\Z/L\Z$ with $\{\infty\}\cup\Z/(L-1)\Z$
by a fixed bijection.  For $r\in\Z/(L-1)\Z$ let
$M_r=\bigl\{\{\infty,r\}\bigr\}\cup\bigl\{\{r-i,r+i\}:1\le i\le\frac{L-2}2\bigr\}$.
Since $L-1$ is odd, the nonzero residues are $\pm1,\dots,\pm\frac{L-2}2$, so
$M_r$ is a perfect matching.  A pair $\{y,y'\}$ of distinct residues lies in
$M_r$ exactly for $r=(y+y')/2$, which is well defined because $2$ is
invertible modulo $L-1$, and differs from $y$ and $y'$; the pair
$\{\infty,y\}$ lies only in $M_y$.  Thus the $L-1$ matchings $M_r$ partition
the edges of the complete graph on $\Z/L\Z$.

\emph{The base graph.}  $G_L$ has vertex set $V\times\Z/L\Z$.  Inside the
block $B_v$ it has the edges of the complete graph with $d_v$ of the matchings
$M_r$ removed (the same ones for all blocks with the same $d_v$, say
$M_1,\dots,M_{d_v}$).  For each edge $e$ joining $u$ and $v$, with the chosen
orientation $(u,v)$, and each $1\le i\le\ell_e$, it has the edges
$(u,k)(v,k+c_{e,i})$, $k\in\Z/L\Z$, which form a perfect matching between
$B_u$ and $B_v$.

\emph{The cover.}  $H_L$ has vertex set $V(H)\times\Z/L\Z$.  Inside the block
$B_x$ of $x\in V(H)$ it has the edges $(x,k)(x,k')$ for which
$(\cov(x),k)(\cov(x),k')$ is an edge of $G_L$.  For each edge $\tilde e$ of $H$
over an edge $e$ joining $u$ and $v$, with orientation $(u,v)$, let $x,y$ be its
ends over $u,v$ (they are distinct as $u\ne v$); for $1\le i\le\ell_e$ it has
the edges $(x,k)(y,k+c_{e,i})$.  Define $\cov_L(x,k)=(\cov(x),k)$ on vertices,
and send each edge to the edge of $G_L$ written with the same $k$, $c_{e,i}$
and the images of its ends.

\emph{Verification of (1), (2), (4).}  At a vertex $(x,k)$ of $H_L$ the edges
inside $B_x$ correspond bijectively to those at $(\cov(x),k)$ inside
$B_{\cov(x)}$.  The other edges at $(x,k)$ correspond to the pairs
$(\tilde e,i)$ with $\tilde e\ni x$ and $1\le i\le\ell_{\cov(\tilde e)}$, each
pair giving exactly one edge (to $(y,k+c)$ if $x$ is the end over $u$, from
$(y,k-c)$ otherwise), and these pairs correspond bijectively to the pairs
$(e,i)$ with $e\ni\cov(x)$, because $\cov$ is a bijection from the edges at $x$
onto those at $\cov(x)$.  So $\cov_L$ is a cover, with fibres
$\cov^{-1}(v)\times\{k\}$ of size $m$, and couplings are pulled back since all
are $j_L$.  The degree of $(x,k)$ is $(L-1-d_x)+d_x=L-1$, where
$d_x=\sum_{\tilde e\ni x}\ell_{\cov(\tilde e)}=d_{\cov(x)}$.

$H_L$ is simple: edges inside blocks are distinct pairs, an edge inside a block
never joins the same pair as an edge between blocks, and if two edges between
blocks join $(x,k)$ and $(y,k')$, they come from edges $\tilde e,\tilde e'$ of
$H$ joining $x$ and $y$, over edges $e,e'$ joining $u=\cov(x)$ and $v=\cov(y)$;
both are written with the same orientation of $\{u,v\}$, so
$\pm(k'-k)=c_{e,i}=c_{e',i'}$ with the same sign, whence $(e,i)=(e',i')$, and
$\tilde e=\tilde e'$ because $x$ carries only one lift of $e$.  Taking
$H=G$ shows the same for $G_L$.  Hypotheses (a) and (b) of
Proposition~\ref{prop:asym-regular-limit} hold by construction (the shift
$k\mapsto k+c$ is a bijection), $d_v\le L-1$, and
$\beta a^2\ell_e\to J_e$; for $H$ the pulled-back couplings are
$J_{\cov(\tilde e)}=\lim\beta a^2\ell_{\tilde e}$.

\emph{Verification of (3).}  Each block has internal degree
$L-1-d_x\ge L/2$, so two nonadjacent sites of a block have more than
$L-2$ neighbours in total among the other $L-2$ sites of the block, hence a
common neighbour; thus each block is connected.  If $x,y$ are adjacent in $H$,
then since $\ell\ge1$ some edge joins $B_x$ and $B_y$.  Conversely edges of
$H_L$ join $B_x$ and $B_y$ only if $x=y$ or $x,y$ are adjacent in $H$.  Hence
the components of $H_L$ are the unions of the blocks over the components of
$H$.
\end{proof}

\subsection{Proof of Theorem~\ref{thm:asym-regular}}\label{sec:asym-regular-proof}

Fix $m\ge2$.

Assume \textup{(C$_m^{\mathrm{conn}}$)}, and let $\varepsilon>0$; put $L_0=16$.
For even $L\ge16$, a graph $G'$ in the class of \textup{(R$_m$)} is a
connected graph with positive couplings and $H'\to G'$ is a connected
$m$-sheeted cover with the pulled-back couplings.  Hence
$\tz_{H'}\le\tz_{G'}\le(1+\varepsilon)\tz_{G'}$.

Conversely assume \textup{(R$_m$)}, and suppose that
\textup{(C$_m^{\mathrm{conn}}$)} fails: there are a connected graph $G$,
couplings $\bJ\in(0,\infty)^E$ and a connected $m$-sheeted cover $H\to G$ with
$\tz_H>\tz_G$.  Put $\rho=\tz_H/\tz_G>1$ and $\varepsilon=(\rho-1)/2$, and let
$L_0(m,\varepsilon)$ be as in \textup{(R$_m$)}.  For even
$L\ge\max(L_0,L_1(G,\bJ))$, Lemma~\ref{lem:asym-regular-construction} gives a
connected simple $(L-1)$-regular graph $G_L$ with all couplings $j_L$ and a
connected $m$-sheeted cover $H_L\to G_L$ with the pulled-back couplings.  By
\textup{(R$_m$)}, $a_LL\,\tz_{H_L}\le(1+\varepsilon)\,a_LL\,\tz_{G_L}$.  By
Proposition~\ref{prop:asym-regular-limit}, applied to $X=G$ and to $X=H$ with
the integers of Lemma~\ref{lem:asym-regular-construction}(4), the two sides
tend to $\tz_H$ and $(1+\varepsilon)\tz_G$.  Hence
$\tz_H\le(1+\varepsilon)\tz_G<\rho\,\tz_G=\tz_H$, a contradiction.

This proves the equivalence of \textup{(R$_m$)} and
\textup{(C$_m^{\mathrm{conn}}$)} for each $m\ge2$.  The statement about (i)
follows from Lemma~\ref{lem:asym-connected}(c).
\qed

\subsection{Two paths: the limit of the partition function}
\label{sec:asym-two-paths-limit}

\begin{proposition}\label{prop:asym-two-paths-limit}
Let $W$ be a graph with $n\ge1$ vertices and couplings
$(J_f)_{f\in E(W)}$, $J_f>0$.  For an integer $q\ge1$ let $K_q=2\log(q+1)$ and
let $W_q$ be a graph with vertex set $V(W)\times\{1,\dots,3q\}$ whose edges are
the following:
\begin{enumerate}[label=\textup{(\alph*)}]
\item for each $w\in V(W)$ the edges $(w,p)(w,p+1)$, $1\le p<3q$, with
  coupling $K_q$; we call $I_w=\{w\}\times\{1,\dots,3q\}$ the \emph{segment}
  of $w$;
\item at most $n$ further edges, each joining two different segments, with
  coupling $1/(q+1)$;
\item for each edge $f$ of $W$ with ends $w,u$, exactly $q$ edges, each
  joining a vertex of $I_w$ to a vertex of $I_u$, with coupling $J_f/q$.
\end{enumerate}
Let $Q_q=2(2\cosh K_q)^{3q-1}$.  Then for every $R>0$ there is $C=C(W,\bJ,R)$
such that
\begin{equation}\label{eq:asym-two-paths-limit}
  \Bigl|\frac{\ZZ_{W_q}\bigl(\frac{s}{3q}\ones\bigr)}{Q_q^{\,n}}
  -2^{-n}\ZZ_W(s\ones)\Bigr|\le\frac Cq
  \qquad(\abs s\le R,\ q\ge1).
\end{equation}
Consequently $3q\,\tz_{W_q}\to\tz_W$ as $q\to\infty$.
\end{proposition}

\begin{proof}
Let $\asyE$ refer to the product over $w\in V(W)$ of the Ising measures on the
paths $I_w$ with couplings $K_q$ and free ends; the partition function of each
is $Q_q$, as one sees by passing to the variables $\sigma_{w,1}$ and
$b_p=\sigma_{w,p}\sigma_{w,p+1}$.  In these variables $\sigma_{w,1}$ is uniform
and the $b_p$ are independent, with
$\asyP(b_p=-1)=e^{-K_q}/(2\cosh K_q)=1/(1+(q+1)^4)$.  Then
\[
  \frac{\ZZ_{W_q}(\frac s{3q}\ones)}{Q_q^{\,n}}=\asyE[V],\qquad
  V=\exp\Bigl(\frac1{q+1}\sum_{\textup{(b)}}\sigma\sigma'
  +\sum_f\frac{J_f}q\sum_{\textup{(c)},f}\sigma\sigma'
  +\frac s{3q}\sum_{w,p}\sigma_{w,p}\Bigr),
\]
where the sums run over the edges of type (b) and the $q$ edges of type (c)
belonging to $f$.  For $\abs s\le R$, always
$\abs V\le\exp(n+\sum_fJ_f+nR)=:M$, since there are $3qn$ spins.

Let $A$ be the event that every segment is constant, i.e.\ all $b_p=+1$.  By
a union bound $\asyP(A^c)\le n(3q-1)/(1+(q+1)^4)\le3n/q^3$.  On $A$ let
$\eta_w$ be the common value of the spins of $I_w$.  Then each $f$ contributes
exactly $J_f\eta_w\eta_u$, the field term equals $s\sum_w\eta_w$, and the
type (b) term $\theta$ satisfies $\abs\theta\le n/(q+1)$.  With
$\Xi(\boldsymbol\eta)=\exp\bigl(\sum_{f=wu}J_f\eta_w\eta_u+s\sum_w\eta_w\bigr)$,
$\abs\Xi\le e^{\sum_fJ_f+nR}$, we get on $A$
\[
  \abs{V-\Xi(\boldsymbol\eta)}=\abs{\Xi(\boldsymbol\eta)}\abs{e^\theta-1}
  \le e^{\sum_fJ_f+nR}\,\frac n{q+1}\,e^{n}.
\]
Each path measure and the event that its segment is constant are invariant
under reversing all spins of the segment, and the segments are independent;
so conditionally on $A$ the $\eta_w$ are independent and uniform, and
$\asyE[\Xi(\boldsymbol\eta)\mathbf 1_A]=\asyP(A)2^{-n}\ZZ_W(s\ones)$.  Hence
\[
  \bigl|\asyE[V]-2^{-n}\ZZ_W(s\ones)\bigr|
  \le M\asyP(A^c)+\frac{nMe^{n}}{q+1}+\asyP(A^c)\,e^{\sum_fJ_f+nR}
  \le\frac{3nM}{q^3}+\frac{nMe^n}{q}+\frac{3nM}{q^3},
\]
which gives \eqref{eq:asym-two-paths-limit}.  The last statement follows from
Lemma~\ref{lem:equiv-hurwitz}, Corollary~\ref{cor:real-zeros} and
\eqref{eq:asym-tau-scaling} with $\omega=3q$, as at the end of the proof of
Proposition~\ref{prop:asym-regular-limit}.
\end{proof}

\subsection{Two paths: the construction and the proof of
Theorem~\ref{thm:asym-two-paths}}\label{sec:asym-two-paths-proof}

\begin{lemma}\label{lem:asym-two-paths-construction}
Let $X$ be a simple bipartite cubic graph with bipartition $V(X)=A\sqcup B$,
in which every edge carries the coupling $\log2$, and let $D\to X$ be an
$m$-sheeted cover with the pulled-back couplings.  Then $\abs A=\abs B=:N\ge1$,
and for every $q\ge1$ there are $X_q\in\mathcal P_{q,N}$ and an $m$-sheeted
cover $D_q\to X_q$, trivial over the path edges, such that $X_q$ satisfies the
hypotheses of Proposition~\ref{prop:asym-two-paths-limit} for $W=X$ and $D_q$
satisfies them for $W=D$.
\end{lemma}

\begin{proof}
Counting edges from each side gives $3\abs A=\abs{E(X)}=3\abs B$, and $X$ is
nonempty, so $N\ge1$.  Enumerate $A=\{a_1,\dots,a_N\}$ and
$B=\{b_1,\dots,b_N\}$, and for each vertex $v$ enumerate its three edges as
$e_1(v),e_2(v),e_3(v)$; the position $p\in\{1,\dots,3q\}$ is \emph{assigned}
to $e_r(v)$ if $(r-1)q<p\le rq$.  For an edge $e$ with ends $a\in A$,
$b\in B$, let $\alpha_e(1)<\dots<\alpha_e(q)$ and
$\beta_e(1)<\dots<\beta_e(q)$ be the positions assigned to $e$ at $a$ and at
$b$.

\emph{The base.}  $X_q$ has vertex set $V(X)\times\{1,\dots,3q\}$.  Its first
path runs through
\[
  (a_1,1),\dots,(a_1,3q),(a_2,1),\dots,(a_N,3q)
\]
and its second through the vertices over $B$ in the same way.  Edges inside a
segment $\{v\}\times\{1,\dots,3q\}$ carry $2\log(q+1)$, and the $2(N-1)$
seams, which join $(a_k,3q)$ to $(a_{k+1},1)$ and $(b_k,3q)$ to $(b_{k+1},1)$,
carry $1/(q+1)$.  For each edge $e=ab$ and $1\le p\le q$ it has the matching
edge joining $(a,\alpha_e(p))$ and $(b,\beta_e(p))$, with coupling
$(\log2)/q$.  Each vertex
$(v,p)$ lies in exactly one matching edge, namely the one of the edge of $v$ to
which $p$ is assigned, so these edges form a perfect matching between the two
paths and $X_q\in\mathcal P_{q,N}$.

\emph{The cover.}  Identify each fibre of $D$ with $\{1,\dots,m\}$.  For an
edge $e=ab$ of $X$, the lifts of $e$ form a perfect matching between the fibres
over $a$ and $b$, since every vertex over $a$ or over $b$ carries exactly one
lift; let $\tau_e\in S_m$ be such that the lift at $(a,i)$ ends at
$(b,\tau_e(i))$.  $D_q$ has vertex set $V(X)\times\{1,\dots,3q\}\times
\{1,\dots,m\}$; for each $i$ it contains a copy of both paths of $X_q$
(including the seams) on the vertices with last coordinate $i$, and for each
edge $e=ab$, $1\le p\le q$ and $1\le i\le m$ the edge
$(a,\alpha_e(p),i)(b,\beta_e(p),\tau_e(i))$.  The map
$(v,p,i)\mapsto(v,p)$ is a cover: at $(v,p,i)$ the path edges lift within the
sheet $i$, and the unique matching edge at $(v,p)$ has exactly one lift at
$(v,p,i)$, ending in sheet $\tau_e(i)$ if $v=a$ and starting in sheet
$\tau_e^{-1}(i)$ if $v=b$.  All fibres have $m$ elements, the couplings are
pulled back, and by construction the cover is trivial over the path edges.

\emph{Hypotheses of Proposition~\ref{prop:asym-two-paths-limit}.}  For $W=X$
the segment of $v$ is $\{v\}\times\{1,\dots,3q\}$, there are $2(N-1)\le n=2N$
seams, and the $q$ matching edges of $e$ join the segments of the ends of $e$,
with coupling $(\log2)/q=J_e/q$.  For $W=D$ identify the vertex $(v,i)$ of
$D$ with the segment $\{v\}\times\{1,\dots,3q\}\times\{i\}$; there are
$2m(N-1)\le 2mN=\abs{V(D)}$ seams, and the edge of $D$ from $(a,i)$ to
$(b,\tau_e(i))$, which carries $\log2$, corresponds to the $q$ edges
$(a,\alpha_e(p),i)(b,\beta_e(p),\tau_e(i))$, each with coupling $(\log2)/q$,
joining the segments of its two ends.
\end{proof}

\begin{proof}[Proof of Theorem~\ref{thm:asym-two-paths}]
Fix $m\ge2$.

Assume \textup{(C$_m$)}, and let $\varepsilon>0$; put $q_0=1$.  Every
$G'\in\mathcal P_{q,N}$ is a connected graph with positive couplings, so
$\tz_{H'}\le\tz_{G'}\le(1+\varepsilon)\tz_{G'}$ for every $m$-sheeted cover
$H'\to G'$ with the pulled-back couplings.

Conversely assume \textup{(P$_m$)}, and suppose that \textup{(C$_m$)} fails.
We have $2\tanh(\log2)=6/5>1$, so Theorem~\ref{thm:cubic-main}, applied with
the coupling $\log2$ and the number of sheets fixed to $m$, yields a simple
bipartite cubic graph $X$ with all couplings equal to $\log2$ and an
$m$-sheeted cover $D\to X$ with the pulled-back couplings such that
$\tz_D>\tz_X$.  Put $\rho=\tz_D/\tz_X>1$ and $\varepsilon=(\rho-1)/2$, and let
$q_0=q_0(m,\varepsilon)$ be as in \textup{(P$_m$)}.  For $q\ge q_0$ let
$X_q\in\mathcal P_{q,N}$ and $D_q\to X_q$ be as in
Lemma~\ref{lem:asym-two-paths-construction}.  By \textup{(P$_m$)},
$3q\,\tz_{D_q}\le(1+\varepsilon)\,3q\,\tz_{X_q}$, and by
Proposition~\ref{prop:asym-two-paths-limit}, applied to $W=D$ and $W=X$, the
two sides tend to $\tz_D$ and $(1+\varepsilon)\tz_X$.  Hence
$\tz_D\le(1+\varepsilon)\tz_X<\tz_D$, a contradiction.

This proves the equivalence of \textup{(P$_m$)} and \textup{(C$_m$)} for each
$m\ge2$.  Since \textup{(C$_1$)} holds (Lemma~\ref{lem:asym-connected}(a)),
statement (ii) is equivalent to the weak inequality of
Conjecture~\ref{conj:main}.
\end{proof}

If the restricted statement in Theorem~\ref{thm:cubic-main} is formulated for
connected cubic base graphs only, the argument is unchanged: connectedness of
$X$ is not used, since $X_q$ is connected for every $X$.

\providecommand{\stcLT}{\textup{(LT)}}
\providecommand{\stcLTavg}{\textup{(LT-avg)}}
\providecommand{\stcLTzero}{\textup{(LT-0)}}
\providecommand{\stcLTp}{\textup{(LT$'$)}}

\section{Computer searches}\label{app:searches}

This appendix lists the inputs, methods and outcomes of the searches reported
in Section~\ref{sec:stronger}.  Every search concerns finitely many base
graphs, covers and couplings.  None of them found a counterexample, and none
of them is a proof of anything beyond the cases computed.

\subsection{Conventions}\label{app:searches-conventions}

\paragraph{Graphs.}
Multiple edges are allowed and there are no loops.  We use the following
names.  $\theta_k$ consists of two vertices joined by $k$ parallel edges.
$\Theta(\ell_1,\ell_2,\ell_3)$ consists of two vertices joined by three
internally disjoint paths of lengths $\ell_1,\ell_2,\ell_3$.  A \emph{doubled}
edge is a pair of parallel edges.  The \emph{dumbbell} is the path with three
edges whose first and last edges are doubled; $D_2$ and $D_3$ are the paths
with two and three edges, all of them doubled.  $W_n$ is the wheel with $n$
spokes, the \emph{prism} is the triangular prism, and the \emph{octahedron} is
$K_{2,2,2}$.  A base ``with a pendant vertex'' or ``with a hanging vertex''
has one extra vertex joined to one, respectively two, vertices of the named
graph.  The exact edge lists of all bases are fixed in the programs used.

\paragraph{Covers.}
Covers are described as in Section~\ref{sec:setup-covers}: the edges of a
fixed spanning tree carry the identity, and every other edge carries a
permutation of the sheets.  Two such families of permutations that differ by
a simultaneous conjugation give isomorphic covers; where covers were
enumerated, one representative of each class was taken.  Automorphisms of the
base were not factored out.  Only connected covers were analysed (except in
the cumulant search, where disconnected covers were allowed and roots in a
one-sheeted component, for which equality is known, were skipped).  A
two-sheeted cover is given by signs $\epsilon_e\in\{\pm1\}$, and a cycle of
$G$ is \emph{negative} if the product of the signs along it is $-1$.  When the
number of classes exceeded a fixed limit, a sample was drawn with a fixed
random seed.

\paragraph{Couplings.}
Couplings are given either by $\tanh J_e$ or by $b_e=e^{-2J_e}$, always
rational in the exact computations.  We say which parametrization is used in
each search.

\paragraph{Exact zero counts.}
After multiplying the edge weights $b_e$ by a common denominator, the activity
polynomials $\xi_H(z)$, $\xi_G(z)$ and $\Xi_H^{[x]}(z)$ of
Section~\ref{sec:stronger} have integer coefficients.  A palindromic
polynomial of degree $2d$ with all zeros on the unit circle, after removal of
the factors $z\pm1$, is $z^d L(z+1/z)$ for a polynomial $L$ with all roots in
$(-2,2)$, and a zero $e^{i\theta}$ corresponds to the root $y=2\cos\theta$ of
$L$.  That all roots lie in $(-2,2)$ was checked in every case.  The point
$y_G=2\cos2\tz_G$ is the largest root of $L$ for $\xi_G$; it was isolated in a
rational interval, which was bisected until the polynomial being counted had
no root in it other than, possibly, $y_G$ itself (detected through a greatest
common divisor).  Roots in an interval were then counted with multiplicity by
Sturm sequences applied to the square-free factors.  In this way the number
of zeros on the arcs $\{e^{i\theta}:0<\theta<2\tz_G\}$ and
$\{e^{i\theta}:0<\theta\le2\tz_G\}$ is computed exactly.  For
$\Xi_H^{[x]}$ the factor $z-1$ is removed first
(Proposition~\ref{prop:stronger-phase}(ii)).

\subsection{The pinned phase}\label{app:searches-phase}

The pinned-phase searches test Conjecture~\ref{conj:stronger-phase} at every
vertex of every cover.  The margin is
$\delta_x=\psi_{H,x}(\tz_G)/\pi-1$, and $N_F$ denotes the number of zeros of
$t\mapsto\ZZ_H(it\ones)$ in $(0,\tz_G)$; $N_F\ge1$ means $\tz_H<\tz_G$.

\paragraph{Small bases (exact).}
Thirteen bases with at most five vertices: $\theta_3$, $\theta_4$, the
triangle with all edges doubled, the triangle with two of its edges doubled,
$C_4$ with a chord, $C_4$ with two opposite edges doubled, $C_5$ with two chords from one vertex, $K_4$,
$K_{2,3}$, $D_2$, $D_3$, the dumbbell, and two triangles sharing a vertex.
Weights $b_e$ are drawn independently from
$\{1/25,1/10,2/10,\dots,9/10,24/25\}$.  In addition, $981$ two-sheeted covers
with all negative edges at one vertex $v$ ($810$ of them connected) were used
to check Proposition~\ref{prop:stronger-phase-two}(ii) and the corresponding
polynomial identity; equality held at all $1620$ lifts of $v$.

\paragraph{Families aimed at a violation (exact).}
Rows A--G of Table~\ref{tab:searches-phase}.  A: covers next to the equality
case of Proposition~\ref{prop:stronger-phase-two}, a component with all
negative cycles through one vertex being joined by an edge with $b=1-\varepsilon$,
$\varepsilon=10^{-1},\dots,10^{-5}$, to a component with other negative cycles.
B: two-sheeted covers with two vertex-disjoint negative cycles, with $20$
weight vectors each, together with $108$ local minimizers of the margin from
earlier floating-point searches, rounded to rationals with denominators at
most $10^6$ (the rounded points, not the original ones, were decided).
C: simple bases with six to ten vertices (two triangles joined by one or two
edges, the prism, a necklace of three cycles, the cube, the Petersen graph)
and signs with two disjoint negative cycles.  D: nearly trivial three- and
four-sheeted covers, in which transpositions sit on two or three edges whose
weights are $1-\varepsilon$, $\varepsilon$ down to $10^{-8}$.  E: the five
smallest three-sheeted examples found by earlier floating-point searches.
F: pendant vertices with $b\in\{1/2,99/100,9999/10000\}$ on $\theta_3$, $K_4$
and the cycle $C_4$ with two doubled edges.  G: ladders, with up to six rungs
for two sheets and four rungs for three sheets.

\paragraph{Large cycle rank (exact zero counts, floating-point margins).}
Eighteen bases of cycle rank $5$ to $9$: $K_5$, the octahedron, $W_5$, $W_6$,
$K_{3,4}$, $K_{3,3}$ plus an edge, the prism plus one or two edges; $\theta_6$,
the triangle with all edges tripled, $C_4$ with all edges doubled and a
chord, $K_4$ with all edges doubled, $K_4$ with two opposite edges doubled;
$K_5$ and $W_5$ with a pendant vertex; and $K_5$, $K_{3,3}$ plus an edge and the
prism with a hanging vertex.  For four and five sheets the small bases
$\theta_4$, $\theta_5$, the triangle with doubled edges, $K_4$ and the cycle
$C_4$ with two doubled edges were added.  Couplings are given by $\tanh J_e$;
for each base eleven patterns were used: uniform $\tanh J_e=3/10,1/2,7/10,9/10$;
two random vectors from $\{3/10,\dots,9/10\}$; a single edge (the first or
the last) at $1/100$ and the others at $7/10$; a single edge (the first or the
last) at $999/1000$ and the others at $1/2$;
and the edges carrying a nonidentity permutation at $1/20$, the others at
$7/10$.  The values of $\tz_G/\pi$ ranged from about $0.08$ to $0.31$, so that
$\tz_G<\pi/4$ for nearly all of them.  Three-sheeted covers were taken from
$S_3$ (including irregular covers) and from $\Z/3$; at most $1500$ classes
per base and pattern were used, and all classes for seven of the bases.  All
connected two-sheeted covers were used.  Four- and five-sheeted covers were
sampled.

For every cover the number $N_F$ was computed exactly, together with the
answer to the question whether $\ZZ_H(i\tz_G\ones)=0$.  If
$\ZZ_H(i\tz_G\ones)=0$, then $\tz_G$ is the $(N_F+1)$-st positive zero of
the connected cover $H$, and $\psi_{H,x}(\tz_G)=(N_F+\frac12)\pi$ at every vertex
by Lemma~\ref{lem:setup-pinned-phase}(ii); this happened for $7493$ covers,
all with $N_F\ge1$, so that $\delta_x\ge\frac12$ for them.  Otherwise, if
$N_F\ge2$, then $\psi_{H,x}(\tz_G)>3\pi/2$ at every vertex by the same lemma,
and if $N_F\le1$, the phase lies in the open interval
$((N_F-\frac12)\pi,(N_F+\frac12)\pi)$, and its value was computed in floating
point on this branch.  A vertex was decided exactly by counting the zeros of
$\Xi_H^{[x]}$ whenever its floating-point margin was below $10^{-2}$ or its
phase did not fit the branch; otherwise the margin exceeds the floating-point
error (which we estimate to be of order $10^{-12}$) by many orders of
magnitude, but this was not
certified by interval arithmetic.  In the scan, $141{,}408$ vertices were
decided exactly.  In addition, the $204$ covers (at most $21$ vertices) with
the smallest margins were decided exactly at every vertex and recomputed with
an independent implementation of the polynomials.

The row ``min.'' gives the result of $760$ local minimizations of
$\min_x\delta_x$, or of $\min_x(\psi_{H,x}(\tz_G)-\pi)/\tz_G$, over the
couplings (Nelder--Mead in the variables $\operatorname{logit}\tanh J_e$, with
$\tanh J_e$ in the boxes $[0.3,0.95]$, $[0.05,0.995]$ or $[0.001,0.999]$), on
nineteen pairs of a base and a number of sheets: $520$ runs with three
sheets on thirteen of the bases of cycle rank $5$ to $9$, and $240$ runs with
four and five sheets on the small bases $\theta_4$, $\theta_5$, the triangle
with doubled edges, $K_4$ and $C_4$ with two doubled edges, of cycle rank $3$
and $4$.  The evaluations during the
minimizations were in floating point; the end points were rounded to
rationals with denominator $10^6$ and decided exactly at every vertex.

\begin{table}[htbp]
\centering\small
\caption{Searches for Conjecture~\ref{conj:stronger-phase}.  ``Exact'' means
that the number of zeros of $\Xi_H^{[x]}$ on the arc
$0<\theta\le2\tz_G$ was counted in exact rational arithmetic at every vertex.
No violation was found in any row.}
\label{tab:searches-phase}
\begin{tabular}{@{}p{4.6cm}crrp{2.6cm}p{2.9cm}@{}}
\toprule
Search & Sheets & Covers & Vertices & Precision & Smallest margin $\delta_x$ \\
\midrule
Small bases, all covers & 2 & 204 & 1482 & exact & $0$ (at 726 vertices) \\
Small bases & 3 & 2342 & 23562 & exact & positive, no equality \\
Small bases, sampled & 4 & 353 & 3780 & exact & $0$ (at 1280 vertices) \\
\addlinespace
A: next to equality & 2 & 3450 & 43080 & exact & positive \\
B: off negative cycles, minimizers & 2 & 308 & 4118 & exact & positive \\
C: simple bases, 6--10 vertices & 2 & 206 & 3160 & exact & positive \\
D: nearly trivial covers & 3, 4 & 536 & 7092 & exact & $0$ (at 24 vertices, 4 sheets) \\
E: smallest examples & 3 & 5 & 69 & exact & $0.0925$ \\
F: pendant vertices & 2, 3 & 1331 & 18447 & exact & $0$ (at 360 vertices, 2 sheets) \\
G: ladders & 2, 3 & 193 & 3392 & exact & $0$ (at 552 vertices, 2 sheets) \\
\addlinespace
Cycle rank 5--9 & 2 & 17050 & 171006 & $N_F$ exact; see text & $0$ \\
Cycle rank 5--9 & 3 & 376211 & 6121467 & $N_F$ exact; see text & $0.2597$ \\
Cycle rank 3--9 (small bases added) & 4 & 64636 & 803264 & $N_F$ exact; see text & $0.6124$ (cycle rank $3$) \\
Cycle rank 3--9 (small bases added) & 5 & 24695 & 354750 & $N_F$ exact; see text & $1.201$ (cycle rank $3$) \\
Cycle rank $\ge5$, min.\ (520 runs) & 3 & 520 & --- & end points exact & $0.1870$ \\
Cycle rank 3, 4, min.\ (240 runs) & 4, 5 & 240 & --- & end points exact & $0.5106$, $1.058$ \\
\bottomrule
\end{tabular}
\end{table}

\paragraph{Where the margin is small.}
In the exact searches on small bases with two and three sheets, the
polynomial $\Xi_H^{[x]}/(z-1)$ had exactly one zero on the arc
$0<\theta\le2\tz_G$ at every vertex; with four sheets there were vertices with
two.  For two sheets, the $741$ pairs of a cover and a base vertex $v$ split
into $363$ pairs in which the cover is trivial over $G-v$, all with equality
at the lifts of $v$, and $378$ pairs without equality.  The smallest margin
for three sheets, $\delta_x=0.0924685$ with $\tz_G/\pi=0.0924628$, occurred in
row E for the prism with weights $b_e=3/10$ and a vertex hanging from two
adjacent vertices of the prism by edges with $b_e=1-10^{-6}$, at a lift of
the hanging vertex; this is the pendant-vertex picture of
Remark~\ref{rem:stronger-phase-margin}(iii).  In the scan on cycle rank $5$
to $9$ the smallest three-sheeted margin, $0.2597$, occurred at a lift of a
pendant vertex of $W_5$ attached by an edge with $\tanh J=1/100$, with
$\tz_G/\pi=0.0842$.  With all $\tanh J_e\in[0.3,0.95]$ the smallest
three-sheeted margin found by minimization was $0.406$, for $K_{3,4}$ with all
$\tanh J_e$ at the lower end $0.3$.  Equality (one zero exactly at $\theta=2\tz_G$) is allowed by
Conjecture~\ref{conj:stronger-phase}; it occurred in rows D, F and G and for
four-sheeted covers of small bases, and never for three sheets.

\paragraph{Not examined.}
Six or more sheets; covers with more than $24$ vertices; the ranges
$\tanh J_e<10^{-3}$ and $\tanh J_e>0.999$ in the search on large cycle rank;
the full set of three-sheeted covers from $S_3$ of $K_5$ (about $7800$
classes) and of the octahedron (about $4.7\times10^4$ classes); larger bases
such as the cube or the Petersen graph with three sheets.  The minimizations
are local, with three random starts and at most $300$ evaluations each.

\subsection{Rooted cumulants}\label{app:searches-cumulants}

The search tests \eqref{eq:stronger-cumulants} for $\abs A=4$ and $\abs A=6$,
and the repeated-mark form \eqref{eq:stronger-repeated} with four and six
marks.

\paragraph{Inputs.}
Nineteen bases: $\Theta(1,2,2)$, $\Theta(1,2,3)$, $\Theta(2,2,2)=K_{2,3}$,
$\Theta(1,3,3)$, $\Theta(2,2,3)$, $\Theta(2,3,3)$ (and $\Theta(3,3,3)$ in
the family scan), $D_3$, the triangle with all edges doubled and a triangle
with two, one and no extra parallel edges (repeated marks only), the
triangle with doubled edges and a pendant vertex, $K_4$, $K_4$ with two
parallel edges added, $W_4$, $K_{2,4}$, $K_{3,3}$, $K_{3,4}$, the prism, the
octahedron and $K_5$.  For two sheets all covers were used, for three sheets
all classes where they could be enumerated and a sample otherwise, and for
four and five sheets samples (uniform, cyclic, with one or two twisted edges,
and mixtures).  Couplings are given by $\tanh J_e$: uniform values in
$\{0.05,0.1,0.2,\dots,0.9,0.95,0.99\}$, random vectors in $[0.05,0.99]$ and in
$[0.3,0.7]$, one edge at $0.99$ with the others in $[0.05,0.4]$, and one edge
at $0.05$ with the others in $[0.6,0.99]$.

\paragraph{Method and precision.}
All moments $\avg{\sigma^S}_H$, $S\subseteq\cov^{-1}(B)$, were obtained from the
marginal distribution on $\cov^{-1}(B)$ by a Walsh--Hadamard transform, with
$B=V(G)$ when the cover has at most $18$ vertices and $B=A$ otherwise, and
cumulants by the partition formula.  The computations were in double
precision without interval control.  The sign rule of Theorem~\ref{thm:cjn}
was checked for every computed cumulant (no violation).  The kernel was
compared with an independent computation of the cumulants as coefficients of
the logarithm of a generating function with nilpotent variables, in exact
arithmetic on test cases.  The $130$ comparisons with the smallest ratios
(the minimum for every base, number of sheets and size of $A$, the smallest
ratios overall, and the best points of the minimizations with
$\tanh J_e\ge0.3$) were recomputed in exact rational arithmetic; all were
strict and agreed with the floating-point ratios.

\begin{table}[htbp]
\centering\small
\caption{Searches for Conjecture~\ref{conj:stronger-cumulants} and for the
repeated-mark form \eqref{eq:stronger-repeated}.  ``Ratio'' is the left side
of \eqref{eq:stronger-cumulants} (or \eqref{eq:stronger-repeated}) divided by
the right side.  No ratio below $1$ was found.}
\label{tab:searches-cumulants}
\begin{tabular}{@{}p{3.3cm}p{4.5cm}rp{3.6cm}@{}}
\toprule
Part & Inputs & Comparisons & Smallest ratio \\
\midrule
Grid & 19 bases, 2--5 sheets, 54692 pairs of a cover and couplings, $\tanh J_e\ge0.05$
 & 10759716 & four points $1+2.69\times10^{-6}$; six points $1+5.96\times10^{-4}$; repeated marks $1+1.98\times10^{-6}$ \\
\quad of which & distinct four points & 1839984 & \\
 & distinct six points & 160224 & \\
 & repeated marks, four / six & 7149984 / 1609524 & \\
\addlinespace
Couplings $\ge0.3$ & 3598 pairs, at most 3 sheets ($K_{3,4}$: 3 and 4 sheets), all $\tanh J_e\ge0.3$
 & 601638 & four points $1.0285$; six points $1.1448$; repeated marks $1.0313$; $K_{3,4}$ four points $1.5304$ \\
\addlinespace
Minimization & 244 coordinate descents over the couplings, boxes $[0.05,0.99]$ and $[0.3,0.99]$
 & --- & converged to the lower end of the box \\
\addlinespace
Theta family & $\Theta$ graphs with shortest cycle $3$ to $6$, uniform $\tanh J_e\in[0.3,0.9]$, all two-sheeted covers
 & 12096 & tends to $1$ as the shortest cycle grows \\
\bottomrule
\end{tabular}
\end{table}

\paragraph{Where the ratio is small.}
Over the full range the minimum occurred at uniform $\tanh J_e=0.05$: for four
distinct points at $\Theta(2,3,3)$ with two sheets ($1+2.69\times10^{-6}$,
exact), for six points at the same base ($1+5.96\times10^{-4}$), for repeated
marks at $D_3$ with the marks $(a,a,a,a)$ ($1+1.98\times10^{-6}$).  With all
$\tanh J_e\ge0.3$, the smallest four-point ratios were $1.0285$, $1.0480$ and
$1.0861$ for $\Theta(2,3,3)$, $\Theta(2,2,3)$ and $\Theta(1,3,3)$ with two
sheets.  For $K_{3,4}$ with three and four sheets, cyclic and noncyclic, and
the four vertices of degree three, the minimum over the full range was
$1+6.47\times10^{-4}$ and with $\tanh J_e\ge0.3$ it was $1.5304$.  At fixed
$\tanh J_e=0.3$, the four-point ratio for theta graphs with shortest cycle of
length $3,4,4,5,6$ was $1.375$, $1.172$, $1.048$, $1.028$, $1.012$.  Raising
the couplings increased the ratio in the examples examined (for
$\Theta(3,3,3)$: $1.012$, $1.275$, $3.15$, $7.39$ at $\tanh J_e=0.3,0.5,0.7,0.9$).

\paragraph{Not examined.}
Sets of eight or more points; six points for four or five sheets (on any
base) and for three sheets of $K_{3,4}$; more than five sheets; theta graphs with longer paths and the
Petersen graph with three or more sheets.  Most comparisons were not
certified, and the minimizations are local.

\subsection{Coefficients at infinite field}\label{app:searches-moments}

The search tests \stcLT{} at every vertex and, simultaneously, \stcLTavg,
\stcLTzero{} and \stcLTp{} (Section~\ref{sec:stronger-moments}).

\paragraph{Inputs.}
Eighteen bases: $\theta_3$, $\theta_4$, $D_2$, the triangle with one doubled
edge, the triangle with all edges doubled, $D_3$, the dumbbell, the dumbbell
with a pendant vertex, $C_4$, $C_4$ with a chord, $K_4$, $K_4$ with a pendant
vertex, $K_4$ with a pendant path of length two, $K_{2,3}$, two triangles
sharing a vertex, $K_5$, the prism and $K_{3,3}$.  Covers: for two sheets all
nontrivial classes; for three sheets all connected classes when the cycle rank
is at most three (a sample of $40$ when there are more) and $40$ random ones
otherwise; for
four sheets all $26$ classes when the cycle rank is at most two and $30$
otherwise; covers with at most $20$ vertices.  A cover is of \emph{star type}
if, after relabelling the sheets, all nonidentity permutations sit on the
edges at one vertex of the base and are equal; this was determined exactly.
Couplings are given by $b_e=e^{-2J_e}$.  For covers with at most $12$
vertices: uniform $b_e\in\{1,5,10,15,19\}/20$; $12$ random vectors from
$\{1,\dots,19\}/20$; $b_e=1/2$ except one edge at $1/100$ or $99/100$ (three
choices); and $(b_{\mathrm{tw}},b_{\mathrm{other}})$ for twisted and other
edges in $\{(95,5),(5,95),(99,50),(50,99),(1,50),(50,1)\}/100$.  For $13$ to
$20$ vertices: uniform $\{2,10,18\}/20$, three random vectors, and
$(19,1)/20$, $(1,19)/20$ on twisted and other edges.  Altogether
$b_e\in[1/100,99/100]$, that is, $J_e$ between about $0.005$ and $2.30$.

\paragraph{Method and precision.}
All computations used integers and exact rationals.  The polynomials $\xi_X$
and $N_{X,x}$ were computed by enumeration, the expansion in $w$ was obtained
by substituting the branch $z=z(w)$ of $w=4z/(1+z)^2$ with $z(0)=0$, and the
quotient was expanded exactly to order $80$ (order $200$ for $24$ covers).
The signs of the differences were decided by integer comparison.  As an
independent check, the coefficients were recomputed for test cases and for
the three most extreme examples (to order $12$) by a high-temperature
expansion that uses neither vertex subsets nor the substitution in $z$; the
results agreed as rational numbers.

\begin{table}[htbp]
\centering\small
\caption{Searches for Conjecture~\ref{conj:stronger-moments}.  All
comparisons are exact.  ``Cases'' counts pairs of a root and a coupling
vector.  No violation of \stcLT, \stcLTavg, \stcLTzero{} or \stcLTp{} was
found.}
\label{tab:searches-moments}
\begin{tabular}{@{}p{4.8cm}rrp{2.2cm}@{}}
\toprule
Part & Covers & Cases & Orders \\
\midrule
Two sheets, star type & 109 & 28072 & $k\le80$ \\
Two sheets, other & 59 & 17400 & $k\le80$ \\
Three sheets (52 of star type) & 377 & 78972 & $k\le80$ \\
Four sheets (25 of star type) & 329 & 68472 & $k\le80$ \\
Not of star type, at most 12 vertices & 24 & 1880 & $k\le200$ \\
Minimization over the couplings, $b_e\in[10^{-3},1-10^{-3}]$ & 24 & 2 objectives $\times$ 3 starts $\times$ 60 steps & $k\le30$ \\
\bottomrule
\end{tabular}
\end{table}

\paragraph{Where the difference is small.}
The two-sheeted covers not of star type are covers of $K_4$ (the cube),
$K_4$ with a pendant vertex or path, $D_3$, the dumbbell (with and without a
pendant vertex), the triangle with doubled edges, the prism, $K_{3,3}$ and
$K_5$; all two-sheeted covers of the other bases are of star type.  The
smallest nonzero relative difference was $7.5\times10^{-14}$ (two-sheeted
star-type cover of $K_5$, $b_e=1/2$ on the twisted edges and $1/100$ on the
others, $k=3$); for covers not of star type it was $1.5\times10^{-13}$ ($K_5$,
the same pattern), and in the minimizations $1.3\times10^{-12}$ (four-sheeted
cover of the triangle with doubled edges, $k=2$).  All these are at strong
coupling.  Normalized by the first nonzero difference, the relative
difference tended to zero along families with one strong doubled edge and
weak other edges: with $1-b_e=10^{-2},10^{-3},10^{-4}$ on the weak edges it
was $0.025$, $0.0020$, $0.00020$ for a three-sheeted cover of the dumbbell,
$0.066$, $0.0061$, $0.00060$ for a three-sheeted cover of $D_3$, and $0.15$,
$0.016$, $0.0016$ for a two-sheeted cover of the dumbbell.  It never became
negative.

\paragraph{Not examined.}
Five or more sheets; covers with more than $20$ vertices; orders $k>200$; a
continuous range of couplings.  Three- and four-sheeted covers not of star
type may include towers of two-sheeted covers.

\subsection{Zero counts and checks of the main conjecture}
\label{app:searches-main}

Table~\ref{tab:searches-main} collects the computations that bear directly on
the first zeros.  The first group tests Conjecture~\ref{conj:main}, including
cases now covered by Theorem~\ref{thm:F}; the second tests the explicit bound of
Corollary~\ref{cor:mag-bound-equivalence} and Problem~\ref{prob:stronger-all-zeros};
the third consists of checks of proved theorems within their hypotheses, made
while verifying their proofs.

In the first row, the $17050$ two-sheeted covers fall under
Theorem~\ref{thm:A}.  Thirteen of the eighteen bases of cycle rank $5$ to $9$
have at most five vertices or are simple with six vertices, and the five small
bases added for four and five sheets have at most four vertices, so all their
covers fall under Theorem~\ref{thm:C}.  The remaining five bases have seven
vertices and account for $94116$ three-sheeted cases.  Of these, the $16302$
cases over $W_5$ with a pendant vertex fall under
Corollary~\ref{cor:small-substitution}.  The other $77814$ cases, over $W_6$,
over $K_{3,4}$, and over $K_{3,3}$ plus an edge and the prism, each with a
vertex hanging from two adjacent vertices, have cycle ranks
$6,6,6,5$, respectively.  Theorem~\ref{thm:F}\,(i) therefore applies to
all four bases.
Here and in the tables a case is a cover together with a choice of
couplings; the three-sheeted covers were sampled from $S_3$ and from $\Z/3$,
and the same wiring may occur in more than one case.

For Problem~\ref{prob:stronger-all-zeros}, the zeros were computed in floating
point as the real roots of a polynomial in $\tan^2t$, for eleven pairs of a
small base and a number of sheets ($2$ to $4$), with $40$ random connected
covers each (at most nine vertices) and $\tanh J_e$ uniform in $(0.08,0.92)$;
the bases include the dumbbell and $D_3$.

For the explicit bound, the bases were $\theta_3$ with nonuniform and with
weak couplings, a triangle with a parallel edge, $K_4$ with uniform and
nonuniform couplings, and $C_4$ with a chord; all connected covers with two
and three sheets, and four sheets for $\theta_3$ and the triangle, with at
most $12$ vertices; the common direction, directions supported on one vertex,
nonuniform positive directions and directions with zero coordinates.  First
zeros were located by sign changes on a grid of $600$ points and bisection,
and $s_a$ by bisection on its defining equation (Lemma~\ref{lem:mag-sa}).

\begin{table}[htbp]
\centering\small
\caption{Computations on first zeros.  No cover with $\tz_H>\tz_G$, no
nontrivial cover with $\tz_H=\tz_G$, no violation of
Problem~\ref{prob:stronger-all-zeros}, and no cover with $\tz_H>\min_as_a$
was found.}
\label{tab:searches-main}
\begin{tabular}{@{}p{5.2cm}rp{2.8cm}p{3.6cm}@{}}
\toprule
Computation & Cases & Precision & Range \\
\midrule
$N_F\ge1$, cycle rank $3$--$9$, $2$--$5$ sheets & 482592 & exact & all covered (see text) \\
\quad and end points of minimizations & 760 & exact & \\
$N_F\ge1$, small bases, $2$--$4$ sheets & $2899+810$ & exact & within Theorems~\ref{thm:A}, \ref{thm:C} \\
$N_F\ge1$, families A--G & 6029 & exact & see families above \\
First zeros, $K_{3,4}$, cyclic three sheets & 320 comparisons & exact & Theorem~\ref{thm:F}, four directions \\
\addlinespace
$N_H(t)\ge N_G(t)$ for all $t$ & 440 & floating point & small bases \\
$\tz_H\le\min_as_a$ & 6274 pairs & floating point & small bases, all directions \\
\addlinespace
Theorem~\ref{thm:C}, bases of cycle rank $4$ & 6450 comparisons & exact & within the theorem \\
Theorem~\ref{thm:C}, other small bases & 1590 comparisons & exact & within the theorem \\
Theorem~\ref{thm:B}, $\tz_G=\pi/4$ and nearby & 2292 & exact & within Theorems~\ref{thm:B}, \ref{thm:C} \\
Strong couplings (Theorem~\ref{thm:E}(i) and Section~\ref{sec:strong}) & $656+1662$ & exact or 60-digit & within the theorems \\
Theorem~\ref{thm:E}(ii), weak couplings & $411+88$ & exact or 60-digit & within the theorem \\
\bottomrule
\end{tabular}
\end{table}

In the checks of Theorem~\ref{thm:C} and in the row for $K_{3,4}$, first
zeros of base and cover were compared through exact isolation of the real
roots of the relevant polynomials.  Of the $8040$ comparisons within
Theorem~\ref{thm:C}, $94$ were equalities, all for trivial covers, and the
rest were strict; the $320$ comparisons for cyclic three-sheeted covers of
$K_{3,4}$, with twelve independent couplings and four directions each, were
all strict.  In the checks of Theorem~\ref{thm:B}, the
smallest gap $\tz_G-\tz_H$ occurred for two sheets and grew with the number of
sheets.  These computations test the proofs of the theorems; they do not
extend their ranges.

\section{Further classes of bases}\label{app:extensions}

We prove Theorem~\ref{thm:F}.  The argument starts inside the first
region.  We locate a vertex at which the magnetization comparison
could first fail and exclude its neighbours from the support of the
field.  This suffices for six vertices and, with an additional
elimination, for cycle rank five.  We then pass to the first boundary
to gain one unit of cycle rank.  For $K_{3,n}$ we return to the
interior and use the three neighbours of the vertex of contact.

\subsection{Contact in the first region}\label{sec:ext-contact}

Throughout this appendix write $F_X(\by)=\ZZ_X(i\by)$ and use
\[
 M_j=-i\avg{\sigma_j}_{i\by},\qquad
 q_{jk}=\avg{\sigma_j\sigma_k}_{i\by},\qquad
 C_{jk}=\partial_{y_k}M_j=q_{jk}+M_j M_k .
\]
We call $\by\in\Kreg_X$ interior.  In a connected graph with positive
couplings, $C_{jk}\ge g_X(j,k)>0$ there, and $M_j>0$ if $\by\ne0$.
Decreasing angles or couplings preserves interiority and cannot increase
any $M_j$ (Lemmas~\ref{lem:mag-signs} and~\ref{lem:small-series}).
Also $q_{jk}\le g_X(j,k)<1$ for $j\ne k$.  Indeed, integrating the
magnetizations along $s\by$, $0\le s\le1$, shows that
$\log(F_X(\by)/F_X(0))$ is nonincreasing in a coupling between $j,k$,
even if initially zero.  Its derivative is $q_{jk}-g_X(j,k)$.

For a base $G$ we shall use the following property, quantified over
all positive couplings, all finite covers and all $\by\in\Kreg_G$
with $\cov^*\by\in\Kreg_H$.
\begin{equation}\label{eq:ext-M}
 \Delta_x(\by):=M_{H,x}(\cov^*\by)-M_{G,\cov x}(\by)\ge0
                       \qquad(x\in V(H)).
\end{equation}
We apply this property componentwise.  Within a single proof we often
suppress the pullback in the notation.

\begin{lemma}\label{lem:ext-pole}
Suppose $G$ satisfies \eqref{eq:ext-M}.  On a connected cover with
$m\ge2$ sheets the inequality is strict wherever $y_{\cov x}>0$.
Moreover, $\tz_H(\cov^*\lam)<\tz_G(\lam)$ for every nonzero
nonnegative direction $\lam$ and every nontrivial finite cover.
\end{lemma}
\begin{proof}
At equality the contribution of $x$ to the derivative in $y_{\cov x}$
is $1+M_{H,x}^2=1+M_{G,\cov x}^2$.  Each other lift contributes
strictly positively, which precludes a local minimum at a positive
coordinate.  For the second assertion take a connected component of
degree $m\ge2$.  If its first zero were no earlier than that of $G$,
multiplication by $\lambda_{\cov x}$ and summation would give
\[
 -\frac{d}{dt}\log F_H(t\cov^*\lam)
 \ \ge\ -m\frac{d}{dt}\log F_G(t\lam)\qquad(0<t<T=\tz_G(\lam))
\]
on this component.  Multiply by $T-t$ and let $t$ increase to $T$.
The limit on the right is $m$, and that on the left is $0$ or $1$
by simplicity (Lemma~\ref{lem:setup-implicit}).
\end{proof}

\begin{lemma}[Deleting an incident edge]\label{lem:ext-edge}
Suppose $H$ is connected of degree at least two over $G$, $\by\ne0$
is interior on both graphs, all $\Delta$ are nonnegative and
$\Delta_x=0$, with $\cov x=u$.  Let $e=uv$ lift to $xz$.  If the
two endpoint comparisons hold after deleting $e$ and all its lifts,
then
\[
 q^H_{xz}\ge q^G_{uv},\qquad \partial_{y_v}\Delta_x>0 .
\]
\end{lemma}
\begin{proof}
Write $a,b,c$ for the two magnetizations and the spin product
expectation on $G-e$.  Use $h,k,d$ for their counterparts at $x,z$
on $H-xz$, where we remove just the indicated lift.  Restoring the
other lifts gives $h\ge a$, $k\ge b$.  With $p=\tanh J_e$ and
$M=M_{G,u}=M_{H,x}>0$ we have
\begin{equation}\label{eq:ext-restore}
 M=\frac{a+p b}{1+pc}=\frac{h+p k}{1+pd},\qquad
 M(d-c)=(h-a)/p+k-b\ge0 .
\end{equation}
Both denominators are positive by interiority.  The spin product
changes by $c\mapsto(c+p)/(1+pc)$, increasing on this interval.
Thus $C^H_{xz}\ge C^G_{uv}$, and the other lifts of $v$ contribute
strictly positively to the derivative.
\end{proof}

The next estimate allows parallel edges of the base to go to
different lifts of the same vertex.

\begin{lemma}[Two groups of edges]\label{lem:ext-groups}
At an interior point with $y_x=0$, divide the incident edges of $x$
into two groups with total couplings $P,Q$.  Let $m_1,m_2$ be the
minimum magnetizations among the respective endpoints other than $x$,
in the full graph.  An empty group contributes zero.  Then
\begin{equation}\label{eq:ext-groups}
 (\cosh(2P)+\cosh(2Q))M_x
       \ \ge\ \sinh(2P)m_1+\sinh(2Q)m_2 .
\end{equation}
There is equality if each nonempty group goes to a single vertex.
\end{lemma}

We give the proof in Section~\ref{sec:ext-groups}.  Here is the
consequence we need.  If $-\Delta_x$ is a positive maximum over all
lifts, $y_u=0$ and $u=\cov x$, then $u$ has at least three
\emph{distinct} neighbours.  Otherwise group the lifts at $x$ by
their projected endpoints.  Subtract \eqref{eq:ext-groups} upstairs
from the equality downstairs.  This bounds $-\Delta_x$ by itself
times
\[
 \frac{\sinh(2P)+\sinh(2Q)}{\cosh(2P)+\cosh(2Q)}
   =\tanh(P+Q)<1 .
\]

\begin{lemma}[First contact]\label{lem:ext-contact}
If \eqref{eq:ext-M} fails, choose a connected violating cover and
base minimizing, in lexicographic order, either
\[
 (\,|V|,|E|,|A|\,)\qquad\text{or}\qquad (\,b(G),|V|,|A|\,),
 \qquad A=\{v:y_v>0\},\quad b(G)=|E|-|V|+1 .
\]
In the first ordering one may restrict to $|V|\le6$, in the second to
$b(G)\le5$, provided a violation exists in the indicated range.
There are a vertex $x$ over $u$ and a nonzero common interior point
$\by^0$, supported in $A$, at which
\begin{equation}\label{eq:ext-contact}
 \Delta_z\ge0\ \text{for all }z,\qquad \Delta_x=0,\qquad
 \sum_{\cov z=w}C^H_{xz}\le C^G_{uw}\quad(w\in A).
\end{equation}
The root $u$ and all its neighbours lie outside $A$, and
$|A|\ge3$, $|N(u)|\ge3$.
\end{lemma}
\begin{proof}
Fix a violating angle $\by^*$ with the chosen support.  In the box
$[0,\by^*]$ minimize the sum of the coordinates on the closure of the
set where some $\Delta$ is negative.  The cover has at least two sheets.
Every first derivative of every $\Delta$ at zero is strictly positive
by Theorem~\ref{thm:corr-two-point}, so the minimum is attained away
from zero.  At a minimizer $\by^0$ no difference can be negative,
by scaling down.  Along a sequence of violations tending to $\by^0$,
pass to a subsequence with the same most negative vertex $x$.
All these angles have support $A$ by minimality.

If $\partial_{y_w}\Delta_x>0$ at the limit for $w\in A$, we could
lower a positive limiting coordinate to obtain a violation with
smaller sum.  If its limit is zero, we could lower that coordinate
to zero along the sequence, keeping the difference negative and
reducing the support.  This proves \eqref{eq:ext-contact}.  The
self term $C^H_{xx}=C^G_{uu}$ excludes $u\in A$.  Deleting any edge
decreases the first two indices lexicographically on every component,
so Lemma~\ref{lem:ext-edge} excludes every neighbour of $u$.
Along the sequence we now have rooted inversions in the sense of
Definition~\ref{def:small-inversion}.  Proposition~\ref{prop:small-few-sites}
gives $|A|\ge3$, and the maximum argument after
Lemma~\ref{lem:ext-groups} gives $|N(u)|\ge3$.
\end{proof}

\subsection{Six vertices and cycle rank five}\label{sec:ext-five}

\begin{proposition}\label{prop:ext-five}
Property \eqref{eq:ext-M} holds if $|V|\le6$ or $b(G)\le5$.
\end{proposition}
\begin{proof}
The three disjoint sets $\{u\},N(u),A$ in
Lemma~\ref{lem:ext-contact} require at least seven vertices.  This
proves the first assertion.  For the second use the ordering by cycle
rank and put $n=|V|$.

Every vertex has degree at least three, counting multiplicities.
Indeed, the root already has three distinct neighbours.  At a point
of the violating sequence sum out any other vertex of degree one or
two and all its lifts.  Lemma~\ref{lem:base-part} adds nonnegative
angles at the ends and, for two ends, a positive coupling.  The
star with just the internal angle is interior by deletion.  With
distinct ends this gives a cover by composing the two matchings.
The effective angles are interior since, as the original angles are
scaled from zero, the effective parameters move continuously and the
partition functions stay positive up to positive factors.  They
cannot cross a first boundary, by Lemma~\ref{lem:continuity}.
If two ends have the same type, first treat the ends as separate
slots.  Identifying them downstairs leaves a constant interaction.
Drop the corresponding interactions upstairs as well, after adding
the angles, whose sum at each lift agrees with that downstairs.
This can only decrease the upstairs magnetization.  In all cases a
strict violation survives at the root on a smaller base.

A zero-angle neighbour $v$ of $u$ of degree three can also be summed
out.  On its three slots the weight is
$2\cosh(J_1\sigma_1+J_2\sigma_2+J_3\sigma_3)$.  Its logarithm is even
and hence a constant plus three pair terms, with
\[
 e^{4K_{12}}=
 \frac{\cosh(J_1+J_2+J_3)\cosh(J_1+J_2-J_3)}
      {\cosh(J_1-J_2+J_3)\cosh(J_1-J_2-J_3)}>1
\]
and likewise for the other two.  Repeated neighbours would allow us
to discard at least one interaction as above and decrease $n$ without
increasing $b$.  Thus the three neighbours are distinct.  Replacing
the star by its triangle preserves connectedness and all
magnetizations and responses on the remaining vertices.  The new
rank is $b+1$, but deleting a new triangle edge from $u$ to either
other neighbour of $v$ gives rank $b$ and order $n-1$.  Apply
Lemma~\ref{lem:ext-edge} in the triangle graph at $\by^0$, using
\eqref{eq:ext-contact} on the surviving vertices.  We conclude that
\emph{no neighbour of $v$ lies in $A$}.

Now $\sum_w(\deg w-3)=2b-2-n\le8-n$.  If $n=7$, precisely three
vertices are neighbours of $u$, and three are in $A$.  A repeated
edge at $u$ would give it degree four and its other endpoint degree
three, contrary to the distinctness just proved.  Only a neighbour
of degree four can send an edge to $A$, and at most one such
neighbour exists.  Each of the other two uses all three available
neighbours outside $A$, so the vertex of degree four has at most
one edge left to $A$.  If $n=8$, the graph is cubic.  The neighbours
of $u$ send no edge to $A$, so there must be one more vertex outside
$A$ besides $u$ and its neighbours.  Of the six remaining incidences
at the neighbours of $u$, a positive even number must go to this
extra vertex, hence exactly two.  Again just one edge enters $A$.

Let $c\in A$ be its endpoint.  Conditioning on $\sigma_c$ and using
spin reversal on the side containing $u$ gives
$M_{G,u}=g_G(u,c)M_{G,c}$ as the angles on $A$ vary.  Thus
$C^G_{uc}=g_G(u,c)(1+M_{G,c}^2)$.  On the other hand,
Lemma~\ref{lem:mag-pin}\,(iv) at each $z$ over $c$ gives
\[
 \sum_{\cov z=c} C^H_{xz}
 \ \ge\ \sum_{\cov z=c}g_H(x,z)(1+M_{H,z}^2)
 \ >\ g_G(u,c)(1+M_{G,c}^2)
\]
by Theorem~\ref{thm:corr-two-point} and the nonnegative differences
at contact.  This contradicts \eqref{eq:ext-contact}, even if
$y_c^0=0$.
\end{proof}

Part~(ii) of Theorem~\ref{thm:F} follows from Lemma~\ref{lem:ext-pole}.

\subsection{One more edge at the first boundary}\label{sec:ext-six}

We prove Theorem~\ref{thm:F}\,(i).  It is enough to treat connected
covers of degree $m\ge2$.  First suppose there is a strict reversal
$\tz_H(\cov^*\lam)>\tz_G(\lam)$ with $b(G)\le6$.  Among such examples
minimize $(|V|,|E|,m)$ lexicographically.  At this size maximize
$\delta$ subject to
\begin{equation}\label{eq:ext-offset}
 \by\ \text{on the first boundary of }G,\qquad
 \mathbf z=\cov^*\by+\delta\ones\
 \text{on the first boundary of }H,\qquad \delta\ge0 .
\end{equation}
Here a first boundary point has first zero at time one on its ray.
A strict reversal gives $\delta>0$ by increasing all upstairs angles
from an interior point until the first boundary.  Conversely, a
positive $\delta$ gives a strict reversal by Lemma~\ref{lem:direction}.

\paragraph{Attainment.}
The angles and $\delta$ are bounded by $\pi/2$ by comparison with
single coordinates.  Along a maximizing sequence fix the graphs and
the cover by passage to a subsequence, and take limits of the angles
and the couplings in $[0,\infty]$.  Normalize each edge factor to be
$1$ on like spins and $e^{-2J}$ on unlike spins.  In the limit delete
zero couplings, contract infinite ones, add angles on contracted
vertices and discard loops.  The limiting base has first time one.
Indeed, the normalized sums converge locally uniformly in complex
radial time to a function positive at zero and vanishing at one.
An earlier positive zero would give nearby zeros of the approximants,
all real by the Lee--Yang theorem, a contradiction.

Upstairs, before taking the limit, retain within each contracting
block only the lifts of a spanning tree of infinite-limit edges.
This deletion cannot advance the first zero.  The same convergence
argument gives first time at least one in the limit.  Each tree
contracts to exactly $m$ vertices upstairs, and the surviving edges
give a cover of the limiting base.  Over a block of size $k$ the
limiting angles exceed the pullback by $k\lim\delta>0$.  Removing
these excesses gives interior points on every component.  A base
component attaining time one therefore gives a strict reversal on a
connected component above it.  Contraction and deletion cannot
increase its cycle rank.  Any zero or infinite limiting coupling
would thus contradict minimality.  This proves attainment at finite
positive couplings.

Once strict reversals have been excluded, an example of equality
of minimal $(|V|,|E|,m)$ is itself a maximum in
\eqref{eq:ext-offset}, with $\delta=0$.  The argument below applies
to these two cases in that order.

\paragraph{Choosing the edge.}
At least four coordinates of $\by$ are positive by
Theorem~\ref{thm:D}\,(iii), so every coordinate is strictly below
$\pi/2$.  There is no leaf.  At $\by$ and its pullback, summing out
a leaf of angle $a$ adds $\arctan(\tanh J\tan a)$ at its neighbour.
Following this operation along $s\by$ from zero to one preserves the
first boundary downstairs and the interior or first boundary upstairs,
as in Proposition~\ref{prop:ext-five}.  It also preserves connectedness
and the degree of the cover, contradicting minimality.

Choose $i$ with $y_i>0$ and any incident edge $e=ij$.  Put
\[
 B=G-e,\qquad D=H-\cov^{-1}(e),\qquad w=\tanh J_e .
\]
Every component of $B$ has cycle rank at most five.  Indeed, deleting
a nonbridge lowers the rank by one, and deleting a bridge in a
leafless graph leaves a cycle on each side.  Thus
Proposition~\ref{prop:ext-five} applies to $B$.

\paragraph{Connectivity after deletion.}
For the moment use the angles $\by,\cov^*\by$.  All edge deletions
give points in the closure of the first region.  A component of a
deletion upstairs can be at its first zero only if it contains
\emph{all} the positive angles upstairs.  Otherwise lowering a
positive angle outside it would put the connected graph $H$ strictly
inside while leaving this component unchanged after deletion.

If a component of $B$ were at its first zero, every component of $D$
above it would have degree one by Lemma~\ref{lem:ext-pole}.  This
would give $m$ components at their first zeros, which is impossible.
Thus $B$ is interior.  Restoring $e$ gives
\[
 1+w q^B_{ij}=0,\qquad M_{B,i}M_{B,j}=1/w+C^B_{ij}\ge1/w .
\]
In particular both sides of a bridge have positive angles.  If $D$
were disconnected, every component would contain a positive angle,
so $D$ would be interior.  Restore just one lift $ac$ of $ij$
joining distinct components.  Apart from a positive factor the
partition function ratio is
\[
 1-wM_{D,a}M_{D,c}\le1-wM_{B,i}M_{B,j}\le0 .
\]
It must be zero.  Then the joined component contains all positive
angles, so $D$ had exactly two components.  Also $C^B_{ij}=0$, so
$B$ was disconnected.  Each side therefore has a connected cover
of degree $m$, giving $M_{D,a}>M_{B,i}$ since $y_i>0$, again by
Lemma~\ref{lem:ext-pole}.  This excludes equality.  We have proved
that $D$ is connected.

\paragraph{A single lift.}
Return to the angles $\by,\mathbf z$ of \eqref{eq:ext-offset}.
Write $P_G[f],P_H[f]$ for the unnormalized sums with insertion $f$,
each divided by a fixed positive constant.  Set
\[
 P_G[\sigma_k]=\mathrm i p_k,\quad P_H[\sigma_a]=\mathrm i s_a,\quad
 A_k=\sum_{\cov a=k}s_a,\quad
 P_G[\sigma_i\sigma_j]=-b,\quad P_H[\sigma_a\sigma_c]=-b'_{ac}.
\]
All $p_k,s_a$ are positive by Lemma~\ref{lem:setup-implicit}.  Choose the constants
so that $A_i=p_i$.  Correct $y_i$ to keep $F_G=0$ while varying
$y_j$ or $J_e$.  This is possible locally by
Lemma~\ref{lem:setup-implicit} and the nonzero $i$ derivative.  Locally the zero stays first by
simplicity and continuity.
With $\delta$ fixed, the upstairs sum has a local maximum of zero
on this surface.  Indeed, a positive value near a simple first zero
would allow an increase of $\delta$.  Differentiating in $y_j$
(from the right if necessary) and in $J_e$ gives respectively
\begin{equation}\label{eq:ext-stationary}
                  A_j\ge p_j,\qquad \sum_{ac\mapsto e}b'_{ac}=b .
\end{equation}

Use the same normalizations on the deleted graphs.  For $X_a=H-ac$
delete just this lift.  Multiplication by
$\cosh J_e(1-w\sigma_a\sigma_c)$ and the corresponding formula
downstairs give
\begin{align*}
 P_B[1]&=\sinh J_e\,b,& p_i-wp_j&=w b M_{B,i},\\
 P_{X_a}[1]&=\sinh J_e\, b'_{ac},&
 s_a-ws_c&=w b'_{ac} M_{X_a,a}\qquad(b'_{ac}>0).
\end{align*}
Here $b>0$ and all $b'_{ac}\ge0$.  For $b'_{ac}=0$ the unnormalized one-spin sum on $X_a$ divided by
$\mathrm i\cosh J_e$ in our normalization is still $s_a-ws_c$, so
$s_a-ws_c>0$ by the first derivative sign on $X_a$, which contains
the connected spanning graph $D$.  At least one $b'_{ac}$ is positive
by \eqref{eq:ext-stationary}, so $D$ is interior even at $\mathbf z$.
For every such positive term,
\[
 M_{X_a,a}(\mathbf z)\ge M_{D,a}(\mathbf z)
 \ge M_{D,a}(\cov^*\by)>M_{B,i}(\by).
\]
Summing over the matching gives the contradiction
\[
 p_i-wp_j\ \ge\ A_i-wA_j\ >\ w b M_{B,i}=p_i-wp_j .
\]
This excludes first a strict reversal and then equality, proving (i).
\qed

\subsection{Phases with positive pins}\label{sec:ext-phases}

For interior angles on $X$ write $\Psi_X(r)=\ZZ_X(r+i\by)$ and
$\alpha_X(r)=\arg\Psi_X(r)$, continued from $\alpha_X(0)=0$.
For $r\ge0$ this phase is nondecreasing in the real fields, angles
and couplings.  The respective derivatives are the imaginary part
of a magnetization, its real part and the imaginary part of a spin
product, by Lemmas~\ref{lem:setup-imag-part}
and~\ref{lem:small-imaginary-correlation}.  In particular deletion
cannot increase the phase.  A positive pin fixes a spin to $+1$,
or equivalently sends its real field to $+\infty$.  The pinned
phase is the angle of that spin plus the phase on the remainder
with the incident couplings added as real fields.  This choice of
branch follows by continuity from zero angles.  At a vertex $j$
the increment due to pinning is at most $\arctan M_{X,j}<\pi/2$,
since the factor is $(1+\avg{\sigma_j}_{r+i\by})/2$ and
$0\le\im\avg{\sigma_j}_{r+i\by}\le M_{X,j}$.

\begin{lemma}\label{lem:ext-add}
For nonnegative real fields $r,s$,
\[
 \min\{\pi,\alpha_X(r+s)\}\le\alpha_X(r)+\alpha_X(s).
\]
The same bound holds for a sum of any number of fields.
\end{lemma}
\begin{proof}
It suffices to take $\alpha_X(s)<\pi$.  The expansion in the proof of
Lemma~\ref{lem:setup-reverse-fields} gives
\[
 \Psi_X(r+s)\overline{\Psi_X(r)}
   =\sum_{U\subseteq V(X)} c_U\,\Psi_{X-U}(s) F_{X-U}(\by),
       \qquad c_U\ge0,\quad c_\varnothing=1 .
\]
Indeed, write the second factor as $\Psi_X(-r)$ and keep the extra
factor $e^{s\cdot(p+q)}$ in that proof.  On $U$ one has $p=0$, and
summing $q_v^d e^{s_v q_v}$ over the two signs gives twice a hyperbolic
cosine or sine.  Off $U$ the two copies resum with real fields $s$ and
zero.  The terms lie in the sector from zero to $\alpha_X(s)$.
Scaling the angles up from zero keeps its width below $\pi$, so the
continuous difference of phases lies in this sector as well.
Iteration proves the assertion.
\end{proof}

\subsection{Three neighbours}\label{sec:ext-three}

Here is the local calculation for part~(iii).  The graphs in the
lemma need not be related by a covering.

\begin{lemma}\label{lem:ext-arms}
In each of two graphs $B,Y$ mark three distinct vertices $1,2,3$.
Adjoin a vertex of angle zero, denoted by $u,x$ respectively, joining
it to the marks with the same three couplings $J_i>0$.  Call the
resulting graphs $G,H$.  Suppose all four models are interior and
\begin{gather*}
 M_{Y,i}\ge M_{B,i}>0,\qquad M_{H,x}=M_{G,u},\\
 \delta_i=M_{H,i}-M_{G,i}\ge0,\qquad
 \sum_i\delta_i>0,\qquad q^H_{xi}>q^G_{ui}\quad(1\le i\le3).
\end{gather*}
For $\{i,j,k\}=\{1,2,3\}$ let $\phi_i^X(z)$ be the phase on $X=B,Y$
with $j,k$ pinned positive and real field $\artanh z$ at $i$.
Then for some $i$ and $0\le z<1$,
\begin{equation}\label{eq:ext-pin}
                 \phi_i^Y(z)<\phi_i^B(z)<\pi .
\end{equation}
\end{lemma}

\begin{proof}
Put $p_i=\tanh J_i$, $P=p_1p_2p_3$, $a_i=p_jp_k$, $Q=\sum_i a_i$.
In either graph before adding the root set
\[
 b_i=M_i,\quad q_i=q_{jk},\quad
 T=-\mathrm i\avg{\sigma_1\sigma_2\sigma_3},\quad
 D=1+\sum_i a_i q_i,\quad w=1/D .
\]
Here $D>0$ by summing out the root.  Write $m,m_i,c_i$ for the
magnetizations at the root and at $i$ and their spin product
expectation after adding the root.  Expanding its three edge factors
gives
\begin{align*}
 m&=w\left(\sum_i p_i b_i+PT\right),\\
 m-p_i m_i&=(1-p_i^2)w(p_j b_j+p_k b_k),\\
 c_i&=p_i+(1-p_i^2)(1-w-a_i w q_i)/p_i .
\end{align*}
Use $\Delta$ for the second model minus the first and put
\[
 d_i=\frac{p_i\delta_i}{1-p_i^2},\quad d=\sum_i d_i>0,\quad
 t_i=d_i/d,\quad l_i=1-2t_i,\quad U=\sum_i a_i l_i,\quad E=1-U .
\]
Then $E=\sum_i t_i(1+a_i-a_j-a_k)>0$ since each bracket exceeds
$(1-p_j)(1-p_k)$.  As $\Delta m=0$, the change in
$w(p_j b_j+p_k b_k)$ is $-d_i$.  Solving gives
\begin{equation}\label{eq:ext-diff}
 \Delta(wb_i)=-d l_i/(2p_i),\qquad \Delta(wT)=d/(2P).
\end{equation}
In particular $R=-\Delta w>0$, since $w\sum_i p_i b_i$ decreases by
$d/2$ while $\sum_i p_i b_i$ is positive and does not decrease.  Set
\[
 r_i=a_i\Delta(wq_i)/R,\qquad L=(\sum_i p_i r_i-P)/E .
\]
We have $\sum_i r_i=1$ by $wD=1$, and $r_i<1$ by $\Delta c_i>0$.
No lower bound on $r_i$ will be assumed.

\paragraph{Testing the phases.}
Suppose \eqref{eq:ext-pin} never holds.  Up to positive factors the
two-pin and three-pin sums are
\[
 A_i=w[1+q_i+\mathrm i(b_j+b_k)],\qquad
 A_*=w[1+\sum_i q_i+\mathrm i(\sum_i b_i+T)] .
\]
The sum giving $\phi_i(z)$ is proportional to $(1-z)A_i+zA_*$.
Each two-pin phase lies in $(0,\pi)$ by the pin increment bound and
$b_j+b_k>0$.  Thus at $z=0$ we have
\begin{equation}\label{eq:ext-cot}
 \frac{1+q_i^Y}{b_j^Y+b_k^Y}\le\frac{1+q_i^B}{b_j^B+b_k^B}.
\end{equation}
As $D_Y>D_B$, some $q_i^Y>q_i^B$.  For that pair,
\eqref{eq:ext-cot} forces $1+q_i^B>0$, so its phase downstairs
is less than $\pi/2$.  Pinning the third spin adds less than
$\pi/2$.  Hence all the tested phases downstairs are in $(0,\pi)$,
and upstairs they are in $(0,3\pi/2)$.

Let $F_i=p_k l_j+p_j l_k$.  By \eqref{eq:ext-diff},
\[
\begin{array}{ll}
 \im\Delta A_i=-d F_i/(2a_i), & \im\Delta A_*=d E/(2P),\\
 \re\Delta A_i=R(r_i/a_i-1), & \re\Delta A_*=R E L/P .
\end{array}
\]
If $F_i\ge0$, take $z=p_i F_i/(E+p_i F_i)$.  The two imaginary parts
then agree and are positive.  The upstairs phase is below $\pi$ as
well, so the real part cannot increase.  This gives $r_i\le a_i-F_iL$.
If $F_i<0$, order the other indices so that $l_j<0<l_k$.
Using unadorned $b,q$ for $B$, \eqref{eq:ext-cot} gives
\[
 r_i-a_i\le\frac{-d F_i}{2R}\frac{1+q_i}{b_j+b_k}
       \le\frac{-d F_i}{2R b_k}\le\frac{-p_k F_i}{l_k}.
\]
Indeed $b_j\ge q_i b_k$ by Lemma~\ref{lem:mag-pin}\,(v) and
$q_i\le g_B(j,k)$ (also valid across components), and
$R b_k\ge d l_k/(2p_k)$ by \eqref{eq:ext-diff}.  We have obtained
\begin{equation}\label{eq:ext-upper}
 r_i\le A_i'-B_i'L,\qquad
 (A_i',B_i')=
 \begin{cases}
 (a_i,F_i)&F_i\ge0,\\
 (p_k^2(-l_j)/l_k,0)&F_i<0,\ l_j<0 .
 \end{cases}
\end{equation}

\paragraph{Incompatibility of the three bounds.}
Order the indices for now so that $(p_1,p_2,p_3)=(a,b,c)$ with
$c=\max p_i$.  First,
\[
 C=c-P-\sum_i(c-p_i)A_i'>0 .
\]
If no $F_i$ is negative, this is $c[1-c(a+b)+ab]>0$.  Otherwise
there is just one negative $l_j$, and $p_j<c$ because $l_k\ge-l_j$
and $F_i<0$ for some $i$.  Take $j=1$.  Then $A_1'=bc$, $A_2'\le c^2$,
so $C\ge c(1-bc)-(c-b)c^2=c(1-c^2)>0$.

If $L\le0$, set $x=-EL$.  Since $r_i<1$,
\[
 c-P+x=(c-a)r_1+(c-b)r_2,\qquad 0\le x\le s:=c-a-b+P .
\]
Insert $A_i'+B_i'x/E$ for $r_i$ on the right.  At $x=0$ the resulting
upper bound falls short by $C$.  At $x=s$ both replacements are
strictly less than one.  For the second line of \eqref{eq:ext-upper}
this is immediate.  For the first line with $i=1$, the affine
function $(1-bc)E-sF_1$ of $(t_1,t_2,t_3)$ has values
\[
 (1+b^2)(1-c^2),\qquad (1-bc)^2+(b-c)^2,\qquad (1-b^2)(1-c^2)
\]
at the three vertices of the simplex.  Interchange $a,b$ for $i=2$.
Since $s\ge0$ implies $a,b<c$, the bound at $s$ is strictly below
$2c-a-b=c-P+s$.  Affinity in $x$ now proves $L>0$.

Write $m_0=\max p_i$ and release the ordering.  Put
\[
 S=\sum_i B_i',\qquad N=\sum_i A_i'-1,\qquad
 B_0=E-\sum_i(m_0-p_i)B_i' .
\]
Summing \eqref{eq:ext-upper} with weights $1$ and $m_0-p_i$ gives
$SL\le N$ and $B_0L\ge C$.  Here $S\ge\sum_i F_i=2\sum_i p_i t_i>0$
and $B_0>0$.  Consequently
\begin{equation}\label{eq:ext-det}
 \mathcal D=CS-B_0N
 =\left(\sum_i p_i A_i'-P\right) S
       -\left(E+\sum_i p_i B_i'\right)N\le0 .
\end{equation}
We finish by computing its sign.  If all $F_i\ge0$, then
$\sum_i p_i F_i=2U$ and
\[
 \mathcal D=4P\sum_i p_i t_i+(1+U)(1-Q)
 =\sum_i t_i\big[(1-a_i)^2-p_i^2(p_j-p_k)^2\big]>0 ,
\]
where the identity follows by evaluating at the three vertices of
the simplex and $1-p_jp_k>|p_j-p_k|$.

Otherwise relabel so that
\[
 (p_1,p_2,p_3)=(a,b,c),\qquad(l_1,l_2,l_3)=(-h,v,w),\qquad
 0<h\le v,w\le1,\qquad v+w=1+h .
\]
Here $w$ denotes $l_3$.  Write $F=F_1=vc+wb$, so $E=1+hbc-aF$.
If both $F_2=aw-hc$ and $F_3=av-hb$ are nonpositive, we can use
$(A_i')=(bc,c^2h/w,b^2h/v)$ and $(B_i')=(F,0,0)$, since the two
formulas agree at zero.  Substitution into \eqref{eq:ext-det} gives
\[
 \mathcal D=(1-bc)(1+hbc-c^2h/w-b^2h/v)-hbc(c-b)^2 .
\]
Take $c\ge b$.  The convex function $c^2h/(1+h-v)+b^2h/v$ on $[h,1]$
has maximum $c^2+hb^2$ at an endpoint.  Hence
$\mathcal D\ge(1-c^2)[1-bc+hb(c-b)]>0$.

Finally, if $F_2<0\le F_3$ after relabelling, then $hb/v\le a<hc/w$
and
\[
 \mathcal D=(P+bc^2h/w)(F+av-hb)
            -(1+acv)(bc+c^2h/w+ab-1).
\]
The quadratic term in $a$ cancels.  At $a=hb/v$ and $a=hc/w$ the
previous two cases apply, respectively, so the expression is positive
throughout.  This contradicts \eqref{eq:ext-det} in all cases.
\end{proof}

\begin{proof}[Proof of Theorem~\ref{thm:F}\,(iii)]
Allow at most three terminals, arbitrary edges between terminals and
an independent set of other vertices, each joined at most once to
each terminal.  This class contains $K_{3,n}$ and is closed under
edge deletion and passage to components.  We prove strict positivity
of every $\Delta$ at nonzero interior angles for connected covers
of degree at least two.

Suppose this fails.  Minimize the number of edges of the base, then
for the chosen model minimize the sum of angles in the box below
the given point, subject to $\by\ne0$ and some $\Delta_x\le0$.
As in Lemma~\ref{lem:ext-contact} the origin is excluded by the
strict linear terms.  At the minimum all differences are nonnegative,
and at each point of equality the root and its neighbours have zero
angles by \eqref{eq:ext-contact} for the positive coordinates and
Lemma~\ref{lem:ext-edge}.  At least three coordinates are positive.
Indeed, with at most two, Lemma~\ref{lem:small-formal}\,(ii),(iii)
on the support together with the root compares the two magnetization
series along $s\by$ coefficientwise, since only two-point comparisons
are needed.  The linear term is strictly larger upstairs by
Theorem~\ref{thm:corr-two-point}, excluding equality at $s=1$.

A nonterminal of degree one or two can be summed out as in
Proposition~\ref{prop:ext-five}, keeping a connected cover of the
same degree with fewer edges.  If equality occurs at the vertex
removed, it also occurs at a neighbour by equality in
\eqref{eq:ext-groups} on both graphs.  This contradicts minimality.
Thus every nonterminal is joined to all three terminals.  Equality
at a terminal would force zero angles at all nonterminals, leaving
at most two positive coordinates.  Hence a point of equality $x$
lies over a nonterminal $u$, and all terminal differences are strict.

Take $B=G-u$, $Y=H-x$ and mark the three neighbours in each.
There is another nonterminal with positive angle, so $B$ is connected.
Delete all lifts of $u$ and restore all but $x$.  Minimality and
monotonicity give $M_{Y,i}\ge M_{B,i}>0$.  To check strictness of
the spin product comparison, let $e$ join $u$ to a terminal and
$xz$ be its lift.  In \eqref{eq:ext-restore} first take $h,k,d$ on
$H-\cov^{-1}(e)$.  Restoring just $xz$ gives a magnetization at most
$M$, so $M(d-c)\ge(h-a)/p+k-b\ge0$.  If $x,z$ are in different
components then $d=-hk\le-ab<c$ since $G-e$ is connected.  If they
are in the same one-sheeted component, restoring $xz$ closes that
component, impossible in $H$.  Hence they are in the same component
of degree at least two and $h>a$ by minimality.  This persists when
the other lifts are restored.  Equation~\eqref{eq:ext-restore} now
gives $q^H_{xz}>q^G_{u,\cov z}$.

Lemma~\ref{lem:ext-arms} therefore gives \eqref{eq:ext-pin}.  But
after the two positive pins, delete upstairs all other lifts of
those two terminal types and all remaining lifts of $u$.  This can
only lower the phase.  Downstairs the unpinned graph is a star, and
upstairs we have disjoint copies of it.  The real fields on these
copies sum by type to those on the star, since each pinned vertex
contributes its incident couplings once and the extra field at $i$
is used once.  Edges between pins contribute only positive constants
and the pinned angles are zero.  Lemma~\ref{lem:ext-add} bounds the
sum of the phases below by $\min\{\pi,\phi_i^B(z)\}$, contradicting
\eqref{eq:ext-pin}.  Lemma~\ref{lem:ext-pole} finishes the proof.
\end{proof}

\subsection{Proof of the two-group estimate}\label{sec:ext-groups}

We give the remaining proof for the argument in
Section~\ref{sec:ext-five}.  Opposite pins create real fields of
both signs on the remaining graph.  We use the following fact, proved
in Section~\ref{sec:ext-signed} below.

\begin{lemma}[Signed fields]\label{lem:ext-signed}
At interior angles, $\Psi_X(g)\ne0$ for every real vector $g$.
The continuous phase $\alpha_X(g)$ with $\alpha_X(0)=0$ is odd and
nondecreasing in each coordinate.  Pinning a spin to either sign gives
the corresponding signed angle plus the phase of the remaining graph
with the incident couplings added with that sign.
\end{lemma}

\begin{proof}[Proof of Lemma~\ref{lem:ext-groups}]
First consider any interior model $Y$ at real field $r\ge0$ with
$\alpha_Y(r)<\pi/2$.  Denote its unnormalized sum by $L[\cdot]$,
using events in brackets for their indicators.  In any nonempty set
of vertices choose $k$ maximizing $\im L[\sigma_k]$.  Then for every
other $j$ in the set,
\begin{equation}\label{eq:ext-orient}
                    \im L[\sigma_k=+,\sigma_j=-]\ge0 .
\end{equation}
Indeed, at real field zero the two opposite pin sums are conjugate
with real part $F_Y(1-q_{kj})/4>0$.  Their phases are opposite and
in $(-\pi/2,\pi/2)$ by scaling the angles.  Increasing the fields
to $r$ cannot decrease either phase by Lemma~\ref{lem:ext-signed}.
Each is bounded above by the phase with the negative pin released,
which is less than $\pi$ by Section~\ref{sec:ext-phases}.  Thus one
of the imaginary parts is nonnegative.  Their difference, in the
order with $k$ positive first, is
$(\im L[\sigma_k]-\im L[\sigma_j])/2\ge0$.

Return to $X,x$ in the lemma.  On $E=X-x$ write $v_j,w_j$ for the
couplings from the two groups, summed at each endpoint.  Put
$V=\sum v_j\sigma_j$, $W=\sum w_j\sigma_j$, and denote the
unnormalized sum on $E$ at zero real fields by $\mathcal Z[\cdot]$.
By spin reversal, with $D=F_X/2>0$,
\[
 D=\re\mathcal Z[e^{W+V}],\qquad
 DM_x=\im\mathcal Z[e^{W+V}],\qquad
 DM_j=\im\mathcal Z[\sigma_j e^{W+V}]\quad(j\in E).
\]
It suffices to prove
\begin{equation}\label{eq:ext-half}
 D\{\cosh(2P)M_x-\sinh(2P)m_1\}\ge\im\mathcal Z[e^{W-V}] .
\end{equation}
The two right sides cancel upon interchanging the groups and adding.
Equality holds if $P=0$ or $V=P\sigma_j$.

Let $I=\{j:v_j>0\}\ne\varnothing$.  For $0\le u\le v$ put
$p=\sum u_j$ and $U=\sum u_j\sigma_j$.  Add two nonadjacent
zero-angle vertices $a,b$ to $E$ with couplings $u,w$ respectively.
Call this graph $Y$.  Identifying $a,b$ gives $X$ with some couplings
reduced.  Thus $Y$ is interior and $1+q^Y_{ab}>0$.  To see this,
identification inserts $(1+\sigma_a\sigma_b)/2$.  Replacing the
coefficient of $\sigma_a\sigma_b$ inside the parentheses by a number
slightly below one keeps the sum positive on the compact radial
segment, and the resulting finite coupling can be lowered to zero.
For nonnegative fields $s,t$ at $a,b$ only, the real part of the
sum divided by $F_Y\cosh s\cosh t$ is
$1+q^Y_{ab}\tanh s\tanh t>0$, so \eqref{eq:ext-orient} applies.

Fix $0\le C<1$ and define
\[
 L_j(u)=\im\mathcal Z[
  \ones_{\{\sigma_j=-\}}\sinh(p+U)(\cosh W+C\sinh W)]\qquad(j\in I).
\]
With $s=p$, $t=\artanh C$, differentiation and summation over $a,b$
give
\[
 \partial_{u_k}L_j
   =\frac{1}{2\cosh t}\im L[\sigma_j=-,\sigma_k=+] ,
\]
including zero for $j=k$.  We claim $\max_{j\in I}L_j(v)\ge0$.
Otherwise choose $\epsilon,\delta>0$ so that
$L_j(v)+\epsilon P\le-\delta$ for all $j\in I$.  Minimize $p$ over
$0\ne u\in[0,v]$ subject to
\[
        u_j=0\quad\text{or}\quad L_j(u)+\epsilon p\le-\delta
                       \qquad(j\in I).
\]
This set contains $v$ and is compact since all $L_j(0)=0$.
On the positive coordinates of a minimizer choose $k$ as in
\eqref{eq:ext-orient}.  All active expressions have strictly
positive derivative in $u_k$, so a small decrease of $u_k$ is
possible, a contradiction.

Finally put $C=\tanh P$.  Spin reversal gives
\begin{align*}
 &D\{\cosh(2P)M_x-\sinh(2P)M_j\}-\im\mathcal Z[e^{W-V}]\\
 &\quad=\im\mathcal Z[e^{W+V-2P\sigma_j}-e^{W-V}]\\
 &\quad=2\im\mathcal Z[\sinh(V-P\sigma_j)\cosh(W-P\sigma_j)]
       =4\cosh P\, L_j(v).
\end{align*}
Taking the maximum over $j\in I$ proves \eqref{eq:ext-half}.
\end{proof}

\subsection{Real fields of either sign}\label{sec:ext-signed}

\begin{proof}[Proof of Lemma~\ref{lem:ext-signed}]
We prove the lemma together with
\begin{equation}\label{eq:ext-mid}
 0\le\alpha(r+h)+\alpha(r-h)\le2\alpha(r)
 \quad\bigl(r\ge0,\ \alpha(r)<\pi/2,\ h\in\R^{V(X)}\bigr),
\end{equation}
suppressing $X$.  First take all angles positive.  For connected
graphs we prove also that every field derivative of $\alpha$ of
order one is positive and the upper bound in \eqref{eq:ext-mid} is
strict for $r,h\ne0$.  Induct on the number of vertices.  For
disconnected graphs add the phases of the components, using their
nonnegativity at $r$.  Thus we may take $X$ connected.

\paragraph{One coordinate.}
Remove vertex $i$, leaving $Y$, and let $k$ be its vector of
couplings to $Y$.  The positive pin phase at zero real fields is
$y_i+\alpha_Y(k)=\arctan M_i<\pi/2$.  By induction and oddness,
for any field $g$ on $Y$ the half difference of the two pin phases is
\begin{equation}\label{eq:ext-width}
 0<y_i\le\theta(g):=y_i+\tfrac12
 [\alpha_Y(g+k)-\alpha_Y(g-k)]\le y_i+\alpha_Y(k)<\pi/2 .
\end{equation}
The full sum is a positive combination of two nonzero terms with
phase difference below $\pi$.  Its continuous phase lies between
$-y_i+\alpha_Y(g-k)$ and $y_i+\alpha_Y(g+k)$, attaining these limits
as the field at $i$ tends to the respective infinities.  This fixes
the branch since it gives zero at the origin.  Oddness follows by
spin reversal.  As the field $s$ at $i$ varies the phase differs by
a constant from
\[
 \varphi_\theta(s+\lambda)=\arctan(\tan\theta\,\tanh(s+\lambda)),
 \qquad \lambda=\tfrac12\log\frac{|\Psi_Y(g+k)|}{|\Psi_Y(g-k)|}.
\]
Here $\varphi_\theta'(s)=\sin(2\theta)/(\cosh(2s)+\cos(2\theta))$
is positive, even and strictly decreasing for $s>0$.  This gives the
lower bound in \eqref{eq:ext-mid} by oddness and monotonicity.
If $r$ is supported just at $i$ with value $a>0$, the increase over
any interval of length $2a$ is at most
$2\varphi_{\theta(g)}(a)\le2\varphi_{\theta(0)}(a)=2\alpha(r)$.
The second inequality is strict if $g=h|_Y\ne0$, by induction on a
component where $g$ is nonzero, since $k$ meets every component.
For $g=0$ the first is strict if $h_i\ne0$.  This includes the
single-vertex case with empty remainder.

We will also need the boundary version of this argument.  At a
first boundary with positive angles, $Y$ is interior by
Lemma~\ref{lem:setup-vertex-deletion} and $y_i+\alpha_Y(k)=\pi/2$
by continuity of the positive pin sum.  The width in
\eqref{eq:ext-width} is strictly below $\pi/2$ when $g\ne0$ by the
same strict induction.  For $g=0$ a nonzero field at $i$ makes the
two moduli unequal.  Thus at this boundary the sum is nonzero for
every nonzero real field.

\paragraph{Two vertices.}
For the weak upper bound we first show that the Hessian of
$\alpha(r)$ in the two real fields is negative semidefinite.  We may
take $r\ne0$.  Add a third spin $0$ joined to the two vertices by
couplings $r_i$.  With angle $s$ at $0$ its sum is
$F=2|\Psi(r)|\cos(s+\alpha(r))$.  Thus
$s=\pi/2-\alpha(r)$ gives a first boundary point, by monotonicity
of the phase under scaling the angles.  Write $F_j,F_{jk}$ for
angle derivatives at that point.  All $F_j<0$.  The array
$d_{jk}=F_{jk}/(F_jF_k)$ has zero diagonal and nonnegative entries,
since increasing a coupling cannot delay the first zero and
$\partial_{J_{jk}}F=-F_{jk}$ (also for a new edge).
Lemma~\ref{lem:mag-replica}\,(ii) gives the triangle inequalities
$d_{ij}+d_{ik}\ge d_{jk}$ upon division by $F_iF_jF_k<0$.
Thus $d_{jk}=a_j+a_k$ off the diagonal with $a_j\ge0$.
For any tangent vector $\xi$ put $v_j=F_j\xi_j$.  Then
$\sum v_j=0$ and $\sum F_{jk}\xi_j\xi_k=-2\sum a_j v_j^2\le0$.
Implicit differentiation, with $F_0<0$, shows that $s$ is concave
to second order in the two angles.  The Cauchy--Riemann equations
identify this Hessian with the real-field Hessian of $\alpha$.

Put $p=\tanh h_1$, $q=\tanh h_2$ and let $m_j,c$ be the spin and
spin product expectations at $r+i\by$.  Then
\[
 \frac{\Psi(r+h)\Psi(r-h)}{\Psi(r)^2\cosh^2 h_1\cosh^2 h_2}
       =(1+pq c)^2-(p m_1+q m_2)^2 .
\]
The negative imaginary part $H(p,q)$ has quadratic part $H_2\ge0$
by the Hessian bound and only a quartic term besides.  On $p=1$
the two factors in the numerator pin vertex $1$ to opposite signs.
The pin angles cancel and the remaining shifts are opposite, with
centre $r_2$.  By the one-spin result and deletion, the sum of their
phases lies in $[0,2\alpha(r)]$, so $H\ge0$.  Likewise on the other
sides, including corners by continuity.  Along any radius from the
origin to a boundary point $(P,Q)$,
\[
 H(lP,lQ)=l^2(1-l^2)H_2(P,Q)+l^4 H(P,Q)\ge0\qquad(0\le l\le1).
\]
The continuous phase of the ratio starting at zero must therefore
stay in $[-\pi,0]$.  This proves the weak upper bound for two vertices.

\paragraph{Varying a coupling.}
For graphs of a fixed order at least three we shall prove the weak
upper bound by induction on the support size of $r$, simultaneously
for all couplings.  Only strictness on smaller graphs will be used.
Afterwards we prove strictness at this order, including order two,
by a second induction on the support size.  We give the differential
identity for both arguments.

Choose two positive coordinates $r_i,r_j$.  Combine parallel edges
and let $K$ be the coupling between $i,j$, possibly initially zero.
Fix the angles, all other couplings and all other coordinates of
$r,h$.  Write $u_l(g)+\mathrm i v_l(g)=\avg{\sigma_l}_{g+\mathrm i\by}$,
so $v_l(g)=\partial_{g_l}\alpha(g)>0$.  We have
\[
 \partial_K\alpha=\partial_{g_i g_j}\alpha+u_i v_j+u_j v_i,\qquad
 \partial_{g_l g_l}\alpha=-2u_l v_l .
\]
Consequently for $p>0$, treating coefficients as fixed in the
second derivatives,
\[
 \left(\partial_K+\tfrac12(p\partial_{g_i g_i}
       -2\partial_{g_i g_j}+p^{-1}\partial_{g_j g_j})\right)\alpha
       =(u_i-u_j/p)(v_j-pv_i).
\]
Set $p=v_j(r)/v_i(r)$, $D_z=\partial_{z_j}-p\partial_{z_i}$,
$d_\pm=(u_i-u_j/p)(r\pm h)$, $d_0=(d_++d_-)/2$ and
$d_1=(d_+-d_-)/2$.  For
\[
 A=\alpha(r),\qquad L=2A-\alpha(r+h)-\alpha(r-h)
\]
the operator
\[
 \mathcal P=\partial_K+\tfrac12(p\partial_{r_i r_i}
       -2\partial_{r_i r_j}+p^{-1}\partial_{r_j r_j})-d_0D_r-d_1D_h
\]
annihilates both $A$ and $L$.  In the coordinates
$(K,x=r_i,A,h_i,h_j)$, valid since $v_j(r)>0$, the second-order
direction is tangent to the levels of $A$ and the drift in $A$
vanishes.  At fixed $A$ the operator thus has the form
\begin{equation}\label{eq:ext-operator}
 \mathcal P=\partial_K+\tfrac p2\partial_{xx}
                  +b_x\partial_x+b_i\partial_{h_i}+b_j\partial_{h_j}
\end{equation}
with smooth local coefficients.  In particular $L-\epsilon\tanh K$,
for $\epsilon>0$, cannot have a local minimum with $r_i,r_j>0$
where $K$ can increase.  Its image under $\mathcal P$ is strictly
negative, whereas at such a minimum even the right derivative in
$K$ is nonnegative.

\paragraph{The weak upper bound.}
Suppose $L<-2\epsilon$ at some point of order at least three.  By
perturbing $h$ we may assume that its restriction to the complement
of $\{i,j\}$ is nonzero.  Keep that restriction and the other fixed
data above, including $A\in(0,\pi/2)$.  Minimize $L-\epsilon\tanh K$
over $K$ at least its initial value with $\by$ interior, $r_i,r_j\ge0$
and $h_i,h_j$ arbitrary.  The infimum is finite by the one-coordinate
phase width.  Along a minimizing sequence $\limsup L\le-\epsilon$.
Pass to subsequences with limits in the extended real line as needed.

If $K$ has finite limit, the limiting zero-real-field model is
interior or on its first boundary.  For $K\to\infty$ the same is
true after contracting $i,j$ and adding their angles, since after
division by $e^K$ the limiting sum is nonnegative on the radial
segment and a first zero is simple.  In either case the remainder
after removing both vertices is interior.  At a limiting first
boundary the whole centre $r$ tends to zero.  Indeed each zero-bias
$M_l$ tends to infinity by the strictly negative boundary derivatives
(also after contraction, by convergence of the normalized insertions),
and $A\ge\arctan(M_l\tanh r_l)$.

First take a finite limit of $K$.
\begin{itemize}
\item If some coordinates of the centre diverge, the limit model is
interior.  Pin these coordinates positive in both shifted sums,
which only increases their phases.  The phase of the pinned centre
converges to $A$, by dominance of the pinned terms or by squeezing
the diverging fields between a common large value and positive pins.
The remaining centre includes the couplings from the pins.  Apply
\eqref{eq:ext-mid} on the remainder, adding the pinned angles to
each phase, to obtain $\liminf L\ge0$.
\item If the centre stays bounded but some shifts diverge, pin these
coordinates to opposite signs in the two sums.  The pinned angles
cancel.  The remaining centre is the restriction of $r$, and the
shifts include the signed couplings from the pins.  The phase of
the restricted centre is at most $A$ by deletion, so induction again
gives $\liminf L\ge0$.  The remainder is interior by strict vertex
deletion.  To justify simultaneous pin limits, bound the positive
diverging fields below by a common large value and pin the negative
ones, then interchange upper and lower roles.  Taking the finite
bounds to their limits gives the same signed pin phases on both sides.
\item If all fields stay bounded and the limit is on the first
boundary, $r\to0$ while $h$ stays away from zero.  The boundary
nonvanishing proved above bounds the phase derivatives near the
limiting shift.  Hence $\alpha(h+r)-\alpha(h-r)\to0$.
\item At a finite interior limit the induction on support applies
if either centre coordinate vanishes.  Otherwise a minimum is
attained, contradicting \eqref{eq:ext-operator}.
\end{itemize}

\paragraph{Simultaneous divergence of the coupling and fields.}
Suppose $K\to\infty$.  Put $Y=X-\{i,j\}$ and denote the two vectors
of couplings into $Y$ by $k_i,k_j$.  For signs $\eta,\xi$ and a
field $g$ on $Y$ let
\[
 B_{\eta\xi}(g)=e^{\mathrm i(\eta y_i+\xi y_j)}
                       \Psi_Y(g+\eta k_i+\xi k_j).
\]
Their phases, with the displayed signed angles added to the phase
on $Y$, lie between those of $B_{--}$ and $B_{++}$ by monotonicity.
The width is precisely the separation of the two pin phases at the
contracted vertex.  By \eqref{eq:ext-width} and its boundary version
it is below $\pi$ except at a contracted first boundary with $g=0$,
where it is $\pi$.  In the latter case the two intermediate phases
are strictly inside because $y_i,y_j>0$.  The continuous phase of
any of the sums here lies in this interval, as is seen by starting
with both fields pinned positive and decreasing them.  If the width
stays bounded away from $\pi$, projection onto the bisector bounds
the modulus of the sum below by a fixed positive multiple of the
sum of the moduli.

Write $R=r_i+r_j$, $d=r_i-r_j$, $H=h_i+h_j$, $N=h_i-h_j$.
If $R\to\infty$, the contracted model is interior and the $++$ term
dominates at the centre, since $|d|\le R$.  Thus
$A=y_i+y_j+\alpha_Y(r_Y+k_i+k_j)$.  Bounding the shifted phases
by their $++$ phases and applying induction on $Y$ gives
$\liminf L\ge0$.

If $R$ stays bounded and the contraction is on its first boundary,
$r\to0$.  Along the segment from $h-r$ to $h+r$ the fields on $Y$
tend uniformly to $h_Y\ne0$, so the width stays away from $\pi$.
All spin expectations are uniformly bounded there.  Indeed, in
each of the four terms the ratio of an insertion sum to the pin
sum stays bounded by nonvanishing on $Y$, and the bisector estimate
applies to their combination.  Thus again the phase difference tends
to zero.

It remains that $R$ is bounded and the contraction is interior.
The centre phase is the contracted phase up to $o(1)$, uniformly
for $-R\le d\le R$.  Interchange $h,-h$ if necessary to have $N\ge0$.
After division by $e^K$ the shifted sums are, at $g=r_Y\pm h_Y$,
\[
 e^{R\pm H} B_{++}(g)+e^{-R\mp H}B_{--}(g)
 +e^{d\pm N-2K}B_{+-}(g)+e^{-d\mp N-2K}B_{-+}(g).
\]
Omit the last term in the plus sum and the third in the minus sum.
They are $O(e^{-2K})$ and the first two moduli have sum bounded
below, so the phase errors are $o(1)$ uniformly even under bounded
changes of $d,N$.  Vary $d$ keeping $H,R,N-d$ fixed.  The truncated
minus sum is constant and the plus sum has the form $P+e^{2d}Q$.
Its phase is monotone since the derivative has the sign of
$\im(Q\overline P)$.  Moving to one endpoint $d=\pm R$ therefore
does not decrease the sum of phases up to $o(1)$.  The new centre
has smaller support and phase $A+o(1)<\pi/2$.  Induction on support
at each finite member of this sequence gives $\liminf L\ge0$.
This exhausts the limits and proves the weak inequality.

\paragraph{Strictness for positive angles.}
We detail the propagation of equality needed for induction.
For a nonnegative smooth solution $L$ of \eqref{eq:ext-operator},
a zero propagates along the whole open interval in $x$ at fixed
$K,A,z=(h_i,h_j)$.  Indeed, suppose $L=0$ at $x_0$ and $L>0$ at
$x_1$ for $K=K_*,z=z_*$.  On a small closed neighbourhood of the
segment and $0\le t=K-K_*\le T$ the coefficients are bounded and
$p$ is bounded below by a positive constant.  Let $a(t)$ travel
linearly from $x_0$ to $x_1$ and use the function
\[
 B=e^{ct}\big(\rho^2-(x-a(t))^2\big)_+^3
                 \big((\eta+bt)^2-|z-z_*|^2\big)_+^3 .
\]
Choose $b$ larger than the norm of the drift in $z$, then take
$T,\rho,\eta>0$ small enough that the support stays in this
neighbourhood and its terminal section lies where $L>0$.
The time derivative plus the drift of the $z$ factor is nonnegative
inside the support.  For the $x$ factor the corresponding expression
including diffusion, divided by that factor, is bounded below, since
the positive double poles from the second derivative dominate the
simple poles at the endpoints.  Thus $\mathcal P B>0$ where $B>0$
for $c$ large.  For sufficiently small $\lambda>0$, $L-\lambda B$
is nonnegative at the terminal section and on the sides.  A negative
minimum, even at $t=0$, contradicts its strictly negative image
under $\mathcal P$.  At $x_0,t=0,z=z_*$ this is impossible.

Now suppose equality holds for $h\ne0$ and at least two positive
centre coordinates.  Along the level of $A$ in $r_i,r_j>0$ at fixed
$K,h$ the coordinate $r_j$ decreases strictly as $r_i$ increases.
Equality propagates throughout this interval.  At a finite endpoint
one coordinate vanishes and the centre is still nonzero, contrary
to strictness for smaller support.  If both ends are unbounded, one
coordinate diverges at each end.  Choose an end where $h$ remains
nonzero after removing the diverging coordinate.  Pinning it positive
adds a positive field to every remaining component.  The phase of the
remaining centre is $A$ minus the pinned angle, so strictness on a
smaller component with nonzero shift contradicts limiting equality.
This completes the induction, including strictness at order two.

Finally allow zero angles.  Induct again on the order, using
\eqref{eq:ext-width} with a weak lower bound of zero and the same
strict upper bound at interior points.  This gives nonvanishing and
monotonicity.  Approximate by positive angles to get
\eqref{eq:ext-mid}, since the sums remain nonzero on each compact
field segment from the origin and hence the continuous phases
converge.  This proves Lemma~\ref{lem:ext-signed} and completes the
proof of Theorem~\ref{thm:F}.
\end{proof}


\begin{thebibliography}{99}

\bibitem{BorceaBranden09}
J.~Borcea and P.~Br\"and\'en,
\emph{The Lee--Yang and P\'olya--Schur programs. II. Theory of stable
polynomials and applications},
Comm. Pure Appl. Math. \textbf{62} (2009), 1595--1631;
\href{https://arxiv.org/abs/0809.3087}{arXiv:0809.3087}.

\bibitem{Bordenave20}
C.~Bordenave,
\emph{A new proof of Friedman's second eigenvalue theorem and its extension to
random lifts},
Ann. Sci. \'Ec. Norm. Sup\'er. \textbf{53} (2020), 1393--1439;
\href{https://arxiv.org/abs/1502.04482}{arXiv:1502.04482v4} (2019).  We cite
the numbering of the arXiv version.

\bibitem{CJN23}
F.~Camia, J.~Jiang, and C.~M.~Newman,
\emph{Monotonicity of Ursell functions in the Ising model},
Comm. Math. Phys. \textbf{401} (2023), 2459--2482;
\href{https://arxiv.org/abs/2207.12247}{arXiv:2207.12247}.

\bibitem{CJN26}
F.~Camia, J.~Jiang, and C.~M.~Newman,
\emph{Erratum to: Monotonicity of Ursell functions in the Ising model},
\href{https://arxiv.org/abs/2611.09151}{arXiv:2611.09151} (2026).

\bibitem{Godsil81}
C.~D.~Godsil,
\emph{Matchings and walks in graphs},
J. Graph Theory \textbf{5} (1981), 285--297.

\bibitem{HeilmannLieb72}
O.~J.~Heilmann and E.~H.~Lieb,
\emph{Theory of monomer-dimer systems},
Comm. Math. Phys. \textbf{25} (1972), 190--232.

\bibitem{JacksonSokal09}
B.~Jackson and A.~D.~Sokal,
\emph{Zero-free regions for multivariate Tutte polynomials (alias Potts-model
partition functions) of graphs and matroids},
J. Combin. Theory Ser. B \textbf{99} (2009), 869--903;
\href{https://arxiv.org/abs/0806.3249}{arXiv:0806.3249}.

\bibitem{JungSpier25}
T.~Jung Spier,
\emph{Eigenvalues of universal covers and the matching polynomial},
\href{https://arxiv.org/abs/2510.05041}{arXiv:2510.05041v2} (2025).

\bibitem{LeeYang52}
T.~D.~Lee and C.~N.~Yang,
\emph{Statistical theory of equations of state and phase transitions. II.
Lattice gas and Ising model},
Phys. Rev. \textbf{87} (1952), 410--419.

\bibitem{Mandap26}
M.~Mandap,
\emph{The arc threshold of the two-row Ising torus: exact factorization, an
algebraic critical coupling, uniformity in the circumference, and the rate of
convergence},
\href{https://arxiv.org/abs/2611.04165}{arXiv:2611.04165} (2026).

\bibitem{MontanariMosselSly12}
A.~Montanari, E.~Mossel, and A.~Sly,
\emph{The weak limit of Ising models on locally tree-like graphs},
Probab. Theory Related Fields \textbf{152} (2012), 31--51;
\href{https://arxiv.org/abs/0912.0719}{arXiv:0912.0719v1} (2009).  We cite
the numbering of the arXiv version.

\bibitem{NishimoriGriffiths83}
H.~Nishimori and R.~B.~Griffiths,
\emph{Structure and motion of the Lee--Yang zeros},
J. Math. Phys. \textbf{24} (1983), 2637--2647.

\bibitem{PetersRegts20}
H.~Peters and G.~Regts,
\emph{Location of zeros for the partition function of the Ising model on
bounded degree graphs},
J. London Math. Soc. \textbf{101} (2020), 765--785.

\bibitem{Ruozzi12}
N.~Ruozzi,
\emph{The Bethe partition function of log-supermodular graphical models},
Advances in Neural Information Processing Systems 25 (NIPS 2012);
\href{https://arxiv.org/abs/1202.6035}{arXiv:1202.6035} (2012).

\bibitem{ScottSokal05}
A.~D.~Scott and A.~D.~Sokal,
\emph{The repulsive lattice gas, the independent-set polynomial, and the
Lov\'asz local lemma},
J. Stat. Phys. \textbf{118} (2005), 1151--1261.

\bibitem{Vontobel13}
P.~O.~Vontobel,
\emph{Counting in graph covers: a combinatorial characterization of the Bethe
entropy function},
IEEE Trans. Inform. Theory \textbf{59} (2013), 6018--6048;
\href{https://arxiv.org/abs/1012.0065}{arXiv:1012.0065}.

\bibitem{Watanabe26}
Y.~Watanabe,
\emph{Coefficientwise extremality and rigidity for independent sets in
bipartite graph covers},
\href{https://arxiv.org/abs/2610.14892}{arXiv:2610.14892} (2026).

\bibitem{Hwang26}
I.~Hwang,
\emph{The first Lee--Yang zero of finite covers of graphs of cycle rank
at most five},
preprint, Zenodo (28 December 2026),
\href{https://doi.org/10.5281/zenodo.25712833}{doi:10.5281/zenodo.25712833}.

\bibitem{ZhangCui26}
X.~Zhang and Z.~Cui,
\emph{First Lee--Yang zeros on covers of the cube and on graphs joined
along a tree},
\href{https://github.com/DelicateNorman/pc-90127/blob/11a82cf2fac54de5bb1881b9652c7dfcb80b540f/proof.pdf}{Physics Commons PC-90127},
manuscript (17 December 2026).

\bibitem{CaoXiao26}
X.~Cao and W.~Xiao,
\emph{Ising cumulants and the first Lee--Yang zero on random lifts},
preprint, Zenodo (16 December 2026),
\href{https://doi.org/10.5281/zenodo.25270017}{doi:10.5281/zenodo.25270017}.

\bibitem{Newton26}
T.~Newton,
\emph{Exact Lee--Yang Zero Counts in Double Covers},
preprint, Zenodo (13 December 2026),
\href{https://doi.org/10.5281/zenodo.25167431}{doi:10.5281/zenodo.25167431}.

\end{thebibliography}
\end{document}